\documentclass[11pt,letterpaper,reqno]{amsart}
\usepackage[dvipsnames]{xcolor}
\usepackage[unicode]{hyperref}
\hypersetup{
	linktoc=all,
	colorlinks = true,
	citecolor = Brown,
	anchorcolor = green,
	linkcolor = blue}
\usepackage[top=1.2in, bottom=1.2in, left=1.3in, right=1.25in]{geometry}
\numberwithin{equation}{section}
\usepackage{amsmath,amssymb,bm}
\usepackage{booktabs}
\usepackage{tikz}
\usepackage{pgfplots}
\pgfplotsset{compat=1.18}
\usetikzlibrary{positioning,arrows.meta,calc}

\newtheorem{theorem}{Theorem}[section]
\newtheorem{lemma}[theorem]{Lemma}
\newtheorem{proposition}[theorem]{Proposition}
\newtheorem{corollary}[theorem]{Corollary}

\theoremstyle{definition}
\newtheorem{definition}[theorem]{Definition}
\usepackage{indentfirst}
\usepackage{fancyhdr}
\usepackage{mathrsfs}
\theoremstyle{remark}
\newtheorem{remark}[theorem]{Remark}

\newcommand{\pa}{\partial}
\newcommand{\I}{\sqrt{-1}\,}
\renewcommand{\Re}{\operatorname{Re}}
\renewcommand{\Im}{\operatorname{Im}}
\newcommand{\rc}{\varrho_c}
\newcommand{\Tr}{\operatorname{Tr}}
\allowdisplaybreaks[3]
\begin{document}

\title[A regularity threshold for the skew mean curvature flow]{A sharp regularity threshold for the skew mean curvature flow of surfaces near a plane}

\author{Jie Shao}
\address{School of Mathematics and Statistics, Hunan Normal University, Changsha
	410081, China}
 \email{shaojiehn@foxmail.com(J. Shao)}

\author{Zexian Zhang}
\address{School of Mathematical Sciences, Fudan University, Shanghai 200433, China}
\email{23110840019@m.fudan.edu.cn}
 \author{Yi Zhou}
\address{School of Mathematical Sciences, Fudan University, Shanghai 200433, China}
\email{yizhou@fudan.edu.cn(Y. Zhou)}

\date{Draft of December 26, 2026.}



\begin{abstract}
We study the skew mean curvature flow of surfaces in $\mathbb{R}^4$ for small perturbations of a plane, in the modified heat gauge of Zhang and Zhou. Let $\varrho$ be the Sobolev regularity of the second fundamental form; the scaling-critical value is $\varrho=0$. Let $\varrho_c=(\sqrt{89}-7)/10\approx0.2434$. We take small admissible data in harmonic coordinates and Coulomb frame, with $0<\delta\le\varrho<1/2$ and $\delta$ sufficiently small. For $\varrho\ge\rc$, including equality, we prove well-posedness among limits of smooth geometric flows. Below $\rc$ we construct arbitrarily small data with a continuum of geometrically distinct limits. Hence the smooth flow has no continuous extension. The threshold is the equality $\frac{1}{3+2\varrho}+\frac15=2\varrho$. The positive proof combines a geometric $L^2$ estimate for normal variations with a bound on the time that nearly parallel waves spend close to each other on a rough metric. In the construction, guides and lenses made from the surface concentrate a wave across and along its direction of motion. At the regularity of the construction, the inverse widths reach the powers $1/(3+2\varrho)$ and $1/5$ of the frequency. A four-wave resonance transfers the instability from high frequencies to a fixed observation scale. The well-posedness theorem and the two-limit theorem are formalized and checked in the proof assistant Lean~4 with the Mathlib library. The formal proofs take two published results as hypotheses: the existence and uniqueness of smooth solutions for small smooth data, due to Huang and Tataru, and the a priori bound of Zhang and Zhou.
\end{abstract}

\maketitle

\tableofcontents

\section{Introduction}\label{s1}

\subsection{The flow and the question}\label{s1:flow}
The skew mean curvature flow (SMCF) evolves an oriented immersed submanifold of codimension two by its mean curvature vector rotated by a right angle in the normal plane. For a family of immersions $F:[0,T]\times\mathbb{R}^2\to\mathbb{R}^4$ of surfaces it reads
\begin{equation}\label{SMCF}
  (\pa_tF)^{\perp}=J(F)\,\mathbf{H}(F),\qquad F|_{t=0}=F_0,
\end{equation}
where $\mathbf{H}(F)$ is the mean curvature vector and $J(F)$ the rotation by $\pi/2$ in the normal plane. For curves in $\mathbb{R}^3$ this is the binormal flow of vortex filaments \cite{Da06}, which the Hasimoto transform \cite{Has72} turns into the cubic Schr\"odinger equation. In higher dimensions it models the motion of vortex membranes \cite{HaVi04,Khe12}. As a partial differential equation the SMCF is a quasilinear Schr\"odinger equation for the second fundamental form $\lambda$. The scaling $F\mapsto\mu^{-1}F(\mu^2t,\mu x)$ leaves the flow invariant, and for surfaces it makes $L^2$ the critical space for $\lambda$. We measure regularity by the number $\varrho$ of derivatives of $\lambda$ in $L^2$; the critical value is $\varrho=0$.

Local well-posedness of the SMCF was first obtained for compact manifolds \cite{Song19,Song21} and for perturbations of planes \cite{Li21,Li22}. Huang and Tataru proved small-data local well-posedness for $\lambda\in H^{\varrho}$ with $\varrho>d/2$ in dimensions $d\ge4$ \cite{HuT22}, then in all dimensions $d\ge2$ in a heat gauge \cite{HuT24}, and for large data \cite{HuT25}. For surfaces this means $\varrho>1$. For general cubic quasilinear Schr\"odinger equations, Ifrim and Tataru \cite{ifrim_Global_2024} reached well-posedness half a derivative above scaling and conjectured that this is sharp for the general class. The SMCF has more structure, and this paper continues a series of works that use it.

The div-curl method of this series goes back to Zhou \cite{Zhou23}, who introduced it for radially symmetric wave maps in $1+2$ dimensions. It derives bilinear estimates in physical space from the balance laws of the equation. The method was then developed for wave and dispersive equations \cite{WaZ24,TuZ24,HTZ25,LaZ24}, for Schr\"odinger maps \cite{WaZ23,tu_lowregularity_2026}, and for other systems \cite{WaZ26,ZhZ26,HuZ26,JRZ26}. Using a div-curl lemma, Shao and Zhou \cite{ShZ26} built a generalized energy method, which gives local well-posedness of quasilinear Schr\"odinger equations by a route different from that of \cite{ifrim_Global_2024}.

For the SMCF, Lai, Shao, Zhang and Zhou \cite{lai_global_2025} proved global well-posedness at the critical regularity in dimensions $d\ge5$, together with a scheme for the difference of two solutions. Shao, Zhang and Zhou \cite{SZZ26} extended this to all dimensions $d\ge3$, measuring differences as in \cite[Section~9]{lai_global_2025}. Both \cite{SZZ26} and, for surfaces, Zhang and Zhou \cite{ZZ26} use a \emph{modified heat gauge}: two corrections to the heat coordinates and the heat gauge of \cite{HuT24,HuT25}, chosen so that the curvature part of the nonlinearity cancels up to products with a hidden derivative. In \cite{ZZ26} this structure comes from the Gauss--Codazzi--Ricci equations, and the mass and momentum balance laws are combined into a new div-curl bilinear estimate. With these tools they proved an a priori bound almost at the critical regularity: for every $\delta>0$, smooth solutions with small data are bounded in $H^{\delta}$ on a unit time interval (Theorem~\ref{s2:thm:apriori} below).

The present paper is built on these works. From \cite{ZZ26} we take the gauge, the a priori bound and the structure of the equations. The bilinear estimates of Section~\ref{s6} are proved from the mass and momentum balance laws of Section~\ref{s5}, with test functions that move with the partner wave, which is the mechanism of the div-curl method of \cite{Zhou23,ZZ26}. The hidden derivative structure of \cite{SZZ26,ZZ26} is used a second time in Section~\ref{s7}, where it shows that the parts of the metric and the connection forced by products of two high-frequency waves decay when they are integrated along a wave.

An a priori bound gives solutions as limits of smooth ones. It does not say whether the limit is determined by the initial surface, nor whether it depends continuously on it. The usual way to prove this is an estimate for the difference of two solutions in a weaker norm. For the SMCF of surfaces the difference of two solutions in a fixed gauge solves an equation with the term $(g-\tilde g)^{\alpha\beta}\pa^2_{\alpha\beta}\lambda$, where $g$, $\tilde g$ are the metrics of the two solutions. Below $\varrho=1/2$ this term loses derivatives, and the method stops. The question of this paper is:

\begin{quote}
\emph{For small data and $0<\varrho<1/2$, is the limit of smooth solutions unique, and does it depend continuously on the data?}
\end{quote}

The answer is a threshold with an explicit value, strictly between the critical regularity and $1/2$. At and above the threshold the answer is yes; below it the answer is no.

\subsection{Results}
We use the gauge and the data of \cite{ZZ26}. The unknowns are the metric $g=I_2+h$, the complex second fundamental form $\lambda$ and the connection $A$ of the normal bundle, written in the modified heat coordinates and gauge. The data are taken in harmonic coordinates and a Coulomb frame, and they are measured in
\[
  Y=\big(\dot H^{1-\delta}\cap\dot H^{1+\varrho}\big)\times H^{\varrho}\times H^{\varrho}\ni(h_0,\lambda_0,A_0) .
\]
Here $\delta>0$ is the small parameter of \cite{ZZ26} and $\delta\le\varrho<1/2$. Such data are called admissible (Definition~\ref{s2:def:data}). For a small admissible datum $\mathbf{d}$ we denote by $\mathcal{L}(\mathbf{d})\subset C([0,1];Y)$ the set of limits of smooth solutions whose data converge to $\mathbf{d}$ in $Y$ (Definition~\ref{s2:def:limits}). By the a priori bound and a compactness argument $\mathcal{L}(\mathbf{d})$ is never empty. Let
\begin{equation}\label{s1:rc}
  \rc:=\frac{\sqrt{89}-7}{10}=0.24339\ldots,
\end{equation}
the positive root of $5\varrho^2+7\varrho-2=0$.

\begin{theorem}[Well-posedness]\label{thm:A}
Let $\delta>0$ be small and $\rc\le\varrho<1/2$. There is $\varepsilon>0$ such that for every admissible datum $\mathbf{d}$ with $\|\mathbf{d}\|_Y\le\varepsilon$ the set $\mathcal{L}(\mathbf{d})$ consists of exactly one element, and this element depends continuously on $\mathbf{d}$ in $C([0,1];Y)$.
\end{theorem}

\begin{theorem}[Two limits]\label{thm:B}
Let $\delta>0$ be small and $\delta\le\varrho<\rc$. For every $\varepsilon>0$ there are an admissible datum $\mathbf{d}$ with $\|\mathbf{d}\|_Y\le\varepsilon$ and two sequences of smooth admissible data converging to $\mathbf{d}$ in $Y$ whose solutions converge in $C([0,1];Y)$ to two different limits. The two limits are different as surfaces: at some time $t_*\in(0,1)$ their normalized realizations (Section~\ref{s4:ss:limits}), moved by one rigid motion, are graphs over the same plane with different heights.
\end{theorem}

\begin{theorem}[A continuum of limits]\label{thm:C}
In the situation of Theorem~\ref{thm:B} one can choose $\mathbf{d}$, a time $t_*\in(0,1)$ and a smooth compactly supported test function such that the pairing of the test function with the height of the surface at time $t_*$ takes every value of a nondegenerate interval as the solution ranges over $\mathcal{L}(\mathbf{d})$.
\end{theorem}

We add four comments on these results.

\emph{What is proved and what is not.} Theorem~\ref{thm:A} is well-posedness in the sense in which it is usually understood for quasilinear equations at low regularity: the solution map, defined on smooth data, extends continuously to all small data of regularity $\varrho$. Uniqueness is among limits of smooth solutions; we do not consider solutions in the sense of distributions. Theorems~\ref{thm:B} and \ref{thm:C} say that below $\rc$ this extension does not exist: the limit depends on the approximating sequence. This is stronger than a failure of uniform continuity, which is expected for any quasilinear flow. It happens although the a priori bound of \cite{ZZ26} holds for all $\varrho>0$, so that all the solutions involved stay small in $Y$. To our knowledge this is the first example of a quasilinear dispersive flow with a complete a priori estimate down to (almost) the critical regularity and a sharp threshold for well-posedness strictly above it.

\emph{The failure is geometric.} The two limits of Theorem~\ref{thm:B} are different surfaces, so the phenomenon is not caused by the gauge.

\emph{The exceptional data.} The data of Theorem~\ref{thm:B} are special, because they contain structures at infinitely many scales. Smooth data, in particular the plane, have a unique limit, and for every $\varrho$ the data with a unique limit form a dense $G_\delta$ set (Proposition~\ref{s4:prop:found}). There is no growth of norms.

\emph{The endpoint.} The threshold itself belongs to the well-posed range. Including it requires an estimate without logarithmic loss at $\varrho=\rc$, which is one of the reasons for the form of the proof in Section~\ref{s8}.

\subsection{Formal verification}\label{s1:lean}
Theorems~\ref{thm:A} and \ref{thm:B} are formalized and checked in the proof assistant Lean~4 (version 4.37.1), with the Mathlib library. The formal theorems are \texttt{SMCF.mainA} and \texttt{SMCF.mainB}. Their data, the space $Y$ and the set $\mathcal{L}(\mathbf{d})$ of limits are defined as in Sections~\ref{s2} and \ref{s4}.

Two results from the literature are not formalized. They enter both formal theorems as explicit hypotheses. The first is the existence and uniqueness of smooth solutions for small smooth data \cite{HuT24,HuT25}. The second is the a priori bound of \cite{ZZ26}, in the form of Theorem~\ref{s2:thm:apriori} and Appendix~\ref{sA}. Apart from these two hypotheses, the checked proofs use only the standard axioms of Lean: propositional extensionality, the axiom of choice and the soundness of quotients.

The proofs in this paper follow the formal proofs. Where the formal proof only keeps track of constants, we give the shorter argument that a reader would use. The formal proofs were written with the help of AI systems, as described in the Declaration on the use of artificial intelligence at the end of the paper.

Theorem~\ref{thm:C} is not formalized. It is a direct consequence of the construction in the proof of Theorem~\ref{thm:B}. We interpolate between the two families of data of Theorem~\ref{thm:B}, and for each value in the interval we choose a subsequence whose limit takes this value (Section~\ref{s11:ss:continuum}).

\subsection{Where the number comes from}\label{s1:count}
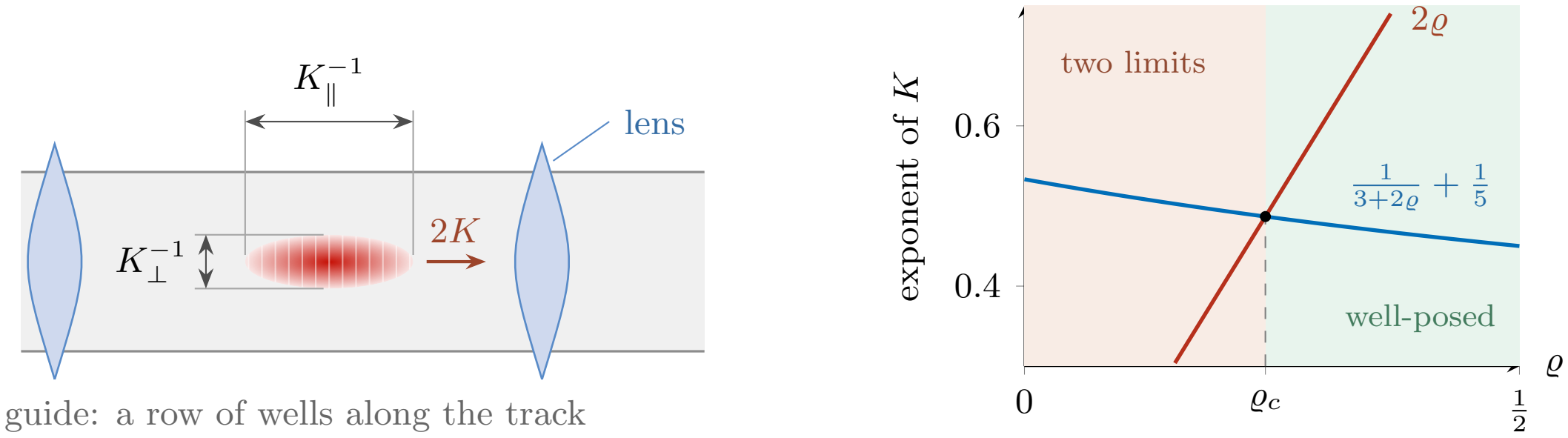
\begin{figure}[t]
\centering
\begin{minipage}[b]{0.53\textwidth}
\centering
\begin{tikzpicture}[x=1cm,y=1cm,>={Stealth[length=1.8mm]},
    dim/.style={<->,thin,black!70},ext/.style={thin,black!35}]
  \fill[black!6] (0,0) rectangle (6.1,1.6);
  \draw[black!45,line width=0.6pt] (0,0) -- (6.1,0) (0,1.6) -- (6.1,1.6);
  \foreach \x in {0.30,4.65} {
    \fill[NavyBlue!18] (\x,-0.25) .. controls (\x+0.32,0.8) .. (\x,1.85)
                       .. controls (\x-0.32,0.8) .. (\x,-0.25);
    \draw[NavyBlue!70,line width=0.5pt] (\x,-0.25) .. controls (\x+0.32,0.8) .. (\x,1.85)
                       .. controls (\x-0.32,0.8) .. (\x,-0.25);
  }
  \begin{scope}
    \clip (2.75,0.8) ellipse (0.75 and 0.24);
    \shade[inner color=BrickRed!80, outer color=BrickRed!8] (2.75,0.8) ellipse (0.75 and 0.24);
    \foreach \i in {0,...,12} \draw[white,opacity=0.5,line width=0.4pt] (2.03+0.12*\i,0.5) -- (2.03+0.12*\i,1.1);
  \end{scope}
  \draw[->,BrickRed!80!black,line width=0.8pt] (3.62,0.8) -- (4.15,0.8);
  \node[BrickRed!80!black,font=\footnotesize,above] at (3.88,0.84) {$2K$};
  \draw[ext] (2.00,0.86) -- (2.00,2.15) (3.50,0.86) -- (3.50,2.15);
  \draw[dim] (2.00,2.05) -- node[above,font=\footnotesize,text=black] {$K_\parallel^{-1}$} (3.50,2.05);
  \draw[ext] (2.70,0.56) -- (1.55,0.56) (2.70,1.04) -- (1.55,1.04);
  \draw[dim] (1.65,0.56) -- (1.65,1.04);
  \node[font=\footnotesize,left] at (1.62,0.8) {$K_\perp^{-1}$};
  \node[font=\footnotesize,black!60,anchor=north] at (2.45,-0.30) {guide: a row of wells along the track};
  \draw[thin,NavyBlue!70] (4.75,1.7) -- (5.25,2.05) node[right,font=\footnotesize,NavyBlue!80!black] {lens};
\end{tikzpicture}

\small (a) A wave held by the surface.
\end{minipage}\hfill
\begin{minipage}[b]{0.43\textwidth}
\centering
\begin{tikzpicture}
\begin{axis}[
    width=6.0cm, height=4.8cm,
    xmin=0, xmax=0.5, ymin=0.3, ymax=0.75,
    axis lines=left,
    xtick={0,0.2434,0.5}, xticklabels={$0$,$\rc$,$\tfrac12$},
    ytick={0.4,0.6}, yticklabels={$0.4$,$0.6$},
    tick label style={font=\footnotesize},
    xlabel={$\varrho$}, xlabel style={font=\footnotesize, at={(axis description cs:1.02,0)}, anchor=west},
    ylabel={exponent of $K$}, ylabel style={font=\footnotesize},
    clip=false]
  \fill[BrickRed!7] (axis cs:0,0.3) rectangle (axis cs:0.2434,0.75);
  \fill[ForestGreen!8] (axis cs:0.2434,0.3) rectangle (axis cs:0.5,0.75);
  \addplot[domain=0:0.5, samples=60, NavyBlue, line width=1pt] {1/(3+2*x)+0.2};
  \addplot[domain=0.152:0.37, samples=2, BrickRed, line width=1pt] {2*x};
  \draw[dashed, black!50] (axis cs:0.2434,0.3) -- (axis cs:0.2434,0.4868);
  \fill (axis cs:0.2434,0.4868) circle (1.4pt);
  \node[font=\footnotesize, NavyBlue!85!black, anchor=south] at (axis cs:0.40,0.475) {$\frac{1}{3+2\varrho}+\frac15$};
  \node[font=\footnotesize, BrickRed!85!black, anchor=west] at (axis cs:0.375,0.73) {$2\varrho$};
  \node[font=\scriptsize, BrickRed!70!black, align=center] at (axis cs:0.11,0.68) {two limits};
  \node[font=\scriptsize, ForestGreen!60!black, align=center] at (axis cs:0.40,0.36) {well-posed};
\end{axis}
\end{tikzpicture}

\small (b) The two exponents meet at $\rc$.
\end{minipage}
\caption{(a) A wave of frequency $K$ moves with speed $2K$ along a guide made from the surface. The guide confines it to the width $K_\perp^{-1}$ across its motion, and the lenses keep its length $K_\parallel^{-1}$ along the motion. (b) Shaded: the ranges of Theorems~\ref{thm:B} (left) and \ref{thm:A} (right). The largest concentration that a small background of regularity $\varrho$ can produce is $K_\perp K_\parallel=K^{1/(3+2\varrho)+1/5}$ (blue). The cubic term tolerates the concentration $K^{2\varrho}$ (red). The curves cross at $\rc=(\sqrt{89}-7)/10\approx0.243$.}
\label{s1:fig:count}
\end{figure}
We first explain the value of $\rc$ by a scaling argument for the particular guides and lenses constructed below, suppressing small powers and logarithmic factors. How strongly can a wave of frequency $K$ be concentrated, for a time of order one, by a background surface that is small at regularity $\varrho$? We write $K_\perp$ and $K_\parallel$ for the inverse widths of the wave across and along its direction of motion.

\emph{Across.} A low-frequency part of the surface acts on the wave as a potential. To confine the wave to a width $K_\perp^{-1}$ it must provide a well of this width along the whole track of the wave, which has length $K$ since the group velocity is $2K$. Such a well needs second derivatives of size $K_\perp^2/K$ on a region of area $K\cdot K_\perp^{-1}$, at frequency $K_\perp$. Its square norm in $H^{\varrho}$ is $K_\perp^{2\varrho}(K_\perp^2/K)^2KK_\perp^{-1}=K_\perp^{3+2\varrho}/K$, so
\begin{equation}\label{s1:count1}
  K_\perp\le K^{\frac{1}{3+2\varrho}} .
\end{equation}

\emph{Along.} No static well can hold a wave back along its motion, and a static background cannot even focus it in that direction in a direct way, because every part of the wave crosses the same potential. A wave packet of length $K_\parallel^{-1}$ spreads in time $K_\parallel^{-2}$. It can nevertheless be refocused $K_\parallel^2$ times per unit time by a system of wide and weak lenses that act across the track. The frequency $\zeta$ along the track enters only through the factor $1+\zeta/K$ by which a wave of frequency $K+\zeta$ feels every potential. A commutator of two such actions produces the phase quadratic in $\zeta$ that undoes the spreading (Section~\ref{s10}). If the lenses have strength $\mathsf{a}$ and width $R$, they fit into the available time only if $\mathsf{a}\ge K_\parallel^2$. Their cost in the norm of the data is small only if $R\ge K_\parallel$ and $\mathsf{a}RK_\parallel^2\le K$. Hence
\begin{equation}\label{s1:count2}
  K_\parallel\le K^{\frac15} .
\end{equation}

\emph{The balance.} A wave $\lambda_K$ concentrated at these scales has $\|\lambda_K\|^4_{L^4_{t,x}}\approx K_\perp K_\parallel\|\lambda_K\|^4_{L^\infty_tL^2_x}$. The flow is cubic, and the balanced fourth-power estimate for self-interaction at frequency $K$ closes at regularity $\varrho$ when $\|\lambda_K\|_{L^4}^4\lesssim K^{2\varrho}\|\lambda_K\|^4_{L^\infty L^2}$; see \eqref{s5:comparable}. So the borderline is $K_\perp K_\parallel=K^{2\varrho}$:
\begin{equation}\label{s1:count3}
  \frac{1}{3+2\varrho}+\frac15\le2\varrho\quad\Longleftrightarrow\quad5\varrho^2+7\varrho-2\ge0\quad\Longleftrightarrow\quad\varrho\ge\rc .
\end{equation}
Figure~\ref{s1:fig:count} shows the two scales of the wave and the crossing of the two exponents at $\rc$. 
For $\rc\le\varrho\le1/3$ the proof of Theorem~\ref{thm:A} gives the corresponding upper bound $\|\lambda_K\|_{L^4}^4\lesssim\varepsilon^4K^{-4\varrho}K^{2\varrho}$ for small smooth solutions. This is an integrated estimate with the data envelope in place of the mass of an individual block. Conversely, Theorems~\ref{thm:B}, \ref{thm:C} show that for $\varrho<\rc$ a concentration with $K_\perp K_\parallel>K^{2\varrho}$ within the limits \eqref{s1:count1}, \eqref{s1:count2} is realized by exact solutions. The construction is made at a regularity $\varrho_1$ slightly below $\rc$, with $\varrho\le\varrho_1$, and it reaches the two limits \eqref{s1:count1}, \eqref{s1:count2} at the regularity $\varrho_1$ up to an arbitrarily small loss in the exponents. The resulting instability is then organized into a failure of uniqueness.

The two numbers $1/(3+2\varrho)$ and $1/5$ appear in the two proofs independently and for different reasons. In the proof of Theorem~\ref{thm:A} the number $1/5$ comes from balancing three error terms in an estimate for pairs of waves, $K/\mathsf{B}=\mathsf{B}/\mathsf{L}=\mathsf{L}^2$ with $\mathsf{L}=K^{1/5}$ and $\mathsf{B}=K^{3/5}$ (Section~\ref{s8}). In the construction it comes from the cost of the lenses, and $K^{3/5}=\mathsf{a}R$ is the largest frequency which the lenses give to the wave.

\subsection{Ideas of the proof of Theorem~\ref{thm:A}}
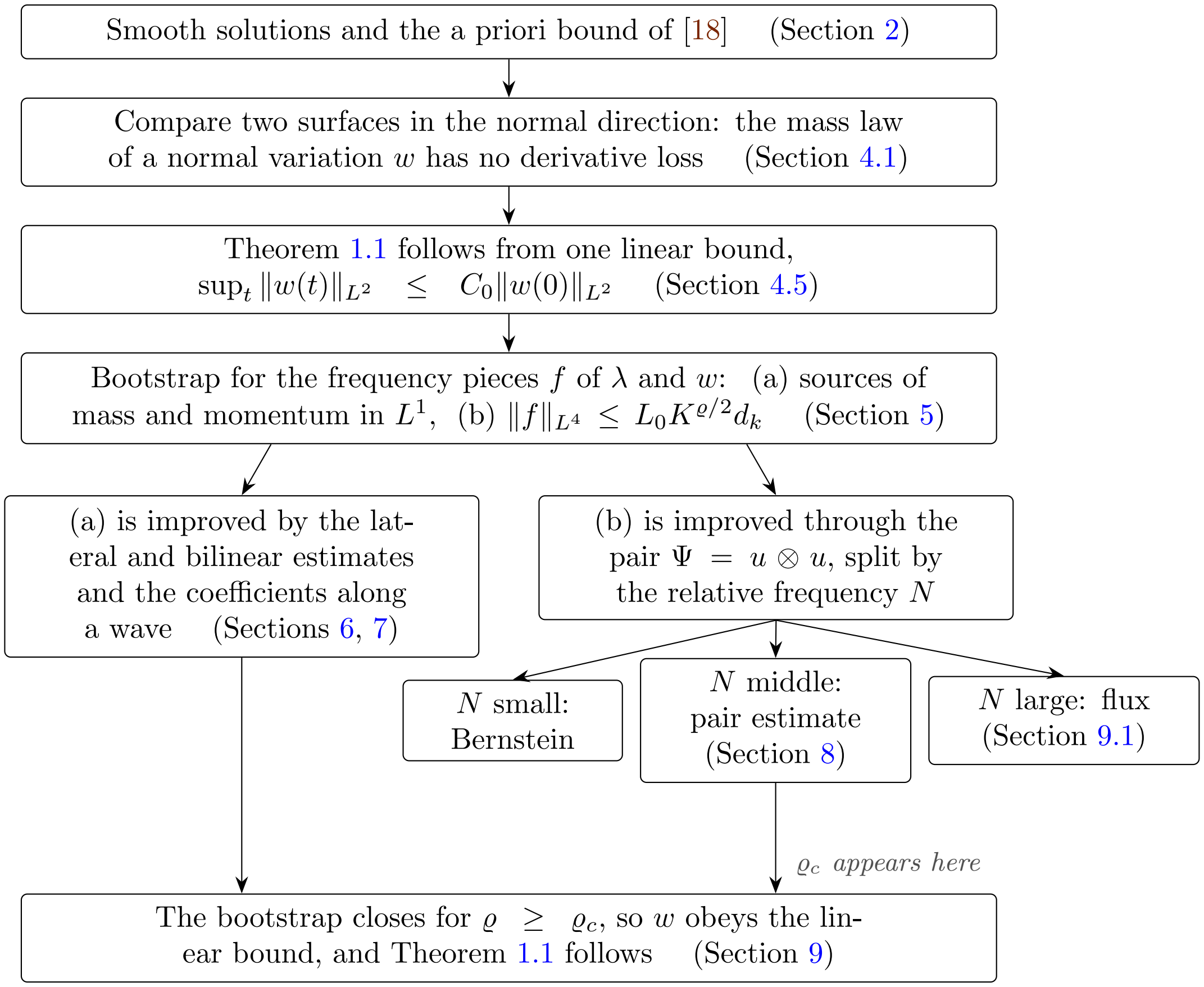
\begin{figure}[t]
\centering
\begin{tikzpicture}[>={Stealth[length=2mm]}, node distance=4.5mm and 5mm,
  box/.style={draw, rounded corners=2pt, align=center, font=\small, inner sep=4pt, text width=#1},
  box/.default=11.2cm, note/.style={font=\footnotesize\itshape, gray!60!black}]
  \node[box] (s2) {Smooth solutions and the a priori bound of \cite{ZZ26} \quad(Section~\ref{s2})};
  \node[box, below=of s2] (s4a) {Compare two surfaces in the normal direction: the mass law of a normal variation $w$ has no derivative loss \quad(Section~\ref{s4:ss:mass})};
  \node[box, below=of s4a] (s4b) {Theorem~\ref{thm:A} follows from one linear bound, $\sup_t\|w(t)\|_{L^2}\le C_0\|w(0)\|_{L^2}$ \quad(Section~\ref{s4:ss:reduction})};
  \node[box, below=of s4b] (s5) {Bootstrap for the frequency pieces $f$ of $\lambda$ and $w$: \ (a) sources of mass and momentum in $L^1$, \ (b) $\|f\|_{L^4}\le L_0K^{\varrho/2}d_k$ \quad(Section~\ref{s5})};
  \node[box=5.3cm, below left=6mm and -5.4cm of s5] (a) {(a) is improved by the lateral and bilinear estimates and the coefficients along a wave \quad(Sections~\ref{s6}, \ref{s7})};
  \node[box=5.3cm, below right=6mm and -5.4cm of s5] (b) {(b) is improved through the pair $\Psi=u\otimes u$, split by the relative frequency $N$};
  \node[box=2.3cm, below=7mm of b.south west, anchor=north west, xshift=-1.6cm] (n1) {$N$ small:\\ Bernstein};
  \node[box=2.9cm, right=2mm of n1] (n2) {$N$ middle: pair estimate\\ (Section~\ref{s8})};
  \node[box=2.9cm, right=2mm of n2] (n3) {$N$ large: flux\\ (Section~\ref{s9:ss:high})};
  \node[box, below=13mm of s5 |- n2.south] (end) {The bootstrap closes for $\varrho\ge\rc$, so $w$ obeys the linear bound, and Theorem~\ref{thm:A} follows \quad(Section~\ref{s9})};
  \draw[->] (s2) -- (s4a); \draw[->] (s4a) -- (s4b); \draw[->] (s4b) -- (s5);
  \draw[->] (s5.south) ++(-2.8,0) -- (a.north); \draw[->] (s5.south) ++(2.8,0) -- (b.north);
  \draw[->] (b.south) -- (n1.north); \draw[->] (b.south) -- (n2.north); \draw[->] (b.south) -- (n3.north);
  \draw[->] (a.south) -- (a.south |- end.north);
  \draw[->] (n2.south) -- (n2.south |- end.north);
  \node[note, anchor=west] at ([xshift=1mm]n2.south |- end.north) [yshift=3.5mm] {$\rc$ appears here};
\end{tikzpicture}
\caption{The route of the proof of Theorem~\ref{thm:A}. Each box names the step and the section that proves it. The only place where the threshold $\rc$ enters is the pair estimate for the middle relative frequencies.}
\label{s1:fig:routeA}
\end{figure}
Figure~\ref{s1:fig:routeA} shows the route of the proof. The paragraphs below follow its boxes from top to bottom: first the comparison of surfaces that reduces the theorem to one linear bound, then the bootstrap that proves this bound, and last the pair estimate, which is the only step where the threshold enters.

\emph{Compare surfaces, not gauge components.} The loss of derivatives in the difference of two solutions is an effect of the gauge: the two solutions are compared at points with the same coordinates, and the coordinates themselves depend on the solution. If instead two surfaces are compared geometrically, by their distance in the normal direction, the loss disappears. The infinitesimal version is the following. Let $w$ be a \emph{normal variation}: the normal part of the derivative of a family of solutions with respect to a parameter. Then (Lemma~\ref{s4:lem:mass})
\[
  \frac{d}{dt}\int|w|^2\,d\mu_g=\int\Im\big((\bar\lambda^{\alpha\beta}w)(\bar\lambda_{\alpha\beta}w)\big)\,d\mu_g .
\]
There is no derivative of $w$ and no derivative of $\lambda$ on the right. In the gauge, $w$ solves a linear Schr\"odinger equation with the same principal part and the same first-order coefficient as the equation of $\lambda$ itself, with no difference of coefficients. A finite version of the same identity (Lemma~\ref{s4:lem:midpoint}) measures the difference $e=u-v$ of two graphs by its normal component at the midpoint $(u+v)/2$ and gives
\[
  \Big|\frac{d}{dt}\int e^{\top}S(D\tfrac{u+v}{2})\,e\,dx\Big|\lesssim\int|e|^2\big(|D^2u|^2+|D^2v|^2\big)\,dx ,
\]
again with no derivative of the difference and no derivative of a velocity.

\emph{Reduction to one linear estimate.} Uniqueness and continuous dependence follow from the bound $\sup_t\|w(t)\|_{L^2}\le C\|w(0)\|_{L^2}$ for normal variations on smooth solutions, with a constant independent of the higher norms (Proposition~\ref{s4:prop:reduction}). To prove this, one joins a smooth initial surface to its frequency truncation by a segment and integrates the bound along it. Only normal distances are integrated, so changes of coordinates and of the frame do not matter.

\emph{The critical term and the fourth norm.} In the mass law the dangerous part is the product of two pieces of $\lambda$ and two pieces of $w$ at the same frequency $K$. It is bounded by $\|\lambda_K\|^2_{L^4}\|w_K\|^2_{L^4}$, and the estimate closes if each fourth norm loses at most $K^{\varrho/2}$ relative to its mass bound. We therefore set up a bootstrap for the frequency pieces $f$ of $\lambda$ and of $w$ simultaneously, with two assumptions: bounds for the sources of mass and momentum of $f$ in $L^1_{t,x}$, and $\|f\|_{L^4}\le L_0K^{\varrho/2}d_k$, where $d_k$ is the corresponding mass envelope at $K=2^k$. All nonlinear terms except the one above have room and are estimated by a short list of bilinear estimates (Sections~\ref{s5}--\ref{s7}). These are proved from the sources in $L^1$ with test functions that move with the partner wave. This replaces the norm $\mathscr{N}$ of \cite{ZZ26}.

\emph{The pair of a wave with itself.} The heart of the matter is to recover the fourth norm with a constant independent of $L_0$. For the normalized piece $u$ we consider
\[
  \Psi(t,x,y)=u(t,x)\,u(t,y),\qquad\|u\|^2_{L^4}=\|\Psi(t,x,x)\|_{L^2_{t,x}},
\]
and decompose $\Psi$ by the size $N$ of its frequency in $r=x-y$, the \emph{relative frequency} of the two waves. The diagonal value of the part at relative frequency $N$ is controlled by the mass of the pair at distance $N^{-1}$ from the diagonal (Lemma~\ref{s3:lem:trace}). So the question becomes: \emph{for how long can two waves on a rough metric stay within distance $N^{-1}$ of each other?} For large $N$ the two waves separate, and a positive commutator in the direction of the relative frequency gives the bound of free waves (Section~\ref{s9}). For small $N$ Bernstein's inequality suffices. The difficulty is the range in between, where the two waves have almost the same velocity and the background can keep them together; this range is nonempty exactly when $\varrho<1/3$.

\emph{Two estimates on a rough metric.} In that range we cut the wave into pieces with frequencies in boxes of size $\mathsf{B}=K^{3/5}$. On a box the operator is, exactly, $2K$ times a first-order operator $T_p$, which transports along the rays of the metric, plus a term of size $\mathsf{B}^2$. The first estimate (along the direction of motion) uses the group generated by the difference of the operators $T_p$ in the two variables to measure the relative frequency along the rays, and a flux identity. It shows that the two waves are within distance $\mathsf{I}^{-1}$ of each other for at most the fraction $\mathsf{L}/\mathsf{I}$ of the time, $\mathsf{L}=K^{1/5}$. The second (across the direction of motion) is a flux identity in the direction of the relative frequency, localized to a slab by the first estimate. Its main error is the difference of the forces exerted by the metric on the two waves, which is small because the metric at frequency $M$, integrated along a wave, has size $M^{-2\varrho}$. At the two scales where the error terms meet the budget the estimate is exact, and away from them there is a gain which makes the sum over $N$ converge without a logarithm. This is Theorem~\ref{s8:thm:pair}.

\emph{Structure.} The decay $M^{-2\varrho}$ of the metric along a wave uses the structure of the gauge of \cite{ZZ26} a second time: the products of two comparable high frequencies of $\lambda$ in the equation of the metric are a null form by the Codazzi equations, and their imaginary part combines with the correction $W$ of the coordinates into a time derivative (Section~\ref{s7}).

\subsection{Ideas of the proof of Theorems~\ref{thm:B} and \ref{thm:C}}
\begin{figure}[t]
\centering
\begin{tikzpicture}[>={Stealth[length=2mm]},
  lev/.style={draw, rounded corners=2pt, align=center, font=\footnotesize, inner sep=3pt, minimum width=2.1cm, minimum height=1.0cm}]
  \node[lev] (Kn) {level $K_n$\\ sign $\pm$ in data};
  \node[lev, right=1.3cm of Kn] (Kn1) {level $K_{n-1}$\\ $\pm K^{-\theta}\to\pm1$};
  \node[font=\large, right=0.45cm of Kn1] (dots) {$\cdots$};
  \node[lev, right=0.45cm of dots] (K1) {level $K_1$\\ $\pm K^{-\theta}\to\pm1$};
  \node[lev, right=1.3cm of K1] (K0) {level $K_0$\\ a fixed test sees $\pm$};
  \draw[->, thick] (Kn) -- node[above, font=\scriptsize] {crossing} (Kn1);
  \draw[->, thick] (Kn1) -- (dots);
  \draw[->, thick] (dots) -- (K1);
  \draw[->, thick] (K1) -- node[above, font=\scriptsize] {crossing} (K0);
  \node[font=\footnotesize, align=center, below=3mm of dots, text width=11cm] (cap)
    {each crossing writes the sign of the outcome at one level into the next wave, with relative size $K^{-\theta}$; the guide of that level amplifies it back to order one};
  \begin{scope}[shift={(3.3,-3.5)}, x=1.9cm, y=0.9cm]
    \draw[->] (0,0) -- (2.25,0) node[right, font=\footnotesize] {$s$};
    \draw[->] (0,-1.15) -- (0,1.2) node[above, font=\footnotesize] {$|p_0|^2-|p_1|^2$};
    \draw[thick, BrickRed, domain=0:2, samples=40] plot (\x, {0.95*tanh(0.12*exp(1.9*\x))});
    \draw[thick, NavyBlue, domain=0:2, samples=40] plot (\x, {-0.95*tanh(0.12*exp(1.9*\x))});
    \node[font=\footnotesize, anchor=west] at (2.05,0.95) {$+$};
    \node[font=\footnotesize, anchor=west] at (2.05,-0.95) {$-$};
    \node[font=\footnotesize, anchor=east] at (0,0.12) {$\pm K^{-\theta}$};
    \node[font=\footnotesize, align=left, anchor=west] at (2.5,0.1) {two wells coupled at rate $\Gamma$:\\ the symmetric state is unstable,\\ $\Gamma\cdot\text{time}=\theta\log K$};
  \end{scope}
\end{tikzpicture}
\caption{The chain of levels in the proof of Theorem~\ref{thm:B}. The two sequences of data differ only by a sign at the top level $K_n$, and this difference tends to zero as $n\to\infty$. The sign is passed down the chain and is still seen at the fixed level $K_0$. Below: inside one guide, a small asymmetry between the two classes of wells grows to order one with the same sign (Section~\ref{s10:ss:dimer}).}
\label{s1:fig:routeB}
\end{figure}
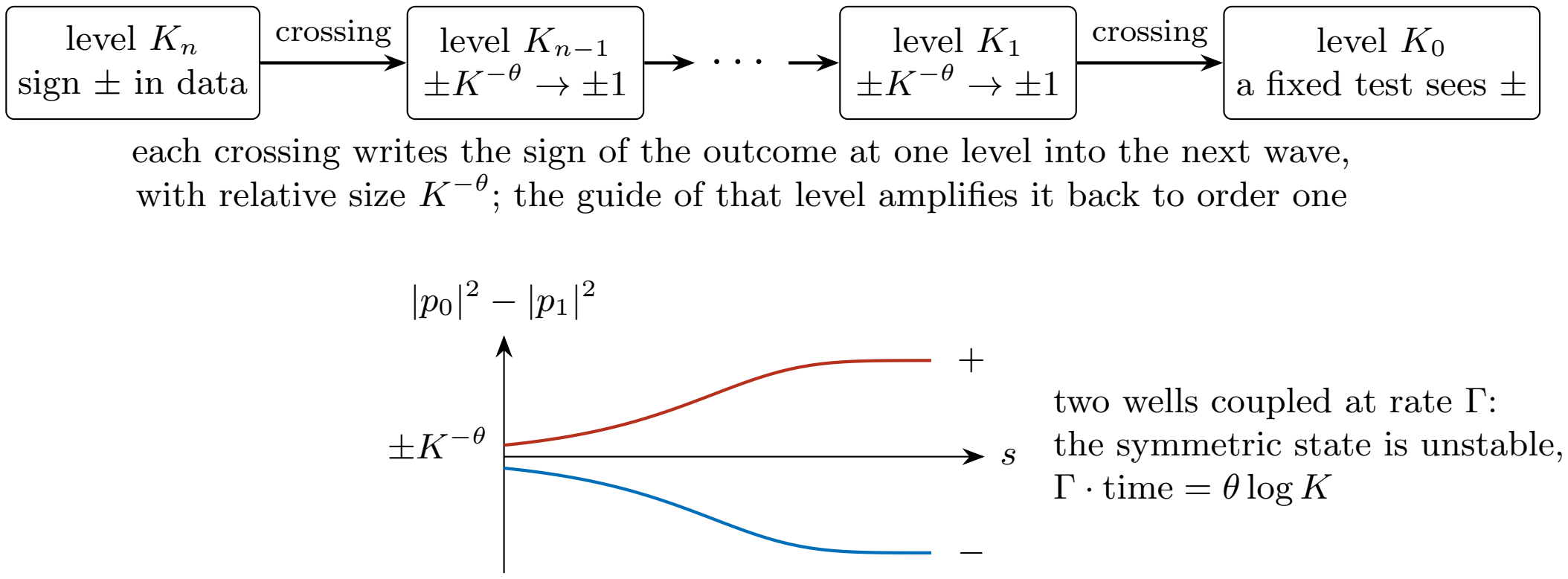
The proof of Theorem~\ref{thm:B} uses the same tool as the proof of Theorem~\ref{thm:A}, the midpoint mass, but in the opposite direction: below $\rc$ the concentration of Section~\ref{s1:count} can be realized, and we use it to build an instability. Figure~\ref{s1:fig:routeB} shows the resulting chain of levels; the paragraphs below explain what must be built, the tool that controls exact solutions, the instability at one level, and the passage from one level to the next.

\emph{What must be constructed.} By the a priori bound, all solutions near a datum have uniformly small high frequencies. Two limits from the same datum can therefore differ only at a fixed frequency, while the data of the two sequences differ by less and less. An instability at high frequency is not enough by itself: a difference at frequency $K$ may grow by a large factor and still tend to zero as $K\to\infty$. One needs an instability of exact solutions at each of infinitely many levels $K_0\ll K_1\ll\dots$, a mechanism by which the outcome at level $K_i$ decides the outcome at level $K_{i-1}$, and control of exact solutions through the whole chain with errors smaller than the final difference at the fixed level $K_0$.

\emph{The tool.} The estimate for the midpoint mass shows that an exact solution $u$ stays close to an approximate solution $V$ with a loss $\exp(C\int\|D^2V\|^2_{L^\infty}dt)$. Suppose that $\int\|D^2V\|^2_{L^\infty}dt$ is at most a fixed multiple of $\log K$. Then the loss is a fixed power of $K$. We beat it by constructing $V$ whose residual is $K^{-n_*}$ for a large fixed $n_*$. This dictates the design. The instability must amplify by a power of $K$, not more, and the coupling between levels must not be weaker than a power of $K$.

\emph{Guides and lenses made from the surface.} A height of the form $e^{\I\mu X_1}\mathrm{b}(X)$, rotating in the normal plane along the track, produces a metric which is conformal to leading order and acts on a wave moving along $X_1$ as the potential $-K^2\mu^2\mathrm{b}^2$. With $\mu=K_\perp$ this gives a row of wells (a guide). With $\mu^{-1}=R$ large it gives lenses, which act as harmonic oscillators across the track, and plates, which shift phases. The wave is described in normal coordinates over this background. Its profile solves a cubic Schr\"odinger equation with these potentials, up to terms which are small by a power of $K$ and are removed by iteration.

\emph{An instability of polynomial strength.} The wells come in two classes, and the plates couple the two classes at a rate $\Gamma$. The amplitudes $p_0,p_1$ of the wave in the two classes then obey
\[
  \pa_sp_j=\I c|p_j|^2p_j-\tfrac{\I\Gamma}{2}(p_j-p_{1-j}),\qquad j=0,1 .
\]
The symmetric state with $|p_j|^2=\Gamma/c$ is unstable with rates $\pm\Gamma$, and explicit solutions leave it to either side. Over a time with $\Gamma\cdot\text{time}=\theta\log K$, an asymmetry of relative size $\pm K^{-\theta}$ at the entrance becomes an asymmetry of order one with the same sign at the exit, while $\int\|D^2V\|_{L^\infty}^2\le(4\sqrt2\,\theta+1)\log K$.

\emph{From one level to the next.} After the wave of level $K_i$ leaves its guide, the difference between its two possible outcomes focuses by diffraction into a wave packet whose sign is the sign of the outcome. This packet meets the wave of level $K_{i-1}$ before the latter enters its guide, together with two auxiliary packets, in a configuration where the four frequencies form a rectangle. The cubic term of the flow is then resonant, and it writes the sign into the wave of level $K_{i-1}$ with relative size $K^{-\theta}$, $\theta\approx1.37$. Since this is a power, a polynomial separation $K_{i}\ge K_{i-1}^{\gamma}$, $\gamma>1$, of the levels suffices.

\emph{The chain.} Starting from two data that differ by a sign at the top level $K_n$, the exact solutions are compared level by level with the approximate ones, with errors $K_i^{-20}$ at level $i$, against a difference of size $K_0^{-4}$ seen by a fixed test function at the bottom level. As $n\to\infty$ the two sequences of data converge to the same datum, and the difference at level $K_0$ persists.

\subsection{Remarks}
\emph{On the a priori bound.} We use from \cite{ZZ26} the gauge, the structure of the equations, the existence of smooth solutions and the bounds for $(\pa_x h,\lambda,A)$ in $L^\infty_tH^{\varrho}$ and $(\pa_x h,A)$ in $L^2_tH^{1+\varrho}$, in the form of Theorem~\ref{s2:thm:apriori}. The bilinear estimates (BA4)--(BA6) of \cite{ZZ26} are not used. In their place we prove, by the same balance-law method, the estimates that normal variations and pairs of waves require. Appendix~\ref{sA} states the a priori bound in the form we use, with several corrections to its proof.

\emph{Open questions.} Four questions remain open: uniqueness among solutions in the sense of distributions for $\varrho\ge\rc$; a description of the set of data with more than one limit; the case of large data; and whether a different notion of solution, or a selection principle, restores well-posedness below $\rc$.

\subsection{Organization}
Section~\ref{s2} recalls the gauge-fixed system and the a priori bound. Section~\ref{s3} fixes notation and proves two elementary lemmas. Section~\ref{s4} contains the two geometric identities, the facts about limits of smooth solutions, and the reduction of Theorem~\ref{thm:A} to the $L^2$ bound for normal variations. Sections~\ref{s5}--\ref{s7} set up the bootstrap and prove the nonlinear estimates, organized by types of terms. Section~\ref{s8} is the estimate for pairs of waves, and Section~\ref{s9} completes the proof of Theorem~\ref{thm:A}. Section~\ref{s10} constructs the guided wave at one level, and Section~\ref{s11} the chain of levels, proving Theorems~\ref{thm:B} and \ref{thm:C}. Appendix~\ref{sA} states the form of the bound of \cite{ZZ26} that we use, which is also the form assumed in the formal proof.
\section{The gauge-fixed system, the data and the a priori bound}\label{s2}

This section recalls from \cite{ZZ26} what is used later: the gauge, the equations, the class of data and the a priori bound. Nothing in it is new, except the precise form in which the main theorem of \cite{ZZ26} is quoted (Theorem~\ref{s2:thm:apriori} and Remark~\ref{s2:rem:form}).

\subsection{The flow in the modified heat gauge}
Let $F:[0,T]\times\mathbb{R}^2\to\mathbb{R}^4$ be a family of immersions solving \eqref{SMCF}, with induced metric $g_{\alpha\beta}=\pa_\alpha F\cdot\pa_\beta F$. Let $(\nu_1,\nu_2)$ be an oriented orthonormal frame of the normal bundle, and set $m=\nu_1+\I\nu_2$. The complex second fundamental form, the connection of the normal bundle and its temporal component are
\[
  \lambda_{\alpha\beta}=\pa^2_{\alpha\beta}F\cdot m,\qquad A_\alpha=\pa_\alpha\nu_1\cdot\nu_2,\qquad B=\pa_t\nu_1\cdot\nu_2 ,
\]
and $\psi=g^{\alpha\beta}\lambda_{\alpha\beta}$ is the complex mean curvature. Writing the flow as $\pa_tF=J\mathbf{H}+V^\gamma\pa_\gamma F$, the tangential field $V$ expresses the choice of coordinates and $B$ the choice of frame. In \cite{ZZ26} both are fixed as follows. At $t=0$ the coordinates are harmonic and the frame is in the Coulomb gauge,
\begin{equation}\label{s2:initialgauge}
  g^{\alpha\beta}\Gamma^\gamma_{\alpha\beta}=0,\qquad\nabla^\alpha A_\alpha=0\qquad\text{at }t=0 .
\end{equation}
For $t>0$,
\begin{equation}\label{s2:gauge}
  V^\gamma=g^{\alpha\beta}\Gamma^\gamma_{\alpha\beta}+W^\gamma,\qquad B=\nabla^\alpha A_\alpha+\mathcal{F},
\end{equation}
the \emph{modified heat coordinates} and the \emph{modified heat gauge}. Here $\mathcal{F}$ is the explicit quadratic expression
\[
  \mathcal{F}=\delta^{\alpha\alpha'}\mathscr{R}_{\alpha'}\big(\mathscr{R}_\gamma\Re(\lambda^\gamma_\alpha\bar\psi)+\mathscr{R}_\sigma\Im(\lambda^\gamma_\alpha\bar\lambda^\sigma_\gamma)\big)+\tfrac12|\psi|^2 ,
\]
The covector $W_i$ (raised with $g^{ij}$) is a quadratic expression in the high frequencies of $\lambda$ with low-frequency output, of the form $(\bar\lambda_{\mathrm{hi}}\cdot|D|^{-1}\lambda_{\mathrm{hi}})_{\mathrm{low}}$. We use the variant of \cite[Lemma 6.3]{ZZ26} with the frequency window fixed in Section~\ref{s3}: both frequencies are at least $2^4$ and comparable within a factor $2^4$, and the output is projected to frequencies at least $2^4$. The results of \cite{ZZ26} are used for this variant. Its structure is recalled in Section~\ref{s7}. With these choices the unknowns $(h,\lambda,A)$, where $h=g-I_2$, solve a quasilinear Schr\"odinger equation coupled to two parabolic equations \cite[Section 2.3]{ZZ26}:
\begin{align}
  (\I\pa_t+\nabla^\sigma\nabla_\sigma)\lambda_{\alpha\beta}={}&\I(V-2A)^\sigma\nabla_\sigma\lambda_{\alpha\beta}-\I\nabla^\sigma A_\sigma\,\lambda_{\alpha\beta}\notag\\ &\quad+\I\lambda^\gamma_\alpha\nabla_\beta V_\gamma+\I\lambda^\gamma_\beta\nabla_\alpha V_\gamma\notag\\
  &+(B+A^\sigma A_\sigma-V^\sigma A_\sigma)\lambda_{\alpha\beta}+\psi\Re(\lambda_{\alpha\delta}\bar\lambda^\delta_\beta)\label{s2:eqlam}\\
  &-\Re(\lambda_{\sigma\delta}\bar\lambda_{\alpha\beta}-\lambda_{\sigma\beta}\bar\lambda_{\alpha\delta})\lambda^{\sigma\delta}-\lambda_{\alpha\mu}\bar\lambda^\mu_\sigma\lambda^\sigma_\beta ,\notag
\end{align}
\begin{align}
  \pa_tg_{\mu\nu}-g^{\alpha\beta}\pa^2_{\alpha\beta}g_{\mu\nu}={}&\nabla_\mu W_\nu+\nabla_\nu W_\mu+2\Re(\lambda_{\mu\nu}\bar\psi-\lambda_{\mu\sigma}\bar\lambda^\sigma_\nu)+2\Im(\psi\bar\lambda_{\mu\nu})\notag\\
  &+\pa_\mu g^{\alpha\beta}\Gamma_{\alpha\beta,\nu}+\pa_\nu g^{\alpha\beta}\Gamma_{\alpha\beta,\mu}-2g^{\alpha\beta}\Gamma_{\nu\beta,\sigma}\Gamma^\sigma_{\alpha\mu},\label{s2:eqg}
\end{align}
\begin{align}
  \pa_tA_\alpha-g^{\sigma\sigma'}\pa^2_{\sigma\sigma'}A_\alpha={}&\pa_\alpha g^{\sigma\sigma'}\pa_{\sigma'}A_\sigma-\pa_{\sigma'}g^{\sigma\sigma'}\Im(\lambda^\gamma_\alpha\bar\lambda_{\sigma\gamma})-\pa_\alpha(\Gamma^\sigma A_\sigma)-\Im(\lambda^\gamma_\alpha\bar\lambda_{\gamma\sigma})V^\sigma\notag\\
  &+\pa_\alpha\mathcal{F}+\pa_{\sigma'}\Im(\lambda^\gamma_\alpha\bar\lambda^{\sigma'}_\gamma)+\nabla_\gamma\Re(\lambda^\gamma_\alpha\bar\psi)-\tfrac12\pa_\alpha|\psi|^2 ,\label{s2:eqA}
\end{align}
together with the constraints of Gauss, Codazzi and Ricci,
\begin{equation}\label{s2:constraints}
  R_{\sigma\gamma\alpha\beta}=\Re(\lambda_{\gamma\beta}\bar\lambda_{\sigma\alpha}-\lambda_{\gamma\alpha}\bar\lambda_{\sigma\beta}),\qquad\nabla^A_\alpha\lambda_{\beta\gamma}=\nabla^A_\beta\lambda_{\alpha\gamma},\qquad\pa_\alpha A_\beta-\pa_\beta A_\alpha=\Im(\lambda^\gamma_\alpha\bar\lambda_{\beta\gamma}),
\end{equation}
where $\nabla^A=\nabla+\I A$. We write $U^\alpha:=2g^{\alpha\beta}A_\beta-V^\alpha$ for the first-order coefficient of \eqref{s2:eqlam} and $\mathscr{A}:=(\pa_xh,A,W)$.

The roles of $W$ and $\mathcal{F}$ were explained in \cite{ZZ26}. The correction $W$ cancels the part of $2\Im(\psi\bar\lambda_{\mu\nu})$ in \eqref{s2:eqg} that comes from two high frequencies of $\lambda$; this part would not be controlled otherwise. The term $\pa_\alpha\mathcal{F}$ cancels the curl-free part of the quadratic terms of \eqref{s2:eqA}. Both cancellations are used again in Section~\ref{s7}, in a slightly stronger form.

\subsection{Data}
\begin{definition}\label{s2:def:data}
Let $0<\delta\le\varrho<1/2$. An \emph{admissible datum} is a triple $\mathbf{d}=(h_0,\lambda_0,A_0)$ obtained from an immersion $F_0:\mathbb{R}^2\to\mathbb{R}^4$ and an oriented orthonormal normal frame. We require that \eqref{s2:initialgauge} holds and that $h_0\to0$ at infinity. Such a triple satisfies \eqref{s2:constraints}. Its size is measured in
\[
  Y:=\big(\dot H^{1-\delta}\cap\dot H^{1+\varrho}\big)\times H^{\varrho}\times H^{\varrho} .
\]
At the regularity of $Y$ the spatial structure equations \eqref{s4:struct} and \eqref{s2:initialgauge} are understood weakly. Thus $F_0$ is a $C^1$ immersion with $DF_0,m_0\in W^{1,2}_{\mathrm{loc}}$ and the specified coefficients in these equations. The equations then give $D^2F_0,Dm_0\in L^2$ and, by \eqref{s4:M1}, $D^2F_0,Dm_0\in H^\varrho$ for small data, so the frame has a continuous representative.
It is \emph{smooth} if in addition $(\pa_xh_0,\lambda_0,A_0)\in H^{n}$ for every $n$.
\end{definition}
Such data arise from surfaces close to a plane. Suppose that $\|g-I_2\|_{\dot H^{1-\delta}\cap\dot H^{1+\delta}}+\|\mathbf{H}\|_{H^\delta}$ is small and that the tangent planes have small oscillation. Then by \cite[Section 4]{ZZ26} the immersion can be put in this form at $\varrho=\delta$ by a change of coordinates and a rotation of the frame (see also Appendix~\ref{sA} and Lemma~\ref{s4:lem:heights}). In our statements the smallness of $\mathbf{d}$ in $Y$ is the hypothesis.

\subsection{The a priori bound}
For a datum $\mathbf{d}$ and $\sigma\ge0$ let
\[
  c_k(\sigma):=\sup_j2^{-\delta'|k-j|}\,2^{(\delta+\sigma)j}\,\|P_j(\pa_xh_0,\lambda_0,A_0)\|_{L^2},
\]
with a fixed small $\delta'>0$. This is the frequency envelope of \cite{ZZ26}, and $\|c_k(\sigma)\|_{\ell^2_k}\approx\|(\pa_xh_0,\lambda_0,A_0)\|_{H^{\delta+\sigma}}$.

\begin{theorem}[\cite{ZZ26}]\label{s2:thm:apriori}
Let $\delta>0$ be small and $\bar\sigma\ge0$. There is $\varepsilon_0=\varepsilon_0(\delta,\bar\sigma)>0$ such that for every smooth admissible datum with
\[
  \|h_0\|_{\dot H^{1-\delta}\cap\dot H^{1+\delta}}+\|(\lambda_0,A_0)\|_{H^\delta}\le\varepsilon\le\varepsilon_0
\]
the system \eqref{s2:gauge}--\eqref{s2:eqA} has a unique smooth geometric solution on $[0,1]$, and for all $0\le\sigma\le\bar\sigma$ and all $k$
\begin{align}
  &\|h\|_{L^\infty_t(\dot H^{1-\delta}\cap\dot H^{1+\delta})}\lesssim\varepsilon,\label{s2:BA1}\\
  &\|P_k(\pa_xh,A,\lambda)\|_{L^\infty_tL^2_x}+2^k\|P_k(\pa_xh,A)\|_{L^2_{t,x}}\lesssim2^{-(\delta+\sigma)k}c_k(\sigma).\label{s2:BA2}
\end{align}
The solution is the expression in the gauge \eqref{s2:gauge} of a smooth solution of \eqref{SMCF}. It is determined by the initial immersion and frame, and $(\pa_xh,\lambda,A)\in C([0,1];H^n)$ for every $n$.
Here uniqueness refers to solutions realized by an immersion and frame with the stated gauge and regularity, whose metric is bounded above and below on $[0,1]\times\mathbb{R}^2$, as in the uniqueness class of \cite[Theorem 1.3]{HuT25}. Such a bound, together with $(\pa_xh,\lambda,A)\in C([0,1];H^n)$, gives the other conditions of that class. Indeed $\pa^2F$ is bounded through $\Gamma$ and $\lambda$, and the Ricci curvature through the Gauss equation. The volume of unit balls is bounded below by the lower bound of $g$. By \eqref{s2:BA1} and the embedding $\dot H^{1-\delta}\cap\dot H^{1+\delta}\subset L^\infty$ the solution of the theorem belongs to this class.
\end{theorem}

The bound \eqref{s2:BA1} also makes the solution a continuous curve in the space of data.

\begin{lemma}\label{s2:lem:curve}
The solution of Theorem~\ref{s2:thm:apriori} satisfies $h\in C([0,1];\dot H^{1-\delta}\cap\dot H^{1+\varrho})$ for $\varrho=\delta+\sigma\le\delta+\bar\sigma$; hence $t\mapsto(h,\lambda,A)(t)$ is continuous with values in $Y$.
\end{lemma}
\begin{proof}
The high frequencies are controlled by $\pa_xh\in C([0,1];H^n)$. For the low frequencies it suffices to show that $h(t)-h(s)\to0$ in $L^2$ as $t\to s$. Write $g=(\pa F)^\top\pa F$, so that $h(t)-h(s)=(\pa F(t)-\pa F(s))^\top\pa F(t)+\pa F(s)^\top(\pa F(t)-\pa F(s))$. By \eqref{s2:BA1}, $|\pa F|^2=\operatorname{tr}g$ is bounded on $[0,1]\times\mathbb{R}^2$. It therefore suffices to show that the increments of $\pa F$ tend to zero in $L^2$.

We first bound $\pa_tF$ and $\pa^2F$ in $L^2$, uniformly in time. The bound for $\pa^2F$ follows from \eqref{s4:struct}, the bound \eqref{s2:BA} below and the metric bound. For $\pa_tF$ we use \eqref{s4:flow}, which gives $\pa_tF=\Re(\I\psi\bar m)+V^\gamma F_\gamma$; here $V$ is bounded in $L^\infty_tL^2_x$ by \eqref{s4:unif2}. Now let $u=F(t)-F(s)$. Then $\|u\|_{L^2}\le|t-s|\sup\|\pa_tF\|_{L^2}$, and interpolation gives
\[
  \|\pa F(t)-\pa F(s)\|_{L^2}^2=\|\pa u\|_{L^2}^2\le\|u\|_{L^2}\|\pa^2u\|_{L^2}\lesssim|t-s| .
\]
Hence $\|\pa F(t)-\pa F(s)\|_{L^2}\lesssim|t-s|^{1/2}$.
\end{proof}

In particular, for $\varrho=\delta+\sigma<1/2$ and data small in $Y$,
\begin{equation}\label{s2:BA}
  \|h\|_{L^\infty_t(\dot H^{1-\delta}\cap\dot H^{1+\varrho})}+\|(\pa_xh,A,\lambda)\|_{L^\infty_tH^{\varrho}}+\|(\pa_xh,A)\|_{L^2_tH^{1+\varrho}}\lesssim\varepsilon .
\end{equation}
The bounds \eqref{s2:BA1}, \eqref{s2:BA2} are the first three bootstrap assumptions (BA1)--(BA3) of \cite{ZZ26}. These, the existence of the smooth solution and the algebraic structure of the equations are all that we use from \cite{ZZ26}. Its bilinear estimates (BA4)--(BA6) are not used. Instead, in Sections~\ref{s6} and \ref{s7} we prove the bilinear estimates that we need, for $\lambda$ and for normal variations at the same time, in a form that does not involve the norm $\mathscr{N}$ of \cite{ZZ26}.

\begin{remark}\label{s2:rem:form}
Theorem~\ref{s2:thm:apriori} is the geometric gauge version with admissible data measured directly in $Y$. Compared with \cite[Theorem 1.1]{ZZ26}, the smallness threshold is allowed to depend on the highest regularity $\bar\sigma$. This is what the proof in \cite{ZZ26} gives, since the constants of the estimates at the level $\sigma$ grow with $\sigma$. We use the theorem only for bounded ranges of $\sigma$. The proof in \cite{ZZ26} also needs several corrections, none of which affects the statement above; they are described in Appendix~\ref{sA}. The existence part relies on the theory of smooth solutions of \cite{HuT24,HuT25}.
\end{remark}

\subsection{Limits of smooth solutions}
\begin{definition}\label{s2:def:limits}
Let $\mathbf{d}$ be a small admissible datum. We denote by $\mathcal{L}(\mathbf{d})\subset C([0,1];Y)$ the set of all limits in $C([0,1];Y)$ of solutions given by Theorem~\ref{s2:thm:apriori} whose smooth admissible data converge to $\mathbf{d}$ in $Y$. We say that the flow is \emph{well-posed at regularity $\varrho$} if for all sufficiently small admissible $\mathbf{d}$: (A1) $\mathcal{L}(\mathbf{d})\ne\emptyset$; (A2) $\mathcal{L}(\mathbf{d})$ consists of one element; (A3) this element depends continuously on $\mathbf{d}$, as a map from the small admissible data with the topology of $Y$ to $C([0,1];Y)$.
\end{definition}
For smooth $\mathbf{d}$ the set $\mathcal{L}(\mathbf{d})$ will turn out to consist of the smooth solution (Proposition~\ref{s4:prop:found}). Hence (A2), (A3) say that the solution map of smooth data extends continuously to all small admissible data. This is the usual notion of well-posedness for a quasilinear equation at low regularity. It does not address the uniqueness of solutions in the sense of distributions.
\section{Notations and preliminaries}\label{s3}

We keep the notation of \cite{ZZ26} and add as little as possible.

\subsection{Notations}
\begin{enumerate}
\item Greek indices range over $\{1,2\}$. We write $a\lesssim b$ if $a\le Cb$ with a constant that may depend on $\delta$, $\varrho$ and on fixed cutoff functions, but not on the solution, the frequency or the time interval.
\item $\delta>0$ is the small parameter of \cite{ZZ26}, $\sigma\ge0$, and
\[
  \varrho:=\delta+\sigma<\tfrac12,\qquad\rc:=\frac{\sqrt{89}-7}{10},\qquad t_c:=2\rc .
\]
$\varrho$ is the regularity of $\lambda$. The size of the data is $\varepsilon$. The number $t_c=2\rc$ is a decay rate. The pair estimate of Section~\ref{s8} needs the metric at frequency $M$, integrated along a wave, to decay like $M^{-t_c}$. Section~\ref{s7} proves the decay $M^{-2\varrho}$, which is enough exactly when $\varrho\ge\rc$.
\item Expressions involving $h$, $A$, $\lambda$ are contracted with $g$ when needed. We write $u^y(t,x):=u(t,x-y)$ for the translate of a function, $\langle a\rangle=(1+|a|^2)^{1/2}$, $\hat x_\gamma$ denotes the coordinate other than $x_\gamma$, $D=-\I\pa_x$, and $\mathscr{R}_\alpha$, $\mathbb{P}_{\mathrm{df}}$, $\mathbb{P}_{\mathrm{cf}}$ are the Riesz transforms and the projections to divergence-free and curl-free fields.
\item Norms in time are over $[0,T]$ with $0<T\le1$, for instance $L^2_{t,x}=L^2([0,T]\times\mathbb{R}^2)$; all estimates are uniform in $T$.
\item \emph{Dyadic numbers.} Capital letters denote the dyadic numbers of the corresponding indices:
\[
  K=2^k,\qquad J=2^j,\qquad M=2^m,\qquad N=2^n .
\]
We write $\lambda_k=P_k\lambda$ as in \cite{ZZ26}, and use $K$ in exponents and sizes, for instance $K^{3/5}$.
\item $\mathscr{A}=(\pa_xh,A,W)$; $U^\alpha=2g^{\alpha\beta}A_\beta-V^\alpha$; $\psi=g^{\alpha\beta}\lambda_{\alpha\beta}$.
\end{enumerate}

\subsection{Frequency decomposition}
Let $P_k$, $k\ge1$, be the inhomogeneous Littlewood--Paley projections to frequencies $|\xi|\sim K$, $P_0$ the projection to $|\xi|\lesssim1$, and $P_{\le k}$, $P_{>k}$ the usual sums. The homogeneous projections are $\dot P_k$, $k\in\mathbb{Z}$. As in \cite{ZZ26}, $P_{k,\gamma}$ denotes a smooth projection to the part of the annulus where $|\xi_\gamma|\gtrsim K$ and $\xi_\gamma$ has a fixed sign; finitely many of them cover the annulus. We write $Q_k$ for any of $P_k$, $P_{k,\gamma}$. A function with Fourier support in the range of $P_{k,\gamma}$ is said to be \emph{in a cone}. For such a function we write $x=(z,y)$ with $z=x_\gamma$ the coordinate along the cone and $y=\hat x_\gamma$ across it.

For products we use the paraproduct decomposition and the notation $\Pi_k(f,g)=P_k\sum_{|k_1-k_2|\le4,\ k_1\ge k-4}f_{k_1}g_{k_2}$ for the part of a product at frequency $K$ that comes from two comparable higher frequencies.

\subsection{Multilinear expressions}
As in \cite[Section 3.3]{ZZ26}, $L(u_1,\dots,u_m)$ denotes any expression
\[
  L(u_1,\dots,u_m)(x)=\int\mathcal{K}(y_1,\dots,y_m)\,u_1^{y_1}(x)\cdots u_m^{y_m}(x)\,dy_1\cdots dy_m
\]
with a kernel of bounded mass, which may change from line to line. We write $L^{(k)}$ for such an expression whose kernel is Schwartz at scale $K^{-1}$. We also allow kernels that are measures, provided that after rescaling by $K$ each of their moments $\int|y|^n\,|d\mathcal{K}|$ is bounded uniformly in $K$. A bound for $\sup_{y_j}\|u_1u_2^{y_2}\cdots u_m^{y_m}\|$ in a translation invariant norm gives the same bound for $\|L(u_1,\dots,u_m)\|$. This notation absorbs derivatives of frequency-localized factors: $L(\pa_xP_ku_1,\dots)=K\,L(P_ku_1,\dots)$. For $Q_k\in\{P_k,P_{k,\gamma}\}$
\begin{equation}\label{s3:commutator}
  [Q_k,f]g=K^{-1}L^{(k)}(\pa_xf,g).
\end{equation}
Indeed if $H_k$ is the kernel of $Q_k$, the commutator is
\[
 -\int_0^1\int H_k(y)y\cdot\nabla f(x-sy)g(x-y)\,dy\,ds.
\]
For inputs supported in a ball of radius $O(K)$ in frequency, inserting smooth cutoffs in both slots gives a Schwartz kernel.

\subsection{Coefficients along a wave}
Most of our estimates bound a coefficient (a function of $h$, $A$, $W$ or a product of two pieces of $\lambda$) integrated against the density of a wave. The basic quantity is the following.

\begin{definition}\label{s3:def:bracket}
For functions $a$, $f$ on $[0,T]\times\mathbb{R}^2$ the \emph{bracket of $a$ along $f$} is
\[
  [a]_f:=\sup_{y\in\mathbb{R}^2}\int_0^T\!\!\int_{\mathbb{R}^2}|a(t,x-y)|\,|f(t,x)|^2\,dxdt=\sup_y\big\|a^y|f|^2\big\|_{L^1_{t,x}} .
\]
\end{definition}

The supremum over translations makes the bracket compatible with the $L$-notation: if $\mathcal{K}\in L^1(\mathbb{R}^2)$, then
\begin{equation}\label{s3:bracketconv}
  [\mathcal{K}*a]_f\le\|\mathcal{K}\|_{L^1}[a]_f,\qquad\int_0^T\!\!\int|a|\,|L(f,f)|\,dxdt\lesssim[a]_f .
\end{equation}
The second bound follows from $|f^{y_1}\bar f^{y_2}|\le\tfrac12(|f^{y_1}|^2+|f^{y_2}|^2)$. We fix the kernels
\[
  \mathcal{K}_M(x):=M^2(1+M|x|)^{-5},\qquad\omega(x):=(1+|x|^2)^{-2} .
\]

\begin{lemma}[Two-point bound]\label{s3:lem:endpoint}
Let $a$ be a bounded function with Fourier support in $\{|\xi|\sim M\}$, taken in its continuous version. Then for all $x,y\in\mathbb{R}^2$
\begin{equation}\label{s3:endpoint}
  |a(x)-a(y)|\lesssim|x-y|\Big(\big(\mathcal{K}_M*|\pa_xa|\big)(x)+\big(\mathcal{K}_M*|\pa_xa|\big)(y)\Big).
\end{equation}
\end{lemma}
\begin{proof}
Write $\pa_xa=\Theta_M*\pa_xa$ with $\Theta_M=M^2\Theta(M\cdot)$ and $\Theta$ a Schwartz function whose Fourier transform equals one on the annulus. If $M|x-y|\le1$, then for every point $\zeta$ of the segment $[x,y]$ we have $|\Theta_M(\zeta-z)|\lesssim\mathcal{K}_M(x-z)$, hence $|\pa_xa(\zeta)|\lesssim(\mathcal{K}_M*|\pa_xa|)(x)$, and \eqref{s3:endpoint} follows from the mean value theorem. If $M|x-y|>1$, write $a=\sum_\beta\Theta^\beta_M*\pa_\beta a$, where $\Theta^\beta_M$ is the kernel of $\pa_\beta\Delta^{-1}$ on the annulus, so that $|\Theta^\beta_M|\lesssim M^{-1}\mathcal{K}_M$; then $|a(x)|\lesssim M^{-1}(\mathcal{K}_M*|\pa_xa|)(x)\le|x-y|(\mathcal{K}_M*|\pa_xa|)(x)$, and the same at $y$.
\end{proof}

The point of \eqref{s3:endpoint} is that the difference of a coefficient at two points is bounded by a sum of two terms, each depending on one point only. In a double integral over two waves each term can then be integrated against the density of one wave, and becomes a bracket.

\begin{lemma}[Trace of a pair]\label{s3:lem:trace}
Let $\Phi\in L^2(\mathbb{R}^2\times\mathbb{R}^2)$ have, at almost every fixed $c=(x+y)/2$, Fourier support in $\{|\xi_r|\le2N\}$ in the relative variable $r=x-y$. Then $r\mapsto\Phi(c+r/2,c-r/2)$ is continuous for almost every $c$, and its value at $r=0$ satisfies
\begin{equation}\label{s3:trace}
  \int|\Phi(x,x)|^2dx\lesssim N^2\iint\omega\big(N(x-y)\big)^2|\Phi(x,y)|^2dxdy .
\end{equation}
\end{lemma}
\begin{proof}
Let $\Theta$ be a Schwartz function whose Fourier transform equals one on $\{|\xi|\le2\}$. At almost every $c$ the function $\phi(r)=\Phi(c+r/2,c-r/2)$ is in $L^2$ and has frequencies at most $2N$, so $\phi=N^2\Theta(N\cdot)*\phi$; the right side is continuous, and at $r=0$ it is $\int N^2\Theta(-Nr)\phi(r)\,dr$. Since $|\Theta|\lesssim\omega^{3}$, the Cauchy--Schwarz inequality gives
\[
  |\phi(0)|^2\le\int N^4|\Theta(Nr)|^2\omega(Nr)^{-2}dr\cdot\int\omega(Nr)^2|\phi(r)|^2dr\lesssim N^2\int\omega(Nr)^2|\phi(r)|^2dr ,
\]
because $\int|\Theta|^2\omega^{-2}\lesssim\int\omega^4<\infty$. We integrate in $c$.
\end{proof}

The diagonal value of a pair is thus controlled by the mass of the pair at distance $N^{-1}$ from the diagonal, where $N$ is the relative frequency. For a product $\Phi(x,y)=u(x)v(y)$ this replaces the estimate of $\|uv\|_{L^2}$ by the question of how much of the time, and with how much mass, the two waves are within distance $N^{-1}$ of one another.

\subsection{Frequency envelopes}
The sequence $c_k(\sigma)$ of Section~\ref{s2} is an envelope in the sense of \cite{ZZ26}: $c_k\le2^{\delta'|k-j|}c_j$. For the linear problem of normal variations we shall use the analogous sequence built from the data of the variation, see Section~\ref{s5}.
\section{Geometric identities, limits of smooth solutions, and the reduction}\label{s4}

This section collects everything in the paper that concerns the comparison of two solutions. It has three parts. The first part (Sections~\ref{s4:ss:mass}--\ref{s4:ss:stab}) consists of two identities for the mass of a normal displacement. The infinitesimal identity concerns a normal variation of a solution, and the finite one concerns two graphs. Neither contains a derivative of the displacement or of the second fundamental form on its right-hand side. The second part (Section~\ref{s4:ss:limits}) collects the facts about limits of smooth solutions. They exist, they are surfaces moving by \eqref{SMCF}, and two limits which are the same surfaces have the same components in the gauge. The third part (Section~\ref{s4:ss:reduction}) combines the two and reduces Theorem~\ref{thm:A} to an $L^2$ bound for normal variations of smooth solutions. Finally, Section~\ref{s4:ss:heights} relates graphs over a plane to admissible data, for use in Section~\ref{s11}.

\emph{Local notation.} In this section $\vartheta$ is the parameter of a family of surfaces, $Z^\gamma$ the tangential part of a variation, $X=(X_1,X_2)$ are Euclidean coordinates on a plane over which a surface is a graph, $u,v$ are heights, $e=u-v$, $\bar u=(u+v)/2$, and $D$ denotes the real gradient with respect to $X$ or $x$ (so $D^2u$ is the Hessian). The slope $p=Du$ is a $2\times2$ matrix whose rows correspond to the two components of $u$. We write $\mathcal{M}$ for a mass, $\varpi$ for a weight, $\Phi$ for a normal chart with base surface $F_*$ and frame $\nu^*$, $\Xi=x+\eta$ for a change of coordinates and $\varphi$ for an angle of rotation of the frame. The exponents
\[
  p_\varrho:=\frac{2}{1-\varrho},\qquad q_\varrho:=\frac{2}{\varrho},\qquad\frac1{p_\varrho}+\frac1{q_\varrho}=\frac12,
\]
are those of the embeddings $H^{\varrho}(\mathbb{R}^2)\subset L^{p_\varrho}$ and $\dot H^{1-\varrho}(\mathbb{R}^2)\subset L^{q_\varrho}$. In Section~\ref{s4:ss:stab}, as in Sections~\ref{s10} and \ref{s11}, the letter $V$ denotes an approximate solution of the graph equation; the tangential velocity of Section~\ref{s2} does not occur there.

\subsection{The mass law of a normal variation}\label{s4:ss:mass}
We recall the frame formalism of \cite[Section 2]{ZZ26}. Let $F$ be an immersion with an oriented orthonormal normal frame $(\nu_1,\nu_2)$, $m=\nu_1+\I\nu_2$, and write $F_\alpha=\pa_\alpha F$, $\pa^A_\alpha=\pa_\alpha+\I A_\alpha$, $\pa^B_t=\pa_t+\I B$. Then
\begin{equation}\label{s4:struct}
  \pa_\alpha F_\beta=\Gamma^\sigma_{\alpha\beta}F_\sigma+\Re(\lambda_{\alpha\beta}\bar m),\qquad\pa^A_\alpha m=-\lambda_\alpha^{\sigma}F_\sigma ,
\end{equation}
the mean curvature vector is $\mathbf{H}=\Re(\psi\bar m)$, and $J\Re(f\bar m)=\Re(\I f\bar m)$ for a complex function $f$. The flow \eqref{SMCF} with tangential velocity $V$ is therefore
\begin{equation}\label{s4:flow}
  \pa_tF=\Re(\I\psi\bar m)+V^\gamma F_\gamma .
\end{equation}
We use three elementary facts. First, since $m\cdot m=0$ and $m\cdot\bar m=2$, we have $\Re(a\bar m)\cdot\Re(b\bar m)=\Re(a\bar b)$ for complex numbers $a,b$, Second, a normal vector $\mathbf{n}$ equals $\Re((m\cdot\mathbf{n})\bar m)$. Third, for a complex function $f$ and any derivative $\pa\in\{\pa_\alpha,\pa_t,\pa_\vartheta\}$,
\begin{equation}\label{s4:frame0}
  m\cdot\pa\,\Re(f\bar m)=\pa f+\I\,(\pa\nu_1\cdot\nu_2)\,f ,
\end{equation}
because $m\cdot\pa m=\tfrac12\pa(m\cdot m)=0$ and $m\cdot\pa\bar m=2\I\,\pa\nu_1\cdot\nu_2$. In particular $m\cdot\pa_\alpha\Re(f\bar m)=\pa^A_\alpha f$ and $m\cdot\pa_t\Re(f\bar m)=\pa^B_tf$. We write $\nabla^A_\alpha\nabla^A_\beta w=\pa^A_\alpha\pa^A_\beta w-\Gamma^\sigma_{\alpha\beta}\pa^A_\sigma w$ for the covariant Hessian of a section of the normal bundle, expressed in the frame.

\begin{definition}\label{s4:def:variation}
Let $(F,m)$ be a smooth solution of \eqref{s4:flow} on a time interval, in any coordinates and any frame. A \emph{normal variation} of this solution is a smooth complex function $w$, with $w$ and $\pa_tw$ in $C_tH^k_x$ for every $k$, which solves
\begin{equation}\label{s4:eqw}
  \I\pa^B_tw-\I V^\gamma\pa^A_\gamma w+\nabla^{A,\alpha}\nabla^A_\alpha w+\lambda^{\alpha\beta}\Re(\bar\lambda_{\alpha\beta}w)=0 .
\end{equation}
\end{definition}

Expanding the covariant derivatives, \eqref{s4:eqw} reads
\begin{align*}
  (\I\pa_t+\nabla^\sigma\nabla_\sigma)w={}&\I(V-2A)^\sigma\pa_\sigma w-\I\nabla^\sigma A_\sigma\,w\\
  &+(B+A^\sigma A_\sigma-V^\sigma A_\sigma)w-\lambda^{\alpha\beta}\Re(\bar\lambda_{\alpha\beta}w),
\end{align*}
which has the same linear part as the equation \eqref{s2:eqlam} of $\lambda$. Part (i) of the next lemma justifies the name: the normal part of the derivative of a family of solutions with respect to a parameter solves \eqref{s4:eqw}. The operator $w\mapsto\nabla^{A,\alpha}\nabla^A_\alpha w+\lambda^{\alpha\beta}\Re(\bar\lambda_{\alpha\beta}w)$ is the Jacobi operator of the surface, that is, the linearization of the mean curvature in normal directions. Thus \eqref{s4:eqw} says that the linearization of $J\mathbf{H}$ in normal directions is $J$ times the Jacobi operator.

\begin{lemma}[Linearization and mass law]\label{s4:lem:mass}
\emph{(i)} Let $F(\vartheta,t,x)$ be a smooth family of immersions with frames $m(\vartheta,t,x)$, defined for $|\vartheta|<\vartheta_0$ and $t$ in an open interval, and let
\[
  \mathbf{r}:=(\pa_tF)^{\perp}-J\mathbf{H}(F)
\]
be the residual of the flow. Let $t_1$ be a time at which $\mathbf{r}=0$ and $\pa_\vartheta\mathbf{r}=0$ for $\vartheta=0$ and all $x$. Then at $t=t_1$ the function
\[
  w:=m\cdot\pa_\vartheta F\big|_{\vartheta=0}
\]
satisfies \eqref{s4:eqw}, where $V$, $A$, $B$, $\lambda$ are those of $(F,m)|_{\vartheta=0}$. The tangential part of $\pa_\vartheta F$ and the dependence of the frame on $\vartheta$ do not enter.

\emph{(ii)} Let $(F,m)$ satisfy \eqref{s4:flow} at a time $t_1$, with $g$ bounded and uniformly positive and $\lambda$, $A$, $V$, $\pa V$ bounded, and let $w$ satisfy \eqref{s4:eqw} at $t_1$, with $w(t_1)\in H^2$ and $\pa_tw(t_1)\in L^2$. Assume that $g,w$ are differentiable at this instant in $L^\infty,L^2$ respectively. Then at $t=t_1$, with $d\mu=\sqrt{\det g}\,dx$,
\begin{equation}\label{s4:masslaw}
  \frac{d}{dt}\int|w|^2\,d\mu=\int\Im\big((\bar\lambda^{\alpha\beta}w)(\bar\lambda_{\alpha\beta}w)\big)\,d\mu,\qquad
  \Big|\frac{d}{dt}\int|w|^2\,d\mu\Big|\le\int|\lambda|_g^2\,|w|^2\,d\mu .
\end{equation}
\end{lemma}

Both parts are statements at one instant. In (i) the family has to solve the flow only at the time $t_1$, and only to first order in $\vartheta$. In (ii) the surface has to move with the velocity \eqref{s4:flow} only at the time $t_1$. This is the form in which the lemma is applied to surfaces that are not solutions (Lemma~\ref{s4:lem:inst}).

\begin{proof}
\emph{(i)} All quantities are evaluated at $\vartheta=0$ after differentiation, and we write $\pa_\vartheta F=\Re(w\bar m)+Z^\gamma F_\gamma$, $\kappa:=\pa_\vartheta\nu_1\cdot\nu_2-Z^\gamma A_\gamma$ at $\vartheta=0$.

\emph{Step 0: normalization.} Replace the family by
\[
  \tilde F(\vartheta,t,x):=F(\vartheta,t,x-\vartheta Z(t,x)),\qquad\tilde m(\vartheta,t,x):=e^{\I\vartheta\kappa(t,x)}\,m(\vartheta,t,x-\vartheta Z(t,x)) .
\]
At $\vartheta=0$ nothing has changed, so $V,A,B,\lambda$ are the same. We have $\pa_\vartheta\tilde F=\pa_\vartheta F-Z^\gamma F_\gamma=\Re(w\bar m)$ at $\vartheta=0$, hence $\tilde w=w$, and $\pa_\vartheta\tilde\nu_1\cdot\tilde\nu_2=\pa_\vartheta\nu_1\cdot\nu_2-Z^\gamma A_\gamma-\kappa=0$. A reparametrization changes neither the normal velocity nor the mean curvature at a point of the surface, so $\tilde{\mathbf{r}}(\vartheta,t,x)=\mathbf{r}(\vartheta,t,x-\vartheta Z)$, and the hypothesis on $\mathbf{r}$ is preserved. We may therefore assume that for all $t$
\begin{equation}\label{s4:normalized}
  \pa_\vartheta F=\Re(w\bar m),\qquad\pa_\vartheta\nu_1\cdot\nu_2=0\qquad\text{at }\vartheta=0 .
\end{equation}

\emph{Step 1: variation of the metric.} By \eqref{s4:normalized} and \eqref{s4:struct}, $\pa_\alpha\pa_\vartheta F\cdot F_\beta=-\Re(w\bar m)\cdot\pa_\alpha F_\beta=-\Re(\bar\lambda_{\alpha\beta}w)$, so that
\begin{equation}\label{s4:dg}
  \pa_\vartheta g_{\alpha\beta}=-2\Re(\bar\lambda_{\alpha\beta}w),\qquad\pa_\vartheta g^{\alpha\beta}=2\Re(\bar\lambda^{\alpha\beta}w).
\end{equation}

\emph{Step 2: variation of the frame.} The normal part of $\pa_\vartheta m$ is $-\I(\pa_\vartheta\nu_1\cdot\nu_2)m=0$. For the tangential part, $\pa_\vartheta m\cdot F_\sigma=-m\cdot\pa_\sigma\pa_\vartheta F=-\pa^A_\sigma w$ by \eqref{s4:frame0}. Hence
\begin{equation}\label{s4:dm}
  \pa_\vartheta m=-g^{\gamma\sigma}\,\pa^A_\sigma w\,F_\gamma .
\end{equation}

\emph{Step 3: variation of the second fundamental form.} We have $\pa_\vartheta\lambda_{\alpha\beta}=m\cdot\pa_\alpha\pa_\beta\pa_\vartheta F+\pa_\alpha\pa_\beta F\cdot\pa_\vartheta m$. By \eqref{s4:dm} and \eqref{s4:struct} the second term is $-\Gamma^\sigma_{\alpha\beta}\pa^A_\sigma w$. For the first term we decompose $\pa_\beta\Re(w\bar m)$ into its normal and tangential parts, using \eqref{s4:frame0} and $\pa_\beta\Re(w\bar m)\cdot F_\gamma=-\Re(\bar\lambda_{\beta\gamma}w)$:
\[
  \pa_\beta\Re(w\bar m)=\Re(\pa^A_\beta w\,\bar m)-\Re(\bar\lambda_{\beta\gamma}w)\,g^{\gamma\sigma}F_\sigma .
\]
Applying $m\cdot\pa_\alpha$, by \eqref{s4:frame0} and $m\cdot\pa_\alpha F_\sigma=\lambda_{\alpha\sigma}$, $m\cdot F_\sigma=0$, we get $\pa^A_\alpha\pa^A_\beta w-\lambda_\alpha^{\gamma}\Re(\bar\lambda_{\beta\gamma}w)$. Altogether
\begin{equation}\label{s4:dlam}
  \pa_\vartheta\lambda_{\alpha\beta}=\nabla^A_\alpha\nabla^A_\beta w-\lambda_\alpha^{\gamma}\,\Re(\bar\lambda_{\beta\gamma}w).
\end{equation}

\emph{Step 4: variation of the mean curvature.} From $\psi=g^{\alpha\beta}\lambda_{\alpha\beta}$, \eqref{s4:dg} and \eqref{s4:dlam},
\begin{equation}\label{s4:jacobi}
  \pa_\vartheta\psi=2\Re(\bar\lambda^{\alpha\beta}w)\lambda_{\alpha\beta}+\nabla^{A,\alpha}\nabla^A_\alpha w-\lambda^{\alpha\gamma}\Re(\bar\lambda_{\alpha\gamma}w)
  =\nabla^{A,\alpha}\nabla^A_\alpha w+\lambda^{\alpha\beta}\Re(\bar\lambda_{\alpha\beta}w).
\end{equation}

\emph{Step 5: the equation.} For every $\vartheta$ we have $\pa_tF=\Re(\I\psi\bar m)+V^\gamma F_\gamma+\mathbf{r}$ with $V^\gamma:=g^{\gamma\sigma}F_\sigma\cdot\pa_tF$. We apply $m\cdot$ to the identity $\pa_t\pa_\vartheta F=\pa_\vartheta\pa_tF$ at $\vartheta=0$, $t=t_1$. On the left, \eqref{s4:normalized} holds for all $t$, so \eqref{s4:frame0} gives $m\cdot\pa_t\Re(w\bar m)=\pa^B_tw$. On the right, $m\cdot\pa_\vartheta\Re(\I\psi\bar m)=\I\pa_\vartheta\psi$ by \eqref{s4:frame0} and \eqref{s4:normalized}; $m\cdot\pa_\vartheta(V^\gamma F_\gamma)=V^\gamma\,m\cdot\pa_\gamma\pa_\vartheta F=V^\gamma\pa^A_\gamma w$ since $m\cdot F_\gamma=0$; and $m\cdot\pa_\vartheta\mathbf{r}=0$ by hypothesis. Therefore
\[
  \pa^B_tw-V^\gamma\pa^A_\gamma w=\I\,\pa_\vartheta\psi ,
\]
which, by \eqref{s4:jacobi} and after multiplication by $\I$, is \eqref{s4:eqw}.

\emph{(ii)} First, the area element satisfies $\pa_t\sqrt{\det g}=\sqrt{\det g}\,\nabla_\alpha V^\alpha$ at $t_1$. Indeed, by \eqref{s4:flow} and \eqref{s4:struct}, $\pa_\alpha\pa_tF\cdot F_\beta=-\Re(\bar\lambda_{\alpha\beta}\,\I\psi)+\nabla_\alpha V_\beta$, hence $\tfrac12g^{\alpha\beta}\pa_tg_{\alpha\beta}=-\Re(\I\bar\psi\psi)+\nabla_\alpha V^\alpha=\nabla_\alpha V^\alpha$. This is the only place where the special form of the normal velocity enters. The area does not change to first order because $\mathbf{H}\cdot J\mathbf{H}=0$. Next, by \eqref{s4:eqw},
\[
  \pa_tw=-\I Bw+V^\gamma\pa^A_\gamma w+\I\nabla^{A,\alpha}\nabla^A_\alpha w+\I\lambda^{\alpha\beta}\Re(\bar\lambda_{\alpha\beta}w),
\]
and
\[
  \frac{d}{dt}\int|w|^2\,d\mu=\int\big(2\Re(\bar w\,\pa_tw)+|w|^2\nabla_\alpha V^\alpha\big)\,d\mu .
\]
We insert the four terms of $\pa_tw$. The term with $B$ contributes $2\Re(-\I B|w|^2)=0$. Since $A$ is real, $2\Re(\bar wV^\gamma\pa^A_\gamma w)=V^\gamma\pa_\gamma|w|^2$, and together with $|w|^2\nabla_\alpha V^\alpha$ this is the divergence $\nabla_\alpha(V^\alpha|w|^2)$, whose integral vanishes. The third term contributes nothing, because the covariant Laplacian is symmetric. To see this without assuming that $\bar w\,\nabla^{A,\alpha}\nabla^A_\alpha w$ is absolutely integrable, multiply by a cutoff $\chi(x/R)$ before integrating by parts. The boundary term is $O(R^{-1}\|w\|_{L^2}\|\nabla^Aw\|_{L^2})$ and vanishes as $R\to\infty$. The same cutoff handles the divergence above. Thus
\[
  2\Re\Big(\I\int\bar w\,\nabla^{A,\alpha}\nabla^A_\alpha w\,d\mu\Big)=2\Re\Big(-\I\int|\nabla^Aw|_g^2\,d\mu\Big)=0 .
\]
For the last term put $z_{\alpha\beta}:=\bar\lambda_{\alpha\beta}w$; then
\[
  2\Re\big(\I\,\bar w\lambda^{\alpha\beta}\Re(\bar\lambda_{\alpha\beta}w)\big)=-2\Im(\bar z^{\alpha\beta})\Re(z_{\alpha\beta})=2\Im(z^{\alpha\beta})\Re(z_{\alpha\beta})=\Im(z^{\alpha\beta}z_{\alpha\beta}).
\]
This is the identity in \eqref{s4:masslaw}, and the inequality follows from $|z^{\alpha\beta}z_{\alpha\beta}|\le|\lambda|^2_g|w|^2$.
\end{proof}

The right-hand side of \eqref{s4:masslaw} contains neither a derivative of $w$ nor a derivative of $\lambda$. For this reason the linearized flow, measured in the normal direction, does not lose derivatives. The difference of two solutions in a fixed gauge does lose derivatives. By \eqref{s4:masslaw} the $L^2$ norm of $w$ is controlled as soon as $\int_0^1\!\!\int|\lambda|^2|w|^2dxdt\lesssim\sup_t\|w(t)\|^2_{L^2}$ with a small constant. Sections~\ref{s5}--\ref{s9} prove this for $\varrho\ge\rc$.

\subsection{The graph equation and the midpoint mass}\label{s4:ss:graph}
\subsubsection{Graphs over a plane}
Let the surface be a graph over the plane $\mathbb{R}^2\times\{0\}\subset\mathbb{R}^2\times\mathbb{R}^2$, $F(t,X)=(X,u(t,X))$ with a height $u:[0,T]\times\mathbb{R}^2\to\mathbb{R}^2$, and let $p=Du$, $p^a_i=\pa_iu^a$. The tangent vectors are $F_i=(e_i,\pa_iu)$ and the metric is
\[
  g(p)=I+p^{\top}p .
\]
For $q\in\mathbb{R}^2$ the vector $n(q):=(-p^{\top}q,\,q)$ is normal, since $n(q)\cdot F_i=-(p^\top q)_i+q\cdot\pa_iu=0$; thus $q\mapsto n(q)$ parametrizes the normal plane, and
\begin{equation}\label{s4:nq}
  n(q)\cdot n(q')=q^{\top}(I+pp^{\top})\,q' .
\end{equation}
A vertical vector decomposes as
\begin{equation}\label{s4:vertical}
  (0,q)=n\big((I+pp^\top)^{-1}q\big)+c^iF_i,\qquad c=p^{\top}(I+pp^{\top})^{-1}q ,
\end{equation}
as one checks on the two components. Hence the normal part of $(0,q)$ has squared length $q^\top(I+pp^\top)^{-1}q$. Since $\pa_{ij}F=(0,\pa_{ij}u)$ and $\mathbf{H}$ is the normal part of $g^{ij}\pa_{ij}F$,
\[
  (\pa_tF)^\perp=n\big((I+pp^\top)^{-1}\pa_tu\big),\qquad\mathbf{H}=n\big((I+pp^\top)^{-1}g^{ij}\pa_{ij}u\big).
\]
In the coordinate $q$ the rotation $J$ of the normal plane is the rotation by $\pi/2$ for the inner product \eqref{s4:nq}. With $G:=I+pp^\top$ and $J_0(q_1,q_2)=(-q_2,q_1)$ this is $J_G=\sqrt{\det G}\,G^{-1}J_0$: indeed $q^\top GJ_Gq=\sqrt{\det G}\,q^\top J_0q=0$, and $(J_Gq)^\top G(J_Gq)=\det G\;q^\top J_0^\top G^{-1}J_0q=q^\top Gq$, because $J_0^\top G^{-1}J_0=G/\det G$ for a symmetric $2\times2$ matrix; the orientation is that of $J_0$, by continuity from $p=0$. The equation $(\pa_tF)^\perp=J\mathbf{H}$ becomes $G^{-1}\pa_tu=\sqrt{\det G}\,G^{-1}J_0G^{-1}g^{ij}\pa_{ij}u$. Since $\det(I+pp^\top)=\det(I+p^\top p)$, we obtain the \emph{graph equation}
\begin{equation}\label{s4:graph}
  \pa_tu=\mathcal{N}(u):=J_0\,S(Du)\,g^{ij}(Du)\,\pa_{ij}u,\qquad S(p):=\sqrt{\det g(p)}\,(I+pp^{\top})^{-1} .
\end{equation}
Conversely, if $u$ solves \eqref{s4:graph} then $F=(X,u)$ solves \eqref{s4:flow} with the tangential velocity $c$ of \eqref{s4:vertical}, $q=\pa_tu$. To leading order \eqref{s4:graph} is $\pa_tu=J_0\Delta u$, the Schr\"odinger equation for $u^1+\I u^2$.

The matrix $S$ has a geometric meaning: by \eqref{s4:vertical}, for a vertical field $(0,e)$ along the graph of $u$,
\begin{equation}\label{s4:Smass}
  \int e^{\top}S(Du)\,e\,dX=\int\big|(0,e)^{\perp}\big|^2\,d\mu ,
\end{equation}
the mass of its normal part. If $|p|\le1/2$ in the operator norm, then $I\le I+pp^\top\le\tfrac54I$ and $1\le\sqrt{\det g}\le\tfrac54$, hence
\begin{equation}\label{s4:Sbounds}
  \tfrac45\,I\le S(p)\le\tfrac54\,I .
\end{equation}
We write $\mathcal{N}(u)=a^{ij}(Du)\pa_{ij}u$ with the matrices $a^{ij}(p)=J_0S(p)g^{ij}(p)$, which are smooth with bounded derivatives on $\{|p|\le1/2\}$, and denote by
\[
  D\mathcal{N}(u)e=a^{ij}(Du)\,\pa_{ij}e+\big(Da^{ij}(Du)[De]\big)\,\pa_{ij}u
\]
the linearization of $\mathcal{N}$ at $u$, and by $DS(p)[q]$ the derivative of $S$ at $p$ in the direction of the matrix $q$.

\begin{lemma}[The instantaneous identity]\label{s4:lem:inst}
Let $\bar u:\mathbb{R}^2\to\mathbb{R}^2$ be smooth with $|D\bar u|\le1/2$ and bounded derivatives of every order $\ge2$, and let $e\in H^k(\mathbb{R}^2;\mathbb{R}^2)$ for every $k$. Let $w$ be the complex coordinate, in any frame, of the normal part of $(0,e)$ along the graph of $\bar u$. Then
\begin{equation}\label{s4:inst}
  2\int e^{\top}S(D\bar u)\,D\mathcal{N}(\bar u)e\,dX+\int e^{\top}DS(D\bar u)\big[D\mathcal{N}(\bar u)\big]\,e\,dX=\int\Im\big((\bar\lambda^{\alpha\beta}w)(\bar\lambda_{\alpha\beta}w)\big)\,d\mu ,
\end{equation}
where $D\mathcal{N}(\bar u)$ in the second integral is the gradient of the function $\mathcal{N}(\bar u)$. In particular the left-hand side is bounded in absolute value by $C\int|D^2\bar u|^2|e|^2dX$ with an absolute constant $C$.
\end{lemma}
\begin{proof}
The surface $\bar u$ is not assumed to move. We let it move for an instant with the velocity of the flow, and we let the perturbed surfaces $\bar u+\vartheta e$ do the same: consider
\[
  F(\vartheta,s,X):=\big(X,\ \bar u+\vartheta e+s\,\mathcal{N}(\bar u+\vartheta e)\big),
\]
with time variable $s$ and a smooth frame, for instance the one obtained by orthonormalizing $n(e_1)$, $n(e_2)$. At $s=0$ and for every $\vartheta$ the velocity is $(0,\mathcal{N}(\bar u+\vartheta e))$, whose normal part is $J\mathbf{H}$ of the graph of $\bar u+\vartheta e$, by the derivation of \eqref{s4:graph}. So the residual of Lemma~\ref{s4:lem:mass} vanishes at $s=0$ for all $\vartheta$, and both parts of that lemma apply at the instant $s=0$ (the coefficients are bounded and $w\in H^2$ by the assumptions): the function $w(s)=m\cdot\pa_\vartheta F|_{\vartheta=0}$ satisfies
\[
  \frac{d}{ds}\Big|_{s=0}\int|w(s)|^2d\mu=\int\Im\big((\bar\lambda^{\alpha\beta}w)(\bar\lambda_{\alpha\beta}w)\big)d\mu .
\]
On the other hand $\pa_\vartheta F|_{\vartheta=0}=(0,\,e+sD\mathcal{N}(\bar u)e)$ is a vertical field along the graph of $\bar u+s\mathcal{N}(\bar u)$, so by \eqref{s4:Smass}
\[
  \int|w(s)|^2d\mu=\int\big(e+sD\mathcal{N}(\bar u)e\big)^{\top}S\big(D\bar u+sD\mathcal{N}(\bar u)\big)\big(e+sD\mathcal{N}(\bar u)e\big)\,dX .
\]
Differentiating at $s=0$ gives the left-hand side of \eqref{s4:inst}. For the bound, $\lambda_{ij}=m\cdot(0,\pa_{ij}\bar u)$ gives $|\lambda|_g\le C|D^2\bar u|$, and $|w|\le|e|$, $d\mu\le\tfrac54dX$.
\end{proof}

The identity \eqref{s4:inst} is a property of the operator $\mathcal{N}$ at an arbitrary graph. The linearization $D\mathcal{N}(\bar u)$ has first-order terms whose coefficients contain $D^2\bar u$, and these terms are not skew-adjoint in $L^2(dX)$. The variation of the weight $S(D\bar u)$ along the velocity $\mathcal{N}(\bar u)$ compensates them exactly, up to a term of order zero.

\subsubsection{The midpoint mass}
We now pass from one graph to two. Let $u,v$ be two solutions of \eqref{s4:graph}. The identity \eqref{s4:Smass} suggests how to measure their difference $e=u-v$ without loss of derivatives: by the mass of the normal part of the vertical field $(0,e)$ over some surface. If the surface is the graph of $v$, the time derivative of this mass contains $|e|^2D\pa_tv$ and $|e||De||D^2e|$, neither of which is controlled. Over the graph of the midpoint $\bar u=(u+v)/2$ both terms disappear.

\begin{lemma}[Midpoint mass]\label{s4:lem:midpoint}
Let $u,v$ be smooth solutions of \eqref{s4:graph} on $[0,T]\times\mathbb{R}^2$ with $|Du|,|Dv|\le1/2$ and bounded derivatives of every order $\ge2$, such that $e=u-v\in C^1([0,T];H^k)$ for every $k$. Let $\bar u=(u+v)/2$ and
\[
  \mathcal{M}(t):=\int e^{\top}S(D\bar u)\,e\,dX .
\]
Then $\tfrac45\|e\|^2_{L^2}\le\mathcal{M}\le\tfrac54\|e\|^2_{L^2}$ and
\begin{equation}\label{s4:midpoint}
  |\mathcal{M}'(t)|\le C\int|e|^2\big(|D^2u|^2+|D^2v|^2\big)\,dX
\end{equation}
with an absolute constant $C$.
\end{lemma}

\emph{Idea of the proof.} We differentiate $\mathcal{M}$ and compare with the instantaneous identity \eqref{s4:inst} at the profile $\bar u$. If $e$ solved the linearized equation at $\bar u$ and $\bar u$ solved the graph equation, $\mathcal{M}'$ would be exactly the left-hand side of \eqref{s4:inst}. Neither is true, but the defects are small: because $u$ and $v$ are placed symmetrically around $\bar u$, a Taylor expansion at the midpoint gives a defect of \emph{third} order in $De$ for the equation of $e$ and of second order for the equation of $\bar u$. The second defect is multiplied by a derivative of $e^\top Se$ after one integration by parts. All error terms are then bounded by $\int|e||De|^2(|D^2u|+|D^2v|)$, and the factor $|De|^2$ is converted into $|e||D^2e|$ by an integration by parts.

\begin{proof}
The bounds for $\mathcal{M}$ follow from \eqref{s4:Sbounds}. Let $\Lambda:=|D^2u|+|D^2v|$, so that $|D^2\bar u|,|D^2e|\le\Lambda$, and note $|De|\le1$.

\emph{Step 1: expansion at the midpoint.} Let $b=De/2$ and $a_\pm=a(D\bar u\pm b)$, so that $\mathcal{N}(u)=a^{ij}_+\pa_{ij}(\bar u+\tfrac12e)$ and $\mathcal{N}(v)=a^{ij}_-\pa_{ij}(\bar u-\tfrac12e)$. Then
\begin{align*}
  \pa_te-D\mathcal{N}(\bar u)e&=\big(a_+-a_--2Da(D\bar u)[b]\big)^{ij}\pa_{ij}\bar u+\big(\tfrac12(a_++a_-)-a(D\bar u)\big)^{ij}\pa_{ij}e,\\
  \pa_t\bar u-\mathcal{N}(\bar u)&=\big(\tfrac12(a_++a_-)-a(D\bar u)\big)^{ij}\pa_{ij}\bar u+\tfrac14\big(a_+-a_-\big)^{ij}\pa_{ij}e .
\end{align*}
The odd combination $a_+-a_--2Da[b]$ is $O(|b|^3)$, the even combination $\tfrac12(a_++a_-)-a$ is $O(|b|^2)$, and $a_+-a_-=O(|b|)$. Hence
\begin{equation}\label{s4:oddeven}
  \big|\pa_te-D\mathcal{N}(\bar u)e\big|\le C|De|^2\Lambda,\qquad\big|\pa_t\bar u-\mathcal{N}(\bar u)\big|\le C|De|\,\Lambda .
\end{equation}
The first bound has no term $|De||D^2e|$; this is what the midpoint achieves.

\emph{Step 2: the derivative of the mass.} We have
\[
  \mathcal{M}'=2\int e^\top S(D\bar u)\,\pa_te\,dX+\int e^\top DS(D\bar u)[D\pa_t\bar u]\,e\,dX .
\]
Subtracting \eqref{s4:inst} and integrating by parts in the term which contains the gradient of $\pa_t\bar u-\mathcal{N}(\bar u)$,
\begin{align*}
  \mathcal{M}'-\int\Im\big((\bar\lambda^{\alpha\beta}w)(\bar\lambda_{\alpha\beta}w)\big)d\mu
  ={}&2\int e^\top S(D\bar u)\big(\pa_te-D\mathcal{N}(\bar u)e\big)\,dX\\
  &-\int\big(\pa_t\bar u-\mathcal{N}(\bar u)\big)^a\,\pa_i\Big(e^\top\frac{\pa S}{\pa p^a_i}(D\bar u)\,e\Big)\,dX .
\end{align*}
The derivative in the last integral is bounded by $C(|e||De|+|e|^2|D^2\bar u|)$. By \eqref{s4:oddeven}, $|De|\le1$, and the bound of Lemma~\ref{s4:lem:inst} for the curvature term,
\begin{equation}\label{s4:Mprime1}
  |\mathcal{M}'|\le C\int\big(|e|^2\Lambda^2+|e|\,|De|^2\Lambda\big)\,dX .
\end{equation}

\emph{Step 3: the quartic term.} For a vector-valued function $e\in H^2$ with bounded gradient,
\begin{equation}\label{s4:quartic}
  \int|De|^4dX=-\int e^a\,\pa_i\big(|De|^2\pa_ie^a\big)dX\le4\int|e|\,|De|^2|D^2e|\,dX\le4\,\big\||e||D^2e|\big\|_{L^2}\|De\|^2_{L^4},
\end{equation}
hence $\|De\|^2_{L^4}\le4\||e|\Lambda\|_{L^2}$. By the Cauchy--Schwarz inequality the second term of \eqref{s4:Mprime1} is at most $\||e|\Lambda\|_{L^2}\|De\|^2_{L^4}\le4\int|e|^2\Lambda^2$, and \eqref{s4:midpoint} follows.
\end{proof}

By an approximation argument the lemma remains true if $D^2u,D^2v,\pa_tu,\pa_tv\in L^\infty_tL^2_x$ and $e\in L^\infty_tH^2_x$, but we do not need this. What we use is that \eqref{s4:midpoint} gives, by Gronwall's inequality,
\begin{equation}\label{s4:gronwall}
  \|e(t)\|^2_{L^2}\le\tfrac{25}{16}\,\|e(0)\|^2_{L^2}\exp\Big(C\int_0^t\big(\|D^2u\|^2_{L^\infty}+\|D^2v\|^2_{L^\infty}\big)dt'\Big),
\end{equation}
with a constant which does not depend on any higher norm of $u$ or $v$. The quantity in the exponent is not bounded at the regularities of this paper, and Theorems~\ref{thm:B}, \ref{thm:C} show that it cannot be replaced by a bounded one below $\rc$. For the constructions of Sections~\ref{s10}, \ref{s11} we need the estimate with a weight and for approximate solutions.

\begin{lemma}[Weighted midpoint mass with residuals]\label{s4:lem:weighted}
Let $u,v$ be smooth on $[0,T]\times\mathbb{R}^2$ with $|Du|,|Dv|\le1/2$, bounded derivatives of every order $\ge2$, and $e=u-v\in C^1([0,T];H^k)$ for every $k$, and suppose that
\[
  \pa_tu=\mathcal{N}(u)+\mathcal{E}_u,\qquad\pa_tv=\mathcal{N}(v)+\mathcal{E}_v ,
\]
with $D(\mathcal{E}_u+\mathcal{E}_v)$ bounded and $\mathcal{E}_u-\mathcal{E}_v\in C_tL^2_x$. Let $\varpi$ be a smooth function of $X$ with $0<\varpi\le1$ and $|D\varpi|\le\ell^{-1}\varpi$, $|D^2\varpi|\le\ell^{-2}\varpi$ for some $\ell\in(0,\infty]$, and let
\[
  \mathcal{M}_\varpi(t):=\int\varpi^2\,e^{\top}S(D\bar u)\,e\,dX,\qquad\Lambda_\infty(t):=\|D^2u(t)\|_{L^\infty}+\|D^2v(t)\|_{L^\infty} .
\]
Then, with an absolute constant $C$,
\begin{equation}\label{s4:weighted}
\begin{aligned}
  |\mathcal{M}_\varpi'|\le{}&C\big(\Lambda_\infty^2+\ell^{-2}+\|D(\mathcal{E}_u+\mathcal{E}_v)\|_{L^\infty}\big)\mathcal{M}_\varpi\\
  &+C\,\mathcal{M}_\varpi^{1/2}\big(\ell^{-1}\|\varpi De\|_{L^2}+\|\varpi(\mathcal{E}_u-\mathcal{E}_v)\|_{L^2}\big).
\end{aligned}
\end{equation}
\end{lemma}
\begin{proof}
We follow the proof of Lemma~\ref{s4:lem:midpoint} and indicate the changes. Now $\pa_te=\mathcal{N}(u)-\mathcal{N}(v)+\mathcal{E}_u-\mathcal{E}_v$ and $\pa_t\bar u=\tfrac12(\mathcal{N}(u)+\mathcal{N}(v))+\tfrac12(\mathcal{E}_u+\mathcal{E}_v)$, so \eqref{s4:oddeven} holds for $\pa_te-D\mathcal{N}(\bar u)e-(\mathcal{E}_u-\mathcal{E}_v)$ and $\pa_t\bar u-\mathcal{N}(\bar u)-\tfrac12(\mathcal{E}_u+\mathcal{E}_v)$.

\emph{The instantaneous identity} is applied at the profile $\bar u$ to the field $\varpi e$ in place of $e$. The weight does not commute with the linearization:
\[
  D\mathcal{N}(\bar u)(\varpi e)-\varpi D\mathcal{N}(\bar u)e=a^{ij}(D\bar u)\big(2\pa_i\varpi\,\pa_je+\pa_{ij}\varpi\,e\big)+\big(Da^{ij}(D\bar u)[D\varpi\otimes e]\big)\pa_{ij}\bar u ,
\]
which is bounded pointwise by $C\varpi(\ell^{-1}|De|+\ell^{-2}|e|+\ell^{-1}\Lambda_\infty|e|)$. Its contribution to $\mathcal{M}'_\varpi$ is therefore at most $C\mathcal{M}_\varpi^{1/2}\ell^{-1}\|\varpi De\|_{L^2}+C(\ell^{-2}+\Lambda_\infty^2)\mathcal{M}_\varpi$.

\emph{The residuals} enter directly: $2\int\varpi^2e^\top S(\mathcal{E}_u-\mathcal{E}_v)$ is at most $C\mathcal{M}_\varpi^{1/2}\|\varpi(\mathcal{E}_u-\mathcal{E}_v)\|_{L^2}$, and $\tfrac12\int\varpi^2e^\top DS(D\bar u)[D(\mathcal{E}_u+\mathcal{E}_v)]e$, which we do not integrate by parts, is at most $C\|D(\mathcal{E}_u+\mathcal{E}_v)\|_{L^\infty}\mathcal{M}_\varpi$.

\emph{The integration by parts} of Step 2 now produces the derivative of $\varpi^2e^\top(\pa S/\pa p^a_i)e$, which is bounded by $C\varpi^2(\ell^{-1}|e|^2+|e||De|+|e|^2\Lambda_\infty)$. Multiplied by the second bound of \eqref{s4:oddeven}, and with $|De|\le1$, this gives $C(\ell^{-1}\Lambda_\infty+\Lambda_\infty^2)\mathcal{M}_\varpi+C\Lambda_\infty\int\varpi^2|e||De|^2$. Altogether, instead of \eqref{s4:Mprime1},
\[
  |\mathcal{M}_\varpi'|\le\text{right-hand side of \eqref{s4:weighted}}+C\Lambda_\infty\int\varpi^2|e|\,|De|^2\,dX .
\]

\emph{The quartic term.} As in \eqref{s4:quartic}, with one more term from the derivative of the weight,
\begin{align*}
  \int\varpi^2|De|^4=-\int e^a\pa_i\big(\varpi^2|De|^2\pa_ie^a\big)&\le C\int\varpi^2|e|\,|De|^2\big(|D^2e|+\ell^{-1}|De|\big)\\
  &\le C(\Lambda_\infty+\ell^{-1})\,\|\varpi e\|_{L^2}\big\|\varpi|De|^2\big\|_{L^2},
\end{align*}
so that $\|\varpi|De|^2\|_{L^2}\le C(\Lambda_\infty+\ell^{-1})\mathcal{M}_\varpi^{1/2}$ and $\Lambda_\infty\int\varpi^2|e||De|^2\le C(\Lambda_\infty^2+\ell^{-2})\mathcal{M}_\varpi$.
\end{proof}

\subsubsection{Normal graphs over a fixed reference surface}
In the proof of Theorem~\ref{thm:A} the surfaces are not graphs over a plane with heights in $L^2$. We therefore need the same estimates for graphs in the normal direction over a fixed smooth surface. Let $F_*:\mathbb{R}^2\to\mathbb{R}^4$ be a smooth immersion with a smooth oriented orthonormal normal frame $\nu^*=(\nu^*_1,\nu^*_2)$, such that the metric of $F_*$ is bounded and uniformly positive and the derivatives of orders one to three of $(DF_*,\nu^*)$ are bounded. The \emph{normal chart} is
\begin{equation}\label{s4:chart}
  \Phi(x,\zeta):=F_*(x)+\zeta^a\nu^*_a(x),\qquad x\in\mathbb{R}^2,\ \zeta\in\mathbb{R}^2,
\end{equation}
and a height $a:\mathbb{R}^2\to\mathbb{R}^2$ defines the surface $F_a(x)=\Phi(x,a(x))$. There is $c_*>0$ depending on the bounds of the chart such that for $|a|+|Da|\le c_*$ the map $F_a$ is an immersion whose normal planes are uniformly transversal to the tangent planes of $F_*$. For such $a$ let $\Pi_a$ be the projection to the normal plane of $F_a$ and
\[
  L_a:=\Pi_a\nu^*:\ \mathbb{R}^2\to N F_a,\qquad S_\Phi(x,a,Da):=\sqrt{\det g[a]}\;L_a^{\top}L_a ,
\]
so that $L_a$ is invertible with uniform bounds, $S_\Phi$ is a positive matrix depending smoothly on $(x,a,Da)$, and $\int e^\top S_\Phi(x,a,Da)\,e\,dx$ is the mass of the normal part of the field $\nu^*e$ along $F_a$. Since the normal velocity of $t\mapsto F_{a(t)}$ is $L_a\pa_ta$, the flow \eqref{SMCF} for normal graphs is
\begin{equation}\label{s4:chartgraph}
  \pa_ta=\mathcal{N}(a):=L_a^{-1}J\,\mathbf{H}[F_a]=\alpha^{ij}(x,a,Da)\,\pa_{ij}a+\beta(x,a,Da),
\end{equation}
with smooth coefficients; here we used $\pa_{ij}F_a=\nu^*\pa_{ij}a+\dots$, where the dots depend on $(x,a,Da)$ only. For the flat chart $\Phi(x,\zeta)=(x,\zeta)$ this is \eqref{s4:graph} and $S_\Phi=S$. We write $\lambda_a$ for the second fundamental form of $F_a$; then
\begin{equation}\label{s4:chartlam}
  |D^2a|\le C_*(1+|\lambda_a|),\qquad|\lambda_a|\le C_*(1+|D^2a|),
\end{equation}
where $C_*$ denotes constants depending only on the bounds of the chart.

\begin{lemma}[Normal graphs]\label{s4:lem:normalgraph}
Let $\Phi$ be a normal chart as above. All functions below are in $C^1([0,T];H^k)$ for every $k$ and the base heights $a$ (both $u,v$ in (i), only $a$ in (ii)) satisfy $|a|+|Da|\le c_*$.

\emph{(i)} If $u,v$ solve \eqref{s4:chartgraph}, $e=u-v$, $\bar u=(u+v)/2$ and $\mathcal{M}(t)=\int e^\top S_\Phi(x,\bar u,D\bar u)\,e\,dx$, then $C_*^{-1}\|e\|_{L^2}^2\le\mathcal{M}\le C_*\|e\|^2_{L^2}$ and
\begin{equation}\label{s4:midpointchart}
  |\mathcal{M}'(t)|\le C_*\int|e|^2\big(1+|D^2u|^2+|D^2v|^2\big)\,dx .
\end{equation}

\emph{(ii)} If $a$ solves \eqref{s4:chartgraph} and $v$ solves the forced linearized equation $\pa_tv=D\mathcal{N}(a)v+E$, then the complex coordinate $w$ of $L_av$ in any oriented orthonormal normal frame of $F_a$ satisfies
\begin{equation}\label{s4:linchart}
  \frac{d}{dt}\int|w|^2d\mu=\int\Im\big((\bar\lambda_a^{\alpha\beta}w)(\bar\lambda_{a,\alpha\beta}w)\big)\,d\mu+2\int\langle L_av,L_aE\rangle\,d\mu ,
\end{equation}
where $d\mu$ is the area element of $F_a$ and $\int|w|^2d\mu=\int v^\top S_\Phi(x,a,Da)v\,dx$.
\end{lemma}
\begin{proof}
The proof is that of Lemmas~\ref{s4:lem:inst} and \ref{s4:lem:midpoint}; we say what changes.

\emph{The instantaneous identity.} For a height $\bar u$ and a field $e$, the family $\Phi\big(x,\bar u+\vartheta e+s\mathcal{N}(\bar u+\vartheta e)\big)$ satisfies the flow at $s=0$ for every $\vartheta$, by the definition of $\mathcal{N}$. Its variation field at $\vartheta=0$ is $\nu^*(e+sD\mathcal{N}(\bar u)e)$ along $F_{\bar u+s\mathcal{N}(\bar u)}$. Lemma~\ref{s4:lem:mass} at $s=0$ gives, with $\mathcal{J}a:=(a,Da)$ and $w$ the coordinate of $L_{\bar u}e$,
\begin{equation}\label{s4:instchart}
  2\int e^\top S_\Phi\,D\mathcal{N}(\bar u)e\,dx+\int e^\top\big(DS_\Phi(x,\mathcal{J}\bar u)[\mathcal{J}\mathcal{N}(\bar u)]\big)e\,dx=\int\Im\big((\bar\lambda_{\bar u}^{\alpha\beta}w)(\bar\lambda_{\bar u,\alpha\beta}w)\big)d\mu ,
\end{equation}
where $DS_\Phi[\cdot]$ is the derivative with respect to the arguments $(\zeta,p)$.

\emph{Part (ii).} We have $\frac{d}{dt}\int v^\top S_\Phi(x,\mathcal{J}a)v=2\int v^\top S_\Phi\,\pa_tv+\int v^\top(DS_\Phi[\mathcal{J}\pa_ta])v$. Inserting $\pa_ta=\mathcal{N}(a)$ and $\pa_tv=D\mathcal{N}(a)v+E$ and using \eqref{s4:instchart} with $\bar u=a$, $e=v$ gives \eqref{s4:linchart}.

\emph{Part (i).} Let $\Lambda:=1+|D^2u|+|D^2v|$ and $d:=|e|+|De|\le1$. Put $\phi_*(s):=\mathcal{N}(\bar u+se)$. By \eqref{s4:chartgraph} the second derivatives enter $\phi_*$ affinely, so each derivative in $s$ falls on them at most once: $|\phi_*''|\le C_*(\Lambda d^2+d|D^2e|)$ and $|\phi_*'''|\le C_*(\Lambda d^3+d^2|D^2e|)$. Hence the midpoint defects
\[
  \pa_te-D\mathcal{N}(\bar u)e=\phi_*(\tfrac12)-\phi_*(-\tfrac12)-\phi_*'(0),\qquad\pa_t\bar u-\mathcal{N}(\bar u)=\tfrac12\big(\phi_*(\tfrac12)+\phi_*(-\tfrac12)\big)-\phi_*(0)
\]
are bounded by $C_*\Lambda d^2$ and $C_*\Lambda d$, respectively; this replaces \eqref{s4:oddeven}. Differentiating $\mathcal{M}$, subtracting \eqref{s4:instchart} and integrating by parts in the terms where a derivative falls on $\pa_t\bar u-\mathcal{N}(\bar u)$, we find as in Step 2 above
\[
  |\mathcal{M}'|\le C_*\int|\lambda_{\bar u}|^2|e|^2+C_*\int|e|\,\Lambda d^2+C_*\int\Lambda d\,\big(|e|^2\Lambda+|e|\,d\big)\le C_*\int\big(\Lambda^2|e|^2+d^4\big),
\]
where we used \eqref{s4:chartlam} and $|e|\Lambda d^2\le\Lambda^2|e|^2+d^4$. Finally $d^4\le8(|e|^4+|De|^4)$, $|e|^4\le|e|^2\Lambda^2$, and $\int|De|^4\le16\int|e|^2|D^2e|^2\le16\int|e|^2\Lambda^2$ by \eqref{s4:quartic}.
\end{proof}

\subsection{Stability of approximate solutions}\label{s4:ss:stab}
In this subsection $V$ denotes an approximate solution of the graph equation \eqref{s4:graph} and $\mathcal{E}:=\pa_tV-\mathcal{N}(V)$ its residual. The first statement says that a true solution follows an approximate one for a time of order one, with a loss which is only a power of $K$. This holds provided that the integral of $\|D^2V\|^2_{L^\infty}$ is at most a multiple of $\log K$. The second statement localizes this in space.

\begin{corollary}[Stability of approximate solutions]\label{s4:cor:stab}
There is an absolute constant $C_1$ with the following property. Let $K\ge2$, $a_0\ge0$, $n_*\ge C_1(1+a_0)+20$, and let $[t_0,t_1]$ be an interval of length at most one. Let $u$ be a smooth solution of \eqref{s4:graph} and $V$ a smooth function on $[t_0,t_1]\times\mathbb{R}^2$ with residual $\mathcal{E}=\pa_tV-\mathcal{N}(V)$, both with slopes at most $1/2$ and bounded derivatives of every order $\ge2$, such that $u-V\in C^1([t_0,t_1];H^m)$ for every $m$ and
\begin{align}
  &\sup_{t}\|u-V\|_{H^m}\le C_mK^{m+4}\qquad\text{for }0\le m\le40,\label{s4:stab1}\\
  &\int_{t_0}^{t_1}\|D^2V\|^2_{L^\infty}\,dt\le a_0\log K,\label{s4:stab2}\\
  &\|u(t_0)-V(t_0)\|_{L^2}+\|\mathcal{E}\|_{L^1_tH^4_x}\le K^{-n_*}.\label{s4:stab3}
\end{align}
If $K$ is larger than a constant depending on $C_{40}$, then
\begin{equation}\label{s4:stab}
  \sup_{t_0\le t\le t_1}\|u(t)-V(t)\|_{L^2}\le K^{-n_*+C_1(1+a_0)},\qquad\sup_{t_0\le t\le t_1}\|D^2(u-V)(t)\|_{L^\infty}\le K^{-4} .
\end{equation}
The same holds if \eqref{s4:stab3} is assumed
at $t_1$ instead of $t_0$.
\end{corollary}
\begin{proof}
The idea is a bootstrap on $\|D^2(u-V)\|_{L^\infty}$. As long as it is at most one, the Hessian of $u$ in the estimate of the midpoint mass can be replaced by that of $V$. Gronwall's inequality then loses only a power of $K$, and interpolation with \eqref{s4:stab1} returns a much better bound for the Hessian of the difference.

Let $e=u-V$. We apply Lemma~\ref{s4:lem:weighted} with $\varpi=1$, $\ell=\infty$, $\mathcal{E}_u=0$, $\mathcal{E}_v=\mathcal{E}$. With $y(t):=\mathcal{M}(t)^{1/2}$ and $\|D\mathcal{E}\|_{L^\infty}\le C\|\mathcal{E}\|_{H^4}$, \eqref{s4:weighted} gives
\begin{equation}\label{s4:stabode}
  |y'|\le C\big(\|D^2u\|^2_{L^\infty}+\|D^2V\|^2_{L^\infty}+\|\mathcal{E}\|_{H^4}\big)\,y+C\|\mathcal{E}\|_{L^2}
\end{equation}
(for $y=0$ one argues with $(\mathcal{M}+\iota^2)^{1/2}$ and lets $\iota\to0$). Let $t_2\in[t_0,t_1]$ be the largest time such that $\|D^2e\|_{L^\infty}\le1$ on $[t_0,t_2]$. On this interval $\|D^2u\|^2_{L^\infty}\le2\|D^2V\|^2_{L^\infty}+2$, and $\int_{t_0}^{t_1}\|\mathcal{E}\|_{H^4}\,dt\le K^{-n_*}\le1$ by \eqref{s4:stab3}. Hence, by \eqref{s4:stab2}, the integral of the coefficient of $y$ in \eqref{s4:stabode} is at most $C(3a_0\log K+3)$. Gronwall's inequality and \eqref{s4:Sbounds} give
\[
  \sup_{[t_0,t_2]}\|e\|_{L^2}\le Ce^{C(3a_0\log K+3)}\big(\|e(t_0)\|_{L^2}+\|\mathcal{E}\|_{L^1_tL^2_x}\big)\le K^{-n_*+C_1(1+a_0)} ,
\]
if $C_1$ is chosen large enough (we used $K\ge2$ to absorb the constants). This is the first bound of \eqref{s4:stab} on $[t_0,t_2]$. Since $n_*-C_1(1+a_0)\ge20$, the Sobolev embedding $H^4\subset W^{2,\infty}$ and interpolation between $L^2$ and $H^{40}$ give, by \eqref{s4:stab1},
\[
  \|D^2e\|_{L^\infty}\le C\|e\|_{H^4}\le C\|e\|_{L^2}^{9/10}\|e\|_{H^{40}}^{1/10}\le C\,C_{40}^{1/10}\,K^{-18+4.4}\le K^{-4}
\]
on $[t_0,t_2]$, for $K$ large. The same computation at the time $t_0$, where $\|e\|_{L^2}\le K^{-n_*}$, shows that $t_2>t_0$. Since $\|D^2e(t)\|_{L^\infty}$ is continuous in $t$ and at most $K^{-4}<1$ on $[t_0,t_2]$, we have $t_2=t_1$. The argument is the same backwards from $t_1$, since
\eqref{s4:weighted} bounds the modulus of the derivative.
\end{proof}

In the applications the bound \eqref{s4:stab2} is the essential hypothesis, and it limits what can be constructed. An approximate solution along which a true solution can be controlled may have $\int\|D^2V\|_{L^\infty}^2\approx a_0\log K$ but not more. Correspondingly, an instability which exact solutions are to follow may amplify by a power of $K$ but not more.

\begin{lemma}[Localization]\label{s4:lem:local}
Let $\theta'>0$, $a_0\ge0$, $c\ge0$, and let $n,m\ge0$ be the accuracy and the order of derivatives that we want. Put
\[
  n':=2(n+c+m+2),\qquad m_1:=\max\big(2(m+2),\lceil2(n'+c+C_2)/\theta'\rceil\big),
\]
where $C_2:=C(1+a_0)$ and $C$ is the constant in the Gronwall factor $\exp\big(C(a_0\log K+2)\big)$ of the proof below. This factor equals $K^{Ca_0}e^{2C}$, so it is at most $K^{C_2}$ for $K\ge e^2$. Let $K$ be large, depending on $\theta',a_0,c,n,m$, let $N$ be a number with $1\le N\le K$, $\tau>0$, and
\begin{equation}\label{s4:Rstar}
  R_*\ge K^{\theta'}\big(N^{-1}+\tau N\big).
\end{equation}
Let $u,v$ be as in Lemma~\ref{s4:lem:weighted} on $[0,\tau]\times\mathbb{R}^2$, with residuals $\mathcal{E}_u,\mathcal{E}_v$, and assume
\begin{align}
  &\int_0^\tau\big(\|D^2u\|^2_{L^\infty}+\|D^2v\|^2_{L^\infty}+\|D\mathcal{E}_u\|_{L^\infty}+\|D\mathcal{E}_v\|_{L^\infty}\big)dt\le a_0\log K,\label{s4:loc1}\\
  &\sup_{0\le t\le\tau}\|D^{m'}(u-v)(t)\|_{L^2}\le C_{m'}K^{c}N^{m'}\qquad\text{for }0\le m'\le m_1.\label{s4:loc2}
\end{align}
Let $\Omega\subset\mathbb{R}^2$ be a closed set such that
\begin{equation}\label{s4:loc3}
  \|(u-v)(0)\|_{L^2(\mathbb{R}^2\setminus\Omega)}+\|\mathcal{E}_u-\mathcal{E}_v\|_{L^1_tL^2_x(\mathbb{R}^2\setminus\Omega)}\le C'K^{-(n'+C_2)},
\end{equation}
while $\|(u-v)(0)\|_{L^2}+\|\mathcal{E}_u-\mathcal{E}_v\|_{L^1_tL^2_x}\le K^{c}$. Then there is a constant $C''$, depending only on $\theta',a_0,c,n,m$ and the constants $C_{m'}$, $C'$, such that
\begin{equation}\label{s4:local}
  \sup_{0\le t\le\tau}\big\|D^m(u-v)(t)\big\|_{(L^2\cap L^\infty)(\{X:\ \operatorname{dist}(X,\Omega)\ge R_*\})}\le C''K^{-n} .
\end{equation}
The same holds backwards in time.
\end{lemma}

Only finitely many orders enter the hypotheses, and $K$ is large depending on the orders wanted; this is the form used in Section~\ref{s11}. In words, suppose that two (approximate) solutions differ initially only on a set $\Omega$ and that their difference has frequencies at most $N$. Then during the time $\tau$ the difference spreads at most by the distance $\tau N$ which a wave of frequency $N$ travels. This holds up to the factor $K^{\theta'}$ and up to errors smaller than every power of $K$. The term $N^{-1}$ in \eqref{s4:Rstar} is the uncertainty.

\begin{proof}
The idea is to use the weighted mass with a weight which equals $K^{-n_1}$ near $\Omega$ and one far from it. Its logarithmic derivative is of size $\ell^{-1}=n_1(\log K)/R_*$. The only term of \eqref{s4:weighted} which is not of Gronwall type is $\ell^{-1}\|\varpi De\|_{L^2}$. Integrated in time, it carries the small factor $\tau\ell^{-1}N\lesssim K^{-\theta'}\log K$, and interpolation with \eqref{s4:loc2} raises this factor to a high power.

\emph{The weight.} Let $\chi_0$ be the convolution of the indicator function of $\{\operatorname{dist}(\cdot,\Omega)\le R_*/4\}$ with a nonnegative smooth function of integral one supported in the ball of radius $R_*/8$. Then $0\le\chi_0\le1$, $\chi_0=1$ on $\Omega$, $\chi_0=0$ where $\operatorname{dist}(\cdot,\Omega)\ge R_*/2$, and $|D^j\chi_0|\le C_jR_*^{-j}$. For a number $n_1\ge1$ to be chosen let
\[
  \varpi:=K^{-n_1\chi_0},\qquad\ell^{-1}:=C\,n_1\,\frac{\log K}{R_*},
\]
so that $|D^j\varpi|\le C_{j}\ell^{-j}\varpi$ for all $j$ and $|D\varpi|\le\ell^{-1}\varpi$, $|D^2\varpi|\le\ell^{-2}\varpi$. By \eqref{s4:Rstar}, $R_*\ge K^{\theta'}N^{-1}$. By the inequality between arithmetic and geometric means,
\[
  N^{-1}+\tau N\ge2\big(N^{-1}\cdot\tau N\big)^{1/2}=2\tau^{1/2},
\]
so \eqref{s4:Rstar} also gives $R_*\ge2K^{\theta'}\tau^{1/2}$. Hence, for $K$ large depending on $n_1$,
\begin{equation}\label{s4:ellbounds}
  \ell^{-1}\le N,\qquad\tau\ell^{-2}\le1,\qquad\tau\ell^{-1}N\le C\,n_1K^{-\theta'}\log K .
\end{equation}

\emph{Interpolation.} Let $e=u-v$ and $y:=\mathcal{M}_\varpi^{1/2}$, so that $\|\varpi e\|_{L^2}\le2y$. For $2\le m\le m_1$, by \eqref{s4:loc2} and $\ell^{-1}\le N$, $\|D^m(\varpi e)\|_{L^2}\le C_m\sum_{j\le m}\ell^{-j}\|D^{m-j}e\|_{L^2}\le C_mK^cN^m$. Therefore
\[
  \|\varpi De\|_{L^2}\le\|D(\varpi e)\|_{L^2}+\ell^{-1}\|\varpi e\|_{L^2}\le C_mK^{c/m}N\,y^{1-1/m}+2\ell^{-1}y ,
\]
and by Young's inequality with the exponents $m/(m-1)$ and $m$, applied to $(y/\tau)^{1-1/m}$ and $C_mK^{c/m}\ell^{-1}N\tau^{1-1/m}$,
\begin{equation}\label{s4:young}
  \ell^{-1}\|\varpi De\|_{L^2}\le\big(\tau^{-1}+2\ell^{-2}\big)\,y+C_m\,\tau^{-1}K^{c}\,(\tau\ell^{-1}N)^m .
\end{equation}
The coefficient of $y$ does not depend on $m$.

\emph{Gronwall.} By \eqref{s4:weighted}, \eqref{s4:young},
\[
  |y'|\le C\big(\Lambda_\infty^2+\|D(\mathcal{E}_u+\mathcal{E}_v)\|_{L^\infty}+\ell^{-2}+\tau^{-1}\big)y+C\|\varpi(\mathcal{E}_u-\mathcal{E}_v)\|_{L^2}+C_m\tau^{-1}K^c(\tau\ell^{-1}N)^m .
\]
By \eqref{s4:loc1} and \eqref{s4:ellbounds} the integral over $[0,\tau]$ of the coefficient of $y$ is at most $C(a_0\log K+2)$, independently of $n_1$ and $m$. Since $\varpi\le K^{-n_1}$ on $\Omega$ and $\varpi\le1$ elsewhere, \eqref{s4:loc3} gives $y(0)+\|\varpi(\mathcal{E}_u-\mathcal{E}_v)\|_{L^1_tL^2_x}\le CK^{c-n_1}+CC'K^{-(n'+C_2)}$. Hence, with $C_2=C(1+a_0)$,
\[
  \sup_{[0,\tau]}y\le K^{C_2}\Big(K^{c-n_1}+C'K^{-(n'+C_2)}+C_{m_1}K^c\big(Cn_1K^{-\theta'}\log K\big)^{m_1}\Big).
\]
Here the interpolation \eqref{s4:young} was used with the order $m_1$. We choose $n_1=n'+c+C_2$; since $m_1\theta'/2\ge n'+c+C_2$, we obtain $\sup_ty\le CK^{-n'}$ for $K$ large. Since $\varpi=1$ where $\operatorname{dist}(\cdot,\Omega)\ge R_*/2$, this is an $L^2$ bound $CK^{-n'}$ for $e$ on the larger set.

\emph{Derivatives.} Let $\chi_1$ be a cutoff with $\chi_1=1$ where $\operatorname{dist}(\cdot,\Omega)\ge R_*$, $\chi_1=0$ where $\operatorname{dist}(\cdot,\Omega)\le R_*/2$, and $|D^j\chi_1|\le C_jR_*^{-j}\le C_jN^j$. Interpolating between $\|\chi_1e\|_{L^2}\le CK^{-n'}$ and $\|D^{m'}(\chi_1e)\|_{L^2}\le C_{m'}K^cN^{m'}$ with $m'=2(m+2)\le m_1$ gives $\|\chi_1e\|_{H^{m+2}}\le CK^{-n'/2+c+m+2}=CK^{-n}$ (recall $N\le K$). The bound in $L^\infty$ follows from the Sobolev embedding. The equation is reversible, so the same proof applies backwards in time.
\end{proof}

\subsection{Limits of smooth solutions}\label{s4:ss:limits}
The identities above concern smooth solutions. To use them for rough data we need the set $\mathcal{L}(\mathbf{d})$ of limits of smooth solutions, from Definition~\ref{s2:def:limits}. Throughout, $0<\delta\le\varrho<1/2$, and \emph{small} means $\|\mathbf{d}\|_Y<\varepsilon$ with $\varepsilon=\varepsilon(\delta,\varrho)$ small enough for Theorem~\ref{s2:thm:apriori} with $\bar\sigma=\varrho-\delta$ and for the arguments below, with room for fixed multiples of this radius. Compactness on smaller closed balls follows by restriction. The density and genericity assertions concern the open ball. 

We compare limits through the surfaces they describe. A \emph{realization} of a gauge triple $(h,\lambda,A)$ is a family of immersions $F$ with oriented orthonormal normal frames $m$ such that $g=I_2+h$, $\lambda$, $A$ are computed from $(F,m)$ as in Section~\ref{s2}. We collect the tangent and normal vectors in the frame matrix $\mathbf{M}:=(F_1,F_2,\nu_1,\nu_2)$; by \eqref{s4:struct}, $\pa_\alpha\mathbf{M}=\mathbf{M}\,\Omega_\alpha$ with a matrix $\Omega_\alpha$ whose entries are linear in $(\Gamma,\lambda,A)$ with coefficients depending on $g$. Hence two realizations of the same triple at one time differ by a rigid motion of $\mathbb{R}^4$. 

We call a realization \emph{normalized} if $F(0,0)=0$ and $\mathbf{M}(0,0)$ is the positive square root $P$ of its Gram matrix $\operatorname{diag}(g(0,0),I_2)$. 

Every realization can be normalized, and in only one way. Let $\mathbf{M}(0,0)=M$. Then $R:=PM^{-1}$ is orthogonal because $M^\top M=P^2$, and it has determinant one because both frames are oriented. Hence the rigid motion $x\mapsto R(x-F(0,0))$ normalizes the realization. Conversely, a rotation $R'$ with $R'M$ positive definite equals $R$ by the uniqueness of the polar decomposition.

\begin{proposition}[Limits of smooth solutions]\label{s4:prop:found}
Let $0<\delta\le\varrho<1/2$ and let $\mathbf{d}$ be a small admissible datum.
\begin{enumerate}
\item[(a)] Smooth admissible data are dense in the small admissible data, in the topology of $Y$. The set $\mathcal{L}(\mathbf{d})$ is nonempty, compact and connected in $C([0,1];Y)$, and every element has the initial value $\mathbf{d}$. If $\mathbf{d}_j\to\mathbf{d}$ in $Y$ and $\mathbf{s}_j\in\mathcal{L}(\mathbf{d}_j)$, then a subsequence of $(\mathbf{s}_j)$ converges in $C([0,1];Y)$ to an element of $\mathcal{L}(\mathbf{d})$. In particular (A1) holds at every regularity, and if (A2) holds for all small data then so does (A3). The last two statements of (a), which follow, are used only for Theorem~\ref{thm:C} and not in the proofs of Theorems~\ref{thm:A} and \ref{thm:B}. The set of small data for which (A2) holds is a dense $G_\delta$ set. If $\mathcal{L}(\mathbf{d})$ has more than one element, there are a time $t_*\in[0,1]$ and a real test function $\Phi_*\in C_c^\infty(\mathbb{R}^2)$ such that the pairing of $\Phi_*$ with one real component of $(h,\lambda,A)(t_*)$ takes all values of a nondegenerate interval on $\mathcal{L}(\mathbf{d})$.
\item[(b)] Every element of $\mathcal{L}(\mathbf{d})$ has a realization $(F,m)$ on $[0,1]\times\mathbb{R}^2$ with $F$, $\pa_xF$, $m$ continuous,
\[
  \|\pa_x^2F\|_{L^\infty_tH^{\varrho}}+\|\pa_xm\|_{L^\infty_tH^{\varrho}}+\|\pa_tF\|_{L^\infty_tL^2}\lesssim\varepsilon ,
\]
which solves \eqref{s4:flow}, for almost every $t$ almost everywhere in $x$, with $V^\gamma=g^{\alpha\beta}\Gamma^\gamma_{\alpha\beta}+W^\gamma$, and the equation $\pa_\alpha\nu_1\cdot\nu_2=A_\alpha$, $\pa_t\nu_1\cdot\nu_2=\nabla^\alpha A_\alpha+\mathcal{F}$ of the frame in the sense of distributions. If smooth admissible data $\mathbf{d}_j\to\mathbf{d}$ have solutions converging to this element in $C([0,1];Y)$, then the normalized realizations of these solutions converge to $(F,m)$ locally uniformly, together with $\pa_xF$; the whole sequence converges, by the uniqueness statement below. The initial value of $(F,m)$ is the normalized realization of $\mathbf{d}$. Two realizations with these properties of the same element of $\mathcal L(\mathbf d)$
which have the same initial value coincide.
\item[(c)] Let $(F,m)$ and $(\hat F,\hat m)$ be realizations as in (b) of two elements of $\mathcal{L}(\mathbf{d})$ with the same initial value. If the two families of surfaces coincide, in the sense that
\[
  F(t,x)=\hat F(t,\Xi(t,x)),\qquad\Xi=x+\eta,\quad\eta(0)=0,
\]
with $\eta\in L^\infty_tH^2\cap W^{1,\infty}_tL^2$, $D^2\eta\in L^\infty_tL^{p_\varrho}$, $D\eta$ continuous and $\|D\eta\|_{L^\infty}\le1/2$, then $\Xi=\mathrm{id}$, $m=\hat m$, and the two elements of $\mathcal{L}(\mathbf{d})$ are equal.
\item[(d)] If $\mathbf{d}$ is smooth, then $\mathcal{L}(\mathbf{d})$ consists of the smooth solution of Theorem~\ref{s2:thm:apriori}.
\end{enumerate}
\end{proposition}

Parts (a) and (b) form a compactness statement. Its nontrivial point is compactness on the whole plane and in the strong topology of $H^{\varrho}$, although waves of frequency $K$ travel with speed $2K$. It rests on an identity for the Gauss map (Lemma~\ref{s4:lem:gauss}). Part (d) is a weak-strong uniqueness statement, proved with the relative area of two surfaces. Part (c) says that the surface determines the gauge also at low regularity. It is proved by two parabolic equations for the change of coordinates and the angle between the frames. The proof of the proposition occupies the rest of this subsection.

\subsubsection{Products and uniform bounds}
\begin{lemma}\label{s4:lem:mult}
Let $0<\varrho<1$. For functions on $\mathbb{R}^2$,
\begin{equation}\label{s4:M1}
  \|fg\|_{H^{\varrho}}\lesssim\big(\|f\|_{L^\infty}+\|\pa_xf\|_{L^2}\big)\|g\|_{H^{\varrho}},\qquad
  \|fg\|_{H^{1+\varrho}}\lesssim\big(\|f\|_{L^\infty}+\|\pa_xf\|_{H^{\varrho}}\big)\|g\|_{H^{1+\varrho}} .
\end{equation}
If $\Psi$ is a smooth function on a neighbourhood of the closure of the range of a bounded function $f$ with $\pa_xf\in H^{\varrho}$, then $\|\Psi(f+g)-\Psi(f)\|_{H^{1+\varrho}}\lesssim\|g\|_{H^{1+\varrho}}$ for $\|g\|_{H^{1+\varrho}}$ small, with a constant depending on $\Psi$ and on $\|f\|_{L^\infty}+\|\pa_xf\|_{H^{\varrho}}$.
\end{lemma}
\begin{proof}
For the first bound decompose into dyadic pieces. Bound the finitely many low--low terms by $\|f\|_{L^\infty}\|g\|_{L^2}$ without using $f\in L^2$. The terms $f_{<k}g_k$ are bounded by $\|f\|_{L^\infty}$. For $f_kg_{<k}$, $k\ge1$, we use $\|g_{<k}\|_{L^\infty}\lesssim K^{1-\varrho}\|g\|_{H^{\varrho}}$ and obtain $K^{\varrho}\|f_kg_{<k}\|_{L^2}\lesssim K\|f_k\|_{L^2}\|g\|_{H^\varrho}$, which is square summable. The products $f_kg_{k'}$ with $|k-k'|\le2$ have frequencies $\lesssim K$, and $\sum_kK^{\varrho}\|f_kg_{k'}\|_{L^2}\lesssim\sum_kK\|f_k\|_{L^2}K^{\varrho}\|g_{k'}\|_{L^2}$ by Bernstein's inequality. The second bound follows by differentiating the product and applying the first to $f\pa_xg$ and to $g\,\pa_xf$, where $\|g\|_{L^\infty}+\|\pa_xg\|_{L^2}\lesssim\|g\|_{H^{1+\varrho}}$. The last claim follows from $\Psi(f+g)-\Psi(f)=\int_0^1D\Psi(f+sg)\,ds\cdot g$ and the two bounds.
\end{proof}

\emph{Uniform bounds.} Let $(h,\lambda,A)$ be the solution of Theorem~\ref{s2:thm:apriori} for a smooth small datum and $(F,m)$ its realization. By \eqref{s2:BA} and the embedding $\dot H^{1-\delta}\cap\dot H^{1+\delta}\subset L^\infty$, the metric is close to the identity, $F_\alpha$ and $m$ are bounded, and \eqref{s4:struct} gives $|\pa_x^2F|+|\pa_xm|\lesssim|\pa_xh|+|\lambda|+|A|$, so that these are in $L^\infty_tL^2_x$; then \eqref{s4:struct} and \eqref{s4:M1} give
\begin{equation}\label{s4:unif1}
  \|\pa^2_xF\|_{L^\infty_tH^{\varrho}}+\|\pa_xm\|_{L^\infty_tH^{\varrho}}\lesssim\varepsilon .
\end{equation}
In particular $\pa_x^2F,\pa_xm\in L^\infty_tL^{p_\varrho}_x$, and by Morrey's inequality $F_\alpha$ and $m$ are H\"older continuous of order $\varrho=1-2/p_\varrho$ in $x$, with seminorm $\lesssim\varepsilon$. Of the correction $W$ in \eqref{s2:gauge} we use only its form: by its definition in \cite[Lemma 6.3]{ZZ26} (recalled in \eqref{s7:W}), each covariant component of $W$ is a finite sum of expressions
\begin{equation}\label{s4:Wform}
  \sum_{\substack{j,j'\ge4\\|j-j'|\le4}}\ \sum_{4\le l\le j+4}2^{-j}\,P_l\,\Im\Big[\big(\mathcal{K}^{(1)}_j*\bar\lambda_{\mu\mu}\big)\big(\mathcal{K}^{(2)}_{j'}*\psi\big)\Big],
\end{equation}
where $\mathcal{K}^{(i)}_j(x)=2^{2j}\mathcal{K}^{(i)}(2^jx)$ with Schwartz functions $\mathcal{K}^{(i)}$ whose Fourier transforms are supported in an annulus, and $\bar\lambda_{\mu\mu}=\bar\lambda_{11}+\bar\lambda_{22}$. By Bernstein's inequality $2^{-j}\|(\mathcal{K}^{(1)}_j*f_1)(\mathcal{K}^{(2)}_{j'}*f_2)\|_{L^2}\lesssim\|\tilde P_jf_1\|_{L^2}\|\tilde P_{j'}f_2\|_{L^2}$ with slightly enlarged projections $\tilde P_j$, and the sum over $l$ is a difference of two operators $P_{\le l}$; summing over $j$ by the Cauchy--Schwarz inequality,
\begin{equation}\label{s4:Wbil}
  \|W\|_{L^2}\lesssim\|\lambda\|_{L^2}\|\psi\|_{L^2},\qquad\text{and }W_i\text{ is a bounded bilinear map }L^2\times L^2\to L^2 .
\end{equation}
Consequently $V=g^{\alpha\beta}\Gamma_{\alpha\beta}+W$ and the velocity \eqref{s4:flow} satisfy
\begin{equation}\label{s4:unif2}
  \|V\|_{L^\infty_tL^2_x}+\|\pa_tF\|_{L^\infty_tL^2_x}\lesssim\varepsilon,\qquad\sup_{0\le t\le1}\|F(t)-F(0)\|_{H^{2+\varrho}}\lesssim\varepsilon ,
\end{equation}
the last bound by integrating the velocity in time for the $L^2$ part and by \eqref{s4:unif1} for the second derivatives. Since $H^{2+\varrho}\subset C^1$, \emph{the surface stays in a $C^1$ neighbourhood of size $\varepsilon$ of its initial position during the whole time interval}. This uses that the time interval has length one and that $\lambda$ is small in $L^2$, not only in a homogeneous space.

\subsubsection{The Gauss map and tightness}
Let $\mathcal{G}:=(F_1\wedge F_2)/\sqrt{\det g}$ be the Gauss map of the surface, a unit vector in $\Lambda^2\mathbb{R}^4$ with its Euclidean inner product, and $\mathcal{G}_0=\mathcal{G}(0,\cdot)$.

\begin{lemma}[Gauss map identity]\label{s4:lem:gauss}
Let $F$ be a smooth solution of \eqref{s4:flow} and $\mathcal{T}^1:=\pa_tF\wedge F_2$, $\mathcal{T}^2:=F_1\wedge\pa_tF$. Then
\begin{equation}\label{s4:gauss}
  \pa_t\Big(\tfrac12\sqrt{\det g}\,|\mathcal{G}-\mathcal{G}_0|^2\Big)=\pa_\alpha\big(\mathcal{T}^\alpha\cdot(\mathcal{G}-\mathcal{G}_0)\big)+\mathcal{T}^\alpha\cdot\pa_\alpha\mathcal{G}_0 ,
\end{equation}
and $|\mathcal{T}|\lesssim|\pa_tF|$, $|\pa_x\mathcal{G}|\approx|\lambda|$.
\end{lemma}
\begin{proof}
By the equality of mixed derivatives,
\[
  \pa_t(F_1\wedge F_2)=\pa_1\pa_tF\wedge F_2+F_1\wedge\pa_2\pa_tF=\pa_\alpha\mathcal{T}^\alpha-\pa_tF\wedge\pa_1F_2-\pa_2F_1\wedge\pa_tF=\pa_\alpha\mathcal{T}^\alpha .
\]
Next, $\mathcal{T}^1\cdot(F_1\wedge F_2)=(\pa_tF\cdot F_1)g_{22}-(\pa_tF\cdot F_2)g_{12}=\det g\;V^1$, and similarly for $\mathcal{T}^2$, so that $\mathcal{T}^\alpha\cdot\mathcal{G}=\sqrt{\det g}\,V^\alpha$. In the proof of Lemma~\ref{s4:lem:mass} we saw that $\pa_t\sqrt{\det g}=\pa_\alpha(\sqrt{\det g}\,V^\alpha)$; this is where the flow enters. Since $|\mathcal{G}|=|\mathcal{G}_0|=1$, we have $\tfrac12\sqrt{\det g}\,|\mathcal{G}-\mathcal{G}_0|^2=\sqrt{\det g}-(F_1\wedge F_2)\cdot\mathcal{G}_0$, and therefore
\[
  \pa_t\Big(\tfrac12\sqrt{\det g}\,|\mathcal{G}-\mathcal{G}_0|^2\Big)=\pa_\alpha(\mathcal{T}^\alpha\cdot\mathcal{G})-\pa_\alpha\mathcal{T}^\alpha\cdot\mathcal{G}_0 ,
\]
which is \eqref{s4:gauss}. Finally, by \eqref{s4:struct} the tangential parts of $\pa_\gamma F_\alpha$ cancel against the derivative of $\sqrt{\det g}$, and
\[
  \pa_\gamma\mathcal{G}=(\det g)^{-1/2}\big(\Re(\lambda_{\gamma1}\bar m)\wedge F_2+F_1\wedge\Re(\lambda_{\gamma2}\bar m)\big),\qquad|\pa_\gamma\mathcal{G}|^2=g^{\alpha\beta}\Re(\lambda_{\gamma\alpha}\bar\lambda_{\gamma\beta}).\qedhere
\]
\end{proof}

The identity says that the tangent plane at a point $x$ far from the origin can turn in only two ways: through a flux of $\pa_tF$, which is bounded in $L^2$ by \eqref{s4:unif2}, or through the curvature of the initial surface near $x$. So high frequencies move fast, yet they cannot move the tangent planes at infinity.

\emph{Tightness.} Let $\mathbf{d}_j\to\mathbf{d}$ be smooth small data and consider their solutions; all bounds below are uniform in $j$, and we drop the index. We call a family of functions \emph{tight} in $L^2$ if its norms in $L^2(\{|x|>R\})$ tend to zero as $R\to\infty$, uniformly in the family and in $t\in[0,1]$. The data $(\pa_xh_0,\lambda_0,A_0)$ are tight because they converge in $L^2$. Let $\chi$ be a smooth function with $\chi=0$ for $|x|\le R$, $\chi=1$ for $2R\le|x|\le R'$, $\chi=0$ for $|x|\ge2R'$, and $|\pa_x\chi|\lesssim R^{-1}$. We integrate \eqref{s4:gauss} against $\chi^2$ over $[0,t]\times\mathbb{R}^2$. With $E:=\sup_t\|\chi(\mathcal{G}-\mathcal{G}_0)\|_{L^2}$ and \eqref{s4:unif2}, this gives
\[
  E^2\lesssim R^{-1}\|\pa_tF\|_{L^1_tL^2_x}E+\|\pa_tF\|_{L^1_tL^2_x}\|\pa_x\mathcal{G}_0\|_{L^2(|x|>R)}\lesssim R^{-1}E+\|\lambda_0\|_{L^2(|x|>R)} ,
\]
and letting $R'\to\infty$ we see that $\mathcal{G}-\mathcal{G}_0$ is tight in $L^2$. By Lemma~\ref{s4:lem:mult} and \eqref{s4:unif1}, $\pa_x\mathcal{G}$ is bounded in $L^\infty_tH^{\varrho}$; interpolating $\|\pa_x(\chi f)\|_{L^2}\lesssim\|\chi f\|_{L^2}^{\varrho/(1+\varrho)}\|\chi f\|_{H^{1+\varrho}}^{1/(1+\varrho)}$ for $f=\mathcal{G}-\mathcal{G}_0$ we conclude that $\pa_x\mathcal{G}$, hence $\lambda$, hence $\psi$ and $W$ (by \eqref{s4:Wbil} and a truncation of the kernels), are tight in $L^2$.
Indeed $W_i$ can first be truncated to a finite sum with uniformly small $L^2$ error by the $H^\varrho$ bounds on $\lambda,\psi$ and the proof of \eqref{s4:Wbil}. In each retained summand the tails of the input kernels are small in $L^2$, and those of the output kernel are small in $L^1$. Raising the index preserves tightness.

The remaining variables are parabolic, and their tightness follows from that of $\lambda$ by weighted energy estimates. For the displacement $q:=F-F(0)$ we have, from \eqref{s4:flow} and $g^{\alpha\beta}\pa_{\alpha\beta}F=\mathbf{H}+g^{\alpha\beta}\Gamma^\gamma_{\alpha\beta}F_\gamma$,
\begin{equation}\label{s4:eqdispl}
  \pa_tq-g^{\alpha\beta}\pa^2_{\alpha\beta}q=g^{\alpha\beta}\pa^2_{\alpha\beta}F(0)+J\mathbf{H}-\mathbf{H}+W^\gamma F_\gamma ,\qquad q(0)=0,
\end{equation}
where the right-hand side $f$ is tight in $L^2$ since $|D^2F(0)|\lesssim|Dh(0)|+|\lambda(0)|$. Integrating by parts against $\chi^2q$ and absorbing half the elliptic term gives
\[
 \frac{d}{dt}\|\chi q\|_2^2+c\|\chi Dq\|_2^2
 \lesssim (1+\|Dh\|_\infty^2)\|\chi q\|_2^2+R^{-2}\|q\|_2^2+\|\chi f\|_2^2 .
\]
By \eqref{s2:BA} the coefficient is integrable uniformly. Gronwall and interpolation with \eqref{s4:unif2} give tightness through two spatial derivatives. Thus $D^2F,Dh,V$ are tight in $L^2$. Since $|h-h(0)|\lesssim |Dq|$, this difference is tight in $L^2$ and by uniform H\"older continuity also in $L^\infty$. The initial metrics converge uniformly and $h(0)$ vanishes at infinity. Hence $g^{-1}-I$ has uniformly small supremum tails.

For $A$ write $g^{-1}D^2A=\Delta A+D((g^{-1}-I)DA)-Dg^{-1}DA$ with the indicated contracted indices. In Duhamel's formula for \eqref{s2:eqA}, after $P_{\le k}$ with $k$ fixed, the sources have the following bounds.
\begin{itemize}
\item Inside one derivative, $(g^{-1}-I)DA$ is tight in $L^2_tL^2_x$ and $\Gamma A$ in $L^2_tL^1_x$.
\item Quadratics in $\lambda,\psi$ with bounded metric factors are tight in $L^\infty_tL^1_x$. Keep the derivative and the double Riesz transforms in the kernel. The connection terms from expanding $\nabla_\gamma\Re(\lambda^\gamma_\alpha\bar\psi)$ are tight in $L^2_tL^1_x$ by $\Gamma\in L^2_tL^\infty_x$.
\item The remaining products $Dg^{-1}DA$, $Dg^{-1}\Im(\lambda^\gamma_\alpha\bar\lambda_{\sigma\gamma})$, $\Im(\lambda^\gamma_\alpha\bar\lambda_{\sigma\gamma})V^\sigma$ are tight in $L^2_tL^1_x$, by tightness of $Dh,V$ in $L^\infty_tL^2_x$ and the Ricci identity $\Im(\lambda^\gamma_\alpha\bar\lambda_{\sigma\gamma})=\pa_\alpha A_\sigma-\pa_\sigma A_\alpha\in L^2_{t,x}$.
\end{itemize}
Here tightness in a mixed norm means vanishing exterior norm uniformly in the sequence. On $0\le t\le1$, kernels of $P_{\le k}e^{t\Delta}$ with at most one derivative are compact families in $L^1$ and $L^2$, and after double Riesz transforms still in $L^2$ by Plancherel. For $L^2_x$ sources use the $L^1$ kernels, for $L^1_x$ sources the $L^2$ kernels. On $|x|>2R$ either the source or the kernel is evaluated outside $R$, so Young's inequality and time integration give uniform $L^2$ tightness of $P_{\le k}A$, including its initial term. The remaining tail is uniformly small by \eqref{s2:BA2}.

\subsubsection{Compactness: proof of (b) and of the first half of (a)}
Let $\mathbf{d}_j\to\mathbf{d}$ be smooth small data with solutions $(h_j,\lambda_j,A_j)$ and normalized realizations $(F_j,m_j)$. Four properties give compactness in $C([0,1];Y)$.

\emph{Uniform bounds}: \eqref{s2:BA}, \eqref{s4:unif1}, \eqref{s4:unif2}.

\emph{Uniformly small high frequencies.} By \eqref{s2:BA2} with $\sigma=\varrho-\delta$, $\|P_{>k}(\pa_xh_j,A_j,\lambda_j)\|^2_{L^\infty_tH^{\varrho}}\lesssim\sum_{k'>k}c^{(j)}_{k'}(\sigma)^2$, where $c^{(j)}$ is the envelope of $\mathbf{d}_j$. Since the data converge in $H^{\varrho}$, these tails tend to zero as $k\to\infty$ uniformly in $j$. This is the point where the precise form of the a priori bound, with the envelope of the data, is used.

\emph{Tightness}, proved above.

\emph{Equicontinuity in time.} By \eqref{s4:unif2}, $F_j-F_j(0)$ is uniformly Lipschitz in time with values in $L^2$ and bounded in $H^{2+\varrho}$, hence equicontinuous with values in $H^2$ and in $C^1$; so are $\pa_xh_j$ and $h_j-h_j(0)$ with values in $L^2$.

For the frame, differentiating the orthogonality relations gives $\pa_tm=-\I Bm-g^{\alpha\beta}(m\cdot\pa_\beta\pa_tF)F_\alpha$, whose right-hand side is bounded in $L^2_tH^{-1}$ on every ball (integrate by parts the derivative of $\pa_tF$; $B=\nabla^\alpha A_\alpha+\mathcal{F}$ is bounded in $L^2_t(L^2+L^{p_\varrho/2})$). The multipliers in front of $\pa_\beta\pa_tF$ are bounded with gradient in $L^{p_\varrho}$, so multiply $H^1$ into itself by $H^1\subset L^{2/\varrho}$. Also $L^{p_\varrho/2}\subset H^{-1}$ since $1<p_\varrho/2<2$.

Together with the uniform H\"older continuity in $x$, this makes $m_j$ equicontinuous in time, locally uniformly in $x$, and then $\lambda_j=m_j\cdot\pa^2_xF_j$ is equicontinuous with values in $L^2$ of every ball. For $A_j$ the same source bounds with $P_{\le k}$ and no heat evolution give $\|\pa_t P_{\le k}A_j\|_{L^2_tL^2_x}\le C_k$. The high tail is uniformly small.

By the theorems of Arzel\`a--Ascoli and Rellich on balls, and by tightness, a subsequence of $(\pa_xh_j,\lambda_j,A_j)$ and of $h_j-h_j(0)$ converges in $C([0,1];L^2)$; by the uniformly small high frequencies the first converges in $C([0,1];H^{\varrho})$. Since $h_j(0)$ converges in $\dot H^{1-\delta}$ and $h_j-h_j(0)$ converges in $L^2$ and is bounded in $\dot H^{1+\varrho}$, $h_j$ converges in $C([0,1];\dot H^{1-\delta}\cap\dot H^{1+\varrho})$. The low frequencies of $h$ in the homogeneous space are thus those of the data plus a correction which is compact in $L^2$.

For the same subsequence (after a further extraction) the normalized realizations converge locally uniformly together with $\pa_xF_j$ and $m_j$. The bounds of (b) hold for the limit, and the equations \eqref{s4:struct} pass to the limit. By \eqref{s4:Wbil}, $\psi_j$, $W_j$ and $V_j$ converge in $C_tL^2_x$. So \eqref{s4:flow} holds for the limit at almost every $t$, almost everywhere in $x$. The equation of the frame holds in the sense of distributions since $\pa_xA_j$ converges weakly in $L^2_{t,x}$ and $\mathcal{F}_j$ strongly in $C_tL^{p_\varrho/2}_x$. This proves (b).

\emph{Uniqueness of the realization.} Let $(F,m)$, $(\hat F,\hat m)$
be two realizations of the same triple with the same initial value. At each time they differ by a rigid motion,
$\hat F=\mathrm RF+\mathrm b$, $\hat m=\mathrm Rm$ with $\mathrm R(t)\in SO(4)$, $\mathrm b(t)\in\mathbb R^4$. Average $\mathbf M,\hat{\mathbf M}$ against the same smooth nonnegative bump of mass one on a small ball. By uniform spatial H\"older continuity and nondegeneracy the averages are invertible uniformly in $t$. They belong to $W^{1,2}_t$ by the local $L^2_tH^{-1}$ bound for their time derivatives. Their quotient gives $\mathrm R\in W^{1,2}_t$ and averaging the positions then gives $\mathrm b\in W^{1,2}_t$. Both satisfy \eqref{s4:flow} with the same $\psi$ and $V$, hence $\mathrm R'F+\mathrm b'=0$ and,
after differentiation in $x$, $\mathrm R^\top\mathrm R'F_\alpha=0$. Both satisfy $\pa_t\nu_1\cdot\nu_2=B$ with the same $B$, hence
$\mathrm R^\top\mathrm R'\nu_1\cdot\nu_2=0$. An antisymmetric matrix which annihilates the tangent plane maps the normal plane to
itself, and it vanishes if its only entry there vanishes. So $\mathrm R'=0$, $\mathrm b'=0$, and the two realizations coincide.

\emph{Convergence of the whole sequence.} Let smooth data $\mathbf{d}_j\to\mathbf{d}$ have solutions converging to $\mathbf{s}\in\mathcal{L}(\mathbf{d})$. By the compactness argument, and since the initial values converge by the paragraph \emph{Alignment} below, every subsequence of their normalized realizations has a further subsequence converging locally uniformly, with $\pa_xF_j$ and $m_j$, to a realization of $\mathbf{s}$ as in (b) whose initial value is the normalized realization of $\mathbf{d}$. By the uniqueness just proved all these limits are the same, so the whole sequence converges.

Given the density of smooth data, which is proved in the next paragraph, the same argument proves the statements of (a) on nonemptiness, compactness and sequential compactness. Indeed, if $\mathbf{d}_j\to\mathbf{d}$ and $\mathbf{s}_j\in\mathcal{L}(\mathbf{d}_j)$, choose smooth small data $\mathbf{d}'_j$ whose solutions $\mathbf{s}'_j$ satisfy $\|\mathbf{d}_j'-\mathbf{d}_j\|_Y+\|\mathbf{s}'_j-\mathbf{s}_j\|_{C([0,1];Y)}<1/j$, and apply the above to $\mathbf{d}'_j\to\mathbf{d}$. If every $\mathcal{L}(\mathbf{d})$ is a singleton, sequential compactness says precisely that the map $\mathbf{d}\mapsto\mathcal{L}(\mathbf{d})$ is continuous, which is (A3).

\subsubsection{The initial gauge: density of smooth data}
The following lemma produces admissible data from an immersion which is not in harmonic coordinates and Coulomb frame. Its first part is \cite[Proposition 4.2]{ZZ26} with the regularity $\varrho$ in place of $\delta$; we recall the equations because we need the continuity of the construction.

\begin{lemma}[Correction of the initial gauge]\label{s4:lem:correct}
There is $c_0>0$ such that the following holds. Let $\hat F:\mathbb{R}^2\to\mathbb{R}^4$ be an immersion of class $C^1$ with a frame $\hat m$, whose gauge triple satisfies
\[
  \hat N:=\|\hat h\|_{\dot H^{1-\delta}\cap\dot H^{1+\varrho}}+\|(\hat\lambda,\hat A)\|_{H^{\varrho}}\le c_0 .
\]
\emph{(i)} There are a unique map $\Xi_0=x+\eta_0$ and a unique real function $\varphi_0$ with $\eta_0(0)=0$, $\varphi_0(0)=0$ and
\[
  \|\pa_x\eta_0\|_{\dot H^{1-\delta}\cap\dot H^{1+\varrho}}+\|\pa_x\varphi_0\|_{H^{\varrho}}\lesssim\hat N,
\]
such that $F:=\hat F\circ\Xi_0^{-1}$ with the frame $m:=(e^{-\I\varphi_0}\hat m)\circ\Xi_0^{-1}$ satisfies \eqref{s2:initialgauge}. Its triple $\mathbf{d}$ is an admissible datum with $\|\mathbf{d}\|_Y\lesssim\hat N$.

\emph{(ii)} If $\pa_x^2\hat F\in H^k$ for every $k$, then $\mathbf{d}$ is smooth.

\emph{(iii)} If $(\hat F_j,\hat m_j)$ converge to $(\hat F,\hat m)$ locally uniformly together with $\pa_x\hat F_j$, and their triples converge in $Y$, then $\mathbf{d}_j\to\mathbf{d}$ in $Y$, $\Xi_{0,j}\to\Xi_0$ locally in $C^1$ and $\varphi_{0,j}\to\varphi_0$ locally uniformly.
\end{lemma}
\begin{proof}
Let $\hat D:=\sqrt{\det\hat g}\,\hat g^{-1}$. The functions $x^\gamma+\eta^\gamma_0$ are harmonic for $\hat g$ if and only if $\operatorname{div}\big(\hat D(e_\gamma+\pa_x\eta_0^\gamma)\big)=0$, and the frame $e^{-\I\varphi_0}\hat m$, whose connection is $\hat A+\pa_x\varphi_0$, is in the Coulomb gauge if and only if $\operatorname{div}\big(\hat D(\hat A+\pa_x\varphi_0)\big)=0$. Both equations have the form $\operatorname{div}(\hat D\mathrm{v})=-\operatorname{div}\mathrm{b}$ for a gradient field $\mathrm{v}$, with $\mathrm{b}=(\hat D-I)e_\gamma$ and $\mathrm{b}=\hat D\hat A$ respectively, and are solved as the fixed point of
\[
  \mathrm{v}=-\pa_x\Delta^{-1}\operatorname{div}\big(\mathrm{b}+(\hat D-I)\mathrm{v}\big).
\]
This is a contraction in $\dot H^{1-\delta}\cap\dot H^{1+\varrho}$ for the first equation, because this space is an algebra contained in $L^\infty$ \cite[Section 4]{ZZ26} and $\hat D-I$ is small in it, and in $H^{\varrho}$ for the second, by \eqref{s4:M1}. The map $\Xi_0$ is bi-Lipschitz since $\|\pa_x\eta_0\|_{L^\infty}\lesssim\hat N$. The new triple is
\[
  g=\big(\Theta^\top\hat g\,\Theta\big)\circ\Xi_0^{-1},\qquad\lambda=\big(e^{-\I\varphi_0}\Theta^\top\hat\lambda\,\Theta\big)\circ\Xi_0^{-1},\qquad A=\big(\Theta^\top(\hat A+\pa_x\varphi_0)\big)\circ\Xi_0^{-1},
\]
with $\Theta:=(I+\pa_x\eta_0)^{-1}$. Before the composition these are bounded in the respective spaces by the algebra property and by \eqref{s4:M1}, where $\|e^{-\I\varphi_0}\|_{L^\infty}+\|\pa_xe^{-\I\varphi_0}\|_{L^2}\le1+\|\pa_x\varphi_0\|_{L^2}$. The composition with a bi-Lipschitz map is bounded on $L^2$ and on $\dot H^{s}$, $0<s<1$, as one sees from the expression of the norm as a double integral of difference quotients; for $\dot H^{1+\varrho}$ one differentiates first. This gives (i).

For (ii) we show by induction on $k$ that both corrections have all derivatives in $L^2$. The coefficient $\hat D$ is smooth, with all positive derivatives in every $H^k$, but the preliminary frame $\hat m$ may still be rough. We therefore work with the connection of the corrected frame, $c:=\hat A+\pa_x\varphi_0$.

\emph{The curl.} The curl of $c$ belongs to every $H^k$ by \eqref{s2:constraints}. Indeed the imaginary contraction in that identity pairs the normal projections of second derivatives of $\hat F$ by the oriented area form of the normal plane, and this does not depend on the frame. The identity holds in the weak sense, as one sees by comparison on balls with a smooth normal frame. The fields $\pa_x\eta_0^\gamma$ are gradients, so their curl vanishes.

\emph{The divergence.} The two fields $z=c$ and $z=\pa_x\eta_0^\gamma$ lie in $L^2$ and $L^\infty$, respectively. They satisfy
\[
  \operatorname{div}z=-\operatorname{div}\big((\hat D-I)z+b\big),\qquad\text{with }b=0\text{ for }z=c\text{ and }b=(\hat D-I)e_\gamma\text{ for }z=\pa_x\eta_0^\gamma .
\]

\emph{The induction.} For $z=\pa_x\eta_0^\gamma$ the first derivative is already in $L^2$, by (i). For $z=c$ we start with a first difference quotient of $z$ itself. Assume now that $D^kz\in L^2$, and let $f$ be a first difference quotient of $D^kz$. We apply the elementary bound
\[
  \|f\|_{L^2}\le\|\operatorname{div}f\|_{\dot H^{-1}}+\|\operatorname{curl}f\|_{\dot H^{-1}} .
\]
The curl term is bounded by $\|D^k\operatorname{curl}z\|_{L^2}$, which is finite by the paragraph on the curl. In the divergence term we differentiate the equation above. The term in which all derivatives and the difference fall on $z$ is at most $\|\hat D-I\|_{L^\infty}\|f\|_{L^2}$, and it is absorbed because $\|\hat D-I\|_{L^\infty}<1/2$. Every other term has a positive derivative or difference on the coefficient $\hat D$ or on $b$, which lie in $L^2\cap L^\infty$, and at most $k$ derivatives on $z$, which are in $L^2$ by the induction hypothesis. Hence $\|f\|_{L^2}$ is bounded uniformly in the step of the quotient, and $D^{k+1}z\in L^2$. This completes the induction.

\emph{Conclusion.} The corrected frame is smooth by the spatial frame equations, with positive derivatives in every $H^k$. The same holds for the derivative of the inverse coordinate map $\Xi_0^{-1}$: we differentiate the identity $D(\Xi_0^{-1})=(D\Xi_0)^{-1}\circ\Xi_0^{-1}$ and change variables.

For (iii), subtraction in the two contractions gives norm convergence of the gradients. The potentials converge locally uniformly by their normalization and Morrey's inequality, and the inverse maps converge in $C^1$ locally. Composition on $L^2,\dot H^{1-\delta},H^\varrho$ converges strongly by uniform boundedness and convergence on compactly supported smooth functions in $H^1$. For $\dot H^{1+\varrho}$ first differentiate the input and multiply by $\Theta$ before composition. Phase multiplication on $H^\varrho$ has uniform bounds and converges on compactly supported smooth functions in $H^1$ by local uniform convergence and convergence of phase gradients in $L^2$. Density proves the assertion.
\end{proof}

\emph{Alignment.} If $\mathbf{d}_j\to\mathbf{d}$ in $Y$, the normalized realizations $(F_{0,j},m_{0,j})$ of $\mathbf{d}_j$ converge to that of $\mathbf{d}$: locally uniformly together with $\pa_xF_{0,j}$, and $\pa_x^2F_{0,j}$, $\pa_xm_{0,j}$ converge in $H^{\varrho}$. Indeed the frame matrices solve $\pa_\alpha\mathbf{M}_j=\mathbf{M}_j\Omega_{\alpha,j}$ with $\Omega_{\alpha,j}\to\Omega_\alpha$ in $H^{\varrho}$, they are uniformly H\"older continuous and coincide at the origin up to $o(1)$; every locally uniform limit of a subsequence solves the limiting system with the same value at the origin, and is therefore $\mathbf{M}$. Multiplication by $\mathbf{M}_j$ is uniformly bounded on $H^{\varrho}$ by \eqref{s4:M1} and converges strongly, which gives the convergence of $\pa_x\mathbf{M}_j$ in $H^{\varrho}$.

\emph{Regularization.} Let $\mathbf{d}$ be a small admissible datum with normalized realization $(F_0,m_0)$, let $P_{\le s}$, $s\in[0,\infty)$, be the Fourier multiplier with symbol $\chi(2^{-s}\xi)$ for a fixed smooth $\chi$ which equals one near the origin, and let $\hat m_s$ be the frame obtained by projecting $m_0$ to the normal planes of $P_{\le s}F_0$ and orthonormalizing. By Plancherel's theorem $\|\pa_x(P_{\le s}-1)F_0\|_{H^{1+\varrho}}\lesssim\|\pa_x^2F_0\|_{H^{\varrho}}\lesssim\varepsilon$ uniformly in $s$, and this norm tends to zero as $s\to\infty$. By Lemma~\ref{s4:lem:mult} the triple of $(P_{\le s}F_0,\hat m_s)$ differs from $\mathbf{d}$ by $O(\varepsilon)$ in $H^{1+\varrho}\times H^{\varrho}\times H^{\varrho}$, and by $o(1)$ as $s\to\infty$. We define
\begin{equation}\label{s4:Rs}
  R_s\mathbf{d}:=\text{the datum given by Lemma~\ref{s4:lem:correct} for }(P_{\le s}F_0,\hat m_s).
\end{equation}
It is a smooth admissible datum with $\|R_s\mathbf{d}\|_Y\lesssim\varepsilon$. Since $(F_0,m_0)$ itself satisfies \eqref{s2:initialgauge}, the uniqueness in Lemma~\ref{s4:lem:correct}(i) and part (iii) give $R_s\mathbf{d}\to\mathbf{d}$ in $Y$ as $s\to\infty$. This proves the density of smooth data. More generally, by the alignment property and Lemma~\ref{s4:lem:correct}(iii),
\begin{equation}\label{s4:Rscont}
  R_{s_j}\mathbf{d}_j\to R_s\mathbf{d}\quad\text{if }\mathbf{d}_j\to\mathbf{d},\ s_j\to s<\infty,\qquad R_{s_j}\mathbf{d}_j\to\mathbf{d}\quad\text{if }\mathbf{d}_j\to\mathbf{d},\ s_j\to\infty .
\end{equation}

\subsubsection{A normal chart for all times}
\begin{lemma}\label{s4:lem:chart}
Let $(F_0,m_0)$ be the normalized realization of a small admissible datum. Let $\rho$ be a smooth even nonnegative function of integral one supported in the unit ball. Put $F_*:=\rho*F_0$, let $\nu^*_1$ be the normalized projection of $\rho*\nu_{0,1}$ to the normal plane of $F_*$, and $\nu^*_2:=J\nu^*_1$. Then:

\emph{(i)} $\|F_*-F_0\|_{C^1}+\|F_*-F_0\|_{H^2}+\|D^k(DF_*,\nu^*)\|_{L^\infty}\lesssim_k\varepsilon$ for $k\ge1$, and \eqref{s4:chart} is a normal chart whose constants $c_*$, $C_*$ are absolute.

\emph{(ii)} There is an absolute constant $c_1>0$ such that for every $G\in C^1(\mathbb{R}^2;\mathbb{R}^4)$ with $\|G-F_*\|_{C^1}\le c_1$ there are a unique bi-Lipschitz map $\Xi=x+\eta$ and a unique height $u$ with
\begin{equation}\label{s4:inchart}
  G(x)=\Phi\big(\Xi(x),u(\Xi(x))\big),\qquad\|\eta\|_{C^1}+\|u\|_{C^1}\lesssim\|G-F_*\|_{C^1}\le c_*/2 .
\end{equation}
Moreover $(\eta,u\circ\Xi)(x)=\mathfrak{B}\big(x,G(x)-F_*(x)\big)$ for a function $\mathfrak{B}(x,\cdot)$ which is smooth with bounded derivatives on a ball of radius $c_1$ and vanishes at the origin.

\emph{(iii)} If $(F,m)$ has the regularity and normal velocity of Proposition~\ref{s4:prop:found}(b), with $F(0)-F_0\in H^2$ and $\sup_t\|F(t)-F_*\|_{C^1}\le c_1$, then its height $u$ and shift $\eta$ belong to $L^\infty_tH^2\cap W^{1,\infty}_tL^2$, $D^2u,D^2\eta\in L^\infty_tL^{p_\varrho}$, they are continuous in $C^1$, and $u$ solves \eqref{s4:chartgraph} for almost every $t$, almost everywhere in $x$. If $F$ is smooth with $\pa_x^2F,\pa_tF\in C_tH^k$ for all $k$, then $u,\pa_tu\in C_tH^k$ for all $k$.
\end{lemma}
\begin{proof}
(i) Since $\rho$ is even, $F_*-F_0=\int\rho(y)\big(F_0(\cdot-y)-F_0+y\cdot DF_0\big)dy$, which is bounded by the H\"older seminorm of $DF_0$ in the supremum norm and by $\|D^2F_0\|_{L^2}$ in $L^2$. The derivatives are treated in the same way. Derivatives of order $k\ge1$ of $\rho*DF_0$ and $\rho*m_0$ are bounded by the H\"older seminorms, which are $\lesssim\varepsilon$ by \eqref{s4:unif1} at $t=0$. Projection and normalization are smooth operations on uniformly nondegenerate frames.

(ii) For fixed $x$ we solve $\Phi(x+\eta,\zeta)=G(x)$ for $(\eta,\zeta)\in\mathbb{R}^4$ near zero. The map $(\eta,\zeta)\mapsto\Phi(x+\eta,\zeta)-F_*(x)$ vanishes at the origin, its derivative there is the frame matrix $(\pa_1F_*,\pa_2F_*,\nu^*_1,\nu^*_2)(x)$, which is invertible with absolute bounds, and its second derivatives are $O(\varepsilon)$ by (i). The inverse function theorem with uniform constants gives a unique small solution $(\eta,\zeta)=\mathfrak{B}(x,G(x)-F_*(x))$. Differentiating in $x$ we get $|D\eta|+|D\zeta|\lesssim\|G-F_*\|_{C^1}$, so $\Xi$ is a bi-Lipschitz map of the plane onto itself, and we set $u:=\zeta\circ\Xi^{-1}$. No tubular neighbourhood of the surface $F_*$ in $\mathbb{R}^4$ is needed: the point $G(x)$ is represented in the chart near the parameter $x$.

(iii) The regularity follows from the formula $(\eta,\zeta)=\mathfrak{B}(x,F-F_*)$, \eqref{s4:unif1}, \eqref{s4:unif2} and the chain rule for Sobolev functions under bi-Lipschitz changes of variables; $F(t)-F_*\in H^2$ because $F(t)-F(0)$, $F(0)-F_0$ and $F_0-F_*$ are. The surface $x'\mapsto\Phi(x',u(t,x'))$ is a reparametrization of $F(t,\cdot)$, the two velocities differ by a tangent vector, and the mean curvature vector does not depend on the parametrization; hence \eqref{s4:flow} for $F$ gives $L_u\pa_tu=J\mathbf{H}[F_u]$, which is \eqref{s4:chartgraph}.
More explicitly, $F(t)-F_*$ is continuous in $C^1$ by interpolation of its Lipschitz time bound in $L^2$ with its uniform $H^{2+\varrho}$ bound. At fixed chart point the velocity of the height is
\[
 \pa_tu=(\pa_t\zeta-(Du\circ\Xi)\pa_t\eta)\circ\Xi^{-1}.
\]
Indeed one may smooth $\eta,\zeta$ in time, differentiate the identity $\zeta=u\circ\Xi$, and pass to the limit. The derivatives in time converge in $L^2_{t,x}$, the first spatial derivatives converge locally uniformly, and composition in $L^2_{t,x}$ converges strongly by approximation with smooth compactly supported functions and the uniform Jacobian bounds. The same proof gives the time chain rule for the positions used below.
\end{proof}

By \eqref{s4:unif2} and (i), every realization as in Proposition~\ref{s4:prop:found}(b) with $F(0)-F_0\in H^2$ whose initial value is within $c_1/2$ of $F_0$ in $C^1$ satisfies the hypothesis of (iii) on the whole interval $[0,1]$, if $\varepsilon$ is small.
The conclusion also applies after a fixed smooth relabeling with bounded inverse Jacobian and bounded first and second derivatives, provided the initial $H^2$ and $C^1$ conditions hold after relabeling.

\subsubsection{Equal surfaces have equal gauge components: proof of (c)}
\emph{Idea.} The two frames differ by a rotation, $m=e^{\I\varphi}\hat m(\Xi)$. The gauge conditions \eqref{s2:gauge} for both solutions turn into a parabolic equation for $\eta$ and one for $\varphi$, with zero initial values. Their right-hand sides are differences of the \emph{nonlocal} corrections $W$ and $\mathcal{F}$ evaluated in the two coordinate systems. They are not tensors, but a commutator estimate shows that the difference is controlled by $\eta$ and $\varphi$ themselves, in norms which are just subcritical for the parabolic energy; then Gronwall's inequality applies.

\emph{Step 1: relations.} Both $m$ and $\hat m\circ\Xi$ are oriented orthonormal frames of the same normal planes, so $m=e^{\I\varphi}\hat m(\Xi)$ with a continuous real function $\varphi$ on $[0,1]\times\mathbb{R}^2$, $\varphi(0)=0$. Differentiating $F=\hat F\circ\Xi$ and the frame we find
\begin{equation}\label{s4:rel}
  g=\Xi^*\hat g,\qquad\lambda_{ij}=e^{\I\varphi}\hat\lambda_{\mu\nu}(\Xi)\pa_i\Xi^\mu\pa_j\Xi^\nu,\qquad\psi=e^{\I\varphi}\hat\psi(\Xi),\qquad A=\Xi^*\hat A-D\varphi ,
\end{equation}
and, from $\pa_t\nu_1\cdot\nu_2=B$,
\begin{equation}\label{s4:relB}
  B=\hat B(\Xi)+\hat A_\mu(\Xi)\pa_t\eta^\mu-\pa_t\varphi .
\end{equation}
\emph{Step 2: the two equations.} The velocities satisfy $\pa_tF=(\pa_t\hat F)(\Xi)+\hat F_\mu(\Xi)\pa_t\eta^\mu$. The normal parts agree, and the tangential parts give $\pa_i\Xi^\mu V^i=\hat V^\mu(\Xi)+\pa_t\eta^\mu$. Projecting $\pa_{ij}(\hat F\circ\Xi)$ to the tangent plane gives the transformation law $\Gamma^l_{ij}\pa_l\Xi^\mu=\pa_{ij}\Xi^\mu+\hat\Gamma^\mu_{\alpha\beta}(\Xi)\pa_i\Xi^\alpha\pa_j\Xi^\beta$; contracting with $g^{ij}$ and using $g^{ij}\pa_i\Xi^\alpha\pa_j\Xi^\beta=\hat g^{\alpha\beta}(\Xi)$ we get $g^{ij}\Gamma^l_{ij}\pa_l\Xi^\mu=g^{ij}\pa_{ij}\eta^\mu+(\hat g^{\alpha\beta}\hat\Gamma^\mu_{\alpha\beta})(\Xi)$. Inserting $V=g\Gamma+W$ for both solutions,
\begin{equation}\label{s4:etaeq}
  \pa_t\eta^\mu-g^{ij}\pa_{ij}\eta^\mu=\pa_i\Xi^\mu W^i-\hat W^\mu(\Xi)=:\mathcal{P}^\mu ,
\end{equation}
where $W^i=g^{ik}W_k$ and \eqref{s4:Wform} is the formula for $W_k$.
By the same transformation law the divergence is covariant, $\nabla^i(\Xi^*\hat A)_i=(\hat\nabla^\mu\hat A_\mu)(\Xi)$, so that $\nabla^iA_i=(\hat\nabla^\mu\hat A_\mu)(\Xi)-\Delta_g\varphi$ by \eqref{s4:rel}. Inserting $B=\nabla^iA_i+\mathcal{F}$ for both solutions in \eqref{s4:relB},
\begin{equation}\label{s4:phieq}
  \pa_t\varphi-\Delta_g\varphi=\hat A_\mu(\Xi)\,\pa_t\eta^\mu+\hat{\mathcal{F}}(\Xi)-\mathcal{F} .
\end{equation}
At the regularity of (b) these computations are justified as follows. The relations \eqref{s4:rel} hold by the chain rule in $W^{2,p_\varrho}_{\mathrm{loc}}$; they give $D\varphi\in L^\infty_tL^2$ and, with $\pa_xA,\pa_x\hat A\in L^2_{t,x}$ and $\hat A\in L^2_tL^\infty$, $D^2\varphi\in L^2_{t,x}$.

To justify \eqref{s4:relB}, the adjoint of composition with $\Xi$ on a test $v$ is $(v/\det D\Xi)\circ\Xi^{-1}$, bounded on $H^1$ by $D^2\eta\in L^{p_\varrho}$ and the multiplier bound in (b). Smoothing $\hat m$ in space and time and passing to the limit locally gives
\[
  \pa_t(\hat m\circ\Xi)=(\pa_t\hat m)\circ\Xi+(D\hat m\circ\Xi)\pa_t\eta
\]
in distributions. The first term converges in $L^2_tH^{-1}_{\rm loc}$, the second in $L^2_tL^{2/(2-\varrho)}_{\rm loc}$ by H\"older. Both frames lie locally in $L^2_tH^1$ with derivatives in $L^2_tH^{-1}$, so the product rule for $\Lambda=\tfrac12m\cdot\overline{\hat m\circ\Xi}$ follows by time smoothing in these dual spaces. The tangential terms vanish by orthogonality, giving
\[
 \pa_t\Lambda=\I\Lambda\big(\hat B(\Xi)+\hat A_\mu(\Xi)\pa_t\eta^\mu-B\big).
\]
The parenthesis belongs to $L^2_t(L^2+L^{p_\varrho/2})$ since $\hat A\in L^2_tL^\infty_x$. Almost every spatial point thus has an absolutely continuous path with this angular velocity. The continuous lift initialized at zero gives \eqref{s4:relB}. Integration gives $\varphi\in C_tH^{-1}$, hence $\varphi\in C_tL^2\cap L^2_tH^2$ by the gradient and second derivative bounds.

\emph{Step 3: commutators with a change of variables.}

\begin{lemma}\label{s4:lem:riesz}
Let $\Xi=x+\eta$ be a $C^1$ diffeomorphism of $\mathbb{R}^2$ with $\|D\eta\|_{L^\infty}\le1/2$, and let $q_\varrho'=2/(2-\varrho)$ be the exponent dual to $q_\varrho$.

\emph{(i)} For the double Riesz transforms $\mathscr{R}_i\mathscr{R}_j$,
\begin{equation}\label{s4:riesz}
  \big\|(\mathscr{R}_i\mathscr{R}_jf)\circ\Xi-\mathscr{R}_i\mathscr{R}_j(f\circ\Xi)\big\|_{L^{q'_\varrho}}\lesssim\|D\eta\|_{L^{q_\varrho}}\|f\|_{L^{p_\varrho/2}} .
\end{equation}

\emph{(ii)} Let $\mathcal{K}_j(x)=2^{2j}\mathcal{K}(2^jx)$ with a Schwartz function $\mathcal{K}$, and let $\mathcal{K}_j^\Xi f:=\big(\mathcal{K}_j*(f\circ\Xi^{-1})\big)\circ\Xi$. Then
\begin{equation}\label{s4:kernel}
  \big\|(\mathcal{K}_j^\Xi-\mathcal{K}_j*)f\big\|_{L^2}\lesssim\|D\eta\|_{L^{q_\varrho}}\min\Big(\|f\|_{L^{p_\varrho}},\ 2^{(1-\varrho)j}\|f\|_{L^{p_\varrho/2}}\Big).
\end{equation}
\end{lemma}
\begin{proof}
Note the relations $1/q_\varrho'=1/q_\varrho+2/p_\varrho$ and $1/2=1/q_\varrho+1/p_\varrho$.

(i) Let $f$ be smooth with compact support, $\mathrm{U}:=\pa_x\Delta^{-1}f$ and $\mathrm{U}':=\pa_x\Delta^{-1}(f\circ\Xi)$, so that $\operatorname{div}\mathrm{U}=f$, $\operatorname{div}\mathrm{U}'=f\circ\Xi$ and both fields are curl-free. The field $\mathrm{G}:=\mathrm{U}\circ\Xi-\mathrm{U}'$ satisfies
\[
  \operatorname{div}\mathrm{G}=(\pa_\mu \mathrm{U}^i)(\Xi)\,\pa_i\eta^\mu,\qquad\operatorname{curl}\mathrm{G}=(\pa_\mu \mathrm{U}^2)(\Xi)\,\pa_1\eta^\mu-(\pa_\mu \mathrm{U}^1)(\Xi)\,\pa_2\eta^\mu ,
\]
because the terms without $\eta$ are $(\operatorname{div}\mathrm{U})(\Xi)-f\circ\Xi=0$ and $(\operatorname{curl}\mathrm{U})(\Xi)=0$. By H\"older's inequality and the boundedness of the Riesz transforms on $L^{p_\varrho/2}$, both are bounded in $L^{q'_\varrho}$ by $\|D\eta\|_{L^{q_\varrho}}\|f\|_{L^{p_\varrho/2}}$. The gradient of $\mathrm{G}$ is recovered from its divergence and curl by Riesz transforms (there is no harmonic part since $D\mathrm{G}\in L^{p_\varrho/2}$), so $\|D\mathrm{G}\|_{L^{q'_\varrho}}$ has the same bound. Finally $D\mathrm{G}=(D\mathrm{U})(\Xi)(I+D\eta)-D\mathrm{U}'$, and $D\mathrm{U}=-(\mathscr{R}_i\mathscr{R}_jf)_{ij}$, so the left-hand side of \eqref{s4:riesz} is bounded by $\|D\mathrm{G}\|_{L^{q'_\varrho}}+\|(D\mathrm{U})(\Xi)D\eta\|_{L^{q'_\varrho}}$. The general case follows by density.

(ii) The operator $\mathcal{K}^\Xi_j$ has the kernel $\mathcal{K}_j(\Xi(x)-\Xi(y))\det D\Xi(y)$. Since $|\eta(x)-\eta(y)|\le\tfrac12|x-y|$, the mean value theorem and $|\det D\Xi-1|\lesssim|D\eta|$ give, with $z=x-y$ and any $n$,
\[
  \big|\mathcal{K}_j(\Xi(x)-\Xi(y))\det D\Xi(y)-\mathcal{K}_j(x-y)\big|\lesssim_n2^{2j}\langle2^jz\rangle^{-n}\Big(|D\eta(x-z)|+\int_0^1|D\eta(x-sz)|\,ds\Big).
\]
For the first bound of \eqref{s4:kernel} we use Minkowski's inequality in $z$ and $s$ and H\"older's inequality $\|D\eta(\cdot-sz)f(\cdot-z)\|_{L^2}\le\|D\eta\|_{L^{q_\varrho}}\|f\|_{L^{p_\varrho}}$. In the same way the operator maps $L^{p_\varrho/2}$ to $L^{q'_\varrho}$ with norm $\lesssim\|D\eta\|_{L^{q_\varrho}}$. It maps $L^{p_\varrho/2}$ to $L^\infty$ with norm $\lesssim2^{(2-\varrho)j}\|D\eta\|_{L^{q_\varrho}}$: apply H\"older's inequality in $z$ with the exponents $q_\varrho$, $q_\varrho$, $p_\varrho/2$ to the three factors $2^{2j}\langle2^jz\rangle^{-n}$, $D\eta(x-sz)$, $f(x-z)$, and note that $\|D\eta(x-s\,\cdot)\|_{L^{q_\varrho}}=s^{-\varrho}\|D\eta\|_{L^{q_\varrho}}$ is integrable in $s$. Interpolating between $L^{q'_\varrho}$ and $L^\infty$ gives the second bound, with the factor $2^{(2-\varrho)j(1-q'_\varrho/2)}=2^{(1-\varrho)j}$.
\end{proof}

\emph{Step 4: bounds for the right-hand sides.} We claim that at every time
\begin{equation}\label{s4:Pbound}
  \|\mathcal{P}\|_{L^2}+\|\hat{\mathcal{F}}(\Xi)-\mathcal{F}\|_{L^{q'_\varrho}}\lesssim\|D\eta\|_{L^{q_\varrho}}+\|\varphi\|_{L^{q_\varrho}} ,
\end{equation}
with a constant depending on the bounds of $\lambda,\hat\lambda$ in $L^{p_\varrho}$ (which hold by $H^{\varrho}\subset L^{p_\varrho}$). For $\mathcal{F}$ recall its formula in Section~\ref{s2}: it is $\tfrac12|\psi|^2$, which transforms exactly by \eqref{s4:rel}, plus double Riesz transforms of the quadratic expressions $\mathcal{Q}=\Re(\lambda^\gamma_\alpha\bar\psi)$, $\Im(\lambda^\gamma_\alpha\bar\lambda^\sigma_\gamma)$. In these the phase $e^{\I\varphi}$ cancels, and by \eqref{s4:rel} $|\mathcal{Q}-\hat{\mathcal{Q}}(\Xi)|\lesssim|D\eta||\hat\lambda(\Xi)|^2$ for each component. Writing
\[
  \mathscr{R}_i\mathscr{R}_j\mathcal{Q}-(\mathscr{R}_i\mathscr{R}_j\hat{\mathcal{Q}})(\Xi)=\mathscr{R}_i\mathscr{R}_j\big(\mathcal{Q}-\hat{\mathcal{Q}}(\Xi)\big)+\big[\mathscr{R}_i\mathscr{R}_j(\hat{\mathcal{Q}}\circ\Xi)-(\mathscr{R}_i\mathscr{R}_j\hat{\mathcal{Q}})\circ\Xi\big],
\]
the first term is bounded in $L^{q'_\varrho}$ by H\"older's inequality and the second by \eqref{s4:riesz}, both by $\|D\eta\|_{L^{q_\varrho}}\|\hat\lambda\|^2_{L^{p_\varrho}}$.

For $\mathcal{P}$ we use the form \eqref{s4:Wform} of $W$, with inputs $f_1=\bar\lambda_{\mu\mu}$ and $f_2=\psi$. The function $\hat W(\Xi)$ is given by the same formula with the inputs $\hat f_i\circ\Xi$ and with each of the three operators $\mathcal{K}^{(1)}_j*$, $\mathcal{K}^{(2)}_{j'}*$, $P_l$ replaced by its conjugate with $\Xi$ as in Lemma~\ref{s4:lem:riesz}(ii). By \eqref{s4:rel} and $|e^{\I\varphi}-1|\le|\varphi|$ we have $|f_i-\hat f_i(\Xi)|\lesssim(|\varphi|+|D\eta|)|\hat\lambda(\Xi)|$, hence
\[
  \|f_i-\hat f_i\circ\Xi\|_{L^2}\lesssim\big(\|\varphi\|_{L^{q_\varrho}}+\|D\eta\|_{L^{q_\varrho}}\big)\|\hat\lambda\|_{L^{p_\varrho}} .
\]
Here the phases do not cancel, because the two inputs are evaluated at different points; this is why $\varphi$ appears in \eqref{s4:Pbound}. We replace the inputs and the operators one at a time. Consider first an error in an input, or in one of the two inner operators (first bound of \eqref{s4:kernel}). This error is small in $L^2$ and the other factor is bounded in $L^{p_\varrho}$, so their product is in $L^{q'_\varrho}$. The operator $P_l$ then maps $L^{q'_\varrho}$ to $L^2$ with norm $2^{(1-\varrho)l}$. The error in the outer operator is estimated by the second bound of \eqref{s4:kernel} applied to the product, which is in $L^{p_\varrho/2}$. Altogether
\[
  \|W-\hat W(\Xi)\|_{L^2}\lesssim\sum_{j\ge4}2^{-j}\sum_{4\le l\le j+4}2^{(1-\varrho)l}\big(\|\varphi\|_{L^{q_\varrho}}+\|D\eta\|_{L^{q_\varrho}}\big)\lesssim\|\varphi\|_{L^{q_\varrho}}+\|D\eta\|_{L^{q_\varrho}} ;
\]
the sum converges because $\varrho>0$. The same sum, with $P_l:L^{p_\varrho/2}\to L^{p_\varrho}$ of norm $2^{(1-\varrho)l}$, shows $\|\hat W\|_{L^{p_\varrho}}\lesssim1$. Since $|\pa_i\Xi^\mu g^{ik}-\hat g^{\mu k}(\Xi)|\lesssim|D\eta|$, H\"older's inequality gives the bound for $\mathcal{P}$.

\emph{Step 5: energy estimate.} Let
\[
  \mathcal{U}:=\|\eta\|^2_{H^1}+\|\varphi\|^2_{L^2},\qquad\mathcal{D}:=\|D^2\eta\|^2_{L^2}+\|D\varphi\|^2_{L^2} .
\]
By the Gagliardo--Nirenberg inequality $\|f\|_{L^{2/\varrho}}\lesssim\|f\|_{L^2}^{\varrho}\|Df\|_{L^2}^{1-\varrho}$ in two dimensions,
\begin{equation}\label{s4:GN}
  \big(\|D\eta\|_{L^{q_\varrho}}+\|\varphi\|_{L^{q_\varrho}}\big)^2\lesssim\mathcal{U}^{\varrho}\mathcal{D}^{1-\varrho}\le\iota\,\mathcal{D}+C_\iota\,\mathcal{U}\qquad\text{for every }\iota>0 .
\end{equation}
We test \eqref{s4:etaeq} with $-\Delta\eta$. Since $g^{ij}-\delta^{ij}$ is small, $\|D^2\eta\|_{L^2}=\|\Delta\eta\|_{L^2}$, and $\|\pa_t\eta\|_{L^2}\lesssim\|D^2\eta\|_{L^2}+\|\mathcal{P}\|_{L^2}$,
\[
  \frac{d}{dt}\|D\eta\|^2_{L^2}+c\big(\|D^2\eta\|^2_{L^2}+\|\pa_t\eta\|^2_{L^2}\big)\le C\|\mathcal{P}\|^2_{L^2} ,
\]
and $\frac{d}{dt}\|\eta\|^2_{L^2}\le\iota\|\pa_t\eta\|^2_{L^2}+\iota^{-1}\|\eta\|^2_{L^2}$. We test \eqref{s4:phieq} with $\varphi$, in Lebesgue measure. Integrating by parts in $\int\varphi\,g^{ij}\pa_{ij}\varphi$ gives $-c\|D\varphi\|^2_{L^2}$ up to $C\|\pa_xg\|_{L^\infty}\|\varphi\|_{L^2}\|D\varphi\|_{L^2}$, the first-order term of $\Delta_g$ is of the same form, the term with $\hat A$ is at most $\|\hat A\|_{L^\infty}\|\varphi\|_{L^2}\|\pa_t\eta\|_{L^2}$, and the term with $\mathcal{F}$ is at most $\|\varphi\|_{L^{q_\varrho}}\|\hat{\mathcal{F}}(\Xi)-\mathcal{F}\|_{L^{q'_\varrho}}$. Adding the three inequalities, using \eqref{s4:Pbound} and \eqref{s4:GN} with $\iota$ small, we arrive at
\[
  \mathcal{U}'+c\,\mathcal{D}\le C\big(1+\|\pa_xg\|^2_{L^\infty}+\|\hat A\|^2_{L^\infty}\big)\,\mathcal{U} .
\]
The coefficient is integrable in time by \eqref{s2:BA}, which passes to the limits, because $H^{1+\varrho}\subset L^\infty$. Since $\mathcal{U}(0)=0$, Gronwall's inequality gives $\eta=0$ and $\varphi=0$. Then $F=\hat F$, $m=\hat m$, and the triples coincide. This proves (c).

\subsubsection{Smooth data: proof of (d)}
Let $\mathbf{d}$ be smooth with solution $(\hat h,\hat\lambda,\hat A)$ and normalized realization $(\hat F,\hat m)$, and let $(F,m)$ be the realization given by (b) of an arbitrary element of $\mathcal{L}(\mathbf{d})$. Both have the initial value $(F_0,m_0)$. We show that the two families of surfaces coincide; then (c) applies and gives (d).

\emph{Idea.} This is a weak-strong uniqueness argument. The flow is Hamiltonian for the area functional. We measure the area of the rough surface relative to the smooth one in a common chart. This quantity is quadratic in the first derivatives of the difference. Its time derivative involves only first derivatives of the rough solution, at the expense of derivatives of the velocity of the smooth one.

\emph{Setting.} Let $\Phi$ be the chart of Lemma~\ref{s4:lem:chart} built on $(F_0,m_0)$. By the remark after that lemma both surfaces are normal graphs in this chart for all $t\in[0,1]$, with heights $u$ and $\hat u$, $u(0)=\hat u(0)$. The height $\hat u$ is smooth, with $\hat u,\pa_t\hat u\in C_tH^k$ for all $k$, and $u\in L^\infty_tH^2\cap W^{1,\infty}_tL^2$; both solve \eqref{s4:chartgraph}, and $e:=u-\hat u\in C_tH^1$.

\emph{The Hamiltonian form of the graph equation.} For $(x,\zeta,p)$ let $T_i:=\pa_{x_i}\Phi(x,\zeta)+\nu^*_bp^b_i$ and $L(x,\zeta,p):=|T_1\wedge T_2|$, so that $\int L(x,a,Da)\,dx$ is the area of $F_a$, and let
\[
  \mathrm{E}(a):=\frac{\pa L}{\pa\zeta}(x,a,Da)-\pa_i\Big(\frac{\pa L}{\pa p_i}(x,a,Da)\Big)
\]
be its Euler--Lagrange operator. By the first variation of area, $\mathrm{E}(a)_b=-L\,\mathbf{H}[F_a]\cdot\nu^*_b$. If $a$ solves \eqref{s4:chartgraph}, then $\mathbf{H}=-J(\nu^*_c\pa_ta^c)^{\perp}$, hence $\mathrm{E}(a)_b=L\,\langle J(\nu^*_c)^\perp,(\nu^*_b)^\perp\rangle\,\pa_ta^c$. This bilinear form is skew, and $L\langle J(\nu^*_1)^\perp,(\nu^*_2)^\perp\rangle=\det(T_1,T_2,\nu^*_1,\nu^*_2)=\det(\pa_{x_1}\Phi,\pa_{x_2}\Phi,\nu^*_1,\nu^*_2)$, since $T_i-\pa_{x_i}\Phi$ is a combination of the last two columns. Therefore
\begin{equation}\label{s4:hamilton}
  \mathrm{E}(a)=\mathfrak{j}(x,a)\,J_0\,\pa_ta,\qquad\mathfrak{j}(x,\zeta):=\det D\Phi(x,\zeta)\ge c>0 .
\end{equation}
It is important that $\mathfrak{j}$ depends on $a$ but not on $Da$; this holds because the chart does not depend on time.

\emph{The relative area.} With $\mathcal{J}a=(a,Da)$ and $L[a]:=L(x,\mathcal{J}a)$ let
\[
  \mathcal{A}(t):=\int\Big(L[u]-L[\hat u]-\frac{\pa L}{\pa\zeta}[\hat u]\cdot e-\frac{\pa L}{\pa p_i}[\hat u]\cdot\pa_ie\Big)dx+k_0\int|e|^2dx .
\]
The integrand of the first integral is a second-order Taylor remainder of $L$. Since $\pa^2L/\pa p\,\pa p$ is uniformly positive definite for small $(\zeta,p)$ (at $(0,0)$ it is $\sqrt{\det g_*}\,g_*^{ij}\,\delta_{ab}$), the remainder is at least $c|De|^2-C|e|^2$, and for a large constant $k_0$
\[
  \mathcal{A}\approx\|e\|^2_{H^1} .
\]
\emph{Its derivative.} Smooth $u$ in time and integrate by parts in space before passing to the limit. On compact time intervals the smoothed functions converge in $L^2_tH^2$ with velocities converging in $L^2_{t,x}$, and the first jets converge uniformly. The difference of Euler--Lagrange operators converges in $L^2_{t,x}$ since it is a difference of expressions affine in the second derivatives with smooth bounded coefficients on the jet range. Its zeroth-order part is Lipschitz in the jet there. Thus the following identity holds distributionally, and its right-hand side is bounded in time, giving Lipschitz continuity of $\mathcal A$.
\begin{equation}\label{s4:Aprime}
  \mathcal{A}'=\int\big(\mathrm{E}(u)-\mathrm{E}(\hat u)\big)\cdot\pa_tu\,dx-\int D^2L[\hat u]\big(\mathcal{J}\pa_t\hat u,\mathcal{J}e\big)\,dx+2k_0\int e\cdot\pa_te\,dx ,
\end{equation}
where $D^2L$ is the Hessian of $L$ in $(\zeta,p)$. The first term comes from the dependence of the integrand on $u$. The second comes from its dependence on $\hat u$; in it the terms with $L[\hat u]$ and its first derivatives cancel. We write $\pa_tu=\pa_t\hat u+\pa_te$ in the first term. The part with $\pa_t\hat u$, after an integration by parts, combines with the second term of \eqref{s4:Aprime} to
\[
  I_1:=\int\Big[\Big(\frac{\pa L}{\pa\zeta}[u]-\frac{\pa L}{\pa\zeta}[\hat u]-D\frac{\pa L}{\pa\zeta}[\hat u]\mathcal{J}e\Big)\cdot\pa_t\hat u+\Big(\frac{\pa L}{\pa p_i}[u]-\frac{\pa L}{\pa p_i}[\hat u]-D\frac{\pa L}{\pa p_i}[\hat u]\mathcal{J}e\Big)\cdot\pa_i\pa_t\hat u\Big]dx ,
\]
and $|I_1|\le C\big(\|\pa_t\hat u\|_{L^\infty}+\|D\pa_t\hat u\|_{L^\infty}\big)\int|\mathcal{J}e|^2$, because the brackets are Taylor remainders. No second derivative of $u$ occurs.

For the part with $\pa_te$ we use \eqref{s4:hamilton} for both solutions:
\[
  \mathrm{E}(u)-\mathrm{E}(\hat u)=\mathfrak{j}(x,u)J_0\pa_te+\big(\mathfrak{j}(x,u)-\mathfrak{j}(x,\hat u)\big)J_0\pa_t\hat u .
\]
Since $J_0$ is skew, $(\mathrm{E}(u)-\mathrm{E}(\hat u))\cdot\pa_te=(\mathfrak{j}(x,u)-\mathfrak{j}(x,\hat u))J_0\pa_t\hat u\cdot\pa_te$. This still contains $\pa_te$, which is not small. We write it as $-(\mathfrak{j}(x,u)-\mathfrak{j}(x,\hat u))\,\pa_t\hat u\cdot J_0\pa_te$, solve the last display for $J_0\pa_te$,
\begin{equation}\label{s4:J0et}
  J_0\pa_te=\mathfrak{j}(x,u)^{-1}\big(\mathrm{E}(u)-\mathrm{E}(\hat u)\big)-J_0\mathfrak{s},\qquad\mathfrak{s}:=\frac{\mathfrak{j}(x,u)-\mathfrak{j}(x,\hat u)}{\mathfrak{j}(x,u)}\,\pa_t\hat u ,
\end{equation}
insert it, and use $\pa_t\hat u\cdot J_0\pa_t\hat u=0$:
\[
  I_2:=\int\big(\mathrm{E}(u)-\mathrm{E}(\hat u)\big)\cdot\pa_te\,dx=-\int\mathfrak{s}\cdot\big(\mathrm{E}(u)-\mathrm{E}(\hat u)\big)\,dx .
\]
Now the difference of the Euler--Lagrange operators can be integrated by parts:
\[
  I_2=-\int\Big[\mathfrak{s}\cdot\Big(\frac{\pa L}{\pa\zeta}[u]-\frac{\pa L}{\pa\zeta}[\hat u]\Big)+\pa_i\mathfrak{s}\cdot\Big(\frac{\pa L}{\pa p_i}[u]-\frac{\pa L}{\pa p_i}[\hat u]\Big)\Big]dx .
\]
Since $|\mathfrak{s}|\lesssim|e||\pa_t\hat u|$ and $|D\mathfrak{s}|\lesssim(|e|+|De|)(|\pa_t\hat u|+|D\pa_t\hat u|)$ (here it matters that $\mathfrak{j}$ does not depend on the slope), and the differences of the derivatives of $L$ are $O(|\mathcal{J}e|)$, we get $|I_2|\le C\int|\mathcal{J}e|^2$ with a constant depending on $\hat u$. The last term of \eqref{s4:Aprime} is treated in the same way: by \eqref{s4:J0et}, $e\cdot\pa_te=J_0e\cdot J_0\pa_te=\mathfrak{j}(x,u)^{-1}J_0e\cdot(\mathrm{E}(u)-\mathrm{E}(\hat u))-e\cdot\mathfrak{s}$, where $|e\cdot\mathfrak{s}|\lesssim|e|^2|\pa_t\hat u|$, and one integrates by parts as for $I_2$, the derivative now falling on $\mathfrak{j}(x,u)^{-1}J_0e$. Altogether
\[
  |\mathcal{A}'(t)|\le C_{\hat u}\,\mathcal{A}(t),\qquad\mathcal{A}(0)=0 ,
\]
hence $e=0$ on $[0,1]$: the two surfaces coincide as graphs in the chart.

\emph{Conclusion.} By \eqref{s4:inchart}, $F=\Phi(\Xi_1,u\circ\Xi_1)$ and $\hat F=\Phi(\Xi_2,u\circ\Xi_2)$, hence $F=\hat F\circ\Xi$ with $\Xi:=\Xi_2^{-1}\circ\Xi_1$. By Lemma~\ref{s4:lem:chart}(iii) and the chain rule, $\Xi=x+\eta$ satisfies the hypotheses of (c), with $\eta(0)=0$ because the initial values coincide. The smooth solution belongs to $\mathcal{L}(\mathbf{d})$ (constant sequence), so (c) gives that the arbitrary element equals the smooth solution. This proves (d).

\subsubsection{Generic uniqueness and connectedness: end of the proof of (a)}
\emph{The data with a unique limit.} For $l\ge1$ let $\mathcal{U}_l$ be the set of small data with $\operatorname{diam}\mathcal{L}(\mathbf{d})<1/l$. It is open: if $\mathbf{d}_j\to\mathbf{d}$ and each $\mathcal{L}(\mathbf{d}_j)$ contains two points at distance at least $1/l$, then by sequential compactness so does $\mathcal{L}(\mathbf{d})$. By (d) every $\mathcal{U}_l$ contains the smooth data, which are dense. Hence $\bigcap_l\mathcal{U}_l$, the set of data with (A2), is a dense $G_\delta$ set.

\emph{Connectedness.} We write $\mathbf{S}(\mathbf{d})$ for the solution of a smooth datum. By (d) and sequential compactness, $\mathbf{S}$ is continuous on the smooth small data with the topology of $Y$. Suppose that $\mathcal{L}(\mathbf{d})$ is the union of two disjoint nonempty compact sets, and let $\mathcal{O}_1$, $\mathcal{O}_2$ be open neighbourhoods of them in $C([0,1];Y)$ with disjoint closures. By sequential compactness there is a neighbourhood $\mathcal{V}$ of $\mathbf{d}$ in $Y$ such that $\mathbf{S}$ maps the smooth data in $\mathcal{V}$ into $\mathcal{O}_1\cup\mathcal{O}_2$. 

We first follow the regularizations of $\mathbf{d}$ itself. By \eqref{s4:Rscont} the curve $s\mapsto\mathbf{S}(R_s\mathbf{d})$ is continuous and lies in $\mathcal{O}_1\cup\mathcal{O}_2$ for $s\ge s_0$, hence in one of the two sets, say $\mathcal{O}_1$. 

We now show that every element of $\mathcal{L}(\mathbf{d})$ lies in $\overline{\mathcal{O}_1}$. Let $\mathbf{s}\in\mathcal{L}(\mathbf{d})$ be arbitrary, the limit of $\mathbf{S}(\mathbf{d}_j)$ with smooth $\mathbf{d}_j\to\mathbf{d}$. By the second part of \eqref{s4:Rscont} there are $s_1\ge s_0$ and $j_1$ such that $R_s\mathbf{d}_j\in\mathcal{V}$ for all $s\ge s_1$ and $j\ge j_1$. Since $\mathbf{S}(R_{s_1}\mathbf{d}_j)\to\mathbf{S}(R_{s_1}\mathbf{d})\in\mathcal{O}_1$, for large $j$ the continuous curve $s\mapsto\mathbf{S}(R_s\mathbf{d}_j)$, $s\ge s_1$, starts in $\mathcal{O}_1$ and stays in $\mathcal{O}_1\cup\mathcal{O}_2$, so it stays in $\mathcal{O}_1$; as $s\to\infty$ it converges to $\mathbf{S}(\mathbf{d}_j)$. Hence $\mathbf{S}(\mathbf{d}_j)\in\overline{\mathcal{O}_1}$ and $\mathbf{s}\in\overline{\mathcal{O}_1}$, which contradicts the assumption that the second set is nonempty.

\emph{An interval of values.} Two different elements of $\mathcal{L}(\mathbf{d})$ differ at some time $t_*$, and then the pairings of one of their real components with some real $\Phi_*\in C^\infty_c$ differ. This pairing is a continuous function on the compact connected set $\mathcal{L}(\mathbf{d})$, so its range is a nondegenerate interval. The proof of Proposition~\ref{s4:prop:found} is complete.

\subsection{The reduction to an estimate for normal variations}\label{s4:ss:reduction}
\begin{proposition}[Reduction]\label{s4:prop:reduction}
Let $0<\delta\le\varrho<1/2$. Suppose that there are $\varepsilon_1>0$ and $C_0$ such that for every smooth admissible datum with $\|\mathbf{d}\|_Y\le\varepsilon_1$, every normal variation $w$ (Definition~\ref{s4:def:variation}) of its solution in the gauge of Section~\ref{s2} satisfies
\begin{equation}\label{s4:L2w}
  \sup_{0\le t\le1}\|w(t)\|_{L^2}\le C_0\,\|w(0)\|_{L^2} ,
\end{equation}
with $C_0$ independent of the higher norms of the solution and of $w$. Then there is $\varepsilon_2>0$ such that (A1)--(A3) of Definition~\ref{s2:def:limits} hold for all admissible data with $\|\mathbf{d}\|_Y\le\varepsilon_2$.
\end{proposition}

\emph{Idea of the proof.} We want to show that two sequences of smooth solutions whose data converge to the same $\mathbf{d}$ have the same limit. Truncating the data in frequency at $2^n$ gives smooth data which converge to a smooth datum, and for these the limit is unique by Proposition~\ref{s4:prop:found}(d). It therefore suffices to show that a smooth solution and the solution of its truncated datum are close, uniformly in the higher norms.

To compare them, we join the initial surface $F_0$ to its truncation $P_{\le n}F_0$ by a segment and differentiate the solutions along it. The derivative has a tangential part, a rotation of the frame, and a normal part. Only the normal part moves the surface. It is a normal variation, and \eqref{s4:L2w} bounds it in $L^2$ by its initial value, which is of size $2^{-(2+\varrho)n}$ because the initial displacement $(P_{\le n}-1)F_0$ has two derivatives more than $\lambda_0$. So the two surfaces stay at $L^2$ distance $2^{-(2+\varrho)n}$, measured in a fixed chart, for all times. The argument never compares the coordinates and frames of the solutions along the segment. In the limit $n\to\infty$ the two limits are equal as surfaces, and Proposition~\ref{s4:prop:found}(c) shows that they are equal in the gauge.

\begin{proof}
(A1) holds by Proposition~\ref{s4:prop:found}(a), and (A3) follows from (A2) by the same proposition. We prove (A2). In Steps 1--4, $\mathbf{d}$ is a smooth admissible datum with $\|\mathbf{d}\|_Y\le\varepsilon_2$, $(F_0,m_0)$ is its normalized realization and $n\ge0$ is an integer. Absolute constants are denoted by $C$; constants which depend on higher norms of $\mathbf{d}$ and on $n$ are denoted by $C_{\mathbf{d},n}$. The constants are fixed in this order: $k_0:=40$; the mollifier of the chart of Lemma~\ref{s4:lem:chart}, and with it the constants of Lemma~\ref{s4:lem:normalgraph}; the constant $C$ of Lemma~\ref{s4:lem:correct}; and finally $\varepsilon_2$, so small that $C\varepsilon_2\le\min(\varepsilon_1,\varepsilon_0(\delta,k_0),c_1)$. Then \eqref{s2:BA2} holds for
$\delta+\sigma\le k_0$ along the whole path.

\emph{Step 1: the path.} Let $P_{\le n}$ be the multiplier of \eqref{s4:Rs} with $s=n$ and
\[
  \omega_n:=(P_{\le n}-1)F_0,\qquad F_\vartheta:=F_0+\vartheta \omega_n,\quad0\le\vartheta\le1 .
\]
Since the symbol of $P_{\le n}-1$ vanishes for $|\xi|\lesssim2^n$ and is bounded, Plancherel's theorem and \eqref{s4:unif1} give
\begin{equation}\label{s4:pn}
  \|\omega_n\|_{L^2}\lesssim2^{-(2+\varrho)n}\|\pa_x^2F_0\|_{H^{\varrho}}\lesssim2^{-(2+\varrho)n}\varepsilon_2,\qquad\|\pa_x\omega_n\|_{H^{1+\varrho}}\lesssim\|\pa_x^2F_0\|_{H^{\varrho}}\lesssim\varepsilon_2 .
\end{equation}
Let $\hat m_\vartheta$ be the frame obtained by projecting $m_0$ to the normal planes of $F_\vartheta$ and orthonormalizing. By Lemma~\ref{s4:lem:mult} the gauge triple of $(F_\vartheta,\hat m_\vartheta)$ differs from $\mathbf{d}$ by $O(\varepsilon_2)$ in $H^{1+\varrho}\times H^{\varrho}\times H^{\varrho}$, uniformly in $\vartheta$ and $n$. Lemma~\ref{s4:lem:correct} gives changes of coordinates $\Xi_{0,\vartheta}$ and smooth admissible data $\mathbf{d}_\vartheta$ with
\[
  \|\mathbf{d}_\vartheta\|_Y\le C\varepsilon_2\le\varepsilon_1,\qquad\|D\Xi_{0,\vartheta}-I\|_{L^\infty}\le C\varepsilon_2,\qquad\mathbf{d}_0=\mathbf{d},\quad\mathbf{d}_1=R_n\mathbf{d} ,
\]
if $\varepsilon_2$ is small; this smallness is uniform along the path. Let $(F^\vartheta,m^\vartheta)$ be the realization of the solution of $\mathbf{d}_\vartheta$ with initial immersion $F_\vartheta\circ\Xi_{0,\vartheta}^{-1}$, and
\[
  G_\vartheta(t,x):=F^\vartheta\big(t,\Xi_{0,\vartheta}(x)\big),\qquad G_\vartheta(0,\cdot)=F_\vartheta .
\]
This is the same family of surfaces as $F^\vartheta$, parametrized so that the initial surfaces are those of the segment. For fixed $\mathbf{d}$ and $n$, the norms of the data $\mathbf d_\vartheta$ in
$H^{k_0}$ are bounded uniformly in $\vartheta$ by Lemma~\ref{s4:lem:correct}(ii) and its proof, and by \eqref{s2:BA2} with
$\delta+\sigma\le k_0$ so are those of the solutions on $[0,1]$; each solution is smooth by Theorem~\ref{s2:thm:apriori}.

\emph{Step 2: one chart.} Let $\Phi$ be the chart of Lemma~\ref{s4:lem:chart} built on $(F_0,m_0)$. By \eqref{s4:unif2} applied to the solution of $\mathbf{d}_\vartheta$, \eqref{s4:pn} and Lemma~\ref{s4:lem:chart}(i),
\[
  \|G_\vartheta(t)-F_*\|_{C^1}\le C\|F^\vartheta(t)-F^\vartheta(0)\|_{C^1}+\|\omega_n\|_{C^1}+\|F_0-F_*\|_{C^1}\le C\varepsilon_2\le c_1
\]
for all $t\in[0,1]$ and $\vartheta\in[0,1]$. By Lemma~\ref{s4:lem:chart} all the surfaces are normal graphs in the single chart $\Phi$ for all times,
\[
  G_\vartheta(t,x)=\Phi\big(\Xi_\vartheta(t,x),u_\vartheta(t,\Xi_\vartheta(t,x))\big) ,
\]
the heights $u_\vartheta$ solve \eqref{s4:chartgraph}, have jets at most $c_*/2$, and are bounded in $C^1([0,1];H^k)$ for $k\le k_0-4$ by constants $C_{\mathbf{d},n}$.

At $t=0$ the heights are those of the surfaces $F_0+\vartheta \omega_n$: $(\Xi_\vartheta-\mathrm{id},u_\vartheta\circ\Xi_\vartheta)(0,x)=\mathfrak{B}(x,F_0-F_*+\vartheta \omega_n)$. Hence $\vartheta\mapsto u_\vartheta(0)$ is continuously differentiable with values in $L^2$. Differentiating $F_0+\vartheta \omega_n=\Phi(\Xi_\vartheta,u_\vartheta\circ\Xi_\vartheta)$ in $\vartheta$ at a fixed $x$ gives $\omega_n(x)=(\nu^*_a\pa_\vartheta u^a_\vartheta)(\Xi_\vartheta(x))$ plus a vector tangent to the surface, which comes from $\pa_\vartheta\Xi_\vartheta$. Taking normal parts, $L_{u_\vartheta}\pa_\vartheta u_\vartheta$ at the point $\Xi_\vartheta(x)$ is the normal part of $\omega_n(x)$, and since $L_{u_\vartheta}$ is uniformly invertible and $\Xi_\vartheta$ uniformly bi-Lipschitz,
\begin{equation}\label{s4:initvar}
  \|\pa_\vartheta u_\vartheta(0)\|_{L^2}\le C\|\omega_n\|_{L^2} .
\end{equation}

\emph{Step 3: the heights are differentiable in $\vartheta$.} This step uses constants depending on higher norms, and only serves to justify the differentiation. Fix $\vartheta$ and let $a=u_\vartheta$, $b=u_{\vartheta+\tau}$. By Lemma~\ref{s4:lem:normalgraph}(i) and Gronwall's inequality, $\|b-a\|_{C_tL^2}\le C_{\mathbf{d},n}\|b(0)-a(0)\|_{L^2}\le C_{\mathbf{d},n}|\tau|$, and by interpolation with the bounds in $H^{16}$, $\|b-a\|_{C_tH^4}\le C_{\mathbf{d},n}|\tau|^{3/4}$. Since $\mathcal{N}$ is smooth in the first jet and affine in the second derivatives, the difference quotient $v_\tau:=(b-a)/\tau$ satisfies
\[
  \pa_tv_\tau=D\mathcal{N}(a)v_\tau+E_\tau,\qquad\|E_\tau\|_{C_tL^2}\le C_{\mathbf{d},n}|\tau|^{-1}\|b-a\|_{C_tW^{2,\infty}}\|b-a\|_{C_tH^2}\le C_{\mathbf{d},n}|\tau|^{1/2} .
\]
Applying Lemma~\ref{s4:lem:normalgraph}(ii) to $v_\tau-v_{\tau'}$, whose initial value tends to zero in $L^2$ as $\tau,\tau'\to0$ by Step 2, we see that $v_\tau$ converges in $C_tL^2$, with rate $|\tau|^{1/2}$ up to the initial values. The limit $v=\pa_\vartheta u_\vartheta$ solves
\begin{equation}\label{s4:lingraph}
  \pa_tv=D\mathcal{N}(u_\vartheta)\,v .
\end{equation}
The bounds of Step 1 are uniform in $\vartheta$ only up to the order $k_0-4$, and Step 4 needs $v$ to be smooth. We obtain smoothness on a dense set of parameters, which is enough. Two facts are used. First, $\vartheta\mapsto v$ is continuous with values in $C_tL^2$: the quotients $v_\tau$ (one-sided at $\vartheta=0$ and $\vartheta=1$) are continuous in $\vartheta$, and the convergence above is uniform in $\vartheta$, because the constants $C_{\mathbf{d},n}$ in the rate $|\tau|^{1/2}$ come from the bounds of Step 1, which are uniform in $\vartheta$. Second, at time zero the quotient error is $O_{\mathbf d,n}(|\tau|)$ in $L^2$, by differentiating the formula of Step 2 twice, using the inverse identity for $\Xi_\vartheta$, the uniform Jacobian bounds and $\omega_n\in H^k$ for all $k$.

\emph{A dense set of good parameters.} For integers $k,j\ge1$ let $A_{k,j}$ be the set of $\vartheta\in[0,1]$ with $\sup_t\|u_\vartheta(t)\|_{H^{4k}}\le j$. It is closed: if $\vartheta_i\to\vartheta$ with $\vartheta_i\in A_{k,j}$, then $u_{\vartheta_i}(t)\to u_\vartheta(t)$ in $L^2$ by the Lipschitz bound above, and the closed ball of radius $j$ in $H^{4k}$ is closed under weak limits. Every solution is smooth, and its height satisfies $u_\vartheta,\pa_tu_\vartheta\in C_tH^k$ for every $k$ by Lemma~\ref{s4:lem:chart}(iii), so $\bigcup_jA_{k,j}=[0,1]$. By Baire's theorem the union $O_k$ of the interiors of the sets $A_{k,j}$ is open and dense, and so is $\bigcap_kO_k=:\mathcal{G}$ by Baire's theorem again. Each $\vartheta\in\mathcal{G}$ has, for every $k$, a neighbourhood on which the heights are bounded in $C_tH^{4k}$.

\emph{Smoothness at good parameters.} Let $\vartheta\in\mathcal{G}$ and $k\ge1$. For small $\tau$, $v_\tau-v_{\tau/2}$ is $O_{\mathbf d,n}(|\tau|^{1/2})$ in $C_tL^2$ and $O_{\mathbf d,n,k}(|\tau|^{-1})$ in $C_tH^{4k}$. Interpolation gives $O_{\mathbf d,n,k}(|\tau|^{1/8})$ in $C_tH^k$, which is summable on a dyadic sequence. Its limit is $v$ by the convergence in $C_tL^2$. So $v\in C_tH^k$ for every $k$, and \eqref{s4:lingraph} gives the time derivative in every $C_tH^k$.

\emph{Step 4: the normal variation and the bound along the path.} The solution $F^\vartheta$ in its own coordinates is $F^\vartheta(t,x)=\Phi(\mathcal{X},u_\vartheta(t,\mathcal{X}))$ with $\mathcal{X}(t,x):=\Xi_\vartheta(t,\Xi_{0,\vartheta}^{-1}(x))$. Consider the family
\[
  \mathfrak{F}(\varsigma,t,x):=\Phi\big(\mathcal{X}(t,x),\,(u_\vartheta+\varsigma v)(t,\mathcal{X}(t,x))\big),
\]
with frames obtained by projecting $m^\vartheta$. At $\varsigma=0$ it is the solution $(F^\vartheta,m^\vartheta)$ in the gauge of Section~\ref{s2}. Its residual in the sense of Lemma~\ref{s4:lem:mass} is $L_{a_\varsigma}\big(\pa_ta_\varsigma-\mathcal{N}(a_\varsigma)\big)$ at the point $\mathcal{X}$, with $a_\varsigma=u_\vartheta+\varsigma v$, because the motion of the parameter $\mathcal{X}$ contributes only tangentially. By \eqref{s4:chartgraph} and \eqref{s4:lingraph},
\[
  \pa_ta_\varsigma-\mathcal{N}(a_\varsigma)=\mathcal{N}(u_\vartheta)+\varsigma D\mathcal{N}(u_\vartheta)v-\mathcal{N}(u_\vartheta+\varsigma v)=O(\varsigma^2) ,
\]
so the residual and its derivative in $\varsigma$ vanish at $\varsigma=0$, for all $t$. The family is thus a family of solutions to first order only, which is all that Lemma~\ref{s4:lem:mass}(i) requires: the function
\[
  w(t,x):=m^\vartheta\cdot\pa_\varsigma\mathfrak{F}\big|_{\varsigma=0}=m^\vartheta(t,x)\cdot\big(\nu^*_av^a\big)(t,\mathcal{X}(t,x))
\]
solves \eqref{s4:eqw} on the solution of $\mathbf{d}_\vartheta$ in its gauge. For $\vartheta\in\mathcal{G}$ it is a normal variation in the sense of Definition~\ref{s4:def:variation}, and \eqref{s4:L2w} applies. Since $|w(t,x)|=|L_{u_\vartheta}v|(t,\mathcal{X}(t,x))$, $L_{u_\vartheta}$ is uniformly invertible and $\mathcal{X}(t,\cdot)$ is bi-Lipschitz with absolute constants, $\|w(t)\|_{L^2}$ and $\|v(t)\|_{L^2}$ are comparable with absolute constants. Therefore, by \eqref{s4:L2w} and \eqref{s4:initvar},
\[
  \sup_{0\le t\le1}\|\pa_\vartheta u_\vartheta(t)\|_{L^2}\le C\,C_0\,\|\omega_n\|_{L^2}
\]
for $\vartheta\in\mathcal{G}$. Both sides are continuous in $\vartheta$ and $\mathcal{G}$ is dense, so the bound holds for every $\vartheta\in[0,1]$. Integrating in $\vartheta$ and using \eqref{s4:pn},
\begin{equation}\label{s4:pathbound}
  \sup_{0\le t\le1}\|u_1(t)-u_0(t)\|_{L^2}\le C\,C_0\,\varepsilon_2\,2^{-(2+\varrho)n} .
\end{equation}
The constant does not depend on the higher norms of $\mathbf{d}$. Here $u_0$ is the height of the solution of $\mathbf{d}$ and $u_1$ the height of the solution of the truncated datum $R_n\mathbf{d}$, parametrized as in Step 1, both in the chart built on $\mathbf{d}$.

\emph{Step 5: two approximating sequences.} Now let $\mathbf{d}$ be an arbitrary admissible datum with $\|\mathbf{d}\|_Y<\varepsilon_2$ and let $\mathbf{s},\mathbf{s}'\in\mathcal{L}(\mathbf{d})$ be the limits of the solutions of smooth data $\mathbf{d}_j\to\mathbf{d}$ and $\mathbf{d}_j'\to\mathbf{d}$. Let $(F_0,m_0)$ be the normalized realization of $\mathbf{d}$, $\Phi$ its chart, and $(F,m)$, $(F',m')$ the realizations of $\mathbf{s},\mathbf{s}'$ given by Proposition~\ref{s4:prop:found}(b), which have the initial value $(F_0,m_0)$. Let $u$, $u'$ be their heights in $\Phi$ (Lemma~\ref{s4:lem:chart}).

Consider the first sequence, and let $\Phi_j$ be the chart built on the normalized realization of $\mathbf{d}_j$. By the alignment property the charts $\Phi_j$ converge to $\Phi$ locally uniformly with their derivatives. After passing to a subsequence, the normalized realizations of the solutions converge to $F$ locally uniformly with their first derivatives. Hence, by the uniqueness and the continuity of the inverse branch in Lemma~\ref{s4:lem:chart}(ii), their heights $u^{(j)}_0$ in $\Phi_j$ converge to $u$ locally uniformly.

Fix $n$. By \eqref{s4:Rscont}, $R_n\mathbf{d}_j\to R_n\mathbf{d}$ in $Y$, and $R_n\mathbf{d}$ is smooth. By Proposition~\ref{s4:prop:found}(d) and (a), the solutions of $R_n\mathbf{d}_j$ converge in $C([0,1];Y)$ to the smooth solution of $R_n\mathbf{d}$. Their realizations with the initial immersions of Step 1 converge locally uniformly with first derivatives, by Proposition~\ref{s4:prop:found}(b) and Lemma~\ref{s4:lem:correct}(iii), to the realization of this smooth solution with initial immersion $P_{\le n}F_0\circ\Xi_{0,1}^{-1}$. The limit is determined, because a smooth solution is determined by its initial immersion and frame. After composition with the maps $\Xi_{0,1,j}$, which converge locally in $C^1$, the heights $u_1^{(j)}$ in $\Phi_j$ converge locally uniformly to the height $U_n$ in $\Phi$ of the smooth solution of $R_n\mathbf{d}$, parametrized as in Step 1. We apply \eqref{s4:pathbound} to $\mathbf{d}_j$ and pass to the limit on balls, by Fatou's lemma:
\[
  \sup_{0\le t\le1}\|u(t)-U_n(t)\|_{L^2}\le C\,C_0\,\varepsilon_2\,2^{-(2+\varrho)n} .
\]
The second sequence gives the same bound for $u'$, with the \emph{same} function $U_n$, which depends only on $\mathbf{d}$ and $n$. Letting $n\to\infty$ we obtain $u=u'$ on $[0,1]\times\mathbb{R}^2$.

\emph{Step 6: equality in the gauge.} By \eqref{s4:inchart}, $F=\Phi(\Xi,u\circ\Xi)$ and $F'=\Phi(\Xi',u\circ\Xi')$, so $F=F'\circ(\Xi'^{-1}\circ\Xi)$. The map $\Xi'^{-1}\circ\Xi=x+\eta$ has the regularity required in Proposition~\ref{s4:prop:found}(c) by Lemma~\ref{s4:lem:chart}(iii), with $\|D\eta\|_{L^\infty}\le1/2$, and $\eta(0)=0$ because both realizations start from $F_0$. Hence $\mathbf{s}=\mathbf{s}'$. This is (A2).
\end{proof}

The proof uses no estimate for the difference of two solutions in the gauge, and no differentiability of the solution map in a topology of low regularity. The differentiation in Step 3 is done for smooth solutions, with constants that are not used afterwards. The only uniform estimate is \eqref{s4:L2w}. Sections~\ref{s5}--\ref{s9} prove \eqref{s4:L2w} for $\varrho\ge\rc$.

\subsection{Heights and data}\label{s4:ss:heights}
The constructions of Sections~\ref{s10} and \ref{s11} are made for graphs over a plane, with heights $v:\mathbb{R}^2\to\mathbb{R}^2$ measured in
\[
  \|v\|_{\mathcal{H}}:=\|v\|_{L^\infty}+\|D^2v\|_{H^{\varrho}} .
\]
The height itself is not required to be in $L^2$. Let $\mathcal{H}$ be the completion of the smooth functions with $D^2v\in H^k$ for all $k$ in this norm. The following lemma translates between such graphs and the data and solutions of Section~\ref{s2}.

\begin{lemma}[Heights and data]\label{s4:lem:heights}
\emph{(i)} For $v\in\mathcal{H}$,
\begin{equation}\label{s4:heights1}
  \|Dv\|_{L^\infty}\lesssim\|v\|_{\mathcal{H}},\qquad\|Dv\|^2_{L^4}\le C\,\|v\|_{L^\infty}\|D^2v\|_{L^2} .
\end{equation}
\emph{(ii)} There is $c_0>0$ such that for $\|v\|_{\mathcal{H}}\le c_0$ the graph $\hat F(X)=(X,v(X))$, with the frame obtained by orthonormalizing the normal vectors $n(e_1),n(e_2)$ of Section~\ref{s4:ss:graph}, satisfies the hypotheses of Lemma~\ref{s4:lem:correct}. The resulting admissible datum $\mathbf{d}[v]$ satisfies $\|\mathbf{d}[v]\|_Y\lesssim\|v\|_{\mathcal{H}}$, the map $v\mapsto\mathbf{d}[v]$ is continuous from the ball of radius $c_0$ of $\mathcal{H}$ to $Y$, and $\mathbf{d}[v]$ is smooth if $D^2v\in H^k$ for all $k$.

\emph{(iii)} Let $v$ be smooth with $D^2v\in H^k$ for all $k$ and $\|v\|_{\mathcal{H}}\le c_0$, and let $F$ be the realization of the solution of $\mathbf{d}[v]$ with initial immersion $\hat F\circ\Xi_0^{-1}$. Then for every $t\in[0,1]$ the surface $F(t,\cdot)$ is a graph over the plane: the horizontal part $\Xi(t,x):=(F^1,F^2)(t,x)$ is a bi-Lipschitz diffeomorphism of $\mathbb{R}^2$, and
\[
  u(t,\cdot):=(F^3,F^4)\big(t,\Xi(t,\cdot)^{-1}\big)
\]
is a smooth solution of the graph equation \eqref{s4:graph} with $u(0)=v$,
\[
  \sup_{0\le t\le1}\big(\|Du(t)\|_{L^\infty}+\|D^2u(t)\|_{H^{\varrho}}\big)+\|\pa_tu\|_{L^\infty_tL^2_X}\lesssim\|v\|_{\mathcal{H}},\qquad u-v\in C^1([0,1];H^k)\ \text{for all }k .
\]
It is the only solution of \eqref{s4:graph} with initial value $v$ in the class of Lemma~\ref{s4:lem:midpoint}. Conversely, the elements of $\mathcal{L}(\mathbf{d}[v])$ for smooth $v$ are represented by this graph.

\emph{(iv)} Let $m_{\max}\ge3$. There are $c_0'=c_0'(\delta,\varrho,m_{\max})\in(0,c_0]$ and constants $C_m$ such that for $v$
as in (iii) with $\|v\|_{\mathcal H}\le c_0'$ and $v\in H^{m_{\max}}$,
\[
  \sup_{0\le t\le1}\|u(t)\|_{H^m}\le C_m\big(1+\|v\|_{H^m}\big),\qquad3\le m\le m_{\max}.
\]
\emph{(v)} Parts (iii) and (iv) hold on every interval $[t_0,t_0+1]$ for the solution with $u(t_0)=v$, and also on
$[t_0-1,t_0]$.
\end{lemma}

So for small smooth heights the solution in the gauge and the solution of the graph equation are the same surfaces. Consequently all statements about limits of solutions in $C([0,1];Y)$ can be tested on the heights of the graphs.

\begin{proof}
(i) We write $Dv=P_{\le0}Dv+\sum_{k\ge1}P_kDv$. The first term is the convolution of $v$ with the gradient of an integrable kernel, so it is bounded by $C\|v\|_{L^\infty}$. For $k\ge1$ Bernstein's inequality gives $\|P_kDv\|_{L^\infty}\lesssim K\|P_kDv\|_{L^2}\lesssim\|P_kD^2v\|_{L^2}\le K^{-\varrho}\|D^2v\|_{H^{\varrho}}$, which is summable. For the second bound, as in \eqref{s4:quartic} but with the roles of the factors exchanged,
\[
  \int|Dv|^4=-\int v^a\,\pa_i\big(|Dv|^2\pa_iv^a\big)\le4\,\|v\|_{L^\infty}\int|Dv|^2|D^2v|\le4\,\|v\|_{L^\infty}\|Dv\|^2_{L^4}\|D^2v\|_{L^2} ;
\]
to justify this before knowing integrability, insert $\chi_R^4$ with $\chi_R=\chi_1(\cdot/R)$, $\chi_1$ smooth compactly supported and one on the unit ball. Writing $I_R=\int\chi_R^4|Dv|^4$, the right side is bounded by $4\|v\|_\infty I_R^{1/2}\|D^2v\|_2+C R^{-1/2}\|v\|_\infty I_R^{3/4}$. Young's inequality bounds $I_R$ uniformly and the last term tends to zero.

(ii) The metric is $\hat g=I+Dv^\top Dv$. By (i), $\hat h=Dv^\top Dv$ is in $L^2$ with norm $\lesssim\|v\|^2_{\mathcal{H}}$, and its gradient is a product of $D^2v\in H^{\varrho}$ with $Dv$, which is bounded and has its gradient in $L^2$; by \eqref{s4:M1}, $\|\hat h\|_{H^{1+\varrho}}\lesssim\|v\|^2_{\mathcal{H}}$, and $H^{1+\varrho}\subset\dot H^{1-\delta}\cap\dot H^{1+\varrho}$. The frame is a smooth function of $Dv$, so $\hat\lambda_{ij}=\hat m\cdot(0,\pa_{ij}v)$ and $\hat A_i=\pa_i\hat\nu_1\cdot\hat\nu_2$ are products of $D^2v$ with smooth functions of $Dv$, and \eqref{s4:M1} gives $\|(\hat\lambda,\hat A)\|_{H^{\varrho}}\lesssim\|v\|_{\mathcal{H}}$. The same estimates applied to differences show that the triple depends continuously on $v\in\mathcal{H}$, with values in $H^{1+\varrho}\times H^{\varrho}\times H^{\varrho}$; the graphs and their frames converge in $C^1$ and uniformly, respectively, by (i). The claims follow from Lemma~\ref{s4:lem:correct}.

(iii) Let $\varepsilon=C\|v\|_{\mathcal{H}}$ be an upper bound for the size of $\mathbf{d}[v]$. At $t=0$ the horizontal part of $F$ is $\Xi_0^{-1}$, with $\|D\Xi_0^{-1}-I\|_{L^\infty}\lesssim\varepsilon$, and the vertical part is $v\circ\Xi_0^{-1}$. By \eqref{s4:unif2}, $\|F(t)-F(0)\|_{C^1}\lesssim\varepsilon$ for all $t$. Hence $\|D\Xi(t)-I\|_{L^\infty}\le1/4$, so that $\Xi(t)$ is a bi-Lipschitz diffeomorphism of the plane, and $\|Du(t)\|_{L^\infty}\lesssim\varepsilon$. The graph of $u(t)$ is a reparametrization of $F(t)$; its normal velocity is therefore $J\mathbf{H}$, and by the derivation of \eqref{s4:graph} $u$ solves the graph equation. The bounds for $D^2u$ and $\pa_tu=\mathcal{N}(u)$ follow from \eqref{s4:unif1} by the chain rule and \eqref{s4:M1}, the higher regularity from that of $F$, and $u-v=\int_0^t\mathcal{N}(u)\,dt'$. Uniqueness in the class of Lemma~\ref{s4:lem:midpoint} follows from \eqref{s4:gronwall}. The last statement is Proposition~\ref{s4:prop:found}(d).

(iv) Fix $\bar\sigma=m_{\max}$ in Theorem~\ref{s2:thm:apriori}. Set $s=m-2\ge1$, $M=1+\|v\|_{H^m}$. We use
\[
 \|ab\|_{H^s}\lesssim \|a\|_\infty\|b\|_{H^s}+\|Da\|_{H^s}\|b\|_2 .
\]
We prove it with the dyadic decomposition $a=\sum_ja_j$, $b=\sum_jb_j$, and split $ab$ into three kinds of products.

When the frequency of $a$ is much lower than that of $b$, the product $a_{\ll j}b_j$ has frequency about $2^j$, and $\|a_{\ll j}\|_{L^\infty}\lesssim\|a\|_{L^\infty}$; these terms give the first term of the bound.

When the frequency of $a$ is comparable to or higher than that of $b$, we take $j\ge1$ and use Bernstein's inequality $\|b_{\le j+O(1)}\|_{L^\infty}\lesssim2^j\|b\|_{L^2}$. Then
\[
  2^{sk}\|P_k(a_jb_{\le j+O(1)})\|_{L^2}\lesssim2^{s(k-j)}\,2^{(s+1)j}\|a_j\|_{L^2}\|b\|_{L^2}\lesssim2^{s(k-j)}\,\|P_jDa\|_{H^s}\|b\|_{L^2}
\]
for output frequencies $2^k$ with $k\le j+O(1)$. The factor $2^{s(k-j)}$ makes the sum over $k$ and $j$ square summable, and these terms give the second term of the bound.

The finitely many low blocks use $\|a_{\le O(1)}\|_{L^\infty}\lesssim\|a\|_{L^\infty}$. In particular, for uniformly small $\|q\|_\infty+\|Dq\|_2$, the analytic coefficient functions $a(q)$ used below satisfy
$\|Da(q)\|_{H^s}\lesssim\|Dq\|_{H^s}$. Indeed differentiate their convergent power series and iterate the displayed product bound, with at most exponential growth of constants per degree. All smallness choices can be made uniformly for $1\le s\le m_{\max}-2$.

For $q=Dv$ we obtain $\|D\hat D\|_{H^s}+\|(\hat A,\hat\lambda)\|_{H^s}\lesssim M$.
Differentiate the fixed point equation for $w=D\eta_0$ once and use the same product bound on $(\hat D-I)Dw$ and $(I+w)D\hat D$. The coefficient of $\|Dw\|_{H^s}$ on the right is bounded by $C(\|\hat D-I\|_\infty+\|D\hat D\|_2)$, so $\|Dw\|_{H^s}\lesssim M$. For $D\varphi_0$ use the undifferentiated fixed point equation, absorbing $C\|\hat D-I\|_\infty\|D\varphi_0\|_{H^s}$ and using the known $L^2$ bound to get $\|D\varphi_0\|_{H^s}\lesssim M$. Finally $a=e^{-\I\varphi_0}$ satisfies $Da=-\I aD\varphi_0$, so $\|Da\|_{H^s}\lesssim M$ by absorption using $\|D\varphi_0\|_2\ll1$. These estimates apply to the smooth fields of (iii).

For a uniformly bi-Lipschitz map $Y$ with $\|D((DY)^{-1})\|_2\lesssim1$ and $\|D((DY)^{-1})\|_{H^s}\lesssim M$ one has
\[
 \|f\circ Y^{-1}\|_{H^s}\lesssim\|f\|_{H^s}+M\|f\|_2 .
\]
We prove this by rescaling, so that the large quantity $M$ disappears from the coefficients. Put $R:=M^{1/s}$ and $Y_R(z):=RY(z/R)$. Then $DY_R(z)=DY(z/R)$, so $(DY_R)^{-1}$ has the same supremum as $(DY)^{-1}$. Each derivative of $(DY_R)^{-1}$ gains a factor $R^{-1}$, and the homogeneous $\dot H^s$ norm of $D((DY_R)^{-1})$ in two dimensions scales as
\[
  \big\|D\big((DY_R)^{-1}\big)\big\|_{\dot H^s}=R^{-s}\big\|D\big((DY)^{-1}\big)\big\|_{\dot H^s}\lesssim R^{-s}M=1 .
\]
So in the rescaled variables the inverse derivative matrix is bounded with gradient bounded in $H^s$, uniformly in $M$.

In these variables we prove the bound $\|f\circ Y_R^{-1}\|_{H^b}\lesssim\|f\|_{H^b}$ by induction on the order. For orders $b\le1$ it is the bi-Lipschitz bound used in the proof of Lemma~\ref{s4:lem:correct}. For higher orders we differentiate: $D(f\circ Y_R^{-1})=\big((Df)(DY_R)^{-1}\big)\circ Y_R^{-1}$, so one more derivative costs one multiplication by $(DY_R)^{-1}$ before the composition. Multiplication by this matrix is bounded on $H^s$ by the product estimate above, and hence on $H^b$ for $0\le b\le s$ by interpolation.

Finally we scale back. Write $g:=f\circ Y^{-1}$ and $f_R(z):=f(z/R)$. Since $Y_R^{-1}(w)=RY^{-1}(w/R)$, we have $g(x)=G(Rx)$ with $G:=f_R\circ Y_R^{-1}$. In two dimensions a dilation by $R$ changes the $L^2$ norm by the factor $R$ and the $\dot H^s$ norm by $R^{1-s}$, so
\[
  \begin{gathered}
  \|f_R\|_{L^2}=R\|f\|_{L^2},\qquad\|f_R\|_{\dot H^s}=R^{1-s}\|f\|_{\dot H^s},\\
  \|g\|_{L^2}=R^{-1}\|G\|_{L^2},\qquad\|g\|_{\dot H^s}=R^{s-1}\|G\|_{\dot H^s} .
  \end{gathered}
\]
The rescaled bound gives $\|G\|_{L^2}+\|G\|_{\dot H^s}\lesssim\|f_R\|_{L^2}+\|f_R\|_{\dot H^s}$. Therefore
\[
  \|g\|_{\dot H^s}\lesssim R^{s-1}\big(R\|f\|_{L^2}+R^{1-s}\|f\|_{\dot H^s}\big)=R^s\|f\|_{L^2}+\|f\|_{\dot H^s},\qquad\|g\|_{L^2}\lesssim\|f\|_{L^2}+R^{-s}\|f\|_{\dot H^s} .
\]
We may assume $M\ge1$, since otherwise we replace $M$ by $1$. Then $R\ge1$ and $R^s=M$, and this is the assertion.

Applying these bounds to the three transformation laws in Lemma~\ref{s4:lem:correct} gives $\|(Dh_0,\lambda_0,A_0)\|_{H^s}\lesssim M$, and \eqref{s2:BA2} with $\delta+\sigma=s$ gives the same at time $t$. In $D\mathbf M=\mathbf M\Omega$ the coefficient $\Omega$ has $H^s$ norm $O(M)$ by the product estimate and $L^2$ norm $O(c_0')$. Absorb $C\|\Omega\|_2\|D\mathbf M\|_{H^s}$ to obtain $\|D^2F\|_{H^s}\lesssim M$. Finally differentiate $Du\circ\Xi=D(F^3,F^4)(D\Xi)^{-1}$ and use the same product and composition bounds to obtain $\|D^2u\|_{H^s}\lesssim M$. The remaining $L^2$ bound follows from (iii) by time integration.
(v) The equation \eqref{s4:graph} is invariant under translations in time, and if $u$ solves it then so does
$(t,X)\mapsto\overline{u(2t_0-t,X)}$ (complex conjugation of the height): $J_0$ changes sign under the conjugation, and $g$,
$S$ are transformed by conjugation with it. The conjugate graph is again small in $\mathcal H$, so (iii), (iv) apply to it.
\end{proof}
\section{Schematic form of the equations and the bootstrap}\label{s5}

In this section we derive the equation of a normal variation $w$ and write the equations of $\lambda$ and of $w$ in one schematic form. We then reduce the nonlinear terms of the frequency-localized equations to a short list of types and set up the bootstrap. The estimates are proved in Sections~\ref{s6}--\ref{s9}.

The symbols introduced in this section and used until Section~\ref{s9} are the following: $\mathfrak{g}$ (a smooth function of the metric), $a_{<k}$ and $a_{\ge k}$ (low and high parts of a coefficient), $C_0$ and $C_1$ (coefficients of order zero and one), $B_*$ (the nonlocal part of the temporal connection), $\mathbf{N}_k$ (the source of a frequency piece), $\pi_\gamma$ (momentum density), $\mathcal{E}$, $\mathcal{M}_\gamma$, $\widetilde{\mathcal{M}}^\gamma$ (sources of mass and momentum), $d_k$ (sizes), $\mathcal{S}(f)$ (the quantity of the first bootstrap assumption) and $L_0$ (the constant of the second).

\subsection{The equation of a normal variation}
The structure equations of an immersion $F$ with complex normal frame $m=\nu_1+\I\nu_2$ are \eqref{s4:struct}, recalled from \cite[Section 2]{ZZ26}.
We write $\pa^A_\alpha=\pa_\alpha+\I A_\alpha$, $\pa^B_t=\pa_t+\I B$ and $\nabla^A=\nabla+\I A$. Since $m\cdot m=0$ and $m\cdot\bar m=2$, a real normal vector $\mathcal{W}$ is recovered from its complex component $\mathcal{W}\cdot m$ by $\mathcal{W}=\Re\big((\mathcal{W}\cdot m)\bar m\big)$. The rotation $J$ acts on the frame by $Jm=-\I m$. Hence $J\mathbf{H}=\Re(\I\psi\bar m)$, and in the gauge \eqref{s2:gauge} the flow reads as \eqref{s4:flow}.

Let $F(\vartheta,t,x)$ be a smooth one-parameter family of solutions of \eqref{s4:flow}, each with its own frame $m(\vartheta)$ and its own tangential field $V(\vartheta)$. We decompose the derivative in the parameter into its normal and tangential parts,
\[
  \pa_\vartheta F=\Re(w\bar m)+\tau^\gamma\pa_\gamma F,\qquad w:=\pa_\vartheta F\cdot m ,
\]
and call the complex function $w$ the \emph{normal variation} of the family. The solutions of the family may be written in different coordinates and frames. The next lemma shows that the equation of $w$ does not depend on these choices.

\begin{lemma}\label{s5:lem:eqw}
The normal variation satisfies
\begin{equation}\label{s5:eqw0}
  \I\pa^B_tw+\nabla^{A,\alpha}\nabla^A_\alpha w-\I V^\gamma\pa^A_\gamma w+\lambda^{\alpha\beta}\Re(\bar\lambda_{\alpha\beta}w)=0 .
\end{equation}
Equation \eqref{s5:eqw0} is the equation \eqref{s4:eqw} used in Section~\ref{s4}. Lemma~\ref{s4:lem:mass}(i) proves it there also for families that solve the flow only to first order. Hence a normal variation in the sense of Definition~\ref{s4:def:variation} is a solution of \eqref{s5:eqw0}. We give the proof again here because its intermediate identities \eqref{s5:var3} and \eqref{s5:dtlam} are used later in this paper.
Here $g$, $A$, $B$, $V$, $\lambda$ are those of the solution $F(\vartheta)$ at the given value of $\vartheta$. The equation does not involve $\tau$, $\pa_\vartheta V$, or the rotation $\pa_\vartheta\nu_1\cdot\nu_2$ of the frame in the parameter.
\end{lemma}

The idea of the proof is to take the normal part of $\pa_t\pa_\vartheta F=\pa_\vartheta\pa_tF$. The tangential part of this identity is the linearized equation of the gauge, which loses derivatives. The normal part gives a closed equation for $w$.

\begin{proof}
\emph{Step 1: derivatives of the tangent vectors and of the frame.} Let $\pa_\bullet$ be a derivative in a parameter ($\vartheta$ or $t$) and write $\pa_\bullet F=\Re(\omega\bar m)+T^\gamma\pa_\gamma F$. Differentiating in $x_\alpha$ and using \eqref{s4:struct},
\begin{align*}
  \pa_\bullet\pa_\alpha F&=\Re\big(\pa_\alpha\omega\,\bar m\big)+\Re\big(\omega(\I A_\alpha\bar m-\bar\lambda_\alpha^\gamma\pa_\gamma F)\big)+\pa_\alpha T^\gamma\pa_\gamma F\\ &\quad+T^\gamma\big(\Gamma^\sigma_{\alpha\gamma}\pa_\sigma F+\Re(\lambda_{\alpha\gamma}\bar m)\big)\\
  &=\Re\big((\pa^A_\alpha\omega+\lambda_{\alpha\gamma}T^\gamma)\bar m\big)+\big(\nabla_\alpha T^\sigma-\Re(\omega\bar\lambda_\alpha^\sigma)\big)\pa_\sigma F .
\end{align*}
We abbreviate
\begin{equation}\label{s5:var1}
  \pa_\bullet\pa_\alpha F=\Re(\omega_\alpha\bar m)+T_\alpha^\sigma\pa_\sigma F,\qquad\omega_\alpha:=\pa^A_\alpha\omega+\lambda_{\alpha\gamma}T^\gamma,\quad T_\alpha^\sigma:=\nabla_\alpha T^\sigma-\Re(\omega\bar\lambda_\alpha^\sigma).
\end{equation}
Since $m\cdot\pa_\gamma F=0$ and $m\cdot m=0$, the derivative of the frame is
\begin{equation}\label{s5:var2}
  \pa_\bullet m=-\I B^\bullet m-\omega^\gamma\pa_\gamma F,\qquad B^\bullet:=\pa_\bullet\nu_1\cdot\nu_2 ,
\end{equation}
where we used $\pa_\gamma F\cdot\pa_\bullet m=-\pa_\bullet\pa_\gamma F\cdot m=-\omega_\gamma$. For $\pa_\bullet=\pa_t$ we have $\omega=\I\psi$, $T=V$ and $B^\bullet=B$ by \eqref{s4:flow}. For $\pa_\bullet=\pa_\vartheta$ we have $\omega=w$ and $T=\tau$.

\emph{Step 2: the variation of the second fundamental form.} From $\lambda_{\alpha\beta}=\pa_\alpha\pa_\beta F\cdot m$, \eqref{s5:var1}, \eqref{s5:var2} and \eqref{s4:struct},
\begin{align*}
  \pa_\bullet\lambda_{\alpha\beta}&=\pa_\alpha\big(\Re(\omega_\beta\bar m)+T_\beta^\sigma\pa_\sigma F\big)\cdot m+\pa_\alpha\pa_\beta F\cdot\pa_\bullet m\\
  &=\pa^A_\alpha\omega_\beta+T_\beta^\sigma\lambda_{\alpha\sigma}-\Gamma^\gamma_{\alpha\beta}\omega_\gamma-\I B^\bullet\lambda_{\alpha\beta},
\end{align*}
that is,
\begin{equation}\label{s5:var3}
  (\pa_\bullet+\I B^\bullet)\lambda_{\alpha\beta}=\nabla^A_\alpha\omega_\beta+T_\beta^\sigma\lambda_{\alpha\sigma}.
\end{equation}
The metric varies by $\pa_\bullet g_{\alpha\beta}=T_{\alpha\beta}+T_{\beta\alpha}=\nabla_\alpha T_\beta+\nabla_\beta T_\alpha-2\Re(\omega\bar\lambda_{\alpha\beta})$. Hence, for $\psi=g^{\alpha\beta}\lambda_{\alpha\beta}$,
\begin{align*}
  (\pa_\bullet+\I B^\bullet)\psi&=\nabla^{A,\alpha}\omega_\alpha+T^{\alpha\sigma}\lambda_{\alpha\sigma}-\big(2\nabla^\alpha T^\beta-2\Re(\omega\bar\lambda^{\alpha\beta})\big)\lambda_{\alpha\beta}\\
  &=\nabla^{A,\alpha}\pa^A_\alpha\omega+\nabla^{A,\alpha}\lambda_{\alpha\gamma}\,T^\gamma+\lambda_{\alpha\gamma}\nabla^\alpha T^\gamma\\
  &\quad+\nabla^\alpha T^\sigma\lambda_{\alpha\sigma}-2\nabla^\alpha T^\beta\lambda_{\alpha\beta}+\lambda_{\alpha\beta}\Re(\omega\bar\lambda^{\alpha\beta}).
\end{align*}
The three terms with $\nabla T$ cancel, and $\nabla^{A,\alpha}\lambda_{\alpha\gamma}=\pa^A_\gamma\psi$ by the Codazzi equations \eqref{s2:constraints}. Therefore
\begin{equation}\label{s5:var4}
  (\pa_\bullet+\I B^\bullet)\psi=\nabla^{A,\alpha}\nabla^A_\alpha\omega+\lambda^{\alpha\beta}\Re(\bar\lambda_{\alpha\beta}\omega)+T^\gamma\pa^A_\gamma\psi .
\end{equation}

\emph{Step 3: the normal part of $\pa_t\pa_\vartheta F=\pa_\vartheta\pa_tF$.} We take the inner product with $m$. On the left, by \eqref{s5:var1} and \eqref{s5:var2} for $\pa_t$,
\[
  \pa_t\big(\Re(w\bar m)+\tau^\gamma\pa_\gamma F\big)\cdot m=\pa_tw+\I Bw+\tau^\gamma\big(\I\pa^A_\gamma\psi+\lambda_{\gamma\sigma}V^\sigma\big).
\]
On the right, by \eqref{s5:var1} and \eqref{s5:var2} for $\pa_\vartheta$, and since $\pa_\vartheta V^\gamma\pa_\gamma F$ is tangent,
\[
  \pa_\vartheta\big(\Re(\I\psi\bar m)+V^\gamma\pa_\gamma F\big)\cdot m=\I(\pa_\vartheta+\I B^\vartheta)\psi+V^\gamma\big(\pa^A_\gamma w+\lambda_{\gamma\sigma}\tau^\sigma\big).
\]
The terms $\lambda_{\gamma\sigma}\tau^\gamma V^\sigma$ cancel. We insert \eqref{s5:var4} with $\omega=w$ and $T=\tau$. Then the terms $\I\tau^\gamma\pa^A_\gamma\psi$ cancel as well, and we obtain
\[
  \pa^B_tw=\I\nabla^{A,\alpha}\nabla^A_\alpha w+\I\lambda^{\alpha\beta}\Re(\bar\lambda_{\alpha\beta}w)+V^\gamma\pa^A_\gamma w .
\]
Multiplication by $\I$ gives \eqref{s5:eqw0}.
\end{proof}

Two consequences of the computation will be used. First, \eqref{s5:eqw0} is a linear Schr\"odinger equation for $w$ whose coefficients are those of the equation of $\lambda$. In particular, no difference between the coefficients of two solutions appears. Multiplying \eqref{s5:eqw0} by $\bar w$ and taking the imaginary part gives the mass law of Lemma~\ref{s4:lem:mass}. Second, \eqref{s5:var3} for $\pa_\bullet=\pa_t$ is the evolution equation of $\lambda$ in the form
\begin{equation}\label{s5:dtlam}
  \pa_t\lambda_{\alpha\beta}=\nabla^A_\alpha\big(\I\pa^A_\beta\psi+\lambda_{\beta\gamma}V^\gamma\big)+\big(\nabla_\beta V^\sigma+\Im(\psi\bar\lambda_\beta^\sigma)\big)\lambda_{\alpha\sigma}-\I B\lambda_{\alpha\beta},
\end{equation}
which will be used in Section~\ref{s7} to exchange two spatial derivatives of $\psi$ for a time derivative of $\lambda$.

\subsection{The common equation of \texorpdfstring{$\lambda$}{lambda} and \texorpdfstring{$w$}{w} in the gauge}
\emph{Functions of the metric.} We write $\mathfrak{g}$ for any smooth function of $g$ defined near $g=I_2$, for example a component of $g^{-1}$ or $\sqrt{\det g}$. It may be tensor-valued and may change from one occurrence to the next. In the $L$-notation a factor $\mathfrak{g}$ is written as a coefficient in front: $\mathfrak{g}L(\cdot,\dots)$. With this convention
\[
  \Gamma=\mathfrak{g}\,\pa_xh,\qquad V=\mathfrak{g}\,\pa_xh+\mathfrak{g}\,W,\qquad U=\mathfrak{g}\,\mathscr{A},\qquad\nabla\mathscr{A}=\pa_x\mathscr{A}+\mathfrak{g}\,\mathscr{A}\mathscr{A},
\]
where products such as $\mathscr{A}\mathscr{A}$ stand for linear combinations of products of components.

\emph{The temporal connection.} By \eqref{s2:gauge}, $B=\nabla^\alpha A_\alpha+\mathcal{F}$ and $\mathcal{F}=B_*+\frac12|\psi|^2$ with the real function
\[
  B_*:=\delta^{\alpha\alpha'}\mathscr{R}_{\alpha'}\big(\mathscr{R}_\gamma\Re(\lambda^\gamma_\alpha\bar\psi)+\mathscr{R}_\sigma\Im(\lambda^\gamma_\alpha\bar\lambda^\sigma_\gamma)\big)=\mathscr{R}\mathscr{R}\big(\mathfrak{g}\,\lambda\bar\lambda\big).
\]
It is nonlocal, and we keep it on the left of the equations as a real potential.

\emph{Expansion of \eqref{s5:eqw0}.} For a scalar $w$,
\begin{align*}
  \nabla^{A,\alpha}\nabla^A_\alpha w&=g^{\alpha\beta}\big(\pa^2_{\alpha\beta}w-\Gamma^\gamma_{\alpha\beta}\pa_\gamma w\big)+2\I A^\alpha\pa_\alpha w\\ &\quad+\big(\I\nabla^\alpha A_\alpha-A^\alpha A_\alpha\big)w,\\
  \I\pa^B_tw-\I V^\gamma\pa^A_\gamma w&=\I\pa_tw-\I V^\gamma\pa_\gamma w+\big(V^\gamma A_\gamma-B\big)w .
\end{align*}
We write the principal part in divergence form, $g^{\alpha\beta}\pa^2_{\alpha\beta}w=\pa_\alpha(g^{\alpha\beta}\pa_\beta w)-\pa_\alpha g^{\alpha\beta}\pa_\beta w$. We also use $\nabla_\alpha g^{\alpha\beta}=0$, which reads $\pa_\alpha g^{\alpha\beta}+g^{\alpha\gamma}\Gamma^\beta_{\alpha\gamma}=-g^{\alpha\beta}\Gamma^\gamma_{\gamma\alpha}=-\frac12g^{\alpha\beta}\pa_\alpha\log\det g$. With $U^\alpha=2A^\alpha-V^\alpha$, the equation \eqref{s5:eqw0} becomes
\begin{equation}\label{s5:eqwgauge}
\begin{aligned}
  &\I(\pa_t+U^\alpha\pa_\alpha)w+\pa_\alpha(g^{\alpha\beta}\pa_\beta w)-B_*w\\ &\qquad=-\tfrac12g^{\alpha\beta}\pa_\alpha(\log\det g)\,\pa_\beta w\\
  &\qquad\quad+\big((1-\I)\nabla^\alpha A_\alpha+A^\alpha A_\alpha-V^\alpha A_\alpha+\tfrac12|\psi|^2\big)w\\
  &\qquad\quad-\lambda^{\alpha\beta}\Re(\bar\lambda_{\alpha\beta}w).
\end{aligned}
\end{equation}

\emph{The equation of $\lambda$.} We treat \eqref{s2:eqlam} in the same way. We move $\I(V-2A)^\sigma\nabla_\sigma\lambda_{\alpha\beta}$ to the left and insert $B=\nabla^\sigma A_\sigma+B_*+\frac12|\psi|^2$. Then we expand the covariant derivatives of the tensor $\lambda$,
\[
  \nabla_\sigma\lambda_{\alpha\beta}=\pa_\sigma\lambda_{\alpha\beta}-\Gamma^\gamma_{\sigma\alpha}\lambda_{\gamma\beta}-\Gamma^\gamma_{\sigma\beta}\lambda_{\alpha\gamma}.
\]
The difference $\nabla^\sigma\nabla_\sigma\lambda_{\alpha\beta}-\pa_\sigma(g^{\sigma\sigma'}\pa_{\sigma'}\lambda_{\alpha\beta})$ consists of first-order terms with coefficients $\mathfrak{g}\,\pa_xh$ and of zero-order terms with coefficients $\mathfrak{g}\,\pa_x^2h$ and $\mathfrak{g}\,\pa_xh\,\pa_xh$. The difference $U^\sigma(\nabla_\sigma-\pa_\sigma)\lambda$ is of the form $\mathfrak{g}\,\mathscr{A}\mathscr{A}\lambda$, and the terms $\lambda\nabla V$ are of the form $(\mathfrak{g}\,\pa_x\mathscr{A}+\mathfrak{g}\,\mathscr{A}\mathscr{A})\lambda$. The scalar coefficient is the same as in the second line of \eqref{s5:eqwgauge}.

\emph{The common form.} Both equations are therefore of the form
\begin{equation}\label{s5:eqphi}
  \I(\pa_t+U^\alpha\pa_\alpha)\phi+\pa_\alpha(g^{\alpha\beta}\pa_\beta\phi)-B_*\phi=C_1\pa_x\phi+C_0\phi,\qquad\phi\in\{\lambda,w\},
\end{equation}
with coefficients of the schematic form
\begin{equation}\label{s5:coeff}
  U=\mathfrak{g}\,\mathscr{A},\qquad C_1=\mathfrak{g}\,\pa_xh,\qquad C_0\in\big\{\mathfrak{g}\,\pa_x\mathscr{A},\ \mathfrak{g}\,\mathscr{A}\mathscr{A},\ \mathfrak{g}\,\lambda\bar\lambda,\ \mathfrak{g}\,\lambda\lambda\big\},\qquad B_*=\mathscr{R}\mathscr{R}(\mathfrak{g}\,\lambda\bar\lambda).
\end{equation}
On the right of \eqref{s5:eqphi}, $\phi$ stands for any component of $\phi$ or of $\bar\phi$. For $\phi=\lambda$ the equation is a system for the components $\lambda_{\alpha\beta}$. The term $\lambda^{\alpha\beta}\Re(\bar\lambda_{\alpha\beta}w)$ contains $\bar w$ with the coefficient $\frac12\lambda^{\alpha\beta}\lambda_{\alpha\beta}$, which is why $C_0$ contains both $\mathfrak{g}\lambda\bar\lambda$ and $\mathfrak{g}\lambda\lambda$.

The rest of the argument rests on three features of \eqref{s5:eqphi}. First, the principal part, the transport field $U$ and the potential $B_*$ are real and are the same for $\lambda$ and for $w$. Second, the first-order coefficients on the right contain only $\pa_xh$, not $A$. Third, the equation of $w$ is linear in $w$, with coefficients that depend on the background only.

\emph{The metric velocity.} By \eqref{s2:eqg}, the time derivative of the metric is of the same form as $C_0$:
\begin{equation}\label{s5:dtg}
  \pa_tg,\ \pa_tg^{-1}\in\big\{\mathfrak{g}\,\pa_x\mathscr{A},\ \mathfrak{g}\,\mathscr{A}\mathscr{A},\ \mathfrak{g}\,\lambda\bar\lambda\big\},
\end{equation}
since $g^{\alpha\beta}\pa^2_{\alpha\beta}g$ and $\pa_xW$ are of the first kind, the products of Christoffel symbols and $\Gamma W$ of the second, and the curvature terms of the third.

\subsection{The frequency-localized equation and the types of source terms}
For a coefficient $a$ and $k\ge0$ we write
\[
  a_{<k}:=P_{\le k-10}\,a,\qquad a_{\ge k}:=a-a_{<k},
\]
and for the potential $B_{<k}:=P_{\le k-10}B_*$. For $k<10$ the cutoff index is negative, and the low part is zero. The only exception is the metric: we keep the constant matrix in $g^{-1}_{<k}:=I_2+P_{\le k-10}(g^{-1}-I_2)$ at every $k$. Let $Q_k\in\{P_k,P_{k,\gamma}\}$ and $\phi_k=Q_k\phi$. We apply $Q_k$ to \eqref{s5:eqphi} and keep on the left the low parts of the three real coefficients:
\begin{equation}\label{s5:eqk}
  \I(\pa_t+U^\alpha_{<k}\pa_\alpha)\phi_k+\pa_\alpha(g^{\alpha\beta}_{<k}\pa_\beta\phi_k)-B_{<k}\phi_k=\mathbf{N}_k,
\end{equation}
\begin{equation}\label{s5:Nk}
\begin{aligned}
  \mathbf{N}_k={}&Q_k\big(C_1\pa_x\phi+C_0\phi\big)-\I Q_k\big(U^\alpha_{\ge k}\pa_\alpha\phi\big)+Q_k\big((B_*-B_{<k})\phi\big)-\pa_\alpha Q_k\big(g^{\alpha\beta}_{\ge k}\pa_\beta\phi\big)\\
  &-\I[Q_k,U^\alpha_{<k}]\pa_\alpha\phi-\pa_\alpha\big([Q_k,g^{\alpha\beta}_{<k}]\pa_\beta\phi\big)+[Q_k,B_{<k}]\phi .
\end{aligned}
\end{equation}
Here $\mathbf{N}_k$ is defined by \eqref{s5:eqk}, and \eqref{s5:Nk} is an identity. By \eqref{s2:BA} the coefficients $g^{-1}_{<k}$, $U_{<k}$, $B_{<k}$ and their first spatial derivatives are bounded on $[0,T]\times\mathbb{R}^2$. By smoothness and the equation, $\phi_k$ and $\pa_t\phi_k$ are continuous in time with values in every $H^m$, which justifies the integrations by parts below. We keep $U_{<k}$ and $B_{<k}$ on the left because, tested against the density of a wave, $U$ and $B_*$ themselves are not small enough, while their derivatives are. On the left they enter only through commutators, and a commutator replaces $K\,U_{<k}$ by $\pa_xU_{<k}$.

We now sort the terms of $\mathbf{N}_k$ by frequency. As in Section~\ref{s3}, $K=2^k$ and $J=2^j$. We decompose $\phi=\sum_j\phi_j$, $\phi_j=P_j\phi$, on the right of \eqref{s5:Nk}; the piece $\phi_j$ has frequencies comparable to $J$, and the output of $Q_k$ has frequencies comparable to $K$. The coefficients in the commutators have frequencies at most $2^{-9}K$, so only $|j-k|\le2$ contributes there. In all other terms, if $|j-k|>4$, then $J$ and $K$ differ by a factor at least $2^4$. A product of a coefficient with $\phi_j$ can then reach the frequencies of $Q_k$ only if the coefficient carries the difference, so the coefficient is restricted to frequencies $\gtrsim\max(J,K)$. Using \eqref{s3:commutator}, every term of $\mathbf{N}_k$ is of one of the following types.
\begin{equation}\label{s5:types}
\begin{aligned}
  &\text{(N0) zero order:}&&Q_kL\big(C_0,\phi_j\big),\\ &&& C_0\in\{\mathfrak{g}\,\pa_x\mathscr{A},\ \mathfrak{g}\,\mathscr{A}\mathscr{A},\ \mathfrak{g}\,\lambda\bar\lambda,\ \mathfrak{g}\,\lambda\lambda,\ B_*-B_{<k}\};\\
  &\text{(N1) first order:}&&Q_kL\big(\mathfrak{g}\,\pa_xh,\pa_x\phi_j\big),\qquad Q_kL\big((\mathfrak{g}\,\mathscr{A})_{\ge k},\pa_x\phi_j\big);\\
  &\text{(N2) metric tail:}&&\pa_xQ_kL\big(g^{-1}_{\ge k},\pa_x\phi_j\big);\\
  &\text{(N3) commutators } (|j-k|\le2)\text{:}&&L\big(\pa_xg^{-1}_{<k},\pa_x\phi_j\big),\quad L\big(\pa_xU_{<k},\phi_j\big),\quad K^{-1}L\big(\pa_xB_{<k},\phi_j\big);\\
  &\text{(N4) comparable cubic:}&&Q_kL\big(\lambda_{k_1},\bar\lambda_{k_2}\text{ or }\lambda_{k_2},\phi_{k_3}\big),\qquad|k_i-k|\le6 .
\end{aligned}
\end{equation}
The term (N4) is the part of (N0) with $C_0=\mathfrak{g}\lambda\bar\lambda$ or $\mathfrak{g}\lambda\lambda$ in which all three waves have frequency comparable to $K$. We list it separately because it is the only term without room; see \eqref{s5:comparable} below. In (N3) the derivative that falls on the whole commutator has been absorbed, since the commutator has frequencies $\lesssim K$:
\[
  \pa_\alpha\big([Q_k,g^{\alpha\beta}_{<k}]\pa_\beta\phi_j\big)=K\cdot K^{-1}L\big(\pa_xg^{-1}_{<k},\pa_x\phi_j\big).
\]
For this identity only the mass of the commutator kernel is needed, which we now compute. Let $q_K$ be the kernel of $Q_k$ and $a$ a coefficient. By the mean value formula,
\[
  \begin{aligned}
  [Q_k,a]f(x)&=\int q_K(y)\big(a(x-y)-a(x)\big)f(x-y)\,dy\\
  &=-\int_0^1\!\!\int q_K(y)\,y\cdot\nabla a(x-sy)\,f(x-y)\,dy\,ds .
  \end{aligned}
\]
This is a bilinear expression in $\nabla a$ and $f$, translated by $sy$ and by $y$ with $0\le s\le1$. Its kernel is a finite measure of mass at most $\int|y||q_K(y)|\,dy\lesssim K^{-1}$, which is the factor $K^{-1}$ above. The outer derivative $\pa_\alpha$ acts on a function of frequency $\lesssim K$, so it can be written with a reproducing kernel at frequency $K$ and costs the factor $K$.

\emph{A second localization.} In Section~\ref{s7} we shall also need the equation of a piece $R\,Q_k\phi$, where $R$ is a projection to a smaller region of frequencies. In this equation the principal part is truncated at a frequency $2^{m}\ll K$, and all of $U$ and $B_*$ are on the right:
\begin{equation}\label{s5:eqbox}
\begin{aligned}
  \big(\I\pa_t+\pa_\alpha(P_{\le m}g^{\alpha\beta})\pa_\beta\big)RQ_k\phi={}&RQ_k\big(C_1\pa_x\phi+C_0\phi+B_*\phi-\I U^\alpha\pa_\alpha\phi\big)\\
  &-\pa_\alpha RQ_k\big((P_{>m}g^{\alpha\beta})\pa_\beta\phi\big)-\pa_\alpha\big([RQ_k,P_{\le m}g^{\alpha\beta}]\pa_\beta\phi\big).
\end{aligned}
\end{equation}
Its terms are again of the types (N0)--(N3), with three changes. In (N1) the coefficient $(\mathfrak{g}\mathscr{A})_{\ge k}$ is replaced by $\mathfrak{g}\mathscr{A}$. In (N2) the tail $g^{-1}_{\ge k}$ is replaced by $P_{>m}g^{-1}$. Finally, (N3) consists of the single commutator $\pa_x[RQ_k,P_{\le m}g^{-1}]\pa_x\phi_j$.

\emph{The parabolic equations.} The coefficients $h$ and $A$ are estimated from \eqref{s2:eqg} and \eqref{s2:eqA}, which we now put in the form of perturbed heat equations. We write $g^{\alpha\beta}\pa^2_{\alpha\beta}h=\Delta h+\pa_\alpha((g^{\alpha\beta}-\delta^{\alpha\beta})\pa_\beta h)-\pa_\alpha g^{\alpha\beta}\pa_\beta h$ and $\nabla_\mu W_\nu=\pa_\mu W_\nu-\Gamma^\sigma_{\mu\nu}W_\sigma$. Then the equation of the metric is
\begin{equation}\label{s5:heath}
\begin{aligned}
  (\pa_t-\Delta)h_{\mu\nu}={}&\pa_\alpha\big((g^{\alpha\beta}-\delta^{\alpha\beta})\pa_\beta h_{\mu\nu}\big)+\mathfrak{g}\,\pa_xh\,\pa_xh+\mathfrak{g}\,\pa_xh\,W\\
  &+2\Re\,g^{\alpha\beta}\big(\lambda_{\alpha\beta}\bar\lambda_{\mu\nu}-\lambda_{\mu\alpha}\bar\lambda_{\beta\nu}\big)+\big(2\Im(\psi\bar\lambda_{\mu\nu})+\pa_\mu W_\nu+\pa_\nu W_\mu\big).
\end{aligned}
\end{equation}
For the connection, let $\mathcal{C}_\alpha^{\,j}:=\Im(\lambda^\gamma_\alpha\bar\lambda^{j}_\gamma)+\Re(\lambda^{j}_\alpha\bar\psi)$. By the definition of $\mathcal{F}$ and since $\mathbb{P}_{\mathrm{cf}}=-\mathscr{R}\otimes\mathscr{R}$,
\[
  \pa_j\mathcal{C}^{\,j}_\alpha+\pa_\alpha\big(\mathcal{F}-\tfrac12|\psi|^2\big)=\pa_j\mathcal{C}^{\,j}_\alpha+\pa_\alpha\mathscr{R}_b\mathscr{R}_j\mathcal{C}^{\,j}_b=\big(\mathbb{P}_{\mathrm{df}}\,\pa_j\mathcal{C}^{\,j}\big)_\alpha ,
\]
so that \eqref{s2:eqA} reads
\begin{equation}\label{s5:heatA}
  (\pa_t-\Delta)A=\pa_\alpha\big((g^{\alpha\beta}-\delta^{\alpha\beta})\pa_\beta A\big)+\mathbb{P}_{\mathrm{df}}\,\pa_j\mathcal{C}^{\,j}+\mathfrak{g}\,\mathscr{A}\,\pa_x\mathscr{A}+\mathfrak{g}\,\mathscr{A}\,\lambda\bar\lambda+\mathfrak{g}\,\mathscr{A}\mathscr{A}\mathscr{A}.
\end{equation}
The last three terms of \eqref{s5:heatA} collect $\pa_\alpha g^{\sigma\sigma'}\pa_{\sigma'}A_\sigma$, $\pa_\sigma g^{\sigma\sigma'}\pa_{\sigma'}A_\alpha$, $\pa_\alpha(\Gamma^\sigma A_\sigma)$, the terms in which a derivative of the metric or $V$ multiplies a product $\lambda\bar\lambda$, and the Christoffel symbols in $\nabla_\gamma\Re(\lambda^\gamma_\alpha\bar\psi)$. Thus the forcing terms of \eqref{s5:heath} and \eqref{s5:heatA} are of five types:
\begin{equation}\label{s5:heattypes}
\begin{aligned}
  &\text{(F1) principal perturbation:}&&\pa_x\big((g^{-1}-I_2)\pa_xh\big),\quad\pa_x\big((g^{-1}-I_2)\pa_xA\big);\\
  &\text{(F2) products of two factors:}&&\mathfrak{g}\,\mathscr{A}\mathscr{A};\\
  &\text{(F3) real curvature:}&&2\Re\,g^{\alpha\beta}(\lambda_{\alpha\beta}\bar\lambda_{\mu\nu}-\lambda_{\mu\alpha}\bar\lambda_{\beta\nu}),\qquad\mathbb{P}_{\mathrm{df}}\,\pa_j\mathcal{C}^{\,j};\\
  &\text{(F4) imaginary curvature with $W$:}&&2\Im(\psi\bar\lambda_{\mu\nu})+\pa_\mu W_\nu+\pa_\nu W_\mu;\\
  &\text{(F5) cubic terms:}&&\mathfrak{g}\,\mathscr{A}\,\pa_x\mathscr{A},\quad\mathfrak{g}\,\mathscr{A}\,\lambda\bar\lambda,\quad\mathfrak{g}\,\mathscr{A}\mathscr{A}\mathscr{A}.
\end{aligned}
\end{equation}
In (F3) and (F4), consider the part in which two comparable high frequencies of $\lambda$ produce a low frequency. A bilinear estimate cannot bound this part, so it is treated by the two structure facts of Section~\ref{s7:structure}.

\subsection{Balance laws of mass and momentum}
Let $f=\phi_k$ be a solution of \eqref{s5:eqk}. Its momentum density, its momentum flux and its raised momentum density are
\[
  \pi_\gamma:=\Im(\bar f\pa_\gamma f),\qquad\Phi^\alpha_\gamma:=2\Re\big(\pa_\gamma\bar f\,g^{\alpha\beta}_{<k}\pa_\beta f\big)-\tfrac12\pa_\gamma\big(g^{\alpha\beta}_{<k}\pa_\beta|f|^2\big)+U^\alpha_{<k}\pi_\gamma,\qquad\pi^\gamma:=g^{\gamma\beta}_{<k}\pi_\beta .
\]

\begin{lemma}[Balance laws]\label{s5:lem:balance}
The following identities hold.
\begin{align}
  \pa_t|f|^2+\pa_\alpha\big(2\pi^\alpha+U^\alpha_{<k}|f|^2\big)&=2\mathcal{E},&\mathcal{E}&:=\Im(\mathbf{N}_k\bar f)+\tfrac12(\pa_\alpha U^\alpha_{<k})|f|^2,\label{s5:mass}\\
  \pa_t\pi_\gamma+\pa_\alpha\Phi^\alpha_\gamma&=2\mathcal{M}_\gamma,&&\label{s5:mom}\\
  \pa_t\pi^\gamma+\pa_\alpha\big(g^{\gamma\beta}_{<k}\Phi^\alpha_\beta\big)&=2\widetilde{\mathcal{M}}^\gamma,&&\label{s5:raised}
\end{align}
with the momentum sources
\begin{equation}\label{s5:momsource}
\begin{aligned}
  2\mathcal{M}_\gamma={}&2\Re(\pa_\gamma\bar f\,\mathbf{N}_k)-\pa_\gamma\Re(\bar f\,\mathbf{N}_k)+(\pa_\alpha U^\alpha_{<k})\pi_\gamma-(\pa_\gamma U^\alpha_{<k})\pi_\alpha\\
  &-(\pa_\gamma g^{\alpha\beta}_{<k})\Re(\pa_\alpha\bar f\pa_\beta f)-(\pa_\gamma B_{<k})|f|^2,\\
  2\widetilde{\mathcal{M}}^\gamma={}&2g^{\gamma\beta}_{<k}\mathcal{M}_\beta+(\pa_tg^{\gamma\beta}_{<k})\pi_\beta+(\pa_\alpha g^{\gamma\beta}_{<k})\Phi^\alpha_\beta .
\end{aligned}
\end{equation}
The identities are algebraic: they hold for every solution of an equation of the form \eqref{s5:eqk} with a real symmetric matrix, a real vector field and a real potential in place of $g^{-1}_{<k}$, $U_{<k}$, $B_{<k}$.
\end{lemma}

The potential does not appear in the fluxes, and its gradient is a source of momentum. We do not write $(\pa_\gamma B_{<k})|f|^2$ as $\pa_\gamma(B_{<k}|f|^2)-B_{<k}\pa_\gamma|f|^2$, because $B_{<k}|f|^2$ is not small enough to be treated as a flux.

\begin{proof}
In this proof we write $G=g^{-1}_{<k}$, $U=U_{<k}$, $B=B_{<k}$, $\mathbf{N}=\mathbf{N}_k$. The equation \eqref{s5:eqk} is
\begin{equation}\label{s5:dtf}
  \pa_tf=-U^\alpha\pa_\alpha f+\I\pa_\alpha(G^{\alpha\beta}\pa_\beta f)-\I Bf-\I\mathbf{N}.
\end{equation}
\emph{Mass.} Since $G$ is real and symmetric, $\Im(\pa_\alpha\bar f\,G^{\alpha\beta}\pa_\beta f)=0$ and $\Re\big(\bar f\,\I\pa_\alpha(G^{\alpha\beta}\pa_\beta f)\big)=-\pa_\alpha(G^{\alpha\beta}\pi_\beta)$. Hence
\[
  \pa_t|f|^2=2\Re(\bar f\pa_tf)=-U^\alpha\pa_\alpha|f|^2-2\pa_\alpha(G^{\alpha\beta}\pi_\beta)+2\Im(\bar f\mathbf{N}),
\]
which is \eqref{s5:mass} after writing $U^\alpha\pa_\alpha|f|^2=\pa_\alpha(U^\alpha|f|^2)-(\pa_\alpha U^\alpha)|f|^2$.

\emph{Momentum.} We start from
\begin{equation}\label{s5:dtpi}
  \pa_t\pi_\gamma=2\Im(\pa_t\bar f\,\pa_\gamma f)+\pa_\gamma\Im(\bar f\pa_tf),
\end{equation}
which follows from $\Im(\bar f\pa_\gamma\pa_tf)=\pa_\gamma\Im(\bar f\pa_tf)+\Im(\pa_t\bar f\pa_\gamma f)$. For the second term of \eqref{s5:dtpi} we insert \eqref{s5:dtf} and use $\Re(\bar f\pa_\alpha(G^{\alpha\beta}\pa_\beta f))=\frac12\pa_\alpha(G^{\alpha\beta}\pa_\beta|f|^2)-G^{\alpha\beta}\Re(\pa_\alpha\bar f\pa_\beta f)$:
\[
  \Im(\bar f\pa_tf)=-U^\alpha\pi_\alpha+\tfrac12\pa_\alpha(G^{\alpha\beta}\pa_\beta|f|^2)-G^{\alpha\beta}\Re(\pa_\alpha\bar f\pa_\beta f)-B|f|^2-\Re(\bar f\mathbf{N}).
\]
For the first term, $2\Im(\pa_t\bar f\pa_\gamma f)=-2\Im(\pa_tf\,\pa_\gamma\bar f)$ and by \eqref{s5:dtf}
\[
  2\Im(\pa_t\bar f\,\pa_\gamma f)=2U^\alpha\Im(\pa_\alpha f\pa_\gamma\bar f)-2\Re\big(\pa_\alpha(G^{\alpha\beta}\pa_\beta f)\pa_\gamma\bar f\big)+B\pa_\gamma|f|^2+2\Re(\pa_\gamma\bar f\,\mathbf{N}).
\]
In the second term on the right we move $\pa_\alpha$ to the outside; by the symmetry of $G$,
\begin{multline*}
  -2\Re\big(\pa_\alpha(G^{\alpha\beta}\pa_\beta f)\pa_\gamma\bar f\big)=-\pa_\alpha\big(2\Re(\pa_\gamma\bar f\,G^{\alpha\beta}\pa_\beta f)\big)\\
  +\pa_\gamma\big(G^{\alpha\beta}\Re(\pa_\alpha\bar f\pa_\beta f)\big)-(\pa_\gamma G^{\alpha\beta})\Re(\pa_\alpha\bar f\pa_\beta f).
\end{multline*}
We add the two contributions in \eqref{s5:dtpi}. The terms $\pm\pa_\gamma(G^{\alpha\beta}\Re(\pa_\alpha\bar f\pa_\beta f))$ cancel, and the potential leaves $B\pa_\gamma|f|^2-\pa_\gamma(B|f|^2)=-(\pa_\gamma B)|f|^2$. By $2\Im(\pa_\alpha f\pa_\gamma\bar f)=\pa_\gamma\pi_\alpha-\pa_\alpha\pi_\gamma$, the transport terms are
\[
  U^\alpha(\pa_\gamma\pi_\alpha-\pa_\alpha\pi_\gamma)-\pa_\gamma(U^\alpha\pi_\alpha)=-\pa_\alpha(U^\alpha\pi_\gamma)+(\pa_\alpha U^\alpha)\pi_\gamma-(\pa_\gamma U^\alpha)\pi_\alpha .
\]
Finally $\pa_\gamma\big(\frac12\pa_\alpha(G^{\alpha\beta}\pa_\beta|f|^2)\big)=\pa_\alpha\big(\frac12\pa_\gamma(G^{\alpha\beta}\pa_\beta|f|^2)\big)$. Collecting the divergences on the left gives \eqref{s5:mom} with the first formula of \eqref{s5:momsource}. The law \eqref{s5:raised} follows from \eqref{s5:mom} by the product rule.
\end{proof}

With $D^\alpha:=g^{\alpha\beta}_{<k}\pa_\beta$, the flux of the raised momentum is
\begin{equation}\label{s5:raisedflux}
  g^{\gamma\beta}_{<k}\Phi^\alpha_\beta=2\Re\big(D^\gamma\bar f\,D^\alpha f\big)-\tfrac12D^\gamma D^\alpha|f|^2+U^\alpha_{<k}\pi^\gamma ,
\end{equation}
whose first term is a nonnegative Hermitian form in $(D^1f,D^2f)$. The source $\widetilde{\mathcal{M}}$ of the raised momentum enters the bootstrap quantity \eqref{s5:S} below and is bounded in Section~\ref{s7} with the other sources. The lateral estimates of Section~\ref{s6} use \eqref{s5:mom}, where no derivative of the metric appears in the flux after one integration by parts.

\subsection{Sizes and the bootstrap assumptions}
We now set up the bootstrap. From now on until the end of Section~\ref{s8} we fix $\delta\le\varrho\le\frac13$; Remark~\ref{s5:rem:third} treats larger $\varrho$. We also fix a smooth solution $(h,\lambda,A)$ given by Theorem~\ref{s2:thm:apriori} with data of size $\varepsilon$ in $Y$, and a smooth solution $w$ of \eqref{s5:eqw0} on $[0,1]$ with $w(0)\in L^2$, all of whose Sobolev norms are finite.

\emph{Sizes.} For $k\ge0$ we set
\begin{equation}\label{s5:sizes}
  d_k:=\varepsilon\,2^{-\varrho k}\quad\text{for }\phi=\lambda,\qquad d_k^2:=\sum_{j\ge0}2^{-|j-k|/4}\|P_jw(0)\|^2_{L^2}\quad\text{for }\phi=w .
\end{equation}
When both waves occur we write $d_k^\lambda$, $d_k^w$. In both cases
\begin{equation}\label{s5:envelope}
  d_j\le2^{\theta_0|j-k|}d_k,\qquad\theta_0:=\max(\varrho,\tfrac18)<\tfrac12,\qquad\|Q_k\phi(0)\|_{L^2}\lesssim d_k,\qquad\sum_k(d^w_k)^2\lesssim\|w(0)\|^2_{L^2}.
\end{equation}
The normalized pieces are $u=\phi_k/d_k$.

\emph{Bootstrap assumptions.} For a piece $f=Q_k\phi$, with $\mathcal{E}$, $\mathcal{M}$, $\widetilde{\mathcal{M}}$ as in Lemma~\ref{s5:lem:balance} and the bracket of Definition~\ref{s3:def:bracket}, let
\begin{equation}\label{s5:S}
  \mathcal{S}(f):=\|\mathcal{E}\|_{L^1_{t,x}}+K^{-1}\Big(\sum_\gamma\|\mathcal{M}_\gamma\|_{L^1_{t,x}}+\sum_\gamma\|\widetilde{\mathcal{M}}^\gamma\|_{L^1_{t,x}}\Big)+\sum_{M\in2^{\mathbb{Z}},\,M\le K}M\,\big[\dot P_mU_{<k}\big]_f .
\end{equation}
Here $M=2^m$ runs over all dyadic numbers, also below one, and all norms are over $[0,T]\times\mathbb{R}^2$. Let $L_0\ge1$. We assume that for some $T\in(0,1]$, for $\phi\in\{\lambda_{\alpha\beta},w\}$, all $k\ge0$ and all $Q_k\in\{P_k,P_{k,\gamma}\}$,
\begin{equation}\label{s5:boot}
  \text{(a)}\quad\mathcal{S}(Q_k\phi)\le d_k^2,\qquad\qquad\text{(b)}\quad\|Q_k\phi\|_{L^4_{t,x}}\le L_0\,2^{\varrho k/2}\,d_k .
\end{equation}
Assumption (a) says that the piece $\phi_k$ carries its mass and its momentum almost as a free wave does, and that the transport field varies little along it. It contains no gain over the mass. Together with \eqref{s5:mass}, it gives
\begin{equation}\label{s5:massbound}
  \sup_{0\le t\le T}\|\phi_k(t)\|^2_{L^2}\le\|\phi_k(0)\|^2_{L^2}+2\|\mathcal{E}\|_{L^1_{t,x}}\lesssim d_k^2 .
\end{equation}
Assumption (b) allows the fourth norm of a piece to be larger than that of a free wave of the same mass by the factor $K^{\varrho/2}$. For $k=0$ it follows from \eqref{s5:massbound} and Bernstein's inequality.

\emph{Why (b) is the right assumption.} Consider the term (N4) in the mass source $\mathcal{E}$ of a piece $f$ of $w$. By H\"older's inequality and (b) for $\lambda$ and for $w$,
\begin{equation}\label{s5:comparable}
  \int_0^T\!\!\int\big|L(\lambda_{k_1},\bar\lambda_{k_2},w_{k_3})\,\bar f\big|\,dxdt\lesssim\|\lambda_k\|^2_{L^4}\|w_k\|^2_{L^4}\le L_0^4\,K^{2\varrho}(d^\lambda_k)^2(d^w_k)^2=L_0^4\,\varepsilon^2(d_k^w)^2 ,
\end{equation}
where $\lambda_k$, $w_k$ stand for pieces at frequencies comparable to $K$. The powers of $K$ cancel exactly: the loss $K^{\varrho/2}$ of each of the four factors is paid by the decay $K^{-2\varrho}$ of $(d^\lambda_k)^2$. No bilinear estimate improves \eqref{s5:comparable}, because the four waves may travel together. A loss $K^{\varrho'/2}$ with $\varrho'>\varrho$ in (b) would leave the positive power $K^{2(\varrho'-\varrho)}$. So the bootstrap can close only if the fourth norm of a piece of a solution is in fact bounded by $CK^{\varrho/2}$ times its mass, with a constant that does not depend on $L_0$. Section~\ref{s8} answers whether this is true, and the threshold $\rc$ appears there.

\emph{What is to be proved.} We shall prove the following. There are constants $C_*$ and, for every $L_0$, $C(L_0)$, depending only on $\delta$ and $\varrho$, such that the assumptions \eqref{s5:boot} on $[0,T]$ imply
\begin{align}
  \mathcal{S}(Q_k\phi)&\le C(L_0)\,\varepsilon\,d_k^2,\label{s5:improve1}\\
  \|Q_k\phi\|_{L^4_{t,x}}&\le C_*\,2^{\varrho k/2}\,d_k\qquad\text{if }C(L_0)\varepsilon\le1\text{ and }\varrho\ge\rc .\label{s5:improve2}
\end{align}
We then choose $L_0=2C_*$, and after that $\varepsilon$ with $C(L_0)\varepsilon\le\frac12$. With these choices both assumptions are recovered with half the constants. The continuity argument and the passage from \eqref{s5:massbound} to the bound \eqref{s4:L2w} for $w$ are carried out in Section~\ref{s9}.

\emph{Logical order.} The estimates are proved in the following order, each step using only the preceding ones and the a priori bound \eqref{s2:BA}.
\begin{enumerate}
\item From (a) alone: the lateral estimates of Proposition~\ref{s6:prop:lateral} for every piece of $\lambda$ and of $w$, in particular the bilinear estimate for two pieces of separated frequencies.
\item From Step 1 and (b) for the pieces of $\lambda$: the bounds for the coefficients $h$, $A$, $W$ and for functions of the metric integrated along a wave (Proposition~\ref{s7:prop:coeff}). The wave here is any function satisfying the conclusions of Step 1 and a bound for its fourth norm; no equation for it is used.
\item From Steps 1, 2 and (b): the bound \eqref{s5:improve1} (Proposition~\ref{s7:prop:source}). This improves (a).
\item From Steps 1--3: the pieces of $\phi_k$ in frequency boxes of size $K^{3/5}$ satisfy the hypotheses of the pair estimate (Proposition~\ref{s7:prop:H}), with constants independent of $L_0$ once $C(L_0)\varepsilon\le1$.
\item The pair estimate (Theorem~\ref{s8:thm:pair}) and the estimate for high relative frequencies (Proposition~\ref{s9:prop:high}) give \eqref{s5:improve2}. This improves (b).
\end{enumerate}
The constant $L_0$ enters Steps 2--4 only through products $C(L_0)\varepsilon$, so that there is no circularity in the choice of $L_0$ and $\varepsilon$.

\begin{remark}\label{s5:rem:third}
The restriction $\varrho\le\frac13$ is harmless. A datum which is small in $Y$ at a regularity $\varrho>\frac13$ is small in $Y$ at the regularity $\frac13$, and the bound \eqref{s4:L2w} for normal variations, which is the only output of Sections~\ref{s5}--\ref{s9} used in the proof of Theorem~\ref{thm:A}, does not involve $\varrho$. So for $\varrho>\frac13$ we apply the bootstrap with $\varrho$ replaced by $\frac13$. At $\varrho=\frac13$, as for every $\varrho\in[\rc,\frac13]$, the improvement \eqref{s5:improve2} of (b) comes from the pair estimate of Section~\ref{s8}.
\end{remark}
\section{Bilinear estimates}\label{s6}

This section contains the lateral and bilinear estimates that follow from the bootstrap assumption (a) of \eqref{s5:boot} alone. They are proved for a single piece $f=\phi_k=Q_k\phi$, $\phi\in\{\lambda,w\}$, from its balance laws (Lemma~\ref{s5:lem:balance}). The fourth norm and assumption (b) are not used. We write $d=d_k$. Local symbols of this section: $\varpi,\jmath,\varsigma$ (density, current and source of a partner on the line), $\nu$ (a probability measure), $\kappa$ and $\Lambda$ (a kernel and a large constant), $\Omega_a,\Theta_a$ (a weight and its primitive) and $X_0,X_1$ (weighted norms).

The coefficients of \eqref{s5:eqk} enter only through the following bounds, which are consequences of \eqref{s2:BA}:
\begin{equation}\label{s6:coef}
  \|g^{-1}_{<k}-I_2\|_{L^\infty_{t,x}}+\|\pa_xg^{-1}_{<k}\|_{L^\infty_tL^2_x}+\|\pa^2_xg^{-1}_{<k}\|_{L^2_{t,x}}+K^{-1}\|U_{<k}\|_{L^\infty_{t,x}}\lesssim\varepsilon .
\end{equation}
Indeed $\|h\|_{L^\infty}\lesssim\varepsilon$ by Bernstein's inequality and the two homogeneous norms of \eqref{s2:BA}. The derivatives of the metric are $\pa_xg^{-1}=\mathfrak{g}\,\pa_xh$ and $\pa_x^2g^{-1}=\mathfrak{g}\,\pa^2_xh+\mathfrak{g}\,\pa_xh\,\pa_xh$, with $\|\pa_xh\,\pa_xh\|_{L^2_{t,x}}\le\|\pa_xh\|_{L^\infty_tL^2_x}\|\pa_xh\|_{L^2_tL^\infty_x}\lesssim\varepsilon^2$. Finally $\|U_{<k}\|_{L^\infty}\lesssim K\|\mathfrak{g}\mathscr{A}\|_{L^\infty_tL^2_x}\lesssim\varepsilon K$, where $\|W\|_{L^\infty_tL^2_x}\lesssim\varepsilon^2$ is proved in Lemma~\ref{s7:lem:prelim}. The projection $P_{\le k-10}$ has an integrable kernel and preserves all these norms.

\subsection{Lateral estimates with a moving test}\label{s6:lat}
Let $f=P_{k,\gamma}\phi$ be a piece in a cone, with $z=x_\gamma$ and $y=\hat x_\gamma$. A free wave at frequency $K$ in this cone crosses every hyperplane $\{z=z_0\}$ with speed $\sim K$, hence $\int\|f(t,z_0,\cdot)\|^2_{L^2_y}dt\lesssim K^{-1}\|f\|^2_{L^2}$. For solutions of \eqref{s5:eqk} this follows from the momentum law \eqref{s5:mom} tested with the indicator function of a half space \cite{ZZ26}.

For a bilinear estimate against a second wave one would like to integrate this bound in $z_0$ against the density of the second wave. If the second wave is a solution of a heat equation this is possible, because its density at a fixed $z_0$ is controlled uniformly in time. If the second wave is a solution of a Schr\"odinger equation at a lower frequency $J$, its density at a fixed $z_0$ is not controlled uniformly in time. The test must then move with the second wave. We therefore test the momentum law of $f$ with the primitive in $z$ of the transverse density of the partner at the same time. The time derivative of this test has two parts. The first is the current of the partner, which is smaller than the flux of $f$ by the factor $J/K$. The second is the mass source of the partner, which is bounded in $L^1_{t,x}$ by assumption (a) for the partner.

The next lemma states this argument for a general partner. It is the main tool of this section.

\begin{lemma}[Moving weight]\label{s6:lem:moving}
Let $k\ge1$ and let $f=P_{k,\gamma}\phi$ satisfy \eqref{s5:eqk} with
\begin{equation}\label{s6:hypf}
  \sup_{0\le t\le T}\|f(t)\|^2_{L^2}+K^{-1}\|\mathcal{M}_\gamma\|_{L^1_{t,x}}\le d^2 .
\end{equation}
Let $\varpi\ge0$, $\jmath$, $\varsigma$ be integrable functions on $[0,T]\times\mathbb{R}$, with $\varpi$ continuous in time with values in $L^1_z$, such that, with the balance law in the sense of distributions on $(0,T)\times\mathbb{R}$ and the bound of the current almost everywhere,
\begin{equation}\label{s6:partner}
  \pa_t\varpi+\pa_z\jmath=\varsigma,\qquad\sup_t\|\varpi(t)\|_{L^1_z}+\|\varsigma\|_{L^1_{t,z}}\le\mathfrak{m},\qquad|\jmath|\le c_1K\,(\nu*\varpi),
\end{equation}
where the balance law holds in the sense of distributions on $(0,T)\times\mathbb{R}$ and the bound of the current holds almost everywhere. Here $\nu$ is a probability measure on $\mathbb{R}$ that does not depend on $t$, and the convolution is in $z$. If $\varepsilon$ and $c_1$ are small enough, depending only on the cone, then
\begin{equation}\label{s6:moving}
  \sup_{a\in\mathbb{R}}\int_0^T\!\!\int_{\mathbb{R}^2}\varpi(t,z-a)\,|f(t,z,y)|^2\,dzdydt\lesssim K^{-1}d^2\,\mathfrak{m}.
\end{equation}
The same holds on any interval $[s,T]$ in place of $[0,T]$.
\end{lemma}

\begin{proof}
Let $\{|\xi|\le bK,\ |\xi_\gamma|\ge aK\}$ contain the Fourier support of $f$. Fix a large constant $\Lambda$ and let
\[
  \kappa(z):=\frac{K}{\pi\Lambda}\Big(1+\frac{K^2z^2}{\Lambda^2}\Big)^{-1},\qquad\Omega_a(t,z):=(\kappa*\varpi)(t,z-a),\qquad\Theta_a(t,z):=\int_{-\infty}^z\Omega_a(t,z')\,dz' .
\]
Then $\int\kappa=1$, $0\le\Theta_a\le\mathfrak{m}$ and $\pa_z\Theta_a=\Omega_a$. With $u=K|z|/\Lambda$ we also have
\[
  \frac{|\kappa'(z)|}{\kappa(z)}=\frac K\Lambda\cdot\frac{2u}{1+u^2}\le\frac K\Lambda .
\] We set
\[
  X_0:=\sup_a\int_0^T\!\!\int\Omega_a|f|^2\,dxdt,\qquad X_1:=\sup_a\int_0^T\!\!\int\Omega_a|\pa_\gamma f|^2\,dxdt ,
\]
which are finite because $\Omega_a\le\|\kappa\|_{L^\infty}\mathfrak{m}$.

\emph{Step 1: the cone.} On the Fourier support of $f$ the symbol $K/(\I\xi_\gamma)$ is smooth, so $Kf=\mathrm{k}_K*\pa_\gamma f$ with $\mathrm{k}_K=K^2\mathrm{k}(K\cdot)$ and $\mathrm{k}$ a Schwartz function. By the Cauchy--Schwarz inequality $|Kf|^2\le\|\mathrm{k}\|_{L^1}(|\mathrm{k}_K|*|\pa_\gamma f|^2)$. A translation of $f$ by $x'$ is a translation of the weight by $x'_\gamma$, which is absorbed by the supremum over $a$. This gives the first bound below; the second follows in the same way from $\pa_xf=K\tilde{\mathrm{k}}_K*f$:
\begin{equation}\label{s6:cone}
  K^2X_0\lesssim X_1,\qquad\sup_a\int_0^T\!\!\int\Omega_a|\pa_xf|^2\,dxdt\lesssim K^2X_0 .
\end{equation}
The time dependence of the weight plays no role here, since the convolutions are in space only.

\emph{Step 2: testing the momentum law.} We multiply \eqref{s5:mom} by $\Theta_a(t,z)$ and integrate over $[0,T]\times\mathbb{R}^2$. Since $\Theta_a$ depends on $x$ only through $z=x_\gamma$, only the component $\Phi^\gamma_\gamma$ of the flux remains after integration by parts:
\begin{equation}\label{s6:tested}
  \int_0^T\!\!\int\Omega_a\,\Phi^\gamma_\gamma\,dxdt=\Big[\int\Theta_a\pi_\gamma\,dx\Big]_{t=0}^{t=T}-\int_0^T\!\!\int\pa_t\Theta_a\,\pi_\gamma\,dxdt-2\int_0^T\!\!\int\Theta_a\,\mathcal{M}_\gamma\,dxdt .
\end{equation}
By \eqref{s6:hypf}, $\|\pi_\gamma(t)\|_{L^1_x}\le\|f\|_{L^2}\|\pa_\gamma f\|_{L^2}\le bKd^2$. Since $0\le\Theta_a\le\mathfrak{m}$, the boundary terms are at most $2bKd^2\mathfrak{m}$ and the last term is at most $2\mathfrak{m}\|\mathcal{M}_\gamma\|_{L^1_{t,x}}\le2Kd^2\mathfrak{m}$. This is the only place where the source of momentum enters, and it enters only through its norm in $L^1_{t,x}$. This suffices because the test $\Theta_a$ is a bounded function of $(t,z)$, and nothing else is known about it.

\emph{Step 3: the time derivative of the test.} We test the balance law in \eqref{s6:partner} against translates of $\kappa$ and of its primitive. This is allowed because $\kappa$ is smooth with integrable derivatives; we first insert a cutoff in $z$ and then remove it, using the integrability of $\varpi$, $\jmath$ and $\varsigma$. For almost every $t$ we obtain
\[
  \pa_t\Theta_a(t,z)=-(\kappa*\jmath)(t,z-a)+\Big(\kappa*\int_{-\infty}^{\,\cdot}\varsigma(t,z')\,dz'\Big)(z-a).
\]
The second term is bounded by $\|\varsigma(t)\|_{L^1_z}$, so its contribution to \eqref{s6:tested} is at most $\|\varsigma\|_{L^1_{t,z}}\sup_t\|\pi_\gamma\|_{L^1_x}\le bKd^2\mathfrak{m}$. In the first term we use the bound of the current. Since $\nu$ does not depend on time, $|(\kappa*\jmath)(t,z-a)|\le c_1K\int\Omega_{a+r}(t,z)\,d\nu(r)$, and by \eqref{s6:cone}
\[
  \begin{aligned}\Big|\int_0^T\!\!\int(\kappa*\jmath)(t,z-a)\,\pi_\gamma\,dxdt\Big|&\le c_1K\int\!\!\int_0^T\!\!\int\Omega_{a+r}|f||\pa_\gamma f|\,dxdt\,d\nu(r)\\ &\le c_1K\,(X_0X_1)^{1/2}\lesssim c_1X_1 .\end{aligned}
\]
Thus the partner may move, but only slowly compared with $f$.

\emph{Step 4: the flux.} We have
\[
  \Phi^\gamma_\gamma=2|\pa_\gamma f|^2+2\Re\big(\pa_\gamma\bar f\,(g^{\gamma\beta}_{<k}-\delta^{\gamma\beta})\pa_\beta f\big)-\tfrac12\pa_\gamma\big(g^{\gamma\beta}_{<k}\pa_\beta|f|^2\big)+U^\gamma_{<k}\pi_\gamma .
\]
The first term gives $2\int\!\!\int\Omega_a|\pa_\gamma f|^2$. By \eqref{s6:coef} and \eqref{s6:cone}, the second term contributes at most $C\varepsilon(X_1\cdot K^2X_0)^{1/2}\lesssim\varepsilon X_1$. The transport term contributes at most $C\varepsilon K(X_0X_1)^{1/2}\lesssim\varepsilon X_1$. In the third term we integrate by parts in $z$, so that the derivative falls on the weight and not on the metric. Then we use $|\pa_z\Omega_a|\le(K/\Lambda)\Omega_a$:
\[
  \Big|\tfrac12\int_0^T\!\!\int\pa_z\Omega_a\,g^{\gamma\beta}_{<k}\pa_\beta|f|^2\,dxdt\Big|\lesssim\frac K\Lambda\int_0^T\!\!\int\Omega_a|f||\pa_xf|\,dxdt\lesssim\Lambda^{-1}K^2X_0\lesssim\Lambda^{-1}X_1 .
\]

\emph{Step 5: conclusion.} Taking the supremum over $a$ in \eqref{s6:tested} we have shown
\[
  2X_1\le CKd^2\mathfrak{m}+C(\varepsilon+\Lambda^{-1}+c_1)X_1 .
\]
We choose $\Lambda$ large, then $\varepsilon$ and $c_1$ small, and obtain $X_1\lesssim Kd^2\mathfrak{m}$, hence $X_0\lesssim K^{-1}d^2\mathfrak{m}$ by \eqref{s6:cone}. It remains to remove $\kappa$. The function $n(t,z):=\|f(t,z,\cdot)\|^2_{L^2_y}$ is nonnegative and its Fourier transform in $z$ is supported in $[-2bK,2bK]$. Hence $n=\varphi_K*n$ with $\varphi_K=K\varphi(K\cdot)$, $\varphi$ a Schwartz function on $\mathbb{R}$, and $|\varphi_K|\le C_\Lambda\kappa$. Since $\varpi\ge0$ and $\kappa$ is even,
\[
  \int\varpi(t,z-a)\,n(t,z)\,dz\le C_\Lambda\int\varpi(t,z-a)\,(\kappa*n)(t,z)\,dz=C_\Lambda\int\Omega_a(t,z)\,n(t,z)\,dz ,
\]
and \eqref{s6:moving} follows from the bound of $X_0$.
\end{proof}

\begin{proposition}[Lateral estimates]\label{s6:prop:lateral}
Assume \eqref{s2:BA} with $\varepsilon$ small, and the bootstrap assumption (a) of \eqref{s5:boot} for all pieces of $\lambda$ and of $w$. Let $f=P_{k,\gamma}\phi$, $\phi\in\{\lambda,w\}$, $k\ge1$, with $z=x_\gamma$, $y=\hat x_\gamma$. Then
\begin{equation}\label{s6:hyper}
  \sup_{z\in\mathbb{R}}\int_0^T\|f(t,z,\cdot)\|^2_{L^2_y}\,dt\lesssim K^{-1}d_k^2 .
\end{equation}
Moreover there is $c_0$ such that for every $j\le k-c_0$, every $\phi'\in\{\lambda,w\}$, every piece $Q_j\in\{P_j,P_{j,\gamma'}\}$, every shift $a\in\mathbb{R}$ and every $s$ with $|s|\le T$
\begin{equation}\label{s6:lateral}
  \int_{\{t:\ t,\,t-s\in[0,T]\}}\!\int_{\mathbb{R}}\|f(t,z,\cdot)\|^2_{L^2_y}\,\|Q_j\phi'(t-s,z+a,\cdot)\|^2_{L^2_y}\,dzdt\lesssim K^{-1}d_k^2\,(d_j^{\phi'})^2 .
\end{equation}
The constants depend only on $\delta$, $\varrho$ and the cutoffs.
\end{proposition}

\begin{proof}
By \eqref{s5:massbound} and (a), $f$ satisfies \eqref{s6:hypf} with $Cd_k^2$ in place of $d^2$.

For \eqref{s6:hyper} we apply Lemma~\ref{s6:lem:moving} with a partner that does not depend on time: $\varpi(z)=\eta(z)$, a nonnegative function with integral one, $\jmath=\varsigma=0$, $\mathfrak{m}=1$. Letting $\eta$ tend to the Dirac mass gives \eqref{s6:hyper} at every point $a$.

For \eqref{s6:lateral} let $v:=Q_j\phi'$, a solution of \eqref{s5:eqk} with $j$ in place of $k$, and let
\[
  \varpi(t,z):=\int|v(t-s,z,y)|^2dy,\qquad\jmath:=\int\big(2g^{\gamma\beta}_{<j}\,\Im(\bar v\pa_\beta v)+U^\gamma_{<j}|v|^2\big)(t-s,z,y)\,dy ,
\]
for $t$ with $t,t-s\in[0,T]$. We integrate the mass law \eqref{s5:mass} of $v$ in $y$. Since $v$ and $\pa_tv$ are continuous in time with values in every $H^m$, the component of the flux in the direction of $y$ integrates to zero, the marginals are integrable, and $\varpi$ is continuous in time with values in $L^1_z$. We obtain \eqref{s6:partner} with $\varsigma=2\int\mathcal{E}_v\,dy$, where $\mathcal{E}_v$ is the mass source of $v$. By \eqref{s5:massbound} and assumption (a) for $v$,
\[
  \sup_t\|\varpi(t)\|_{L^1_z}+\|\varsigma\|_{L^1_{t,z}}\le\sup_t\|v(t)\|^2_{L^2}+2\|\mathcal{E}_v\|_{L^1_{t,x}}\lesssim(d^{\phi'}_j)^2 .
\]
It remains to bound the current. Since $v$ has frequencies $\le2J$, we can write $\pa_\beta v=J\,\mathrm{k}_J*v$ with a Schwartz function $\mathrm{k}$. By the Cauchy--Schwarz inequality, $|\pa_\beta v|^2\le J^2\|\mathrm{k}\|_{L^1}(|\mathrm{k}_J|*|v|^2)$. Integrating in $y$ gives $\int|\pa_xv|^2dy\le CJ^2(\nu_0*\varpi)$, where $\nu_0$ is the marginal in $z$ of $|\mathrm{k}_J|/\|\mathrm{k}\|_{L^1}$, a probability measure independent of time. With $2|v||\pa_xv|\le J|v|^2+J^{-1}|\pa_xv|^2$ and $\|U_{<j}\|_{L^\infty}\lesssim\varepsilon J$ from \eqref{s6:coef},
\[
  |\jmath|\le CJ\,\big(\tfrac12(\delta_0+\nu_0)*\varpi\big).
\]
So \eqref{s6:partner} holds with $\nu=\frac12(\delta_0+\nu_0)$ and $c_1=CJ/K\le C2^{-c_0}$, which is small if $c_0$ is large. Lemma~\ref{s6:lem:moving} on $[\max(0,s),\min(T,T+s)]$, with $\varpi(t,z+a)$ in place of $\varpi(t,z)$, gives \eqref{s6:lateral}.
\end{proof}

A static test would not suffice for \eqref{s6:lateral}. It yields \eqref{s6:hyper}, and \eqref{s6:hyper} can be integrated against a partner only if $\sup_t\|P_j\phi'(t,z,\cdot)\|^2_{L^2_y}$ is integrable in $z$. This fails for a wave. The delay $s$ and the shift $a$ are needed in Section~\ref{s7} for two reasons. Through the heat equation, a coefficient at time $t$ is produced by the waves at earlier times $t-s$. In addition, the kernels of the $L$-notation shift the factors.

We record the consequences in the form in which they are used.

\begin{corollary}\label{s6:cor:bil}
Under the assumptions of Proposition~\ref{s6:prop:lateral}, let $\phi_k=Q_k\phi$ be any piece and $\phi'_j=P_j\phi'$. If $|j-k|\ge c_0$, then for all $0\le s\le T$
\begin{equation}\label{s6:sep}
  \sup_{x_0\in\mathbb{R}^2}\Big(\int_s^T\!\!\int|\phi_k(t,x)|^2|\phi'_j(t-s,x-x_0)|^2\,dxdt\Big)^{1/2}\lesssim\Big(\frac{\min(J,K)}{\max(J,K)}\Big)^{1/2}d_k^{\phi}\,d_j^{\phi'},
\end{equation}
and the same with the delay on the other factor. If in addition assumption (b) of \eqref{s5:boot} holds, then
\begin{equation}\label{s6:sum}
  \sum_{j\ge0}\sup_{x_0}\big\|\phi_k\,(\phi'_j)^{x_0}\big\|_{L^2_{t,x}}\lesssim L_0^2\,K^{\varrho}\,d^\phi_k\,d^{\phi'}_k,\qquad\sum_{j\ge0}\sup_{x_0}\big\|\phi_k\,(\lambda_j)^{x_0}\big\|_{L^2_{t,x}}\lesssim L_0^2\,\varepsilon\,d^\phi_k ,
\end{equation}
and for every function $a$ on $[0,T]\times\mathbb{R}^2$
\begin{equation}\label{s6:bracketL2}
  [a]_{\phi_k}\lesssim\min\big(\|a\|_{L^1_tL^\infty_x},\ L_0^2K^{\varrho}\|a\|_{L^2_{t,x}}\big)\,d_k^2 .
\end{equation}
\end{corollary}

\begin{proof}
Let $j\le k-c_0$. A piece $Q_k\phi$ is a sum of boundedly many pieces in cones, so we may assume that $\phi_k=P_{k,\gamma}\phi$. For fixed $t$ and $z$ the function $y\mapsto\phi'_j(t-s,z,y)$ has frequencies $\le2J$, so that $\|\phi'_j(t-s,z,\cdot)\|^2_{L^\infty_y}\lesssim J\|\phi'_j(t-s,z,\cdot)\|^2_{L^2_y}$ by Bernstein's inequality in one dimension. Hence the integral in \eqref{s6:sep} is at most $CJ$ times the left side of \eqref{s6:lateral} with $a=-(x_0)_\gamma$. By \eqref{s6:lateral} it is therefore at most $C(J/K)\,d_k^2\,(d^{\phi'}_j)^2$, and taking the square root gives \eqref{s6:sep}. The case $j\ge k+c_0$ is the same with the roles exchanged and the delay on the lower frequency. A delay on the higher frequency is an advance of the lower one after the change of variable
$t\mapsto t+s$, which is the case $s<0$ of \eqref{s6:lateral}.

In \eqref{s6:sum} the terms with $|j-k|<c_0$ are bounded by H\"older's inequality and (b) by $L_0^2K^{\varrho/2}J^{\varrho/2}d_kd_j$, and the others by \eqref{s6:sep}. By \eqref{s5:envelope} the sum over $j$ is then bounded by $\sum_j2^{-(1/2-\theta_0)|j-k|}d_kd_k$, which converges since $\theta_0<\frac12$. For $\phi'=\lambda$ we use $d^\lambda_j=\varepsilon J^{-\varrho}$ directly: $(J/K)^{1/2}J^{-\varrho}\le K^{-\varrho}$ for $J\le K$ since $\varrho<\frac12$, and $(K/J)^{1/2}J^{-\varrho}\le K^{-\varrho}(K/J)^{1/2}$ for $J\ge K$. The bound \eqref{s6:bracketL2} is H\"older's inequality with \eqref{s5:massbound} and with (b).
\end{proof}

The estimate \eqref{s6:sep} is the bilinear estimate of free waves: two waves of frequencies $J\ll K$ separate at speed $K$, and the gain is the square root of the ratio. The first bound of \eqref{s6:sum} shows where the bootstrap is tight: the comparable frequencies contribute $K^{\varrho}$, with no gain.
\section{Nonlinear estimates}\label{s7}

This section has three tasks. We estimate the coefficients of the equations along a wave. We then bound the sources of the frequency pieces, which improves the bootstrap assumption (a). Finally we verify the hypotheses of the pair estimate of Section~\ref{s8} for the pieces in frequency boxes.

\emph{Logical order.} We assume throughout the a priori bound \eqref{s2:BA} and the bootstrap assumptions \eqref{s5:boot} on $[0,T]$. We also use Proposition~\ref{s6:prop:lateral} and Corollary~\ref{s6:cor:bil}, which follow from (a). Section~\ref{s7:prelim} collects bounds for the coefficients in Lebesgue norms. These use \eqref{s2:BA}, and for products of two pieces of $\lambda$ also (b) and \eqref{s6:sep} for $\lambda$. Section~\ref{s7:structure} contains algebraic identities. In Section~\ref{s7:coeff} the coefficients are integrated against $|v|^2$, where $v$ is a \emph{test wave}. A test wave is any function with the four properties (V1)--(V4) of Definition~\ref{s7:def:test}, and no equation for $v$ is used. Section~\ref{s7:source} applies this with $v=\phi_k/d_k$ to the sources of $\phi_k$. Section~\ref{s7:boxes} applies it with $v$ a density built from the box pieces of $\phi_k$ averaged along rays. Nothing in this section uses Section~\ref{s8}.

Constants denoted by $C(L_0)$ are polynomial in $L_0$. All other constants depend only on $\delta$, $\varrho$ and the cutoffs. We recall that $\delta\le\varrho\le\frac13$, and that $\rc=(\sqrt{89}-7)/10=0.2434\ldots$ and $t_c=2\rc$ are the numbers fixed in Section~\ref{s3}. \par The symbols local to this section are $q_j$, $R_{\alpha\beta,j}$, $E_{\gamma\alpha\beta}$, $D_{\alpha\beta}$, $e_j$ (Section~\ref{s7:structure}); $\varkappa$ (conformal factor of the data); $v$, $[a]^*_v$, $\ell_v$, $b_M$, $\beta_M$, $\alpha=0.99$, $\zeta=(1-2\varrho)(1+\varrho)/3$ (Section~\ref{s7:coeff}); and the objects attached to boxes listed at the head of Section~\ref{s7:boxes}.

\subsection{Preliminary bounds}\label{s7:prelim}
We first recall the definition of the correction $W$ from \cite[Lemma 6.3]{ZZ26}. Let
\begin{equation}\label{s7:q}
  q_j:=\Delta^{-1}P_j\big(\delta^{\mu\nu}\lambda_{\mu\nu}\big),\qquad\psi_j:=P_j\psi,\qquad j\ge1 .
\end{equation}
Then
\begin{equation}\label{s7:W}
  W_\alpha:=\sum_{\substack{j,j'\ge4\\|j-j'|\le4}}W_\alpha[j,j'],\qquad W_\alpha[j,j']:=-\tfrac12\,\Pi_{\ge4}\,\Im\big(\pa_\alpha\bar q_j\,\psi_{j'}-\bar q_j\,\pa_\alpha\psi_{j'}\big),
\end{equation}
where $\Pi_{\ge4}=\sum_{k\ge4}\Pi_k$ restricts the product to output frequencies $\ge2^4$ and to pairs of comparable input frequencies above the output frequency. We use two remarks on the operator $\Pi_{\ge4}$. First, for fixed $(j,j')$ the two factors are already localized. Hence only boundedly many inner projections of $\Pi_k$ act, and the outer projections $P_k$ are summed over an interval of $k$. Therefore $\Pi_{\ge4}$ acts on the product $F_jG_{j'}$ of two localized functions as a finite sum of differences of two low-pass filters, with integrable kernels uniformly in $(j,j')$. Indeed, $P_{k_1}F_j\ne0$ only for $|k_1-j|\le1$, and similarly for $G_{j'}$. For each of these boundedly many pairs $(k_1,k_2)$ the condition $k_1\ge k-4$ restricts $k$ to an interval $4\le k\le k_1+4$, and
\[
  \sum_{k=4}^{k_1+4}P_k\big(P_{k_1}F_j\,P_{k_2}G_{j'}\big)=\big(P_{\le k_1+4}-P_{\le3}\big)\big(P_{k_1}F_j\,P_{k_2}G_{j'}\big).
\]
Since $\pa_xq_j=J^{-1}L(\lambda_j)$ and $q_j\pa_x\psi_{j'}=J^{-1}L(\lambda_j,\psi_{j'})$ for $|j-j'|\le4$,
\begin{equation}\label{s7:Wschem}
  W[j,j']=J^{-1}L\big(\lambda_j,\psi_{j'}\big).
\end{equation}
Second, at output frequencies much smaller than $J$ the inner restrictions of $\Pi_k$ are void. Indeed, two inner frequencies whose sizes differ by a factor $\ge2$ cannot add up to a frequency much smaller than both. Hence for $m\le j-8$
\begin{equation}\label{s7:Wid}
  \dot P_mW_\alpha[j,j']=\dot P_m(1-P_{\le3})W^{\mathrm{id}}_\alpha[j,j'],\qquad W^{\mathrm{id}}_\alpha[j,j']:=-\tfrac12\Im\big(\pa_\alpha\bar q_j\,\psi_{j'}-\bar q_j\,\pa_\alpha\psi_{j'}\big).
\end{equation}

\begin{lemma}[Bounds in Lebesgue norms]\label{s7:lem:prelim}
Let $m\ge0$, $n\ge1$, $M=2^m$, $N=2^n$, and write $a_{>n}=P_{>n}a$.
\begin{enumerate}
\item[(i)] For each component of $\mathscr{A}=(\pa_xh,A,W)$,
\begin{equation}\label{s7:A}
\begin{gathered}
  \|P_m\mathscr{A}\|_{L^\infty_tL^2_x}+M\|P_m\mathscr{A}\|_{L^2_{t,x}}\lesssim C(L_0)\,\varepsilon M^{-\varrho},\qquad\|\mathscr{A}\|_{L^2_tL^\infty_x}+\|\pa_x\mathscr{A}\|_{L^2_{t,x}}\lesssim C(L_0)\varepsilon,\\
  \|\mathscr{A}_{>n}\|_{L^2_tL^\infty_x}+\|\pa_x\mathscr{A}_{>n}\|_{L^2_{t,x}}+N^{1/2}\|\mathscr{A}_{>n}\|_{L^2_tL^2_zL^\infty_y}\lesssim C(L_0)\,\varepsilon N^{-\varrho}.
\end{gathered}
\end{equation}
For $\pa_xh$ and $A$ the constants do not depend on $L_0$, and $\|P_mW\|_{L^\infty_tL^2_x}\lesssim\varepsilon^2M^{-2\varrho}$ with a constant independent of $L_0$.
\item[(ii)] For every function $\mathfrak{g}$ of the metric, with $\mathfrak{g}_0:=\mathfrak{g}(I_2)$, and for $M>1$,
\begin{equation}\label{s7:g}
  \|\mathfrak{g}-\mathfrak{g}_0\|_{L^\infty}\lesssim\varepsilon,\qquad M\|P_m\mathfrak{g}\|_{L^\infty_tL^2_x}+M^2\|P_m\mathfrak{g}\|_{L^2_{t,x}}+\|P_m\mathfrak{g}\|_{L^\infty_{t,x}}\lesssim\varepsilon M^{-\varrho}.
\end{equation}
\item[(iii)] $\|\psi_j\|_{L^\infty_tL^2_x}\lesssim\varepsilon J^{-\varrho}$, $\ \|\psi_j\|_{L^4_{t,x}}+\|\lambda_j\|_{L^4_{t,x}}\lesssim L_0\varepsilon J^{-\varrho/2}$, $\ \|\pa_x^iq_j\|_{L^4_{t,x}}\lesssim L_0\varepsilon J^{i-2-\varrho/2}$ for $0\le i\le3$.
\item[(iv)] For the coefficients of \eqref{s5:coeff},
\begin{equation}\label{s7:C0}
  \begin{gathered}\|C_0\|_{L^2_{t,x}}\lesssim C(L_0)\varepsilon,\qquad\|B_*\|_{L^2_{t,x}}\lesssim C(L_0)\varepsilon^2,\\\|(C_0)_{>n}\|_{L^2_{t,x}}+\|(B_*)_{>n}\|_{L^2_{t,x}}+N\|(\mathfrak{g}\mathscr{A})_{>n}\|_{L^2_{t,x}}\lesssim C(L_0)\,\varepsilon N^{-\varrho},\end{gathered}
\end{equation}
and $\|P_m\pa_tg\|_{L^2_{t,x}}+\|P_m\pa_tg^{-1}\|_{L^2_{t,x}}\lesssim C(L_0)\,\varepsilon M^{-\varrho}$.
\end{enumerate}
\end{lemma}

\begin{proof}
(i) For $\pa_xh$ and $A$ the first bound is \eqref{s2:BA2}. The others follow from it by summation of $M^{-\varrho}$ and by Bernstein's inequality,
\[
  \|P_m\mathscr{A}\|_{L^\infty_x}\lesssim M\|P_m\mathscr{A}\|_{L^2_x},\qquad\|P_m\mathscr{A}\|_{L^2_zL^\infty_y}\lesssim M^{1/2}\|P_m\mathscr{A}\|_{L^2_x},
\]
where the second is Bernstein's inequality in $y$ alone. For $W$ we use \eqref{s7:Wschem}. The piece $P_mW[j,j']$ vanishes unless $M\lesssim J$, and by Bernstein's inequality from $L^1_x$ to $L^2_x$
\[
  \|P_mW[j,j']\|_{L^\infty_tL^2_x}\lesssim MJ^{-1}\|\lambda_j\|_{L^\infty_tL^2_x}\|\psi_{j'}\|_{L^\infty_tL^2_x}\lesssim\varepsilon^2MJ^{-1-2\varrho},
\]
\[
  \|W[j,j']\|_{L^2_{t,x}}\lesssim J^{-1}\|\lambda_j\|_{L^4}\|\psi_{j'}\|_{L^4}\lesssim L_0^2\varepsilon^2J^{-1-\varrho},
\]
by (iii). Summing over $J\gtrsim M$ gives the bounds for $P_mW$.

(ii) The first bound follows from $\|h\|_{L^\infty}\lesssim\varepsilon$. Let $M>1$. Since $\pa_x\mathfrak{g}=\mathfrak{g}'\pa_xh$ with another function $\mathfrak{g}'$ of the metric, $P_m\mathfrak{g}=M^{-1}L(P_m(\mathfrak{g}'\pa_xh))$. For $M\le2^4$ this gives the bounds at once, since $\mathfrak{g}'$ is bounded and $\|\pa_xh\|_{L^\infty_tL^2_x}+\|\pa_xh\|_{L^2_tL^\infty_x}\lesssim\varepsilon$. Let $M>2^4$, so that the cutoff index $m-4$ below is positive and $\mathfrak{g}'_{>m-4}$ contains no constant. In the product there are two cases. Either $\pa_xh$ has frequency $\gtrsim M$, and we use \eqref{s7:A} and the boundedness of $\mathfrak{g}'$. Or $\mathfrak{g}'$ has frequency $\gtrsim M$ and $\pa_xh$ has frequency $\lesssim M$. In the second case we first use $\|\mathfrak{g}'_{>m-4}\|_{L^\infty_tL^2_x}\lesssim M^{-1}\|\pa_x\mathfrak{g}'\|_{L^\infty_tL^2_x}\lesssim\varepsilon M^{-1}$ and $\|P_{\le m}\pa_xh\|_{L^\infty}\lesssim\varepsilon M^{1-\varrho}$, This gives $\|P_m\mathfrak{g}\|_{L^\infty_tL^2_x}\lesssim\varepsilon M^{-1-\varrho}$ for every function $\mathfrak{g}$ of the metric, with constants depending on the function. In particular it holds for $\mathfrak{g}'$. Using this for $\mathfrak{g}'$ and $\|\pa_xh\|_{L^2_tL^\infty_x}\lesssim\varepsilon$ gives $\|P_m\mathfrak{g}\|_{L^2_{t,x}}\lesssim\varepsilon M^{-2-\varrho}$. The bound in $L^\infty$ is Bernstein's inequality.

(iii) We write $\psi=g^{\alpha\beta}\lambda_{\alpha\beta}$ and $P_j\psi=P_j\big(P_{<j-4}g^{-1}\,\lambda_{\approx j}\big)+P_j\big(P_{\ge j-4}g^{-1}\,\lambda\big)$. The first term is bounded like $\lambda_j$. The second is bounded by $\|P_{\ge j-4}g^{-1}\|_{L^\infty}\lesssim\varepsilon J^{-\varrho}$ times $\|\lambda\|_{L^\infty_tL^2_x}\lesssim\varepsilon$. For the $L^4$ bound we use instead $\|\lambda\|_{L^4}\le\sum_i\|\lambda_i\|_{L^4}\lesssim L_0\varepsilon$, by (b). The bound for $q_j$ follows from \eqref{s7:q}.

(iv) We show the tail bounds. The bounds for the full coefficients are proved in the same way without the gain. In a product whose output has frequency $>N$, one factor has frequency $\gtrsim N$. For $\mathfrak{g}\,\pa_x\mathscr{A}$ this factor is either $\pa_x\mathscr{A}$, with $\|\pa_x\mathscr{A}_{\gtrsim N}\|_{L^2}\lesssim\varepsilon N^{-\varrho}$, or $\mathfrak{g}$. In the second case we use $\|\mathfrak{g}_{\gtrsim N}\|_{L^\infty}\lesssim\varepsilon N^{-\varrho}$ and $\|\pa_x\mathscr{A}\|_{L^2}\lesssim\varepsilon$. For $\mathfrak{g}\mathscr{A}$ we argue in the same way with $\|\mathscr{A}_{\gtrsim N}\|_{L^2}\lesssim\varepsilon N^{-1-\varrho}$. When $\mathfrak{g}$ has the high frequency we use $\|\mathfrak{g}_{\gtrsim N}\|_{L^2_tL^\infty_x}\lesssim\varepsilon N^{-1-\varrho}$ and $\|\mathscr{A}\|_{L^\infty_tL^2_x}\lesssim\varepsilon$. For $\mathfrak{g}\mathscr{A}\mathscr{A}$ we put the factor of high frequency in $L^\infty_tL^2_x$ and the other one in $L^2_tL^\infty_x$. For $\lambda\bar\lambda$, and in the same way for $\lambda\lambda$, we sum over the larger frequency $J\gtrsim N$ of the two factors. The pairs of comparable frequencies contribute $\|\lambda_j\|_{L^4}\|\lambda_{j'}\|_{L^4}\lesssim L_0^2\varepsilon^2J^{-\varrho}$, and the pairs with $i\le j-c_0$ contribute, by \eqref{s6:sep} for two pieces of $\lambda$,
\[
  \sum_{i\le j-c_0}\varepsilon^2(I/J)^{1/2}I^{-\varrho}J^{-\varrho}\lesssim\varepsilon^2J^{-2\varrho},
\]
because $\frac12-\varrho>0$. The sum over $J\gtrsim N$ is $\lesssim L_0^2\varepsilon^2N^{-\varrho}$. Without the restriction to $J\gtrsim N$ the same sums give $\|\lambda\bar\lambda\|_{L^2_{t,x}}\lesssim L_0^2\varepsilon^2$. The Riesz transforms in $B_*$ are bounded on $L^2$ and commute with $P_{>n}$. Finally $\pa_tg$ and $\pa_tg^{-1}$ are of the types of $C_0$ by \eqref{s5:dtg}.
\end{proof}

\subsection{Two structure facts and the structure of the data}\label{s7:structure}
The forcing terms (F3) and (F4) of the heat equations \eqref{s5:heath}, \eqref{s5:heatA} contain products $\lambda_j\bar\lambda_{j'}$ of two pieces of comparable high frequencies $J\gtrsim K$ whose output has a low frequency $M\ll K$. Integrated along a wave at frequency $K$, such a product has no bilinear gain. The bound \eqref{s6:bracketL2} gives $K^{\varrho}\|\lambda_j\bar\lambda_{j'}\|_{L^2}\approx\varepsilon^2$, with no decay in $M$. We need the decay $M^{-2\varrho}$. The decay comes from the fact that these products are derivatives. There are two mechanisms, both already present in \cite{ZZ26}. We need them in a sharper form, with two derivatives for the real part.

\begin{lemma}[Codazzi decomposition and null form]\label{s7:lem:codazzi}
\emph{(i)} Let $E_{\gamma\alpha\beta}:=\pa_\gamma\lambda_{\alpha\beta}-\pa_\alpha\lambda_{\gamma\beta}$. Then
\begin{equation}\label{s7:E}
  E_{\gamma\alpha\beta}=\Gamma^\sigma_{\gamma\beta}\lambda_{\alpha\sigma}-\Gamma^\sigma_{\alpha\beta}\lambda_{\gamma\sigma}-\I\big(A_\gamma\lambda_{\alpha\beta}-A_\alpha\lambda_{\gamma\beta}\big)=\mathfrak{g}\,\mathscr{A}\,\lambda ,
\end{equation}
and for $j\ge1$
\begin{equation}\label{s7:hess}
  P_j\lambda_{\alpha\beta}=\pa^2_{\alpha\beta}q_j+R_{\alpha\beta,j},\qquad R_{\alpha\beta,j}:=\Delta^{-1}P_j\big(\pa_\sigma E_{\sigma\alpha\beta}+\pa_\alpha E_{\sigma\beta\sigma}\big),
\end{equation}
with summation over $\sigma$ by $\delta^{\sigma\sigma}$, and
\begin{equation}\label{s7:Rbound}
  \|P_jE\|_{L^{4/3}_tL^4_x}+J\|R_j\|_{L^{4/3}_tL^4_x}\lesssim C(L_0)\,\varepsilon^2J^{-\varrho/2}.
\end{equation}
\emph{(ii)} For any two functions $q$, $q'$ and indices $\alpha,\beta,\mu,\nu$,
\begin{equation}\label{s7:null}
\begin{aligned}
  &\pa^2_{\alpha\beta}q\,\pa^2_{\mu\nu}q'-\pa^2_{\mu\alpha}q\,\pa^2_{\beta\nu}q'+\pa^2_{\mu\nu}q\,\pa^2_{\alpha\beta}q'-\pa^2_{\beta\nu}q\,\pa^2_{\mu\alpha}q'\\
  &\qquad=\pa^2_{\nu\beta}\big(\pa_\alpha q\,\pa_\mu q'\big)-\pa^2_{\nu\mu}\big(\pa_\alpha q\,\pa_\beta q'\big)-\pa^2_{\alpha\beta}\big(\pa_\nu q\,\pa_\mu q'\big)+\pa^2_{\alpha\mu}\big(\pa_\nu q\,\pa_\beta q'\big).
\end{aligned}
\end{equation}
\emph{(iii)} For any functions $V_\alpha$ and indices $\alpha,\beta,i$,
\begin{equation}\label{s7:exchange}
\begin{aligned}
  (P_j\lambda_{\alpha i})V_\beta-(P_j\lambda_{\beta i})V_\alpha={}&\pa_\alpha\big(\pa_iq_j\,V_\beta\big)-\pa_\beta\big(\pa_iq_j\,V_\alpha\big)-\pa_iq_j\,\big(\pa_\alpha V_\beta-\pa_\beta V_\alpha\big)\\
  &+R_{\alpha i,j}V_\beta-R_{\beta i,j}V_\alpha .
\end{aligned}
\end{equation}
\end{lemma}

\begin{proof}
(i) The first identity in \eqref{s7:E} is the Codazzi equation $\nabla^A_\gamma\lambda_{\alpha\beta}=\nabla^A_\alpha\lambda_{\gamma\beta}$ of \eqref{s2:constraints} with the covariant derivatives written out. The Christoffel symbols with the two lower indices $\gamma,\alpha$ cancel. For \eqref{s7:hess} we compute, using the symmetry of $\lambda$,
\[
  \Delta\lambda_{\alpha\beta}-\pa^2_{\alpha\beta}\big(\delta^{\sigma\sigma'}\lambda_{\sigma\sigma'}\big)=\pa_\sigma\big(\pa_\sigma\lambda_{\alpha\beta}-\pa_\alpha\lambda_{\sigma\beta}\big)+\pa_\alpha\big(\pa_\sigma\lambda_{\beta\sigma}-\pa_\beta\lambda_{\sigma\sigma}\big)=\pa_\sigma E_{\sigma\alpha\beta}+\pa_\alpha E_{\sigma\beta\sigma},
\]
and apply $\Delta^{-1}P_j$. We turn to \eqref{s7:Rbound}. In $P_j(\mathfrak{g}\mathscr{A}\lambda)$ one factor has frequency $\gtrsim J$. We use H\"older's inequality in $L^\infty\cdot L^2_tL^\infty_x\cdot L^4_{t,x}\subset L^{4/3}_tL^4_x$, with the gain from the factor of high frequency. This gain is $\|\mathfrak{g}_{\gtrsim J}\|_{L^\infty}\lesssim\varepsilon J^{-\varrho}$ by \eqref{s7:g}, $\|\mathscr{A}_{\gtrsim J}\|_{L^2_tL^\infty_x}\lesssim\varepsilon J^{-\varrho}$ by \eqref{s7:A}, or $\|\lambda_{\gtrsim J}\|_{L^4}\lesssim L_0\varepsilon J^{-\varrho/2}$. The operator $\Delta^{-1}P_j\pa_x$ has a kernel of mass $\lesssim J^{-1}$.

(ii) Let $\xi$ and $\eta$ be the frequencies of $q$ and $q'$. The symbol of the left side is
\[
  \xi_\alpha\xi_\beta\eta_\mu\eta_\nu-\xi_\mu\xi_\alpha\eta_\beta\eta_\nu+\xi_\mu\xi_\nu\eta_\alpha\eta_\beta-\xi_\beta\xi_\nu\eta_\mu\eta_\alpha=(\xi_\alpha\eta_\nu-\eta_\alpha\xi_\nu)(\xi_\beta\eta_\mu-\eta_\beta\xi_\mu),
\]
as one sees by expanding the product. Each factor is antisymmetric in $(\xi,\eta)$ and therefore unchanged if $\eta$, respectively $\xi$, is replaced by the output frequency $\xi+\eta$:
\[
  (\xi_\alpha\eta_\nu-\eta_\alpha\xi_\nu)(\xi_\beta\eta_\mu-\eta_\beta\xi_\mu)=\big(\xi_\alpha(\xi+\eta)_\nu-(\xi+\eta)_\alpha\xi_\nu\big)\big((\xi+\eta)_\beta\eta_\mu-\eta_\beta(\xi+\eta)_\mu\big).
\]
Expanding the right side gives four terms, each with two components of $\xi+\eta$, one of $\xi$ and one of $\eta$; they are the symbols of the four terms on the right of \eqref{s7:null}.

(iii) We insert $P_j\lambda_{\alpha i}=\pa_\alpha(\pa_iq_j)+R_{\alpha i,j}$ and use the product rule. The terms $\pa_iq_j\,\pa_\alpha V_\beta$ and $\pa_iq_j\,\pa_\beta V_\alpha$ are collected in the curl of $V$.
\end{proof}

The left side of \eqref{s7:null} is what the Gauss curvature term $\Re(\lambda_{\alpha\beta}\bar\lambda_{\mu\nu}-\lambda_{\mu\alpha}\bar\lambda_{\beta\nu})$ becomes when both factors are replaced by Hessians and the expression is symmetrized over the two orders of the pair of frequencies. The right side has two derivatives on the outside. The identity \eqref{s7:exchange} is weaker, with one derivative on the outside. In exchange, it applies to every expression that is antisymmetric under the exchange of one index of the first factor with one index of the second. With $V_\beta=P_{j'}\bar\lambda_{\beta l}$ the curl of $V$ is $P_{j'}\bar E_{\alpha\beta l}$.

\begin{lemma}[Time-derivative structure]\label{s7:lem:dt}
\emph{(i)} Let $D_{\alpha\beta}:=\pa_t\lambda_{\alpha\beta}-\I\pa^2_{\alpha\beta}\psi$. Then
\begin{equation}\label{s7:D}
  D_{\alpha\beta}=\pa_xL\big(\mathfrak{g}\mathscr{A},\lambda\big)+L\big(C_0,\lambda\big)+L\big(B_*,\lambda\big),\qquad\|P_jD\|_{L^{4/3}_tL^4_x}\lesssim C(L_0)\,\varepsilon^2J^{1-\varrho/2},
\end{equation}
and consequently
\begin{equation}\label{s7:dtq}
  \pa_tq_j=\I\psi_j+e_j,\qquad e_j:=\Delta^{-1}P_j\big(\delta^{\alpha\beta}D_{\alpha\beta}\big),\qquad\|e_j\|_{L^{4/3}_tL^4_x}\lesssim C(L_0)\,\varepsilon^2J^{-1-\varrho/2}.
\end{equation}
\emph{(ii)} For all $j,j'\ge1$,
\begin{equation}\label{s7:im1}
  2\Im\big(\bar\lambda_{\mu\nu,j}\psi_{j'}\big)+\pa_\mu W^{\mathrm{id}}_\nu[j,j']+\pa_\nu W^{\mathrm{id}}_\mu[j,j']=\Im\big(\bar\lambda_{\mu\nu,j}\psi_{j'}+\bar q_j\,\pa^2_{\mu\nu}\psi_{j'}+\bar R_{\mu\nu,j}\psi_{j'}\big),
\end{equation}
\begin{equation}\label{s7:im2}
  \Im\big(\bar\lambda_{\mu\nu,j'}\psi_j\big)+\Im\big(\bar q_j\,\pa^2_{\mu\nu}\psi_{j'}\big)=-\pa_t\Re\big(\bar q_j\lambda_{\mu\nu,j'}\big)+\Re\big(\bar e_j\lambda_{\mu\nu,j'}+\bar q_j\,P_{j'}D_{\mu\nu}\big).
\end{equation}
In particular, for every symmetric set $\mathcal{P}$ of pairs $(j,j')$,
\begin{equation}\label{s7:im3}
\begin{aligned}
  &\sum_{\mathcal{P}}\Big(2\Im\big(\bar\lambda_{\mu\nu,j}\psi_{j'}\big)+\pa_\mu W^{\mathrm{id}}_\nu[j,j']+\pa_\nu W^{\mathrm{id}}_\mu[j,j']\Big)\\
  &\quad=-\pa_t\sum_{\mathcal{P}}\Re\big(\bar q_j\lambda_{\mu\nu,j'}\big)\\
  &\qquad+\sum_{\mathcal{P}}\Big(\Im\big(\bar R_{\mu\nu,j}\psi_{j'}\big)+\Re\big(\bar e_j\lambda_{\mu\nu,j'}+\bar q_j\,P_{j'}D_{\mu\nu}\big)\Big).
\end{aligned}
\end{equation}
\end{lemma}

\begin{proof}
(i) By \eqref{s5:dtlam}, with $\nabla^A_\alpha\omega_\beta=\pa_\alpha\omega_\beta+\I A_\alpha\omega_\beta-\Gamma^\sigma_{\alpha\beta}\omega_\sigma$ and $\omega_\beta=\I\pa_\beta\psi-A_\beta\psi+\lambda_{\beta\gamma}V^\gamma$,
\[
  D_{\alpha\beta}=\pa_\alpha\big(-A_\beta\psi+\lambda_{\beta\gamma}V^\gamma\big)+\big(\I A_\alpha\delta^\sigma_\beta-\Gamma^\sigma_{\alpha\beta}\big)\omega_\sigma+\big(\nabla_\beta V^\sigma+\Im(\psi\bar\lambda^\sigma_\beta)\big)\lambda_{\alpha\sigma}-\I B\lambda_{\alpha\beta}.
\]
The first term is of the form $\pa_x(\mathfrak{g}\mathscr{A}\lambda)$. In the second, the part $\mathfrak{g}\mathscr{A}\,\pa_x\psi$ is written as $\pa_x(\mathfrak{g}\mathscr{A}\lambda)-\pa_x(\mathfrak{g}\mathscr{A})\lambda$, and the rest is $\mathfrak{g}\mathscr{A}\mathscr{A}\lambda$. The remaining terms are of the form $C_0\lambda$ and $B_*\lambda$, since $B=\nabla^\alpha A_\alpha+B_*+\frac12|\psi|^2$. For the bound we argue as for \eqref{s7:Rbound}. First, $\|P_j(\mathfrak{g}\mathscr{A}\lambda)\|_{L^{4/3}_tL^4_x}\lesssim C(L_0)\varepsilon^2J^{-\varrho/2}$, and the derivative costs $J$. For the terms of order zero, \eqref{s7:C0} (used with the gain $N^{-\varrho/2}$ only) and the $L^4$ bounds of $\lambda$ give $\|P_j(C_0\lambda)\|_{L^{4/3}_{t,x}}\lesssim C(L_0)\varepsilon^2J^{-\varrho/2}$. Then Bernstein's inequality from $L^{4/3}_x$ to $L^4_x$ costs $J$. Since $\Delta^{-1}P_j\delta^{\alpha\beta}\pa^2_{\alpha\beta}\psi=P_j\psi$, \eqref{s7:dtq} follows.

(ii) In the symmetrized gradient of $W^{\mathrm{id}}$ the two terms with one derivative on each factor cancel:
\[
  \pa_\mu W^{\mathrm{id}}_\nu+\pa_\nu W^{\mathrm{id}}_\mu=-\Im\big(\pa^2_{\mu\nu}\bar q_j\,\psi_{j'}\big)+\Im\big(\bar q_j\,\pa^2_{\mu\nu}\psi_{j'}\big).
\]
With $\pa^2_{\mu\nu}\bar q_j=\bar\lambda_{\mu\nu,j}-\bar R_{\mu\nu,j}$ from \eqref{s7:hess} this is \eqref{s7:im1}. For \eqref{s7:im2} we differentiate, using \eqref{s7:dtq} and the definition of $D$:
\begin{align*}
  -\pa_t\Re\big(\bar q_j\lambda_{\mu\nu,j'}\big)&=-\Re\big((-\I\bar\psi_j+\bar e_j)\lambda_{\mu\nu,j'}\big)-\Re\big(\bar q_j(\I\pa^2_{\mu\nu}\psi_{j'}+P_{j'}D_{\mu\nu})\big)\\
  &=\Im\big(\psi_j\bar\lambda_{\mu\nu,j'}\big)+\Im\big(\bar q_j\pa^2_{\mu\nu}\psi_{j'}\big)-\Re\big(\bar e_j\lambda_{\mu\nu,j'}+\bar q_jP_{j'}D_{\mu\nu}\big),
\end{align*}
where we used $\Re(\I z)=-\Im z$. Summing \eqref{s7:im1} over $\mathcal{P}$, and using the symmetry of $\mathcal{P}$ to replace $\sum_{\mathcal{P}}\Im(\bar\lambda_{\mu\nu,j}\psi_{j'})$ by $\sum_{\mathcal{P}}\Im(\bar\lambda_{\mu\nu,j'}\psi_j)$ before applying \eqref{s7:im2}, gives \eqref{s7:im3}.
\end{proof}

We summarize the mechanism. By the Codazzi equations, $\lambda_j$ is a Hessian up to a better term. The symmetrized gradient of $W$ was chosen in \cite{ZZ26} to move the two derivatives from $\bar q_j$ to $\psi_{j'}$. Finally, $\pa^2_{\mu\nu}\psi$ is $-\I\pa_t\lambda_{\mu\nu}$ up to a better term, while $\I\psi_j$ is $\pa_tq_j$. So the dangerous part of the imaginary curvature term is the time derivative of $\Re(\bar q_j\lambda_{\mu\nu,j'})$, a quantity that is smaller than $\lambda_j\bar\lambda_{j'}$ by the factor $J^{-2}$.

The third fact concerns the data of the heat equations.

\begin{lemma}[Structure of the data]\label{s7:lem:data}
Let the datum be admissible and small in $Y$. Then at $t=0$:
\begin{enumerate}
\item[(i)] $g=e^{2\varkappa}I_2$ for a function $\varkappa$, and $\pa_1A_1+\pa_2A_2=0$;
\item[(ii)] with the orthonormal tangent frame $\mathrm{e}_\alpha:=e^{-\varkappa}\pa_\alpha F$ and the normal frame $(\nu_1,\nu_2)$,
\[
  \Delta\varkappa=\pa_2\mathrm{e}_1\cdot\pa_1\mathrm{e}_2-\pa_1\mathrm{e}_1\cdot\pa_2\mathrm{e}_2,\qquad\pa_1A_2-\pa_2A_1=\pa_2\nu_1\cdot\pa_1\nu_2-\pa_1\nu_1\cdot\pa_2\nu_2 ;
\]
\item[(iii)] in the coordinates $(z,y)=(x_\gamma,\hat x_\gamma)$ of any direction $\gamma$,
\begin{equation}\label{s7:data}
  \sum_{M\in2^{\mathbb{Z}}}\langle M\rangle^{2\varrho}M\,\|\dot P_mh(0)\|_{L^1_zL^\infty_y}+\sum_{M\in2^{\mathbb{Z}}}\|\dot P_mA(0)\|_{L^1_zL^\infty_y}\lesssim\varepsilon^2 .
\end{equation}
\end{enumerate}
\end{lemma}

The point of \eqref{s7:data} is that the data of $h$ and $A$ are quadratic and are integrable along the direction of motion of the wave, without a logarithm at either end of the frequency range. A datum that is only in $\dot H^1$ would not have this property.

\begin{proof}
(i) Harmonic coordinates \eqref{s2:initialgauge} mean $\pa_\alpha(\sqrt{\det g}\,g^{\alpha\beta})=0$. The matrix $N:=\sqrt{\det g}\,g^{-1}-I_2$ is symmetric, divergence-free and small in $L^\infty$. It satisfies $\det(I_2+N)=1$, that is $\operatorname{tr}N=-\det N$. A symmetric $2\times2$ matrix $\hat N(\xi)$ with $\hat N(\xi)\xi=0$ is $\operatorname{tr}\hat N(\xi)$ times the projection to $\xi^\perp$. Hence $N$ is the image of $\operatorname{tr}N=-\det N$ under a Fourier multiplier of order zero. Therefore
\[
  \|\pa_xN\|_{L^2}\lesssim\|\pa_x\det N\|_{L^2}\lesssim\|N\|_{L^\infty}\|\pa_xN\|_{L^2}.
\]
Since $\|N\|_{L^\infty}$ is small and $N\to0$ at infinity, $N=0$. Thus $g^{-1}$ is a multiple of $I_2$. For a conformal metric $\delta^{\alpha\beta}\Gamma^\gamma_{\alpha\beta}=0$ in two dimensions, so the Coulomb condition $\nabla^\alpha A_\alpha=0$ reduces to $\pa_1A_1+\pa_2A_2=0$.

(ii) For $g=e^{2\varkappa}I_2$ the Christoffel symbols are $\Gamma^\gamma_{\alpha\beta}=\delta^\gamma_\alpha\pa_\beta\varkappa+\delta^\gamma_\beta\pa_\alpha\varkappa-\delta_{\alpha\beta}\pa_\gamma\varkappa$, and $\pa_i\mathrm{e}_1\cdot\mathrm{e}_2=e^{-2\varkappa}\pa_i\pa_1F\cdot\pa_2F=\Gamma^2_{i1}$. This means $(\pa_1\mathrm{e}_1\cdot\mathrm{e}_2,\pa_2\mathrm{e}_1\cdot\mathrm{e}_2)=(-\pa_2\varkappa,\pa_1\varkappa)$. Therefore $\Delta\varkappa=\pa_1(\pa_2\mathrm{e}_1\cdot\mathrm{e}_2)-\pa_2(\pa_1\mathrm{e}_1\cdot\mathrm{e}_2)$, and the terms with second derivatives of $\mathrm{e}_1$ cancel. The second identity is the same computation for $A_\alpha=\pa_\alpha\nu_1\cdot\nu_2$.

(iii) By \eqref{s4:struct}, $\pa_x\mathrm{e}_\alpha$ and $\pa_x\nu_i$ are linear combinations of $\pa_xh$, $A$ and $\lambda$ with coefficients which are products of $\mathfrak{g}$ and components of the frames; these coefficients are bounded with gradients in $L^2$. Multiplication by such a function preserves $H^{\varrho}$. To see this, let $b$ be bounded with $\pa_xb\in L^2$ and decompose $b$, $v$ into homogeneous pieces $b_j$, $v_l$. The $L^2$ part is $\|bv\|_{L^2}\le\|b\|_{L^\infty}\|v\|_{L^2}$, and the terms in which $b$ has the lower frequency are bounded by $\|b\|_{L^\infty}\|v\|_{H^\varrho}$. If $j\ge l+4$, Bernstein's inequality gives
\[
  2^{j\varrho}\|b_jv_l\|_{L^2}\lesssim(2^j\|b_j\|_{L^2})\,2^{-(1-\varrho)(j-l)}\,(2^{l\varrho}\|v_l\|_{L^2}).
\]
If $|j-l|<4$ and the output has frequency $2^m\lesssim 2^j$, then
\[
  2^{m\varrho}\|\dot P_m(b_jv_l)\|_{L^2}\lesssim2^{m(1+\varrho)}\|b_j\|_{L^2}\|v_l\|_{L^2}\lesssim2^{(1+\varrho)(m-j)}(2^j\|b_j\|_{L^2})(2^{l\varrho}\|v_l\|_{L^2}).
\] Since $\varrho<1$, the sums are geometric, and the result is $\|bv\|_{H^\varrho}\lesssim(\|b\|_{L^\infty}+\|\pa_xb\|_{L^2})\|v\|_{H^\varrho}$. Hence $\|\pa_x\mathrm{e}_\alpha\|_{H^\varrho}+\|\pa_x\nu_i\|_{H^\varrho}\lesssim\varepsilon$.

We now bound the Jacobians. Both right sides in (ii) are Jacobians $\pa_2a\cdot\pa_1b-\pa_1a\cdot\pa_2b$. We decompose $a$, $b$ into homogeneous pieces and set $\mathrm{a}_i:=\|\dot P_i\pa_xa\|_{L^2}$, $\mathrm{b}_j:=\|\dot P_j\pa_xb\|_{L^2}$. If $i\le j-4$, the output has frequency $M\sim J$. By Bernstein's inequality in $y$ for the factor of lower frequency and the Cauchy--Schwarz inequality in $z$, the operator $M\dot P_m\Delta^{-1}$, whose kernel has mass $\lesssim M^{-1}$, gives
\[
  M\big\|\dot P_m\Delta^{-1}\big(\dot P_i\pa a\cdot\dot P_j\pa b\big)\big\|_{L^1_zL^\infty_y}\lesssim M^{-1}\cdot I^{1/2}J^{1/2}\,\mathrm{a}_i\mathrm{b}_j\lesssim(I/J)^{1/2}\mathrm{a}_i\mathrm{b}_j ,
\]
With the weight this becomes
\[
  \langle M\rangle^{2\varrho}(I/J)^{1/2}\mathrm{a}_i\mathrm{b}_j\lesssim(I/J)^{1/2-\varrho}\langle I\rangle^\varrho\mathrm{a}_i\,\langle J\rangle^\varrho\mathrm{b}_j,
\]
which is summable since $\varrho<\frac12$.

If $|i-j|<4$ we write the Jacobian as a divergence, $\pa_2(a_i\cdot\pa_1b_j)-\pa_1(a_i\cdot\pa_2b_j)$, of products with $\|a_i\,\pa b_j\|_{L^1}\lesssim J^{-1}\mathrm{a}_i\mathrm{b}_j$. The operator $M\dot P_m\Delta^{-1}\pa_x$ has a kernel bounded by $C\mathcal{K}_M$ and maps $L^1_x$ to $L^1_zL^\infty_y$ with norm $\lesssim M$. This gives $(M/J)\mathrm{a}_i\mathrm{b}_j$ for $M\lesssim J$, and $\sum_{M\lesssim J}\langle M\rangle^{2\varrho}M/J\lesssim\langle J\rangle^{2\varrho}$. Altogether
\[
  \sum_M\langle M\rangle^{2\varrho}M\|\dot P_m\varkappa\|_{L^1_zL^\infty_y}\lesssim\big\|\langle I\rangle^\varrho\mathrm{a}_i\big\|_{\ell^2}\big\|\langle J\rangle^\varrho\mathrm{b}_j\big\|_{\ell^2}\lesssim\varepsilon^2 .
\]
For $h(0)=(e^{2\varkappa}-1)I_2$ we expand the exponential and use the telescoping argument of Lemma~\ref{s7:lem:comp} below, with the norm $L^1_zL^\infty_y$ in place of the bracket. For $A(0)$, which is divergence-free, $A=\nabla^\perp\Delta^{-1}(\pa_1A_2-\pa_2A_1)$, and the same Jacobian estimate without weight and with $\dot P_m\Delta^{-1}\pa_x$ in place of $M\dot P_m\Delta^{-1}$ gives the second sum of \eqref{s7:data}.
\end{proof}

\subsection{Coefficients along a wave}\label{s7:coeff}
We now integrate the coefficients against the density of a wave at frequency $K$. The wave is described by four properties only.

\begin{definition}[Test wave]\label{s7:def:test}
Let $k\ge1$, let $\gamma$ be a coordinate direction with coordinates $(z,y)=(x_\gamma,\hat x_\gamma)$, and let $1\le \Upsilon\le K^{\varrho}$. A function $v$ on $[0,T]\times\mathbb{R}^2$ is a \emph{test wave at frequency $K$ with constant $\Upsilon$} if, up to a fixed constant factor in each inequality,
\begin{enumerate}
\item[(V1)] $\sup_t\|v(t)\|_{L^2}\le1$;
\item[(V2)] $\sup_z\int_0^T\|v(t,z,\cdot)\|^2_{L^2_y}dt\le K^{-1}$;
\item[(V3)] $\int_s^T\!\!\int\|v(t,z,\cdot)\|^2_{L^2_y}\|\lambda_j(t-s,z+a,\cdot)\|^2_{L^2_y}\,dzdt\le K^{-1}\varepsilon^2J^{-2\varrho}$ for all $j\le k-c_0$, $a\in\mathbb{R}$, $0\le s\le T$;
\item[(V4)] $\|v\|_{L^4_{t,x}}\le L_0\Upsilon^{1/2}K^{\varrho/2}$.
\end{enumerate}
\end{definition}
By \eqref{s5:massbound}, Proposition~\ref{s6:prop:lateral} and (b), the normalized piece $u=P_{k,\gamma}\phi/d_k$ is a test wave with constant $\Upsilon=1$, for $\phi=\lambda$ and for $\phi=w$. Test waves with $\Upsilon>1$ will be the densities of Section~\ref{s7:boxes}. No Fourier support is required of $v$.

\emph{The delayed bracket.} A coefficient at time $t$ is produced by sources at earlier times. We therefore use the bracket with a delay $s$,
\[
  [a]^*_v:=\sup_{0\le s\le T}\ \sup_{x_0\in\mathbb{R}^2}\int_s^T\!\!\int|a(t-s,x-x_0)|\,|v(t,x)|^2\,dxdt\ \ge[a]_v .
\]
It is subadditive in $a$. It satisfies $[ba]^*_v\le\|b\|_{L^\infty}[a]^*_v$, and $[\mathcal{K}*a]^*_v\le\|\mathcal{K}\|_{L^1}[a]^*_v$ for a kernel $\mathcal{K}$ in $x$, as in \eqref{s3:bracketconv}. For functions $Y$ on $[0,T]\times\mathbb{R}^2$ we also use
\[
  \ell_v(Y):=\sup_{0\le s\le T}\ \sup_{a\in\mathbb{R}}\Big(K\int_s^T\!\!\int\|v(t,z,\cdot)\|^2_{L^2_y}\,\|Y(t-s,z+a,\cdot)\|^2_{L^2_y}\,dzdt\Big)^{1/2},
\]
which has the same three properties (by Minkowski's inequality for the convolution). Thus (V3) says $\ell_v(\lambda_j)\le\varepsilon J^{-\varrho}$ for $j\le k-c_0$.

\begin{lemma}[Rules]\label{s7:lem:rules}
Let $v$ be a test wave at frequency $K$ with constant $\Upsilon$ and $M\in2^{\mathbb{Z}}$.
\begin{enumerate}
\item[(R1)] For a function $S$ on $[0,T]\times\mathbb{R}^2$,
\[
  K\big[\mathcal{K}_M*|S|\big]^*_v\lesssim\min\Big\{L_0^2\Upsilon\,K^{1+\varrho}\|S\|_{L^2_{t,x}},\ KM\|S\|_{L^1_tL^2_x},\ KM^2\|S\|_{L^1_{t,x}}\Big\}.
\]
\item[(R2)] For a function $S_0$ of $x$ alone, $K[S_0]^*_v\le\|S_0\|_{L^1_zL^\infty_y}$; hence
\[
  K\big[\mathcal{K}_M*|S_0|\big]^*_v\lesssim\min\big\{\|S_0\|_{L^1_zL^\infty_y},\ M^{1/2}\|S_0\|_{L^1_zL^2_y},\ M\|S_0\|_{L^1_x}\big\}.
\]
\item[(R3)] For functions $Y$, $Z$: $K[\mathcal{K}_M*|YZ|]^*_v\lesssim M\,\ell_v(Y)\ell_v(Z)$; and if $Y$, $Z$ have frequencies $\le CI$ and $\le CJ$, then $K[\,|YZ|\,]^*_v\lesssim(IJ)^{1/2}\ell_v(Y)\ell_v(Z)$. Moreover
\[
  \ell_v(Y)\le\|Y\|_{L^2_zL^\infty_tL^2_y},\qquad\ell_v(Y)\lesssim(KJ)^{1/2}\|Y\|_{L^2_{t,x}}\ \text{ if $Y$ has frequencies $\le CJ$.}
\]
\item[(R4)] If $(\pa_t-\Delta)a=\pa_x^iS$ on $[0,T]$ with $i\in\{0,1,2\}$, then
\[
  KM\big[\dot P_ma\big]^*_v\lesssim KM\big[\mathcal{K}_M*|\dot P_{\approx m}a(0)|\big]^*_v+M^{i}\min(M,M^{-1})\,K\big[\mathcal{K}_M*|\dot P_{\approx m}S|\big]^*_v ,
\]
where $\dot P_{\approx m}$ is a projection to a slightly larger annulus.
\item[(R5)] If $\mathrm{T}_M$ is a Fourier multiplier supported in $\{|\xi|\sim M\}$ whose kernel is bounded by $CM^i\mathcal{K}_M$, then
\[
  K\Big[\int_0^te^{(t-\tau)\Delta}\mathrm{T}_MS(\tau)\,d\tau\Big]^*_v\lesssim M^i\min\big\{M\|S\|_{L^1_{t,x}},\ M^{1/2}\|S\|_{L^1_tL^1_zL^2_y}\big\}.
\]
\end{enumerate}
\end{lemma}

\begin{proof}
(R1) The first bound is H\"older's inequality with (V4) and $\|\mathcal{K}_M*|S|\|_{L^2}\le\|S\|_{L^2}$. The other two follow from (V1) and $\|\mathcal{K}_M*|S|\|_{L^\infty_x}\le\min(M\|S\|_{L^2_x},M^2\|S\|_{L^1_x})$.

(R2) We take the supremum of $S_0$ in $y$ and use (V2):
\[
  \int_s^T\!\!\int|S_0(x-x_0)||v|^2\le\int\sup_y|S_0(z,y)|\,dz\cdot\sup_z\int_0^T\|v(t,z,\cdot)\|^2_{L^2_y}dt.
\] The second statement follows from $\|\mathcal{K}_M\|_{L^1_zL^2_y}\lesssim M^{1/2}$ and $\|\mathcal{K}_M\|_{L^1_zL^\infty_y}\lesssim M$.

(R3) For fixed $z$, the Cauchy--Schwarz inequality in $y$ gives
\[
  \sup_y(\mathcal{K}_M*|YZ|)(z,y)\le\int\sup_{y'}\mathcal{K}_M(z',y')\,\|Y(z-z',\cdot)\|_{L^2_y}\|Z(z-z',\cdot)\|_{L^2_y}\,dz',
\]
and $\int\sup_{y'}\mathcal{K}_M(z',y')dz'\lesssim M$. We integrate against $\|v(t,z,\cdot)\|^2_{L^2_y}$ and use the Cauchy--Schwarz inequality in $(t,z)$. For the second statement, $\|YZ(z,\cdot)\|_{L^\infty_y}\lesssim(IJ)^{1/2}\|Y(z,\cdot)\|_{L^2_y}\|Z(z,\cdot)\|_{L^2_y}$ by Bernstein's inequality in $y$. The bound $\ell_v(Y)\le\|Y\|_{L^2_zL^\infty_tL^2_y}$ is (V2); the last one is (V1) and Bernstein's inequality in $z$.

(R4) By Duhamel's formula,
\[
  \dot P_ma(t)=e^{t\Delta}\dot P_ma(0)+\int_0^te^{(t-\tau)\Delta}\dot P_m\pa_x^iS(\tau)\,d\tau.
\]
The kernel of $e^{\sigma\Delta}\dot P_m\pa_x^i$ is bounded by $CM^ie^{-cM^2\sigma}\mathcal{K}_M$ for all $\sigma\ge0$. Indeed, after rescaling to $M=1$ the symbol $e^{-\sigma|\xi|^2}\xi^i\chi(\xi)$ has all derivatives bounded by $Ce^{-c\sigma}$. In the delayed bracket the lag $\sigma=t-\tau$ is added to the delay $s$. Hence the Duhamel term contributes at most
\[
  M^i\int_0^1e^{-cM^2\sigma}d\sigma\,\big[\mathcal{K}_M*|\dot P_{\approx m}S|\big]^*_v ,
\]
and $M\int_0^1e^{-cM^2\sigma}d\sigma\lesssim\min(M,M^{-1})$.

(R5) For each $\tau$ the function $(t,x)\mapsto e^{(t-\tau)\Delta}\mathrm{T}_MS(\tau)$, $t\ge\tau$, is bounded by the time-independent function $CM^i\mathcal{K}_M*|S(\tau)|$. We apply (R2) to it and integrate in $\tau$.
\end{proof}

The rules (R2) and (R5) use the hyperplane bound (V2). They are available only for time-independent majorants. The rule (R3) is the place where the moving test of Section~\ref{s6} enters, through (V3).

\begin{lemma}\label{s7:lem:ell}
Let $v$ be a test wave at frequency $K$. Then, with $c_1:=c_0+10$,
\[
  \ell_v(P_j\pa_xh)\lesssim C(L_0)\,\varepsilon J^{-\varrho}\ (j\ge0),
\]
\[
  \ell_v(\psi_j)\lesssim\varepsilon J^{-\varrho}\ (j\le k-c_1),
\]
\[
  \ell_v(P_mW)\lesssim C(L_0)\,\varepsilon^2M^{-\varrho}\ (m\ge0).
\]
\end{lemma}
\begin{proof}
For $Y=P_j\pa_xh$ we use the first bound of (R3) and the fundamental theorem of calculus in time: by Lemma~\ref{s7:lem:prelim},
\[
  \|Y\|^2_{L^2_zL^\infty_tL^2_y}\le\|Y(0)\|^2_{L^2}+2\|Y\|_{L^2_{t,x}}\|\pa_tY\|_{L^2_{t,x}}\lesssim\varepsilon^2J^{-2\varrho}+\varepsilon J^{-1-\varrho}\cdot C(L_0)\varepsilon J^{1-\varrho}.
\]
This is why a heat variable can be tested statically. For $\psi_j$ we write $P_j\psi$ as in the proof of Lemma~\ref{s7:lem:prelim}(iii). The term $P_j(P_{<j-4}g^{-1}\lambda_{\approx j})$ is bounded by (V3). In $P_j(P_{\ge j-4}g^{-1}\lambda_i)$ with $i\le k-c_0$ we use $\|P_{\ge j-4}g^{-1}\|_{L^\infty}\lesssim\varepsilon J^{-\varrho}$ and $\sum_i\ell_v(\lambda_i)\lesssim\varepsilon$. If $i>k-c_0$, then $g^{-1}$ must have frequency comparable to $I$, since $j\le k-c_1$. By \eqref{s7:g} and Bernstein's inequality,
\[
  \|P_{\approx i}g^{-1}\,\lambda_i\|_{L^2_{t,x}}\lesssim\varepsilon I^{-2-\varrho}\cdot\varepsilon I^{1-\varrho}.
\]
After summation over $I\gtrsim K$, the last bound of (R3) gives $(KJ)^{1/2}\varepsilon^2K^{-1-2\varrho}\le\varepsilon^2J^{-\varrho}$. For $W$ we use \eqref{s7:Wschem}. If $j\le k-c_1$, then $\ell_v(P_mW[j,j'])\lesssim J^{-1}\ell_v(\lambda_j)\|\psi_{j'}\|_{L^\infty}\lesssim\varepsilon J^{-\varrho}\cdot\varepsilon J^{-\varrho}$. If $j>k-c_1$, the last bound of (R3) and Lemma~\ref{s7:lem:prelim} give $(KM)^{1/2}L_0^2\varepsilon^2J^{-1-\varrho}$. The sum over $J\gtrsim M$ is $\lesssim C(L_0)\varepsilon^2M^{-\varrho}$.
\end{proof}

For a test wave $v$ and a coefficient $a$ we write
\[
  b_M(a):=KM\big[\dot P_ma\big]^*_v\quad(M\in2^{\mathbb{Z}}),\qquad\beta_M:=M^{-2\varrho}+K^{-\varrho}+\Upsilon\,(M/K)^{\alpha},\qquad\alpha:=0.99 .
\]
Since $\varrho\le\frac13$, we have $2\varrho<\alpha<1$. The quantity $b_M(a)$ is the bracket of the gradient of the piece of $a$ at frequency $M$. It is normalized so that a free wave at frequency $K$ meets a static coefficient of unit size. The three terms of the profile $\beta_M$ have different origins. The term $M^{-2\varrho}$ is the regularity of a product of two functions in $H^{\varrho}$. The term $K^{-\varrho}$ comes from the errors in the structure identities. The term $\Upsilon(M/K)^\alpha$ comes from the products of two waves at frequencies $\gtrsim K$, for which the only gain is the derivative structure.

\begin{lemma}[Composition]\label{s7:lem:comp}
Let $\mathfrak{g}$ be a fixed smooth function of the metric near $I_2$. Assume that for a number $\mathcal{B}\ge0$
\[
  \sum_{M\le1}b_M(h)\le\mathcal{B},\qquad b_M(h)\le\mathcal{B}\,\beta_M\ (1<M\le K),\qquad b_M(h)\le\mathcal{B}\Upsilon(K/M)^{1+\varrho}\ (M>K).
\]
Then the same holds for $\mathfrak{g}-\mathfrak{g}_0$ in place of $h$ with $C\mathcal{B}$ in place of $\mathcal{B}$, where $C$ depends on $\mathfrak{g}$.
\end{lemma}

\begin{proof}
Let $S_l$ be the homogeneous low-pass filter with $S_l-S_{l-1}=\dot P_l$, $l\in\mathbb{Z}$, and $L=2^l$. We telescope the function itself:
\[
  \mathfrak{g}(I_2+h)-\mathfrak{g}_0=\sum_{l\in\mathbb{Z}}T_l,\qquad T_l:=\mathfrak{g}(I_2+S_lh)-\mathfrak{g}(I_2+S_{l-1}h)=\Gamma_l\,\dot P_lh,
\]
where $\Gamma_l:=\int_0^1d\mathfrak{g}\big(I_2+S_{l-1}h+\theta\dot P_lh\big)\,d\theta$ is the average of the differential of $\mathfrak{g}$ along the segment. The sum converges uniformly. Indeed, $\|S_lh\|_{L^\infty}\lesssim\varepsilon L^{\delta}\to0$ as $l\to-\infty$ by the bound in $\dot H^{1-\delta}$, and $S_lh\to h$ uniformly as $l\to\infty$. Since $\int|v|^2dx\lesssim1$, uniform convergence passes to the brackets. All the arguments of $d\mathfrak{g}$ stay within $C\varepsilon$ of $I_2$.

We bound each $T_l$ in two ways. The derivatives of $h$ satisfy $\|\pa_x^iS_lh\|_{L^\infty}+\|\pa_x^i\dot P_lh\|_{L^\infty}\lesssim L^i$ for $i\le4$, by Bernstein's inequality and \eqref{s2:BA}. By the chain rule, $|\Gamma_l|\lesssim1$ and $|\pa_x^i\Gamma_l|\lesssim L^i$ for $i\le4$. The bracket is a supremum over translations, so a kernel of mass $c$ changes it by at most the factor $c$, and a bounded factor by at most its supremum.

\emph{All $M$.} Since $|\Gamma_l|\lesssim1$ and $\dot P_m$ has a kernel of bounded mass, $b_M(T_l)=KM[\dot P_m(\Gamma_l\dot P_lh)]^*_v\lesssim KM[\dot P_lh]^*_v=(M/L)\,b_L(h)$.

\emph{$M>L$.} We move four derivatives onto the product: $\dot P_m=(\dot P_m\Delta^{-2})\Delta^2$, and the kernel of $\dot P_m\Delta^{-2}$ has mass $\lesssim M^{-4}$. By the Leibniz rule $\Delta^2(\Gamma_l\dot P_lh)$ is a sum of terms $\pa_x^i\Gamma_l\cdot\pa_x^{4-i}\dot P_lh$, and $\pa_x^{4-i}\dot P_lh$ is $L^{4-i}$ times a convolution of $\dot P_lh$ with a kernel of bounded mass. Hence
\[
  b_M(T_l)\lesssim KM\cdot M^{-4}L^4\,[\dot P_lh]^*_v=\Big(\frac LM\Big)^3b_L(h).
\]
Summing over $l$,
\[
  b_M(\mathfrak{g}-\mathfrak{g}_0)\lesssim\sum_{L\ge M}\frac{M}{L}\,b_L(h)+\sum_{L<M}\Big(\frac{L}{M}\Big)^{3}b_L(h).
\]
We insert the assumption and first take $1<M\le K$. The first sum reproduces $M^{-2\varrho}$ and $K^{-\varrho}$ by geometric summation. It reproduces $\Upsilon(M/K)^\alpha$ because $\sum_{L\ge M}(M/L)^{1-\alpha}<\infty$, which needs $\alpha<1$. Its part $L>K$ gives $\Upsilon\,M/K\le \Upsilon(M/K)^\alpha$. The second sum reproduces $M^{-2\varrho}$ because $3>2\varrho$, and the other two terms trivially. For $M\le1$, the sum over $M$ of the weights is bounded for each $L$, and $\sum_{1<L\le K}L^{-1}\beta_{L}+\Upsilon K^{-1}\lesssim1$. For $M>K$, the sum over $L\le K$ costs at most $C\mathcal{B}\Upsilon(K/M)^3$, and the sum over $L>K$ at most $C\mathcal{B}\Upsilon(K/M)^{1+\varrho}$ since $3>1+\varrho$.
\end{proof}

We can now state the main result of this subsection.

\begin{proposition}[Coefficients along a wave]\label{s7:prop:coeff}
Assume \eqref{s2:BA}, \eqref{s5:boot} and let $C(L_0)\varepsilon$ be small. Let $v$ be a test wave at frequency $K$ with constant $\Upsilon$, $1\le \Upsilon\le K^{\varrho}$. Then, with constants of the form $C(L_0)$ which do not depend on $\Upsilon$:
\begin{enumerate}
\item[(C1)] \emph{(metric)} for $a=h$ and for $a=\mathfrak{g}-\mathfrak{g}_0$, for each of the finitely many functions $\mathfrak{g}$ of the metric in Section~\ref{s5},
\[
  \sum_{M\le1}b_M(a)\lesssim\varepsilon,\qquad b_M(a)\lesssim\varepsilon\,\beta_M\ \ (1<M\le K),\qquad b_M(a)\lesssim\varepsilon \Upsilon\,(K/M)^{1+\varrho}\ \ (M>K);
\]
in particular $K[\pa_xa]^*_v\lesssim\varepsilon \Upsilon$, and $K[\pa_xP_{\le m}a]^*_v\lesssim\varepsilon$ if $M\le K^{1/2}$;
\item[(C2)] \emph{(pointwise)} $\|\pa_xP_mg\|_{L^\infty_{t,x}}+\|\pa_xP_mg^{-1}\|_{L^\infty_{t,x}}\lesssim\varepsilon M^{1-2\varrho}$ for $m\ge0$;
\item[(C3)] \emph{(metric velocity)} $K[P_{\le m}\pa_tg]^*_v+K[P_{\le m}\pa_tg^{-1}]^*_v\lesssim\varepsilon \Upsilon M$ for $1\le M\le K$;
\item[(C4)] \emph{(the correction)} $K\sum_{j,j'}\big[W[j,j']\big]^*_v\lesssim\varepsilon^2\Upsilon$;
\item[(C5)] \emph{(connection)} for $m\ge0$, with $\zeta=(1-2\varrho)(1+\varrho)/3$,
\[
  K[P_mA]^*_v\lesssim\varepsilon \Upsilon\min\big(M^{1/2-\varrho},(K/M)^{1+\varrho}\big),
\]
\[
  \sum_{M\in2^{\mathbb{Z}}}M[\dot P_mA]^*_v\lesssim\varepsilon \Upsilon,
\]
\[
   K\sum_{m\ge0}[P_mA]^*_v\lesssim\varepsilon \Upsilon\,K^{\zeta}.
\]
\end{enumerate}
\end{proposition}

We describe the four statements in words. Along a wave at frequency $K$, the metric at frequency $M\le K^{1/2}$ acts like a function with $2\varrho$ more derivatives than its Sobolev regularity suggests, uniformly in $K$. By (C2), $h$ is H\"older continuous of order $2\varrho$, which is better than the embedding of $\dot H^{1+\varrho}$ gives. The time derivative of the metric at frequencies $\le M$ costs $M$ instead of $M^2$. The connection $A$, which has no better structure than a solution of a heat equation with a source in $L^1$, costs $M^{1/2-\varrho}$ per frequency. Its gradient, however, is summable.

The proof is organized by the types \eqref{s5:heattypes} of the forcing terms. We start with the parts which do not involve the test wave or involve it in a simple way.

\begin{proof}[Proof of (C2)]
Let $\mathrm{Z}:=\sup_{M>1}M^{2\varrho}\|P_mh\|_{L^\infty_{t,x}}$, which is finite since the solution is smooth. The kernel of $e^{\sigma\Delta}P_m$ has mass $\lesssim e^{-cM^2\sigma}$ for $M>1$. Hence, by Duhamel's formula for \eqref{s5:heath}, it suffices to show
\begin{equation}\label{s7:C2a}
  \|P_mh(0)\|_{L^\infty}\lesssim\varepsilon^2M^{-2\varrho},\qquad\|P_m(\text{forcing})\|_{L^\infty_{t,x}}\lesssim(\varepsilon^2+\varepsilon\mathrm{Z})M^{2-2\varrho},
\end{equation}
which gives $\mathrm{Z}\lesssim\varepsilon^2+\varepsilon\mathrm{Z}$, hence $\mathrm{Z}\lesssim\varepsilon^2$. The bound for the data follows from \eqref{s7:data} by Bernstein's inequality in $z$.

We turn to the forcing. All forcing terms except (F1) are of the form $\mathfrak{g}YY'$ with $Y,Y'\in\{\pa_xh,\lambda,W\}$, or $\pa_xW$. By Lemma~\ref{s7:lem:prelim}, $\|Y_j\|_{L^\infty_tL^2_x}\lesssim\varepsilon J^{-\varrho}$, and for $W$ even $\varepsilon^2J^{-2\varrho}$. Hence $\|Y_{\le m}\|_{L^\infty}\lesssim\varepsilon M^{1-\varrho}$ and $\|Y_{>m}\|_{L^\infty_tL^2_x}\lesssim\varepsilon M^{-\varrho}$. We split both factors at $M$. For two low factors we use the two bounds in $L^\infty$. For one high factor, the kernel of $P_m$ maps $L^2_x$ to $L^\infty_x$ with norm $M$. For two high factors, it maps $L^1_x$ to $L^\infty_x$ with norm $M^2$. In all cases the result is $\varepsilon^2M^{2-2\varrho}$, and $\|\pa_xP_mW\|_{L^\infty}\lesssim M^2\|P_mW\|_{L^2_x}\lesssim\varepsilon^2M^{2-2\varrho}$.

The term (F1) needs the unknown $\mathrm Z$. For (F1) let $b:=g^{-1}-I_2$ and split $P_m\pa_x(b\,\pa_xh)$ into three parts. The part $b_{<m-4}\,\pa_xh_{\approx m}$ is bounded by $M\cdot\varepsilon\cdot M\,\mathrm{Z}M^{-2\varrho}$. By \eqref{s7:g}, the part $b_{\approx m}\,\pa_xh_{<m-4}$ is bounded by $M\cdot\varepsilon M^{-\varrho}\cdot\varepsilon M^{1-\varrho}$. The part with two comparable frequencies $2^l\gtrsim M$ is bounded by
\[
  M^3\sum_{2^l\gtrsim M}\|b_l\|_{L^\infty_tL^2_x}\|\pa_xh_l\|_{L^\infty_tL^2_x}\lesssim M^3\sum_{2^l\gtrsim M}\varepsilon^22^{-(1+2\varrho)l}\lesssim\varepsilon^2M^{2-2\varrho}.
\] This proves \eqref{s7:C2a}.

By Bernstein's inequality $\|\pa_xP_mh\|_{L^\infty}\lesssim\varepsilon M^{1-2\varrho}$, also for $m=0$. Summing $\min(1,M|r|)\,\varepsilon M^{-2\varrho}$ over $M$ gives $|h(x+r)-h(x)|\lesssim\varepsilon|r|^{2\varrho}$ for $|r|\le1$, since $0<2\varrho<1$. The same modulus of continuity holds for $g^{-1}$. It gives $\|\pa_xP_mg^{-1}\|_{L^\infty}\lesssim\varepsilon M^{1-2\varrho}$ because the kernel of $\pa_xP_m$ has mean zero and first moment $\lesssim1$.
\end{proof}

\begin{proof}[Proof of (C4)]
By \eqref{s7:Wschem} and the Cauchy--Schwarz inequality,
\[
  K[W[j,j']]^*_v\lesssim J^{-1}\,\big(K[|\lambda_j|^2]^*_v\big)^{1/2}\big(K[|\psi_{j'}|^2]^*_v\big)^{1/2},
\]
with translates of the factors allowed. For $j\le k-c_1$ the second statement of (R3), (V3) and Lemma~\ref{s7:lem:ell} give
\[
  K[|\lambda_j|^2]^*_v+K[|\psi_j|^2]^*_v\lesssim\varepsilon^2J^{1-2\varrho},
\]
For $j>k-c_1$, (R1) gives the bound $L_0^4\Upsilon\,K^{1+\varrho}\varepsilon^2J^{-\varrho}$ for the same quantity. Hence
\[
  K\sum_{j,j'}\big[W[j,j']\big]^*_v\lesssim\varepsilon^2\sum_{j\le k-c_1}J^{-2\varrho}+C(L_0)\,\varepsilon^2\Upsilon\sum_{J\gtrsim K}(K/J)^{1+\varrho}\lesssim C(L_0)\,\varepsilon^2\Upsilon .
\]
There is no logarithm because the whole of $W$ is estimated at once, before any localization of its output.
\end{proof}

Next we treat the curvature terms when only one derivative has to be gained.

\begin{lemma}[Projected curvature]\label{s7:lem:curv}
Let $1\le M\le K$ and let $\mathrm{Q}_M$ be a convolution operator whose kernel is bounded by $C\mathcal{K}_M$ and whose gradient is bounded by $CM\mathcal{K}_M$. Let $\mathcal{C}$ be one of
\[
  \mathfrak{g}\,\Re\big(\lambda_{\alpha\beta}\bar\lambda_{\mu\nu}-\lambda_{\mu\alpha}\bar\lambda_{\beta\nu}\big),\qquad\mathfrak{g}\,\Im\big(g^{\alpha\beta}\lambda_{\alpha\beta}\bar\lambda_{\mu\nu}\big),\qquad\mathfrak{g}\,\Im\big(g^{il}\lambda_{\alpha i}\bar\lambda_{\beta l}\big).
\]
Then $K[\mathrm{Q}_M\mathcal{C}]^*_v\lesssim C(L_0)\,\varepsilon^2\Upsilon M$.
\end{lemma}

\begin{proof}
We decompose both factors, $\lambda=\sum_j\lambda_j$. The proof of (C4) shows $K[|\lambda_j||\lambda_{j'}|]^*_v\lesssim C(L_0)\varepsilon^2\Upsilon\,K$ after summation over all $j,j'$, which is the claim if $M\ge2^{-c_1-20}K$. Let $M<2^{-c_1-20}K$.

\emph{Both frequencies low}, $j,j'\le k-c_0$. By (R3) and (V3), $K[\mathcal{K}_M*|\lambda_j\lambda_{j'}|]^*_v\lesssim M\varepsilon^2J^{-\varrho}J'^{-\varrho}$, and the sum over $j,j'$ converges.

\emph{Separated frequencies with one of them high}, $\max(j,j')>k-c_0$ and $|j-j'|>4$. We write $J$ for the larger dyadic frequency. The product of the two waves has frequency $\sim J\gg M$. We split the coefficient $\mathfrak{g}$, including $g^{\alpha\beta}$, at the frequency $2^{-6}J$. For the lower part the full product $F$ still has frequency $\sim J$. Since $F$ has frequencies in an annulus $|\xi|\sim J$, we can write $F=J^{-1}\pa_x L(F)$, where $L$ is the Fourier multiplier $J\xi/(\I|\xi|^2)$ times a cutoff to that annulus; its kernel has bounded mass. We use this inverse derivative and we place the derivative on the kernel of $\mathrm Q_M$. Thus the contribution is $\lesssim (M/J)K[|\lambda_j||\lambda_{j'}|]^*_v$, whose sum is $\lesssim C(L_0)\varepsilon^2\Upsilon M$ by the bound at the beginning of the proof. For the higher part we use $\|\mathfrak{g}_{\gtrsim J}\|_{L^2_{t,x}}\lesssim\varepsilon J^{-2-\varrho}$. By (R1), \eqref{s7:g} and H\"older's inequality, the contribution for each $J\gtrsim K$ is at most $KM^2\cdot\varepsilon J^{-2-\varrho}\cdot L_0^2\varepsilon^2$. In total it is $\lesssim C(L_0)\varepsilon^3M^2K^{-1-\varrho}\le C(L_0)\varepsilon^3M$.

\emph{Comparable high frequencies}, $|j-j'|\le4$, $\max(j,j')>k-c_0$. This set of pairs is symmetric. Each of the three expressions, summed over this set, is a sum of expressions of the form $(P_j\lambda_{\alpha i})V_\beta-(P_j\lambda_{\beta i})V_\alpha$ with $V$ a component of $P_{j'}\bar\lambda$. For the first expression this is evident (exchange $\beta$ and $\mu$). For the third expression we write
\[
  \sum\Im(g^{il}\lambda_{\alpha i,j}\bar\lambda_{\beta l,j'})=\frac1{2\I}\sum g^{il}(\lambda_{\alpha i,j}\bar\lambda_{\beta l,j'}-\bar\lambda_{\alpha i,j}\lambda_{\beta l,j'}).
\]
In the second term we rename $(j,j',i,l)\to(j',j,l,i)$, using the symmetry of $g^{il}$ and of the set of pairs. This gives
\[
  \frac1{2\I}\sum g^{il}(\lambda_{\alpha i,j}\bar\lambda_{\beta l,j'}-\lambda_{\beta i,j}\bar\lambda_{\alpha l,j'}).
\] For the second expression the same renaming gives $\frac1{2\I}\sum g^{\alpha\beta}(\lambda_{\alpha\beta,j}\bar\lambda_{\mu\nu,j'}-\lambda_{\mu\nu,j}\bar\lambda_{\alpha\beta,j'})$, and
\[
  \lambda_{\alpha\beta}\bar\lambda_{\mu\nu}-\lambda_{\mu\nu}\bar\lambda_{\alpha\beta}=\big(\lambda_{\alpha\beta}\bar\lambda_{\mu\nu}-\lambda_{\mu\beta}\bar\lambda_{\alpha\nu}\big)+\big(\lambda_{\mu\beta}\bar\lambda_{\alpha\nu}-\lambda_{\mu\nu}\bar\lambda_{\alpha\beta}\big)
\]
is a sum of two exchanges. We now apply \eqref{s7:exchange} and move the derivative past $\mathfrak{g}$:
\[
  \mathfrak{g}\big((P_j\lambda_{\alpha i})V_\beta-(P_j\lambda_{\beta i})V_\alpha\big)=\pa_x\big(\mathfrak{g}\,\pa_xq_j\,V\big)-\pa_x\mathfrak{g}\,\pa_xq_j\,V-\mathfrak{g}\,\pa_xq_j\,P_{j'}\bar E+\mathfrak{g}R_jV .
\]
For the first term the derivative falls on the kernel of $\mathrm{Q}_M$. Then (R1) with Lemma~\ref{s7:lem:prelim}(iii) gives
\[
  L_0^2\Upsilon\,K^{1+\varrho}M\,\|\pa_xq_j\|_{L^4}\|V\|_{L^4}\lesssim C(L_0)\varepsilon^2\Upsilon\,MK^{1+\varrho}J^{-1-\varrho}.
\] The other three terms are bounded in $L^1_tL^2_x$ by $C(L_0)\varepsilon^3J^{-1-\varrho/2}$. This uses $\|\pa_x\mathfrak{g}\|_{L^2_tL^\infty_x}\lesssim\varepsilon$, \eqref{s7:Rbound} and the $L^4$ bounds. Then (R1) gives $KM\cdot C(L_0)\varepsilon^3J^{-1-\varrho/2}$. The sum over $J\gtrsim K$ of both is $\lesssim C(L_0)\varepsilon^2\Upsilon M$.
\end{proof}

\begin{proof}[Proof of (C1)]
For $K$ below a fixed constant $K_0$ the claim follows from $[a]^*_v\le\|a\|_{L^1_tL^\infty_x}$ and $\|\dot P_mh\|_{L^\infty}\lesssim\varepsilon\min(M^{\delta},M^{-\varrho})$. Let $K\ge K_0$. By (R1) and \eqref{s7:g}, for $M>1$
\begin{equation}\label{s7:crude}
  b_M(\mathfrak{g}-\mathfrak{g}_0)\lesssim L_0^2\Upsilon\,K^{1+\varrho}M\|\dot P_m\mathfrak{g}\|_{L^2_{t,x}}\lesssim C(L_0)\,\varepsilon \Upsilon\,(K/M)^{1+\varrho}.
\end{equation}
This is the claim for $M>K$. It is also the claim for $c_2K\le M\le K$ with $c_2:=2^{-c_1-30}$, because there $\beta_M\ge c_2^\alpha \Upsilon$. For the remaining frequencies we let
\[
  \mathcal{B}:=\sum_{M\le1}b_M(h)+\sup_{1<M<c_2K}b_M(h)/\beta_M ,
\]
a finite number. By \eqref{s7:crude} and Lemma~\ref{s7:lem:comp}, we have $b_M(\mathfrak{g}-\mathfrak{g}_0)\lesssim(\mathcal{B}+\varepsilon)\beta_M$ for $1<M\le K$, and $\sum_{M\le1}b_M(\mathfrak{g}-\mathfrak{g}_0)\lesssim\mathcal{B}+\varepsilon$. We shall show
\begin{equation}\label{s7:Bclose}
  \mathcal{B}\le C(L_0)\,\varepsilon^2+C(L_0)\,\varepsilon\,(\mathcal{B}+\varepsilon),
\end{equation}
which gives $\mathcal{B}\lesssim\varepsilon^2$ and, by Lemma~\ref{s7:lem:comp} again, (C1). To prove \eqref{s7:Bclose}, we apply (R4) to the equation \eqref{s5:heath}. We estimate the contribution to $b_M(h)$, for $M<c_2K$, of the data and of each type of forcing term. We write $\theta_M:=\min(1,M^2)$. A forcing term with one derivative on the outside enters (R4) with the factor $M\min(M,M^{-1})=\theta_M$. We call a contribution admissible if it is $\lesssim\varepsilon(\mathcal{B}+\varepsilon)\beta_M$ for $M>1$ and its sum over $M\le1$ is $\lesssim\varepsilon(\mathcal{B}+\varepsilon)$.

\emph{Data.} The free evolution satisfies $M|e^{t\Delta}\dot P_mh(0)|\lesssim M\,\mathcal{K}_M*|\dot P_mh(0)|$, a time-independent majorant. By (R2) and \eqref{s7:data}, its contribution to $\sum_M\langle M\rangle^{2\varrho}b_M$ is $\lesssim\varepsilon^2$.

\emph{Type (F1).} Let $b=g^{-1}-I_2$. The forcing is $\pa_x(b\,\pa_xh)$, and it enters with the factor $\theta_M$. If $b$ has frequency $<2^{-4}M$, then $\pa_xh$ has frequency $\sim M$. The contribution is then $\lesssim\theta_M\|b\|_{L^\infty}\sum_{l\approx m}b_{2^l}(h)\lesssim\varepsilon\mathcal{B}\beta_M$ for $M>1$. Next let $b$ have frequency $2^l\ge2^{-4}M$ with $2^l>1$. Then $\pa_xh$ may be restricted to frequencies $\lesssim2^l$, where $\|\pa_xP_{\le l}h\|_{L^\infty}\lesssim\varepsilon2^{(1-2\varrho)l}$ by (C2). We take this factor out of the bracket, which leaves $2^{-l}b_{2^l}(b)$. The contribution is
\begin{multline*}
  \theta_M\,\varepsilon\sum_{2^l\gtrsim M,\,2^l>1}2^{-2\varrho l}\,b_{2^l}(b)\lesssim\theta_M\,\varepsilon(\mathcal{B}+\varepsilon)\Big(\sum_{M\lesssim2^l\le K}2^{-2\varrho l}\beta_{2^l}+\Upsilon K^{-2\varrho}\Big)\\
  \lesssim\theta_M\,\varepsilon(\mathcal{B}+\varepsilon)\big(\langle M\rangle^{-2\varrho}+K^{-\varrho}\big).
\end{multline*}
Here the term $\Upsilon(2^l/K)^\alpha$ of the profile sums to $\Upsilon K^{-2\varrho}$ because $\alpha>2\varrho$, and $\Upsilon K^{-2\varrho}\le K^{-\varrho}$. This step uses the pointwise bound (C2) in place of the bound $\varepsilon2^{(1-\varrho)l}$ from Sobolev's embedding. It also uses the restriction $\Upsilon\le K^{\varrho}$. For $M\le1$, there remains the case that both $b$ and $\pa_xh$ have frequencies $\lesssim1$. It contributes $M^2\varepsilon\sum_{2^l\lesssim1}b_{2^l}(h)\lesssim M^2\varepsilon\mathcal{B}$.

\emph{Products of two factors with a lateral bound.} Consider a forcing term $\mathfrak{g}Y_iZ_j$, where $Y_i$, $Z_j$ have frequencies $\sim I$, $\sim J$ (or $\lesssim1$). Assume $\ell_v(Y_i)\lesssim\varepsilon I^{-\varrho}$ and $\ell_v(Z_j)\lesssim\varepsilon J^{-\varrho}$. By (R4) the term contributes $\min(M,M^{-1})K[\mathcal{K}_M*|\dot P_{\approx m}(\mathfrak{g}Y_iZ_j)|]^*_v$. For $M\le1$ the first bound of (R3) gives $M^2\varepsilon^2I^{-\varrho}J^{-\varrho}$, which is summable in $i$, $j$ and $M$. Let $M>1$, and first restrict $\mathfrak{g}$ to frequencies $<2^{-6}M$. There are two cases. If $I\sim J\gtrsim M$, the first bound of (R3) gives $M^{-1}\cdot M\varepsilon^2J^{-2\varrho}$, with sum $\varepsilon^2M^{-2\varrho}$ over $J\gtrsim M$. If $I\ll J\sim M$ (or the reverse), the second bound of (R3) gives $M^{-1}(IM)^{1/2}\varepsilon^2I^{-\varrho}M^{-\varrho}$. Its sum over $I\lesssim M$ is $\varepsilon^2M^{-2\varrho}$, since $\varrho<\frac12$. If instead $\mathfrak{g}$ has frequency $\ge2^{-6}M$ we gain $\|\mathfrak{g}_{\gtrsim M}\|_{L^\infty}\lesssim\varepsilon M^{-\varrho}$ and use
\[
  M^{-1}\sum_{i,j}\min\big(M,(IJ)^{1/2}\big)(IJ)^{-\varrho}\lesssim M^{-2\varrho}\log(2M),
\]
and $M^{-\varrho}\log(2M)\lesssim1$. In all cases the contribution is $\lesssim C(L_0)\varepsilon^2\langle M\rangle^{-2\varrho}\theta_M$, which is admissible.

By (V3) and Lemma~\ref{s7:lem:ell}, this argument covers the following terms: the terms (F2), namely $\mathfrak{g}\,\pa_xh\,\pa_xh$ and $\mathfrak{g}\,\pa_xh\,W$; the real curvature term (F3) when both pieces of $\lambda$ have frequencies $\le2^{-c_1}K$; and, in (F4), the product $\Im(\psi_{j'}\bar\lambda_{\mu\nu,j})$ with $j,j'\le k-c_1$. For the term $\pa_xW[j,j']$ of (F4) with $j,j'\le k-c_1$ we use \eqref{s7:Wschem}. With the factor $\theta_M$ of (R4) and the first bound of (R3), it contributes $\theta_M\,M\,J^{-1}\varepsilon^2J^{-2\varrho}$, and the sum over $J\gtrsim M$ is $\lesssim\varepsilon^2\theta_M\langle M\rangle^{-2\varrho}$.

It remains to treat the products of two pieces $\lambda_j$, $\lambda_{j'}$ with $\max(j,j')>k-c_1$, at the output frequency $M<c_2K$, which is much smaller than $\max(J,J')$.

\emph{Separated high frequencies}, $|j-j'|>4$. In (F4) there is no such term. Indeed, $\Im(\psi_{j'}\bar\lambda_{\mu\nu,j})$ has frequency $\sim\max(J,J')$, and $W$ contains only pairs with $|j-j'|\le4$. In (F3) the factor $g^{\alpha\beta}$ must have frequency $\sim\max(J,J')$. By (R1), \eqref{s7:g} and the $L^4$ bounds, the contribution is at most
\[
  \min(M,M^{-1})\,KM^2\sum_{J\gtrsim K}\varepsilon J^{-2-\varrho}\cdot L_0^2\varepsilon^2\lesssim C(L_0)\,\varepsilon^3\theta_M\,(M/K)K^{-\varrho}.
\]

\emph{Comparable high frequencies: the real part.} Let $\mathcal{P}$ be the set of pairs with $|j-j'|\le4$ and $\max(j,j')>k-c_1$; it is symmetric. In $2\Re\,g^{\alpha\beta}(\lambda_{\alpha\beta,j}\bar\lambda_{\mu\nu,j'}-\lambda_{\mu\alpha,j}\bar\lambda_{\beta\nu,j'})$ we replace both factors by Hessians, by \eqref{s7:hess}. The error consists of products $R_j\bar\lambda_{j'}$ and $\pa_x^2q_j\bar R_{j'}$. By \eqref{s7:Rbound} and Lemma~\ref{s7:lem:prelim}(iii), they are bounded in $L^1_tL^2_x$ by $C(L_0)\varepsilon^3J^{-1-\varrho}$. By (R4) and (R1), the error contributes
\begin{equation}\label{s7:err}
  \min(M,M^{-1})\,KM\sum_{J\gtrsim K}C(L_0)\,\varepsilon^3J^{-1-\varrho}\lesssim C(L_0)\,\varepsilon^3\theta_MK^{-\varrho}.
\end{equation}
In the main term we add the contributions of $(j,j')$ and $(j',j)$. Since the real part does not change under conjugation, the sum is $g^{\alpha\beta}\Re$ of the left side of \eqref{s7:null} with $q=q_j$, $q'=\bar q_{j'}$. Hence it has the form $\mathfrak{g}\,\pa_x^2\mathrm{Q}$ with $\mathrm{Q}=\pa_xq_j\,\pa_x\bar q_{j'}$ and $\|\mathrm{Q}\|_{L^2_{t,x}}\lesssim L_0^2\varepsilon^2J^{-2-\varrho}$. We write
\[
  \mathfrak{g}\,\pa_x^2\mathrm{Q}=\pa_x^2(\mathfrak{g}\mathrm{Q})-\pa_x\big((\pa_x\mathfrak{g})\mathrm{Q}\big)-(\pa_x\mathfrak{g})\,\pa_x\mathrm{Q} .
\]
The first term enters (R4) with two derivatives on the outside, and (R1) gives
\[
  M^2\min(M,M^{-1})\,L_0^2\Upsilon\,K^{1+\varrho}\sum_{J\gtrsim K}L_0^2\varepsilon^2J^{-2-\varrho}\lesssim C(L_0)\,\varepsilon^2\theta_M\,\Upsilon\,\frac MK .
\]
Using $\|\pa_x\mathfrak{g}\|_{L^2_tL^\infty_x}\lesssim\varepsilon$, we bound the other two terms in $L^1_tL^2_x$ by $\varepsilon\cdot C(L_0)\varepsilon^2J^{-2-\varrho}$ and $\varepsilon\cdot C(L_0)\varepsilon^2J^{-1-\varrho}$. They contribute as in \eqref{s7:err}. In this way no bound for two derivatives of the metric along the wave is needed.

\emph{Comparable high frequencies: the imaginary part.} By \eqref{s7:Wid}, at the output frequency $M$ the correction $W[j,j']$, $(j,j')\in\mathcal{P}$, may be replaced by $W^{\mathrm{id}}[j,j']$ up to the term $P_{\le3}W^{\mathrm{id}}[j,j']$, which is present only for $M\le2^4$. By Bernstein's inequality,
\[
  \|\dot P_{\approx m}P_{\le3}W^{\mathrm{id}}[j,j']\|_{L^2_{t,x}}\lesssim M\|W^{\mathrm{id}}[j,j']\|_{L^\infty_tL^1_x}\lesssim M\varepsilon^2J^{-1-2\varrho}.
\]
With one derivative on the outside, (R1) gives the contribution
\[
  \theta_M\,L_0^2\Upsilon\,K^{1+\varrho}M\sum_{J\gtrsim K}\varepsilon^2J^{-1-2\varrho}\lesssim C(L_0)\varepsilon^2\theta_MM\,\Upsilon K^{-\varrho},
\]
which is admissible for $M\le2^4$ since $\Upsilon\le K^\varrho$. \par For the main part we use \eqref{s7:im3}. The three remainders are bounded in $L^1_tL^2_x$ by $C(L_0)\varepsilon^3J^{-1-\varrho}$, by \eqref{s7:Rbound}, \eqref{s7:D}, \eqref{s7:dtq} and Lemma~\ref{s7:lem:prelim}(iii), and contribute as in \eqref{s7:err}. For the time derivative let $\mathrm{Z}_{\mu\nu}:=\sum_{\mathcal{P}}\Re(\bar q_j\lambda_{\mu\nu,j'})$. Then $\|\mathrm{Z}\|_{L^2_{t,x}}\lesssim\sum_{J\gtrsim K}L_0^2\varepsilon^2J^{-2-\varrho}\lesssim C(L_0)\varepsilon^2K^{-2-\varrho}$. We integrate by parts in time inside Duhamel's formula, before the bracket is taken:
\[
  \int_0^te^{(t-\tau)\Delta}\big(-\pa_\tau\mathrm{Z}(\tau)\big)\,d\tau=-\mathrm{Z}(t)+e^{t\Delta}\mathrm{Z}(0)-\int_0^t\Delta e^{(t-\tau)\Delta}\mathrm{Z}(\tau)\,d\tau .
\]
By (R1), the first term contributes $M\,L_0^2\Upsilon\,K^{1+\varrho}\|\mathrm{Z}\|_{L^2}\lesssim C(L_0)\varepsilon^2\Upsilon\,M/K$ to $b_M$. The third is treated as a forcing term with two derivatives on the outside and contributes $\theta_M$ times the same. The second has a time-independent majorant, and by (R2) contributes $M\cdot M\|\mathrm{Z}(0)\|_{L^1_x}\lesssim\varepsilon^2M^2K^{-2-2\varrho}$. No boundary term involves the test wave.

\emph{Conclusion.} All contributions are admissible. For $1<M<c_2K$ they are bounded by $C(L_0)\varepsilon(\mathcal{B}+\varepsilon)$ times $M^{-2\varrho}+K^{-\varrho}+\Upsilon\,M/K\le\beta_M$. For $M\le1$ they carry a factor $M$ or $M^2$. This proves \eqref{s7:Bclose}. The two consequences stated in (C1) follow by summation. Indeed, $\sum_{1<M\le K}\beta_M\lesssim1+K^{-\varrho}\log K+\Upsilon\lesssim \Upsilon$, and for $M\le K^{1/2}$ the third term of $\beta_M$ sums to $\Upsilon K^{-\alpha/2}\le1$.
\end{proof}

\begin{proof}[Proof of (C3)]
We have $\pa_tg^{-1}=-g^{-1}(\pa_th)g^{-1}$. By \eqref{s5:heath}, after moving one derivative past the factors $\mathfrak{g}$, both $\pa_th$ and $\pa_tg^{-1}$ are sums of terms $\pa_x(\mathfrak{g}\,\pa_xh)$, $\pa_x(\mathfrak{g}W)$, $\mathfrak{g}\,\pa_xh\,\pa_xh$, $\mathfrak{g}\,\pa_xh\,W$ and of the curvature terms of Lemma~\ref{s7:lem:curv}. The kernel of $P_{\le m}\pa_x$ is bounded by $CM\mathcal{K}_M$. Hence the first two contribute $M\,K[\pa_xh]^*_v+M\,K[W]^*_v\lesssim\varepsilon \Upsilon M$ by (C1) and (C4). The products contribute $M\sum_{i,j}\ell_v(Y_i)\ell_v(Z_j)\lesssim C(L_0)\varepsilon^2M$ by (R3) and Lemma~\ref{s7:lem:ell}. The curvature terms contribute $C(L_0)\varepsilon^2\Upsilon M$ by Lemma~\ref{s7:lem:curv}.
\end{proof}

\begin{proof}[Proof of (C5)]
We decompose $A=\mathbb{P}_{\mathrm{df}}A+\mathbb{P}_{\mathrm{cf}}A$ on each annulus.

\emph{The divergence-free part} is determined by the curl of $A$, which by the Ricci equation \eqref{s2:constraints} is a curvature term: for $M>1$, $M\dot P_m\mathbb{P}_{\mathrm{df}}A=\mathrm{T}_M\,\Im(g^{il}\lambda_{\alpha i}\bar\lambda_{\beta l})$ with a multiplier $\mathrm{T}_M$ of order zero on the annulus. By Lemma~\ref{s7:lem:curv}, for $1<M\le K$,
\begin{equation}\label{s7:df}
  K[\dot P_m\mathbb{P}_{\mathrm{df}}A]^*_v\lesssim M^{-1}\cdot C(L_0)\,\varepsilon^2\Upsilon M=C(L_0)\,\varepsilon^2\Upsilon .
\end{equation}

\emph{The curl-free part.} We apply $\mathbb{P}_{\mathrm{cf}}$ to \eqref{s5:heatA}. The curvature forcing (F3) disappears. This is the effect of the term $\mathcal{F}$ in the gauge \eqref{s2:gauge}. The data vanish, since $A(0)$ is divergence-free by Lemma~\ref{s7:lem:data}. There remain the term (F1) and the cubic terms (F5), which we denote by $\mathrm{H}$. For $\mathrm{H}$ we claim
\begin{equation}\label{s7:H}
  \|\dot P_{\approx m}\mathrm{H}\|_{L^1_tL^1_zL^2_y}\lesssim C(L_0)\,\varepsilon^2M^{-\varrho}\ (M\ge1),\qquad\|\mathrm{H}\|_{L^1_tL^1_zL^2_y}+\|\mathrm{H}\|_{L^1_tL^{p}_x}\lesssim C(L_0)\,\varepsilon^2
\end{equation}
for some $p>2$. Each term of $\mathrm{H}$ is a product $\mathfrak{g}\cdot\mathscr{A}\cdot\mathrm{Q}$ with $\mathrm{Q}\in\{\pa_x\mathscr{A},\lambda\bar\lambda,\mathscr{A}\mathscr{A}\}$. We use H\"older's inequality $L^\infty\cdot L^2_tL^2_zL^\infty_y\cdot L^2_{t,x}\subset L^1_tL^1_zL^2_y$. By Lemma~\ref{s7:lem:prelim}, $\|\mathscr{A}\|_{L^2_tL^2_zL^\infty_y}+\|\mathrm{Q}\|_{L^2_{t,x}}\lesssim C(L_0)\varepsilon$. The parts at frequencies $\gtrsim M$ satisfy $\|\mathfrak{g}_{\gtrsim M}\|_{L^\infty}\lesssim\varepsilon M^{-\varrho}$, $\|\mathscr{A}_{\gtrsim M}\|_{L^2_tL^2_zL^\infty_y}\lesssim\varepsilon M^{-1/2-\varrho}$, $\|\mathrm{Q}_{\gtrsim M}\|_{L^2_{t,x}}\lesssim C(L_0)\varepsilon M^{-\varrho}$. The product of three factors of frequencies $\le2^{-5}M$ has no frequency in the annulus. So one factor has frequency $\gtrsim M$, and this gives the first bound of \eqref{s7:H}. For the last bound take $2<p<2/(1-\varrho)$. By Bernstein's inequality and \eqref{s7:A} the $L^2_tL^p_x$ norm of $P_j\pa_x\mathscr A$ and the $L^\infty_tL^p_x$ norm of $P_j\mathscr A$ are both $\lesssim C(L_0)\varepsilon J^{1-2/p-\varrho}$. Also $\|\lambda_j\|_{L^4_tL^{2p}_x}\lesssim L_0\varepsilon J^{1/2-1/p-\varrho/2}$. Both powers are negative. Summing, and using $\mathscr A\in L^2_tL^\infty_x$, gives $\mathrm Q\in L^2_tL^p_x$ and the claim.

\emph{The bound per frequency.} Let $\mathrm{a}_M:=K[P_mA]^*_v$ for $m\ge0$. By (R1) and \eqref{s7:A}, $\mathrm{a}_M\lesssim L_0^2\Upsilon\,K^{1+\varrho}\|P_mA\|_{L^2}\lesssim C(L_0)\varepsilon \Upsilon(K/M)^{1+\varrho}$, which is the claim for $M\ge c_2K$. \par Let $1<M<c_2K$. By (R5) and \eqref{s7:H}, the contribution of $\mathrm{H}$ to $K[\dot P_m\mathbb{P}_{\mathrm{cf}}A]^*_v$ is $\lesssim M^{1/2}\cdot C(L_0)\varepsilon^2M^{-\varrho}$. We turn to the term (F1), $\pa_x(b\,\pa_xA)$ with $b=g^{-1}-I_2$. If $b$ has frequency $<2^{-4}M$, then $A$ has frequency $\sim M$. The kernel of $e^{\sigma\Delta}\dot P_m\pa_x$ has mass $\lesssim Me^{-cM^2\sigma}$, whose integral in $\sigma$ is $\lesssim M^{-1}$. Hence the contribution is $\lesssim M^{-1}\|b\|_{L^\infty}K[\pa_xA_{\approx m}]^*_v\lesssim\varepsilon\sum_{l\approx m}\mathrm{a}_{2^l}$. If $b$ has frequency $2^l\ge2^{-4}M$, then $A$ has frequency $2^i\lesssim2^l$. Then (R5) with one derivative gives $M^2\|b_l\,\pa_xA_i\|_{L^1_{t,x}}\lesssim M^2\cdot\varepsilon2^{-(2+\varrho)l}\cdot\varepsilon2^{-\varrho i}$, with sum $\lesssim\varepsilon^2$ over $i$ and $2^l\gtrsim M$. Together with \eqref{s7:df},
\[
  \mathrm{a}_M\lesssim C(L_0)\,\varepsilon^2\big(M^{1/2-\varrho}+\Upsilon\big)+\varepsilon\sum_{l\approx m}\mathrm{a}_{2^l}\qquad(1<M<c_2K).
\]
We treat the unit block $P_0A$ in the same way, without splitting into the two parts. The data contribute $\lesssim\varepsilon^2$ by (R2) and \eqref{s7:data}. The term $\mathrm{H}$ contributes $\lesssim\varepsilon^2$ by (R5) and \eqref{s7:H}. The curvature forcing $P_0\mathbb{P}_{\mathrm{df}}\pa_j\mathcal{C}^{\,j}$ is decomposed into homogeneous pieces at frequencies $M'\lesssim1$. By (R5) each piece contributes $\lesssim M'^2\|\mathcal{C}\|_{L^1_{t,x}}$, and the sum converges. For (F1) with $b$ at frequency $\le 2$, $A$ has bounded frequency. The kernels of $e^{s\Delta}P_0\pa_x$, $0\le s\le1$, have uniformly bounded mass, so the delayed bracket gives $C\varepsilon\sum_{i\le C}\mathrm a_{2^i}$. For $b$ at frequencies $2^l>2$, we use (R5) on each homogeneous output $M'\lesssim1$. The bound is $C(M')^2\varepsilon^2\sum_{l\ge1}2^{-(2+\varrho)l}\sum_{0\le i\le l+C}2^{-\varrho i}$, summable in $M'$. Since $\sup_M\mathrm{a}_M/(\Upsilon M^{1/2-\varrho})$ is finite, the neighbours are absorbed for small $\varepsilon$, and the first bound of (C5) follows.

The third bound follows by summation. The minimum of $M^{1/2-\varrho}$ and $(K/M)^{1+\varrho}$ is largest at $M=K^{2(1+\varrho)/3}$, where it equals $K^{\zeta}$, and both sums are geometric.

\emph{The gradient.} For the second bound of (C5) we estimate $M[\dot P_mA]^*_v$ without the factor $K$. We use only (V1) and (V4), in the form $[a]^*_v\le\min(\|a\|_{L^1_tL^\infty_x},L_0^2\Upsilon K^{\varrho}\|a\|_{L^2_{t,x}})$. For $M\le1$, we have $M\|\dot P_mA\|_{L^1_tL^\infty_x}\lesssim M^2\|A\|_{L^\infty_tL^2_x}$, which is summable. For $M>K$, $\sum_{M>K}L_0^2\Upsilon K^{\varrho}M\|\dot P_mA\|_{L^2}\lesssim C(L_0)\varepsilon \Upsilon$ by \eqref{s7:A}. Let $1<M\le K$. The divergence-free part is bounded by \eqref{s7:df}, which gives $\sum_{1<M\le K}M[\dot P_m\mathbb{P}_{\mathrm{df}}A]^*_v\lesssim\sum_{M\le K}(M/K)\,C(L_0)\varepsilon^2\Upsilon\lesssim C(L_0)\varepsilon^2\Upsilon$.

For the curl-free part we use Duhamel's formula as in (R4), where the kernel of $Me^{\sigma\Delta}\dot P_m$ integrates in $\sigma$ to $M^{-1}$. The term $\mathrm{H}$ contributes $M^{-1}\|\mathcal{K}_M*|\mathrm{H}|\|_{L^1_tL^\infty_x}\lesssim M^{2/p-1}\|\mathrm{H}\|_{L^1_tL^p_x}$, which is summable over $M>1$ because $p>2$.

In (F1), the part with $b$ at frequency $<2^{-4}M$ contributes $\lesssim\varepsilon\sum_{l\approx m}2^l[\dot P_lA]^*_v$, and the part with $b$ at frequency $2^l\ge2^{-4}M$ and $A$ at frequency $2^i\lesssim2^l$ contributes $\|b_l\,\pa_xA_i\|_{L^1_tL^\infty_x}\lesssim\varepsilon2^{-(1+\varrho)l}\cdot\varepsilon2^{(1-\varrho)i}$, whose sum over $i$, over $2^l\gtrsim M$ and then over $M>1$ is $\lesssim\varepsilon^2\sum_l(1+l)2^{-2\varrho l}\lesssim\varepsilon^2$. Hence $\sum_MM[\dot P_mA]^*_v\lesssim C(L_0)\varepsilon \Upsilon+\varepsilon\sum_MM[\dot P_mA]^*_v$, and the sum, which is finite, is absorbed.
\end{proof}

\subsection{The source estimates}\label{s7:source}
We return to a piece $f=\phi_k=Q_k\phi$ with its source $\mathbf{N}_k$ of \eqref{s5:Nk} and improve the bootstrap assumption (a).

\begin{proposition}[Sources]\label{s7:prop:source}
Assume \eqref{s2:BA} and the bootstrap assumptions \eqref{s5:boot}, with $C(L_0)\varepsilon$ small. Then for $\phi\in\{\lambda,w\}$, every $k\ge0$ and every $Q_k\in\{P_k,P_{k,\gamma}\}$,
\begin{equation}\label{s7:sourcebound}
  \sup_{x_0\in\mathbb{R}^2}\int_0^T\!\!\int|\mathbf{N}_k(t,x)|\,|\phi_k(t,x-x_0)|\,dxdt+\mathcal{S}(\phi_k)\le C(L_0)\,\varepsilon\,d_k^2 .
\end{equation}
\end{proposition}

The proof has three steps. First we bound the brackets of the low-frequency coefficients along $\phi_k$, which come from Proposition~\ref{s7:prop:coeff}. Then we bound the pairing of $\mathbf{N}_k$ with $\phi_k$, type by type. Finally we pass to $\mathcal{E}$, $\mathcal{M}$, $\widetilde{\mathcal{M}}$ through the formulas of Lemma~\ref{s5:lem:balance}.

\begin{lemma}[Brackets along a piece]\label{s7:lem:brk}
Under the assumptions of Proposition~\ref{s7:prop:source}, for $f=Q_k\phi$ and $d=d_k$,
\begin{equation}\label{s7:brk}
\begin{aligned}
  &K\big[\pa_xg^{-1}_{<k}\big]_f+K\big[\mathfrak{g}\,\pa_xh\big]_f+\sum_{M\in2^{\mathbb{Z}},\,M\le K}M\big[\dot P_m(\mathfrak{g}\mathscr{A})\big]_f+K^{-1}\big[\pa_xB_{<k}\big]_f\\
  &\qquad+\big[P_{<k}C_0\big]_f+\big[\pa_tg^{-1}_{<k}\big]_f+\big[\,|\lambda|^2\big]_f\lesssim C(L_0)\,\varepsilon\,d^2 ,
\end{aligned}
\end{equation}
where $[\,|\lambda|^2]_f$ stands for $\sup_{y_1,y_2}\int\!\!\int|\lambda^{y_1}||\lambda^{y_2}||f|^2$. The same bounds hold with $P_{<k}$ replaced by $P_{<k'}$ for $|k'-k|\le4$.
\end{lemma}

\begin{proof}
A piece $Q_k\phi$ is a sum of boundedly many pieces in cones. For a piece in a cone, $f/d$ is a test wave with $\Upsilon=1$. So Proposition~\ref{s7:prop:coeff} applies, and $[a]_f\le d^2[a]^*_{f/d}$. The first two terms are bounded by (C1). For the third term, if $\mathscr{A}=\pa_xh$ or $W$, we use $\sum_{M\le K}M\lesssim K$, the boundedness of the kernels of $\dot P_m$, and (C1), (C4). If $\mathscr{A}=A$ and $M\ge2^5$, we write
\[
  \dot P_m(\mathfrak{g}A)=\dot P_m(P_{<m-4}\mathfrak{g}\,A_{\approx m})+\dot P_m(P_{\ge m-4}\mathfrak{g}\,A).
\]
The first part is bounded by the second estimate of (C5). The second part is bounded by $M\|P_{\ge m-4}\mathfrak{g}\|_{L^2_tL^\infty_x}\|A\|_{L^2_tL^\infty_x}\,d^2\lesssim\varepsilon^2M^{-\varrho}d^2$, which is summable. Here $m-4\ge1$, so $P_{\ge m-4}\mathfrak{g}$ is a sum of pieces $P_{m'}\mathfrak{g}$ with $M'>1$, each bounded in $L^2_tL^\infty_x$ by $\varepsilon M'^{-1-\varrho}$ by \eqref{s7:g} and Bernstein's inequality. If $1<M<2^5$, we write $\mathfrak{g}=\mathfrak{g}_0+(\mathfrak{g}-\mathfrak{g}_0)$. The constant gives $\mathfrak{g}_0\dot P_mA$, bounded by the second estimate of (C5), and the rest is at most $M\|\mathfrak{g}-\mathfrak{g}_0\|_{L^\infty}\|A\|_{L^2_tL^\infty_x}d^2\lesssim\varepsilon^2d^2$. For $M\le1$, $M\|\dot P_m(\mathfrak{g}A)\|_{L^1_tL^\infty_x}\lesssim M^2\|\mathfrak{g}A\|_{L^\infty_tL^2_x}$.

For the last term, by the Cauchy--Schwarz inequality and \eqref{s6:sum},
\begin{equation}\label{s7:lamlam}
  \big[\,|\lambda|^2\big]_f\le\Big(\sum_j\sup_{y}\|\lambda_j^{\,y}f\|_{L^2_{t,x}}\Big)^2\lesssim L_0^4\,\varepsilon^2d^2 .
\end{equation}
Next consider $B_*=\mathscr{R}\mathscr{R}(\mathfrak{g}\lambda\bar\lambda)$. On an annulus $M>1$ the operator $P_m\mathscr{R}\mathscr{R}$ has a kernel bounded by $C\mathcal{K}_M$, so $[P_mB_*]_f\lesssim[\,|\lambda|^2]_f$ and $K^{-1}\sum_{1<M\le K}M[P_mB_*]_f\lesssim L_0^4\varepsilon^2d^2$. For the unit block, $\|\pa_xP_0B_*\|_{L^1_tL^\infty_x}\lesssim\|B_*\|_{L^2_{t,x}}\lesssim C(L_0)\varepsilon^2$. For $P_{<k}C_0$, suppose first that $C_0=\mathfrak{g}\,\pa_x\mathscr{A}=\pa_x(\mathfrak{g}\mathscr{A})-(\pa_x\mathfrak{g})\mathscr{A}$. The first part is bounded by the third term of \eqref{s7:brk}. The second part, like $\mathfrak{g}\mathscr{A}\mathscr{A}$, is bounded by $\|\mathscr{A}\|^2_{L^2_tL^\infty_x}d^2$. If $C_0=\mathfrak{g}\lambda\bar\lambda$, we use \eqref{s7:lamlam}. Finally $[\pa_tg^{-1}_{<k}]_f\lesssim\varepsilon d^2$ is (C3) with $M=2^{-10}K$.
\end{proof}

\begin{proof}[Proof of Proposition~\ref{s7:prop:source}]
We write $f=\phi_k$, $d=d_k$. The coefficients $g^{-1}_{<k}$, $U_{<k}$, $B_{<k}$ are those of the equation \eqref{s5:eqk} of $\phi_k$. At bounded $k$ we use the tail argument below for $J\gg K$. For the remaining finitely many terms we use Bernstein's inequality on the bounded-frequency waves, the mass bound \eqref{s5:massbound}, and Lemma~\ref{s7:lem:prelim} for the coefficients. In particular the low inverse metric differs from $I_2$ by $O(\varepsilon)$ and $\sum_{M\le1}M\|\dot P_mU_{<k}\|_{L^\infty}\lesssim\sum_{M\le1}M^2\varepsilon$. We can thus take $k$ large.

\emph{Step 1: the pairing of $\mathbf{N}_k$ with $f$.} We go through the types \eqref{s5:types}. In each term the kernels of the $L$-notation translate the factors, and all bounds are uniform in the translations. Derivatives of $\phi_j$ cost $J$, and derivatives of an expression with frequencies $\lesssim K$ cost $K$.

\emph{Commutators} (N3), and the parts of (N0), (N1) in which the coefficient has frequency $<2^{k-10}$ and $|j-k|\le4$. These are of the form $L(a,\phi_j)$ with
\[
  a\in\big\{K\pa_xg^{-1}_{<k},\ K\,P_{<k}(\mathfrak{g}\,\pa_xh),\ \pa_xU_{<k},\ K^{-1}\pa_xB_{<k},\ P_{<k}C_0\big\},
\]
By Lemma~\ref{s7:lem:brk} for $f$ and for $\phi_j$, and since $d_j\approx d_k$,
\[
  \int\!\!\int|a||\phi_j^{\,y_1}||f^{\,y_2}|\le\tfrac12\big([a]_{\phi_j}+[a]_f\big)\lesssim C(L_0)\varepsilon d^2 .
\]

\emph{Tails.} All other terms are of the form $K^{i}J^{i'}Q_kL(a_{\mathrm{tail}},\phi_j)$, where $a_{\mathrm{tail}}$ is the part of a coefficient at frequencies $\gtrsim\max(J,K)$ and $(i,i')=(1,1)$ for $a=g^{-1}$ (N2), $(0,1)$ for $a=\mathfrak{g}\mathscr{A}$ and $a=\mathfrak{g}\,\pa_xh$ (N1), and $(0,0)$ for $a=C_0$ and $a=B_*$ (N0). By Lemma~\ref{s7:lem:prelim}, in all three cases
\[
  K^iJ^{i'}\|a_{\mathrm{tail}}\|_{L^2_{t,x}}\lesssim C(L_0)\,\varepsilon\max(J,K)^{-\varrho}\le C(L_0)\,\varepsilon K^{-\varrho}.
\]
We put $a_{\mathrm{tail}}$ in $L^2_{t,x}$ and the product of the two waves in $L^2_{t,x}$, and sum over $j$ by \eqref{s6:sum}:
\begin{equation}\label{s7:tails}
  \begin{aligned}\sum_j\int_0^T\!\!\int K^iJ^{i'}\big|a_{\mathrm{tail}}\big|\,\big|\phi_j^{\,y_1}\big|\,\big|f^{\,y_2}\big|\,dxdt&\lesssim C(L_0)\,\varepsilon K^{-\varrho}\sum_j\sup_y\big\|\phi_j^{\,y}f\big\|_{L^2_{t,x}}\\ &\lesssim C(L_0)\,\varepsilon K^{-\varrho}\cdot K^{\varrho}d^2 .\end{aligned}
\end{equation}
For $|j-k|\ge c_0$ the bilinear estimate \eqref{s6:sep} gives the factor $2^{-|j-k|/2}$, which beats the growth $2^{\theta_0|j-k|}$ of the sizes allowed by \eqref{s5:envelope} (recall $\theta_0<\frac12$), and these terms have the room $K^{-\varrho}$. For $|j-k|<c_0$ there is no room. This is the comparable cubic term (N4), estimated as in \eqref{s5:comparable}, together with the other tails at comparable frequencies, which have the same strength. This proves the first part of \eqref{s7:sourcebound}.

\emph{Step 2: the sources of mass and momentum.} By \eqref{s5:mass}, $\|\mathcal{E}\|_{L^1}\le\|\mathbf{N}_kf\|_{L^1}+[\pa_xU_{<k}]_f$. In \eqref{s5:momsource} we write each derivative of $f$ as $K$ times a convolution of $f$ with an integrable kernel. Then $|\pa_\gamma\bar f\,\mathbf{N}_k|$ is bounded by $K$ times the pairing of Step 1, and $|\pi|+K^{-1}|\Re(\pa_\alpha\bar f\pa_\beta f)|\lesssim K|L(f,f)|$. The function $\bar f\mathbf{N}_k$ has frequencies $\lesssim K$, so $\|\pa_\gamma\Re(\bar f\mathbf{N}_k)\|_{L^1}\lesssim K\|\bar f\mathbf{N}_k\|_{L^1}$. By \eqref{s3:bracketconv},
\[
  K^{-1}\|\mathcal{M}_\gamma\|_{L^1}\lesssim\sup_{x_0}\big\|\mathbf{N}_kf^{\,x_0}\big\|_{L^1}+[\pa_xU_{<k}]_f+K[\pa_xg^{-1}_{<k}]_f+K^{-1}[\pa_xB_{<k}]_f .
\]
For the raised momentum, the flux satisfies $|\Phi^\alpha_\beta|\lesssim K^2|L(f,f)|$, because $\|\pa_xg^{-1}_{<k}\|_{L^\infty}+\|U_{<k}\|_{L^\infty}\lesssim\varepsilon K$ by \eqref{s6:coef}. Therefore
\[
  K^{-1}\|\widetilde{\mathcal{M}}^\gamma\|_{L^1}\lesssim K^{-1}\|\mathcal{M}\|_{L^1}+[\pa_tg^{-1}_{<k}]_f+K[\pa_xg^{-1}_{<k}]_f .
\]
The last term of $\mathcal{S}(f)$ is the third term of \eqref{s7:brk}, up to the bounded operator $P_{<k}$. All terms on the right are bounded by Step 1 and Lemma~\ref{s7:lem:brk}.
\end{proof}

Table~\ref{s7:tab:source} summarizes the proof. The net power of $K$ is the power that remains after the sizes $d_k^2$ are factored out.

\begin{table}[ht]
\centering
\small\begin{tabular}{@{}p{4.4cm}p{3.7cm}p{2.7cm}p{2.3cm}@{}}
\toprule
type of term & tool & bound & net power of $K$\\
\midrule
(N3), low parts of (N0), (N1) & brackets, (C1), (C4), (C5) & $C(L_0)\varepsilon d_k^2$ & $0$\\
tails of (N0)--(N2), $|j-k|\ge c_0$ & $L^2$ tail and \eqref{s6:sep} & $C(L_0)\varepsilon K^{-\varrho}d_k^2$ & $-\varrho$\\
tails of (N0)--(N2), $|j-k|<c_0$; (N4) & $L^2$ tail and (b) & $C(L_0)\varepsilon d_k^2$ & $0$, no margin\\
extra terms of $\mathcal{M}$, $\widetilde{\mathcal{M}}$ & brackets, (C1), (C3), \eqref{s7:lamlam} & $C(L_0)\varepsilon d_k^2$ & $0$\\
$\sum M[\dot P_mU_{<k}]_f$ & (C1), (C4), (C5) & $C(L_0)\varepsilon d_k^2$ & $0$\\
\bottomrule
\end{tabular}
\caption{The source estimates for a piece $\phi_k$.}\label{s7:tab:source}
\end{table}

The rows with power zero and a bracket as tool are scale-invariant estimates of coefficients along the wave. They close because of the factor $\varepsilon$. The third row is the one discussed in Section~\ref{s5}. It closes only because of the factor $\varepsilon$ and of assumption (b), and any loss in (b) larger than $K^{\varrho/2}$ would appear here as a positive power of $K$.

\subsection{Boxes, densities averaged along rays, and the hypotheses of the pair estimate}\label{s7:boxes}
In this subsection $\rc\le\varrho\le\frac13$, $K$ is large and $C(L_0)\varepsilon\le1$. The estimates of Section~\ref{s7:coeff} are now applied to densities built from boxes. We fix a normalized piece $u=Q_k\phi/d_k$ and verify the hypotheses of Theorem~\ref{s8:thm:pair} for its pieces in frequency boxes. The parameters are
\begin{equation}\label{s7:param}
  \mathsf{B}=K^{3/5},\qquad\mathsf{M}=K^{0.405},\qquad\mathsf{M}'=K^{0.38},\qquad\tau_0=K^{-0.1999},\qquad\alpha=0.99,
\end{equation}
The truncated metrics are $G:=P_{\le\mathsf{M}}\,g^{-1}$ and $G':=P_{\le\mathsf{M}'}\,g^{-1}$, with smooth low-pass filters at these scales. The metric $G$ is the one in the operator of the pair estimate, and $G'$ defines the rays. The objects attached to the boxes are the following.

\emph{Boxes.} Let $\chi$ be a smooth function with compact support such that $\sum_{p\in\mathsf{B}\mathbb{Z}^2}\chi((\xi-p)/\mathsf{B})=1$, and
\[
  R_p:=\chi\big((D-p)/\mathsf{B}\big)\quad(D=-\I\pa_x),\qquad u_p:=R_pu,\qquad Z_p:=|u_p|+\mathsf{B}^{-1}|(D-p)u_p| ,
\]
for the centres $p$ with $u_p\ne0$. These centres satisfy $|p|\approx K$. The \emph{list} consists, for every ordered pair $(p,p')$ of centres with $|p-p'|\le C'\mathsf B$, of the four pairs $(u_p,u_{p'})$,
$(u_p,u_p)$, $(u_{p'},u_{p'})$, $(u_{p'},u_p)$, all with the centre $p$ and the mass
$\mathfrak m_p(t):=\|u_p(t)\|^2_{L^2}+\|u_{p'}(t)\|^2_{L^2}$. This is the list of Theorem~\ref{s8:thm:pair}(E3). For a member $u_b$, $b\in\{p,p'\}$, of a pair with centre $p$ the quantity of Section~\ref{s8}
is $|u_b|+\mathsf B^{-1}|(D-p)u_b|\le CZ_b$, since $|p-b|\le C'\mathsf B$. By the finite overlap of the boxes and \eqref{s5:massbound}, $\sup_t\sum_{p,p'}\mathfrak{m}_p(t)\lesssim1$.

\emph{Rays.} For a centre $p$ and a fixed time $t$ let $\varphi_{p,s}(t,\cdot)$, $s\in\mathbb{R}$, be the flow of the vector field $x\mapsto G'(t,x)\,p/K$. It moves points with speed $\approx1$ in the direction of $p$. In the equation, a wave at frequency $p$ moves with velocity $2G\,p$. So the parameter $s$ corresponds to the time $s/(2K)$.

\emph{Source of a box piece.} By \eqref{s5:eqbox} with $R=R_p$ and $2^m=\mathsf{M}$, the function $u_p$ satisfies $(\I\pa_t+\pa_\alpha G^{\alpha\beta}\pa_\beta)u_p=:S_p$, where $S_p$ is $d_k^{-1}$ times the right side of \eqref{s5:eqbox}.

\begin{lemma}[Square function of the boxes]\label{s7:lem:square}
$\sum_pZ_p(t,x)^2\lesssim\big(\mathcal{K}_{\mathsf{B}}*|u(t)|^2\big)(x)$, and $Z_p^2\lesssim\mathcal{K}_{\mathsf{B}}*Z_p^2$ for each $p$.
\end{lemma}
\begin{proof}
With $\check\chi_{\mathsf{B}}(x)=\mathsf{B}^2\check\chi(\mathsf{B}x)$ we have $u_p(x)=e^{\I p\cdot x}\int\check\chi_{\mathsf{B}}(x-x')e^{-\I p\cdot x'}u(x')\,dx'$. Fix $x$. The numbers $e^{-\I p\cdot x}u_p(x)$, $p\in\mathsf{B}\mathbb{Z}^2$, are the Fourier coefficients of the function $x'\mapsto\check\chi_{\mathsf{B}}(x-x')u(x')$ made periodic with period $2\pi/\mathsf{B}$. By Parseval's identity on one period and the Cauchy--Schwarz inequality for the sum over the periods, using the rapid decay of $\check\chi$,
\[
  \sum_p|u_p(x)|^2\lesssim\mathsf{B}^{-2}\int\mathsf{B}^4\big(1+\mathsf{B}|x-x'|\big)^{-5}|u(x')|^2\,dx' .
\]
The same argument with the symbol $\zeta\chi(\zeta)$ in place of $\chi$ gives the bound for $\mathsf{B}^{-1}(D-p)u_p$. The second statement holds because $e^{-\I p\cdot x}u_p$ and $e^{-\I p\cdot x}(D-p)u_p$ have frequencies $\lesssim\mathsf{B}$ and are reproduced by a kernel bounded by $C\mathcal{K}_{\mathsf{B}}$.
\end{proof}

\begin{lemma}[Densities averaged along rays]\label{s7:lem:orbit}
Let $Q_k=P_{k,\gamma}$ be a cone projection, with coordinates $(z,y)$, and $0<\tau\le\tau_0$. Let
\[
  v(t,x)^2:=\frac1\tau\sum_p\sum_{b:\,|b-p|\le C'\mathsf B}\int_{-8\tau}^{8\tau}Z_b\big(t,\varphi_{p,-s}(t,x)\big)^2ds,\qquad v_M^2:=\mathcal{K}_M*v^2\quad(1\le M\le K).
\]
\begin{enumerate}
\item[(i)] $v$ is a test wave at frequency $K$ with constant $\Upsilon=(1+\mathsf{B}\tau)^{1/2}$, and $v_M$ is a test wave with constant $\Upsilon_M=(1+\min(M,\mathsf B)\tau)^{1/2}$.
\item[(ii)] For every function $a$ on $[0,T]\times\mathbb{R}^2$,
\begin{equation}\label{s7:orbitavg}
  \sup_{x_0}\sum_p\sum_{b:\,|b-p|\le C'\mathsf B}\int_0^T\!\!\int\frac1{\tau}\int_{-8\tau}^{8\tau}\big|a\big(t,\varphi_{p,s}(t,x)-x_0\big)\big|\,ds\ Z_b(t,x)^2\,dxdt\lesssim[a]_v ,
\end{equation}
and if $a$ has frequencies $\le M$, then $[a]_v\lesssim[a]_{v_M}$.
\end{enumerate}
\end{lemma}

The density $v^2$ is the density of the box pieces smeared along their rays over the length $\tau$. The lemma says that this smearing does not destroy the lateral estimates, because all rays cross the hyperplanes $\{z=\mathrm{const}\}$ in the same direction. It also says that the smearing increases the $L^4$ norm by a controlled factor.

\begin{proof}
By (C2), $\|\pa_xG'\|_{L^\infty}\lesssim\varepsilon\mathsf{M}'^{1-2\varrho}\le K^{0.38(1-2\rc)}\le K^{0.196}$. Hence $\tau_0\|\pa_xG'\|_{L^\infty}\le1$, and the maps $\varphi_{p,s}(t,\cdot)$, $|s|\le8\tau_0$, have Jacobians bounded above and below. The centres $p$ lie within $O(\mathsf{B})$ of the cone and $\|G'-I_2\|_{L^\infty}\lesssim\varepsilon$. So the component of $G'p/K$ along $z$ has a fixed sign and modulus $\ge c>0$. Along each ray the coordinate $z$ is therefore strictly monotone in $s$ with $|\frac{d}{ds}z|\approx1$, and $|\varphi_{p,s}(x)-x|\le C|s|$. The same holds for the rays of $p$ applied to the piece $u_b$ of a neighbouring box, and each $b$
has boundedly many neighbours $p$.

(i) We first check (V1)--(V3). Let $\mathrm{a}(t,z)\ge0$ depend on $x$ only through $z$. Changing variables $x\mapsto \varphi_{p,s}(t,x)$ and then, for fixed $x$, from $s$ to the displacement $\varsigma=z(\varphi_{p,s}(t,x))-z(x)$,
\begin{equation}\label{s7:orbitlat}
  \int_0^T\!\!\int\mathrm{a}(t,z)\,v(t,x)^2\,dxdt\lesssim\frac1{\tau}\int_{|\varsigma|\le C\tau}\int_0^T\!\!\int\mathrm{a}(t,z+\varsigma)\sum_p\sum_{b:\,|b-p|\le C'\mathsf B}Z_b(t,x)^2\,dxdt\,d\varsigma .
\end{equation}
All shifts on the right are constant, and the double sum is at most $C\sum_bZ_b^2$ because each $b$ has boundedly many neighbours $p$. The function $u$ satisfies (V1)--(V3) uniformly in translations. By Lemma~\ref{s7:lem:square}, the right side is therefore bounded as each of these properties requires. For (V1) we take $\mathrm{a}$ an approximate Dirac mass in $t$, for (V2) an approximate Dirac mass in $z$, and for (V3) $\mathrm{a}(t,z)=\mathbf{1}_{t\ge s}\|\lambda_j(t-s,z+a,\cdot)\|^2_{L^2_y}$.

For (V4) we keep the labels $(p,b)$ of the definition of $v$: each term carries the ray of $p$ and the box piece of $b$. Let $\mathrm{q}_{p,b}:=Z_b^2$ and $\mathrm{q}:=\sum_{(p,b)}\mathrm{q}_{p,b}\lesssim\sum_bZ_b^2$. By the second statement of Lemma~\ref{s7:lem:square}, $Z_b^2\lesssim\mathcal{K}_{\mathsf B}*Z_b^2$. Hence
\[
  v(t,x)^2\lesssim\sum_{(p,b)}\int H_p(x,x')\mathrm{q}_{p,b}(x')\,dx',\qquad H_p(x,x'):=\tau^{-1}\int_{-8\tau}^{8\tau}\mathcal{K}_{\mathsf{B}}(\varphi_{p,-s}(x)-x')\,ds.
\]
These kernels satisfy
\[
  \sup_{p,x'}\int H_p(x,x')\,dx\lesssim1,\qquad\sup_x\int\sup_pH_p(x,x')\,dx'\lesssim1+\mathsf{B}\tau .
\]
The first bound follows from the Jacobians. For the second, if $\mathsf{B}\tau\le1$ then $H_p(x,x')\lesssim\mathcal{K}_{\mathsf{B}}(x-x')$. Otherwise we keep three powers of the decay of $\mathcal{K}_{\mathsf{B}}$ in the distance to the ball $\{|x-x'|\le C\tau\}$. We integrate the other two along the monotone coordinate. This gives $\sup_pH_p(x,x')\lesssim(\mathsf{B}/\tau)(1+\mathsf{B}(|x-x'|-C\tau)_+)^{-3}$, a function of mass $\lesssim\mathsf{B}\tau$. We write $\mathrm{q}_{p,b}=(\mathrm{q}_{p,b}/\mathrm{q})^{1/2}(\mathrm{q}_{p,b}\mathrm{q})^{1/2}$ and use $\sum_{(p,b)}H_p\,\mathrm{q}_{p,b}/\mathrm{q}\le\sup_pH_p$. Then the Cauchy--Schwarz inequality gives
\[
  v(t,x)^4\lesssim\Big(\int\sup_pH_p(x,x')\,dx'\Big)\sum_{(p,b)}\int H_p(x,x')\,\mathrm{q}_{p,b}(x')\mathrm{q}(x')\,dx' ,
\]
We integrate in $x$ and $t$ and use the first bound of the kernels. With Lemma~\ref{s7:lem:square} and Young's inequality in the last step, we obtain
\[
  \|v\|^4_{L^4}\lesssim(1+\mathsf{B}\tau)\|\mathrm{q}\|^2_{L^2}\lesssim(1+\mathsf{B}\tau)\|u\|^4_{L^4}.
\] The proof for $v_M$ is the same with the kernels $\tau^{-1}\int\mathcal{K}_M(x-\varphi_{p,s}(x'))ds$, whose second bound is $1+M\tau$. The properties (V1)--(V3) are preserved by the convolution with $\mathcal{K}_M$. When $M>\mathsf B$, we have $\Upsilon_M^2=1+\mathsf B\tau$, and Young's inequality applied to $v_M^2=\mathcal K_M*v^2$ gives the required bound directly from the bound for $v$:
\[
  \|v_M\|^4_{L^4}=\|\mathcal K_M*v^2\|^2_{L^2}\le\|\mathcal K_M\|^2_{L^1}\|v^2\|^2_{L^2}\lesssim\|v\|^4_{L^4}\lesssim(1+\mathsf B\tau)\|u\|^4_{L^4}.
\]

(ii) The bound \eqref{s7:orbitavg} is the change of variables $x\mapsto \varphi_{p,s}(t,x)$. If $a$ has frequencies $\le M$, then $|a|\lesssim\mathcal{K}_M*|a|$, and the convolution is moved to $v^2$.
\end{proof}

In the application $\Upsilon=(1+\mathsf{B}\tau_0)^{1/2}\lesssim K^{0.20005}\le K^{\varrho}$, as Definition~\ref{s7:def:test} requires. This is one of the places where $\varrho\ge\rc>0.2$ is used with room. For a piece $Q_k=P_k$ which is not in a cone we decompose $u$ into boundedly many pieces in cones and apply the lemma to each.

\emph{The four pairings.} The source hypotheses of Section~\ref{s8} test $S_b$, $b\in\{p,p'\}$, against the box piece $u_b$ moved along the rays of the centre $p$. Since $R_bQ_k$ has a kernel bounded by $C\mathcal{K}_{\mathsf{B}}$ uniformly in $b$, each term of $S_b$ is bounded pointwise by $K^{i}\,\mathcal{K}_{\mathsf{B}}*(|a||\pa_x^{i'}u_j|)$, where $a$ is a coefficient and $u_j=P_j\phi/d_k$. We therefore consider, for $a\ge0$ and a wave $u'$,
\[
  \mathcal{Q}(a;u'):=\sup_{0<\tau\le\tau_0}\ \frac1{\tau}\int_{-4\tau}^{4\tau}\sum_{p,p'}\int_0^T\mathfrak{m}_p(t)\int\big(\mathcal{K}_{\mathsf{B}}*(a|u'|)\big)(t,x)\,\big|u_b\big(t,\varphi_{p,s}(t,x)\big)\big|\,dxdt\,ds .
\]
\begin{lemma}\label{s7:lem:pairings}
With $v(\tau)$ as in Lemma~\ref{s7:lem:orbit} at averaging length $\tau$, and uniformly in translations of $a$ and $u'$:
\begin{enumerate}
\item[(Q1)] $\mathcal{Q}(a;u')\lesssim\big([a]_{u'}\,\sup_{0<\tau\le\tau_0}[a]_{v(\tau)}\big)^{1/2}$;
\item[(Q2)] $\mathcal{Q}(a;u')\lesssim\|a\|_{L^2_{t,x}}\|u'\|_{L^4}\|u\|_{L^4}$;
\item[(Q3)] $\mathcal{Q}(a;u')\lesssim\|a\|_{L^2_{t,x}}(1+\mathsf{B}\tau_0)\sup_{x_0}\|u'\,u^{x_0}\|_{L^2_{t,x}}$.
\end{enumerate}
If $\varphi_{p,s}(t,x)$ is replaced by a fixed translation $x+x_0$, the same bounds hold with $v$ replaced by $u$ in (Q1) and without the factor $1+\mathsf{B}\tau_0$ in (Q3).
\end{lemma}
\begin{proof}
We fix the translation in the kernel $\mathcal{K}_{\mathsf{B}}$ and use the Cauchy--Schwarz inequality in all variables, including $p,p'$ and $s$. For (Q1) the measure is $\mathfrak{m}_p\,a\,dxdtds$. Since $\sum \mathfrak{m}_p\lesssim1$, the first factor is $\sum \mathfrak{m}_p\int a|u'|^2\lesssim[a]_{u'}$. In the second factor we bound $\mathfrak{m}_p\lesssim1$ and $|u_b|\le Z_b$. Using the bounded multiplicity of the list, we obtain the left side of \eqref{s7:orbitavg}, hence $C[a]_{v(\tau)}$ at that length. We take the supremum over $\tau$ last. In the applications the coefficient estimates are uniform for all these test waves, and we write $v$ for any of them. For (Q2) we use H\"older's inequality with exponents $2,4,4$ in the measure $\mathfrak{m}_pdxdtds$. For the shifted factor, the Jacobians are bounded and $\sum_b\int|u_b|^4\lesssim\int(\sum_bZ_b^2)^2\lesssim\|u\|^4_{L^4}$ by Lemma~\ref{s7:lem:square}. For (Q3) we put $a$ in $L^2$ and bound the square of the other factor, at every point, by
\[
  |u'(x)|^2\,\big|u_b(\varphi_{p,s}(x))\big|^2\le|u'(x)|^2\sup_{|\varsigma|\le C\tau_0}\big(\mathcal{K}_{\mathsf{B}}*|u|^2\big)(x+\varsigma),
\]
by Lemma~\ref{s7:lem:square} and $|\varphi_{p,s}(x)-x|\le C\tau_0$. The function $\sup_{|\varsigma|\le C\tau_0}\mathcal{K}_{\mathsf{B}}(\cdot+\varsigma)$ has mass $\lesssim(1+\mathsf{B}\tau_0)^2$, which gives (Q3).
\end{proof}

We can now verify the hypotheses of Section~\ref{s8:hyp}. The
numbers $\mathrm b_M$ of (H5) below are the numbers called $\beta_M$ in Section~\ref{s8:hyp}. In the present section $\beta_M$ always denotes the profile
of (C1). We state them in the form in which they are proved. The weight $\mathfrak{a}$ in (H2), (H3) is the one of \eqref{s8:a}, the box pieces $u_p$, $u_{p'}$ of a pair play the role of $f_p$, $\tilde f_p$ there, and $S_b$ is the source of $u_b$.

\begin{proposition}[Hypotheses of the pair estimate]\label{s7:prop:H}
Let $\rc\le\varrho\le\frac13$. The constant $C'$ of the neighbouring boxes is fixed first, as Theorem~\ref{s8:thm:pair} requires. Then $K_0$ and the constants below are chosen, independently of $L_0$. Assume \eqref{s2:BA} and \eqref{s5:boot}, and let $C(L_0)\varepsilon\le1$ and $K\ge K_0$. Then the list of pairs of box pieces of $u=Q_k\phi/d_k$ satisfies, with constants independent of $L_0$, $K$ and $T$:
\begin{enumerate}
\item[(H1)] $\|\pa_xG\|_{L^\infty}+\mathsf{M}^{-1}\|\pa_x^2G\|_{L^\infty}\lesssim K^{0.208}$ and $\|\pa_xG'\|_{L^\infty}+\mathsf{M}'^{-1}\|\pa_x^2G'\|_{L^\infty}\lesssim K^{0.196}$;
\item[(H2)] $\sup_{x_0}\sum_p\sum_{b:\,|b-p|\le C'\mathsf B}\int_0^T\!\!\int K\,\mathfrak{a}(t,x-x_0)\,Z_b(t,x)^2\,dxdt\lesssim1$;
\item[(H3)] for $0<\tau\le\tau_0$: $\ \sup_{x_0}\sum_p\sum_{b:\,|b-p|\le C'\mathsf B}\int_0^T\!\!\int K\,\tau^{-1}\!\int_{-8\tau}^{8\tau}\mathfrak{a}\big(t,\varphi_{p,s}(t,x)-x_0\big)\,ds\ Z_b(t,x)^2\,dxdt\lesssim1$;
\item[(H4)] for $0<\tau\le\tau_0$ we have \[\sum_p\sum_{b:\,|b-p|\le C'\mathsf B}\int_0^T\!\!\int K\,\tau^{-1}\!\int_{-8\tau}^{8\tau}|\pa_tG|\big(t,\varphi_{p,s}(t,x)\big)\,ds\ Z_b(t,x)^2\,dxdt\lesssim K^{0.508},\] and the same for $G'$ with $K^{0.581}$;
\item[(H5)] $\sup_{x_0}\sum_p\sum_{b:\,|b-p|\le C'\mathsf B}\int_0^T\!\!\int K\,\big(\mathcal{K}_M*|\pa_x\dot P_mG|\big)(t,x-x_0)\,Z_b(t,x)^2\,dxdt\le\mathrm{b}_M$ with $\sum_{M\le1}\mathrm{b}_M\lesssim1$ and $\mathrm{b}_M\lesssim M^{-t_c}$ for $1<M\lesssim\mathsf{M}$;
\item[(H6)] for $0<\tau\le\tau_0$ and $b\in\{p,p'\}$:
\[
  \tau^{-1}\!\int_{-4\tau}^{4\tau}\sum_{p,p'}\int_0^T\mathfrak{m}_p(t)\int|S_b(t,x)|\,\big|u_b\big(t,\varphi_{p,s}(t,x)\big)\big|\,dxdt\,ds\lesssim K^{2/5};
\]
\item[(H7)] $\sup_{x_0}\sum_{p,p'}\int_0^T\mathfrak{m}_p(t)\int|S_b(t,x)|\,|u_b(t,x-x_0)|\,dxdt\lesssim K^{2/5}$.
\end{enumerate}
Moreover $\sup_t\sum \mathfrak{m}_p\lesssim1$, $\|G-I_2\|_{L^\infty}+\|G'-I_2\|_{L^\infty}\lesssim\varepsilon$, and the homogeneous decompositions $G-I_2=\sum_M\dot P_m(G-I_2)$, $G'-I_2=\sum_M\dot P_m(G'-I_2)$ converge uniformly.
\end{proposition}

\begin{proof}
All constants below are of the form $C(L_0)\varepsilon\le1$ times a constant independent of $L_0$, or $1+C(L_0)\varepsilon$. We give the exponents at $\varrho=\rc=0.2434\ldots$. They are collected in Table~\ref{s7:tab:H}.

(H1) By (C2), $\|\pa_xG\|_{L^\infty}\le\sum_{M\lesssim\mathsf{M}}\|\pa_xP_mg^{-1}\|_{L^\infty}\lesssim\varepsilon\mathsf{M}^{1-2\varrho}$, a geometric sum. A further derivative costs $\mathsf{M}$. The exponents are $0.405(1-2\rc)=0.20785$ and $0.38(1-2\rc)=0.19502$.

(H2), (H5) By Lemma~\ref{s7:lem:square} and \eqref{s3:bracketconv}, the left sides are bounded by $K[\mathfrak{a}]_u$ and $K[\mathcal{K}_M*|\pa_x\dot P_mG|]_u\lesssim b_M(g^{-1}-I_2)$, for the test wave $u$ with $\Upsilon=1$. By (C1), $\mathrm{b}_M\lesssim\varepsilon\beta_M$ for $1<M\lesssim\mathsf{M}$ and $\sum_{M\le1}\mathrm{b}_M\lesssim\varepsilon$. For $M\le\mathsf{M}<K^{1/2}$ we have $K^{-\varrho}\le M^{-2\varrho}$. Also $(M/K)^{0.99}\le M^{-2\varrho}$, because $M^{0.99+2\varrho}\le K^{0.405\cdot1.66}\le K^{0.99}$. Hence $\beta_M\le3M^{-2\varrho}\le3M^{-t_c}$, since $2\varrho\ge t_c$. This is (H5). For (H2), $K[\pa_xG']_u\le\sum_M\mathrm{b}_M\lesssim\varepsilon$, since $\sum_{1<M\lesssim\mathsf{M}}M^{-2\varrho}\lesssim1$. The second derivative costs $M/\mathsf{M}'\le1$ on each piece. Finally $\mathsf{M}'K[G-G']_u\lesssim\sum_{\mathsf{M}'\lesssim M\lesssim\mathsf{M}}(\mathsf{M}'/M)\,\mathrm{b}_M\lesssim\varepsilon$.

(H3) By \eqref{s7:orbitavg} the left side is at most $K[\mathfrak{a}]_v$, where $v$ is a test wave with $\Upsilon=(1+\mathsf{B}\tau_0)^{1/2}\lesssim K^{0.20005}$. By (C1) for $v$, the bounds of (H2) hold with $\beta_M$ containing the additional factor $\Upsilon$ in its third term. For $M\lesssim\mathsf{M}$ this term is at most $K^{0.20005}(\mathsf{M}/K)^{0.99}=K^{-0.389}$. So (H3) holds.

(H4) Since $\pa_tG=P_{\le\mathsf{M}}\pa_tg^{-1}$ has frequencies $\lesssim\mathsf{M}$, by Lemma~\ref{s7:lem:orbit} the left side is at most $K[\pa_tG]_v\lesssim K[\pa_tG]_{v_{\mathsf{M}}}$, and (C3) for the test wave $v_{\mathsf{M}}$ gives $\varepsilon \Upsilon_{\mathsf{M}}\mathsf{M}$ with $\Upsilon_{\mathsf{M}}=(1+\mathsf{M}\tau_0)^{1/2}$. The exponent is $0.405+\frac12(0.405-0.1999)=0.50755$. For $G'$ we use (C3) for $v$ itself, which gives $\Upsilon\,\mathsf{M}'$ with exponent $0.20005+0.38=0.58005$.

(H6) We estimate the terms of $S_b$, which are of the types (N0)--(N3) described after \eqref{s5:eqbox}, by Lemma~\ref{s7:lem:pairings}. Let $u_j=P_j\phi/d_k$.

\emph{Separated frequencies}, $|j-k|\ge c_0$, all types. The coefficient is restricted to frequencies $\gtrsim\max(J,K)$, and as in \eqref{s7:tails}, by (Q3) and \eqref{s6:sep}, the sum over $j$ is $\lesssim\varepsilon K^{-\varrho}(1+\mathsf{B}\tau_0)=\varepsilon K^{0.4001-\varrho}$.

\emph{Zero order}, $|j-k|<c_0$. By (Q2) and \eqref{s7:C0}, $\|C_0\|_{L^2}\|u_j\|_{L^4}\|u\|_{L^4}\lesssim\varepsilon K^{\varrho}$.

\emph{First order}, $|j-k|<c_0$. The derivative costs $K$. For the coefficient $\mathfrak{g}A=\sum_m\mathfrak{g}P_mA$ we use (Q1) and (C5), for the test wave $u_j$ with $\Upsilon=1$ and for $v$ with $\Upsilon\lesssim K^{0.20005}$. The result is $\sum_m(K[P_mA]_{u_j}\cdot K[P_mA]_v)^{1/2}\lesssim\varepsilon \Upsilon^{1/2}K^{\zeta}$, with exponent $\zeta(\rc)+0.100025=0.2127+0.1000=0.3127$. For the coefficients $\mathfrak{g}W$ and $\mathfrak{g}\,\pa_xh$ we use (C4) and (C1): $\varepsilon \Upsilon^{1/2}\lesssim\varepsilon K^{0.100025}$.

\emph{Metric tail}, $|j-k|<c_0$. The two derivatives cost $K^2$, and $g^{-1}-G=\sum_{M\gtrsim\mathsf{M}}\dot P_mg^{-1}$. For $M\le K$ we use (Q1) and (C1) for $u_j$ and for $v$. Each piece contributes $K^2(KM)^{-1}(b_M^{u_j}b_M^{v})^{1/2}\lesssim\varepsilon(K/M)\beta_M$, where $\beta_M$ is the profile with $\Upsilon=K^{0.20005}$. The sum over $\mathsf{M}\lesssim M\le K$ is dominated by its three end terms,
\[
  \frac K{\mathsf{M}}\mathsf{M}^{-2\varrho}=K^{1-0.405(1+2\varrho)},\qquad\frac K{\mathsf{M}}K^{-\varrho}=K^{1-0.405-\varrho},\qquad \Upsilon\Big(\frac K{\mathsf{M}}\Big)^{0.01}=K^{0.20005+0.00595},
\]
with exponents $0.3979$, $0.3516$ and $0.2060$ at $\varrho=\rc$. For $M>K$ we use (Q2) and $\|P_{>k}g^{-1}\|_{L^2}\lesssim\varepsilon K^{-2-\varrho}$ from \eqref{s7:g}, which give $K^2\cdot\varepsilon K^{-2-\varrho}\cdot K^{\varrho}=\varepsilon$.

\emph{Box commutator.} In $\pa_x\big([R_bQ_k,G]\pa_xu_j\big)$ only $|j-k|\le2$ occurs. The commutator is
\[
  [R_bQ_k,G]\,\mathrm{w}(x)=\int\mathrm{k}_b(x-x')\big(G(x')-G(x)\big)\mathrm{w}(x')\,dx',
\]
\[
  |G(x')-G(x)|\le|x-x'|\int_0^1|\pa_xG|\big(x+\vartheta(x'-x)\big)\,d\vartheta ,
\]
where the kernel $\mathrm{k}_b$ of $R_bQ_k$ satisfies $|\mathrm{k}_b(x)||x|\lesssim\mathsf{B}^{-1}\mathcal{K}_{\mathsf{B}}(x)$ (with a kernel of faster decay in the definition). The two derivatives cost $K^2$, since the commutator has frequencies $\lesssim K$. For each $\vartheta$ and each translation we apply (Q1) with $a$ a translate of $|\pa_xG|$. By (C1) for $u_j$ and for $v$, $(K[\pa_xG]_{u_j}K[\pa_xG]_v)^{1/2}\lesssim\varepsilon$. The result is
\[
  K^2\cdot\mathsf{B}^{-1}\cdot K^{-1}\varepsilon=\varepsilon\,K/\mathsf{B}=\varepsilon K^{2/5}.
\]

(H7) The same proof with the fixed-shift versions of (Q1)--(Q3), that is with $\Upsilon=1$ and without the factor $1+\mathsf{B}\tau_0$.

It remains to check the last statements. The masses were discussed above, and $\|G-I_2\|_{L^\infty}\lesssim\varepsilon$ by \eqref{s7:g}. The homogeneous decomposition of $g^{-1}-I_2$ converges uniformly at low frequencies because $\|\dot P_m(g^{-1}-I_2)\|_{L^\infty}\lesssim\varepsilon M^{\delta}$ for $M\le1$, by the bound of $h$ in $\dot H^{1-\delta}\cap L^\infty$ and the telescoping argument of Lemma~\ref{s7:lem:comp}.
\end{proof}

\begin{table}[ht]
\centering
\small\begin{tabular}{@{}p{3.9cm}p{3.1cm}p{3.5cm}p{3.3cm}@{}}
\toprule
hypothesis or term & tool & power of $K$ & at $\varrho=\rc$\\
\midrule
(H1), $G$ and $G'$ & (C2) & $0.405(1-2\varrho)$, $\ 0.38(1-2\varrho)$ & $0.2079<0.208$, $\ 0.1950<0.196$\\
(H3), constant $\Upsilon$ & Lemma~\ref{s7:lem:orbit} & $\frac12(0.6-0.1999)$ & $0.20005\le\varrho$\\
(H4), $G$ and $G'$ & (C3), $v_{\mathsf{M}}$ and $v$ & $0.50755$, $\ 0.58005$ & $<0.508$, $\ <0.581$\\
(H5) & (C1) & $\beta_M\le3M^{-2\varrho}$ for $M\le\mathsf{M}$ & $2\varrho\ge t_c$\\
\midrule
(H6): separated frequencies & (Q3), \eqref{s6:sep} & $0.4001-\varrho$ & $0.157$\\
(H6): zero order, comparable & (Q2) & $\varrho$ & $0.243$\\
(H6): first order, $A$ & (Q1), (C5) & $\zeta(\varrho)+0.1000$ & $0.3127$\\
(H6): first order, $W$, $\pa_xh$ & (Q1), (C4), (C1) & $0.1000$ & $0.100$\\
(H6): metric tail, $\mathsf{M}\lesssim M\le K$ & (Q1), (C1) & $1-0.405(1+2\varrho)$ & $0.3979$\\
 & & $0.595-\varrho$, $\ 0.2060$ & $0.3516$, $\ 0.206$\\
(H6): metric tail, $M>K$ & (Q2) & $0$ & $0$\\
(H6): box commutator & (Q1), (C1), moment of the kernel & $1-\frac35$ & $0.4$ exactly\\
\bottomrule
\end{tabular}
\caption{Exponents in the verification of (H1)--(H7); the budget for (H6), (H7) is $K^{2/5}$.}\label{s7:tab:H}
\end{table}

\begin{remark}\label{s7:rem:mono}
\emph{(i) One set of parameters.} The numbers \eqref{s7:param} are used for all $\varrho\in[\rc,\frac13]$. Every inequality of the proof that depends on $\varrho$ improves as $\varrho$ increases. The exponents $0.405(1-2\varrho)$, $0.38(1-2\varrho)$, $0.4001-\varrho$, $\zeta(\varrho)+0.1$ (since $\zeta'(\varrho)=-(1+4\varrho)/3<0$), $1-0.405(1+2\varrho)$ and $0.595-\varrho$ decrease. The conditions $\Upsilon\le K^{\varrho}$ and $2\varrho\ge t_c$ become weaker, and $K^{\varrho}\le K^{1/3}<K^{2/5}$. The exponents $0.50755$, $0.58005$, $0.206$ and $\frac25$ do not depend on $\varrho$.

\emph{(ii) The term at the budget.} The box commutator costs exactly $K/\mathsf{B}=K^{2/5}$, with no margin and no logarithm. It is a single term, and the sum $\sum_M\beta_M$ behind $K[\pa_xG]\lesssim\varepsilon$ converges. This is one of the three quantities balanced in Section~\ref{s8}, $K/\mathsf{B}=\mathsf{B}/\mathsf{L}=\mathsf{L}^2$. The next largest term is the metric tail at the cutoff $\mathsf{M}$, with exponent $0.3979$ at $\varrho=\rc$. It explains the choice $\mathsf{M}=K^{0.405}$. A smaller cutoff would improve (H1) and (H4) but would push this term above $K^{2/5}$, since $1-\mu(1+2\rc)\le\frac25$ requires $\mu\ge0.4036$.

\emph{(iii) Logarithms.} The only logarithm in this section is $\sum_{1<M\le K}K^{-\varrho}\lesssim K^{-\varrho}\log K$ in the sum of the profile, which is harmless. In (C3) and (C4) there is none, because $W$ is estimated as a whole.
\end{remark}
\section{The pair estimate}\label{s8}

This section does not use the equations of the flow. It concerns functions that solve a Schr\"odinger equation with a rough metric and a source,
\begin{equation}\label{s8:eq}
  (\I\pa_t+\Delta_G)f={\mathcal{S}},\qquad \Delta_Gf:=\pa_a(G^{ab}\pa_bf)=-D\cdot GDf ,
\end{equation}
and it bounds the time that two such waves of comparable frequencies $\simeq K$ spend close to one another. The metric and the sources enter only through seven hypotheses (H1)--(H7). They are stated in Section~\ref{s8:ss:setting}, and Proposition~\ref{s7:prop:H} verifies them for the pieces of ${\lambda}$ and of a normal variation. The result is Theorem~\ref{s8:thm:pair}. Its last conclusion \eqref{s8:E3} is the bound of the fourth norm that closes the bootstrap in Section~\ref{s9}.

\emph{Local notation.} Besides the frequency scales of Table~\ref{s8:tab:param}, the following symbols are used in this section only: the box centres $p$ and $\hat p=p/|p|$, $D_p=D-p$; the pairs $(f_p,\tilde f_p)$ and ${\Psi}_p=f_p\otimes \tilde f_p$; the masses ${\mathfrak{m}}_p$; the sources ${\mathcal{S}}_p$; the metrics $G$, $G'$ and their majorant ${\mathfrak{a}}$; the transport field ${\mathbf{v}}$, its flow ${\varphi}_s$ and the generators ${\mathcal{T}}_p$, ${\mathcal{T}}$; the spectral scale ${\Lambda}$ of ${\mathcal{T}}$; multipliers $a$ and weights ${\varpi}$; the centre variable $c$ (with $D_c$), which is not the global constant $c=1/(2\sqrt2)$ (that constant does not occur in this section); the lower bound $c_v$ of the speed along $\hat p$; the group times $s$, ${\tau}$; a small number ${\epsilon}$ used in absorptions (not to be confused with the size ${\varepsilon}$ of the data, which does not occur in this section).

Inner products are $\langle F,F'\rangle =\int F\overline{F'}$ over ${\mathbb{R}}^2$ or ${\mathbb{R}}^2\times {\mathbb{R}}^2$, and $\|\cdot \|$ without index is the corresponding $L^2$ norm at fixed time. As in Section~\ref{s3}, ${\omega}(z)=(1+|z|^2)^{-2}$ in any dimension and ${\mathcal{K}}_M(x)=M^2(1+M|x|)^{-5}$. We also fix the normalized one-dimensional weight and its primitive
\begin{equation}\label{s8:Omega}
  {\omega}_1(z):=\tfrac2{\pi}(1+z^2)^{-2},\qquad {\Omega}(z):=\int _{-{\infty}}^z{\omega}_1(z')\,dz',\qquad 0\le {\Omega}\le 1 ,
\end{equation}
and smooth cutoffs ${\chi}$ (even, equal to one on $[-1,1]$, supported in $[-2,2]$) and ${\kappa}={\kappa}_0^2$ (${\kappa}_0$ radial on ${\mathbb{R}}^2$, equal to one on $\{|r|\le 1/2\}$, supported in $\{|r|\le 1\}$).

\subsection{Setting, parameters and hypotheses}\label{s8:ss:setting}
Throughout the section $K$ is a large dyadic number and $0<T\le 1$. The numbers that organize the proof are collected in Table~\ref{s8:tab:param}; recall $t_c=2\rc=(\sqrt{89}-7)/5=0.4867\ldots$.

\begin{table}[ht]
\caption{Parameters of Section~\ref{s8}.}\label{s8:tab:param}
\begin{center}
\renewcommand{\arraystretch}{1.15}
\begin{tabular}{lll}
\toprule
symbol & value & role\\
\midrule
${\mathsf{B}}$ & $K^{3/5}$ & width of the frequency boxes\\
${\mathsf{L}}$ & $K^{1/5}$ & lowest relative longitudinal frequency\\
${\mathsf{M}}$ & $K^{0.405}$ & frequency cutoff of the metric $G$ (operator)\\
${\mathsf{M}}'$ & $K^{0.38}$ & frequency cutoff of the metric $G'$ (transport)\\
${\tau}_0$ & $K^{-0.1999}=K^{0.0001}/{\mathsf{L}}$ & longest time of the transport group\\
${\mathsf{I}}_0$ & $K^{t_c-1/5}=K^{0.2867\ldots}$ & end of the low block of relative frequencies\\
${\mathsf{N}}_1$ & ${\mathsf{I}}_0^2/{\mathsf{L}}=K^{0.3735\ldots}$ & end of the damped range\\
${\mathsf{S}}(N)$ & see \eqref{s8:S} & distance of $N$ from ${\mathsf{I}}_0$ and ${\mathsf{N}}_1$\\
\midrule
\multicolumn{3}{l}{damped range $C_0{\mathsf{I}}_0\le N\le {\mathsf{N}}_1$:}\\
\multicolumn{3}{l}{\qquad ${\mathsf{I}}=N$,\quad ${\mathsf{R}}={\mathsf{L}}^2/N$,\quad ${\ell}={\mathsf{I}}_0^{-1}{\mathsf{S}}^{1/4}$,\quad ${\eta}=(N/{\mathsf{N}}_1){\mathsf{S}}^{-1/2}$}\\
\multicolumn{3}{l}{undamped range ${\mathsf{N}}_1<N\le K^{1-t_c}$:}\\
\multicolumn{3}{l}{\qquad ${\mathsf{I}}={\mathsf{N}}_1{\mathsf{S}}^{-1/10}$,\quad ${\ell}={\mathsf{I}}_0^{-1}{\mathsf{S}}^{7/5}$,\quad no damping}\\
\bottomrule
\end{tabular}
\end{center}
\end{table}

The function ${\mathsf{S}}$ is
\begin{equation}\label{s8:S}
  {\mathsf{S}}(N):=\min\Big(\frac N{{\mathsf{I}}_0},\frac{{\mathsf{N}}_1}N\Big)\quad\text{for }N\le {\mathsf{N}}_1,\qquad{\mathsf{S}}(N):=\frac N{{\mathsf{N}}_1}\quad\text{for }N>{\mathsf{N}}_1 .
\end{equation}
In the table, ${\mathsf{I}}$ is the frequency of the slab in which the pair is measured along the direction of motion, ${\ell}$ the radius of the angular multiplier, ${\mathsf{R}}$ and ${\eta}$ the transverse radius and the level of the local mass used for the damping. The number $C_0$ is a large constant fixed in Section~\ref{s8:ss:damping}. The number $t_c$ is the positive root of $(t-\tfrac15)(3+t)=1$, which is the same as ${\mathsf{I}}_0^{3+t_c}=K$. This gives the identities
\begin{equation}\label{s8:ident}
  {\mathsf{I}}_0{\mathsf{L}}=K^{t_c}=\frac{K\,{\mathsf{I}}_0^{-t_c}}{{\mathsf{N}}_1}=\sqrt{{\mathsf{N}}_1{\mathsf{L}}^3},\qquad {\mathsf{L}}^2{\mathsf{N}}_1=K^{t_c}{\mathsf{I}}_0,\qquad \frac K{\mathsf{B}}=\frac {\mathsf{B}}{\mathsf{L}}={\mathsf{L}}^2=\frac{{\mathsf{B}}^2}{{\mathsf{L}}^4} ,
\end{equation}
which will be used without further mention. On the damped range $1\le {\mathsf{S}}\le ({\mathsf{N}}_1/{\mathsf{I}}_0)^{1/2}\le K^{0.044}$, and on the undamped range $1<{\mathsf{S}}\le K^{1-t_c}/{\mathsf{N}}_1\le K^{0.14}$.

\subsubsection*{The list of pairs} We consider a finite list of pairs $(f_p,\tilde f_p)$ of smooth functions on $[0,T]\times {\mathbb{R}}^2$, each with a \emph{centre} $p\in {\mathbb{R}}^2$, $cK\le |p|\le CK$. Several pairs may have the same centre. To keep the notation light we index the pairs by their centres, and $\sum_p$ is the sum over the list. Both functions of a pair have Fourier support in the box $\{|{\xi}-p|\le C{\mathsf{B}}\}$, and both functions and their time derivatives are continuous from $[0,T]$ to $H^m$ for every $m$.

The \emph{companions} of a pair $(f_p,\tilde f_p)$ are $(f_p,f_p)$, $(\tilde f_p,\tilde f_p)$ and $(\tilde f_p,f_p)$, with the same centre $p$. Taking one companion of the same kind for every pair of the list, and counting repetitions, we obtain three \emph{companion lists}. Each of them satisfies \eqref{s8:mass} and (H1)--(H7) below with the constants doubled, since its masses are at most $2{\mathfrak{m}}_p$ and its functions are those of the list. Whenever an argument needs the companions of a pair, it uses these lists. The list itself need not contain them. We write
\[
  {\mathfrak{m}}_p(t):=\|f_p(t)\|_{L^2}^2+\|\tilde f_p(t)\|_{L^2}^2,\qquad D_p:=D-p,\qquad \hat p:=p/|p|,\qquad Z_p:=|f|+{\mathsf{B}}^{-1}|D_pf| ,
\]
where in the last definition, and whenever no confusion can arise, $f$ stands for either of $f_p$, $\tilde f_p$. A hypothesis written with $Z_p$ is assumed for both choices. Because of the support of the spectrum, $Z_p$ is of the size of $f$. We keep it as a pointwise quantity because it is transported by the group of Section~\ref{s8:ss:group}. We assume
\begin{equation}\label{s8:mass}
  \sup_{0\le t\le T}\sum_p{\mathfrak{m}}_p(t)\lesssim 1 .
\end{equation}

\subsubsection*{The two metrics} $G$ and $G'$ are smooth, real, symmetric matrix functions on $[0,T]\times {\mathbb{R}}^2$. All their spatial derivatives and those of $\pa_tG$, $\pa_tG'$ are bounded uniformly in time. Moreover
\[
  \|G-I_2\|_{L^{\infty}}+\|G'-I_2\|_{L^{\infty}}\le c_0
\]
for a small absolute constant $c_0$. Their homogeneous Littlewood--Paley series, with $M=2^m$ as in Section~\ref{s3}, $G-I_2=\sum_{M\lesssim {\mathsf{M}}}\dot P_m(G-I_2)$ and $G'-I_2=\sum_{M\lesssim {\mathsf{M}}'}\dot P_m(G'-I_2)$, converge uniformly. $G$ is the metric of the operator: for $f=f_p$ or $\tilde f_p$ the source ${\mathcal{S}}_f$ (also written ${\mathcal{S}}_p$, $\tilde{{\mathcal{S}}}_p$) is \emph{defined} by \eqref{s8:eq}. $G'$, which has fewer frequencies, is used only to define the transport field
\[
  {\mathbf{v}}={\mathbf{v}}_p(t,x):=G'(t,x)\,p/K ,
\]
and ${\varphi}_s={\varphi}_{p,s}(t,\cdot )$ denotes the flow of ${\mathbf{v}}_p(t,\cdot )$ at frozen $t$: $\pa_s{\varphi}_s={\mathbf{v}}(t,{\varphi}_s)$, ${\varphi}_0=\mathrm{id}$. Since $|p|\simeq K$, the speed $|{\mathbf{v}}|$ is comparable to one, and ${\mathbf{v}}\cdot \hat p\ge c_v$ for a constant $c_v>0$. All coefficients are tested through the function
\begin{equation}\label{s8:a}
  {\mathfrak{a}}:=\sum_{(G^\sharp,M^\sharp)}\Big(|\pa G^\sharp|+\frac{|\pa^2G^\sharp|}{M^\sharp}+\sum_{M}{\mathcal{K}}_M*|\pa\dot P_mG^\sharp|\Big)+{\mathsf{M}}'|G-G'| ,
\end{equation}
where $(G^\sharp,M^\sharp)$ runs over $(G,{\mathsf{M}})$ and $(G',{\mathsf{M}}')$ and $\pa$ are derivatives in $x$. By Lemma~\ref{s3:lem:endpoint}, applied to each $\dot P_mG^\sharp$ and summed,
\begin{equation}\label{s8:twopoint}
  |G^\sharp(t,x)-G^\sharp(t,y)|\lesssim |x-y|\big({\mathfrak{a}}(t,x)+{\mathfrak{a}}(t,y)\big),\qquad G^\sharp\in \{G,G'\} .
\end{equation}

\subsubsection*{Hypotheses}\label{s8:hyp}
The hypotheses hold with one constant $C_{\mathrm H}\ge 1$ in place of the implied constants. In (H1) the right sides are $C_{\mathrm H}K^{0.208}$ and $C_{\mathrm H}K^{0.196}$. This constant is independent of $K$, of $T$, of the length of the list and of any higher norm of the functions and of the metrics. In (H3), (H4), (H6) the number ${\tau}$ is arbitrary in $(0,{\tau}_0]$.
\begin{itemize}
\item[(H1)] $\|\pa G\|_{L^{\infty}}+{\mathsf{M}}^{-1}\|\pa^2G\|_{L^{\infty}}\le K^{0.208}$ and $\|\pa G'\|_{L^{\infty}}+{\mathsf{M}}'^{-1}\|\pa^2G'\|_{L^{\infty}}\le K^{0.196}$.
\item[(H2)] (coefficients at a fixed shift)
\[
  \sup_{z\in {\mathbb{R}}^2}\sum_p\int _0^T\!\!\int K\,{\mathfrak{a}}(t,x+z)\,Z_p(t,x)^2\,dxdt\lesssim 1 .
\]
\item[(H3)] (coefficients averaged along the flow)
\[
  \sup_{z\in {\mathbb{R}}^2}\sum_p\int _0^T\!\!\int K\,\frac1{\tau}\int _{-8{\tau}}^{8{\tau}}{\mathfrak{a}}\big(t,{\varphi}_{p,s}(t,x)+z\big)\,ds\;Z_p(t,x)^2\,dxdt\lesssim 1 .
\]
\item[(H4)] (time derivatives of the metrics)
\[
  \sum_p\int _0^T\!\!\int K\,\frac1{\tau}\int _{-8{\tau}}^{8{\tau}}|\pa_tG|\big(t,{\varphi}_{p,s}(t,x)\big)\,ds\;Z_p(t,x)^2\,dxdt\lesssim K^{0.508} ,
\]
and the same with $G'$ in place of $G$ and $K^{0.581}$ on the right.
\item[(H5)] (decay in the frequency of the metric) for every dyadic $M\lesssim {\mathsf{M}}$
\[
  \sup_{z\in {\mathbb{R}}^2}\sum_p\int _0^T\!\!\int K\,\big({\mathcal{K}}_M*|\pa\dot P_mG|\big)(t,x+z)\,Z_p(t,x)^2\,dxdt\le {\beta}_M ,
\]
with $\sum_{M\le 1}{\beta}_M\lesssim 1$ and ${\beta}_M\lesssim M^{-t_c}$ for $1<M\lesssim {\mathsf{M}}$.
\item[(H6)] (sources along the flow) for $f=f_p$ and for $f=\tilde f_p$
\[
  \frac1{\tau}\int _{-4{\tau}}^{4{\tau}}\sum_p\int _0^T{\mathfrak{m}}_p(t)\int |{\mathcal{S}}_f(t,x)|\,\big|f\big(t,{\varphi}_{p,s}(t,x)\big)\big|\,dxdt\,ds\lesssim K^{2/5} .
\]
\item[(H7)] (sources at a fixed shift) for $f=f_p$ and for $f=\tilde f_p$
\[
  \sup_{z\in {\mathbb{R}}^2}\sum_p\int _0^T{\mathfrak{m}}_p(t)\int |{\mathcal{S}}_f(t,x)|\,|f(t,x+z)|\,dxdt\lesssim K^{2/5} .
\]
\end{itemize}
In words, (H2), (H3), (H5) say that the gradient of the metric, integrated against the density of the waves and multiplied by $K$, is bounded uniformly under translations and under transport along the rays. This is a statement about brackets in the sense of Definition~\ref{s3:def:bracket}, since $\sum_pZ_p^2$ is essentially a mollification of the density of the wave that was cut into boxes. (H5) adds that the part of the metric at frequency $M$ contributes at most $M^{-t_c}$. (H1) and (H4) are much weaker bounds, used for error terms with room. (H6) and (H7) say that the work done by the sources is at most $K^{2/5}$. The number $K^{2/5}=K/{\mathsf{B}}$ is the cost of cutting a wave of frequency $K$ into boxes of width ${\mathsf{B}}$ in a metric whose bracket is bounded, and it cannot be improved. No hypothesis involves a norm of the metric that is not an integral against the waves, except (H1).

\subsection{The theorem}\label{s8:ss:thm}
For a pair of the list we write
\[
  {\Psi}_p(t,x,y):=f_p(t,x)\,\tilde f_p(t,y),\qquad r=x-y,\quad c=\tfrac12(x+y),
\]
and $D_r=\tfrac12(D_x-D_y)$, $D_c=D_x+D_y$ for the derivatives in $r$ and in $c$.
Relative frequencies are localized by multipliers in $D_r$. We fix an inhomogeneous partition of unity $1={\vartheta}_0({\zeta}/N_0)+\sum_{N>N_0}\sum_e{\vartheta}_e({\zeta}/N)$ of ${\mathbb{R}}^2_{\zeta}$, where $N$ runs over dyadic numbers, $e$ over a fixed finite set of unit vectors, ${\vartheta}_0$ is supported in the ball of radius $2$ and each ${\vartheta}_e$ is smooth and supported in $\{\tfrac12\le |{\zeta}|\le 2,\ {\zeta}\cdot e\ge \tfrac14\}$. We write $P^r_N={\vartheta}_e(D_r/N)$ for any one of the angular pieces, with kernel $k_N({\zeta})=N^2k_1(N{\zeta})$ acting by
\begin{equation}\label{s8:PN}
  P^r_N{\Psi}(x,y)=\int k_N({\zeta})\,{\Psi}\big(x-\tfrac {\zeta}2,\,y+\tfrac {\zeta}2\big)\,d{\zeta} ,
\end{equation}
and $P^r_{\le N}$, $P^r_{>N}$ for the corresponding sums. The centre $c$ is not moved by these operators.

\begin{theorem}[Pair estimate]\label{s8:thm:pair}
Assume \eqref{s8:mass} and \emph{(H1)--(H7)}. There are constants $C_0$, $C$ and $K_0$, depending only on $c_0$, on $C_{\mathrm H}$ and on the fixed cutoff functions, such that for $K\ge K_0$ the following holds.
\begin{enumerate}
\item[(E1)] Two waves of a pair are rarely within distance ${\mathsf{I}}_0^{-1}$ of one another:
\begin{equation}\label{s8:E1}
  \sum_p\int _0^T\!\!\iint {\omega}(C_0{\mathsf{I}}_0r)\,|{\Psi}_p|^2\,dxdydt\le C\,\frac{{\mathsf{L}}}{{\mathsf{I}}_0} .
\end{equation}
\item[(E2)] For every dyadic $N$ with $C_0{\mathsf{I}}_0\le N\le K^{1-t_c}$ and every angular piece $P^r_N$, uniformly in its direction,
\begin{equation}\label{s8:E2}
  N^2\sum_p\int _0^T\!\!\iint {\omega}(Nr)^2\,|P^r_N{\Psi}_p|^2\,dxdydt\le C\,K^{t_c}\,{\mathsf{S}}(N)^{-1/20} .
\end{equation}
\item[(E3)] Suppose in addition that $f=\sum_{p\in {\mathsf{B}}\mathbb{Z}^2}f_p$ is a finite sum of functions with Fourier supports in $\{|{\xi}-p|\le C{\mathsf{B}}\}$, and that the list consists, for every ordered pair $(p,p')$ with $|p-p'|\le C'{\mathsf{B}}$, of $(f_p,f_{p'})$ with centre $p$ and of its three companions $(f_p,f_p)$, $(f_{p'},f_{p'})$, $(f_{p'},f_p)$ with the same centre $p$. Here $C'$ is a constant, large compared with the constant $C$ of the supports. Then the pair ${\Psi}(t,x,y)=f(t,x)f(t,y)$ satisfies
\begin{equation}\label{s8:E3}
  \big\|\Tr P^r_{\le K^{1-t_c}}{\Psi}\big\|_{L^2_{t,x}}\le C\,K^{t_c/2} .
\end{equation}
\end{enumerate}
\end{theorem}

\subsubsection*{What the estimates mean} By \eqref{s8:mass}, $\sum_p\|{\Psi}_p(t)\|^2\lesssim 1$ at every time, so the left side of \eqref{s8:E1} is trivially bounded by a constant.

The estimate \eqref{s8:E1} improves this by the factor ${\mathsf{L}}/{\mathsf{I}}_0=K^{2/5-t_c}$: it measures the part of the time, weighted by the mass, during which the two waves of a pair are within distance ${\mathsf{I}}_0^{-1}$ of one another.

In \eqref{s8:E2} the pair is in addition localized to a relative frequency of size $N$ in a direction $e$. For solutions of the free equation such a pair separates with relative velocity $\simeq N$, so it stays within distance $N^{-1}$ for a time $N^{-2}$, and the left side of \eqref{s8:E2} is bounded by a constant. This is the classical bilinear estimate. In the rough metric the bound is $K^{t_c}$, with a small gain ${\mathsf{S}}(N)^{-1/20}$ when $N$ is away from the two scales ${\mathsf{I}}_0$ and ${\mathsf{N}}_1$. The gain serves only to sum over $N$ without a logarithm.

The third estimate follows from the first two, because by Lemma~\ref{s3:lem:trace} the diagonal value of a pair with relative frequency $\lesssim N$ is controlled by its mass at distance $N^{-1}$ from the diagonal. For ${\Psi}=f\otimes f$ it reads $\|P(f^2)\|_{L^2_{t,x}}\lesssim K^{t_c/2}$ for the part $P(f^2)$ of $f^2$ in which the two factors have frequencies at distance at most $K^{1-t_c}$. The remaining part is the subject of Proposition~\ref{s9:prop:high}.

\subsubsection*{Overview of the proof} There are three steps.

\emph{Step 1 (Section~\ref{s8:ss:group}).} On functions with frequencies in a box of width ${\mathsf{B}}$ around $p$ the operator $-\Delta_G=D\cdot GD$ is, to leading order, $2K$ times a first-order operator ${\mathcal{T}}_p$, whose group $e^{\I s{\mathcal{T}}_p}$ is the transport along the rays of the metric $G'$ with velocity ${\mathbf{v}}=G'p/K$. For a pair, the first-order parts of the two variables add up to $2K({\mathcal{T}}_p^x+{\mathcal{T}}_p^y)$, which commutes with the \emph{relative generator} ${\mathcal{T}}={\mathcal{T}}_p^x-{\mathcal{T}}_p^y$. The spectral parameter of ${\mathcal{T}}$ is the relative frequency of the pair along the direction of motion.

We decompose ${\Psi}_p$ into a low block $\{|{\mathcal{T}}|\lesssim {\mathsf{L}}\}$ and dyadic pieces $\{|{\mathcal{T}}|\simeq{\Lambda}\}$, ${\Lambda}>{\mathsf{L}}$, of fixed sign. Each spectral projection is an average of $e^{\I s{\mathcal{T}}}$ over $|s|\lesssim {\Lambda}^{-1}$, that is, a short transport of the two variables in opposite directions. Hypotheses (H3), (H4), (H6) are exactly the bounds that survive such a transport.

\emph{Step 2 (Section~\ref{s8:ss:long}): the estimate along the direction of motion.} A piece with $|{\mathcal{T}}|\simeq{\Lambda}$ has relative velocity $\simeq{\Lambda}$ along $\hat p$, produced by the second-order part $D_p\cdot GD_p$ of the operator, so it should cross a slab $\{|r\cdot \hat p|\le {\mathsf{I}}^{-1}\}$ in time $({\mathsf{I}}{\Lambda})^{-1}$. We prove this up to the factor ${\mathsf{L}}^2$, by a positive commutator argument with a multiplier that is a function of $r\cdot \hat p$ of variable width. The error terms have the following costs:
\begin{equation}\label{s8:balance}
  \underbrace{\frac K{\mathsf{B}}}_{\text{sources}}\ ,\qquad\underbrace{\frac {\mathsf{B}}{\Lambda}\le \frac {\mathsf{B}}{\mathsf{L}}}_{\text{second-order part}}\ ,\qquad\underbrace{{\mathsf{L}}^2}_{\text{width of the multiplier}}\ ,\qquad\underbrace{\frac{{\mathsf{B}}^2}{{\mathsf{L}}^4}}_{\text{variation of the width}}\ .
\end{equation}
They are balanced by the choice ${\mathsf{B}}=K^{3/5}$, ${\mathsf{L}}=K^{1/5}$, see \eqref{s8:ident}. The low block needs no dynamics: a function whose relative longitudinal frequency is at most ${\mathsf{L}}$ puts at most the fraction ${\mathsf{L}}/{\mathsf{I}}$ of its mass in a slab of width ${\mathsf{I}}^{-1}$. Summing over ${\Lambda}$ gives the bound ${\mathsf{L}}/{\mathsf{I}}$ for the whole pair (Proposition~\ref{s8:prop:long}), and \eqref{s8:E1} is the case ${\mathsf{I}}=C_0{\mathsf{I}}_0$.

\emph{Step 3 (Section~\ref{s8:ss:ang}): the angular estimate.} For \eqref{s8:E2} we use the full operator and a multiplier in the direction $e$ of the relative frequency, localized to $|r|\le {\ell}$ and to the slab of Step 2. The principal term is positive and gives the left side of \eqref{s8:E2}.

The main error is the \emph{force}: the commutator of $P^r_N$ with the metric contains the second difference of $G$ at the two points $x$, $y$, multiplied by $K^2$. Its part at metric frequency $M$ is estimated through the two-point bound of Lemma~\ref{s3:lem:endpoint} and (H5) by $(K/N)\min(1,M{\ell})M^{-t_c}$, in total $(K/N){\ell}^{t_c}$. The localization to $|r|\le {\ell}$ costs $(N/{\ell})({\mathsf{L}}/{\mathsf{I}})$ by Step 2, and the localization to the slab costs $\sqrt{{\mathsf{I}}{\mathsf{L}}^3}$ (the \emph{variation estimate}, Section~\ref{s8:ss:var}).

For $N>{\mathsf{N}}_1$ these three costs are at most $K^{t_c}$ with the choices of Table~\ref{s8:tab:param}. For $N\le {\mathsf{N}}_1$ the force is too large by the factor ${\mathsf{N}}_1/N$. We gain this factor by inserting in the multiplier a \emph{damping} factor ${\Theta}\le 1$, which is small where the local mass of the wave exceeds ${\eta}$. The set where ${\Theta}$ is small is paid by Step 2, at the cost ${\mathsf{L}}^2/{\eta}$ (Section~\ref{s8:ss:damping}).

At $N={\mathsf{I}}_0$ all the costs are equal to ${\mathsf{I}}_0{\mathsf{L}}$, which is also the contribution ${\mathsf{I}}_0^2\cdot {\mathsf{L}}/{\mathsf{I}}_0$ of the low block \eqref{s8:E1} to the trace. The equation $K{\mathsf{I}}_0^{-t_c}/{\mathsf{N}}_1={\mathsf{I}}_0{\mathsf{L}}$ is what defines $t_c$.

Every term whose cost equals its budget (${\mathsf{L}}^2$ in Step 2, $K^{t_c}$ in Step 3) is an upper bound with a pure constant. No such term is absorbed and none carries a logarithm. We point this out at each occurrence. The qualitative justifications (differentiation of the group in time, integrations by parts) are collected in Remark~\ref{s8:rem:qual}.

\subsection{The transport group}\label{s8:ss:group}
Fix a pair with centre $p$ and a time $t$, which are suppressed in the notation of this subsection.

\subsubsection{Splitting of the operator on a box}
Let
\begin{equation}\label{s8:T}
  {\mathcal{T}}_p:=\tfrac12\big({\mathbf{v}}\cdot D_p+D_p\cdot {\mathbf{v}}\big)+\frac{p\cdot Gp}{2K},\qquad {\mathbf{v}}=\frac{G'p}{K} .
\end{equation}
This is a symmetric first-order operator. Its transport part is built from $G'$ and its potential from $G$.
\begin{lemma}\label{s8:lem:split}
We have the exact identity
\begin{equation}\label{s8:split}
  -\Delta_G=D\cdot GD=2K\,{\mathcal{T}}_p+D_p\cdot GD_p+E_p,\qquad E_p:=p\cdot (G-G')D_p+D_p\cdot (G-G')p ,
\end{equation}
and for $f=f_p$ or $\tilde f_p$
\begin{equation}\label{s8:Ep}
  |E_pf|\lesssim K\big(1+{\mathsf{B}}/{\mathsf{M}}'\big)\,{\mathfrak{a}}\,Z_p .
\end{equation}
\end{lemma}
\begin{proof}
Insert $D=p+D_p$: $D\cdot GD=D_p\cdot GD_p+p\cdot GD_p+D_p\cdot Gp+p\cdot Gp$, while $2K{\mathcal{T}}_p=p\cdot G'D_p+D_p\cdot G'p+p\cdot Gp$ by \eqref{s8:T}. The difference is $E_p$. Next, $E_pf=2p\cdot (G-G')D_pf-\I\,\mathrm{div}\big((G-G')p\big)f$, and $|G-G'|\le {\mathfrak{a}}/{\mathsf{M}}'$, $|D_pf|\le {\mathsf{B}}Z_p$, $|\pa(G-G')|\le {\mathfrak{a}}$ by \eqref{s8:a}.
\end{proof}
The term $2K{\mathcal{T}}_p$ is the motion of the box as a whole. The term $D_p\cdot GD_p$, of size ${\mathsf{B}}^2$, is the dispersion inside the box, and it separates the two waves of a pair. The term $E_p$ is the price of using a smoother metric in the transport, and by \eqref{s8:Ep} it behaves like a source. Its size is $K(1+{\mathsf{B}}/{\mathsf{M}}')$ times a bracket, and
\[
  1+\frac{\mathsf{B}}{{\mathsf{M}}'}=1+K^{3/5-0.38}\lesssim K^{0.22} .
\]

\subsubsection{The group as transport along rays}
Since ${\mathbf{v}}\cdot D_p=-\I\,{\mathbf{v}}\cdot \pa-{\mathbf{v}}\cdot p$ and $D_p\cdot {\mathbf{v}}={\mathbf{v}}\cdot D_p-\I\,\mathrm{div}\,{\mathbf{v}}$,
\begin{equation}\label{s8:vD}
  \I{\mathcal{T}}_p={\mathbf{v}}\cdot \pa+\tfrac12\mathrm{div}\,{\mathbf{v}}+\I\Big(\frac{p\cdot Gp}{2K}-{\mathbf{v}}\cdot p\Big),\qquad {\mathbf{v}}\cdot D_p={\mathcal{T}}_p+\tfrac{\I}2\mathrm{div}\,{\mathbf{v}}-\frac{p\cdot Gp}{2K} .
\end{equation}
Hence $g_s:=e^{\I s{\mathcal{T}}_p}g$, the solution of $\pa_sg_s=\I{\mathcal{T}}_pg_s$, $g_0=g$, is obtained by integrating along the flow ${\varphi}_s$ of ${\mathbf{v}}$:
\begin{equation}\label{s8:group}
\begin{aligned}
  \big(e^{\I s{\mathcal{T}}_p}g\big)(x)&=\big(\det\pa{\varphi}_s(x)\big)^{1/2}e^{\I{\theta}_s(x)}\,g\big({\varphi}_s(x)\big),\\
  {\theta}_s(x)&=p\cdot \big(x-{\varphi}_s(x)\big)+\int _0^s\frac{p\cdot Gp}{2K}\big({\varphi}_{\sigma}(x)\big)\,d{\sigma} .
\end{aligned}
\end{equation}
(To check \eqref{s8:group}, write $g=e^{\I p\cdot x}h$, so that $\pa_sh_s=({\mathbf{v}}\cdot \pa+\frac12\mathrm{div}\,{\mathbf{v}}+\I\frac{p\cdot Gp}{2K})h_s$, and recall $\det\pa{\varphi}_s=\exp\int _0^s\mathrm{div}\,{\mathbf{v}}({\varphi}_{\sigma})d{\sigma}$.) Thus $e^{\I s{\mathcal{T}}_p}$ is a unitary group on $L^2({\mathbb{R}}^2)$. It is the pull-back by ${\varphi}_s$, normalized by the Jacobian, times a phase. In particular it conjugates multiplication operators by composition,
\begin{equation}\label{s8:conj}
  e^{\I s{\mathcal{T}}_p}\big(m\,g\big)=\big(m\circ {\varphi}_s\big)\,e^{\I s{\mathcal{T}}_p}g .
\end{equation}
For a pair we use the \emph{relative generator} and its group
\[
  {\mathcal{T}}:={\mathcal{T}}_p^x-{\mathcal{T}}_p^y,\qquad\big(e^{\I s{\mathcal{T}}}{\Psi}\big)(x,y)=\big(e^{\I s{\mathcal{T}}_p}f\big)(x)\,\big(e^{-\I s{\mathcal{T}}_p}\tilde f\big)(y)\quad\text{for }{\Psi}=f\otimes \tilde f ,
\]
which moves $x$ by ${\varphi}_s$ and $y$ by ${\varphi}_{-s}$. We use the abbreviations
\[
  \begin{gathered}f_s:=e^{\I s{\mathcal{T}}_p}f,\qquad(D_pf)_s:=e^{\I s{\mathcal{T}}_p}(D_pf),\qquad{\Psi}_s:=e^{\I s{\mathcal{T}}}{\Psi},\\ D_p^{(s)}:=e^{\I s{\mathcal{T}}_p}D_pe^{-\I s{\mathcal{T}}_p} ,\end{gathered}
\]
so that $D_p^{(s)}f_s=(D_pf)_s$. The transported function $(D_pf)_s$ is still of size ${\mathsf{B}}$, whereas a derivative of $f_s$ may be as large as $K$ because of the phase ${\theta}_s$. This distinction is the reason for the form of the next lemma.

\begin{lemma}[Pointwise facts]\label{s8:lem:point}
Let $|s|,|s'|\le {\tau}\le 8{\tau}_0$ and let $f$ be $f_p$ or $\tilde f_p$. Then, at every point $x$:
\begin{enumerate}
\item[(i)] $\pa{\varphi}_s$, its inverse and $\det\pa{\varphi}_s$ are within $CK^{-0.0039}$ of the identity.
\item[(ii)] $D_p^{(s)}=C_sD_p+b_s$ with a real matrix $C_s=(\pa{\varphi}_s)^{-\top}$ and a complex vector $b_s$ satisfying
\begin{equation}\label{s8:Cb}
  |C_s-I_2|+K^{-1}|b_s|\lesssim \int _{-|s|}^{|s|}{\mathfrak{a}}\big({\varphi}_{\sigma}(x)\big)\,d{\sigma},\qquad|b_s|\lesssim K^{1.0081} .
\end{equation}
\item[(iii)] $|f_s|+{\mathsf{B}}^{-1}|(D_pf)_s|+K^{-1.009}|D_pf_s|\lesssim Z_p\big({\varphi}_s(x)\big)$.
\item[(iv)] $\big|\big(D_p^{(s)}-D_p^{(s')}\big)f_{s'}\big|\lesssim K\,Z_p\big({\varphi}_{s'}(x)\big)\int _{-{\tau}}^{{\tau}}{\mathfrak{a}}\big({\varphi}_{\sigma}(x)\big)\,d{\sigma}$.
\item[(v)] $\displaystyle\hat p\cdot G'({\varphi}_s)\,(D_pf)_s=\frac K{|p|}\Big(e^{\I s{\mathcal{T}}_p}{\mathcal{T}}_pf-\frac{p\cdot G({\varphi}_s)p}{2K}f_s+\frac{\I}2(\mathrm{div}\,{\mathbf{v}})({\varphi}_s)f_s\Big)$.
\end{enumerate}
\end{lemma}
\begin{proof}
(i) $\pa_s\pa{\varphi}_s=\pa{\mathbf{v}}({\varphi}_s)\,\pa{\varphi}_s$ and $|\pa{\mathbf{v}}|\lesssim |\pa G'|$, so Gronwall's inequality and (H1) give $|\pa{\varphi}_s-I_2|\lesssim |s|K^{0.196}\le 8{\tau}_0K^{0.196}=8K^{-0.0039}$.

(ii) Differentiate \eqref{s8:group}: with $J_s=\det\pa{\varphi}_s$,
\[
  D\big(e^{\I s{\mathcal{T}}_p}g\big)=J_s^{1/2}e^{\I{\theta}_s}(\pa{\varphi}_s)^{\top}(Dg)({\varphi}_s)+\big(\nabla {\theta}_s-\tfrac{\I}2\nabla \log J_s\big)e^{\I s{\mathcal{T}}_p}g .
\]
The first term on the right is $(\pa{\varphi}_s)^\top e^{\I s{\mathcal{T}}_p}(Dg)$. We solve for it and use
\[
  \nabla {\theta}_s=p-(\pa{\varphi}_s)^\top p+\nabla \int _0^s\frac{p\cdot Gp}{2K}({\varphi}_{\sigma})\,d{\sigma} .
\]
This gives
\[
  D_p^{(s)}=C_sD_p+b_s,\qquad b_s=-C_s\nabla _x\int _0^s\frac{p\cdot Gp}{2K}\big({\varphi}_{\sigma}(x)\big)d{\sigma}+\tfrac{\I}2C_s\nabla \log J_s .
\]
All integrals in the next three bounds are over ${\sigma}\in [-|s|,|s|]$. By (i), $|C_s-I_2|\lesssim \int |\pa G'|({\varphi}_{\sigma})d{\sigma}$. The gradient of the phase integral is at most $CK\int |\pa G|({\varphi}_{\sigma})d{\sigma}$. Finally $\log J_s=\int _0^s\mathrm{div}\,{\mathbf{v}}({\varphi}_{\sigma})d{\sigma}$, so its gradient is at most $C\int |\pa^2G'|({\varphi}_{\sigma})d{\sigma}$, which is bounded by $C{\mathsf{M}}'\int {\mathfrak{a}}({\varphi}_{\sigma})d{\sigma}$. This is the first bound of \eqref{s8:Cb}, since ${\mathsf{M}}'\le K$. The second follows from (H1): $K{\tau}_0K^{0.208}=K^{1.0081}$.

(iii) The first two terms are bounded by \eqref{s8:group} and (i). For the third we write $D_pf_s=C_s^{-1}((D_pf)_s-b_sf_s)$ and use ${\mathsf{B}}+K^{1.0081}\le K^{1.009}$.

(iv) Write $(D_p^{(s)}-D_p^{(s')})f_{s'}=(C_s-C_{s'})D_pf_{s'}+(b_s-b_{s'})f_{s'}$ and $D_pf_{s'}=C_{s'}^{-1}\big((D_pf)_{s'}-b_{s'}f_{s'}\big)$. In the term with $(D_pf)_{s'}$ we bound $C_s-C_{s'}$ by the first part of \eqref{s8:Cb} and use ${\mathsf{B}}\le K$. In the term with $b_{s'}f_{s'}$ we bound $C_s-C_{s'}$ by a constant and $b_{s'}$ by \eqref{s8:Cb}. In the last term we bound $b_s$ and $b_{s'}$ by \eqref{s8:Cb}. In this way the loss $K^{0.009}$ of (iii) does not occur, and no product of two orbit integrals of ${\mathfrak{a}}$ appears.

(v) Apply $e^{\I s{\mathcal{T}}_p}$ to the second identity of \eqref{s8:vD}, written as $\frac{|p|}K\hat p\cdot G'D_pf={\mathcal{T}}_pf+\frac{\I}2\mathrm{div}\,{\mathbf{v}}\,f-\frac{p\cdot Gp}{2K}f$, and use \eqref{s8:conj}.
\end{proof}
Item (v) is the link between the spectral parameter of ${\mathcal{T}}_p$ and the longitudinal derivative: up to a potential and a harmless divergence, ${\mathcal{T}}_p$ \emph{is} the derivative $\hat p\cdot G'D_p$ along the direction of motion.

\subsubsection{Spectral decomposition}
${\mathcal{T}}$ is the self-adjoint generator of the unitary group $e^{\I s{\mathcal{T}}}$ on $L^2({\mathbb{R}}^2\times {\mathbb{R}}^2)$. For a function ${\phi}({\tau})=\int k_1(s)e^{\I s{\tau}}ds$ with integrable $k_1$ we have
\[
  {\phi}({\mathcal{T}}/{\Lambda})=\int k_{\Lambda}(s)\,e^{\I s{\mathcal{T}}}\,ds,\qquad k_{\Lambda}(s)={\Lambda}k_1({\Lambda}s) ,
\]
and when ${\phi}$ is a Schwartz function, $k_{\Lambda}$ is a Schwartz function at the scale ${\Lambda}^{-1}$. Let ${\phi}_\pm ({\tau}):=({\chi}({\tau})-{\chi}(2{\tau}))\mathbf{1}_{\pm {\tau}>0}$, supported in $\{\frac12\le \pm {\tau}\le 2\}$. With the grid ${\Lambda}=2^i{\mathsf{L}}$, $i=1,\dots,i_{\max}$, where ${\Lambda}_{\max}=2^{i_{\max}}{\mathsf{L}}$ is the first grid point $\ge K^4$,
\[
  1={\chi}({\tau}/{\mathsf{L}})+\sum_{{\Lambda}}\big({\phi}_+({\tau}/{\Lambda})+{\phi}_-({\tau}/{\Lambda})\big)+\big(1-{\chi}({\tau}/{\Lambda}_{\max})\big) .
\]
Accordingly we decompose each pair of the list:
\begin{equation}\label{s8:spec}
  {\Psi}_p={\Psi}_{\le {\mathsf{L}}}+\sum_{{\Lambda}}\big({\Psi}_{\Lambda}^++{\Psi}_{\Lambda}^-\big)+{\Psi}_{\infty},\qquad{\Psi}_{\le {\Lambda}}:={\chi}({\mathcal{T}}/{\Lambda}){\Psi}_p,\quad{\Psi}_{\Lambda}^\pm :={\phi}_\pm ({\mathcal{T}}/{\Lambda}){\Psi}_p .
\end{equation}
The index $p$ and, when the sign is irrelevant, the sign are omitted. Since $|{\mathcal{T}}_pf|\lesssim |D_pf|+K|f|+|\pa G'||f|$, we have $\sum_p\|{\mathcal{T}}{\Psi}_p\|^2\lesssim K^2$ by \eqref{s8:mass}, and therefore
\begin{equation}\label{s8:rem}
  \sum_p\|{\Psi}_\infty\|^2\le {\Lambda}_{\max}^{-2}\sum_p\|{\mathcal{T}}{\Psi}_p\|^2\lesssim K^{-6} .
\end{equation}

The hypotheses control transports over times at most $8{\tau}_0$ only. We therefore truncate the kernels: for a Schwartz function ${\phi}$ let
\[
  k_{\Lambda}^\natural(s):=k_{\Lambda}(s)\,{\chi}\big(2{\Lambda}sK^{-0.0001}\big),\qquad\text{supported in }|s|\le K^{0.0001}/{\Lambda}={\tau}_0{\mathsf{L}}/{\Lambda}\le {\tau}_0 ,
\]
and denote by ${\Psi}^\natural_{\Lambda}$, ${\Psi}^\natural_{\le {\Lambda}}$ the pieces \eqref{s8:spec} defined with $k_{\Lambda}^\natural$ in place of $k_{\Lambda}$. Since $k_{\Lambda}-k_{\Lambda}^\natural$ and ${\Lambda}^{-1}\pa_s(k_{\Lambda}-k_{\Lambda}^\natural)$ have $L^1$ norms $\le C_AK^{-0.0001A}$ for every $A$, and ${\mathcal{T}}\int k(s)e^{\I s{\mathcal{T}}}ds=\I\int k'(s)e^{\I s{\mathcal{T}}}ds$,
\begin{equation}\label{s8:trunc}
  \|{\Psi}_{\Lambda}-{\Psi}_{\Lambda}^\natural\|+{\Lambda}^{-1}\|{\mathcal{T}}({\Psi}_{\Lambda}-{\Psi}_{\Lambda}^\natural)\|\le K^{-100}\|{\Psi}_p\|\qquad(K\ge K_0) ,
\end{equation}
and the same for ${\Psi}_{\le {\Lambda}}$. This is the only role of the factor $K^{0.0001}$ in ${\tau}_0$. It makes $K_0$ very large, but it never appears in an estimate. The truncated kernels are dominated by averages over intervals: for every $A$,
\begin{equation}\label{s8:major}
  |k_{\Lambda}^\natural(s)|\le \sum_{d\ge 0}C_A2^{-Ad}\,\frac{\mathbf{1}_{\{|s|\le {\tau}_d\}}}{{\tau}_d},\qquad{\tau}_d:=\frac{\min(2^d,K^{0.0001})}{\Lambda}\le {\tau}_0 .
\end{equation}
Indeed, for $2^{d-1}<{\Lambda}|s|\le 2^d$ we have $|k_{\Lambda}(s)|\le C_A{\Lambda}2^{-(A+1)d}=C_A2^{-Ad}(2^d/{\Lambda})^{-1}$, and $2^d/{\Lambda}\ge {\tau}_d$.

\subsubsection{Integration rules}
All error terms of Sections~\ref{s8:ss:long}--\ref{s8:ss:damping} will be reduced to the following four rules. They say that the hypotheses (H2)--(H6) may be used with the two factors of the wave transported by two different short times. These bounds do not lose the factor $K^{0.0001}$ and carry no logarithm.

\begin{lemma}[Integration rules]\label{s8:lem:rules}
Let ${\tau}_1,{\tau}_2\in (0,{\tau}_0]$, ${\tau}=\max({\tau}_1,{\tau}_2)$. Let each of $s_1$, $s_2$ be either equal to zero or averaged over $[-{\tau}_i,{\tau}_i]$ with density $(2{\tau}_i)^{-1}$, independently. We write $\mathbb{E}$ for this average. All sums are over the list and all integrals over $[0,T]\times {\mathbb{R}}^2$.
\begin{enumerate}
\item[(R1)] (a coefficient) For ${\varsigma}\in \{0,s_1,s_2\}$, and for arbitrary fixed $z_0,z_1,z_2\in {\mathbb{R}}^2$,
\begin{align*}
  &\mathbb{E}\sum_p\iint K\,{\mathfrak{a}}\big({\varphi}_{\varsigma}(x)\big)\,Z_p\big({\varphi}_{s_1}(x)\big)\,Z_p\big({\varphi}_{s_2}(x)\big)\,dxdt\lesssim 1,\\
  &\mathbb{E}\sum_p\iint K\,{\mathfrak{a}}(x+z_0)\,Z_p\big({\varphi}_{s_1}(x+z_1)\big)\,Z_p\big({\varphi}_{s_2}(x+z_2)\big)\,dxdt\lesssim 1 .
\end{align*}
\item[(R2)] (a coefficient integrated along the orbit) For fixed $|s_1|,|s_2|\le {\tau}$,
\[
  \sum_p\iint K\int _{-{\tau}}^{{\tau}}{\mathfrak{a}}\big({\varphi}_{\sigma}(x)\big)\,d{\sigma}\;Z_p\big({\varphi}_{s_1}(x)\big)\,Z_p\big({\varphi}_{s_2}(x)\big)\,dxdt\lesssim {\tau} .
\]
\item[(R3)] (time derivatives) For fixed $|s_1|,|s_2|\le {\tau}$,
\[
  \sum_p\iint \Big|\int _0^{s_1}K\,|\pa_tG|(x)\,Z_p\big({\varphi}_{\sigma}(x)\big)\,Z_p\big({\varphi}_{s_2-s_1+{\sigma}}(x)\big)\,d{\sigma}\Big|\,dxdt\lesssim {\tau}K^{0.508} ,
\]
and the same with $G'$ and ${\tau}K^{0.581}$.
\item[(R4)] (sources) For $f=f_p$ or $\tilde f_p$ and every fixed $z$,
\begin{align*}
  &\mathbb{E}\sum_p\int _0^T{\mathfrak{m}}_p\int \big(|{\mathcal{S}}_f|+|E_pf|\big)(x)\,\big|f\big({\varphi}_{s_2-s_1}(x)\big)\big|\,dxdt\lesssim K^{2/5},\\
  &\sum_p\int _0^T{\mathfrak{m}}_p\int |{\mathcal{S}}_f|(x)\,|f(x+z)|\,dxdt\lesssim K^{2/5} .
\end{align*}
\end{enumerate}
If the averages in $s_1$, $s_2$ are replaced by integrations against $|k^\natural_{{\Lambda}_1}(s_1)|$, $|k^\natural_{{\Lambda}_2}(s_2)|$, then \emph{(R1)} and \emph{(R4)} hold with the same bounds, and \emph{(R2)}, \emph{(R3)}, integrated against these kernels, hold with ${\tau}$ replaced by $\min({\Lambda}_1,{\Lambda}_2)^{-1}$.
\end{lemma}
\begin{proof}
(R1) By $2ab\le a^2+b^2$ it suffices to consider the square of one factor, say the integrand $Z_p({\varphi}_{s_1}(x))^2\,{\mathfrak{a}}({\varphi}_{\varsigma}(x))$. The change of variables $\tilde x={\varphi}_{s_1}(x)$ has a bounded Jacobian by Lemma~\ref{s8:lem:point}(i), and it turns the integrand into $Z_p(\tilde x)^2\,{\mathfrak{a}}({\varphi}_{{\varsigma}-s_1}(\tilde x))$. The parameter ${\varsigma}-s_1$ is $0$, or $-s_1$, or $s_2-s_1$. If it is zero we apply (H2). Otherwise let $\rho$ be the largest half-width among the random terms that survive in the difference. Convolution with a probability measure does not increase a density supremum, so its density is bounded by $\rho^{-1}\mathbf{1}_{[-2\rho,2\rho]}$. We apply (H3) at $\rho\le\tau_0$. In the second inequality the same change of variables $\tilde x={\varphi}_{s_1}(x+z_1)$ gives $Z_p(\tilde x)^2{\mathfrak{a}}({\varphi}_{-s_1}(\tilde x)+z_0-z_1)$, which is (H2) if $s_1=0$ and (H3) with the shift $z=z_0-z_1$ otherwise. This is why (H3) is stated with a shift inside.

(R2) After the same change of variables the orbit integral becomes $\int _{-{\tau}}^{{\tau}}{\mathfrak{a}}({\varphi}_{{\sigma}-s_1}(\tilde x))d{\sigma}\le \int _{-2{\tau}}^{2{\tau}}{\mathfrak{a}}({\varphi}_{\sigma}(\tilde x))d{\sigma}$, which is ${\tau}$ times the average in (H3).

(R3) After $2ab\le a^2+b^2$ and the changes of variables $\tilde x={\varphi}_{\sigma}(x)$, respectively $\tilde x={\varphi}_{s_2-s_1+{\sigma}}(x)$, the coefficient is $|\pa_tG|({\varphi}_{{\varsigma}}(\tilde x))$ with ${\varsigma}=-{\sigma}$ or ${\varsigma}=s_1-s_2-{\sigma}$. As ${\sigma}$ runs over the interval between $0$ and $s_1$, ${\varsigma}$ runs over an interval of length at most ${\tau}$ inside $[-3{\tau},3{\tau}]$. The integral in ${\sigma}$ is therefore at most ${\tau}$ times the average in (H4).

(R4) The density of $s_2-s_1$ is at most $\rho^{-1}\mathbf{1}_{[-2\rho,2\rho]}$ with $\rho$ as in (R1) (or the variable is zero, in which case we use (H7) with $z=0$), so the part with ${\mathcal{S}}_f$ is (H6). For the part with $E_pf$ we use \eqref{s8:Ep}, Lemma~\ref{s8:lem:point}(iii) and ${\mathfrak{m}}_p\lesssim 1$. They bound the integrand by
\[
  K\Big(1+\frac{\mathsf{B}}{{\mathsf{M}}'}\Big)\,{\mathfrak{a}}(x)\,Z_p(x)\,Z_p\big({\varphi}_{s_2-s_1}(x)\big) .
\]
The factor $K{\mathfrak{a}}$ is the one that (R1) integrates, so (R1) gives the bound $1+{\mathsf{B}}/{\mathsf{M}}'\lesssim K^{0.22}\le K^{2/5}$. The second line is (H7).

Finally, by \eqref{s8:major} an integration against $|k^\natural_{{\Lambda}_1}(s_1)||k^\natural_{{\Lambda}_2}(s_2)|$ is a sum over $d,d'$ of averages over intervals of lengths ${\tau}_d\le 2^d/{\Lambda}_1$ and ${\tau}'_{d'}\le 2^{d'}/{\Lambda}_2$, with coefficients $C_A2^{-A(d+d')}$. The bounds of (R1), (R4) do not depend on the lengths. In the contribution of $(d,d')$ we apply (R2), (R3) with ${\tau}:=\max({\tau}_d,{\tau}'_{d'})$, so that the orbit integral in (R2) is taken over $[-{\tau},{\tau}]$ for this ${\tau}$. Their bounds are then proportional to ${\tau}\le 2^{d+d'}/\min({\Lambda}_1,{\Lambda}_2)$, and the sums over $d$, $d'$ converge.
\end{proof}

We shall apply the rules to pairs in the following way. After the kernels of the spectral projections have been written out, an integrand is a product of a function of $x$ and a function of $y$. If the coefficient depends on $x$, the integral in $y$ is of the form $\int |\tilde f_{-s_1}(y)||\tilde f_{-s_2}(y)|dy\le \|\tilde f_p\|^2\le {\mathfrak{m}}_p(t)\lesssim 1$, by the Cauchy--Schwarz inequality and unitarity, and the integral in $x$ is estimated by one of the rules, with Lemma~\ref{s8:lem:point}(iii) to pass from the transported functions to $Z_p$. If one transported factor carries a derivative $D_p$ that has not been transported, Lemma~\ref{s8:lem:point}(iii) gives the additional factor $K^{1.009}$ instead of ${\mathsf{B}}$.

\begin{remark}[Qualitative justifications]\label{s8:rem:qual}
The functions of the list and their time derivatives are continuous from $[0,T]$ to $H^m$ for every $m$, so each function of the list is continuously differentiable in time with values in every $H^m$. Uniform-in-time bounds on all Sobolev norms would not suffice. For example, a Schwartz packet translated to infinity as $t\to0$ has such bounds but no time derivative in $L^2$ at $t=0$. The metrics have bounded spatial derivatives, and so do their time derivatives. By \eqref{s8:group} the group $e^{\I s{\mathcal{T}}_p}$ preserves $H^m$ with bounds depending on these derivatives, and $s\mapsto e^{\I s{\mathcal{T}}_p}g$, $t\mapsto e^{\I s{\mathcal{T}}_p(t)}g$ are differentiable in $L^2$ for $g$ in the class, with
\begin{equation}\label{s8:duhamel}
  \pa_t\big(e^{\I s{\mathcal{T}}}\big)=\I\int _0^se^{\I(s-{\sigma}){\mathcal{T}}}\,(\pa_t{\mathcal{T}})\,e^{\I{\sigma}{\mathcal{T}}}\,d{\sigma} ,
\end{equation}
as one sees by differentiating $e^{-\I s{\mathcal{T}}(t)}e^{\I s{\mathcal{T}}(t')}$ in $s$. All multipliers used below are bounded with bounded derivatives at fixed $K$, so all integrations by parts in $x$, $y$ and all differentiations in $t$ under the integral are legitimate. The constants of these qualitative statements depend on higher norms. They do not enter the estimates, in which only the constants of \eqref{s8:mass} and (H1)--(H7) appear.
\end{remark}

\subsection{The estimate along the direction of motion}\label{s8:ss:long}
For a family $Z=(Z_p)$ of functions on $[0,T]\times {\mathbb{R}}^2\times {\mathbb{R}}^2$, indexed by the list, a frequency ${\mathsf{I}}$ and a radius $a$ we define the \emph{slab norm}
\begin{equation}\label{s8:slab}
  \|Z\|_{{\mathsf{I}},a}^2:=\sum_p\int _0^T\!\!\iint _{\{|r|\le a\}}{\omega}\big({\mathsf{I}}\,r\cdot \hat p\big)\,|Z_p(t,x,y)|^2\,dxdydt,\qquad\|Z\|_{\ell^2L^2}^2:=\sum_p\int _0^T\|Z_p(t)\|^2dt .
\end{equation}
It measures the pair where the two points are within distance ${\mathsf{I}}^{-1}$ in the direction of motion and within distance $a$ altogether. By \eqref{s8:mass}, $\|{\Psi}\|_{\ell^2L^2}\lesssim 1$. In this subsection ${\mathsf{I}}$ is a free parameter. In Section~\ref{s8:ss:ang} it takes the values of Table~\ref{s8:tab:param} and the value $N$.

\begin{proposition}[Longitudinal estimate]\label{s8:prop:long}
Let ${\mathsf{L}}\le {\mathsf{I}}\le {\mathsf{L}}^2$ and $1\le a\le C_1{\mathsf{L}}^2/{\mathsf{I}}$ with a fixed constant $C_1$. Then for all grid points ${\Lambda}$ and both signs
\begin{align}
  \|{\Psi}_{\Lambda}^\pm \|_{{\mathsf{I}},a}^2+{\Lambda}^{-2}\|{\mathcal{T}}{\Psi}_{\Lambda}^\pm \|_{{\mathsf{I}},a}^2&\lesssim \frac{{\mathsf{L}}^2}{{\mathsf{I}}{\Lambda}},\label{s8:L1}\\
  \|{\Psi}_{\le {\mathsf{L}}}\|_{{\mathsf{I}},a}^2+{\mathsf{L}}^{-2}\|{\mathcal{T}}{\Psi}_{\le {\mathsf{L}}}\|_{{\mathsf{I}},a}^2&\lesssim \frac{{\mathsf{L}}}{{\mathsf{I}}},\label{s8:L2}\\
  \|{\Psi}\|_{{\mathsf{I}},a}^2+\sum_p\int _0^T\!\!\iint {\omega}({\mathsf{I}}r)\,|{\Psi}_p|^2\,dxdydt&\lesssim \frac{{\mathsf{L}}}{{\mathsf{I}}}.\label{s8:L3}
\end{align}
The bounds \eqref{s8:L1}, \eqref{s8:L2} hold also for the truncated pieces ${\Psi}_{\Lambda}^{\natural}$, ${\Psi}^\natural_{\le {\mathsf{L}}}$.
\end{proposition}
The estimate \eqref{s8:E1} is the second part of \eqref{s8:L3} with ${\mathsf{I}}=C_0{\mathsf{I}}_0$.

\subsubsection*{Idea of the proof} The bound \eqref{s8:L2} is a form of the uncertainty principle and uses no equation. For \eqref{s8:L1} we fix ${\Lambda}$ and a sign ${\iota}=\pm 1$ and compute the time derivative of $\langle {\Psi}^\natural_{\Lambda},a{\Psi}^\natural_{\Lambda}\rangle $ for the bounded multiplier $a={\iota}\,{\Omega}(\jmath\,r\cdot \hat p)$, a smoothed step function across the slab. Only the second-order part $D_p\cdot GD_p$ of the operator moves the pair relative to this multiplier. By Lemma~\ref{s8:lem:point}(v) its contribution is $\frac{2K}{|p|}{\iota}\,\Re\langle {\mathcal{T}}{\Psi}^\natural_{\Lambda},{\varpi}^2{\Psi}^\natural_{\Lambda}\rangle $ with ${\varpi}^2\simeq\jmath\,{\omega}_1(\jmath\,r\cdot \hat p)$. On the spectral piece ${\iota}{\mathcal{T}}\simeq{\Lambda}$, so this term is bounded below by ${\Lambda}\|{\varpi}{\Psi}_{\Lambda}^\natural\|^2$.

The first-order part $2K({\mathcal{T}}_p^x+{\mathcal{T}}_p^y)$ commutes with the spectral projection. It contributes only $2K({\mathbf{v}}(x)-{\mathbf{v}}(y))\cdot \nabla _ra$, which by the two-point bound \eqref{s8:twopoint} costs $|r||\nabla _ra|$ times a bounded bracket. To make $|r||\nabla _ra|$ small for large $|r|$ without a spatial cutoff, whose derivative would be too expensive, we let the width $\jmath^{-1}$ of the multiplier grow with $|r|$:
\begin{equation}\label{s8:width}
  {\mathsf{J}}:=\min({\mathsf{I}},{\Lambda}),\qquad\jmath(r):=c_1{\mathsf{J}}\Big(1+\frac{{\mathsf{J}}^2\langle r\rangle ^2}{{\mathsf{L}}^4}\Big)^{-1/2},\qquad z:=\jmath(r)\,r\cdot \hat p ,
\end{equation}
\begin{equation}\label{s8:along}
  a(r):={\iota}\,{\Omega}(z),\qquad{\varpi}(r)^2:=\jmath(r)\,{\omega}_1(z),\qquad\nabla _ra={\iota}\,\hat p\,{\varpi}^2+q,\quad q:={\iota}\,z\,{\omega}_1(z)\,\nabla \log\jmath ,
\end{equation}
with a small constant $c_1$. Then $\jmath\langle r\rangle \le c_1{\mathsf{L}}^2$: the multiplier has width $(c_1{\mathsf{J}})^{-1}$ for $|r|\lesssim {\mathsf{L}}^2/{\mathsf{J}}$ and its width is proportional to $|r|/{\mathsf{L}}^2$ beyond. The price is the term $q$, which is paid by the positive term.

\begin{lemma}[The multiplier]\label{s8:lem:width}
With the definitions \eqref{s8:width}, \eqref{s8:along},
\begin{equation}\label{s8:w1}
\begin{gathered}
  \jmath\langle r\rangle \le c_1{\mathsf{L}}^2,\qquad|\nabla \log\jmath|\le \min\Big(1,\frac{\jmath}{c_1{\mathsf{L}}^2}\Big),\\
  \langle r\rangle |\nabla _ra|\lesssim {\mathsf{L}}^2,\qquad|\nabla _ra|\lesssim {\mathsf{J}},\qquad\frac{|q|^2}{{\varpi}^2}\lesssim \frac{\jmath}{c_1^2{\mathsf{L}}^4} ,
\end{gathered}
\end{equation}
and, with a constant $C$ independent of $c_1\in (0,1]$,
\begin{equation}\label{s8:w2}
  |{\varpi}(r+b)-{\varpi}(r)|\le C(1+c_1{\mathsf{J}})\,|b|\,(1+{\Lambda}|b|)^6\,{\varpi}(r)\qquad(r,b\in {\mathbb{R}}^2) .
\end{equation}
\end{lemma}
\begin{proof}
Put $X={\mathsf{J}}\langle r\rangle /{\mathsf{L}}^2$. Then $\jmath\langle r\rangle =c_1{\mathsf{L}}^2X(1+X^2)^{-1/2}$, and $|\nabla \log\jmath|={\mathsf{J}}^2|r|/({\mathsf{L}}^4+{\mathsf{J}}^2\langle r\rangle ^2)$ is at most $|r|/\langle r\rangle ^2\le 1$ and at most $({\mathsf{J}}/{\mathsf{L}}^2)X(1+X^2)^{-1}\le \jmath/(c_1{\mathsf{L}}^2)$. Since $z^2{\omega}_1(z)$ is bounded, $|q|^2/{\varpi}^2=z^2{\omega}_1(z)|\nabla \log\jmath|^2/\jmath\lesssim \jmath/(c_1^2{\mathsf{L}}^4)$ and $\langle r\rangle |q|\lesssim \langle r\rangle \jmath/(c_1{\mathsf{L}}^2)\le 1$. Also $\langle r\rangle {\varpi}^2\le \langle r\rangle \jmath\le c_1{\mathsf{L}}^2$ and ${\varpi}^2\le c_1{\mathsf{J}}$, $|q|\lesssim 1\le {\mathsf{J}}$. This proves \eqref{s8:w1}.

For \eqref{s8:w2} let $r'=r+b$ and denote by primes the quantities at $r'$. From $\langle r'\rangle \le (1+|b|)\langle r\rangle $ we get $\jmath/\jmath'\le 1+|b|$, and by symmetry $\jmath'/\jmath\le 1+|b|$. Then $|z'|\le \jmath'|r\cdot \hat p|+\jmath'|b|\le (1+|b|)(|z|+c_1{\mathsf{J}}|b|)$, so $(1+|z'|)/(1+|z|)\le (1+|b|)(1+c_1{\mathsf{J}}|b|)$, and the same with $z$, $z'$ exchanged. Hence ${\varpi}$ changes by at most the factor $(1+|b|)^{5/2}(1+c_1{\mathsf{J}}|b|)^2\le (1+{\Lambda}|b|)^{9/2}$ along the segment from $r$ to $r'$. Recall that ${\mathsf{J}}\le {\Lambda}$ and ${\Lambda}\ge 1$. Finally $|\nabla \log{\varpi}|\le \frac12|\nabla \log\jmath|+\frac{2|z|}{1+z^2}(\jmath+|z||\nabla \log\jmath|)\le C(1+c_1{\mathsf{J}})$, and \eqref{s8:w2} follows by integrating $\nabla {\varpi}$ along the segment.
\end{proof}

\begin{lemma}[Positivity]\label{s8:lem:pos}
If $c_1$ is small enough and $K\ge K_0(c_1)$, then at every time, for every pair, every grid point ${\Lambda}$ and ${\iota}=\pm 1$,
\begin{equation}\label{s8:pos}
  {\iota}\,\Re\big\langle {\mathcal{T}}{\Psi}_{\Lambda}^{{\iota}},{\varpi}^2{\Psi}_{\Lambda}^{{\iota}}\big\rangle \ge \frac {\Lambda}8\,\|{\varpi}{\Psi}_{\Lambda}^{{\iota}}\|^2 ,
\end{equation}
and the same holds for ${\Psi}^{{\iota},\natural}_{\Lambda}$ up to an error $C{\Lambda}{\mathsf{J}}K^{-90}\|{\Psi}_p\|^2$.
\end{lemma}
\begin{proof}
Let $b_{\iota}$ be a smooth real function with $b_{\iota}({\tau})={\iota}{\tau}$ on the support of ${\phi}_{\iota}$, $b_{\iota}\ge \frac14$ everywhere and $b_{\iota}$ constant outside a compact set. Then ${\iota}{\mathcal{T}}Y={\Lambda}\,b_{\iota}({\mathcal{T}}/{\Lambda})Y$ for $Y={\Psi}_{\Lambda}^{\iota}$, and by the spectral theorem $\langle Z,b_{\iota}({\mathcal{T}}/{\Lambda})Z\rangle \ge \frac14\|Z\|^2$ for every $Z$. Since ${\varpi}$ is real,
\[
  {\iota}\,\Re\langle {\mathcal{T}}Y,{\varpi}^2Y\rangle ={\Lambda}\,\langle b_{\iota}({\mathcal{T}}/{\Lambda}){\varpi}Y,{\varpi}Y\rangle +{\Lambda}\,\Re\big\langle [{\varpi},b_{\iota}({\mathcal{T}}/{\Lambda})]Y,{\varpi}Y\big\rangle  .
\]
The operator $b_{\iota}({\mathcal{T}}/{\Lambda})$ is a constant plus $\int k(s)e^{\I s{\mathcal{T}}}ds$ with a Schwartz kernel at the scale ${\Lambda}^{-1}$. The group moves $r$ to $r_s={\varphi}_s(x)-{\varphi}_{-s}(y)$ with $|r_s-r|\le C|s|$, so by \eqref{s8:group}, \eqref{s8:w2}
\[
  \big|[{\varpi},e^{\I s{\mathcal{T}}}]Y\big|=|{\varpi}(r)-{\varpi}(r_s)|\,|e^{\I s{\mathcal{T}}}Y|\le C(1+c_1{\mathsf{J}})|s|(1+{\Lambda}|s|)^6\,\big|e^{\I s{\mathcal{T}}}({\varpi}Y)\big| .
\]
Integrating against $|k(s)|$ and using unitarity and ${\mathsf{J}}\le {\Lambda}$, $\|[{\varpi},b_{\iota}({\mathcal{T}}/{\Lambda})]Y\|\le C({\Lambda}^{-1}+c_1)\|{\varpi}Y\|$ with $C$ independent of $c_1$. Hence the left side of \eqref{s8:pos} is at least ${\Lambda}(\frac14-C({\Lambda}^{-1}+c_1))\|{\varpi}Y\|^2\ge \frac{\Lambda}8\|{\varpi}Y\|^2$. The statement for the truncated piece follows from \eqref{s8:trunc} and ${\varpi}^2\le c_1{\mathsf{J}}$.
\end{proof}
The order of the constants is: first the absolute constant $C$ of \eqref{s8:w2}, then $c_1$, then $K_0$.

\subsubsection{The flux identity}
Fix ${\Lambda}$ and ${\iota}$, let $k=k_{\Lambda}^\natural$ be the truncated kernel of ${\phi}_{\iota}({\mathcal{T}}/{\Lambda})$ and ${\Phi}:={\Psi}_{\Lambda}^{{\iota},\natural}=\int k(s){\Psi}_sds$, where ${\Psi}_s=e^{\I s{\mathcal{T}}}{\Psi}_p$. By \eqref{s8:eq} and \eqref{s8:split},
\begin{align*}
  \I\pa_t{\Psi}_p={}&\Big(2K({\mathcal{T}}_p^x+{\mathcal{T}}_p^y)+D_{p,x}\cdot G(x)D_{p,x}+D_{p,y}\cdot G(y)D_{p,y}\Big){\Psi}_p\\
  &+(E_pf_p+{\mathcal{S}}_p)\otimes \tilde f_p+f_p\otimes (E_p\tilde f_p+\tilde{{\mathcal{S}}}_p) ,
\end{align*}
and by \eqref{s8:duhamel}, $\I\pa_t{\Psi}_s=e^{\I s{\mathcal{T}}}(\I\pa_t{\Psi}_p)-\int _0^se^{\I(s-{\sigma}){\mathcal{T}}}(\pa_t{\mathcal{T}}){\Psi}_{\sigma}d{\sigma}$. Since $a$ is real and independent of $t$, $\frac{d}{dt}\langle {\Phi},a{\Phi}\rangle =2\,\Im\langle \I\pa_t{\Phi},a{\Phi}\rangle $. We integrate over $[0,T]$, sum over the list and go through the terms. The cost of a term is the bound of the absolute value of the term after the integration and the summation.

\emph{(1) Endpoints.} $|\langle {\Phi},a{\Phi}\rangle |\le \|{\Psi}_p\|^2\le {\mathfrak{m}}_p^2$, so the left side costs $O(1)$ by \eqref{s8:mass}.

\emph{(2) Sources and $E_p$.} The term is $2\Im\iint k(s)\overline{k(s')}\langle e^{\I s{\mathcal{T}}}((E_pf_p+{\mathcal{S}}_p)\otimes \tilde f_p),a{\Psi}_{s'}\rangle dsds'$ and its analogue with the source in the second factor. Since $|a|\le 1$, the integral in $y$ is at most ${\mathfrak{m}}_p$ and, after the change of variables $\tilde x={\varphi}_s(x)$, the integral in $x$ is $\int (|{\mathcal{S}}_p|+|E_pf_p|)(\tilde x)|f_p({\varphi}_{s'-s}(\tilde x))|d\tilde x$. By (R4) the cost is $C\,K^{2/5}$. \emph{This is a term at the budget; it carries the constant of} (H6).

\emph{(3) The time derivative of the group.} Moving $e^{\I(s-{\sigma}){\mathcal{T}}}$ to the other side with \eqref{s8:conj} we have to bound
\[
  \iint |k(s)k(s')|\,\Big|\int _0^s\big\langle (\pa_t{\mathcal{T}}){\Psi}_{\sigma},\tilde a\,{\Psi}_{s'-s+{\sigma}}\big\rangle d{\sigma}\Big|\,dsds',\qquad\tilde a(x,y)=a\big({\varphi}_{{\sigma}-s}(x)-{\varphi}_{s-{\sigma}}(y)\big) ,
\]
where $|\nabla _{x,y}\tilde a|\lesssim {\mathsf{J}}\le K$ by \eqref{s8:w1} and Lemma~\ref{s8:lem:point}(i). Now $\pa_t{\mathcal{T}}_p=\frac12(\pa_t{\mathbf{v}}\cdot D_p+D_p\cdot \pa_t{\mathbf{v}})+\frac{p\cdot \pa_tGp}{2K}$ with $|\pa_t{\mathbf{v}}|\lesssim |\pa_tG'|$. The potential is at most $CK|\pa_tG|$, and (R3) gives the cost ${\Lambda}^{-1}K^{0.508}$. In the weak form of the transport part one derivative $D_p$ falls on a transported factor, which costs $K^{1.009}$ by Lemma~\ref{s8:lem:point}(iii), or on $\tilde a$, which costs ${\mathsf{J}}\le K$. By (R3) for $G'$ the cost is ${\Lambda}^{-1}K^{0.581+0.009}$. Altogether at most $2K^{0.590}/{\mathsf{L}}=2K^{0.390}$.

\emph{(4) The first-order part.} The operators ${\mathcal{T}}_p^x$ and ${\mathcal{T}}_p^y$ commute with $e^{\I s{\mathcal{T}}}$, so this part contributes $2\Im\langle 2K({\mathcal{T}}_p^x+{\mathcal{T}}_p^y){\Phi},a{\Phi}\rangle $. For a symmetric operator $P$ and a real function $a$ one has $2\Im\langle P{\Phi},a{\Phi}\rangle =\I\langle [P,a]{\Phi},{\Phi}\rangle $, and $[{\mathcal{T}}_p,a]=-\I\,{\mathbf{v}}\cdot \nabla  a$ by \eqref{s8:vD}. Since $\nabla _xa=\nabla _ra=-\nabla _ya$, the contribution is
\[
  2K\iint \big({\mathbf{v}}(x)-{\mathbf{v}}(y)\big)\cdot \nabla _ra\,|{\Phi}|^2\,dxdy .
\]
By \eqref{s8:twopoint} for $G'$ and \eqref{s8:w1}, $K|{\mathbf{v}}(x)-{\mathbf{v}}(y)||\nabla _ra|\lesssim K|r||\nabla _ra|({\mathfrak{a}}(x)+{\mathfrak{a}}(y))\lesssim {\mathsf{L}}^2K({\mathfrak{a}}(x)+{\mathfrak{a}}(y))$. Writing out the two kernels of ${\Phi}$ and using (R1) (with ${\varsigma}=0$) we obtain the cost $C{\mathsf{L}}^2$. \emph{This is a term at the budget; it carries the constant of} (H2), (H3).

\emph{(5) The second-order part.} We consider the variable $x$. The variable $y$ is treated in the same way with ${\varphi}_{-s}$ in place of ${\varphi}_s$. By \eqref{s8:conj} and the symmetry of $D^{(s)}_{p,x}=e^{\I s{\mathcal{T}}}D_{p,x}e^{-\I s{\mathcal{T}}}$,
\begin{align}
  \big\langle e^{\I s{\mathcal{T}}}(D_{p,x}\cdot GD_{p,x}{\Psi}_p),a{\Psi}_{s'}\big\rangle &=\big\langle G({\varphi}_s)(D_{p,x}{\Psi}_p)_s,D_{p,x}^{(s)}(a{\Psi}_{s'})\big\rangle ,\notag\\
  D_{p,x}^{(s)}(a{\Psi}_{s'})&=a\,(D_{p,x}{\Psi}_p)_{s'}+a\big(D_{p,x}^{(s)}-D_{p,x}^{(s')}\big){\Psi}_{s'}-\I\,C_s\nabla _xa\,{\Psi}_{s'} .\label{s8:weak}
\end{align}
Here the derivative of the transported pair has been kept in the form $(D_{p,x}{\Psi}_p)_{s'}$, of size ${\mathsf{B}}$, by means of Lemma~\ref{s8:lem:point}(ii). The three terms of \eqref{s8:weak} are integrated against $k(s)\overline{k(s')}$ and we take twice the imaginary part.

(5a) In the first term we exchange the names of $s$ and $s'$ in the complex conjugate. Because $G$ is real and symmetric and $a$ is real, twice the imaginary part equals
\[
  \frac1{\I}\iint k(s)\overline{k(s')}\,\big\langle \big(G({\varphi}_s(x))-G({\varphi}_{s'}(x))\big)(D_{p,x}{\Psi}_p)_s,\ a\,(D_{p,x}{\Psi}_p)_{s'}\big\rangle \,dsds' .
\]
For $|s|,|s'|\le {\tau}$ we have $|G({\varphi}_s(x))-G({\varphi}_{s'}(x))|\lesssim \int _{-{\tau}}^{{\tau}}{\mathfrak{a}}({\varphi}_{\sigma}(x))d{\sigma}$, and the two transported derivatives cost ${\mathsf{B}}^2$. By (R2) the cost is ${\mathsf{B}}^2/(K{\Lambda})\le 1$.

(5b) In the second term, Lemma~\ref{s8:lem:point}(iii),(iv) bound the integrand in $x$ by ${\mathsf{B}}Z_p({\varphi}_s(x))\cdot KZ_p({\varphi}_{s'}(x))\int _{-{\tau}}^{{\tau}}{\mathfrak{a}}({\varphi}_{\sigma}(x))d{\sigma}$. By (R2) the cost is $C{\mathsf{B}}/{\Lambda}\le C{\mathsf{B}}/{\mathsf{L}}=C{\mathsf{L}}^2$. \emph{This is a term at the budget; it carries the constant of} (H3).

(5c) In the third term we replace $C_s$ by the identity. By \eqref{s8:Cb} and $|\nabla  a|\lesssim {\mathsf{J}}$ the error costs ${\mathsf{J}}{\mathsf{B}}/(K{\Lambda})\le 1$, again by (R2).

(6) What survives of (5), from both variables, is
\[
  2\,\Re\iint \nabla _ra\cdot {\mathcal{W}}\,\overline{\Phi}\,dxdy,\qquad{\mathcal{W}}:=\int k(s)\Big(G({\varphi}_s(x))(D_{p,x}{\Psi}_p)_s-G({\varphi}_{-s}(y))(D_{p,y}{\Psi}_p)_s\Big)ds ,
\]
where we used $\nabla _xa=-\nabla _ya=\nabla _ra$. By unitarity and the support of the spectra, $\|{\mathcal{W}}\|_{\ell^2L^2}\lesssim {\mathsf{B}}$. In the part of $\nabla _ra$ that comes from the variation of the width, the term $q$ of \eqref{s8:along}, we use \eqref{s8:w1} and $\jmath\le {\Lambda}$: for every ${\epsilon}>0$
\[
  \Big|2\sum_p\int _0^T\!\!\iint q\cdot {\mathcal{W}}\,\overline{\Phi}\Big|\le {\epsilon}{\Lambda}\|{\varpi}{\Phi}\|_{\ell^2L^2}^2+\frac{C}{{\epsilon}{\Lambda}}\sup\frac{|q|^2}{{\varpi}^2}\,\|{\mathcal{W}}\|_{\ell^2L^2}^2\le {\epsilon}{\Lambda}\|{\varpi}{\Phi}\|_{\ell^2L^2}^2+C_{{\epsilon}}\frac{{\mathsf{B}}^2}{{\mathsf{L}}^4} .
\]
\emph{The second term is at the budget; it is a pure constant times ${\mathsf{B}}^2/{\mathsf{L}}^4={\mathsf{L}}^2$. The first one will be absorbed.}

(7) In the part with ${\iota}\hat p{\varpi}^2$ we first replace $G$ by $G'$ in ${\mathcal{W}}$. Since $|G-G'|\le {\mathfrak{a}}/{\mathsf{M}}'$ and ${\varpi}^2\le {\mathsf{J}}$, (R1) gives the cost ${\mathsf{J}}{\mathsf{B}}/(K{\mathsf{M}}')\le 1$. Then Lemma~\ref{s8:lem:point}(v), in each variable, turns $\hat p\cdot G'({\varphi}_s)(D_p{\Psi}_p)_s$ into $\frac K{|p|}$ times
\[
  e^{\I s{\mathcal{T}}}{\mathcal{T}}{\Psi}_p-\frac{p\cdot \big(G({\varphi}_s(x))-G({\varphi}_{-s}(y))\big)p}{2K}{\Psi}_s+\frac{\I}2\big((\mathrm{div}\,{\mathbf{v}})({\varphi}_s(x))-(\mathrm{div}\,{\mathbf{v}})({\varphi}_{-s}(y))\big){\Psi}_s .
\]
The divergences are bounded by ${\mathfrak{a}}$ at the transported points and cost ${\mathsf{J}}/K$ by (R1). For the potentials we use \eqref{s8:twopoint} for $G$: the two points are at distance at most $|r|+C{\tau}_0$, and $(|r|+1){\varpi}^2\le 2\langle r\rangle \jmath\lesssim {\mathsf{L}}^2$ by \eqref{s8:w1}, so the integrand is at most $C{\mathsf{L}}^2K({\mathfrak{a}}({\varphi}_s(x))+{\mathfrak{a}}({\varphi}_{-s}(y)))|{\Psi}_s||{\Phi}|$ and (R1) (with ${\varsigma}=s_1$) gives the cost $C{\mathsf{L}}^2$. \emph{This is the third term at the budget with the constant of} (H2), (H3).

(8) Since ${\mathcal{T}}$ commutes with its group, the remaining term is $\frac{2K}{|p|}{\iota}\,\Re\langle {\mathcal{T}}{\Phi},{\varpi}^2{\Phi}\rangle $, which by Lemma~\ref{s8:lem:pos} is at least $c{\Lambda}\|{\varpi}{\Phi}\|^2-C{\Lambda}{\mathsf{J}}K^{-90}\|{\Psi}_p\|^2$.

Collecting (1)--(8) and choosing ${\epsilon}$ small we have proved
\begin{equation}\label{s8:flux}
  {\Lambda}\,\|{\varpi}{\Psi}^{{\iota},\natural}_{\Lambda}\|_{\ell^2L^2}^2\lesssim 1+K^{2/5}+K^{0.390}+{\mathsf{L}}^2+\frac {\mathsf{B}}{\Lambda}+\frac{{\mathsf{B}}^2}{{\mathsf{L}}^4}+K^{-80}\lesssim {\mathsf{L}}^2 ,
\end{equation}
by \eqref{s8:ident}. Four terms are equal to ${\mathsf{L}}^2$ up to constants: the sources (2), the transport and potential differences (4), (7), the weak second-order error (5b) at ${\Lambda}={\mathsf{L}}$, and the variation of the width (6). The only absorption is that of ${\epsilon}{\Lambda}\|{\varpi}{\Phi}\|^2$, with ${\epsilon}$ chosen after $c_1$.

\subsubsection{One step of the group}
The passage from the flux \eqref{s8:flux} to the slab uses one fact about the relative group: it moves the two waves of a pair apart along $\hat p$ with speed at least $2c_v$. We write
\[
  {\rho}:=r\cdot \hat p
\]
for the relative position along the direction of motion.

\begin{lemma}[One step of the group]\label{s8:lem:step}
Let $C_2:=1/(2c_v)$, where $c_v$ is the lower bound of ${\mathbf{v}}\cdot \hat p$. For every ${\mathsf{I}}\ge 1$, every pair, every time and every $X\in L^2({\mathbb{R}}^2\times {\mathbb{R}}^2)$,
\begin{equation}\label{s8:step}
  \iint \frac{|X|^2}{1+({\mathsf{I}}{\rho})^2}\,dxdy\le 16\,\big\|e^{-\I s{\mathcal{T}}}X-X\big\|\,\|X\|,\qquad s:=\frac{C_2}{\mathsf{I}} .
\end{equation}
\end{lemma}
\begin{proof}
Let $F(z):=z/(1+|z|)$ and $b(r):=F({\mathsf{I}}{\rho})$; then $|b|\le 1$. Put $Y:=e^{-\I s{\mathcal{T}}}X$, so that $e^{\I s{\mathcal{T}}}Y=X$. By \eqref{s8:conj} in both variables, $e^{\I s{\mathcal{T}}}(bY)=(b\circ {\Xi}_s)\,X$ with ${\Xi}_s(x,y):=({\varphi}_s(x),{\varphi}_{-s}(y))$, and by unitarity
\[
  \langle Y,bY\rangle =\langle X,(b\circ {\Xi}_s)X\rangle  .
\]
The relative position $r_{\sigma}:={\varphi}_{\sigma}(x)-{\varphi}_{-{\sigma}}(y)$ moves along $\hat p$ with the speed
\[
  \frac{d}{d{\sigma}}\,r_{\sigma}\cdot \hat p=\big({\mathbf{v}}({\varphi}_{\sigma}(x))+{\mathbf{v}}({\varphi}_{-{\sigma}}(y))\big)\cdot \hat p\ge 2c_v ,
\]
so $r_s\cdot \hat p\ge {\rho}+1/{\mathsf{I}}$. The function $F$ increases, and $F'(z)=(1+|z|)^{-2}$, so
\[
  F(z+1)-F(z)\ge \min_{[z,z+1]}F'\ge (2+|z|)^{-2}\ge \frac1{8(1+z^2)} .
\]
Hence $b\circ {\Xi}_s-b\ge \frac18(1+({\mathsf{I}}{\rho})^2)^{-1}$ at every point, and
\[
  \frac18\iint \frac{|X|^2}{1+({\mathsf{I}}{\rho})^2}\le \langle X,(b\circ {\Xi}_s-b)X\rangle =\langle Y,bY\rangle -\langle X,bX\rangle =\langle Y-X,bY\rangle +\langle X,b(Y-X)\rangle  .
\]
Since $|b|\le 1$ and $\|Y\|=\|X\|$, the right side is at most $2\|Y-X\|\,\|X\|$.
\end{proof}
Since $\|e^{-\I s{\mathcal{T}}}X-X\|\le |s|\,\|{\mathcal{T}}X\|$, the lemma has the following meaning. A state whose relative longitudinal frequency is at most ${\Lambda}$ puts at most the fraction $C{\Lambda}/{\mathsf{I}}$ of its mass in the slab $\{|{\rho}|\le {\mathsf{I}}^{-1}\}$. This is the uncertainty principle along the rays. The low block uses it directly, and the pieces ${\Psi}^\pm_{\Lambda}$ use it after multiplication by the weight ${\varpi}$.

\subsubsection{From the weight to the slab}
We now deduce \eqref{s8:L1}. Let $Y={\Psi}_{\Lambda}^{\iota}$ or $Y={\Lambda}^{-1}{\mathcal{T}}{\Psi}_{\Lambda}^{\iota}$, and recall ${\mathsf{J}}=\min({\mathsf{I}},{\Lambda})$ from \eqref{s8:width}. We claim that at every time
\begin{equation}\label{s8:slabw}
  {\mathsf{I}}\iint _{\{|r|\le a\}}{\omega}({\mathsf{I}}{\rho})\,|Y|^2\,dxdy\lesssim \|{\varpi}Y\|^2 .
\end{equation}

\emph{Comparison of the weights.} On $\{|r|\le a\}$ we have ${\mathsf{J}}\langle r\rangle \lesssim {\mathsf{L}}^2$ by the assumption on $a$, hence $\jmath\simeq c_1{\mathsf{J}}$ and ${\varpi}^2\gtrsim {\mathsf{J}}{\omega}({\mathsf{J}}{\rho})$. If ${\Lambda}\ge {\mathsf{I}}$, then ${\mathsf{J}}={\mathsf{I}}$, this is ${\mathsf{I}}{\omega}({\mathsf{I}}{\rho})\lesssim {\varpi}^2$, and \eqref{s8:slabw} follows at once. If ${\Lambda}<{\mathsf{I}}$, then ${\mathsf{J}}={\Lambda}$, and
\begin{equation}\label{s8:wcomp}
  {\mathsf{I}}\,{\omega}({\mathsf{I}}{\rho})\lesssim {\varpi}^2+\frac{\mathsf{I}}{\Lambda}\,\frac{{\varpi}^2}{1+({\mathsf{I}}{\rho})^2}\qquad(|r|\le a) .
\end{equation}
Indeed, if ${\Lambda}|{\rho}|\le 1$, then ${\varpi}^2\gtrsim {\Lambda}$ and the second term is at least $c\,{\mathsf{I}}(1+({\mathsf{I}}{\rho})^2)^{-1}\ge c\,{\mathsf{I}}{\omega}({\mathsf{I}}{\rho})$. If ${\Lambda}|{\rho}|>1$, then ${\mathsf{I}}{\omega}({\mathsf{I}}{\rho})\le {\mathsf{I}}^{-3}{\rho}^{-4}\le {\Lambda}^{-3}{\rho}^{-4}\le 4{\Lambda}{\omega}({\Lambda}{\rho})\lesssim {\varpi}^2$.

\emph{The step.} It remains to bound the last term of \eqref{s8:wcomp} when ${\Lambda}<{\mathsf{I}}$. We apply Lemma~\ref{s8:lem:step} to $X={\varpi}Y$, with $s=C_2/{\mathsf{I}}$, so that ${\Lambda}|s|\le C_2$. Write
\[
  e^{-\I s{\mathcal{T}}}({\varpi}Y)-{\varpi}Y=\big[e^{-\I s{\mathcal{T}}},{\varpi}\big]Y+{\varpi}\big(e^{-\I s{\mathcal{T}}}Y-Y\big) .
\]
The group moves $r$ by at most $C|s|$, so, exactly as in the proof of Lemma~\ref{s8:lem:pos}, \eqref{s8:w2} gives $\|[e^{-\I{\sigma}{\mathcal{T}}},{\varpi}]Z\|\le C(1+c_1{\Lambda})|{\sigma}|\,\|{\varpi}Z\|$ for $|{\sigma}|\le |s|$ and every $Z$. For $Z=Y$, ${\sigma}=s$ the first term is at most $C({\Lambda}/{\mathsf{I}})\|{\varpi}Y\|$. For the second term, $Y$ has its spectrum in the support of ${\phi}_{\iota}$, so ${\mathcal{T}}Y={\iota}{\Lambda}\,b_{\iota}({\mathcal{T}}/{\Lambda})Y$ with the function $b_{\iota}$ of the proof of Lemma~\ref{s8:lem:pos}. The commutator bound proved there gives $\|{\varpi}{\mathcal{T}}Y\|\lesssim {\Lambda}\|{\varpi}Y\|$. With $e^{-\I s{\mathcal{T}}}Y-Y=-\I\int _0^se^{-\I{\sigma}{\mathcal{T}}}{\mathcal{T}}Y\,d{\sigma}$ and the commutator bound for $e^{-\I{\sigma}{\mathcal{T}}}$,
\[
  \big\|{\varpi}\big(e^{-\I s{\mathcal{T}}}Y-Y\big)\big\|\lesssim |s|\,\|{\varpi}{\mathcal{T}}Y\|\lesssim \frac{\Lambda}{\mathsf{I}}\|{\varpi}Y\| .
\]
So $\|e^{-\I s{\mathcal{T}}}({\varpi}Y)-{\varpi}Y\|\lesssim ({\Lambda}/{\mathsf{I}})\|{\varpi}Y\|$, and Lemma~\ref{s8:lem:step} gives
\[
  \iint \frac{{\varpi}^2|Y|^2}{1+({\mathsf{I}}{\rho})^2}\,dxdy\lesssim \frac{\Lambda}{\mathsf{I}}\,\|{\varpi}Y\|^2 .
\]
Inserting this in \eqref{s8:wcomp} proves \eqref{s8:slabw}.

\emph{Conclusion.} For $Y={\Lambda}^{-1}{\mathcal{T}}{\Psi}^{\iota}_{\Lambda}={\iota}b_{\iota}({\mathcal{T}}/{\Lambda}){\Psi}^{\iota}_{\Lambda}$ the same commutator bound gives $\|{\varpi}Y\|\lesssim \|{\varpi}{\Psi}^{\iota}_{\Lambda}\|$. We sum \eqref{s8:slabw} over the list, integrate in time, and use \eqref{s8:flux} together with \eqref{s8:trunc} and ${\varpi}^2\le c_1{\mathsf{J}}$ to pass from the truncated piece to ${\Psi}^{\iota}_{\Lambda}$:
\[
  \|Y\|_{{\mathsf{I}},a}^2\lesssim {\mathsf{I}}^{-1}\|{\varpi}{\Psi}_{\Lambda}^{\iota}\|^2_{\ell^2L^2}\lesssim {\mathsf{I}}^{-1}\Big(\frac{{\mathsf{L}}^2}{\Lambda}+K^{-100}\Big)\lesssim \frac{{\mathsf{L}}^2}{{\mathsf{I}}{\Lambda}} ,
\]
which is \eqref{s8:L1}.

\subsubsection{The low block and the summation}
The functions $X={\Psi}_{\le {\mathsf{L}}}$ and $X={\mathsf{L}}^{-1}{\mathcal{T}}{\Psi}_{\le {\mathsf{L}}}$ have their spectrum in $\{|{\mathcal{T}}|\le 2{\mathsf{L}}\}$, so $\|X\|\lesssim \|{\Psi}_p\|$ and $\|{\mathcal{T}}X\|\lesssim {\mathsf{L}}\|{\Psi}_p\|$. Lemma~\ref{s8:lem:step}, ${\omega}({\mathsf{I}}{\rho})\le (1+({\mathsf{I}}{\rho})^2)^{-1}$ and $\|e^{-\I s{\mathcal{T}}}X-X\|\le |s|\,\|{\mathcal{T}}X\|$ give at every time
\[
  \iint {\omega}({\mathsf{I}}{\rho})\,|X|^2\,dxdy\le \frac{16C_2}{\mathsf{I}}\,\|{\mathcal{T}}X\|\,\|X\|\le C\,\frac{{\mathsf{L}}}{{\mathsf{I}}}\,\|{\Psi}_p\|^2 .
\]
Summing over the list and integrating over $[0,T]$, $T\le 1$, we obtain \eqref{s8:L2}. No equation is used here. The bounds \eqref{s8:L1}, \eqref{s8:L2} for the truncated pieces follow in the same way: the arguments use only $\|X\|$, $\|{\mathcal{T}}X\|$ and the flux bound, and by \eqref{s8:trunc} the truncated pieces differ from the others by $O(K^{-100}\|{\Psi}_p\|)$.

By \eqref{s8:spec}, \eqref{s8:rem} and the triangle inequality,
\[
  \|{\Psi}\|_{{\mathsf{I}},a}\le \|{\Psi}_{\le {\mathsf{L}}}\|_{{\mathsf{I}},a}+\sum_{{\Lambda},\pm }\|{\Psi}_{\Lambda}^\pm \|_{{\mathsf{I}},a}+CK^{-3}\lesssim \Big(\frac{{\mathsf{L}}}{{\mathsf{I}}}\Big)^{1/2}\Big(1+\sum_{i\ge 1}2^{-i/2}\Big) ,
\]
because $({\mathsf{L}}^2/({\mathsf{I}}{\Lambda}))^{1/2}=({\mathsf{L}}/{\mathsf{I}})^{1/2}2^{-i/2}$ for ${\Lambda}=2^i{\mathsf{L}}$. The sum is geometric, so there is no logarithm. Finally ${\omega}({\mathsf{I}}r)\le {\omega}({\mathsf{I}}r\cdot \hat p)$, and for $|r|>1$, ${\omega}({\mathsf{I}}r)\le {\mathsf{I}}^{-4}\le {\mathsf{L}}/{\mathsf{I}}$. With $a=1$ this gives the second part of \eqref{s8:L3}. Proposition~\ref{s8:prop:long} is proved. \qed

\medskip
We record three consequences in the form in which they are used below. For a grid point ${\Lambda}\ge 2{\mathsf{L}}$ we call ${\Psi}^\natural_{\le {\Lambda}}-{\Psi}^\natural_{\le {\Lambda}/2}$ a \emph{truncated annulus}. It differs from ${\Psi}_{\Lambda}^++{\Psi}_{\Lambda}^-$ by $O(K^{-100})$.
\begin{corollary}\label{s8:cor:long}
Let ${\mathsf{I}}$, $a$ be as in Proposition~\ref{s8:prop:long}.
\begin{enumerate}
\item[(a)] For every grid point ${\Lambda}$,
\begin{equation}\label{s8:low}
  \|{\Psi}^\natural_{\le {\Lambda}}\|_{{\mathsf{I}},a}^2\lesssim \frac{{\mathsf{L}}}{{\mathsf{I}}},\qquad\|{\mathcal{T}}{\Psi}^\natural_{\le {\Lambda}}\|_{{\mathsf{I}},a}^2\lesssim \frac{{\Lambda}{\mathsf{L}}^2}{{\mathsf{I}}},\qquad\|{\Psi}-{\Psi}^\natural_{\le {\Lambda}}\|_{{\mathsf{I}},a}^2\lesssim \frac{{\mathsf{L}}^2}{{\mathsf{I}}{\Lambda}} ,
\end{equation}
and the same bounds hold for the exact cutoff ${\Psi}_{\le {\Lambda}}$. A truncated annulus $Y_{\Lambda}$ satisfies $\|Y_{\Lambda}\|_{{\mathsf{I}},a}^2+{\Lambda}^{-2}\|{\mathcal{T}}Y_{\Lambda}\|_{{\mathsf{I}},a}^2\lesssim {\mathsf{L}}^2/({\mathsf{I}}{\Lambda})$.
\item[(b)] If ${\mathsf{I}}\le N$ and $\mathcal{P}$ is $P^r_N$ or $N^{-1}D_rP^r_N$, then $\|\mathcal{P}Z\|_{{\mathsf{I}},a}\lesssim \|Z\|_{{\mathsf{I}},a+1}+N^{-10}\|Z\|_{\ell^2L^2}$ for every family $Z$.
\item[(c)] At every time, for every pair and every rectangle $\mathcal{R}\subset {\mathbb{R}}^2$ whose side in the direction $\hat p$ has length ${\mathsf{I}}^{-1}$, and every grid point ${\Lambda}$,
\[
  \|{\Psi}_{\le {\Lambda}}\|_{L^2(\mathcal{R}\times \mathcal{R})}\le C\,\frac{\Lambda}{\mathsf{I}}\,\|f_p\|\,\|\tilde f_p\| .
\]
\end{enumerate}
\end{corollary}
\begin{proof}
(a) By \eqref{s8:L1}, \eqref{s8:L2}, $\|{\mathcal{T}}{\Psi}_{\le {\Lambda}}\|_{{\mathsf{I}},a}\lesssim ({\mathsf{L}}^3/{\mathsf{I}})^{1/2}+\sum_{{\Lambda}'\le {\Lambda}}({\Lambda}'{\mathsf{L}}^2/{\mathsf{I}})^{1/2}\lesssim ({\Lambda}{\mathsf{L}}^2/{\mathsf{I}})^{1/2}$ and $\|{\Psi}-{\Psi}_{\le {\Lambda}}\|_{{\mathsf{I}},a}\lesssim \sum_{{\Lambda}'>{\Lambda}}({\mathsf{L}}^2/({\mathsf{I}}{\Lambda}'))^{1/2}+K^{-3}$. Both sums are geometric. The truncations cost $O(K^{-100})$ by \eqref{s8:trunc}.

(b) By \eqref{s8:PN}, $|\mathcal{P}Z(x,y)|^2\lesssim \int |k_N({\zeta})||Z(x-\frac{\zeta}2,y+\frac{\zeta}2)|^2d{\zeta}$ with a Schwartz kernel at the scale $N^{-1}$. For $|{\zeta}|\le 1$ we use ${\omega}({\mathsf{I}}r\cdot \hat p)\le C\langle N{\zeta}\rangle ^4{\omega}({\mathsf{I}}(r-{\zeta})\cdot \hat p)$ and $|r-{\zeta}|\le a+1$. The part $|{\zeta}|>1$ of the kernel has mass $O(N^{-20})$.

(c) Write ${\Psi}_{\le {\Lambda}}=\int k(s)f_s(x)\tilde f_{-s}(y)ds$ with $|k(s)|\le C{\Lambda}(1+{\Lambda}|s|)^{-3}$. By the Cauchy--Schwarz inequality in $s$, $|{\Psi}_{\le {\Lambda}}(x,y)|^2\le \mathrm{q}(x)\tilde{\mathrm{q}}(y)$ with $\mathrm{q}(x)=\int |k(s)||f_s(x)|^2ds$ and $\tilde{\mathrm q}(y)=\int |k(s)||\tilde f_{-s}(y)|^2ds$. By \eqref{s8:group}, $\int _{\mathcal{R}}\mathrm{q}=\int |f(\tilde x)|^2\int |k(s)|\mathbf{1}_{\{{\varphi}_{-s}(\tilde x)\in \mathcal{R}\}}dsd\tilde x$, and the orbit $s\mapsto{\varphi}_{-s}(\tilde x)$ stays in $\mathcal{R}$ for a time at most $C/{\mathsf{I}}$, because its component along $\hat p$ has speed at least $c_v$. Hence $\int _{\mathcal{R}}\mathrm{q}\le C({\Lambda}/{\mathsf{I}})\|f\|^2$, and the same for $\tilde{\mathrm{q}}$.
\end{proof}

\subsection{The angular estimate: multiplier, identity and force}\label{s8:ss:ang}
From now on $N$ is a dyadic number with $C_0{\mathsf{I}}_0\le N\le K^{1-t_c}$, $e$ a unit vector, $P^r_N$ the corresponding angular piece and
\[
  Y=Y_p:=P^r_N{\Psi}_p .
\]
The parameters ${\mathsf{I}}$, ${\ell}$, ${\mathsf{R}}$, ${\eta}$ are those of Table~\ref{s8:tab:param}. They satisfy
\begin{equation}\label{s8:range}
\begin{gathered}
  {\ell}\le 1,\qquad N{\ell}\ge C_0,\qquad{\ell}^{-1}\le {\mathsf{I}}_0\le {\mathsf{I}}\le N,\qquad{\mathsf{I}}\le {\mathsf{L}}^2,\\
  {\mathsf{R}}\ge 8,\qquad{\mathsf{L}}^2{\eta}\ge K^{0.3},\qquad{\eta}\le 1\qquad\text{(damped range)} .
\end{gathered}
\end{equation}
Indeed ${\mathsf{S}}\ge 1$ gives ${\ell}^{-1}\le {\mathsf{I}}_0$ and $N{\ell}\ge N/{\mathsf{I}}_0\ge C_0$. On the undamped range ${\ell}\le {\mathsf{I}}_0^{-1}K^{0.14\cdot 7/5}\le K^{-0.09}$ and ${\mathsf{I}}\ge {\mathsf{N}}_1K^{-0.014}\ge {\mathsf{I}}_0$. On the damped range ${\mathsf{R}}\ge {\mathsf{L}}^2/{\mathsf{N}}_1\ge K^{0.026}$, and ${\eta}$ is increasing in $N$ with ${\eta}\ge {\mathsf{I}}_0/{\mathsf{N}}_1\ge K^{-0.087}$ at $N=C_0{\mathsf{I}}_0$.

\subsubsection{The multiplier and the damping factor}
In the rest of Section~\ref{s8} the letters $a$, ${\varpi}$ denote the angular multiplier and its weight,
\begin{equation}\label{s8:amult}
\begin{gathered}
  a(r):={\Omega}(c_1Nr\cdot e)\,{\omega}_{{\mathsf{I}}}(r)\,{\kappa}(r/{\ell}),\qquad{\varpi}(r)^2:={\omega}_1(c_1Nr\cdot e)\,{\omega}_{{\mathsf{I}}}(r)\,{\kappa}(r/{\ell}),\\
  {\omega}_{{\mathsf{I}}}(r):={\omega}\big(c_1{\mathsf{I}}\,r\cdot \hat p\big) ,
\end{gathered}
\end{equation}
with ${\Omega}$, ${\omega}_1$ from \eqref{s8:Omega}. Thus $a$ is a smoothed step function in the direction $e$ at the scale $N^{-1}$ of the relative frequency, localized to the slab of width ${\mathsf{I}}^{-1}$ along the direction of motion and to the ball $|r|\le {\ell}$, and
\begin{equation}\label{s8:grada}
  \nabla _ra=c_1N\,e\,{\varpi}^2+c_1{\mathsf{I}}\,{\Omega}(c_1Nr\cdot e)\,{\omega}'(c_1{\mathsf{I}}r\cdot \hat p)\,{\kappa}(r/{\ell})\,\hat p+{\ell}^{-1}{\Omega}(c_1Nr\cdot e)\,{\omega}_{{\mathsf{I}}}(r)\,(\nabla {\kappa})(r/{\ell}) .
\end{equation}
On the undamped range we put ${\Theta}_p:=1$. On the damped range, where ${\mathsf{I}}=N$, the multiplier is $a{\Theta}_p$ with the \emph{damping factor}
\begin{equation}\label{s8:Theta}
  {\Theta}_p(t,x):=\Big(1+\frac{\mathfrak{n}_p(t,x)}{{\eta}}\Big)^{-2},\qquad\mathfrak{n}_p(t,x):=\int k_p(x-z)\big(|f_p|^2+|\tilde f_p|^2\big)(t,z)\,dz ,
\end{equation}
\[
  k_p(q):={\omega}\big(c_2Nq\cdot \hat p\big)\,{\kappa}(q/{\mathsf{R}}),\qquad0<c_2\le c_1 .
\]
The \emph{local mass} $\mathfrak{n}_p(t,x)$ is the mass of the two waves in a rectangle around $x$ of length $N^{-1}$ along the direction of motion and of width ${\mathsf{R}}$ across it. The factor ${\Theta}_p$ is close to one where the local mass is small compared with ${\eta}$ and decays where it is large. We write $g_{\eta}(s)=(1+s/{\eta})^{-2}$, so that ${\Theta}_p=g_{\eta}(\mathfrak{n}_p)$, and omit the index $p$.

\begin{lemma}[Properties of the damping factor]\label{s8:lem:Theta}
On the damped range, for $K\ge K_0(c_2)$ and with constants independent of $c_2$:
\begin{enumerate}
\item[(i)] $|\nabla \mathfrak{n}|\le Cc_2N(\mathfrak{n}+{\eta})$, $|\nabla {\Theta}^{1/2}|\le Cc_2N{\Theta}^{1/2}$, and ${\Theta}(x')^{1/2}\le C\langle N(x-x')\rangle ^4{\Theta}(x)^{1/2}$.
\item[(ii)] ${\Theta}\,\mathfrak{n}\le {\eta}/4$, $|g_{\eta}'(\mathfrak{n})|\,(\mathfrak{n}+{\eta})\le 2$ and $|\nabla  g_{\eta}'(\mathfrak{n})|\,(\mathfrak{n}+{\eta})\lesssim N$.
\item[(iii)] For $|{\zeta}|,|{\zeta}'|\le 1$, $h=f_p$ or $\tilde f_p$, and all $x$,
\[
  \int _{\{|x-y|\le 1\}}{\omega}\big(c_1N(x-y)\cdot \hat p\big)\,\big|h\big(y+\tfrac{\zeta}2\big)\big|\,\big|h\big(y+\tfrac{{\zeta}'}2\big)\big|\,dy\le C\langle N{\zeta}\rangle ^4\langle N{\zeta}'\rangle ^4\,\mathfrak{n}(t,x) .
\]
\item[(iv)] For $|{\zeta}|,|{\zeta}'|\le 1$, $h=f_p$ or $\tilde f_p$, all $y$ and all integers $i$, on the strip $\sum _i(y)=\{x:|x-y|\le 1,\ i\le N(x-y)\cdot \hat p<i+1\}$,
\[
  \int _{\sum _i(y)}{\Theta}(t,x)\,\big|h\big(x-\tfrac{\zeta}2\big)\big|\,\big|h\big(x-\tfrac{{\zeta}'}2\big)\big|\,dx\le C\langle N{\zeta}\rangle ^4\langle N{\zeta}'\rangle ^4\,{\eta} .
\]
\end{enumerate}
\end{lemma}
\begin{proof}
(i) $\nabla  k_p=c_2N\,{\omega}'(c_2Nq\cdot \hat p){\kappa}(q/{\mathsf{R}})\hat p+{\mathsf{R}}^{-1}{\omega}(c_2Nq\cdot \hat p)(\nabla {\kappa})(q/{\mathsf{R}})$. Since $|{\omega}'|\le 2{\omega}$, the first term is at most $2c_2Nk_p$. The second is at most $C/{\mathsf{R}}$ and is integrated against a density of total mass ${\mathfrak{m}}_p\lesssim 1$. Finally ${\mathsf{R}}^{-1}=N/{\mathsf{L}}^2\le c_2N{\eta}$ for large $K$ by \eqref{s8:range}. This gives the bound for $\nabla \mathfrak{n}$, and $|\nabla {\Theta}^{1/2}|={\Theta}^{1/2}|\nabla \mathfrak{n}|/(\mathfrak{n}+{\eta})$. For the last statement, $k_p(x-z)\le C\langle N(x-x')\rangle ^4k_p(x'-z)+C|x-x'|/{\mathsf{R}}$, hence $\mathfrak{n}(x)\le C\langle N(x-x')\rangle ^4\mathfrak{n}(x')+CN|x-x'|{\eta}$ and ${\eta}+\mathfrak{n}(x)\le C\langle N(x-x')\rangle ^4({\eta}+\mathfrak{n}(x'))$, which is the claim because ${\Theta}^{1/2}={\eta}/({\eta}+\mathfrak{n})$.

(ii) We have $s(1+s/{\eta})^{-2}\le {\eta}/4$. Next, $g_{\eta}'(s)=-\frac2{\eta}(1+s/{\eta})^{-3}$, so $|g_{\eta}'(s)|(s+{\eta})\le 2$. Finally $|g_{\eta}''(s)|\le 6(s+{\eta})^{-2}$, so $|\nabla  g_{\eta}'(\mathfrak{n})|\le 6|\nabla \mathfrak{n}|(\mathfrak{n}+{\eta})^{-2}\lesssim N(\mathfrak{n}+{\eta})^{-1}$ by (i).

(iii) By $2|h(y_1)h(y_2)|\le |h(y_1)|^2+|h(y_2)|^2$ it suffices to consider $|h(y+\frac{\zeta}2)|^2$. Put $\tilde y=y+\frac{\zeta}2$. Then ${\omega}(c_1N(x-y)\cdot \hat p)\le C\langle N{\zeta}\rangle ^4{\omega}(c_2N(x-\tilde y)\cdot \hat p)$ because $c_2\le c_1$, and $|x-\tilde y|\le \frac32\le \frac12{\mathsf{R}}$, so ${\kappa}((x-\tilde y)/{\mathsf{R}})=1$ and the integrand is at most $C\langle N{\zeta}\rangle ^4k_p(x-\tilde y)|h(\tilde y)|^2$.

(iv) Let $\tilde x\in \sum _i(y)$. For every $x\in \sum _i(y)$ the point $x_1=x-\frac{\zeta}2$ satisfies $|(\tilde x-x_1)\cdot \hat p|\le N^{-1}+|{\zeta}|$ and $|\tilde x-x_1|\le 3\le \frac12{\mathsf{R}}$, so $k_p(\tilde x-x_1)\ge c\langle N{\zeta}\rangle ^{-4}$. Hence the mass $\int _{\sum _i(y)}(|h(x-\frac{\zeta}2)|^2+|h(x-\frac{{\zeta}'}2)|^2)dx$ is at most $C\langle N{\zeta}\rangle ^4\langle N{\zeta}'\rangle ^4\mathfrak{n}(t,\tilde x)$ for \emph{every} $\tilde x$ of the strip. Therefore the left side is at most $C\langle N{\zeta}\rangle ^4\langle N{\zeta}'\rangle ^4\sup_{\tilde x}{\Theta}(\tilde x)\mathfrak{n}(\tilde x)$, and we conclude by (ii).
\end{proof}
The use of (iii) and (iv) is the following. In an integral over $x$ and $y$ that contains the weight ${\Theta}(x)a(r)$ and two translates of each wave, the integration over one of the two variables produces at most $C{\eta}$ instead of the mass ${\mathfrak{m}}_p$: by (iii) and ${\Theta}\mathfrak{n}\le {\eta}/4$ if one integrates in $y$, and by (iv), summed over the strips with the weight ${\omega}_{{\mathsf{I}}}\lesssim (1+|i|)^{-4}$, if one integrates in $x$. The damping thus gains the factor ${\eta}$ in every term in which the multiplier is not differentiated.

\subsubsection{The identity}
By \eqref{s8:eq},
\[
  \I\pa_tY=-(\Delta^x_G+\Delta^y_G)Y-\big[P^r_N,\Delta^x_G+\Delta^y_G\big]{\Psi}_p+P^r_N\big({\mathcal{S}}_p\otimes \tilde f_p+f_p\otimes \tilde{{\mathcal{S}}}_p\big) .
\]
We differentiate $\sum_p\langle Y,a{\Theta}Y\rangle $ in time and integrate over $[0,T]$. For a real function $b$, as in step (4) of Section~\ref{s8:ss:long}, $2\Im\langle -\Delta_GY,bY\rangle =\I\langle [D\cdot GD,b]Y,Y\rangle =2\Re\int \nabla  b\cdot GDY\,\overline Y$. With $b=a{\Theta}$, $\nabla _xb={\Theta}\nabla _ra+a\nabla _x{\Theta}$, $\nabla _yb=-{\Theta}\nabla _ra$, and
\[
  G(x)D_x-G(y)D_y=\big(G(x)+G(y)\big)D_r+\tfrac12\big(G(x)-G(y)\big)D_c ,
\]
we obtain, inserting \eqref{s8:grada},
\begin{equation}\label{s8:angid}
  \Big[\sum_p\langle Y,a{\Theta}Y\rangle \Big]_{t=0}^{t=T}=\mathrm{(A_{pr})}+\mathrm{(A_{src})}+\mathrm{(A_{frc})}+\mathrm{(A_{ctr})}+\mathrm{(A_{cut})}+\mathrm{(A_{var})}+\mathrm{(A_{dmp})} ,
\end{equation}
where all terms are summed over the list and integrated over $[0,T]\times {\mathbb{R}}^2\times {\mathbb{R}}^2$:
\begin{align*}
  \mathrm{(A_{pr})}&=2c_1N\,\Re\int {\Theta}{\varpi}^2\,e\cdot (G(x)+G(y))D_rY\,\overline Y&&\text{(principal term)},\\
  \mathrm{(A_{src})}&=2\,\Im\int P^r_N\big({\mathcal{S}}_p\otimes \tilde f_p+f_p\otimes \tilde{{\mathcal{S}}}_p\big)\,a{\Theta}\,\overline Y&&\text{(sources)},\\
  \mathrm{(A_{frc})}&=-2\,\Im\int \big[P^r_N,\Delta^x_G+\Delta^y_G\big]{\Psi}_p\;a{\Theta}\,\overline Y&&\text{(force)},\\
  \mathrm{(A_{ctr})}&=\Re\int {\Theta}\,\nabla _ra\cdot (G(x)-G(y))D_cY\,\overline Y&&\text{(centre)},\\
  \mathrm{(A_{cut})}&=\frac2{\ell}\Re\int {\Theta}{\Omega}\,{\omega}_{{\mathsf{I}}}\,(\nabla {\kappa})(r/{\ell})\cdot (G(x)+G(y))D_rY\,\overline Y&&\text{(cutoff)},\\
  \mathrm{(A_{var})}&=2c_1{\mathsf{I}}\,\Re\int {\Theta}{\Omega}\,{\omega}'{\kappa}\;\hat p\cdot (G(x)+G(y))D_rY\,\overline Y&&\text{(variation)},\\
  \mathrm{(A_{dmp})}&=\int a\,\pa_t{\Theta}\,|Y|^2+2\,\Re\int a\,\nabla _x{\Theta}\cdot G(x)D_xY\,\overline Y&&\text{(damping)}.
\end{align*}
In $\mathrm{(A_{var})}$ the arguments are ${\Omega}(c_1Nr\cdot e)$, ${\omega}'(c_1{\mathsf{I}}r\cdot \hat p)$, ${\kappa}(r/{\ell})$. The seven terms are: the principal term; the sources; the force, that is the commutator of the projection with the metric; the derivative in the centre; the cutoff at $|r|={\ell}$; the variation along the slab; the derivatives of ${\Theta}$.
The left side of \eqref{s8:angid} is bounded by $2\sup_t\sum_p\|Y_p\|^2\lesssim 1$. The term $\mathrm{(A_{var})}$ is estimated in Section~\ref{s8:ss:var} and $\mathrm{(A_{dmp})}$, which is absent on the undamped range, in Section~\ref{s8:ss:damping}. The other terms are estimated now. We use repeatedly that $Y$ and $K^{-1}DY$ are averages of translates of ${\Psi}_p$, $K^{-1}D{\Psi}_p$ with kernels of the form $k_N$, and that $|K^{-1}D{\Psi}_p(x,y)|\lesssim Z_p(x)\tilde Z_p(y)$, where $\tilde Z_p$ is $Z_p$ for $\tilde f_p$. The shifts ${\zeta},{\zeta}'$ of the two kernels are kept fixed until a hypothesis has been applied, and are integrated at the end.

\subsubsection{Positivity}
The following elementary lemma is used here and again in Section~\ref{s9}.
\begin{lemma}[Positivity of a weighted relative flux]\label{s8:lem:positive}
Let $\mathfrak{X}$ be a measure space, $N\ge 1$, $e$ a unit vector, and let $Y\in L^2(\mathfrak{X}\times {\mathbb{R}}^2_r)$ have a Fourier transform in $r$ supported in $\{|{\zeta}|\le 2N,\ {\zeta}\cdot e\ge N/4\}$. Let $\mathrm{w}$ be a bounded real function on $\mathfrak{X}\times {\mathbb{R}}^2$. Fix a smooth real function $\mathrm{q}$ on ${\mathbb{R}}^2$ with $\mathrm{q}({\zeta})=e\cdot {\zeta}$ on $\{|{\zeta}|\le 2,{\zeta}\cdot e\ge \frac14\}$, $\mathrm{q}\ge \frac18$, $\mathrm{q}=\frac18$ outside a compact set, and $\mathrm{m}_{\beta}({\zeta})={\zeta}_{\beta}\tilde{\chi}({\zeta})$ with $\tilde{\chi}\in C_c^\infty$ equal to one on $\{|{\zeta}|\le 2\}$. Suppose that
\begin{equation}\label{s8:commhyp}
  \big\|[\mathrm{w},\mathrm{m}(D_r/N)]Y\big\|\le {\theta}_*\|\mathrm{w}Y\|+E_*\qquad\text{for }\mathrm{m}\in \{\mathrm{q}-\tfrac18,\mathrm{m}_1,\mathrm{m}_2\},
\end{equation}
with ${\theta}_*\le \frac1{32}$. Then, with norms and inner products in $L^2(\mathfrak{X}\times {\mathbb{R}}^2)$,
\begin{equation}\label{s8:positive}
  \Re\langle e\cdot D_rY,\mathrm{w}^2Y\rangle \ge \frac N{16}\|\mathrm{w}Y\|^2-8NE_*^2,\qquad\|\mathrm{w}D_rY\|\le CN\|\mathrm{w}Y\|+2NE_* .
\end{equation}
\end{lemma}
\begin{proof}
On the spectrum of $Y$ we have $e\cdot D_rY=N\mathrm{q}(D_r/N)Y$ and $D_{r,{\beta}}Y=N\mathrm{m}_{\beta}(D_r/N)Y$. Hence $\mathrm{w}D_{r,{\beta}}Y=N\mathrm{m}_{\beta}(D_r/N)(\mathrm{w}Y)+N[\mathrm{w},\mathrm{m}_{\beta}(D_r/N)]Y$, which gives the second bound. For the first,
\begin{align*}
  \Re\langle e\cdot D_rY,\mathrm{w}^2Y\rangle &=N\langle \mathrm{q}(D_r/N)\mathrm{w}Y,\mathrm{w}Y\rangle +N\,\Re\langle [\mathrm{w},\mathrm{q}(D_r/N)]Y,\mathrm{w}Y\rangle \\
  &\ge \frac N8\|\mathrm{w}Y\|^2-N\|\mathrm{w}Y\|\big({\theta}_*\|\mathrm{w}Y\|+E_*\big) ,
\end{align*}
by Plancherel's theorem and $\mathrm{q}\ge \frac18$, and $N\|\mathrm{w}Y\|E_*\le \frac N{32}\|\mathrm{w}Y\|^2+8NE_*^2$.
\end{proof}

We apply the lemma with $\mathfrak{X}$ the space of the variables $(t,p,c)$ and $\mathrm{w}={\Theta}^{1/2}{\varpi}$, considered as a function of $r$ at fixed $(t,p,c)$, where $x=c+\frac r2$. Write ${\varpi}={\varpi}_0\,{\kappa}_0(r/{\ell})$ with ${\varpi}_0=({\omega}_1(c_1Nr\cdot e){\omega}_{{\mathsf{I}}}(r))^{1/2}$. Since ${\mathsf{I}}\le N$, $|\nabla \log{\varpi}_0|\le Cc_1N$, and by Lemma~\ref{s8:lem:Theta}(i) the function ${\Theta}^{1/2}{\varpi}_0$ has logarithmic gradient in $r$ at most $C(c_1+c_2)N$ and changes by at most the factor $C\langle N{\zeta}\rangle ^8$ under a shift ${\zeta}$ of $r$. The difference ${\kappa}_0(r/{\ell})-{\kappa}_0((r-{\zeta})/{\ell})$ is at most $C|{\zeta}|/{\ell}$ and vanishes unless $|r-{\zeta}|\le 2$ (for $|{\zeta}|\le 1$). Hence, for $|{\zeta}|\le 1$,
\[
  |\mathrm{w}(r)-\mathrm{w}(r-{\zeta})|\le C\langle N{\zeta}\rangle ^8|{\zeta}|\Big((c_1+c_2)N\,\mathrm{w}(r-{\zeta})+{\ell}^{-1}\mathbf{1}_{\{|r-{\zeta}|\le 2\}}{\omega}_{{\mathsf{I}}}(r-{\zeta})^{1/2}\Big) .
\]
For a multiplier $\mathrm{m}(D_r/N)$ with Schwartz kernel $k_N$ we have
\[
  [\mathrm{w},\mathrm{m}(D_r/N)]Y(r)=\int k_N({\zeta})\big(\mathrm{w}(r)-\mathrm{w}(r-{\zeta})\big)Y(r-{\zeta})\,d{\zeta} .
\]
Inserting the last bound for $|{\zeta}|\le 1$, and $0\le \mathrm{w}\le 1$ for $|{\zeta}|>1$, we obtain \eqref{s8:commhyp} with
\[
  {\theta}_*=C(c_1+c_2),\qquad E_*=\frac C{N{\ell}}\Big(\big\|\mathbf{1}_{\{|r|\le 2\}}{\omega}_{{\mathsf{I}}}^{1/2}Y\big\|_{\ell^2L^2}+N^{-10}\|Y\|_{\ell^2L^2}\Big)\lesssim \frac1{N{\ell}}\Big(\frac{{\mathsf{L}}}{{\mathsf{I}}}\Big)^{1/2} ,
\]
where the last step is Proposition~\ref{s8:prop:long} and Corollary~\ref{s8:cor:long}(b) (the slab norm with $c_1{\mathsf{I}}$ is bounded by a constant times the one with ${\mathsf{I}}$). We fix $c_1$ and $c_2\le c_1$ so small that ${\theta}_*\le \frac1{32}$ and that Lemmas~\ref{s8:lem:pos} and \ref{s8:lem:Theta} apply. Then \eqref{s8:positive} and $\|G-I_2\|_{L^\infty}\le c_0$ give
\begin{equation}\label{s8:Apr}
  \mathrm{(A_{pr})}\ge 4c_1N\Big(\frac N{16}-Cc_0N\Big)\|{\Theta}^{1/2}{\varpi}Y\|_{\ell^2L^2}^2-CN^2E_*^2\ge c\,N^2\|{\Theta}^{1/2}{\varpi}Y\|_{\ell^2L^2}^2-\frac C{{\ell}^2}\frac{{\mathsf{L}}}{{\mathsf{I}}} ,
\end{equation}
if $c_0$ is small compared with an absolute constant. Note that ${\ell}^{-2}\le N/{\ell}$.

\subsubsection{The terms $\mathrm{(A_{src})}$, $\mathrm{(A_{ctr})}$, $\mathrm{(A_{cut})}$}
\emph{Sources.} Since $|a{\Theta}|\le 1$, writing out the two kernels and integrating in $y$ we get
\[
  |\mathrm{(A_{src})}|\lesssim \sup_{z}\sum_p\int _0^T{\mathfrak{m}}_p\int \big(|{\mathcal{S}}_p(x)||f_p(x+z)|+|\tilde{{\mathcal{S}}}_p(x)||\tilde f_p(x+z)|\big)dxdt\lesssim K^{2/5}
\]
by (H7).

\emph{Derivative in the centre.} On the support of $a$ we have $|r|\le {\ell}$, so $|G(x)-G(y)|\lesssim {\ell}({\mathfrak{a}}(x)+{\mathfrak{a}}(y))$ by \eqref{s8:twopoint}. In addition, $|\nabla _ra|\lesssim N$ by \eqref{s8:grada}, \eqref{s8:range}, and $D_cY$ is of size $K$. Hence the integrand is at most $CN{\ell}\,K({\mathfrak{a}}(x)+{\mathfrak{a}}(y))|K^{-1}D_cY||Y|$, and (H2) gives $|\mathrm{(A_{ctr})}|\lesssim N{\ell}$.

\emph{Cutoff.} The integrand is supported in $\{{\ell}/2\le |r|\le {\ell}\}\subset \{|r|\le 1\}$ and bounded by $C{\ell}^{-1}{\omega}_{{\mathsf{I}}}|D_rY||Y|$. By the Cauchy--Schwarz inequality, Proposition~\ref{s8:prop:long} and Corollary~\ref{s8:cor:long}(b),
\begin{equation}\label{s8:Acut}
  |\mathrm{(A_{cut})}|\lesssim {\ell}^{-1}\|D_rY\|_{{\mathsf{I}},1}\|Y\|_{{\mathsf{I}},1}\lesssim \frac N{\ell}\,\frac{{\mathsf{L}}}{{\mathsf{I}}} .
\end{equation}
\emph{This term is at the budget when ${\mathsf{S}}\simeq1$, with a pure constant}: $(N/{\ell})({\mathsf{L}}/{\mathsf{I}})$ equals ${\mathsf{I}}_0{\mathsf{L}}\,{\mathsf{S}}^{-1/4}=K^{t_c}{\mathsf{S}}^{-1/4}$ on the damped range and $(N/{\mathsf{N}}_1){\mathsf{I}}_0{\mathsf{L}}\,{\mathsf{S}}^{-13/10}=K^{t_c}{\mathsf{S}}^{-3/10}$ on the undamped range.

\subsubsection{The force}
\begin{lemma}[Force]\label{s8:lem:force}
On the undamped range $|\mathrm{(A_{frc})}|\lesssim 1+\frac KN{\ell}^{t_c}=1+K^{t_c}{\mathsf{S}}^{\frac75t_c-1}$. On the damped range
\[
  |\mathrm{(A_{frc})}|\lesssim 1+\frac KN{\ell}^{t_c}\Big({\eta}+\frac {\mathsf{B}}K\Big)\lesssim K^{t_c}{\mathsf{S}}^{\frac{t_c}4-\frac12} .
\]
\end{lemma}
\emph{Idea.} The commutator of $P^r_N$ with the operator is an average over the shift ${\zeta}$, $|{\zeta}|\sim N^{-1}$, of the differences of the metric at shifted points. Most of its terms contain one relative derivative, which is of size $N$ and compensates the smallness $|{\zeta}|$ of the shift, and they cost $\sum_M{\beta}_M\lesssim 1$. In the remaining term both derivatives are of size $K$ and the metric enters through the \emph{second} difference $G(x-\frac{\zeta}2)-G(x)+G(y+\frac{\zeta}2)-G(y)$. This is the force that the metric exerts on the relative motion of the two waves. For the part of the metric at frequency $M$ and for $|r|\le {\ell}$ the second difference gains $\min(1,M{\ell})$ over the first, and (H5) gives $M^{-t_c}$. The damping gains a further factor ${\eta}$.
\begin{proof}
Let ${\Psi}^{\zeta}(x,y):={\Psi}_p(x-\frac{\zeta}2,y+\frac{\zeta}2)$ and ${\delta}_x:=G(x-\frac{\zeta}2)-G(x)$, ${\delta}_y:=G(y+\frac{\zeta}2)-G(y)$. By \eqref{s8:PN}, $-[P^r_N,\Delta^x_G]{\Psi}_p=\int k_N({\zeta})D_x\cdot ({\delta}_xD_x{\Psi}^{\zeta})d{\zeta}$, and similarly in $y$, so that after an integration by parts
\begin{equation}\label{s8:frc}
  \mathrm{(A_{frc})}=2\,\Im\int k_N({\zeta})\Big({\delta}_xD_x{\Psi}^{\zeta}\cdot \overline{D_x(a{\Theta}Y)}+{\delta}_yD_y{\Psi}^{\zeta}\cdot \overline{D_y(a{\Theta}Y)}\Big)d{\zeta} ,
\end{equation}
where ${\delta}\,u\cdot \overline v:={\delta}^{{\alpha}{\beta}}u_{\beta}\overline{v_{\alpha}}$. Decompose $G-I_2=\sum_MG_M$, $G_M=\dot P_m(G-I_2)$, accordingly ${\delta}_x=\sum_M{\delta}_x^M$, and let $A_M:={\mathcal{K}}_M*|\pa G_M|$. Since $\pa G_M$ and $\pa^2G_M$ are reproduced by convolution with Schwartz functions at the scale $M^{-1}$,
\begin{align}
  &|{\delta}^M_x|\lesssim |{\zeta}|\int _0^1A_M\big(x-\tfrac{{\theta}{\zeta}}2\big)d{\theta},\qquad|\pa_{\zeta}{\delta}_x^M|\lesssim A_M\big(x-\tfrac{\zeta}2\big),\label{s8:d1}\\
  &|{\delta}^M_x+{\delta}^M_y|\lesssim |{\zeta}|\min\big(1,M(|r|+|{\zeta}|)\big)\int _0^1\Big(A_M\big(x-\tfrac{{\theta}{\zeta}}2\big)+A_M\big(y+\tfrac{{\theta}{\zeta}}2\big)\Big)d{\theta} .\label{s8:d2}
\end{align}
For \eqref{s8:d2} write ${\delta}_x^M+{\delta}_y^M=-\frac12\int _0^1{\zeta}\cdot (\nabla  G_M(u)-\nabla  G_M(u'))d{\theta}$ with $u=x-\frac{{\theta}{\zeta}}2$, $u'=y+\frac{{\theta}{\zeta}}2$, $|u-u'|\le |r|+|{\zeta}|$, and argue as in the proof of Lemma~\ref{s3:lem:endpoint}: if $M|u-u'|\le 1$ the difference of the reproducing kernels at $u$ and $u'$ is at most $CM|u-u'|{\mathcal{K}}_M(u-\cdot )$, otherwise we bound the two terms separately. By (H5), $2ab\le a^2+b^2$ and a translation, for all fixed $z,z_1,z_2$
\begin{equation}\label{s8:H5use}
  \sum_p\int _0^T\!\!\int K\,A_M(x+z)\,Z_p(x+z_1)\,Z_p(x+z_2)\,dxdt\le {\beta}_M,\qquad\sum_M{\beta}_M\lesssim 1,
\end{equation}
and the same for $\tilde Z_p$. We now distribute the derivatives in \eqref{s8:frc}.

\emph{Terms with a derivative on $a{\Theta}$.} $|\nabla _{x,y}(a{\Theta})|\lesssim N$ by \eqref{s8:grada} and Lemma~\ref{s8:lem:Theta}(i). The integrand is at most $C|{\delta}|\,|D{\Psi}^{\zeta}|\,N|Y|$. By \eqref{s8:d1}, \eqref{s8:H5use} and $\int |k_N({\zeta})|N|{\zeta}|d{\zeta}\lesssim 1$ these terms cost $\sum_M{\beta}_M\lesssim 1$.

\emph{Single differences.} In the remaining terms $a{\Theta}$ is a factor and we write
\[
  {\delta}_xD_x{\Psi}^{\zeta}\cdot \overline{D_xY}+{\delta}_yD_y{\Psi}^{\zeta}\cdot \overline{D_yY}={\delta}_x\Big(D_x{\Psi}^{\zeta}\cdot \overline{D_xY}-D_y{\Psi}^{\zeta}\cdot \overline{D_yY}\Big)+({\delta}_x+{\delta}_y)D_y{\Psi}^{\zeta}\cdot \overline{D_yY} .
\]
With $D_x=\frac12D_c+D_r$, $D_y=\frac12D_c-D_r$ the first bracket equals $D_c{\Psi}^{\zeta}\cdot \overline{D_rY}+D_r{\Psi}^{\zeta}\cdot \overline{D_cY}$: it contains exactly one relative derivative. In $D_c{\Psi}^{\zeta}\cdot \overline{D_rY}$ the relative derivative costs $N$ and we conclude as before. In $D_r{\Psi}^{\zeta}\cdot \overline{D_cY}$ we use $D_r{\Psi}^{\zeta}=\I\pa_{\zeta}{\Psi}^{\zeta}$ and integrate by parts in ${\zeta}$: the derivative falls on $k_N({\zeta})$, which costs $N$, or on ${\delta}_x$, where the second bound of \eqref{s8:d1} applies. Here $a$, ${\Theta}$ and $Y$ do not depend on ${\zeta}$. In both cases the cost is $\sum_M{\beta}_M\lesssim 1$.

\emph{The double difference.} Write $D_y=p+D_{p,y}$ in both factors of $({\delta}_x+{\delta}_y)D_y{\Psi}^{\zeta}\cdot \overline{D_yY}$. The main term is $({\delta}_x+{\delta}_y)p\cdot p\,{\Psi}^{\zeta}\,\overline Y$. Since $|r|\le {\ell}$ on the support of $a$ and $N{\ell}\ge 1$, we have $\min(1,M(|r|+|{\zeta}|))\lesssim \langle N{\zeta}\rangle \min(1,M{\ell})$, and by \eqref{s8:d2} the contribution of $G_M$ is at most
\begin{equation}\label{s8:dd}
  CK\min(1,M{\ell})\iint |k_N({\zeta})||k_N({\zeta}')|\,|{\zeta}|\langle N{\zeta}\rangle \,\mathfrak{G}_M({\zeta},{\zeta}')\,d{\zeta}d{\zeta}' ,
\end{equation}
where $\mathfrak{G}_M({\zeta},{\zeta}')$ is the supremum over $z\in {\mathbb{R}}^2$ of
\[
  \sum_p\int _0^T\!\!\iint K\big(A_M(x+z)+A_M(y+z)\big)\,{\Theta}(x)\,a(r)\,\big|{\Psi}_p\big(x-\tfrac{\zeta}2,y+\tfrac{\zeta}2\big)\big|\,\big|{\Psi}_p\big(x-\tfrac{{\zeta}'}2,y+\tfrac{{\zeta}'}2\big)\big|\,dxdydt .
\]
On the undamped range ${\Theta}a\le 1$. We integrate first in the variable on which the coefficient does not depend. Then \eqref{s8:H5use} gives $\mathfrak{G}_M\lesssim {\beta}_M$. On the damped range, where $a\le {\omega}(c_1Nr\cdot \hat p)\mathbf{1}_{\{|r|\le 1\}}$, the integration in that variable gives $C\langle N{\zeta}\rangle ^4\langle N{\zeta}'\rangle ^4{\eta}$ instead of ${\mathfrak{m}}_p$, by Lemma~\ref{s8:lem:Theta}(ii),(iii) for the coefficient at $x+z$ and by Lemma~\ref{s8:lem:Theta}(iv), summed over the strips, for the coefficient at $y+z$. Hence $\mathfrak{G}_M\lesssim \langle N{\zeta}\rangle ^4\langle N{\zeta}'\rangle ^4{\eta}\,{\beta}_M$. The latter bound was derived for shifts of length at most one. For a larger shift it follows from the undamped bound since $\eta\ge K^{-0.087}$ and $N\ge K^{0.286}$. The kernels absorb the polynomial factors and $\int |k_N||{\zeta}|\lesssim N^{-1}$. In the terms with at least one $D_{p,y}$ a factor $K$ is replaced by ${\mathsf{B}}$, and there we do not use the damping. Altogether the double difference costs
\[
  \frac KN\Big({\mathfrak{f}}+\frac {\mathsf{B}}K\Big)\sum_M\min(1,M{\ell})\,{\beta}_M\lesssim \frac KN\Big({\mathfrak{f}}+\frac {\mathsf{B}}K\Big){\ell}^{t_c},\qquad{\mathfrak{f}}=1\text{ (undamped)},\quad{\mathfrak{f}}={\eta}\text{ (damped)} .
\]
The sum over $M$ consists of three geometric series, $\sum_{M\le 1}M{\ell}{\beta}_M\lesssim {\ell}$, $\sum_{1<M\le {\ell}^{-1}}{\ell}M^{1-t_c}\lesssim {\ell}^{t_c}$ and $\sum_{M>{\ell}^{-1}}M^{-t_c}\lesssim {\ell}^{t_c}$, because $0<t_c<1$. There is no logarithm.

Finally we insert the parameters. On the undamped range $\frac KN{\ell}^{t_c}=\frac{K{\mathsf{I}}_0^{-t_c}}{{\mathsf{N}}_1}\frac{{\mathsf{N}}_1}N{\mathsf{S}}^{\frac75t_c}=K^{t_c}{\mathsf{S}}^{\frac75t_c-1}$ by \eqref{s8:ident}. On the damped range ${\mathsf{B}}/K=K^{-2/5}\le {\eta}$ and $\frac KN{\ell}^{t_c}{\eta}=\frac{K{\mathsf{I}}_0^{-t_c}}{{\mathsf{N}}_1}{\mathsf{S}}^{\frac{t_c}4-\frac12}=K^{t_c}{\mathsf{S}}^{\frac{t_c}4-\frac12}$.
\end{proof}
\emph{The force is at the budget when ${\mathsf{S}}\simeq1$, with the constant of} (H5): its exponents in ${\mathsf{S}}$ are $\frac75t_c-1=-0.318\ldots$ and $\frac{t_c}4-\frac12=-0.378\ldots$, both below $-\frac1{20}$. Without the damping the force would be $K^{t_c}({\mathsf{N}}_1/N){\mathsf{S}}^{t_c/4}$ on the damped range, which exceeds the budget by the factor ${\mathsf{N}}_1/N$.

\subsection{The variation estimate}\label{s8:ss:var}
The term $\mathrm{(A_{var})}$ arises because the multiplier is localized to the slab $\{|r\cdot \hat p|\lesssim {\mathsf{I}}^{-1}\}$, and the pair moves across this slab. It contains the derivative of $Y$ in the direction of motion, which by Lemma~\ref{s8:lem:point}(v) is the relative generator ${\mathcal{T}}$. This is the quantity that the spectral decomposition of Section~\ref{s8:ss:group} controls.

\begin{lemma}[Variation estimate]\label{s8:lem:var}
For every ${\epsilon}>0$,
\begin{equation}\label{s8:var}
  |\mathrm{(A_{var})}|\le {\epsilon}N^2\|{\Theta}^{1/2}{\varpi}Y\|_{\ell^2L^2}^2+C_{\epsilon}\Big(\sqrt{{\mathsf{I}}{\mathsf{L}}^3}+(1+\log K)^2{\mathsf{L}}^2+N{\ell}\Big) .
\end{equation}
\end{lemma}
Here $\sqrt{{\mathsf{I}}{\mathsf{L}}^3}=K^{t_c}({\mathsf{I}}/{\mathsf{N}}_1)^{1/2}$ by \eqref{s8:ident}. On the damped range this is $K^{t_c}(N/{\mathsf{N}}_1)^{1/2}\le K^{t_c}{\mathsf{S}}^{-1/2}$. On the undamped range it is exactly $K^{t_c}{\mathsf{S}}^{-1/20}$: \emph{this is the term that fixes the exponent $\frac1{20}$ in \eqref{s8:E2}. It is at the budget with a pure constant}. The logarithm multiplies ${\mathsf{L}}^2=K^{2/5}$ only.

\subsubsection*{Idea of the proof} We split $Y=X+Z$, where $X$ is the part of the pair with $|{\mathcal{T}}|\lesssim {\mathsf{I}}$ and $Z$ the part with $|{\mathcal{T}}|\gtrsim {\mathsf{I}}$. On $X$ the operator ${\mathcal{T}}$ is of size ${\mathsf{I}}$ (in the precise sense of \eqref{s8:low}). The part $Z$ is small in the slab, of size ${\mathsf{L}}/{\mathsf{I}}$ instead of $({\mathsf{L}}/{\mathsf{I}})^{1/2}$.

In the pairing $\langle {\mathcal{T}}Y,a_\parallel Y\rangle $ we always let ${\mathcal{T}}$ act on the factor with the lower spectral scale, moving it across the multiplier if necessary. This produces the commutator $[{\mathcal{T}},a_\parallel]$, a multiplication by the derivative of $a_\parallel$ along the relative motion. The only dangerous part of this derivative is the one that falls on the step function ${\Omega}(c_1Nr\cdot e)$: it is of size $N$, but it is concentrated where $|r\cdot e|\lesssim N^{-1}$ and it carries the factor $({\mathbf{v}}(x)+{\mathbf{v}}(y))\cdot e$, the speed at which the pair crosses this set. Against $Y$ it is absorbed by the principal term. Between two pieces of $Z$ it is integrated along the orbits (Lemma~\ref{s8:lem:orbit}).

\subsubsection{Reduction to the relative generator}
In $\mathrm{(A_{var})}$ we write $(G(x)+G(y))D_r=G(x)D_x-G(y)D_y-\frac12(G(x)-G(y))D_c$. The last term is estimated as $\mathrm{(A_{ctr})}$ and costs ${\mathsf{I}}{\ell}\le N{\ell}$. By \eqref{s8:T} and \eqref{s8:vD}, $\frac K{|p|}{\mathcal{T}}_p=\hat p\cdot G'D_p-\frac{\I K}{2|p|}\mathrm{div}\,{\mathbf{v}}+\frac12\hat p\cdot Gp$, while $\hat p\cdot GD=\hat p\cdot GD_p+\hat p\cdot Gp$; hence
\begin{align*}
  \hat p\cdot \big(G(x)D_x-G(y)D_y\big)Y={}&\frac K{|p|}{\mathcal{T}}Y+\hat p\cdot (G-G')(x)D_{p,x}Y-\hat p\cdot (G-G')(y)D_{p,y}Y\\
  &+\frac{\I K}{2|p|}\big(\mathrm{div}\,{\mathbf{v}}(x)-\mathrm{div}\,{\mathbf{v}}(y)\big)Y+\tfrac12\hat p\cdot \big(G(x)-G(y)\big)p\,Y .
\end{align*}
The multiplier in front is of size ${\mathsf{I}}$ and supported in $|r|\le {\ell}$. The terms with $G-G'$ cost ${\mathsf{I}}{\mathsf{B}}/(K{\mathsf{M}}')$, the divergences ${\mathsf{I}}/K$, and the potentials ${\mathsf{I}}{\ell}$ by \eqref{s8:twopoint}. In each case we use (H2). Therefore
\begin{equation}\label{s8:apar}
\begin{gathered}
  \mathrm{(A_{var})}=\sum_p\int _0^T\Re\langle {\mathcal{T}}Y,a_\parallel Y\rangle dt+O(1+N{\ell}),\\
  a_\parallel:=\frac{2K}{|p|}\,c_1{\mathsf{I}}\,{\Theta}\,{\Omega}(c_1Nr\cdot e)\,{\omega}'(c_1{\mathsf{I}}r\cdot \hat p)\,{\kappa}(r/{\ell}) .
\end{gathered}
\end{equation}
The function $a_\parallel$ is real. For a real function $d$ of $(x,y)$, $[{\mathcal{T}},d]=-\I\,\mathcal{V}d$ with $\mathcal{V}:={\mathbf{v}}(x)\cdot \nabla _x-{\mathbf{v}}(y)\cdot \nabla _y$. On functions of $r$ alone $\mathcal{V}=({\mathbf{v}}(x)+{\mathbf{v}}(y))\cdot \nabla _r$. Let
\[
  {\mathcal{E}}:=N\,{\Theta}\,{\varpi}^2\,\big|({\mathbf{v}}(x)+{\mathbf{v}}(y))\cdot e\big| .
\]
\begin{lemma}\label{s8:lem:apar}
$|a_\parallel|\lesssim {\mathsf{I}}\,{\omega}({\mathsf{I}}r\cdot \hat p)\mathbf{1}_{\{|r|\le 1\}}$ and $|\mathcal{V}a_\parallel|\lesssim {\mathsf{I}}^2{\omega}({\mathsf{I}}r\cdot \hat p)\mathbf{1}_{\{|r|\le 1\}}+{\mathsf{I}}\,{\mathcal{E}}$.
\end{lemma}
\begin{proof}
The first bound follows from $|{\omega}'|\le 2{\omega}$. For the second we apply $\mathcal{V}$ to each factor of $a_\parallel$. On ${\Omega}(c_1Nr\cdot e)$ it gives $c_1N{\omega}_1(c_1Nr\cdot e)({\mathbf{v}}(x)+{\mathbf{v}}(y))\cdot e$, and the product with the other factors is at most $C{\mathsf{I}}{\mathcal{E}}$. On ${\omega}'(c_1{\mathsf{I}}r\cdot \hat p)$ it gives a factor ${\mathsf{I}}$, and on ${\kappa}(r/{\ell})$ a factor ${\ell}^{-1}\le {\mathsf{I}}_0\le {\mathsf{I}}$. On ${\Theta}(t,x)$ it gives ${\mathbf{v}}(x)\cdot \nabla _x{\Theta}$, which vanishes on the undamped range and is at most $Cc_2N{\Theta}=Cc_2{\mathsf{I}}{\Theta}$ on the damped range by Lemma~\ref{s8:lem:Theta}(i).
\end{proof}
The last step of this proof is the reason why the local mass in \eqref{s8:Theta} is measured at the longitudinal scale $N^{-1}$ and not at a smaller one: the derivative of ${\Theta}$ along the motion has no factor ${\omega}_1(c_1Nr\cdot e)$ and can only be put in the first group, which requires that the frequency of the local mass does not exceed the frequency ${\mathsf{I}}$ of the slab. On the damped range the two are equal.

\subsubsection{Commuting ${\mathcal{T}}$ with the projection}
We call a \emph{short state} any of ${\Psi}_p$, ${\Psi}^\natural_{\le {\Lambda}}$, or a truncated annulus.
\begin{lemma}\label{s8:lem:TP}
Let $U$, $U'$ be short states and $d$ a function with $|d|\le {\mathsf{I}}\mathbf{1}_{\{|r|\le 1\}}$. Then
\[
  \sum_p\int _0^T\!\!\iint |d|\,\big|[{\mathcal{T}},P^r_N]U\big|\,\big(|P^r_NU'|+N^{-1}|D_rP^r_NU'|\big)\,dxdydt\lesssim {\mathsf{I}}K^{0.009}\big(N^{-1}+K^{-1}\big)\lesssim K^{0.009} ,
\]
and, for the part ${\mathcal{T}}'':=\frac12({\mathbf{v}}(x)-{\mathbf{v}}(y))\cdot (D_c-2p)+\mathrm{m}(x)-\mathrm{m}(y)$ of ${\mathcal{T}}$, where $\mathrm{m}=\frac{p\cdot Gp}{2K}-\frac{\I}2\mathrm{div}\,{\mathbf{v}}$,
\[
  \sum_p\int _0^T\!\!\iint |d|\,\big|{\mathcal{T}}''P^r_NU\big|\,|P^r_NU'|\,dxdydt\lesssim {\mathsf{I}}K^{0.009} .
\]
\end{lemma}
\begin{proof}
By \eqref{s8:vD}, ${\mathcal{T}}={\mathbf{v}}(x)\cdot D_{p,x}-{\mathbf{v}}(y)\cdot D_{p,y}+\mathrm{m}(x)-\mathrm{m}(y)$. Since $P^r_N$ commutes with derivatives, \eqref{s8:PN} gives
\begin{align*}
  [{\mathcal{T}},P^r_N]U=\int k_N({\zeta})\Big(&\big({\mathbf{v}}(x)-{\mathbf{v}}(x-\tfrac{\zeta}2)\big)\cdot (D_{p,x}U)^{\zeta}-\big({\mathbf{v}}(y)-{\mathbf{v}}(y+\tfrac{\zeta}2)\big)\cdot (D_{p,y}U)^{\zeta}\\
  &+\big(\mathrm{m}(x)-\mathrm{m}(x-\tfrac{\zeta}2)-\mathrm{m}(y)+\mathrm{m}(y+\tfrac{\zeta}2)\big)U^{\zeta}\Big)d{\zeta} .
\end{align*}
By \eqref{s8:twopoint} the differences of ${\mathbf{v}}$ and of $\frac{p\cdot Gp}{2K}$ are at most $|{\zeta}|$, respectively $K|{\zeta}|$, times the sum of ${\mathfrak{a}}$ at the two points. The divergences are at most ${\mathfrak{a}}$, without a gain from ${\zeta}$. The derivative $D_pU$ of a short state is bounded by $K^{1.009}$ times transported values of $Z_p$ (Lemma~\ref{s8:lem:point}(iii)). The second form of (R1), with the kernels of the short states, and $\int |k_N||{\zeta}|\lesssim N^{-1}$ give the first bound. The second is proved in the same way, with $|{\mathbf{v}}(x)-{\mathbf{v}}(y)|+K^{-1}|\mathrm{m}(x)-\mathrm{m}(y)|\lesssim {\mathfrak{a}}(x)+{\mathfrak{a}}(y)$ for $|r|\le 1$.
\end{proof}

\subsubsection{Variation along the orbits}
\begin{lemma}[Orbit variation]\label{s8:lem:orbit}
Let $N$ be in the undamped range, so that ${\Theta}=1$, and let $Y_{\Lambda}$ be a truncated annulus with ${\mathsf{I}}\le {\Lambda}\le N$. Then
\[
  \sum_p\int _0^T\!\!\iint {\mathcal{E}}\,|P^r_NY_{\Lambda}|^2\,dxdydt\lesssim \frac{{\mathsf{L}}^2}{{\mathsf{I}}} .
\]
\end{lemma}
The trivial bound, from ${\mathcal{E}}\lesssim N{\omega}({\mathsf{I}}r\cdot \hat p)\mathbf{1}_{\{|r|\le 1\}}$ and \eqref{s8:low}, is $N{\mathsf{L}}^2/({\mathsf{I}}{\Lambda})$. The lemma gains the factor ${\Lambda}/N$: along an orbit of the group, which is followed for a time ${\Lambda}^{-1}$, the weight $N{\omega}_1(c_1Nr\cdot e)$ times the speed in the direction $e$ integrates to a constant.
\begin{proof}
We may replace $Y_{\Lambda}$ by the exact annulus $({\phi}_++{\phi}_-)({\mathcal{T}}/{\Lambda}){\Psi}_p$, at the cost $O(K^{-90})$. By \eqref{s8:PN} and the Cauchy--Schwarz inequality it suffices to bound, uniformly in $|{\zeta}|\le 1$, the integral of ${\mathcal{E}}(x,y)\,|Y_{\Lambda}(x-\frac{\zeta}2,y+\frac{\zeta}2)|^2$ by $C\langle N{\zeta}\rangle ^{8}{\mathsf{L}}^2/{\mathsf{I}}$. The shifts $|{\zeta}|>1$ contribute $O(N^{-10})$. After the translation $(x,y)\mapsto(x+\frac{\zeta}2,y-\frac{\zeta}2)$ the weight is ${\mathcal{E}}(x+\frac{\zeta}2,y-\frac{\zeta}2)$. In it we replace the speed $({\mathbf{v}}(x+\frac{\zeta}2)+{\mathbf{v}}(y-\frac{\zeta}2))\cdot e$ by $({\mathbf{v}}(x)+{\mathbf{v}}(y))\cdot e$. By (H1) the error is at most $CK^{0.196}|{\zeta}|$, and it contributes at most $C\langle N{\zeta}\rangle ^5K^{0.196}\|Y_{\Lambda}\|_{{\mathsf{I}},2}^2\lesssim \langle N{\zeta}\rangle ^5K^{0.196}{\mathsf{L}}^2/({\mathsf{I}}{\Lambda})$, which is admissible because ${\Lambda}\ge {\mathsf{I}}_0\ge K^{0.196}$. We are left with the weight
\[
  {\mathcal{E}}_{\zeta}(x,y):=\mathbf{1}_{\{|r+{\zeta}|\le 1\}}\,{\omega}\big(c_1{\mathsf{I}}(r+{\zeta})\cdot \hat p\big)\,N\,{\omega}_1\big(c_1N(r+{\zeta})\cdot e\big)\,\big|({\mathbf{v}}(x)+{\mathbf{v}}(y))\cdot e\big| .
\]
We reproduce the annulus by a function of ${\mathcal{T}}/{\Lambda}$: $Y_{\Lambda}=\int \tilde k(s)e^{\I s{\mathcal{T}}}Y_{\Lambda}\,ds$ with $|\tilde k(s)|\le C_A{\Lambda}(1+{\Lambda}|s|)^{-A}$. By the Cauchy--Schwarz inequality in $s$, $|Y_{\Lambda}|^2\le C\int |\tilde k(s)||e^{\I s{\mathcal{T}}}Y_{\Lambda}|^2ds$, and by \eqref{s8:group} the change of variables $(x,y)\mapsto({\varphi}_s(x),{\varphi}_{-s}(y))$ cancels the Jacobian exactly and moves the weight to the point $({\varphi}_{-s}(x),{\varphi}_s(y))$. It suffices to show that for all $(x,y)$
\begin{equation}\label{s8:orbvar}
  \int |\tilde k(s)|\,{\mathcal{E}}_{\zeta}\big({\varphi}_{-s}(x),{\varphi}_s(y)\big)\,ds\le C{\Lambda}\langle N{\zeta}\rangle ^4{\omega}({\mathsf{I}}r\cdot \hat p)\mathbf{1}_{\{|r|\le 3\}}+CK^{-50} ,
\end{equation}
because then the integral in question is at most $C{\Lambda}\langle N{\zeta}\rangle ^4\|Y_{\Lambda}\|_{{\mathsf{I}},3}^2\lesssim \langle N{\zeta}\rangle ^4{\mathsf{L}}^2/{\mathsf{I}}$ by \eqref{s8:L1}. Let $r(s)={\varphi}_{-s}(x)-{\varphi}_s(y)$ and $\varkappa (s):=(r(s)+{\zeta})\cdot e$. Then
\[
  \varkappa '(s)=-\big({\mathbf{v}}({\varphi}_{-s}(x))+{\mathbf{v}}({\varphi}_s(y))\big)\cdot e ,
\]
so that $|\varkappa '(s)|$ is \emph{exactly} the speed factor of ${\mathcal{E}}_{\zeta}$ at the transported point, and $|\varkappa ''|\lesssim \|\pa{\mathbf{v}}\|_{L^\infty}\lesssim K^{0.196}$. Consider an interval of values of $s$ of length ${\Lambda}^{-1}$. If $\varkappa '$ does not vanish on it, the change of variables $s\mapsto\varkappa $ gives $\int N{\omega}_1(c_1N\varkappa (s))|\varkappa '(s)|ds\le C$. If $\varkappa '$ vanishes somewhere on it, then $|\varkappa '|\le CK^{0.196}/{\Lambda}$ on the whole interval and the same integral is at most $CNK^{0.196}{\Lambda}^{-2}\le C$; here we use
\begin{equation}\label{s8:turn}
  NK^{0.196}\le K^{1-t_c+0.196}\le K^{0.7094}\le K^{0.718}\le {\mathsf{I}}^2\le {\Lambda}^2 .
\end{equation}
On the interval $\{j\le {\Lambda}s<j+1\}$ the kernel is at most $C_A{\Lambda}(1+|j|)^{-A}$, the first weight is at most $C\langle N{\zeta}\rangle ^4(1+|j|)^4{\omega}({\mathsf{I}}r\cdot \hat p)$ because ${\Lambda}\ge {\mathsf{I}}$, and the indicator vanishes unless $|r|\le 3$ or $|j|\gtrsim {\Lambda}$. Summing over $j$ we obtain \eqref{s8:orbvar}.
\end{proof}

\subsubsection{Proof of Lemma~\ref{s8:lem:var}}
Let ${\Lambda}_{{\mathsf{I}}}$ and ${\Lambda}_N$ be the largest grid points not exceeding ${\mathsf{I}}$ and $N$, and
\[
  U:={\Psi}^\natural_{\le {\Lambda}_{{\mathsf{I}}}},\qquad X:=P^r_NU,\qquad Z:=Y-X=P^r_N({\Psi}_p-U) .
\]
By Proposition~\ref{s8:prop:long} and Corollary~\ref{s8:cor:long}(a),(b),
\begin{equation}\label{s8:XZ}
  \|X\|_{{\mathsf{I}},1}^2+\|Y\|_{{\mathsf{I}},1}^2\lesssim \frac{{\mathsf{L}}}{{\mathsf{I}}},\qquad\|P^r_N{\mathcal{T}}U\|_{{\mathsf{I}},1}^2\lesssim {\mathsf{L}}^2,\qquad\|Z\|_{{\mathsf{I}},1}^2+N^{-2}\|D_rZ\|_{{\mathsf{I}},1}^2\lesssim \frac{{\mathsf{L}}^2}{{\mathsf{I}}^2} .
\end{equation}
All pairings below are summed over the list and integrated in time. By Lemma~\ref{s8:lem:apar} a pairing of two families against $a_\parallel$ is at most $C{\mathsf{I}}$ times the product of their slab norms $\|\cdot \|_{{\mathsf{I}},1}$. By \eqref{s8:apar} we have to bound the four terms of
\[
  \Re\langle {\mathcal{T}}Y,a_\parallel Y\rangle =\Re\langle {\mathcal{T}}X,a_\parallel X\rangle +\Re\langle {\mathcal{T}}X,a_\parallel Z\rangle +\Re\langle {\mathcal{T}}Z,a_\parallel X\rangle +\Re\langle {\mathcal{T}}Z,a_\parallel Z\rangle  .
\]

\emph{The terms with ${\mathcal{T}}X$.} We replace ${\mathcal{T}}X$ by $P^r_N{\mathcal{T}}U$; the error is bounded by Lemma~\ref{s8:lem:TP}. Then \eqref{s8:XZ} gives
\[
  |\langle {\mathcal{T}}X,a_\parallel X\rangle |\lesssim {\mathsf{I}}\cdot {\mathsf{L}}\cdot \Big(\frac{{\mathsf{L}}}{{\mathsf{I}}}\Big)^{1/2}+K^{0.009}\lesssim \sqrt{{\mathsf{I}}{\mathsf{L}}^3},\qquad|\langle {\mathcal{T}}X,a_\parallel Z\rangle |\lesssim {\mathsf{I}}\cdot {\mathsf{L}}\cdot \frac{{\mathsf{L}}}{{\mathsf{I}}}+K^{0.009}\lesssim {\mathsf{L}}^2 .
\]

\emph{The term $\langle {\mathcal{T}}Z,a_\parallel X\rangle $.} Since ${\mathcal{T}}$ is symmetric and $a_\parallel$ is real, $\langle {\mathcal{T}}Z,a_\parallel X\rangle =\langle Z,a_\parallel{\mathcal{T}}X\rangle +\langle Z,[{\mathcal{T}},a_\parallel]X\rangle $. The first term is bounded by $C{\mathsf{L}}^2$ as before. In the second, $[{\mathcal{T}},a_\parallel]=-\I\mathcal{V}a_\parallel$ is the multiplication by an imaginary function, so $\Re\langle Z,[{\mathcal{T}},a_\parallel]Z\rangle =0$ and therefore $\Re\langle Z,[{\mathcal{T}},a_\parallel]X\rangle =\Re\langle Z,[{\mathcal{T}},a_\parallel]Y\rangle $. By Lemma~\ref{s8:lem:apar}, ${\mathcal{E}}\lesssim N{\Theta}{\varpi}^2$ and \eqref{s8:XZ},
\begin{align*}
  \big|\Re\langle Z,[{\mathcal{T}},a_\parallel]Y\rangle \big|&\lesssim {\mathsf{I}}^2\|Z\|_{{\mathsf{I}},1}\|Y\|_{{\mathsf{I}},1}+{\mathsf{I}}N\sum_p\int _0^T\!\!\iint {\Theta}{\varpi}^2|Z||Y|\\
  &\le C\sqrt{{\mathsf{I}}{\mathsf{L}}^3}+{\epsilon}N^2\|{\Theta}^{1/2}{\varpi}Y\|_{\ell^2L^2}^2+C_{\epsilon}{\mathsf{I}}^2\|Z\|_{{\mathsf{I}},1}^2 ,
\end{align*}
and ${\mathsf{I}}^2\|Z\|_{{\mathsf{I}},1}^2\lesssim {\mathsf{L}}^2$. This is the only place where the principal term is used to absorb a part of $\mathrm{(A_{var})}$.

\emph{The term $\langle {\mathcal{T}}Z,a_\parallel Z\rangle $.} We decompose
\[
  Z=\sum_{{\Lambda}_{{\mathsf{I}}}<{\Lambda}\le {\Lambda}_N}Z_{\Lambda}+Z_\infty,\qquad Z_{\Lambda}:=P^r_N\big({\Psi}^\natural_{\le {\Lambda}}-{\Psi}^\natural_{\le {\Lambda}/2}\big),\qquad Z_\infty:=P^r_N\big({\Psi}_p-{\Psi}^\natural_{\le {\Lambda}_N}\big) .
\]
On the damped range ${\mathsf{I}}=N$ and only $Z_\infty$ occurs. By Corollary~\ref{s8:cor:long} and Lemma~\ref{s8:lem:orbit},
\begin{gather*}
  \|Z_{\Lambda}\|_{{\mathsf{I}},1}^2+{\Lambda}^{-2}\big\|P^r_N{\mathcal{T}}\big({\Psi}^\natural_{\le {\Lambda}}-{\Psi}^\natural_{\le {\Lambda}/2}\big)\big\|_{{\mathsf{I}},1}^2\lesssim \frac{{\mathsf{L}}^2}{{\mathsf{I}}{\Lambda}},\\
  \|Z_\infty\|_{{\mathsf{I}},1}^2+N^{-2}\|D_rZ_\infty\|_{{\mathsf{I}},1}^2\lesssim \frac{{\mathsf{L}}^2}{{\mathsf{I}}N},\qquad\sum_p\int _0^T\!\!\iint {\mathcal{E}}\,|Z_{\Lambda}|^2\lesssim \frac{{\mathsf{L}}^2}{{\mathsf{I}}},
\end{gather*}
and the last bound holds for $Z_\infty$ as well, because ${\mathcal{E}}\lesssim N{\omega}({\mathsf{I}}r\cdot \hat p)\mathbf{1}_{\{|r|\le 1\}}$. Consider two blocks, $Z_{\Lambda}$ and $Z_{{\Lambda}'}$ with ${\Lambda}\le {\Lambda}'$, or $Z_{\Lambda}$ and $Z_\infty$ (then put ${\Lambda}'=N$). If ${\mathcal{T}}$ acts on the lower block $Z_{\Lambda}$, we commute it with $P^r_N$ (Lemma~\ref{s8:lem:TP}) and obtain
\[
  |\langle {\mathcal{T}}Z_{\Lambda},a_\parallel Z_{{\Lambda}'}\rangle |\lesssim {\mathsf{I}}\Big(\frac{{\Lambda}{\mathsf{L}}^2}{{\mathsf{I}}}\Big)^{1/2}\Big(\frac{{\mathsf{L}}^2}{{\mathsf{I}}{\Lambda}'}\Big)^{1/2}+K^{0.009}\lesssim {\mathsf{L}}^2\Big(\frac{\Lambda}{{\Lambda}'}\Big)^{1/2} .
\]
If ${\mathcal{T}}$ acts on the upper block, $\langle {\mathcal{T}}Z_{{\Lambda}'},a_\parallel Z_{\Lambda}\rangle =\langle Z_{{\Lambda}'},a_\parallel{\mathcal{T}}Z_{\Lambda}\rangle +\langle Z_{{\Lambda}'},[{\mathcal{T}},a_\parallel]Z_{\Lambda}\rangle $. The first term is as before, and by Lemma~\ref{s8:lem:apar} and the Cauchy--Schwarz inequality with the weight ${\mathcal{E}}$,
\[
  |\langle Z_{{\Lambda}'},[{\mathcal{T}},a_\parallel]Z_{\Lambda}\rangle |\lesssim {\mathsf{I}}^2\Big(\frac{{\mathsf{L}}^2}{{\mathsf{I}}{\Lambda}}\Big)^{1/2}\Big(\frac{{\mathsf{L}}^2}{{\mathsf{I}}{\Lambda}'}\Big)^{1/2}+{\mathsf{I}}\cdot \frac{{\mathsf{L}}^2}{{\mathsf{I}}}\lesssim {\mathsf{L}}^2 ,
\]
since ${\Lambda},{\Lambda}'\ge {\mathsf{I}}$. There are at most $C(1+\log K)^2$ ordered pairs of blocks, which gives $C(1+\log K)^2{\mathsf{L}}^2$. Finally, for $Z_\infty$ against itself we write ${\mathcal{T}}=({\mathbf{v}}(x)+{\mathbf{v}}(y))\cdot D_r+{\mathcal{T}}''$ with ${\mathcal{T}}''$ as in Lemma~\ref{s8:lem:TP}. The first part costs $C{\mathsf{I}}\|D_rZ_\infty\|_{{\mathsf{I}},1}\|Z_\infty\|_{{\mathsf{I}},1}\lesssim {\mathsf{I}}N{\mathsf{L}}^2/({\mathsf{I}}N)={\mathsf{L}}^2$, and the second $C{\mathsf{I}}K^{0.009}\le K^{2/5}$ by Lemma~\ref{s8:lem:TP}.

Collecting the four terms and the errors of \eqref{s8:apar} proves \eqref{s8:var}. \qed

\subsection{The damping: derivatives of the local mass and the exceptional set}\label{s8:ss:damping}
In this subsection $N$ is in the damped range $C_0{\mathsf{I}}_0\le N\le {\mathsf{N}}_1$, so that ${\mathsf{I}}=N$ and ${\mathsf{R}}={\mathsf{L}}^2/N$. The damping factor has gained the factor ${\eta}$ in the force. It has two costs: the term $\mathrm{(A_{dmp})}$ of \eqref{s8:angid}, and the fact that the principal term controls $Y$ only with the weight ${\Theta}$, which is small on the \emph{exceptional set} $\{\mathfrak{n}_p(t,x)>{\eta}\}$. Both are paid by the longitudinal estimate, applied at the slab frequency $N$ with the radius $2{\mathsf{R}}$. Here $N\in [{\mathsf{L}},{\mathsf{L}}^2]$ and $2{\mathsf{R}}=2{\mathsf{L}}^2/N$, so Proposition~\ref{s8:prop:long} applies. This is the reason for the choice of ${\mathsf{R}}$.

\begin{lemma}[Derivatives of the damping factor]\label{s8:lem:dmp}
$|\mathrm{(A_{dmp})}|\lesssim {\mathsf{L}}^2/{\eta}+\sqrt{N{\mathsf{L}}^3}+(1+\log K){\mathsf{L}}^2$.
\end{lemma}
\begin{lemma}[Exceptional set]\label{s8:lem:exc}
If $C_0$ is large enough, then
\[
  N^2\sum_p\int _0^T\!\!\iint _{\{\mathfrak{n}_p(t,x)>{\eta}\}}{\omega}(Nr)^2\,|Y_p|^2\,dxdydt\lesssim \frac{{\mathsf{L}}^2}{\eta}+1 .
\]
\end{lemma}
By \eqref{s8:ident}, ${\mathsf{L}}^2/{\eta}={\mathsf{L}}^2({\mathsf{N}}_1/N){\mathsf{S}}^{1/2}=K^{t_c}({\mathsf{I}}_0/N){\mathsf{S}}^{1/2}\le K^{t_c}{\mathsf{S}}^{-1/2}$, because ${\mathsf{S}}\le N/{\mathsf{I}}_0$, and $\sqrt{N{\mathsf{L}}^3}=K^{t_c}(N/{\mathsf{N}}_1)^{1/2}\le K^{t_c}{\mathsf{S}}^{-1/2}$. \emph{At $N=C_0{\mathsf{I}}_0$ the term ${\mathsf{L}}^2/{\eta}$ is at the budget, with a pure constant.}

\begin{proof}[Proof of Lemma~\ref{s8:lem:dmp}]
\emph{Step 1: an identity.} For $h=f_p$ or $\tilde f_p$, \eqref{s8:eq} gives the mass law $\pa_t|h|^2=-2\,\mathrm{div}\,\Re(GDh\,\overline h)+2\,\Im({\mathcal{S}}_h\overline h)$. Hence, by \eqref{s8:Theta} and an integration by parts in $z$,
\begin{align*}
  \pa_t\mathfrak{n}(x)&=\sum_h\int \Big(-2(\nabla  k_p)(x-z)\cdot \Re\big(G(z)D_zh\,\overline h\big)(z)+2k_p(x-z)\Im({\mathcal{S}}_h\overline h)(z)\Big)dz,\\
  \nabla _x\mathfrak{n}(x)&=\sum_h\int (\nabla  k_p)(x-z)\,|h(z)|^2\,dz .
\end{align*}
Inserting this in the definition of $\mathrm{(A_{dmp})}$, with $\pa_t{\Theta}=g_{\eta}'(\mathfrak{n})\pa_t\mathfrak{n}$ and $\nabla _x{\Theta}=g_{\eta}'(\mathfrak{n})\nabla _x\mathfrak{n}$, the two terms combine:
\begin{equation}\label{s8:dmpid}
\begin{aligned}
  \mathrm{(A_{dmp})}=\mathrm{(S)}+\sum_h2\,\Re\iiint &a\,g_{\eta}'(\mathfrak{n}(x))\,(\nabla  k_p)(x-z)\\
  &\cdot \big(G(x)D_x-G(z)D_z\big)\big(Y(x,y)h(z)\big)\,\overline{Y(x,y)h(z)}\,dxdydz ,
\end{aligned}
\end{equation}
where $\mathrm{(S)}=\sum_h2\iiint a\,g_{\eta}'(\mathfrak{n}(x))|Y(x,y)|^2k_p(x-z)\Im({\mathcal{S}}_h\overline h)(z)$, summed over the list and integrated in time. The structure is that of a flux again: the function $Y(x,y)h(z)$ of three variables is differentiated along the difference of the currents at $x$ and at $z$, against the gradient of the kernel $k_p(x-z)$.

\emph{Step 2: the source.} By Lemma~\ref{s8:lem:Theta}(ii), $|g_{\eta}'|\le 2/{\eta}$. Also $0\le a,k_p\le 1$ and $\|Y_p\|^2\le \|f_p\|^2\|\tilde f_p\|^2\lesssim {\mathfrak{m}}_p$. Hence, by (H7) with $z=0$,
\[
  |\mathrm{(S)}|\lesssim \frac1{\eta}\sum_h\sum_p\int _0^T{\mathfrak{m}}_p\int |{\mathcal{S}}_h||h|\,dzdt\lesssim \frac{K^{2/5}}{\eta}=\frac{{\mathsf{L}}^2}{\eta} .
\]

\emph{Step 3: integration in $y$.} In \eqref{s8:dmpid} we write out the kernels of $Y$ and $\overline Y$, with shifts ${\zeta}$ and ${\zeta}'$. No derivative acts in $y$, and the integral in $y$ produces the function
\begin{gather*}
  \mathrm{b}(x)=\mathrm{b}_{{\zeta},{\zeta}'}(x):=g_{\eta}'(\mathfrak{n}(x))\int a(x-y)\,\tilde f_p\big(y+\tfrac{\zeta}2\big)\,\overline{\tilde f_p\big(y+\tfrac{{\zeta}'}2\big)}\,dy,\\
  |\mathrm{b}|+N^{-1}|\nabla \mathrm{b}|\le C_{\zeta}:=C\langle N{\zeta}\rangle ^4\langle N{\zeta}'\rangle ^4 .
\end{gather*}
The bound follows from Lemma~\ref{s8:lem:Theta}(ii),(iii) and $|a|+N^{-1}|\nabla  a|\lesssim {\omega}(c_1Nr\cdot \hat p)\mathbf{1}_{\{|r|\le 1\}}$: the integral and its gradient are at most $C_{\zeta}\mathfrak{n}(x)$, respectively $C_{\zeta}N\mathfrak{n}(x)$, and $|g'_{\eta}(\mathfrak{n})|\mathfrak{n}\le 2$, $|\nabla  g_{\eta}'(\mathfrak{n})|\mathfrak{n}\lesssim N$. What remains is, for fixed ${\zeta},{\zeta}'$ and each $h$, an integral over $(x,z)$ which involves the pair
\[
  U:=f_p\otimes h\quad\text{in the variables }(x,z),\qquad U^{\zeta}(x,z):=U\big(x-\tfrac{\zeta}2,z\big) ,
\]
namely the integral $2\iint \mathrm{b}(x)(\nabla  k_p)(x-z)\cdot (G(x)D_x-G(z)D_z)U^{\zeta}\,\overline{U^{{\zeta}'}}dxdz$. The real part is taken after integration against $k_N(\zeta)\overline{k_N(\zeta')}$, since the kernels can be complex. We need only $|\zeta|,|\zeta'|\le1$ here, as explained in Step 6.

We count the companions of each original pair separately, even for repeated functions. The expanded list satisfies (H1)--(H7) and \eqref{s8:mass} with at most fixed factors, because each companion mass is bounded by twice the original mass and both members already satisfy the hypotheses. We may therefore use Proposition~\ref{s8:prop:long} on this list, also for the exceptional set below.

In the following estimates $C_{\zeta}$ may increase by fixed polynomial factors in $\langle N\zeta\rangle,\langle N\zeta'\rangle$ when translating slab weights. Below, the slab norms of $U$ are taken at the frequency $N$ and the radius $2{\mathsf{R}}$. We use that, for $x'=x-\frac{\zeta}2$,
\[
  {\omega}(c_2N(x-z)\cdot \hat p)\mathbf{1}_{\{|x-z|\le {\mathsf{R}}\}}\le C\langle N{\zeta}\rangle ^4{\omega}(c_2N(x'-z)\cdot \hat p)\mathbf{1}_{\{|x'-z|\le 2{\mathsf{R}}\}} .
\]

\emph{Step 4: the two parts of $\nabla  k_p$.} We have $\nabla  k_p(q)={\mathsf{R}}^{-1}{\omega}(c_2Nq\cdot \hat p)(\nabla {\kappa})(q/{\mathsf{R}})+c_2N\,{\omega}'(c_2Nq\cdot \hat p){\kappa}(q/{\mathsf{R}})\,\hat p$.

In the first (radial) part we insert $D=p+D_p$. The terms with $p$ contain ${\mathsf{R}}^{-1}K|G(x)-G(z)|\lesssim K({\mathfrak{a}}(x)+{\mathfrak{a}}(z))$, since $|x-z|\le {\mathsf{R}}$, and cost $O(1)$ by (H2). The terms with $D_p$ are bounded by the Cauchy--Schwarz inequality and Proposition~\ref{s8:prop:long}:
\[
  \frac{C_{\zeta}}{{\mathsf{R}}}\,\|D_pU\|_{\ell^2L^2}\,\|U\|_{N,2{\mathsf{R}}}\lesssim C_{\zeta}\frac{{\mathsf{B}}N}{{\mathsf{L}}^2}\Big(\frac{{\mathsf{L}}}N\Big)^{1/2}=C_{\zeta}\sqrt{N{\mathsf{L}}^3} ,
\]
because ${\mathsf{B}}/{\mathsf{L}}^2={\mathsf{L}}$.

In the second (parallel) part the vector is $\hat p$, and we argue as in \eqref{s8:apar}. First $G(x)$ is replaced by $G(x')$, $x'=x-\frac{\zeta}2$, at the cost $C_{\zeta}N|{\zeta}|$ by \eqref{s8:twopoint} and (H2). Then
\[
  \hat p\cdot \big(G(x')D_{x}-G(z)D_z\big)U^{\zeta}(x,z)=\frac K{|p|}({\mathcal{T}}U)(x',z)+\dots ,
\]
where ${\mathcal{T}}={\mathcal{T}}_p^x-{\mathcal{T}}_p^z$ is the relative generator of the pair $U$ and the dots are the terms with $G-G'$, the divergences and the potentials, as before \eqref{s8:apar}. They cost $N{\mathsf{B}}/(K{\mathsf{M}}')$, $N/K$ and $N({\mathsf{R}}+|{\zeta}|)$ respectively, the last one because $|x'-z|\le {\mathsf{R}}+|{\zeta}|$. Since $N{\mathsf{R}}={\mathsf{L}}^2$, all of this is $O(C_{\zeta}{\mathsf{L}}^2)$. We are left with
\begin{equation}\label{s8:mixed}
\begin{gathered}
  \mathfrak{M}:=\sum_p\int _0^T\!\!\iint d_1(x,z)\,({\mathcal{T}}U)\big(x-\tfrac{\zeta}2,z\big)\,\overline{U\big(x-\tfrac{{\zeta}'}2,z\big)}\,dxdzdt,\\
  d_1:=\frac{2K}{|p|}\,\mathrm{b}(x)\,c_2N\,{\omega}'\big(c_2N(x-z)\cdot \hat p\big)\,{\kappa}\Big(\frac{x-z}{{\mathsf{R}}}\Big) .
\end{gathered}
\end{equation}
The multiplier is complex and satisfies, by Step 3 and ${\mathsf{R}}^{-1}\le N$,
\begin{equation}\label{s8:d1bound}
  |d_1|+N^{-1}|\nabla _{x,z}d_1|\lesssim C_{\zeta}N\,{\omega}\big(N(x-z)\cdot \hat p\big)\mathbf{1}_{\{|x-z|\le {\mathsf{R}}\}} .
\end{equation}

\emph{Step 5: the mixed pairing.} We claim $|\mathfrak{M}|\lesssim C_{\zeta}(\sqrt{N{\mathsf{L}}^3}+(1+\log K){\mathsf{L}}^2)$. Decompose $U=U_0+\sum_{{\Lambda}>{\Lambda}_N}U_{\Lambda}+U_\infty$, where $U_0$ is the truncated low cutoff of $U$ at the largest grid point ${\Lambda}_N\le N$, the $U_{\Lambda}$ are the truncated annuli, and $\|U_\infty\|_{\ell^2L^2}\lesssim K^{-3}$. By Corollary~\ref{s8:cor:long}(a),
\[
  \|U_0\|^2_{N,2{\mathsf{R}}}\lesssim \frac{{\mathsf{L}}}N,\qquad\|{\mathcal{T}}U_0\|^2_{N,2{\mathsf{R}}}\lesssim {\mathsf{L}}^2,\qquad\|U_{\Lambda}\|^2_{N,2{\mathsf{R}}}+{\Lambda}^{-2}\|{\mathcal{T}}U_{\Lambda}\|^2_{N,2{\mathsf{R}}}\lesssim \frac{{\mathsf{L}}^2}{N{\Lambda}} .
\]
Insert the decomposition in both factors of \eqref{s8:mixed}. If ${\mathcal{T}}$ falls on the block of lower (or equal) spectral scale, we use \eqref{s8:d1bound} and the Cauchy--Schwarz inequality. If it falls on the block of higher scale, we move it to the other factor. The operator ${\mathcal{T}}$ at the point $(x-\frac{\zeta}2,z)$ is symmetric in $(x,z)$. When it is moved it differentiates $d_1$, which costs a factor $N$ by \eqref{s8:d1bound}, and it acts on the other factor at the point $(x-\frac{{\zeta}'}2,z)$ with the coefficients ${\mathbf{v}}$, $\mathrm{m}$ evaluated at $x-\frac{\zeta}2$ instead of $x-\frac{{\zeta}'}2$. As in Lemma~\ref{s8:lem:TP} this change of the coefficients costs $C_{\zeta}NK^{0.009}(|{\zeta}-{\zeta}'|+K^{-1})$. Up to these errors, and up to the factor $C_{\zeta}$, the pairings are bounded as follows.
\begin{center}
\renewcommand{\arraystretch}{1.25}
\begin{tabular}{lll}
\toprule
pairing & ${\mathcal{T}}$ on the lower block & derivative on $d_1$\\
\midrule
$U_0$, $U_0$ & $\sqrt{N{\mathsf{L}}^3}$ & ---\\
$U_0$, $U_{{\Lambda}'}$ & ${\mathsf{L}}^2(N/{\Lambda}')^{1/2}$ & $\sqrt{N{\mathsf{L}}^3}\,(N/{\Lambda}')^{1/2}$\\
$U_{\Lambda}$, $U_{{\Lambda}'}$, ${\Lambda}\le {\Lambda}'$ & ${\mathsf{L}}^2({\Lambda}/{\Lambda}')^{1/2}$ & ${\mathsf{L}}^2N/\sqrt{{\Lambda}{\Lambda}'}$\\
\bottomrule
\end{tabular}
\end{center}
Each entry of the second column is $N$ times the slab norm of ${\mathcal{T}}$ applied to the lower block times the slab norm of the other block, for instance $N\cdot {\mathsf{L}}\cdot ({\mathsf{L}}/N)^{1/2}$ in the first row and $N({\Lambda}{\mathsf{L}}^2/N)^{1/2}({\mathsf{L}}^2/(N{\Lambda}'))^{1/2}$ in the last. Each entry of the third column is $N^2$ times the product of the two slab norms.
Since ${\Lambda},{\Lambda}'>N/2$, all the sums over the grid are geometric except $\sum_{{\Lambda}\le {\Lambda}'}({\Lambda}/{\Lambda}')^{1/2}\lesssim 1+\log K$. There are $O((1+\log K)^2)$ coefficient-change errors, bounded in total by $C_\zeta K^{0.009}(1+\log K)^2$ since $N\le K$. For the remainder, $\|\mathcal T U_\infty\|_{\ell^2L^2}\lesssim K$ by \eqref{s8:mass} and the uniform spectral multiplier bound, so the self-pairing costs $C_\zeta NK^{-2}$. In a mixed pairing with $U_\infty$ move $\mathcal T$ to the other block whenever necessary. The other block has global norm $O(1)$, with $\mathcal T$ applied $O(K)$, and with one spatial derivative $O(K^{1.009})$ by Lemma~\ref{s8:lem:point}(iii). Even with the translated coefficients of $\mathcal T$ this costs at most $C_\zeta (N K^{1.009}+N^2)K^{-3}$ per block. This proves the claim.

\emph{Step 6.} The factors $C_{\zeta}$ and $N|{\zeta}|$, $N|{\zeta}-{\zeta}'|$ are integrated against $|k_N({\zeta})||k_N({\zeta}')|$. The shifts with $|{\zeta}|>1$ or $|{\zeta}'|>1$ contribute $O(N^{-10})$ by Schwartz decay. Indeed before integrating in $y$, the two relative currents cost $O(K)$ by the box supports, $|\nabla k_p|\lesssim N$ and $|g_\eta^\prime|\le 2/\eta$. The remaining mass products sum to $O(1)$ by \eqref{s8:mass}. Thus $C KN/\eta$ bounds the integrand after spatial integration and summation for any shifts, and $N\ge K^{0.286}$ absorbs every fixed polynomial loss in the tail. Collecting Steps 2--5 gives the lemma.
\end{proof}

\begin{proof}[Proof of Lemma~\ref{s8:lem:exc}]
The part $|r|>1$ contributes at most $N^2\cdot N^{-8}$. Fix $t$ and $p$ and tile the plane by rectangles $\mathcal{R}_l$, $l=(l_1,l_2)\in \mathbb{Z}^2$, of side $N^{-1}$ in the direction $\hat p$ and side ${\mathsf{R}}$ in the orthogonal direction. Let $m_l$ be the mass of $|f_p|^2+|\tilde f_p|^2$ in $\mathcal{R}_l$ and $V_l=(1+|l_1|)^{-4}(1+|l_2|)^{-4}$.

\emph{Step 1: reduction to heavy rectangles.} For $x\in \mathcal{R}_l$ the definition \eqref{s8:Theta} gives $\mathfrak{n}(t,x)\le C_4(V*m)_l$ with an absolute constant $C_4$. Moreover
\begin{equation}\label{s8:cell}
  \iint _{\{x\in \mathcal{R}_l,\,|r|\le 1\}}{\omega}(Nr)^2|Y|^2\,dxdy\lesssim (V*m)_l^2+\mathrm{tail}_l,\qquad\sum_l\mathrm{tail}_l\lesssim N^{-10}{\mathfrak m}_p(t)^2 .
\end{equation}
Indeed $|Y(x,y)|^2\lesssim \int |k_N({\zeta})||f_p(x-\frac{\zeta}2)|^2|\tilde f_p(y+\frac{\zeta}2)|^2d{\zeta}$. For $|{\zeta}|\le 1$ the integral in $y$ is at most $C\langle N{\zeta}\rangle ^4\mathfrak{n}(t,x)\lesssim \langle N{\zeta}\rangle ^4(V*m)_l$ by Lemma~\ref{s8:lem:Theta}(iii), and the integral of $|f_p(x-\frac{\zeta}2)|^2$ over $x\in \mathcal{R}_l$ is the mass of a translate of $\mathcal{R}_l$, which is at most $C\langle N{\zeta}\rangle ^4(V*m)_l$. The shifts $|{\zeta}|>1$ give the tail. The squared mass factor follows by dropping the weight and integrating over all $x,y$ after summing the disjoint cells. This keeps the tail summable over the list by \eqref{s8:mass}.

If $\mathcal{R}_l$ meets the exceptional set, then $(V*m)_l\ge {\eta}/C_4$. Call $\mathcal{R}_{l'}$ \emph{heavy} if $m_{l'}>c_3{\eta}$. The light rectangles contribute at most $c_3{\eta}\sum_lV_l\le {\eta}/(2C_4)$ to $(V*m)_l$ if $c_3$ is small, so $(V*m)_l\le 2(V*m^{\mathrm{heavy}})_l$ there. By \eqref{s8:cell} and Young's inequality for sequences, the left side of the lemma is at most
\begin{equation}\label{s8:heavy}
  CN^2\sum_p\int _0^T\sum_{l\ \mathrm{heavy}}m_l^2\,dt+1 .
\end{equation}

\emph{Step 2: a heavy rectangle carries a high spectral part.} On a heavy rectangle one of $f_p$, $\tilde f_p$, call it $h$, has mass at least $m_l/2$, so the self-pair ${\Psi}^{h}=h\otimes h$, which is on a companion list, satisfies $\|{\Psi}^h\|_{L^2(\mathcal{R}_l\times \mathcal{R}_l)}\ge m_l/2$. Let ${\Lambda}_*$ be the largest grid point not exceeding $c_4{\eta}N$. By Corollary~\ref{s8:cor:long}(c) with ${\mathsf{I}}=N$, applied to that companion list with doubled constants,
\[
  \|{\Psi}^h_{\le {\Lambda}_*}\|_{L^2(\mathcal{R}_l\times \mathcal{R}_l)}\le C\frac{{\Lambda}_*}N\|h\|^2\le Cc_4{\eta}\le \frac{c_3{\eta}}4\le \frac{m_l}4 ,
\]
if $c_4$ is small. Hence $\|{\Psi}^h-{\Psi}^h_{\le {\Lambda}_*}\|_{L^2(\mathcal{R}_l\times \mathcal{R}_l)}\ge m_l/4$: the mass of a heavy rectangle cannot come from the low spectral part of the self-pair, because a state with $|{\mathcal{T}}|\lesssim {\Lambda}_*$ needs the length ${\Lambda}_*^{-1}\gg ({\eta}N)^{-1}$ in the direction of motion. The sets $\mathcal{R}_l\times \mathcal{R}_l$ are disjoint and contained in $\{|r\cdot \hat p|\le N^{-1},\ |r|\le 2{\mathsf{R}}\}$, where ${\omega}(Nr\cdot \hat p)\ge \frac14$. Summing over the heavy rectangles and applying \eqref{s8:low} to the self-pairs, with the slab frequency $N$ and the radius $2{\mathsf{R}}$,
\[
  \sum_p\int _0^T\sum_{l\ \mathrm{heavy}}m_l^2\,dt\le 64\sum_h\|{\Psi}^h-{\Psi}^h_{\le {\Lambda}_*}\|_{N,2{\mathsf{R}}}^2\lesssim \frac{{\mathsf{L}}^2}{N{\Lambda}_*}\lesssim \frac{{\mathsf{L}}^2}{{\eta}N^2} .
\]
With \eqref{s8:heavy} this proves the lemma, provided that ${\Lambda}_*$ is a grid point, that is $c_4{\eta}N\ge 2{\mathsf{L}}$. Now ${\eta}N/{\mathsf{L}}=(N/{\mathsf{I}}_0)^2{\mathsf{S}}^{-1/2}\ge (N/{\mathsf{I}}_0)^{3/2}\ge C_0^{3/2}$, by ${\mathsf{N}}_1{\mathsf{L}}={\mathsf{I}}_0^2$ and ${\mathsf{S}}\le N/{\mathsf{I}}_0$. We therefore fix $C_0$ with $c_4C_0^{3/2}\ge 2$.
\end{proof}
The order of the constants in Sections~\ref{s8:ss:ang}--\ref{s8:ss:damping} is: $c_0$ and the absolute constants; $c_1$; $c_2\le c_1$; $c_3$; $c_4$; $C_0$; finally $K_0$. Lemma~\ref{s8:lem:exc} uses only the mass bound and Proposition~\ref{s8:prop:long}, which was proved before and independently of the angular estimate, so there is no circularity.

\subsection{Conclusion of the angular estimate}\label{s8:ss:concl}
\begin{proposition}\label{s8:prop:ang}
For $C_0{\mathsf{I}}_0\le N\le K^{1-t_c}$ and every angular piece,
\[
  N^2\,\|{\Theta}^{1/2}{\varpi}\,P^r_N{\Psi}\|_{\ell^2L^2}^2\lesssim K^{t_c}\,{\mathsf{S}}(N)^{-1/20} .
\]
\end{proposition}
\begin{proof}
In \eqref{s8:angid} the left side is $O(1)$. We insert \eqref{s8:Apr}, the bounds of $\mathrm{(A_{src})}$, $\mathrm{(A_{ctr})}$, $\mathrm{(A_{cut})}$, Lemma~\ref{s8:lem:force}, Lemma~\ref{s8:lem:var} with ${\epsilon}$ small, and on the damped range Lemma~\ref{s8:lem:dmp}:
\begin{align*}
  N^2\|{\Theta}^{1/2}{\varpi}Y\|_{\ell^2L^2}^2\lesssim {}&K^{2/5}+N{\ell}+\frac N{\ell}\frac{{\mathsf{L}}}{{\mathsf{I}}}+\frac KN{\ell}^{t_c}\Big({\mathfrak{f}}+\frac {\mathsf{B}}K\Big)+\sqrt{{\mathsf{I}}{\mathsf{L}}^3}\\
  &+(1+\log K)^2{\mathsf{L}}^2+\Big[\frac{{\mathsf{L}}^2}{\eta}+\sqrt{N{\mathsf{L}}^3}\Big]_{\mathrm{damped}} .
\end{align*}
Table~\ref{s8:tab:costs} lists each term with the parameters of Table~\ref{s8:tab:param}. Every entry is at most $CK^{t_c}{\mathsf{S}}^{-1/20}$. For the terms without a power of ${\mathsf{S}}$ we use that $K^{t_c}{\mathsf{S}}^{-1/20}\ge K^{t_c-0.007}\ge K^{0.479}$.
\end{proof}

\begin{table}[ht]
\caption{The terms of the angular estimate. Budget: $K^{t_c}{\mathsf{S}}^{-1/20}$. The margin is the quotient of the cost by the budget.}\label{s8:tab:costs}
\begin{center}
\renewcommand{\arraystretch}{1.2}\small
\begin{tabular}{llll}
\toprule
term & cost & in $K^{t_c}$, ${\mathsf{S}}$ & margin\\
\midrule
\multicolumn{4}{l}{\emph{damped range, $1\le {\mathsf{S}}\le K^{0.044}$}}\\
force (Lemma~\ref{s8:lem:force}) & $(K/N){\ell}^{t_c}{\eta}$ & $K^{t_c}{\mathsf{S}}^{t_c/4-1/2}$ & ${\mathsf{S}}^{-0.32}$\\
cutoff \eqref{s8:Acut}, positivity error \eqref{s8:Apr} & $(N/{\ell})({\mathsf{L}}/{\mathsf{I}})$ & $K^{t_c}{\mathsf{S}}^{-1/4}$ & ${\mathsf{S}}^{-0.2}$\\
variation \eqref{s8:var}, mixed pairing & $\sqrt{N{\mathsf{L}}^3}$ & $\le K^{t_c}{\mathsf{S}}^{-1/2}$ & ${\mathsf{S}}^{-0.45}$\\
mass source, exceptional set & ${\mathsf{L}}^2/{\eta}$ & $\le K^{t_c}{\mathsf{S}}^{-1/2}$ & ${\mathsf{S}}^{-0.45}$\\
sources, logarithmic terms & $K^{2/5}(1+\log K)^2$ & & $K^{-0.07}$\\
derivative in the centre & $N{\ell}\le K^{0.1}$ & & $K^{-0.37}$\\
\midrule
\multicolumn{4}{l}{\emph{undamped range, $1<{\mathsf{S}}\le K^{0.14}$}}\\
force & $(K/N){\ell}^{t_c}$ & $K^{t_c}{\mathsf{S}}^{7t_c/5-1}$ & ${\mathsf{S}}^{-0.26}$\\
cutoff, positivity error & $(N/{\ell})({\mathsf{L}}/{\mathsf{I}})$ & $K^{t_c}{\mathsf{S}}^{-3/10}$ & ${\mathsf{S}}^{-1/4}$\\
variation & $\sqrt{{\mathsf{I}}{\mathsf{L}}^3}$ & $K^{t_c}{\mathsf{S}}^{-1/20}$ & $1$ (constant only)\\
sources, logarithmic terms & $K^{2/5}(1+\log K)^2$ & & $K^{-0.07}$\\
derivative in the centre & $N{\ell}\le K^{0.422}$ & & $K^{-0.057}$\\
\bottomrule
\end{tabular}
\end{center}
\end{table}

The table explains the exponents of Table~\ref{s8:tab:param}. On the undamped range the three main costs are $K^{t_c}{\mathsf{S}}^{-1}({\ell}{\mathsf{I}}_0)^{t_c}$, $K^{t_c}{\mathsf{S}}\,({\ell}{\mathsf{I}}_0)^{-1}({\mathsf{N}}_1/{\mathsf{I}})$ and $K^{t_c}({\mathsf{I}}/{\mathsf{N}}_1)^{1/2}$. Lowering ${\mathsf{I}}$ below ${\mathsf{N}}_1$ by the factor ${\mathsf{S}}^{-1/10}$ gains ${\mathsf{S}}^{-1/20}$ in the third and loses ${\mathsf{S}}^{1/10}$ in the second. With ${\ell}{\mathsf{I}}_0={\mathsf{S}}^{7/5}$ the second becomes ${\mathsf{S}}^{-3/10}$ and the first ${\mathsf{S}}^{7t_c/5-1}$.

On the damped range the force $K^{t_c}{\mathsf{S}}^{-1/2}({\ell}{\mathsf{I}}_0)^{t_c}$ and the cutoff $K^{t_c}({\ell}{\mathsf{I}}_0)^{-1}$ are balanced by ${\ell}{\mathsf{I}}_0={\mathsf{S}}^{1/4}$, and the level ${\eta}$ is as small as the exceptional set allows.

\subsubsection*{Proof of \eqref{s8:E2}} We remove the weights from Proposition~\ref{s8:prop:ang} and split at $|r|=1/(2{\mathsf{I}}_0)$. By Table~\ref{s8:tab:param}, ${\ell}\ge {\mathsf{I}}_0^{-1}$ on both ranges.

\emph{Near the diagonal.} On $\{|r|\le 1/(2{\mathsf{I}}_0)\}$ we have ${\kappa}(r/{\ell})=1$ and, since ${\mathsf{I}}\le N$, ${\omega}(Nr)^2\lesssim {\varpi}^2$. Where in addition $\mathfrak{n}\le {\eta}$, we have ${\Theta}\ge \frac14$, so this region is controlled by Proposition~\ref{s8:prop:ang}. The region $\{\mathfrak{n}>{\eta}\}$, on the damped range, is controlled by Lemma~\ref{s8:lem:exc}.

\emph{Away from the diagonal.} Here we use \eqref{s8:E1}, which is already proved. On $\{|r|>1/(2{\mathsf{I}}_0)\}$ we have $({\mathsf{I}}_0|r|)^{-4}\le 16$ and, since $C_0\ge2$ gives $C_0{\mathsf{I}}_0|r|\ge1$, ${\omega}(C_0{\mathsf{I}}_0r)\ge (4C_0^4)^{-1}({\mathsf{I}}_0|r|)^{-4}$, hence
\[
  {\omega}(Nr)^2\le (N|r|)^{-8}=\Big(\frac{{\mathsf{I}}_0}N\Big)^8({\mathsf{I}}_0|r|)^{-8}\le 64C_0^4\Big(\frac{{\mathsf{I}}_0}N\Big)^8{\omega}(C_0{\mathsf{I}}_0r) .
\]
The projection $P^r_N$ does not increase the weighted mass in \eqref{s8:E1}: by \eqref{s8:PN} and the Cauchy--Schwarz inequality, $|P^r_N{\Psi}(x,y)|^2\lesssim \int |k_N({\zeta})||{\Psi}(x-\frac{\zeta}2,y+\frac{\zeta}2)|^2d{\zeta}$, and ${\omega}(C_0{\mathsf{I}}_0r)\le C\langle N{\zeta}\rangle ^4{\omega}(C_0{\mathsf{I}}_0(r-{\zeta}))$ because $C_0{\mathsf{I}}_0\le N$. So this region contributes at most
\[
  CN^2\Big(\frac{{\mathsf{I}}_0}N\Big)^8\frac{\mathsf{L}}{{\mathsf{I}}_0}\le C\,{\mathsf{I}}_0{\mathsf{L}}\Big(\frac{{\mathsf{I}}_0}N\Big)^6\le C\,K^{t_c}{\mathsf{S}}^{-6},
\]
since ${\mathsf{I}}_0{\mathsf{L}}=K^{t_c}$ and ${\mathsf{S}}\le N/{\mathsf{I}}_0$ on both ranges.

Every contribution is at most $CK^{t_c}{\mathsf{S}}^{-1/20}$ by Table~\ref{s8:tab:costs}. \qed

\subsection{The trace and the summation}\label{s8:ss:trace}
We prove \eqref{s8:E3}. We take $C_0$ to be a power of two and decompose
\[
  P^r_{\le K^{1-t_c}}=P^r_{\le C_0{\mathsf{I}}_0}+\sum_{C_0{\mathsf{I}}_0<N\le K^{1-t_c}}\sum_eP^r_{N,e} ,
\]
with a bounded number of angular pieces for each $N$.

\emph{Only neighbouring boxes interact.} The relative frequency of $f_p\otimes f_{p'}$ is $\frac12({\xi}-{\xi}')$ with $|{\xi}-p|,|{\xi}'-p'|\le C{\mathsf{B}}$. If $|p-p'|>C'{\mathsf{B}}$ it is larger than $(\frac12C'-C){\mathsf{B}}>2K^{1-t_c}$, because $K^{1-t_c}\le K^{0.514}\ll {\mathsf{B}}$, and all the projections above annihilate $f_p\otimes f_{p'}$. Hence, for each of these projections $P$, $P{\Psi}=\sum P(f_p\otimes f_{p'})$ where the sum is over the ordered pairs with $|p-p'|\le C'{\mathsf{B}}$, which are the pairs of the list. Next, at fixed $t$ and $r$ the function $c\mapsto(f_p\otimes f_{p'})(c+\frac r2,c-\frac r2)$ has its Fourier transform in the ball of radius $2C{\mathsf{B}}$ around $p+p'$, and these balls have bounded overlap as $(p,p')$ runs over the neighbouring pairs of the grid. The projections do not act on $c$. By Plancherel's theorem in $c$,
\begin{equation}\label{s8:orth}
  \int |P{\Psi}(c+\tfrac r2,c-\tfrac r2)|^2dc\lesssim \sum_{|p-p'|\le C'{\mathsf{B}}}\int |P(f_p\otimes f_{p'})(c+\tfrac r2,c-\tfrac r2)|^2dc\qquad\text{for every }r .
\end{equation}

\emph{The pieces $N>C_0{\mathsf{I}}_0$.} $P^r_N{\Psi}$ has relative frequencies at most $2N$. By Lemma~\ref{s3:lem:trace}, \eqref{s8:orth} multiplied by $N^2{\omega}(Nr)^2$ and integrated in $r$ and $t$, and \eqref{s8:E2},
\begin{align*}
  \|\Tr P^r_N{\Psi}\|_{L^2_{t,x}}^2&\lesssim N^2\int _0^T\!\!\iint {\omega}(Nr)^2|P^r_N{\Psi}|^2\,dxdydt\\
  &\lesssim N^2\sum_p\int _0^T\!\!\iint {\omega}(Nr)^2|P^r_N{\Psi}_p|^2\,dxdydt\lesssim K^{t_c}{\mathsf{S}}(N)^{-1/20} .
\end{align*}

\emph{The low block.} Let $N_0=C_0{\mathsf{I}}_0$ and ${\Phi}=P^r_{\le N_0}{\Psi}$. The kernel of $P^r_{\le N_0}$ is bounded by $CN_0^2{\omega}(N_0{\zeta})^2$, so $|{\Phi}(c,r)|^2\lesssim \int N_0^2{\omega}(N_0(r-r'))^2|{\Psi}^{\mathrm{nb}}(c,r')|^2dr'$, where ${\Psi}^{\mathrm{nb}}$ is the sum over the neighbouring pairs and we write functions of $(x,y)$ as functions of $(c,r)$. Since ${\omega}(N_0r)\,{\omega}(N_0(r-r'))\lesssim {\omega}(N_0r')$, Lemma~\ref{s3:lem:trace}, the orthogonality \eqref{s8:orth} for ${\Psi}^{\mathrm{nb}}$ and \eqref{s8:E1} give
\[
  \|\Tr{\Phi}\|_{L^2_{t,x}}^2\lesssim N_0^2\int _0^T\!\!\iint {\omega}(N_0r)^2|{\Phi}|^2\lesssim N_0^2\sum_p\int _0^T\!\!\iint {\omega}(N_0r)|{\Psi}_p|^2\lesssim N_0^2\frac{{\mathsf{L}}}{{\mathsf{I}}_0}\lesssim {\mathsf{I}}_0{\mathsf{L}}=K^{t_c} .
\]

\emph{Summation.} By the triangle inequality,
\[
  \big\|\Tr P^r_{\le K^{1-t_c}}{\Psi}\big\|_{L^2_{t,x}}\lesssim K^{t_c/2}\Big(1+\sum_{C_0{\mathsf{I}}_0<N\le K^{1-t_c}}{\mathsf{S}}(N)^{-1/40}\Big)\lesssim K^{t_c/2} ,
\]
because the sum consists of three geometric series: on $[C_0{\mathsf{I}}_0,({\mathsf{I}}_0{\mathsf{N}}_1)^{1/2}]$ where ${\mathsf{S}}=N/{\mathsf{I}}_0$, on $[({\mathsf{I}}_0{\mathsf{N}}_1)^{1/2},{\mathsf{N}}_1]$ where ${\mathsf{S}}={\mathsf{N}}_1/N$, and on $[{\mathsf{N}}_1,K^{1-t_c}]$ where ${\mathsf{S}}=N/{\mathsf{N}}_1$. There is no logarithm. This proves \eqref{s8:E3} and completes the proof of Theorem~\ref{s8:thm:pair}. \qed

\begin{remark}\label{s8:rem:sharp}
The proof shows where the number $t_c$ comes from. The trace of the low block costs ${\mathsf{I}}_0^2\cdot {\mathsf{L}}/{\mathsf{I}}_0$, by the longitudinal estimate. At the first relative frequency above it the force costs $K{\mathsf{I}}_0^{-1-t}$ times the gain ${\mathsf{I}}_0/{\mathsf{N}}_1={\mathsf{L}}/{\mathsf{I}}_0$ of the damping, where $t$ is the exponent of the decay in (H5). The two are equal when ${\mathsf{I}}_0^{3+t}=K$, and with ${\mathsf{L}}=K^{1/5}$ their common value is $K^{t}$ exactly when $(t-\frac15)(3+t)=1$. In Section~\ref{s9} the bound \eqref{s8:E3} closes the bootstrap of the fourth norm if $K^{t_c/2}\le K^{{\varrho}}$, and (H5) holds with the exponent $2{\varrho}$. This is the condition ${\varrho}\ge \rc$.
\end{remark}
\section{Proof of Theorem~\ref{thm:A}}\label{s9}

We complete the bootstrap of Section~\ref{s5}. The setting is the one fixed there. We have $\delta\le\varrho\le\frac13$, a smooth solution $(h,\lambda,A)$ with data of size $\varepsilon$ in $Y$, and a smooth normal variation $w$. The pieces $\phi_k=Q_k\phi$ of $\phi\in\{\lambda,w\}$ have sizes $d_k$, and the assumptions \eqref{s5:boot} hold on $[0,T]$ with the constant $L_0$. For a normalized piece $u=\phi_k/d_k$ we consider the pair
\[
  \Psi(t,x,y)=u(t,x)\,u(t,y),\qquad\Tr\Psi=u^2,\qquad\|u\|_{L^4_{t,x}}^2=\|\Tr\Psi\|_{L^2_{t,x}} .
\]
The improvement \eqref{s5:improve2} of the fourth norm is thus a bound for the trace of $\Psi$. We split $\Psi$ according to the relative frequency, with the projections $P^r_N$ of Section~\ref{s8:ss:thm}. The part with relative frequencies at most $K^{1-t_c}$ is bounded by the pair estimate \eqref{s8:E3}. The part with relative frequencies $N>K^{1-t_c}$ is easier, because the two waves separate fast. It is treated in Section~\ref{s9:ss:high} by a flux argument for the whole piece, without boxes. Sections~\ref{s9:ss:close}--\ref{s9:ss:end} then close the bootstrap and prove the theorem.

Local symbols of this section: $\mathfrak{b}$ (a majorant of the gradient of the metric), $\Xi$ (a cutoff), $\gamma_0$, $c_1$ (small constants), $\mu=\max(\varrho,\zeta)$ with $\zeta=(1-2\varrho)(1+\varrho)/3$ as in Proposition~\ref{s7:prop:coeff}, and the step length $\eta$ of the continuation argument. Shifts of kernels are denoted by $z$.

\subsection{High relative frequencies}\label{s9:ss:high}
\begin{proposition}[High relative frequencies]\label{s9:prop:high}
Assume \eqref{s2:BA} and \eqref{s5:boot} with $C(L_0)\varepsilon\le1$. Then for every normalized piece $u=Q_k\phi/d_k$, $k\ge1$, and every $H\ge1$,
\begin{equation}\label{s9:high}
  \big\|\Tr P^r_{>H}\Psi\big\|_{L^2_{t,x}}\le C\Big(\Big(\frac KH\Big)^{1/2}+K^{\mu/2}\log(2K)\Big),\qquad\mu=\max(\varrho,\zeta),
\end{equation}
with a constant $C$ independent of $L_0$, $K$ and $T$.
\end{proposition}

The proposition follows from a general estimate for one wave in a rough metric, in the spirit of Section~\ref{s8} but much simpler. As in \eqref{s8:eq} we write $\Delta_Gf=\pa_\alpha(G^{\alpha\beta}\pa_\beta f)$.

\begin{lemma}[Relative flux]\label{s9:lem:flux}
Let $G$ be a smooth, real, symmetric matrix function on $[0,T]\times\mathbb{R}^2$. Assume that $\|G-I_2\|_{L^\infty}\le c_0$ for a small absolute constant $c_0$, and that the spatial derivatives of $G$ and of $\pa_tG$ are bounded uniformly in time. Let $\mathfrak{b}\ge0$ be a measurable function such that
\begin{equation}\label{s9:b}
  |\pa_xG(t,x)|\le\mathfrak{b}(t,x),\qquad|G(t,x)-G(t,y)|\le|x-y|\big(\mathfrak{b}(t,x)+\mathfrak{b}(t,y)\big) .
\end{equation}
Let $K\ge1$, and let $f$ be a smooth function with Fourier support in $\{|\xi|\le CK\}$. Assume that $f$ and $\pa_tf$ are continuous from $[0,T]$ to $H^m$ for every $m$, and that $\sup_t\|f(t)\|_{L^2}\le1$. (As in Remark~\ref{s8:rem:qual}, this makes $f$ continuously differentiable in time with values in every $H^m$; uniform bounds alone would not suffice for the flux identity below.) Put $\mathcal{S}_f:=(\I\pa_t+\Delta_G)f$ and
\[
  \mathrm{E}:=\sup_{x_0}\int_0^T\!\!\int|\mathcal{S}_f(t,x)||f(t,x-x_0)|\,dxdt,\qquad\mathrm{D}_0:=K[\mathfrak{b}]_f,\qquad\mathrm{D}_1:=[\pa_tG]_f .
\]
Then for every dyadic $N$ with $1\le N\le CK$ and every angular piece $P^r_N$, the pair $\Psi=f\otimes f$ satisfies
\begin{equation}\label{s9:flux}
  \big\|\Tr P^r_N\Psi\big\|_{L^2_{t,x}}^2\lesssim N^2\int_0^T\!\!\iint\omega(Nr)^2\,|P^r_N\Psi|^2\,dxdydt\lesssim1+\mathrm{E}+\frac KN\big(\mathrm{D}_0+\mathrm{D}_1\big) .
\end{equation}
\end{lemma}

\emph{Idea.} This is the angular estimate of Section~\ref{s8:ss:ang} without the localization to $|r|\le\ell$ and to a slab. The localization was needed there to control the term $\frac12(G(x)-G(y))D_c$ of the flux, in which $D_c$ is of size $K$ while the principal term is of size $N$. Here we simply cut the multiplier off where $|G(x)-G(y)|$ exceeds a small multiple of $N/K$. A derivative of this cutoff costs $(K/N)\mathfrak{b}$, which is the loss $K/N$ in \eqref{s9:flux}. This loss is acceptable exactly when $N$ is large. The commutator of $P^r_N$ with the metric is estimated without using its structure, at the same cost.

\begin{proof}
Norms and inner products without index are those of $L^2([0,T]\times\mathbb{R}^2\times\mathbb{R}^2)$. Let $Y=P^r_N\Psi$.

\emph{Step 1: a rule for coefficients.} The functions $Y$, $K^{-1}D_xY$, $K^{-1}D_yY$ are averages of translates of $\Psi$ and $K^{-1}D\Psi$ with integrable kernels. Let $a(t,x)$ be a coefficient and $Y_1$, $Y_2$ two such functions. By $2|f(x_1)f(x_2)|\le|f(x_1)|^2+|f(x_2)|^2$, the mass bound in the other variable and \eqref{s3:bracketconv},
\begin{equation}\label{s9:rule}
  \int_0^T\!\!\iint\big(|a(t,x)|+|a(t,y)|\big)|Y_1||Y_2|\,dxdydt\lesssim[a]_f ,
\end{equation}
also when $Y_1$, $Y_2$ are translated by arbitrary fixed vectors. In the same way a pairing of a translate of $\Psi$ with a translate of $\mathcal{S}_f\otimes f$ or $f\otimes\mathcal{S}_f$ is at most $\mathrm{E}$.

\emph{Step 2: the multiplier.} Let $\chi_0$ be a smooth function on the symmetric matrices with $0\le\chi_0\le1$, equal to one on $\{|X|\le1\}$ and to zero on $\{|X|\ge2\}$. We fix small constants $\gamma_0$ and $c_1$, take $\Omega$ and $\omega_1$ from \eqref{s8:Omega}, and put
\[
  \Xi:=\chi_0\Big(\frac K{\gamma_0N}\big(G(t,x)-G(t,y)\big)\Big),\qquad a:=\Omega(c_1Nr\cdot e)\,\Xi^2,\qquad \mathrm{w}:=\omega_1(c_1Nr\cdot e)^{1/2}\,\Xi .
\]
Then $0\le a\le1$ and, by \eqref{s9:b},
\begin{equation}\label{s9:da}
\begin{gathered}
  \nabla_xa=c_1N\,e\,\mathrm{w}^2+O\Big(\frac K{\gamma_0N}\mathfrak{b}(x)\Big),\qquad\nabla_ya=-c_1N\,e\,\mathrm{w}^2+O\Big(\frac K{\gamma_0N}\mathfrak{b}(y)\Big),\\
  |\pa_ta|\lesssim\frac K{\gamma_0N}\big(|\pa_tG(x)|+|\pa_tG(y)|\big).
\end{gathered}
\end{equation}
On the support of $\mathrm{w}$ we have $|G(x)-G(y)|\le2\gamma_0N/K$.

\emph{Step 3: commutators.} We verify the hypothesis \eqref{s8:commhyp} of Lemma~\ref{s8:lem:positive}, with $\mathfrak{X}$ the space of the variables $(t,c)$. Let $\mathrm{m}(D_r/N)$ have the Schwartz kernel $k_N$, and denote by a prime the evaluation at the shifted point $(x-\frac z2,y+\frac z2)$. Then $[\mathrm{w},\mathrm{m}(D_r/N)]Y=\int k_N(z)(\mathrm{w}-\mathrm{w}')Y'dz$ and
\[
  \mathrm{w}-\mathrm{w}'=\big(\omega_1(c_1Nr\cdot e)^{1/2}-\omega_1(c_1N(r-z)\cdot e)^{1/2}\big)\Xi'+\omega_1(c_1Nr\cdot e)^{1/2}(\Xi-\Xi') .
\]
The first term is at most $Cc_1N|z|\langle Nz\rangle^2\mathrm{w}'$. For the second we use that $\Xi$ is bounded and Lipschitz in $G(x)-G(y)$, and take the first power of the difference only:
\[
  |\Xi-\Xi'|^2\le2|\Xi-\Xi'|\lesssim\frac K{\gamma_0N}\,|z|\,\big(\mathfrak{b}(x)+\mathfrak{b}(y)+\mathfrak{b}(x-\tfrac z2)+\mathfrak{b}(y+\tfrac z2)\big)
\]
by \eqref{s9:b}. Integrated against $|Y'|^2$ this gives at most $C\gamma_0^{-1}|z|\mathrm{D}_0/N$ by \eqref{s9:rule}. By Minkowski's inequality and $\int|k_N(z)|(N|z|\langle Nz\rangle^2+|z|^{1/2}N^{1/2})dz\lesssim1$,
\begin{equation}\label{s9:comm}
  \big\|[\mathrm{w},\mathrm{m}(D_r/N)]Y\big\|\le Cc_1\|\mathrm{w}Y\|+C_{\gamma_0}\frac{\mathrm{D}_0^{1/2}}N .
\end{equation}
No second power of $\mathfrak{b}$ and no derivative of $\mathfrak{b}$ has been used. With $c_1$ small, Lemma~\ref{s8:lem:positive} gives
\begin{equation}\label{s9:pos}
  \Re\langle e\cdot D_rY,\mathrm{w}^2Y\rangle\ge\frac N{16}\|\mathrm{w}Y\|^2-C_{\gamma_0}\frac{\mathrm{D}_0}N,\qquad\|\mathrm{w}D_rY\|\le CN\|\mathrm{w}Y\|+C_{\gamma_0}\mathrm{D}_0^{1/2} .
\end{equation}
The same argument applies to a multiplier $\mathrm{m}(D_c/K)$ in the centre variable, whose kernel has shifts $|z|\sim K^{-1}$ and does not move $r$. It gives $\|[\mathrm{w},\mathrm{m}(D_c/K)]Y\|\le C_{\gamma_0}(\mathrm{D}_0/(NK))^{1/2}$. Since $D_cY=K\mathrm{m}(D_c/K)Y$ for a suitable compactly supported $\mathrm{m}$, we obtain
\begin{equation}\label{s9:Dc}
  \|\mathrm{w}D_cY\|\le CK\|\mathrm{w}Y\|+C_{\gamma_0}\frac KN\,\mathrm{D}_0^{1/2} ;
\end{equation}
we used $N\le CK$. The constants $C$ in \eqref{s9:pos}, \eqref{s9:Dc} do not depend on $\gamma_0$.

\emph{Step 4: the flux identity.} As in Section~\ref{s8:ss:ang}, $\I\pa_tY=-(\Delta_G^x+\Delta_G^y)Y-[P^r_N,\Delta_G^x+\Delta_G^y]\Psi+P^r_N(\mathcal{S}_f\otimes f+f\otimes\mathcal{S}_f)$, and
\begin{align*}
  \Big[\iint a|Y|^2dxdy\Big]_{t=0}^{t=T}={}&\int\pa_ta\,|Y|^2+2\,\Re\int\big(\nabla_xa\cdot G(x)D_x+\nabla_ya\cdot G(y)D_y\big)Y\,\overline Y\\
  &-2\,\Im\int[P^r_N,\Delta_G^x+\Delta_G^y]\Psi\,a\overline Y+2\,\Im\int P^r_N(\mathcal{S}_f\otimes f+f\otimes\mathcal{S}_f)\,a\overline Y .
\end{align*}
The left side is at most $2$, and the last term is at most $C\mathrm{E}$. By \eqref{s9:da} and \eqref{s9:rule}, the term with $\pa_ta$ costs $C_{\gamma_0}(K/N)\mathrm{D}_1$. The parts of $\nabla a$ that come from $\Xi$ are multiplied by $DY$, which has size $K$; they cost $C_{\gamma_0}(K/N)\,K[\mathfrak{b}]_f=C_{\gamma_0}(K/N)\mathrm{D}_0$. With $G(x)D_x-G(y)D_y=(G(x)+G(y))D_r+\frac12(G(x)-G(y))D_c$ the remaining part of the flux is
\[
  2c_1N\,\Re\int \mathrm{w}^2\,e\cdot\Big(\big(G(x)+G(y)\big)D_r+\tfrac12\big(G(x)-G(y)\big)D_c\Big)Y\,\overline Y .
\]
We replace $G(x)+G(y)$ by $2I_2$ with an error $2c_0\|\mathrm{w}Y\|\|\mathrm{w}D_rY\|$, and bound the term with $D_c$ by $\gamma_0(N/K)\|\mathrm{w}Y\|\|\mathrm{w}D_cY\|$, using the support of $\mathrm{w}$. By \eqref{s9:pos} and \eqref{s9:Dc} the expression is at least
\[
  2c_1N\Big(\frac N8-C(c_0+\gamma_0)N\Big)\|\mathrm{w}Y\|^2-C_{\gamma_0}N\|\mathrm{w}Y\|\,\mathrm{D}_0^{1/2}-C_{\gamma_0}\mathrm{D}_0\ge c\,N^2\|\mathrm{w}Y\|^2-C_{\gamma_0}\mathrm{D}_0 ,
\]
if $c_0$ is small compared with an absolute constant and $\gamma_0$ is small compared with a constant that depends only on the constant $C$ of the Fourier support of $f$. The dependence on $C$ comes through $N\le CK$. We now fix $\gamma_0$; in Proposition~\ref{s9:prop:high} the support constant is $4$.

\emph{Step 5: the commutator.} With $\Psi^z(x,y)=\Psi(x-\frac z2,y+\frac z2)$, as in \eqref{s8:frc},
\[
  -\int[P^r_N,\Delta^x_G]\Psi\,a\overline Y=\int k_N(z)\int\big(G(x-\tfrac z2)-G(x)\big)D_x\Psi^z\cdot\overline{D_x(aY)}\,dz ,
\]
and similarly in $y$. If the derivative falls on $Y$, we use $|G(x-\frac z2)-G(x)|\le|z|(\mathfrak{b}(x)+\mathfrak{b}(x-\frac z2))$, the first moment $\int|k_N||z|\lesssim N^{-1}$ and \eqref{s9:rule}: the cost is $K^2[\mathfrak{b}]_f/N=(K/N)\mathrm{D}_0$. If it falls on $\Omega(c_1Nr\cdot e)$, the same bound gives $\mathrm{D}_0$. If it falls on $\Xi^2$, we bound the difference of the metric by a constant and use the single factor $(K/N)\mathfrak{b}$ of \eqref{s9:da}: the cost is $(K/N)\mathrm{D}_0$ again. In no case does a product of two factors $\mathfrak{b}$ occur.

\emph{Step 6: conclusion.} Steps 4 and 5 give $N^2\|\mathrm{w}Y\|^2\lesssim1+\mathrm{E}+(K/N)(\mathrm{D}_0+\mathrm{D}_1)$. Where $\Xi=1$ we have $\omega(Nr)^2\lesssim \mathrm{w}^2$. Where $\Xi\ne1$ we have $|G(x)-G(y)|>\gamma_0N/K$, hence $1\le(K/(\gamma_0N))|r|(\mathfrak{b}(x)+\mathfrak{b}(y))$ and
\[
  N^2\omega(Nr)^2\,\mathbf{1}_{\{\Xi\ne1\}}\lesssim N\omega(Nr)|r|\cdot K\big(\mathfrak{b}(x)+\mathfrak{b}(y)\big)\le K\big(\mathfrak{b}(x)+\mathfrak{b}(y)\big) ,
\]
which costs $\mathrm{D}_0$ by \eqref{s9:rule}. This proves the second inequality of \eqref{s9:flux}; the first is Lemma~\ref{s3:lem:trace}.
\end{proof}

\begin{proof}[Proof of Proposition~\ref{s9:prop:high}]
We apply Lemma~\ref{s9:lem:flux} to $f=u/C$, where $C$ is the constant of \eqref{s5:massbound}, with the metric $G:=g^{-1}_{<k}$ of the localized equation \eqref{s5:eqk}. That equation reads
\[
  (\I\pa_t+\Delta_G)u=\mathcal{S}_u,\qquad\mathcal{S}_u:=d_k^{-1}\mathbf{N}_k-\I\,U^\alpha_{<k}\pa_\alpha u+B_{<k}u .
\]
A piece $Q_k\phi$ is a sum of boundedly many pieces in cones. For a piece in a cone, $u$ is a test wave with constant $\Upsilon=1$ (Definition~\ref{s7:def:test}). Hence the brackets along $u$ are bounded by Proposition~\ref{s7:prop:coeff}. We check the three quantities of the lemma. All bounds are of the form $C(L_0)\varepsilon\le1$ times a power of $K$.

\emph{The metric.} Let $\mathfrak{b}:=C\sum_{M}\mathcal{K}_M*|\pa_x\dot P_m(G-I_2)|$, the sum over all dyadic $M\lesssim K$. Each $\pa_x\dot P_mG$ is reproduced by a kernel bounded by $C\mathcal{K}_M$, which gives the first part of \eqref{s9:b}. Lemma~\ref{s3:lem:endpoint} gives the second part. By \eqref{s3:bracketconv} and (C1) for $a=g^{-1}-I_2$,
\[
  \mathrm{D}_0=K[\mathfrak{b}]_u\lesssim\sum_{M\lesssim K}b_M\lesssim C(L_0)\,\varepsilon\Big(1+\sum_{1<M\le K}\big(M^{-2\varrho}+K^{-\varrho}+(M/K)^{0.99}\big)\Big)\lesssim C(L_0)\,\varepsilon ,
\]
since $K^{-\varrho}\log K$ is bounded. Here the term $1$ in the bracket is the contribution of all $M\le1$, which (C1) bounds by $\sum_{M\le1}b_M\lesssim\varepsilon$; the sum covers the range $1<M\le K$. By (C3) with $M=K$, $\mathrm{D}_1=[\pa_tg^{-1}_{<k}]_u\lesssim C(L_0)\varepsilon$.

\emph{The source.} By \eqref{s7:sourcebound}, the part $d_k^{-1}\mathbf{N}_k$ contributes $C(L_0)\varepsilon$ to $\mathrm{E}$. For the transport term we use the Cauchy--Schwarz inequality with the measure $|U_{<k}|dxdt$, and then \eqref{s3:bracketconv}. The latter applies because $K^{-1}\pa_xu$ is a convolution of $u$ with an integrable kernel. We obtain
\[
  \sup_{x_0}\int_0^T\!\!\int|U_{<k}||\pa_xu||u^{x_0}|\,dxdt\lesssim K[U_{<k}]_u\lesssim K\big([\pa_xh]_u+[W]_u+\sum_{m\ge0}[P_mA]_u\big)\lesssim C(L_0)\,\varepsilon\,K^{\zeta} ,
\]
by $U=\mathfrak{g}\mathscr{A}$ and (C1), (C4), (C5). Here the connection $A$ enters without a derivative, and the last bound of (C5) is the price. For the potential, \eqref{s6:bracketL2} and \eqref{s7:C0} give $[B_{<k}]_u\lesssim L_0^2K^{\varrho}\|B_*\|_{L^2_{t,x}}\lesssim C(L_0)\varepsilon K^{\varrho}$. Hence $\mathrm{E}\lesssim C(L_0)\varepsilon K^{\mu}\le K^\mu$.

\emph{Summation.} By \eqref{s9:flux}, $\|\Tr P^r_N\Psi\|_{L^2_{t,x}}^2\le C(K^{\mu}+K/N)$ for every angular piece with $1\le N\le CK$, with $C$ independent of $L_0$. For $N>CK$ the piece vanishes because of the Fourier support of $u$. We take square roots, using $(a+b)^{1/2}\le a^{1/2}+b^{1/2}$, and sum over the $O(\log(2K))$ dyadic numbers $H<N\le CK$. The terms $K^{\mu/2}$ give $K^{\mu/2}\log(2K)$, and the terms $(K/N)^{1/2}$ form a geometric series with sum $\lesssim(K/H)^{1/2}$. This is \eqref{s9:high}.
\end{proof}

\subsection{Closing the bootstrap for \texorpdfstring{$\rc\le\varrho\le\frac13$}{regularities from the threshold to one third}}\label{s9:ss:close}
\begin{proposition}[Improvement of the fourth norm]\label{s9:prop:L4}
Let $\rc\le\varrho\le\frac13$. Assume \eqref{s2:BA} and \eqref{s5:boot} on $[0,T]$ with $C(L_0)\varepsilon\le1$. Then \eqref{s5:improve2} holds: for all pieces, $\|Q_k\phi\|_{L^4_{t,x}}\le C_*2^{\varrho k/2}d_k$ with a constant $C_*$ that depends only on $\delta$, $\varrho$ and the cutoffs, and not on $L_0$.
\end{proposition}
\begin{proof}
Let $u=Q_k\phi/d_k$. By Proposition~\ref{s7:prop:H} there is $K_0$, independent of $L_0$, with the following property. For $K\ge K_0$, let $u_p=R_pu$ be the pieces of $u$ in the boxes of width $\mathsf{B}=K^{3/5}$, with the list of neighbouring pairs. These pieces satisfy the standing assumptions and the hypotheses (H1)--(H7) of Section~\ref{s8:ss:setting}, with the metrics $G=P_{\le\mathsf{M}}g^{-1}$, $G'=P_{\le\mathsf{M}'}g^{-1}$ and with constants independent of $L_0$. Since $u=\sum_pu_p$, the conclusion \eqref{s8:E3} of Theorem~\ref{s8:thm:pair} applies to $\Psi=u\otimes u$: after enlarging $K_0$,
\[
  \big\|\Tr P^r_{\le K^{1-t_c}}\Psi\big\|_{L^2_{t,x}}\le CK^{t_c/2}\qquad(K\ge K_0) .
\]
Proposition~\ref{s9:prop:high} with $H=K^{1-t_c}$ bounds the rest:
\[
  \big\|\Tr P^r_{>K^{1-t_c}}\Psi\big\|_{L^2_{t,x}}\le C\big(K^{t_c/2}+K^{\mu/2}\log(2K)\big) .
\]
Now $t_c/2=\rc\le\varrho$. We also have $\mu<2\varrho$. This is clear if $\mu=\varrho$. Otherwise $\mu=\zeta$, and since $(1-2\varrho)(1+\varrho)=1-\varrho-2\varrho^2$,
\[
  \tfrac13(1-2\varrho)(1+\varrho)<2\varrho\iff1-\varrho-2\varrho^2<6\varrho\iff2\varrho^2+7\varrho>1 .
\]
This holds for $\varrho>(\sqrt{57}-7)/4=0.137\ldots$, in particular for $\varrho\ge\rc=0.243\ldots$. Hence $K^{\mu/2}\log(2K)\le C_\varrho K^{\varrho}$ and
\[
  \|u\|_{L^4_{t,x}}^2=\|\Tr\Psi\|_{L^2_{t,x}}\le C'K^{\varrho}\qquad(K\ge K_0) .
\]
For $K<K_0$, and for the unit block $k=0$, Bernstein's inequality and \eqref{s5:massbound} give $\|u\|_{L^4_{t,x}}\lesssim K_0^{1/2}\sup_t\|u(t)\|_{L^2}\lesssim K_0^{1/2}$. The proposition holds with $C_*:=(C')^{1/2}+CK_0^{1/2}$.
\end{proof}

The regularity enters this proof in two places. The first is the comparison $K^{t_c/2}\le K^{\varrho}$ of the bound of the pair estimate with the bound allowed by assumption (b). The second is hypothesis (H5): along a wave the metric at frequency $M$ costs $M^{-2\varrho}$ (item (C1) of Proposition~\ref{s7:prop:coeff}), and the pair estimate needs $M^{-t_c}$. Both say $\varrho\ge\rc$. All the other inequalities have room and are satisfied by the single set of parameters of Table~\ref{s8:tab:param} on the whole interval $[\rc,\frac13]$, see Remark~\ref{s7:rem:mono}.

\begin{proposition}[Normal variations]\label{s9:prop:w}
Let $\rc\le\varrho\le\frac13$. There are $\varepsilon_1>0$ and $C_0$, depending only on $\delta$ and $\varrho$, such that for every smooth admissible datum with $\|\mathbf{d}\|_Y\le\varepsilon_1$ and every smooth normal variation $w$ of its solution, the assumptions \eqref{s5:boot} hold on $[0,1]$ with $L_0=2C_*$, and
\begin{equation}\label{s9:L2w}
  \sup_{0\le t\le1}\|w(t)\|_{L^2}\le C_0\|w(0)\|_{L^2} .
\end{equation}
\end{proposition}
\begin{proof}
\emph{Order of the constants.} $C_*$ is the constant of Proposition~\ref{s9:prop:L4}; we may assume that it also exceeds the constants needed at $T=0$ below. We put $L_0:=2C_*$. This fixes the constant $C(L_0)$ of Propositions~\ref{s7:prop:coeff}--\ref{s7:prop:H}. We then choose $\varepsilon_1$ so small that Theorem~\ref{s2:thm:apriori} applies and that $C(L_0)\varepsilon\le\frac12$ for $\varepsilon\le C\varepsilon_1$, where $C\varepsilon_1$ bounds the size of the solution in \eqref{s2:BA}. The constant $L_0$ was chosen before $\varepsilon_1$. It enters the estimates of Sections~\ref{s7} and \ref{s9:ss:high} only through the product $C(L_0)\varepsilon$, and the constants $K_0$ and $C_*$ do not depend on $L_0$. So the choice is not circular.

\emph{The improvement.} Suppose that \eqref{s5:boot} holds on $[0,T]$. Then, on the same interval and for all pieces of $\lambda$ and of $w$, Proposition~\ref{s7:prop:source} and Proposition~\ref{s9:prop:L4} give
\[
  \mathcal{S}(Q_k\phi)\le C(L_0)\,\varepsilon\,d_k^2\le\tfrac12d_k^2,\qquad\|Q_k\phi\|_{L^4_{t,x}}\le C_*2^{\varrho k/2}d_k=\tfrac12L_0\,2^{\varrho k/2}d_k .
\]

\emph{Continuation in steps.} If $w(0)=0$ then $w=0$ by the mass law \eqref{s4:masslaw} and Gronwall's inequality on this smooth background. In this case we omit the zero field from the bootstrap. In all cases we take $\varepsilon>0$ as an upper bound for the data size. For an interval $J\subset[0,1]$ we write $\mathcal{S}_J(Q_k\phi)$ for the quantity \eqref{s5:S} computed on $J$. It is a sum of time integrals and of suprema over shifts of time integrals, and is therefore subadditive: $\mathcal{S}_{[0,T+\eta]}\le\mathcal{S}_{[0,T]}+\mathcal{S}_{[T,T+\eta]}$. The fourth power of the $L^4$ norm is additive in the interval.

We first choose a step $\eta>0$, depending on the fixed smooth solution and variation, such that for every piece and every interval $J$ of length at most $\eta$
\begin{equation}\label{s9:step}
  \mathcal{S}_J(Q_k\phi)\le\tfrac12d_k^2,\qquad\|Q_k\phi\|^4_{L^4(J\times\mathbb{R}^2)}\le\tfrac12\big(L_0\,2^{\varrho k/2}d_k\big)^4 .
\end{equation}
This is possible because the left sides are at most $C_A2^{-Ak}|J|$ for every $A$, while the right sides are at least a fixed power of $2^{-k}$. Indeed $Q_k\phi$ and its space and time derivatives are bounded by $C_A2^{-Ak}$ in $L^\infty_tL^2_x$ for every $A$, by smoothness and the equation; this is also true for $\mathbf N_k$, up to polynomial factors in $K$. Indeed, by \eqref{s5:eqk}, $\mathbf N_k$ is a sum of $\pa_t\phi_k$, of $\phi_k$ and of at most two spatial derivatives of $\phi_k$, with coefficients bounded by \eqref{s2:BA}. Each spatial derivative of $\phi_k$ costs at most a factor $CK$, by Bernstein's inequality. So the source products decay rapidly in $L^\infty_tL^1_x$, also after the momentum derivative by frequency support. In the last sum of \eqref{s5:S} the bound $\sum_{M\le K}M\|\dot P_m U_{<k}\|_{L^\infty}\lesssim K^2\|U\|_{L^\infty_tL^2_x}$ holds uniformly in the shifts, and the fourth norm is bounded by Bernstein's inequality.

On the other side $d^\lambda_k=\varepsilon2^{-\varrho k}$, and $d_k^w\ge2^{-k/8}\|P_0w(0)\|$, or a similar bound with another fixed block, by \eqref{s5:sizes}.

Now suppose that \eqref{s5:boot} holds on $[0,T]$. By the improvement, $\mathcal{S}_{[0,T]}(Q_k\phi)\le\frac12d_k^2$ and $\|Q_k\phi\|^4_{L^4([0,T]\times\mathbb{R}^2)}\le2^{-4}(L_0\,2^{\varrho k/2}d_k)^4$. Adding \eqref{s9:step} for $J=[T,T+\eta]$ gives
\[
  \mathcal{S}_{[0,T+\eta]}(Q_k\phi)\le d_k^2,\qquad\|Q_k\phi\|^4_{L^4([0,T+\eta]\times\mathbb{R}^2)}\le\big(2^{-4}+\tfrac12\big)\big(L_0\,2^{\varrho k/2}d_k\big)^4,
\]
so \eqref{s5:boot} holds on $[0,T+\eta]$. On $[0,\eta]$ it holds by \eqref{s9:step} alone. After at most $1/\eta$ steps it holds on $[0,1]$. The step $\eta$ depends on higher norms of the fixed solution, but it is used only to reach the time $1$; the constants of the estimates do not depend on it.

\emph{From the pieces to $w$.} By \eqref{s5:massbound} for the pieces $P_kw$ and by \eqref{s5:envelope},
\[
  \sup_{0\le t\le1}\|w(t)\|_{L^2}^2\lesssim\sum_{k\ge0}\sup_{0\le t\le1}\|P_kw(t)\|_{L^2}^2\lesssim\sum_{k\ge0}(d^w_k)^2\lesssim\|w(0)\|_{L^2}^2 .
\]
The slowly varying sequence $d_k^w$ was needed only to sum the interactions of separated frequencies in Sections~\ref{s6} and \ref{s7}, where $\theta_0<\frac12$ is used. Its sum of squares is still comparable to the mass of $w(0)$.
\end{proof}

\subsection{The case \texorpdfstring{$\varrho>\frac13$}{above one third}}\label{s9:ss:third}
For $\frac13<\varrho<\frac12$ no new estimate is needed. Splitting at $|\xi|=1$ gives $\|h_0\|_{\dot H^{1+1/3}}\le \|h_0\|_{\dot H^{1-\delta}}+\|h_0\|_{\dot H^{1+\varrho}}$, and $H^\varrho\subset H^{1/3}$. Thus the size at $\frac13$ is at most $C\|\mathbf d\|_Y$. The smooth solution and its normal variations are the same objects, and the estimate \eqref{s9:L2w} does not contain $\varrho$. Proposition~\ref{s9:prop:w}, applied at the regularity $\frac13$, therefore gives \eqref{s9:L2w} with the same $C_0$ if $\|\mathbf d\|_Y\le\varepsilon_1/C$, where $\varepsilon_1$ is chosen at $\frac13$ (compare Remark~\ref{s5:rem:third}).

\subsection{Conclusion}\label{s9:ss:end}
\begin{proof}[Proof of Theorem~\ref{thm:A}]
Let $\rc\le\varrho<\frac12$ and let $\delta>0$ be small, $\delta\le\varrho$. By Proposition~\ref{s9:prop:w} for $\varrho\le\frac13$, and by Section~\ref{s9:ss:third} for $\varrho>\frac13$, there are $\varepsilon_1$ and $C_0$ such that every normal variation $w$ of the solution of a smooth admissible datum with $\|\mathbf{d}\|_Y\le\varepsilon_1$ satisfies \eqref{s9:L2w}. This is the hypothesis \eqref{s4:L2w} of Proposition~\ref{s4:prop:reduction}. The normal variations of Definition~\ref{s4:def:variation} are smooth solutions of \eqref{s5:eqw0} with finite Sobolev norms, as required in Section~\ref{s5}. The constant $C_0$ does not depend on higher norms. Proposition~\ref{s4:prop:reduction} then gives $\varepsilon_2>0$ such that (A1)--(A3) of Definition~\ref{s2:def:limits} hold for all admissible data with $\|\mathbf{d}\|_Y\le\varepsilon_2$. Hence the flow is well-posed at the regularity $\varrho$.
\end{proof}

We end with a summary of the logical structure of the proof. The a priori bound of \cite{ZZ26} (Theorem~\ref{s2:thm:apriori}) provides the smooth solutions and the bounds \eqref{s2:BA}. The uniqueness and the continuous dependence of their limits are reduced in Section~\ref{s4} to the single estimate \eqref{s4:L2w} for the linearized flow in the normal direction, which has no loss of derivatives. That estimate is proved by a bootstrap for the frequency pieces of $\lambda$ and of $w$ together, with two assumptions. Assumption (a) concerns the sources of mass and momentum. It is improved in Section~\ref{s7} by the lateral estimates of Section~\ref{s6} and the structure of the equations of the metric and of the connection. Assumption (b) bounds the fourth norm with the loss $K^{\varrho/2}$, and it is improved in Sections~\ref{s8} and \ref{s9:ss:high}. Because of the cubic term \eqref{s5:comparable}, assumption (b) cannot be weakened. The bound that we prove for the fourth norm of a normalized piece is $K^{t_c/4}$; the two are compatible when $\varrho\ge\rc$. Sections~\ref{s10} and \ref{s11} show that below $\rc$ the conclusion itself fails.
\section{The guided train}\label{s10}

In this section we fix one frequency level $K$ and construct, on a time interval of length about $1/2$, three approximate solutions of the graph equation \eqref{s4:graph},
\[
  \pa_tu=\mathcal N(u)=J_0\,S(Du)\,g^{ij}(Du)\,\pa_{ij}u ,
\]
for heights $u:\mathbb R^2\to\mathbb R^2\cong\mathbb C$. Each of them consists of a slowly varying background of small amplitude, which we call the \emph{guide}, and of a wave packet of frequency $K$, the \emph{beam}, which travels along the $X_1$ axis with speed $2K$ and is kept together by the guide. The three solutions have the same guide. Their beams differ at the entrance by a relative amount $K^{-\theta}$, and at the exit by an amount of order one. All three have a residual $K^{-n_*}$, for any prescribed $n_*$. The integral of $\|D^2V\|^2_{L^\infty}$ is bounded by a fixed multiple of $\log K$, so Corollary~\ref{s4:cor:stab} applies to them. Section~\ref{s11} couples the trains of different levels.

The reader need not know anything about optics. Each device below is introduced by the property of the Schr\"odinger equation that it uses, and the reason for each choice of a parameter is given where the choice is made.

\emph{Symbols local to this section.} $(x,y)$ are the coordinates of a chart adapted to the guide, $x$ along the track and $y$ across it; $s$ is the time elapsed along the track and $z$ the position inside the beam, see \eqref{s10:sz}; $\zeta$ is the frequency dual to $z$. The letters $\nu$, $\eta$, $T_c$, $\Omega$, $\mathsf S$, $\mathsf r$, $\mathsf m$, $\mathsf d$ are defined in Table~\ref{s10:tab}. $G$ is the guide, $m=\mathbf n_1+\I\mathbf n_2$ its complex normal vector, $\beta$ the normal height of the beam and $f$ its profile. $\mathrm B$, $\mathrm B_0$, $\mathrm h$, $\mathrm n_0$, $\mathrm b$, $\mu$ describe the pattern of the guide (Section~\ref{s10:ss:back}). $\vartheta$ is the factor \eqref{s10:vartheta}, $Y=\sqrt\vartheta\,y$. $(\mathsf q,\mathsf p)$ are position and momentum in the units of a lens, $\hbar$ is the small number \eqref{s10:hbar}, $\Lambda$ the strength of a plate, $\varsigma=\eta\zeta$. $\sigma_1,\sigma_2,\sigma_3$ are the Pauli matrices. $p=(p_0,p_1)$ and $q$ are the active and the complementary part of a profile, $\varkappa$ is the parameter of the solutions \eqref{s10:sep}, $\iota\in\{0,+,-\}$ labels the three trains. We write $D=-\I\pa$ for derivatives acting on waves.

\subsection{The statement and the parameters}\label{s10:ss:statement}
Let $0<\varrho<\rc$ be the regularity of the data. We fix a number $\varrho_1$ and a small number $\nu$ with
\begin{equation}\label{s10:rho1}
  \max\big(\varrho,\tfrac{9}{40}\big)\le\varrho_1<\rc,\qquad
  0<\nu<\min\Big(10^{-3},\ \tfrac14\Big(\frac15+\frac{1}{3+2\varrho_1}-2\varrho_1\Big)\Big),
\end{equation}
and put
\begin{equation}\label{s10:alphas}
  \alpha_\perp:=\frac{1}{3+2\varrho_1}-\nu,\qquad\alpha_\parallel:=\frac15-\nu,\qquad K_\perp=K^{\alpha_\perp},\quad K_\parallel=K^{\alpha_\parallel}.
\end{equation}
The right side of \eqref{s10:rho1} is positive because $\varrho_1<\rc$: the inequality $\frac15+\frac1{3+2\varrho_1}>2\varrho_1$ is the same as $5\varrho_1^2+7\varrho_1-2<0$, and $\rc=(\sqrt{89}-7)/10$ is the positive root of this polynomial. With these choices
\begin{equation}\label{s10:exprange}
  0.286<\alpha_\perp+\nu<0.290,\qquad\alpha_\perp+\alpha_\parallel-2\varrho_1\ge2\nu>0 .
\end{equation}
We also fix an exponent $\theta>0$ (in Section~\ref{s11} it is the exponent of the coupling between two levels), and we write
\begin{equation}\label{s10:Gamma}
  c:=\frac{1}{2\sqrt2},\qquad\Gamma:=2\theta\log K,\qquad a:=\sqrt{\Gamma/c} .
\end{equation}

\begin{proposition}[The guided train]\label{s10:prop:train}
Let $\varrho_1,\nu,\theta$ be as above and let $n_*\ge1$. Put $c_1:=\nu/8$. There is a constant $K_0$, depending on $\varrho_1,\nu,\theta,n_*$, such that for every dyadic $K\ge K_0$ and every $t_0\in[0,K^{-1.04}]$ there are a time $t_e$, a point $x_e$ and three smooth functions
\[
  V^\iota:[t_0,t_e]\times\mathbb R^2\to\mathbb C,\qquad\iota\in\{0,+,-\},
\]
with the following properties.
\begin{enumerate}
\item[(a)] \emph{Duration.} $|t_e-t_0-\tfrac12|\le K^{-2/5+3\nu}$ and $|x_e-2K(t_e-t_0)|\le K^{1/5}$.
\item[(b)] \emph{Residual.} $\|\pa_tV^\iota-\mathcal N(V^\iota)\|_{L^\infty_tH^4}\le K^{-n_*}$.
\item[(c)] \emph{Size.} Uniformly in $t$,
\[
  \|V^\iota\|_{L^\infty}+\|DV^\iota\|_{L^\infty}+\|D^2V^\iota\|_{H^{\varrho_1}}\le K^{-c_1},\qquad\|D^jV^\iota\|_{L^2}\le C_jK^{j}\quad(j\ge1),
\]
and $\|V^\iota\|_{L^2}\le CK^{2}$. In particular $\|V^\iota\|_{\mathcal H}\le K^{-c_1}$ and $\|V^\iota\|_{H^m}\le C_mK^{m+2}$ for every $m$. Also $V^\iota\in C^1([t_0,t_e];H^m)$ for every $m$.
\item[(d)] \emph{Curvature.} With $a_0=4\sqrt2\,\theta+1$,
\begin{equation}\label{s10:curv}
  \int_{t_0}^{t_e}\|D^2V^\iota(t)\|_{L^\infty}^2\,dt\le a_0\log K .
\end{equation}
The constant $a_0$ does not depend on $n_*$.
\item[(e)] \emph{Structure.} $V^\iota=G+V^\iota_{\mathrm{low}}+V^\iota_{\mathrm{beam}}$. The guide $G$ is the same for the three trains. It has derivative scale at most $K^{0.30}$ in the sense of Lemma~\ref{s10:lem:guide}(iv), it is defined on the whole interval $[t_0-1,t_0+K^{\nu/10}]$ of that lemma, and it satisfies the residual bound (i) of that lemma there. The low response $V^\iota_{\mathrm{low}}$ has derivative scale at most $K^{3/5}$. It vanishes at $t=t_0$ and satisfies $\|D^jV^\iota_{\mathrm{low}}\|_{L^2}\le C_jK^{-2.1+3j/5}$. The principal carrier of the beam has frequency $K$. At each time the beam is concentrated, up to terms $O(K^{-n})$ for every $n$, in the disk of radius $K^{0.22}$ about $(2K(t-t_0),0)$. Proposition~\ref{s10:prop:ends} gives the precise form of the three parts near $t_0$ and near $t_e$.
\item[(f)] \emph{Asymmetry.} The principal dwell comb has two classes of sites, $K_\perp X_2\in4\mathbb Z$ and $4\mathbb Z+2$. On the core $\tilde\chi=1$ of \eqref{s10:profiles}, the leading deviations of its two entrance amplitudes from the symmetric train have opposite signs and relative magnitude comparable to $K^{-\theta}$. At the exit on this core the leading profile of the $+$ train lies entirely in the first class and that of the $-$ train entirely in the second, with equal amplitudes for train $0$. Proposition~\ref{s10:prop:ends}(v) specifies the errors and the profiles off the core.
\end{enumerate}
\end{proposition}

The proof occupies the rest of the section and is completed in Section~\ref{s10:ss:summary}. We first explain the design and the three counts that fix the exponents. These counts are the reason for the number $\rc$.

\subsubsection*{The design}
A wave of frequency $K$ on a surface with induced metric $g$ solves, to leading order, $\I\pa_t\beta+\Delta_g\beta=0$. If the metric is conformal, $g=(1+\mathrm B)I$ with a small function $\mathrm B$, this is $(1+\mathrm B)\I\pa_t\beta+\Delta\beta=0$, and for $\beta=e^{\I(Kx-K^2t)}f$ the function $\mathrm B$ enters as the potential $-K^2\mathrm B$:
\[
  \I\pa_tf+2\I K\pa_xf+\Delta f+K^2\mathrm Bf+\ldots=0 .
\]
So where $\mathrm B$ has a maximum across the track, the beam sees a potential well. The guide is designed through its function $\mathrm B$. It consists of two kinds of pieces which alternate along the track.

In the \emph{dwell} pieces $\mathrm B$ is a row of wells of spacing $K_\perp^{-1}$ across the track. The beam sits in the ground states of these wells, with the same longitudinal profile of length $K_\parallel^{-1}$ in each. Here the cubic term of \eqref{s4:graph} acts; it is the source of the instability. The wells prevent the dispersion across the track. Nothing prevents the dispersion along the track, which changes the profile in the time $K_\parallel^{-2}$.

The \emph{optical} pieces repair this. During a short time they act on the beam by a fixed sequence of linear maps, the lenses and plates. Their total effect multiplies the longitudinal Fourier transform of the profile by $e^{+\I T_c K_\parallel^2\zeta^2}$, which is the inverse of the dispersion accumulated during one period $T_c\approx K_\parallel^{-2}$. They also couple neighbouring wells weakly. One dwell and one optical piece form a \emph{cycle}; there are about $K_\parallel^2$ cycles.

\subsubsection*{Three counts}
The data norm must be small and the construction must close; this limits the exponents as follows. We first argue without the small losses $\nu$.

\emph{The wells.} A surface whose metric is conformal with factor $1+\mathrm B$ is obtained from a height which rotates in the normal plane along the track, $e^{\I\mu x}\mathrm b(y)$, for which $\mathrm B=\mu^2\mathrm b^2$ (Section~\ref{s10:ss:back}). Wells of width $K_\perp^{-1}$ must have the depth $K^2\mathrm B\approx K_\perp^2$, so $\mu\mathrm b\approx K_\perp/K$. The second derivatives of the height are of size $\max(\mu^2,K_\perp^2)\mathrm b$, which is least for $\mu=K_\perp$, namely $K_\perp^2/K$. They live at frequency $K_\perp$ on a strip of length $K$ and width about $K_\perp^{-1}$. Hence
\begin{equation}\label{s10:cost}
  \|D^2G_{\mathrm{wells}}\|^2_{H^{\varrho}}\approx K_\perp^{2\varrho}\Big(\frac{K_\perp^2}{K}\Big)^2\frac{K}{K_\perp}=\frac{K_\perp^{3+2\varrho}}{K},\qquad
  \|D^2V_{\mathrm{beam}}\|^2_{H^{\varrho}}\approx\frac{K^{2\varrho}}{K_\perp K_\parallel} .
\end{equation}
The second count is that of the beam: its second derivatives are of size one, at frequency $K$, on a set of area $(K_\perp K_\parallel)^{-1}$. The first quantity is small if $\alpha_\perp<1/(3+2\varrho)$, the second if $\alpha_\perp+\alpha_\parallel>2\varrho$.

\emph{The optical pieces.} They must cancel the phase $e^{-\I T_cK_\parallel^2\zeta^2}$. The guide is, at the scale of the beam, independent of time, and every part of the beam crosses the same guide. The only way in which a static guide distinguishes the longitudinal frequencies is the following: a wave of frequency $K+K_\parallel\zeta$ sees the potential $K^2\mathrm B$ multiplied by $(1+2K_\parallel\zeta/K)^{1/2}=1+K_\parallel\zeta/K+\ldots$ (see \eqref{s10:Lhat}). A piece of the guide which multiplies the beam by a phase $e^{\I\Lambda}$ therefore produces the phase $\Lambda+(\Lambda K_\parallel/K)\zeta$. An angle of size $\zeta$, \emph{linear} in $\zeta$, costs a phase of the large size $\Lambda\approx K/K_\parallel$. Section~\ref{s10:ss:cycle} shows how angles linear in $\zeta$, applied to two different transverse states of the beam by two operations which do not commute, produce an angle quadratic in $\zeta$. The two operations are \emph{plates} and \emph{lenses}. A plate puts a phase $\pm\Lambda$ on alternate parts of the beam. A lens is a quadratic potential $\mathsf a^2y^2$ acting for the time $\mathsf a^{-1}$. It rotates the phase plane of $(y,D_y)$, and we use it to magnify the beam across the track to the width $R$ and to exchange position and frequency. These operations impose three conditions.

First, the optical pieces of all $K_\parallel^2$ cycles must occupy a small part of the time: $\mathsf a\gg K_\parallel^2$.

Second, a lens of strength $\mathsf a$ on a beam of width $R$ needs $K^2\mathrm B\approx\mathsf a^2R^2$ on an area $(K/\mathsf a)\times R$. With $\mu=1/R$ the height is $\mathrm b=R\sqrt{\mathrm B}$, its second derivatives are $\sqrt{\mathrm B}/R=\mathsf a/K$, and the square of their $L^2$ norm is $(\mathsf a/K)^2(K/\mathsf a)R=\mathsf aR/K$ for one lens, hence $\mathsf aRK_\parallel^2/K$ for all cycles.

Third, a plate of strength $\Lambda=K/K_\parallel$ acting for the time $\mathsf a^{-1}$ needs $K^2\mathrm B\approx\mathsf a\Lambda$, that is $\mathrm B\approx\mathsf a/(KK_\parallel)$, on the same area; the same computation gives $(\mathrm B/R^2)(K/\mathsf a)R\,K_\parallel^2=K_\parallel/R$ for all cycles. At derivative scale $1/R<1$ the $H^\varrho$ estimate costs only a constant more than the $L^2$ estimate. Thus
\begin{equation}\label{s10:cost2}
  \mathsf a\ge K_\parallel^2,\qquad R\ge K_\parallel,\qquad\mathsf a\,R\,K_\parallel^2\le K\qquad\Longrightarrow\qquad K_\parallel^5\le K .
\end{equation}
So $\alpha_\parallel\le1/5$, and the three requirements $\alpha_\perp<1/(3+2\varrho)$, $\alpha_\parallel<1/5$, $\alpha_\perp+\alpha_\parallel>2\varrho$ are compatible exactly when $\varrho<\rc$, as computed after \eqref{s10:alphas}.

\subsubsection*{The parameters}
Table~\ref{s10:tab} lists the parameters of the construction. The losses are powers of the single small number $\nu$. The auxiliary number $\eta=K^{-\nu/20}$ is the ratio of the width of a tooth of the beam to the spacing of the wells.

\begin{table}[ht]
\caption{Parameters of one level.}\label{s10:tab}
\begin{tabular}{lll}
\toprule
symbol & value & meaning\\
\midrule
$K_\perp$ & $K^{\alpha_\perp}$, see \eqref{s10:alphas} & inverse spacing of the wells\\
$K_\parallel$ & $K^{1/5-\nu}$ & inverse length of the beam\\
$\eta$ & $K^{-\nu/20}$ & width of a tooth divided by the spacing\\
$\eta^{-1/2}$ & & number of occupied wells\\
$T_c$ & $\eta^2/K_\parallel^2$ & duration of one cycle\\
$\mathsf a$ & $K^{2/5-\nu}$ & strength of a lens; it acts for the time $O(\mathsf a^{-1})$\\
$R$ & $K^{1/5}$ & spacing of the teeth after magnification\\
$\mathsf S$ & $\mathsf aR/\eta$ & largest frequency of the beam across the track\\
$\mathsf r$ & $\sqrt{\mathsf a}\,R/\eta$ & size of position and momentum in lens units\\
$\mathsf m^2$ & $\eta^{1/2}/K_\perp$ & $\|\cdot\|^2_{L^2_y}$ of a comb with profiles of size one\\
$\Omega$ & $K^{6/5}$ & largest rate of change of the beam along the track\\
$\mathrm B_0$ & $\eta^{1/2}K^{-4/5}$ & offset of $\mathrm B$ on the optical pieces\\
$\mathsf d$ & integer, $(\mathsf d+1)\nu\ge80$ & order of the product formula\\
\bottomrule
\end{tabular}
\end{table}

We record the exponents which are used repeatedly; each is obtained by adding the exponents of the table.
\begin{align}
  &\mathsf a\,T_c=K^{\nu-\nu/10},\qquad\frac{\mathsf aRK_\parallel^2}{K}=K^{-3\nu},\qquad\frac{K_\parallel}{R}=K^{-\nu},\qquad\frac{\mathsf S^2}{KK_\parallel}=K^{-\nu+\nu/10},\label{s10:exp1}\\
  &\frac{\mathsf a\,\mathsf r^4}{K^2}=K^{-3\nu+\nu/5},\qquad\frac{\mathsf a\,\mathsf r^2}{K^2}=K^{-4/5-2\nu+\nu/10},\qquad\mathsf a\,\mathsf r^2\le\Omega,\label{s10:exp2}\\
  &\frac{\mathsf a^{-1/2}\mathsf m^2}{T_c}=K^{\frac15-\alpha_\perp-\frac32\nu+\frac{3\nu}{40}}\le K^{-0.086},\qquad\mathsf m^2\mathsf S=K^{\frac35-\alpha_\perp-\nu+\frac{\nu}{40}}\le K^{0.32}.\label{s10:exp3}
\end{align}
For \eqref{s10:exp3} we used $\alpha_\perp+\nu>0.286$ from \eqref{s10:exprange}.

With the losses, the three counts read as follows; they are verified in Section~\ref{s10:ss:size}.
\begin{equation}\label{s10:cost3}
\begin{aligned}
  \|D^2G_{\mathrm{wells}}\|^2_{H^{\varrho_1}}&\lesssim K^{-2\nu},\qquad
  \|D^2G_{\mathrm{optical}}\|^2_{H^{1}}\lesssim K^{-\nu/2},\\
  \|D^2V_{\mathrm{beam}}\|^2_{H^{\varrho_1}}&\lesssim K^{2\varrho_1-\alpha_\perp-\alpha_\parallel}(\log K)^C\le K^{-\nu}.
\end{aligned}
\end{equation}

\emph{Conventions.} A quantity depending on $K$ is \emph{negligible} if it is $O(K^{-n})$ for every $n$, in whatever norm is under discussion. For functions of the profile variables introduced below, $\widetilde O(b)$ denotes a quantity bounded by $C(\log K)^Cb$ in every fixed Schwartz seminorm, with $C$ depending on the seminorm. All estimates of profiles are of this kind: an operation may lose a fixed number of derivatives and weights and a power of $\log K$, but never a power of $K$. A power of $K$ is lost in three places, each pointed out where it occurs. Each such loss is compensated by a gain of an arbitrarily large power.

\subsection{The background}\label{s10:ss:back}
The guide is built in three steps. First, a formula produces a conformal metric from a height (Lemma~\ref{s10:lem:helix}). Second, we choose the conformal factor along the track. Third, we pass from a pattern prescribed at one instant to an approximate solution of \eqref{s4:graph} which shows this pattern to the beam at the moment of its passage (Lemma~\ref{s10:lem:guide}).

\subsubsection{Helical heights}
Consider a surface given in a chart $(x,y)$ by
\begin{equation}\label{s10:helix}
  (x,y)\mapsto\big(x+\mathrm x_1(x,y),\ y+\mathrm x_2(x,y),\ e^{\I\mu x}\,\mathrm b(x,y)\big)\in\mathbb R^2\times\mathbb C,
\end{equation}
with real functions $\mathrm x_1,\mathrm x_2,\mathrm b$ and a constant $\mu>0$. It is the graph of a height over the plane, expressed in a chart which differs from the coordinates $X$ of the plane by $X=(x+\mathrm x_1,y+\mathrm x_2)$.

\begin{lemma}\label{s10:lem:helix}
The metric induced by \eqref{s10:helix} is
\begin{equation}\label{s10:helixmetric}
\begin{aligned}
  g_{xx}&=(1+\pa_x\mathrm x_1)^2+(\pa_x\mathrm x_2)^2+(\pa_x\mathrm b)^2+\mu^2\mathrm b^2,\\
  g_{xy}&=(1+\pa_x\mathrm x_1)\pa_y\mathrm x_1+\pa_x\mathrm x_2(1+\pa_y\mathrm x_2)+\pa_x\mathrm b\,\pa_y\mathrm b,\\
  g_{yy}&=(\pa_y\mathrm x_1)^2+(1+\pa_y\mathrm x_2)^2+(\pa_y\mathrm b)^2 .
\end{aligned}
\end{equation}
\end{lemma}
\begin{proof}
We have $\pa_x(e^{\I\mu x}\mathrm b)=e^{\I\mu x}(\pa_x\mathrm b+\I\mu\mathrm b)$ and $\pa_y(e^{\I\mu x}\mathrm b)=e^{\I\mu x}\pa_y\mathrm b$. The squared modulus of the first is $(\pa_x\mathrm b)^2+\mu^2\mathrm b^2$, and the real part of the product of the first with the conjugate of the second is $\pa_x\mathrm b\,\pa_y\mathrm b$, because $\I\mu\mathrm b\,\pa_y\mathrm b$ is imaginary.
\end{proof}

The phase $e^{\I\mu x}$ has disappeared from the metric: a height which rotates in the normal plane at a constant rate contributes the non-oscillating term $\mu^2\mathrm b^2$ to $g_{xx}$. This is why the heights of the guide are helical. A real height depending on $y$ alone would contribute nothing to $g_{xx}$, and a real height $\cos(\mu x)\mathrm b$ would contribute an oscillating term. The term $\mu^2\mathrm b^2$ is the only one which is of first order in the small function $\mathrm B:=\mu^2\mathrm b^2$ when $\mathrm b$ varies slowly in $x$. Where this is needed, the corrections $\mathrm x_1,\mathrm x_2$ make the metric conformal, $g=(1+\mathrm B)I$ up to small errors.

\subsubsection{The conformal factor along the track}
Let $s\ge0$ be a parameter along the track, which will be the time elapsed since the entrance, and let the desired conformal factor be
\[
  \mathrm B=\mathrm B_0(s)+\mathrm h(s,y),\qquad\mathrm n_0:=(1+\mathrm B_0)^{1/2},
\]
with an offset $\mathrm B_0\ge0$ independent of $y$ and a part $\mathrm h$ which carries the wells, the lenses and the plates, $|\mathrm h|\le\mathrm B_0/2$. The offset is needed because $\mathrm B=\mu^2\mathrm b^2$ must be non-negative, while $\mathrm h$ takes both signs. The offset is harmless for the beam: a function of $s$ alone only changes the local speed, see \eqref{s10:Lop}. The longitudinal coordinate $x$ of the chart and a phase function $\varphi$ are defined by
\begin{equation}\label{s10:sz}
  x(s)=2K\int_0^s\mathrm n_0\,ds',\qquad\varphi'(x)=\mathrm n_0(s(x)),\quad\varphi(0)=0;\qquad z:=K_\parallel\big(\varphi(x)-2K(t-t_0)\big).
\end{equation}
Thus $dx/ds=2K\mathrm n_0$: the beam is at the point $x(s)$ of the track at the time $t_0+\varphi(x(s))/(2K)$, and $z$ measures the position inside the beam in units of its length.

The half line $s\ge0$ is divided into cycles of length $T_c$. Each cycle consists of a dwell piece of length $T_d/2$, an optical part of length $T_o$, and a second dwell piece of length $T_d/2$, with $T_d+T_o=T_c$. Thus $T_d$ is the total dwell time of a cycle and $T_o$ its optical time. The optical part is a fixed sequence of $O_{\mathsf d}(\log K)$ lenses and plates, each of length $O(\mathsf a^{-1})$, described in Section~\ref{s10:ss:cycle}; hence, by \eqref{s10:exp1},
\begin{equation}\label{s10:To}
  T_o\lesssim_{\mathsf d}\mathsf a^{-1}\log K=T_c\,K^{-\nu+\nu/10}\log K .
\end{equation}
All cycles are identical. We now give $\mathrm B_0$, $\mathrm h$ and $\mu$ on the three kinds of pieces. Here $\chi_o$ and $\chi_d$ denote fixed smooth functions with values in $[0,1]$ which vanish near the two ends of the piece and equal one on most of it, and $\rho_0$ is a fixed smooth even function, equal to one on $[-\frac14,\frac14]$ and supported in $(-\frac12,\frac12)$.

\emph{Lens.} Let $s_{\mathrm{in}}$ be the elapsed time at which the piece begins. For a strength $\mathsf a_*\in[\mathsf a,4\mathsf a]$ and $\tau=\mathsf a_*(s-s_{\mathrm{in}})$ in a fixed interval $[0,\tau_*]$,
\begin{equation}\label{s10:lens}
  \mathrm h=-\frac{\mathsf a_*^2\,\kappa(\tau)\,y^2}{K^2}+\frac{\kappa_4(\tau)\,\mathsf a_*^4\,y^4}{K^4},\qquad\mathrm B_0=\eta^{1/2}K^{-4/5}\chi_o(\tau)^2,\qquad\mu=\frac1R,
\end{equation}
for $|y|\le2R\eta^{-2}$, cut off smoothly beyond. The smooth functions $\kappa\ge0$ and $\kappa_4$ are supported in the interior of $[0,\tau_*]$ and are chosen in Lemmas~\ref{s10:lem:quarter} and \ref{s10:lem:quartic}; $\chi_o=1$ on their supports. On the aperture $|\mathrm h|\lesssim(\mathsf aR\eta^{-2}/K)^2=K^{-4/5-2\nu+\nu/5}$, which is much smaller than $\mathrm B_0=K^{-4/5-\nu/40}$ where $\chi_o=1$.

\emph{Plate.} For a strength $\Lambda$ with $|\Lambda|\lesssim\eta K/K_\parallel$, a profile $\chi_*$ which is one of the periodic functions of Section~\ref{s10:sss:pauli}, a scale $R'\in[R,2R]$, and $\tau=\mathsf a(s-s_{\mathrm{in}})\in[0,1]$,
\begin{equation}\label{s10:plate}
  \mathrm h=\Big(1+\frac{\mathsf a\Lambda}{2K^2}\,\Theta'(\tau)\,\chi_*\big(y/R'\big)\Big)^2-1,\qquad\mathrm B_0=\eta^{1/2}K^{-4/5}\chi_o(\tau)^2,\qquad\mu=\frac1R,
\end{equation}
where $\Theta$ is a fixed smooth function equal to $0$ near $\tau=0$ and to $1$ near $\tau=1$. Take $\chi_o=1$ near the support of $\Theta'$. Here $|\mathrm h|\lesssim\mathsf a|\Lambda|/K^2\le\eta K^{-4/5}$, again much smaller than $\mathrm B_0$.

\emph{Dwell.} With a number $\eta_d$, $\eta_d/\eta=1+O(K_\parallel^2/K_\perp^2)$, fixed in \eqref{s10:tuning},
\begin{equation}\label{s10:dwell}
\begin{aligned}
  \mathrm h&=-\frac{\chi_d(s)^2}{K^2}\,\mathsf V_d(y),\qquad\mathsf V_d(y)=\frac{K_\perp^2}{\eta_d^{4}}\sum_{l\in\mathbb Z}(K_\perp y-l)^2\rho_0(K_\perp y-l),\\
  \mathrm B_0&=\frac{C_1K_\perp^2\chi_d(s)^2}{\eta_d^{4}K^2},\qquad\mu=K_\perp ,
\end{aligned}
\end{equation}
for $|K_\perp y|\le2\eta^{-2}$, with $C_1$ so large that $|\mathrm h|\le\mathrm B_0/2$. The transitions of $\chi_d$ take place in the first and last $K^{-0.99}$ of the dwell piece, and $\chi_d=0$ on the outer third of each end transition.

So every piece is surrounded by \emph{collars} on which $\mathrm B=0$, of length at least $c_0K^{0.01}$ in the variable $x$, where $c_0:=\nu/100$. The offset of the optical pieces lies between $K^{-4/5}\eta$ and $K^{-4/5}$. The plates force the lower bound, and the reason for the upper bound appears in Table~\ref{s10:tab:sizes}. Since $\mathrm n_0-1=O(K^{-4/5})$,
\begin{equation}\label{s10:phix}
  |\varphi(x)-x|\lesssim K^{1/5},\qquad\Big|\frac{\varphi(x(s))}{2K}-s\Big|\lesssim K^{-4/5}\qquad\text{for }0\le s\le1 .
\end{equation}

\subsubsection{The static pattern}
\begin{lemma}\label{s10:lem:pattern}
There is a smooth immersion of the form \eqref{s10:helix} on each piece, equal to the plane on the collars, with the following properties. We write $d_o:=\mathsf aR/K=K^{-2/5-\nu}$ and $\mathrm B_0^{1/2}\le\beta_o:=\eta^{1/4}K^{-2/5}$.
\begin{enumerate}
\item[(i)] On a lens or a plate, for $|y|\le R\eta^{-2}$, with any fixed number of derivatives $(K/\mathsf a)\pa_x$ and $R\pa_y$,
\begin{equation}\label{s10:patternbounds}
  |\mathrm b|\lesssim R\beta_o,\qquad|\mathrm x_2|\lesssim R\eta^{-2}\beta_o^2,\qquad|\mathrm x_1|\lesssim R\eta^{-4}\beta_o^2d_o,
\end{equation}
\begin{equation}\label{s10:conformal}
\begin{aligned}
  |g_{xx}-1-\mathrm B|&\lesssim\eta^{-8}\big(\beta_o^4d_o^2+\beta_o^2d_o^4\big),\qquad|g_{xy}|\lesssim\eta^{-8}\big(\beta_o^4d_o+\beta_o^2d_o^3\big),\\
  |g_{yy}-1-\mathrm B|&\lesssim\eta^{-8}\big(\beta_o^4+\beta_o^2d_o^2\big).
\end{aligned}
\end{equation}
\item[(ii)] On a dwell piece $\mathrm x_1=\mathrm x_2=0$ and $\mathrm b=K_\perp^{-1}\sqrt{\mathrm B}$, a smooth function of size $\eta^{-2}/K$, of period one in $K_\perp y$ on the aperture $|K_\perp y|\le\eta^{-2}$, times $\chi_d(s)$; moreover $g_{xx}=1+\mathrm B+(\pa_x\mathrm b)^2$, $g_{xy}=\pa_x\mathrm b\,\pa_y\mathrm b$, $g_{yy}=1+(\pa_y\mathrm b)^2$.
\end{enumerate}
\end{lemma}
\begin{proof}
(i) Put $\mu=1/R$ and
\[
  \mathrm b'=R\sqrt{\mathrm B},\qquad\mathrm x_2=\frac12\int_0^y\big(\mathrm B-(\pa_y\mathrm b')^2\big)dy',\qquad\mathrm x_1=-\int_0^y\big(\pa_x\mathrm x_2+\pa_x\mathrm b'\,\pa_y\mathrm b'\big)dy',
\]
\[
  \mathrm b''=-\frac{2\pa_x\mathrm x_1+(\pa_x\mathrm b')^2}{2\mu^2\mathrm b'},\qquad\mathrm b=\mathrm b'+\mathrm b'' ,
\]
all multiplied by a cutoff equal to one for $|y|\le R\eta^{-2}$ and vanishing for $|y|\ge2R\eta^{-2}$. Insert this into \eqref{s10:helixmetric} and collect the terms which are linear in $(\mathrm x_1,\mathrm x_2,\mathrm b'')$ or quadratic in $\mathrm b'$:
\begin{align*}
  g_{xx}-1&=\mu^2\mathrm b'^2+\big[2\pa_x\mathrm x_1+(\pa_x\mathrm b')^2+2\mu^2\mathrm b'\mathrm b''\big]+\ldots=\mathrm B+\ldots,\\
  g_{xy}&=\big[\pa_y\mathrm x_1+\pa_x\mathrm x_2+\pa_x\mathrm b'\,\pa_y\mathrm b'\big]+\ldots=0+\ldots,\\
  g_{yy}-1&=2\pa_y\mathrm x_2+(\pa_y\mathrm b')^2+\ldots=\mathrm B+\ldots .
\end{align*}
The brackets vanish by the choice of $\mathrm b''$ and $\mathrm x_1$. Where $\chi_o=1$ the function $\mathrm B$ is comparable to $\beta_o^2$ and varies on the scales $K/\mathsf a$ in $x$ and $R$ in $y$ (on a lens it is a polynomial in $y/(R/\eta)$, on a plate a periodic function of $y/R'$); so $\pa_y\mathrm b'\lesssim\beta_o$, $\pa_x\mathrm b'\lesssim\beta_od_o$, each integration in $y$ costs the aperture $R\eta^{-2}$, and \eqref{s10:patternbounds} follows, together with $|\mathrm b''|\lesssim R\eta^{-4}\beta_od_o^2$. In the transition of $\chi_o$ we have $\mathrm h=0$ and $\mathrm b'=R\beta_o\chi_o$ depends on $x$ only through $\chi_o$; the division by $\mathrm b'$ in $\mathrm b''$ is harmless there because the numerator contains two factors $\chi_o$ or its derivatives and $\chi_o$ is taken with flat tails of the form $e^{-1/v}$, for which every derivative is bounded by a power of $1/v$ times the function. The terms denoted by dots are the products $(\pa_x\mathrm x_1)^2$, $(\pa_x\mathrm x_2)^2$, $2\pa_x\mathrm b'\pa_x\mathrm b''+(\pa_x\mathrm b'')^2+\mu^2\mathrm b''^2$ in $g_{xx}$, and similarly in the other entries; with \eqref{s10:patternbounds} they give \eqref{s10:conformal}.

(ii) This is \eqref{s10:helixmetric} with $\mathrm x_1=\mathrm x_2=0$. The function $\mathrm B$ of \eqref{s10:dwell} is positive where $\chi_d\ne0$, and $\sqrt{C_1-\sum_l(u-l)^2\rho_0(u-l)}$ is smooth and periodic.
\end{proof}

The errors \eqref{s10:conformal} are to be compared with the action of the beam: the beam has frequency $K$ along the track and at most $\mathsf S$ across it, so the three entries are multiplied by $K^2$, $K\mathsf S$, $\mathsf S^2$. With $\beta_o\le K^{-2/5}$, $d_o=K^{-2/5-\nu}$ and $\mathsf S\le K^{3/5}$ all three products are at most $\eta^{-8}K^{-2/5}$. On a dwell piece the metric is not conformal, since $g_{yy}-1=(\pa_y\mathrm b)^2$ is not $\mathrm B$. This is harmless: there the beam has transverse frequency $K_\perp/\eta$ only, and $(K_\perp/\eta)^2\mathrm B\lesssim K_\perp^4\eta^{-6}K^{-2}\le K^{-0.8}$. On the dwell pieces only the entry $K^2(g_{xx}-1)=K^2\mathrm B+O(\eta^{-4}K^{-0.02})$ matters.

\subsubsection{The moving guide}
The pattern of Lemma~\ref{s10:lem:pattern} is not a solution of \eqref{s4:graph}. The optical pieces have frequency $1/R<1$ and change in the time $R^2$, which is long, so they are almost stationary. The dwell pieces have frequency $K_\perp$ and disperse in the time $K_\perp^{-2}$. This is much shorter than the time $1/2$ of the train, but much longer than the time $(KK_\parallel)^{-1}$ which the beam needs to pass a point. We therefore prescribe the pattern not at one time but on the \emph{track}, the slanted hypersurface
\[
  \big\{(t,X):\ t=t_0+X_1/(2K)+d_P\big\}
\]
(with a constant $d_P$ for each strip $P$ of Lemma~\ref{s10:lem:guide}). On this hypersurface the beam meets the guide: each stretch of the guide is in focus when the beam arrives, and out of focus before and after. Let $G^\diamond(X)$ denote the height of the pattern as a function of the coordinates $X$ of the plane.

\begin{lemma}[The guide]\label{s10:lem:guide}
For every $n$ there is a smooth function $G$ on $[t_0-1,t_0+K^{\nu/10}]\times\mathbb R^2$, with the following properties. The \emph{strips} are the optical pieces, the pairs of adjacent half dwells on the two sides of each cycle boundary, and the lone half dwell at each outer end. The two half dwells of a pair are lifted together, and $G$ is the sum of one term $G_P$ for each strip $P$.
\begin{enumerate}
\item[(i)] $\|\pa_tG-\mathcal N(G)\|_{L^\infty_tH^n}\le K^{-n}$.
\item[(ii)] For each piece there is a constant $d_P$ with $|d_P|\lesssim K^{-4/5}$ such that, in the variable $\tau_P=t-t_0-X_1/(2K)-d_P$, we have $G_P|_{\tau_P=0}=G^\diamond_P$ modulo negligible errors, and every derivative $\pa_{\tau_P}^jG_P|_{\tau_P=0}$ is, up to an error $O(K^{-n})$, a polynomial in the derivatives of $G^\diamond_P$ of finite order depending on $j$ and $n$, in which each term has an odd number of factors, one more unconjugated than conjugated. On the support of the beam, $\varphi(x)/(2K)-X_1/(2K)-d_P=O(K^{-2}K_\perp^2\eta^{-4})$ on a dwell piece and $O(K^{-4/5})$ on an optical piece.
\item[(iii)] For an optical piece, $|\pa_X^l\pa_t^jG_P|\lesssim R^{1-l-2j}\beta_o$, and $G_P$ is supported where $G_P^\diamond$ is. For a dwell piece, $|\pa_X^l\pa_t^jG_P|\lesssim\eta^{-5}K^{-1}K_\perp^{l+2j}$, and $G_P(t)$ is negligible outside the neighbourhood of radius $K^{-0.16}+K^{0.32}|\tau_P|$ of the support of $G_P^\diamond$.
\item[(iv)] Uniformly in $t$, for $K\ge K_0(n)$ with $K_0(n)$ independent of $j$: $\|G\|_{L^\infty}\le K^{-1/5}$, $\|DG\|_{L^\infty}\le K^{-2/5}$, $\|D^2G\|_{L^\infty}+\|\pa_tG\|_{L^\infty}\le K^{-0.42}$, $\|D^3G\|_{L^\infty}+\|D\pa_tG\|_{L^\infty}\lesssim1$, $\|D^2G\|^2_{H^{\varrho_1}}\lesssim K^{-\nu/2}$, and $\|D^jG\|_{L^2}\lesssim_jK^{2+3j/10}$.
\end{enumerate}
\end{lemma}
\begin{proof}
We write \eqref{s4:graph} as $\pa_tu=\I\Delta u+\mathcal R(u)$, where $\mathcal R(u)$ is the sum of products of $\pa_{ij}u$ with analytic functions of $Du$ which vanish to second order at $Du=0$. In the variables $(\tau_P,X)$ the spatial derivatives become $\pa_1-(2K)^{-1}\pa_{\tau_P}$ and $\pa_2$.

\emph{Optical pieces.} Let $\mathcal N_*$ be $\mathcal N$ written in the variables $(\tau_P,X)$, and iterate
\[
  G_{0}=G^\diamond_P,\qquad G_{j+1}(\tau_P,X)=G^\diamond_P(X)+\int_0^{\tau_P}\mathcal N_*(G_j)(\tau_P',X)\,d\tau_P' .
\]
In the norms which measure $R\pa_X$ and $K^{\nu/10}\pa_{\tau_P}$ the pattern has size $R\beta_o$ by \eqref{s10:patternbounds}, each of the two spatial derivatives in $\mathcal N_*$ costs $R^{-1}$, and $|\tau_P|\le2K^{\nu/10}$. Hence $G_{j+1}-G_j$ is smaller than $G_j-G_{j-1}$ by the factor $O(K^{-2/5+\nu/10})$, with finitely many extra indices; this also holds for differentiated integrals, by their endpoint formula. The support does not grow. So a fixed number of steps gives a residual smaller than any power, also after summation over the $O(K_\parallel^2\eta^{-2}\log K)$ pieces. The value at $\tau_P=0$ is the pattern, and the derivatives in $\tau_P$ at $\tau_P=0$ are computed from the equation. Induction with $R^2\pa_{\tau_P}$ in place of $K^{\nu/10}\pa_{\tau_P}$ gives boundedness, without requiring an improvement on the increments in this stronger norm.

\emph{Dwell pieces.} Here the linear part cannot be treated as a perturbation. On functions $e^{\I\xi\cdot X-\I\tau_P\omega}$ the linear part of the equation, $\pa_{\tau_P}-\I\big((\pa_1-(2K)^{-1}\pa_{\tau_P})^2+\pa_2^2\big)$, has the symbol
\[
  \frac{\I}{4K^2}\big(\omega-\omega_L(\xi)\big)\big(\omega-\omega_s(\xi)\big),
\]
where $\omega_s<\omega_L$ are the roots of $\omega=(\xi_1+\omega/(2K))^2+\xi_2^2$: their sum is $4K^2(1-\xi_1/K)$ and their product $4K^2|\xi|^2$, so $\omega_s=|\xi|^2(1+O(|\xi|/K))$ and $\omega_L\approx4K^2$ for $|\xi|\le K^{2/5}$. The function
\begin{equation}\label{s10:lift}
  G_{0}(\tau_P,X)=\int e^{\I\xi\cdot X-\I\tau_P\omega_s(\xi)}\,\widehat{G^\diamond_P}(\xi)\,d\xi
\end{equation}
(with $\widehat{G^\diamond_P}$ cut off to $|\xi|\le K^{2/5}$, which changes it by a negligible amount, since its frequencies are $O(K_\perp\eta^{-1})$) is an exact solution of $\pa_tu=\I\Delta u$: in the variables $(t,X)$ each mode is $e^{\I\tilde\xi\cdot X-\I(t-t_0-d_P)|\tilde\xi|^2}$ with $\tilde\xi=(\xi_1+\omega_s/(2K),\xi_2)$ and $|\tilde\xi|^2=\omega_s$. It equals the cut off pattern at $\tau_P=0$. We call it the \emph{free lift} of the pattern. The map $\xi\mapsto\tilde\xi$ has Jacobian $1+O(K^{-3/5})$, so at every fixed time $t$ the norms of $G_0(t)$ which are defined on the Fourier side, namely all Sobolev norms and the norm $\|\widehat u\|_{L^1}$ which bounds $\|u\|_{L^\infty}$, are those of the pattern up to a factor $1+o(1)$. This is the essential point: away from the track the wells are out of focus, but they cost no more than on the track.

The nonlinear term is added by the iteration $G_{j+1}=G_0+\mathcal I\,\mathcal T\,\Pi\mathcal R_*(G_j)$, where $\Pi$ is the same smooth cutoff at $K^{2/5}$ in every iteration, the truncation order is the accuracy $n$ of the lemma, and
\[
  \mathcal IF(\tau_P)=\int_0^{\tau_P} e^{-\I(\tau_P-\tau_P')\omega_s(D)}F(\tau_P')\,d\tau_P',\qquad\mathcal T=\frac{4K^2}{\omega_L(D)}\sum_{l<n}\Big(\frac{\I\pa_{\tau_P}}{\omega_L(D)}\Big)^l
\]
satisfies $(1-\I\pa_{\tau_P}/\omega_L)(\omega_L/(4K^2))\mathcal T=1-(\I\pa_{\tau_P}/\omega_L)^{n}$. Up to the truncation the equation is then
\[
  \pa_{\tau_P} G=-\I\omega_s(D)G+\mathcal T\mathcal R_*(G).
\] In the algebra norms $\|\langle\xi/K_\perp\rangle^j\widehat u\|_{L^1_\xi}$ the pattern has size at most $E_d:=\eta^{-5}K^{-1}$. This is the amplitude $\eta^{-2}/K$ times the width $\eta^{-2}$ of the aperture in units of $K_\perp^{-1}$, times a logarithm from the cutoff along the track. In these norms every derivative costs $K_\perp$, and $\mathcal R_*$ is at least cubic, with two derivatives on one factor and one on each of two others. So each step gains $O(E_d^2K_\perp^4 K^{\nu/10})\lesssim K^{-0.8}$, the truncation of the series gains $(K_\perp/K)^{2n}\le K^{-n}$, and finitely many steps give (i). Since the integral $\mathcal I$ starts at $\tau_P=0$, the value at $\tau_P=0$ is still the pattern. The derivatives in $\tau_P$ at $\tau_P=0$ are computed from $\pa_{\tau_P} G=-\I\omega_s(D)G+\mathcal T\mathcal R_*(G)$, in which $\omega_s(D)$ and $\omega_L(D)^{-1}$ may be replaced by their Taylor polynomials in $D/K$ to any prescribed finite accuracy. This is (ii). The selection of the terms (one more unconjugated factor) is the invariance of \eqref{s4:graph} under rotations $u\mapsto e^{\I\alpha}u$ of the normal plane.

The following additions give the physical $L^2$ bounds and the bounds with time derivatives. Include in each Fourier norm also the weighted $L^2_\xi$ norm divided by $(KT_c\eta^{-2}/K_\perp)^{1/2}$, using one such factor in convolution. The same product and difference estimates hold with any fixed number of $K_\perp^{-2}\pa_{\tau_P}$ derivatives by differentiating the first order iterate equation, losing finitely many indices. Discarded frequencies cost arbitrary inverse powers by higher weights. For physical slices of the integral write it over a fixed interval $|\tau_P'|\le 4K^{\nu/10}$ with the signed characteristic function of the interval from $0$ to $\tau_P(X)$ multiplying each propagated term. Minkowski and the same change $\xi\mapsto\tilde\xi$ give the physical $L^2$ bound. For derivatives use the iterate equations before restriction, estimating local endpoint terms by finite Taylor expansion of the multipliers in $D/K$. The Taylor remainder in the tilted restriction is controlled by the fundamental theorem in $\tau_P$ applied to its fixed-$\tau_P$ bounds and one extra time derivative. The polynomial cost is absorbed by extra Taylor orders.

The constant $d_P$ is the value of $(\varphi(x)-x)/(2K)$ at the central cycle boundary of a dwell strip (the outside boundary for a lone half dwell) or the midpoint of an optical piece. By \eqref{s10:phix} it is $O(K^{-4/5})$. On a dwell piece $\varphi'-1=O(\mathrm B_0)$, and the length of the piece is at most $2KT_c$, so $(\varphi(x)-x)/(2K)$ varies by $O(K^{-2}K_\perp^2\eta^{-4}T_c)$ over the piece.

\emph{Localization.} In estimating tails cut the kernels smoothly at $K^{.30}$ by higher moments. In rescaled frequency, at any fixed fraction of $K^{-.16}+K^{.32}|\tau_P-\tau_P'|$ or further, the linear phase gradient dominates $K^{.14}$ and all higher phase derivatives, which cost $O_j(K^{.60}|\tau_P-\tau_P'|)$. Integration by parts gives arbitrary inverse powers with integrable tails. Allocate a fixed fraction of the distance to each of the finitely many retarded propagations. Along every branch the delays sum in absolute value to $|\tau_P|$, products of local sources preserve the localization, and conversion to a tilted slice again uses one extra time derivative after a smooth cutoff at a smaller fraction of the radius. Thus the enlargement in (iii) suffices. Cut off in $X_1$ at distance $K^{.5}$ from the strip. This leaves only negligible errors since the enlargement is less than $K^{.33}$ there. Distinct grouped strips and the optical supports have clearance comparable to at least $K/\mathsf a$, by the fixed end collars of the optical profiles.

\emph{Sizes.} The bounds in $L^\infty$ in (iv) are the largest of the bounds (iii): $R\beta_o\le K^{-1/5}$, $\beta_o\le K^{-2/5}$, and for the second derivatives $\beta_o/R+\eta^{-5}K_\perp^2/K\le K^{-0.42}$ because $2\alpha_\perp<0.58$. For the norm in $H^{\varrho_1}$ we sum the squares of the norms of integer order over the pieces, which have disjoint supports, and interpolate. The optical pieces occupy the area $K_\parallel^2\eta^{-2}\log K\cdot(K/\mathsf a)\cdot R\eta^{-2}$ and have $|D^2G|\lesssim\beta_o/R$, with further derivatives costing at most $1$:
\[
  \|D^2G_{\mathrm{optical}}\|^2_{H^1}\lesssim\frac{K_\parallel^2\log K}{\eta^{4}}\,\frac{KR}{\mathsf a}\,\frac{\beta_o^2}{R^2}=\frac{K_\parallel^2K^{1/5}}{\mathsf aR}\,\eta^{-7/2}\log K=K^{-\nu+7\nu/40}\log K .
\]
The dwell pieces have total length $O(K)$ along the track; by Plancherel on the Fourier side and the bound $E_dK_\perp^l$ on the area $K\eta^{-2}/K_\perp$,
\[
  \|D^2G_{\mathrm{wells}}\|^2_{H^{\varrho_1}}\lesssim E_d^2K_\perp^{4+2\varrho_1}\frac{K}{\eta^{2}K_\perp}=\eta^{-12}\,\frac{K_\perp^{3+2\varrho_1}}{K}=K^{\frac{12\nu}{20}-(3+2\varrho_1)\nu},
\]
where we used $(3+2\varrho_1)(\alpha_\perp+\nu)=1$. These are the first two counts of \eqref{s10:cost3}.

\emph{One threshold for all orders.} The construction above controls a fixed number $M$ of derivatives. For this $M$ it gives (i)--(iii) and the bounds of (iv) of order $j\le M$, with constants $C_j$ that depend on $j$ and $n$ but not on $M$, since the estimate of order $j$ is the same for every $M\ge j$, for $K\ge K_M$. The threshold $K_M$ may grow with $M$, so this alone does not give the bounds of all orders with one threshold. We therefore let the number of derivatives grow slowly with $K$. For dyadic $K\ge K_0(n)$ let $M(K)$ be the largest $M\le K$ with $K_M\le K$, and use the guide built with $M(K)$ derivatives. Since every $K_M$ is finite, $M(K)\to\infty$. Fix $j$. If $M(K)\ge j$, the bound of order $j$ holds with the constant $C_j$. The remaining dyadic $K$ with $M(K)<j$ are finitely many, and each of these guides is smooth with finite norms of every order; enlarging $C_j$ covers them. So (iv) holds for all $j$ with the single threshold $K_0(n)$. The constants $C_j$ cannot be replaced by $C^j$ with one constant $C$: bounds $\|D^jG(t)\|_{L^\infty}\le C^j$ at every order would make $G(t)$ real analytic, which is impossible for a function that vanishes on the collars and not elsewhere.
\end{proof}

The number $1/(3+2\varrho_1)$ thus enters through the wells, exactly as in \eqref{s10:cost}, and the gain $K^{-(3+2\varrho_1)\nu}$ comes from the loss $\nu$ in $\alpha_\perp$.

\subsection{The beam in normal coordinates}\label{s10:ss:beam}
The beam is written as a graph over the guide in the normal directions of the guide, and not as an additional vertical height. The reason is the size of the quadratic terms. If $V=G+v$ in \eqref{s4:graph}, the coefficients $S(DV)g^{ij}(DV)$ contain the term linear in $Dv$ with coefficient $DG$. For $v$ of frequency $K$ with second derivatives of size one, this term produces a quadratic term of relative size $K|DG|$, which can grow as $K_\perp\eta^{-2}$ on a dwell. In normal coordinates no such term exists (Lemma~\ref{s10:lem:normal}(ii)): the quadratic terms carry the curvature of the guide, which is $O(K^{-0.42})$.

\subsubsection{The exact equation of a normal graph}
In this subsection $F_G(t,x)=(X,G(t,X))$, $X=X(x,y)$, is the guide in the chart of Lemma~\ref{s10:lem:pattern} (the chart does not depend on time), $F_i=\pa_iF_G$, $g_{ij}=F_i\cdot F_j$ is the metric \emph{of the guide}, and $(\mathbf n_1,\mathbf n_2)$ is the orthonormal normal frame obtained from the two vertical unit vectors by projection to the normal space and symmetric orthonormalization; $m=\mathbf n_1+\I\mathbf n_2$. For a vector $Z\in\mathbb R^4$ we write $Z^{\top}\in\mathbb R^2$ for its components along $(F_1,F_2)$ and $Z^{\perp}\in\mathbb R^2\cong\mathbb C$ for its components along $(\mathbf n_1,\mathbf n_2)$. As in Section~\ref{s2},
\[
  \pa_i\mathbf n_1=-\lambda_{1,i}{}^{k}F_k+A_i\mathbf n_2,\qquad\pa_i\mathbf n_2=-\lambda_{2,i}{}^{k}F_k-A_i\mathbf n_1,
\]
where $\lambda_{a,ij}=\pa_{ij}F_G\cdot\mathbf n_a$ is the second fundamental form of the guide and $A_i=\pa_i\mathbf n_1\cdot\mathbf n_2$ its normal connection. For a function $\beta=\beta^1+\I\beta^2$ the \emph{normal graph} of $\beta$ over the guide is $F_\beta:=F_G+\beta^a\mathbf n_a$. Its tangent vectors are
\begin{equation}\label{s10:tangent}
  \pa_iF_\beta=\mathsf T_i{}^kF_k+p_i{}^a\mathbf n_a,\qquad\mathsf T_i{}^k=\delta_i^k-\lambda_{a,i}{}^k\beta^a,\qquad p_i=(\pa_i+\I A_i)\beta .
\end{equation}
Thus $\mathsf T-I$ is the curvature of the guide times the height $\beta$ itself, and $p$ is the covariant derivative of $\beta$ in the normal bundle. Put
\begin{equation}\label{s10:piSigma}
  \pi:=p\,\mathsf T^{-1},\qquad\Sigma:=I_2+\pi g^{-1}\pi^{\top},\qquad(g_\beta)_{ij}=\mathsf T_i{}^k\mathsf T_j{}^lg_{kl}+p_i{}^ap_j{}^a ,
\end{equation}
where $\pi$ and $p$ are regarded as $2\times2$ matrices with the normal index for rows and the tangential index for columns. $g_\beta$ is the metric of $F_\beta$. The $i$-th column of $\mathsf T$ has entries $\mathsf T_i{}^k$ in row $k$.

\begin{lemma}[Equation of a normal graph]\label{s10:lem:normal}
\emph{(i)} The surfaces $F_\beta(t)$ move by \eqref{SMCF}, up to a tangential velocity, if and only if
\begin{equation}\label{s10:normaleq}
\begin{aligned}
  \pa_t\beta=\mathcal N_G(\beta):={}&\sqrt{\det\Sigma}\;J_0\Sigma^{-1}g_\beta^{ij}\Big((\pa_{ij}F_\beta)^{\perp}-\pi(\pa_{ij}F_\beta)^{\top}\Big)\\
  &-(\pa_tF_G+\beta^a\pa_t\mathbf n_a)^{\perp}+\pi(\pa_tF_G+\beta^a\pa_t\mathbf n_a)^{\top}.
\end{aligned}
\end{equation}
\emph{(ii)} The matrix $\sqrt{\det\Sigma}\,J_0\Sigma^{-1}g_\beta^{ij}$ which multiplies $\pa_{ij}\beta$ in \eqref{s10:normaleq} equals $J_0g^{ij}$ plus terms which are either of the form (curvature of the guide)$\,\times\,\beta$ or at least quadratic in $(\beta,\pa\beta)$. It contains no term linear in $\pa\beta$.

\emph{(iii)} If $G$ is the plane, \eqref{s10:normaleq} is \eqref{s4:graph}. In general, if $V$ denotes the height of the surface $F_\beta$ over the plane and $X_\beta$ the horizontal position of the point $F_\beta(x)$, then
\begin{equation}\label{s10:vertres}
  \big(\pa_tV-\mathcal N(V)\big)(X_\beta)=\big(-DV(X_\beta),\,I_2\big)\,\big(\mathbf n_1,\mathbf n_2\big)\,\big(\pa_t\beta-\mathcal N_G(\beta)\big),
\end{equation}
where $(\mathbf n_1,\mathbf n_2)$ is the $4\times2$ matrix of the frame and $(-DV,I_2)$ is a $2\times4$ matrix.
\end{lemma}
\begin{proof}
(i) By \eqref{s10:tangent} the tangent space of $F_\beta$ is spanned by the vectors $F_k+\pi_k{}^a\mathbf n_a$. A vector $Z$ with $Z^\top=v$, $Z^\perp=w$ is normal to $F_\beta$ if and only if $g_{kl}v^l+\pi_k{}^aw^a=0$, that is $v=-g^{-1}\pi^\top w$. So the normal space of $F_\beta$ is parametrized by $w\in\mathbb R^2$, and in this parameter its metric is $|w|^2+|v|_g^2=w^\top\Sigma w$. The normal projection of an arbitrary vector $(v,w)$ has the parameter $w'$ determined by the condition that $(v+g^{-1}\pi^\top w',\,w-w')$ be tangent, i.e.\ $w-w'=\pi(v+g^{-1}\pi^\top w')$, hence
\[
  w'=\Sigma^{-1}(w-\pi v).
\]
The rotation by a right angle in a plane with metric $\Sigma$ is $\sqrt{\det\Sigma}\,\Sigma^{-1}J_0$: it preserves $\Sigma$, and its square is $-1$ because $J_0\Sigma^{-1}J_0=-\Sigma/\det\Sigma$ for a symmetric $2\times2$ matrix; the orientation is fixed by continuity from $\beta=0$. Now \eqref{SMCF} says that the normal projection of $\pa_tF_\beta$ is the rotation of the normal projection of $g_\beta^{ij}\pa_{ij}F_\beta$. With $\pa_tF_\beta=\pa_tF_G+\beta^a\pa_t\mathbf n_a+\pa_t\beta^a\mathbf n_a$ this reads
\begin{align*}
  &\Sigma^{-1}\Big(\pa_t\beta+(\pa_tF_G+\beta^a\pa_t\mathbf n_a)^\perp-\pi(\pa_tF_G+\beta^a\pa_t\mathbf n_a)^\top\Big)\\
  &\qquad=\sqrt{\det\Sigma}\,\Sigma^{-1}J_0\Sigma^{-1}g_\beta^{ij}\Big((\pa_{ij}F_\beta)^\perp-\pi(\pa_{ij}F_\beta)^\top\Big),
\end{align*}
and multiplication by $\Sigma$ gives \eqref{s10:normaleq}.

(ii) By \eqref{s10:piSigma}, $\Sigma-I$ is quadratic in $\pi$, and $g_\beta-g=-2\lambda_{a,ij}\beta^a+O(|\lambda|^2|\beta|^2)+p^\top p$.

(iii) For the plane, $\mathsf T=I$, $g=I$, $p=D\beta$, $\Sigma=I+pp^\top$, $g_\beta=I+p^\top p$, $\det\Sigma=\det g_\beta$, and \eqref{s10:normaleq} becomes $\pa_t\beta=J_0S(D\beta)g^{ij}(D\beta)\pa_{ij}\beta$. For \eqref{s10:vertres}: the vector $\pa_tF_\beta-J\mathbf H(F_\beta)$ equals $(\mathbf n_1,\mathbf n_2)(\pa_t\beta-\mathcal N_G(\beta))$ modulo tangent vectors of $F_\beta$, by the proof of (i); in the vertical parametrization the same vector is $(0,\pa_tV-\mathcal N(V))$ modulo tangent vectors; and the $2\times4$ matrix $(-DV,I_2)$ annihilates the tangent vectors $(e_i,\pa_iV)$ and maps $(0,w)$ to $w$.
\end{proof}

We expand \eqref{s10:normaleq} in powers of $\beta$. The term of order zero, $\mathcal N_G(0)=J_0g^{ij}(\pa_{ij}F_G)^\perp-(\pa_tF_G)^\perp$, is the residual of the guide in normal form, hence $O(K^{-n})$ by Lemma~\ref{s10:lem:guide}(i) and \eqref{s10:vertres}. The linear part is
\begin{equation}\label{s10:linpart}
\begin{aligned}
  &\I g^{ij}(\pa_i+\I A_i)(\pa_j+\I A_j)\beta-\I(g^{ij}\pa_{ij}F_G)^{\top,k}(\pa_k+\I A_k)\beta\\
  &\qquad+(\pa_tF_G)^{\top,k}(\pa_k+\I A_k)\beta+\mathrm k_1\beta+\mathrm k_2\bar\beta ,
\end{aligned}
\end{equation}
where $(\pa_{ij}F_G)^{\top,k}$ are the Christoffel symbols of the guide, and $\mathrm k_1,\mathrm k_2$ are quadratic expressions in $\lambda$ plus $-\I\,\pa_t\mathbf n_1\cdot\mathbf n_2$. In particular $|\mathrm k_1|+|\mathrm k_2|\lesssim|\lambda|^2+|DG||\pa_tDG|\lesssim K^{-1/2}$ by Lemma~\ref{s10:lem:guide}(iii), since the two products cost $O(\beta_o^2/R^2)$ or $O(E_d^2K_\perp^4)$ on their respective strips. (This is the equation of normal variations of Section~\ref{s5} in the present chart and frame.) In a chart in which $g$ is conformal the second term of \eqref{s10:linpart} vanishes, since $(g^{ij}\pa_{ij}F_G)^{\top}=0$ in isothermal coordinates, and the first is $(1+\mathrm B)^{-1}\I\,\delta^{ij}(\pa_i+\I A_i)(\pa_j+\I A_j)$. This is the purpose of the corrections $\mathrm x_1,\mathrm x_2$ of Lemma~\ref{s10:lem:pattern}.

\subsubsection{The cubic term}
\begin{lemma}\label{s10:lem:cubic}
For complex heights over the plane we have $\mathcal N(v)=\I\Delta v+\mathcal N_3(v)+O(|Dv|^4|D^2v|)$, where
\begin{equation}\label{s10:N3}
\begin{aligned}
  \mathcal N_3(v)&=\I\Big[\tfrac12|p|^2\,T-\sum_ip_i\,\Re(\bar p_iT)-\sum_{i,j}\Re(p_i\bar p_j)\,S_{ij}\Big]\\
  &=-\frac{\I}2\,\sum_j\pa_j\Big(\overline{\pa_jv}\,\sum_i(\pa_iv)^2\Big),
\end{aligned}
\end{equation}
where $p_i=\pa_iv$, $S_{ij}=\pa_{ij}v$, $T=\Delta v$, $|p|^2=\sum_i|p_i|^2$. For $v=K^{-2}e^{\I(KX_1-K^2t)}f$,
\begin{equation}\label{s10:N3beam}
  \mathcal N_3(v)=\frac{\I}{2}K^{-2}e^{\I(KX_1-K^2t)}\Big(|f|^2f+O\Big(\sum_{\substack{0\le i,j\le1,\ 0\le l\le2\\i+j+l>0}}K^{-i-j-l}|D^if||D^jf||D^lf|\Big)\Big).
\end{equation}
\end{lemma}
\begin{proof}
In \eqref{s4:graph}, with $p=Dv$ as a real $2\times2$ matrix, $\sqrt{\det(I+p^\top p)}=1+\frac12|p|^2+O(|p|^4)$, $(I+pp^\top)^{-1}=I-pp^\top+O(|p|^4)$ and $g^{ij}=\delta^{ij}-(p^\top p)_{ij}+O(|p|^4)$. The cubic part of $J_0S(p)g^{ij}(p)\pa_{ij}v$ is therefore $J_0\big[\frac12|p|^2\Delta v-pp^\top\Delta v-(p^\top p)_{ij}\pa_{ij}v\big]$. In complex notation the scalar product of two vectors of $\mathbb R^2\cong\mathbb C$ is $\Re(a\bar b)$, so $(pp^\top T)=\sum_ip_i\Re(\bar p_iT)$ and $(p^\top p)_{ij}=\Re(p_i\bar p_j)$; this is the first form of \eqref{s10:N3}. For the second, $\sum_{i,j}\Re(p_i\bar p_j)S_{ij}=\sum_{i,j}\bar p_jp_iS_{ij}$ by the symmetry of $S$, and $\frac12|p|^2T-\sum_ip_i\Re(\bar p_iT)=-\frac12\bar T\sum_ip_i^2$; the sum of the two is $-\frac12\pa_j(\bar p_j\sum_ip_i^2)$.

For the beam, $p_1=\I K^{-1}e^{\I\varpi}f+O(K^{-2}|Df|)$ with $\varpi=KX_1-K^2t$, and $p_2=O(K^{-2}|Df|)$. Hence, to leading order,
\[
  \bar p_1\sum_ip_i^2=\big(-\I K^{-1}e^{-\I\varpi}\bar f\big)\big(-K^{-2}e^{2\I\varpi}f^2\big)=\I K^{-3}e^{\I\varpi}|f|^2f ,
\]
its derivative $\pa_1$ is $-K^{-2}e^{\I\varpi}|f|^2f$, and multiplication by $-\I/2$ gives \eqref{s10:N3beam}.
\end{proof}

So the envelope of a beam on the plane solves, to leading order, the focusing equation $\I\pa_tf+2\I K\pa_1f+\Delta f+\frac12|f|^2f=0$. Note also that every term of the expansion of $\mathcal N(v)$ has one more factor $v$ than factors $\bar v$, because \eqref{s4:graph} commutes with the rotations $v\mapsto e^{\I\alpha}v$. On the plane a function of the form $e^{\I\varpi}\times(\text{envelope})$ is therefore mapped to a function of the same form: no other harmonic of the carrier is created.

\subsubsection{The ansatz and the linear operator}
On a piece of the guide with helical frequency $\mu$ we look for the normal height in the form
\begin{equation}\label{s10:ansatz}
  \beta=K^{-2}\sum_{n}e^{\I n\varpi+\I(1-n)\mu x}f_n(s,y,z),\qquad\varpi:=K\varphi(x)-K^2(t-t_0),\qquad f_1=:f,
\end{equation}
with finitely many harmonics $n\in\mathbb Z$, where $s=s(x)$ and $z$ are the variables \eqref{s10:sz}. The helical factor is explained by the same symmetry: if the guide and $\beta$ are rotated together, the equation is unchanged, and the guide $e^{\I\mu x}\mathrm b$ carries the charge one. A monomial of \eqref{s10:normaleq} in which the factors $f_{n_i}$ (with the sign $\mathrm s_i=+1$) and $\bar f_{n_i}$ ($\mathrm s_i=-1$) appear has a coefficient built from the guide with the helical factor $e^{\I(1-\sum\mathrm s_i)\mu x}$. It contributes to the harmonic $n=\sum_i\mathrm s_in_i$ with the factor $e^{\I(1-n)\mu x}$, as in \eqref{s10:ansatz}. Consequently the coefficients of the equation of each $f_n$ do not contain the phase $e^{\I\mu x}$. In the expansion in the principal profile alone, any other harmonic requires a guide coefficient somewhere in the expansion and vanishes in the collars.

We compute the principal linear operator on the first harmonic. In the conformal chart it is $(1+\mathrm B)^{-1}\I\Delta$, so $-\I(1+\mathrm B)(\pa_t\beta-\ldots)=(\mathrm n^2D_t+D_x^2+D_y^2)\beta$ with $\mathrm n^2=1+\mathrm B=\mathrm n_0^2+\mathrm h$. On $e^{\I\varpi}f(s,y,z)$ we have, by \eqref{s10:sz},
\[
  D_t\ \to\ -K^2-2KK_\parallel D_z,\qquad D_x\ \to\ \mathrm n_0(K+K_\parallel D_z)+\frac{1}{2K\mathrm n_0}D_s ,
\]
because $\pa_tz=-2KK_\parallel$, $\pa_xz=K_\parallel\mathrm n_0$, $\pa_x\varpi=K\mathrm n_0$ and $\pa_xs=(2K\mathrm n_0)^{-1}$. In the square of the second expression $D_s$ does not commute with $\mathrm n_0$: $D_s\mathrm n_0=\mathrm n_0D_s-2\I K\mathrm n_0\pa_x\mathrm n_0$. A direct computation gives
\begin{equation}\label{s10:Lop}
\begin{aligned}
  &e^{-\I\varpi}\big(\mathrm n^2D_t+D_x^2+D_y^2\big)e^{\I\varpi}=:\mathcal L\\
  &\quad=\Big(1+\frac{K_\parallel D_z}{K}\Big)D_s+D_y^2+\mathrm n_0^2K_\parallel^2D_z^2-\big(K^2+2KK_\parallel D_z\big)\mathrm h\\
  &\qquad+\frac{D_s^2}{4K^2\mathrm n_0^2}-\I(\pa_x\mathrm n_0)(K+K_\parallel D_z)+\frac{\I\,\pa_x\mathrm n_0}{2K\mathrm n_0^2}D_s .
\end{aligned}
\end{equation}
The large terms $\mathrm n_0^2K^2$ and $2\mathrm n_0^2KK_\parallel D_z$ of $D_x^2$ have cancelled against $\mathrm n_0^2D_t$. This cancellation is the purpose of the choice $\varphi'=\mathrm n_0$ and of the variable $z$, and it is the reason why the offset $\mathrm B_0$ does not act on the beam. What remains is a Schr\"odinger equation in the time $s$, with the potential $-K^2\mathrm h$, the dispersion $K_\parallel^2D_z^2$ along the track, and corrections.

The dependence on the longitudinal frequency is made explicit by the Fourier transform in $z$. Let $\zeta$ be dual to $z$ and
\begin{equation}\label{s10:vartheta}
  \vartheta(\zeta):=\Big(1+\frac{2K_\parallel\zeta}{K}\Big)^{1/2},\qquad(S_\vartheta\mathrm v)(y):=\vartheta^{1/4}\mathrm v(\sqrt\vartheta\,y),\qquad Y:=\sqrt\vartheta\,y ,
\end{equation}
for $|\zeta|\le\eta^{-1/4}$, extended smoothly with $\vartheta=1$ for $|\zeta|\ge2\eta^{-1/4}$. If $\widehat f(s,y,\zeta)=S_{\vartheta(\zeta)}\mathrm v(s,\cdot,\zeta)$, then, since $1+K_\parallel\zeta/K=\vartheta+O((K_\parallel\zeta/K)^2)$ and $S_\vartheta^{-1}D_y^2S_\vartheta=\vartheta D_Y^2$,
\begin{equation}\label{s10:Lhat}
  \vartheta^{-1}S_\vartheta^{-1}\widehat{\mathcal L}\,S_\vartheta=D_s+D_Y^2+K_\parallel^2\zeta^2-\vartheta K^2\,\mathrm h\big(s,Y/\sqrt\vartheta\big)+\frac{D_s^2}{4\vartheta K^2}+\mathcal R ,
\end{equation}
on $|\zeta|\le\eta^{-1/4}$ (the omitted high frequencies are negligible by higher moments), where $\mathcal R$ collects five terms: $\big((1+K_\parallel\zeta/K)\vartheta^{-1}-1\big)D_s$, $(\mathrm n_0^2\vartheta^{-1}-1)K_\parallel^2\zeta^2$, $(\mathrm n_0^{-2}-1)D_s^2/(4\vartheta K^2)$ and the two terms with $\pa_x\mathrm n_0$. Since $D_s$ will be of size at most $\Omega$ and $|\pa_x\mathrm n_0|\lesssim K^{-4/5}\mathsf a/K$ on optical pieces, their sizes are
\[
  (K_\parallel/K)^2\Omega+K_\parallel^3/K+K^{-4/5}\Omega^2/K^2+K^{-4/5}\mathsf a\lesssim K^{-2/5},
\]
except in the transitions of $\chi_d$, where $K|\pa_x\mathrm n_0|\lesssim K^{-1.01}K_\perp^2\eta^{-4}$ during the time $K^{-0.99}$.

Formula \eqref{s10:Lhat} contains the two facts announced in Section~\ref{s10:ss:statement}. For a quadratic potential $\mathrm h=-\mathsf a^2\kappa y^2/K^2$ the term $-\vartheta K^2\mathrm h(Y/\sqrt\vartheta)=\mathsf a^2\kappa Y^2$ does not depend on $\vartheta$: in the variable $Y$ a lens acts in the same way on all longitudinal frequencies. For a potential which is constant on the part of the beam under consideration, the term is $-\vartheta K^2\mathrm h$, proportional to $\vartheta=1+K_\parallel\zeta/K+\ldots$: this is the only dependence on $\zeta$ that the guide offers.

\subsubsection{The other harmonics and the remaining terms}
For $n\ne1$ the same computation with $e^{\I n\varpi}$ in place of $e^{\I\varpi}$ gives the leading term
\[
  \mathrm n^2(-nK^2)+n^2K^2\mathrm n_0^2=(n^2-n)K^2\mathrm n^2+O(K^2|\mathrm h|) .
\]
For $n\ne0,1$ this is invertible, and $f_n$ is obtained from the equation of the $n$-th harmonic by division by $(n^2-n)K^2\mathrm n^2$. For $n=0$ there is no carrier; the largest term is the time derivative at fixed $x$, $-\I\mathrm n^2\pa_t=2\I KK_\parallel\mathrm n^2\pa_z$, and $f_0$ is obtained by the primitive
\[
  (\mathcal A\mathrm g)(s,y,z):=\int_z^\infty\mathrm g(s,y,z')\,dz'
\]
along the track, which vanishes ahead of the beam. The gain is $(KK_\parallel)^{-1}$ against the remaining terms of size $\mathsf S^2$, a ratio $K^{-\nu+\nu/10}$ by \eqref{s10:exp1}. The function $f_0$ does not decay behind the beam: it is the trace which the beam leaves in the guide, and it is dealt with in Section~\ref{s10:sss:wake}.

To state the result we fix the class of coefficients and operators which occur.

\begin{definition}\label{s10:def:types}
The \emph{normalized letters} are $z$, $D_z$, $\Omega^{-1}D_s$, and, on optical pieces, $\mathsf S^{-1}D_y$ and $\eta y/R$, on dwell pieces $(\eta/K_\perp)D_y$ and $\eta^{1/2}K_\perp y$. A coefficient of size $\mathrm k$ is $\mathrm k$ times a polynomial in $z$ and, on optical pieces, in $\eta y/R$, with smooth coefficients allowed to be periodic in $y/R'$ on plates (period $2$, $2\pi$ or $\pi$ according to the plate), and in $K_\perp y$ on dwells (period one). These smooth coefficients are bounded with all fixed derivatives in the periodic variable and $\Omega^{-1}\pa_s$. A principal term of degree $2k+1$ is a coefficient times a product of $k+1$ factors $f$ and $k$ factors $\bar f$, with normalized letters and possibly nested primitives $\mathcal A$ on sub-products. Require a factor outside all primitives. For harmonics of other charges use the corresponding signed number of factors and allow the zero harmonic itself to be a primitive.
\end{definition}

\begin{lemma}[Reduction to the first harmonic]\label{s10:lem:reduction}
Let $n'$ be given. The lemma has a symbolic part and an evaluation.

(a) There are finitely many expressions $f_n=f_n[f]$, $n\ne1$, in the profile $f$, each a finite sum of terms as in Definition~\ref{s10:def:types} (with net charge $n$ instead of one), and a finite sum $\mathcal E(f)$ of terms of degree $2k+1$, $k\ge0$. Their coefficients are built from the guide alone, before any profile is chosen.

(b) Let $f$ be any profile with the logarithmic normalized $L^2_{y,z}/\mathsf m$ bounds of Proposition~\ref{s10:prop:cycle}(ii), and insert $f_n=f_n[f]$ in \eqref{s10:ansatz}. Then the equations of all harmonics $n\ne1$ of $\pa_t\beta=\mathcal N_G(\beta)$ hold up to $O(K^{-n'})$ on $\{z\ge-K^\epsilon\}$ for some sufficiently small $\epsilon>0$ depending on the finite orders, and the equation of the first harmonic, multiplied by $-\I K^2\mathrm n^2e^{-\I\varpi}$, is
\begin{equation}\label{s10:envelope}
  \mathcal Lf-\tfrac12|f|^2f+\mathcal E(f)=O(K^{-n'}) ,
\end{equation}
where the coefficients of the terms of degree $2k+1$ of $\mathcal E(f)$ have size at most
\begin{equation}\label{s10:coefsize}
  \eta^{1/4}\,K^{-0.32(k-1)}\ \ (k\ge1),\qquad\eta^{1/4}\ \ (k=0),
\end{equation}
up to powers of $\log K$. All $f_n$, $n\ne1$, vanish in the collars. There $\mathcal E$ retains the derivative corrections to the plane cubic and the higher plane terms. The functions $f_n$, $n\ne0,1$, decay rapidly in $z$; $f_0$ decays rapidly for $z\to+\infty$ and grows at most polynomially for $z\to-\infty$. In the normalization of \eqref{s10:ansatz}, on this tube $|f_n|\lesssim K^{-0.85+0.16}$ for $n\ne1$.
\end{lemma}

The two parts are used at different moments. Part (a) gives the envelope equation \eqref{s10:envelope}, and with it we construct the cycle map, the iteration across the cycles and the joins (Sections~\ref{s10:ss:cycle}--\ref{s10:sss:joins}). Only then is the profile of each train known. Part (b) is applied once, to this joined profile: it defines the other harmonics $f_n$, $n\ne1$, and the zero harmonic of Section~\ref{s10:sss:wake}. Since (b) holds for every profile with the bounds of Proposition~\ref{s10:prop:cycle}(ii), the joined profile needs only these bounds.

The sizes of the terms of $\mathcal E$ are listed in Table~\ref{s10:tab:sizes}. They are sizes \emph{per unit of $s$}, in the sense that a term of size $\mathrm k$ changes the profile by $\mathrm k\,ds$ during $ds$. Only the bound \eqref{s10:coefsize} is used in the rest of the proof; the table shows where its terms come from, and several entries are smaller than needed.

\begin{table}[ht]
\caption{The terms of $\mathcal E(f)$. Here $E_d=\eta^{-5}K^{-1}$ and $\beta_o\le\eta^{1/4}K^{-2/5}$.}\label{s10:tab:sizes}
\begin{tabular}{lll}
\toprule
term & optical pieces & dwell pieces\\
\midrule
normal connection, $2KA_x$ & $K\beta_o^2/R=\eta^{1/2}$ & $KE_d^2K_\perp^3\le K^{-0.12}$\\
guide off the track & $K\beta_o^2/R+K^{6/5}\beta_o^2/R^2=2\eta^{1/2}$ & $KE_d^2K_\perp^4/K_\parallel\le K^{-0.04}$\\
defect of conformality & $\eta^{-8}K^{-2/5}$ & $\eta^{-4}K^{-0.02}$\\
order zero, also $\bar f$ & $K^{-1/2}$ & $K^{-1/2}$\\
through $f_n$, $n\ne1$ & $K^{-0.85+0.32}$ & $K^{-0.85+0.32}$\\
corrections to the cubic & $\mathsf S/K+K^{-0.42}\le K^{-0.4}$ & $K^{-0.42}$\\
degree $2k+1\ge5$ & $K^{2-2k}$ & $K^{2-2k}$\\
\bottomrule
\end{tabular}
\end{table}

\begin{proof}[Proof of Lemma~\ref{s10:lem:reduction}]
\emph{Coefficients.} We first show that all coefficients are of the admitted types. By Lemma~\ref{s10:lem:guide}(ii) the guide and its derivatives at the position of the beam are obtained from the pattern by a Taylor expansion in $\tau_P$. On the beam $\tau_P=O(K^{-4/5})-z/(2KK_\parallel)$, and each power of $\tau_P$ comes with $\pa_{\tau_P}\sim R^{-2}$ or $K_\perp^2$. So a finite expansion has a remainder of any prescribed accuracy, and its coefficients are polynomials in $z$. The patterns are polynomial or periodic in $y$, as Definition~\ref{s10:def:types} requires. Hence all coefficients of the expansion of \eqref{s10:normaleq} are of the admitted types.

Some pieces need a closer look. On a dwell we use the sharper constant shift $O(K^{-2}K_\perp^2\eta^{-4})$. On a lens we expand $\sqrt{\mathrm B}$ and its reciprocal on the plateau in powers of $\mathrm h/\mathrm B_0$, which is $O(K^{-2\nu}\eta^{-9/2})$ on the aperture. Off the plateau we use the flat-tail formulas of Lemma~\ref{s10:lem:pattern}. On a plate we split each periodic integrand into its mean and a periodic derivative. Integrating the mean, and integrating by parts repeatedly on the polynomial factor, gives exactly the allowed products. We expand the inverse chart matrices by the smallness of $DX-I$, and the frame by the smallness of the slope. Each extra Taylor order gains a fixed power of $K$ against finitely many further derivative bounds. The same reasoning applies after any fixed number of normalized derivatives, since $K^{.99}\le\Omega$ even on the dwell transitions. Finally, the common dwell shift is chosen at the joint in each strip. So every half dwell has the same coefficients as its counterpart in the next cycle, once the helical phase is removed.

\emph{Linear terms.} We now go through the linear rows of Table~\ref{s10:tab:sizes}. For the frame chosen above,
\[
  A_i=-\tfrac12\Im\big(\pa_i\pa_jG\,\overline{\pa_jG}\big)+O(|DG|^3|D^2G|).
\]
For the helical height this gives $A_x=-\frac12\mu^3\mathrm b^2+\ldots=-\frac12\mu\mathrm B+\ldots$. The first order term $2\I g^{xx}A_x\pa_x$ inside the covariant Laplacian in \eqref{s10:linpart} acts on the carrier as $-2KA_x$. This is the first row, of size $K\mathrm B_0/R=\eta^{1/2}$ on optical pieces. The upper bound $\mathrm B_0\le\eta^{1/2}K^{-4/5}$ for the offset was chosen for this row and the next. The third term of \eqref{s10:linpart} has the same size, since $(\pa_tF_G)^\top=O(|DG||\pa_tG|)$.

For the second row we compare the guide with its pattern. At $\tau_P=0$ the spatial gradient of $G$ at fixed $t$ differs from that of the pattern by $(2K)^{-1}\pa_{\tau_P}G$. This is $O(\beta_o/(KR))$ on optical pieces and $O(E_dK_\perp^2/K)$ on dwells. The displacement in $\tau_P$ changes the gradient by $|\tau_P||\pa_{\tau_P}DG|$. The metric changes by the gradient times these quantities, and it is multiplied by $K^2$.

The third row comes from \eqref{s10:conformal} and the remark after Lemma~\ref{s10:lem:pattern}. It also contains the uncancelled Christoffel term on dwell pieces. The fourth row consists of $\mathrm k_1,\mathrm k_2$ in \eqref{s10:linpart}. To bound $\pa^2X$ we use three facts: two $y$ derivatives remove the primitive in $\mathrm x_2$, derivatives of the aperture cutoff cost $\eta^2/R$, and terms with an $x$ derivative or with $\mathrm x_1$ gain $d_o$. Hence the chart contributes at most $O(K\beta_o^2/R)$ to $K|(\pa_{ij}F_G)^\top|$. This bound and the frame bound hold in the coefficient class above, without a loss from the aperture. On the dwell the connection and velocity terms cost $O(KE_d^2K_\perp^3)$. The two additional metric errors there cost $O(KE_d^2K_\perp^3+E_d^2 K_\perp^6\eta^{-4})$, by the sharper shift.

\emph{Nonlinear terms.} With the normalization \eqref{s10:ansatz} we have $\beta=O(K^{-2})$, $\pa\beta=O(K^{-1})$ and $\pa^2\beta=O(1)$, in terms of the $f_n$ and their normalized derivatives. Consider a quadratic monomial of leading size. By Lemma~\ref{s10:lem:normal}(ii) and the second line of \eqref{s10:normaleq}, it is $(\pa\beta)^2$ or $\beta\,\pa^2\beta$ times the curvature, a Christoffel symbol or a time derivative of the guide. All three are $O(K^{-0.42})$, so after multiplication by $K^2$ the coefficient is $O(K^{-0.42})$. Terms with $\pa^2\mathbf n_a$ or $\pa_t\mathbf n_a$ and only a bounded coefficient have a factor $\beta$ in place of a first derivative, and hence gain $K^{-1}$. The cubic monomials are those of the plane, \eqref{s10:N3beam}, up to corrections with a factor $|DG|+|D^2G|$. In \eqref{s10:N3beam} the transverse and longitudinal derivatives of the envelopes cost $\mathsf S/K\le K^{-2/5}$. Finally, the equation is affine in $\pa^2\beta$. So a monomial of degree $j\ge4$ has at least $j-1$ factors $\beta$ or $\pa\beta$, and its coefficient is $K^{2-(j-1)}=K^{3-j}$.

\emph{Elimination.} We count sizes with the following convention. The size of a term is the product of the sizes of its coefficients, multiplied by $K^{0.16}$ for each factor $f$ or $\bar f$ beyond the first. The bound $|f|\lesssim\mathsf m\sqrt{\mathsf S}\le K^{0.16}$ of Section~\ref{s10:sss:nonlin} justifies this convention, see \eqref{s10:exp3}. In this count a quadratic monomial costs $K^{-0.42+0.16}$ and a cubic one $K^{0.32}$. A monomial of degree $j\ge4$ costs $K^{3-j+0.16(j-1)}\le K^{-0.52}$. So every nonlinear monomial costs at most $K^{0.32}$.

We start with $f_n=0$ for $n\ne1$ and iterate the two operations described above simultaneously: the division for $n\ne0,1$, and the primitive for $n=0$. The division gains $K^{-2}$ and the primitive gains $(KK_\parallel)^{-1}=K^{-6/5+\nu}$. Hence every $f_n$, $n\ne1$, has size at most $K^{-6/5+\nu+0.32}\le K^{-0.85}$, which is the bound of the lemma. The quadratic terms with two factors from $\{f,\bar f\}$ have charge $2$, $0$ or $-2$. So they are sources for $f_2,f_0,f_{-2}$, and they do not occur in the first harmonic.

Each step of the iteration gains a power of $K$. Indeed, the linear terms which remain on the right after the leading term is removed are at most $KK_\perp+\mathsf S^2+KK_\parallel+K^2|\mathrm h|\le K^{1.4}$ for $n\ne0,1$, and $\mathsf S^2$ for $n=0$. So the linear feedback is $K^{1.4}/K^2=K^{-0.6}$, respectively $\mathsf S^2/(KK_\parallel)=K^{-\nu+\nu/10}$. The nonlinear feedback contains at least one factor $f_n$, $n\ne1$, and is $K^{-0.85+0.32}$. Each step therefore gains at least $K^{-\nu/2}$, and a fixed number of steps gives the accuracy $K^{-n'}$.

It remains to collect the terms of the first harmonic. The $f_n$, $n\ne1$, contribute nonlinear terms with at least one such factor, of size $K^{-0.85+0.32}$ (the fifth row of Table~\ref{s10:tab:sizes}), and the linear term $\mathrm k_2\bar f_{-1}$, of size $K^{-1/2}K^{-0.85}$. Inserting the formulas for the $f_n$ gives terms of the form of Definition~\ref{s10:def:types}. A term of degree $2k+1$ is admissible in \eqref{s10:coefsize} if its coefficient is at most $\eta^{1/4}K^{-0.32(k-1)}$. For the rows of the table this holds with room, except for the first two rows. These two rows are the reason for the factor $\eta^{1/4}$ and for the exact value $R=K^{1/5}$.

We now control the dependence on $z$. We first work with polynomial growth bounds in $z$. Each primitive increases the allowed degree of growth by at most one and preserves rapid decay ahead of the beam. A primitive has charge zero, so every term of nonzero charge has a factor outside all primitives. Extra weights on that factor give rapid decay in both directions. For the zero charge, which has no such factor, we choose the number of steps so that it beats the desired power with one power to spare. Then we take $\epsilon>0$ so small that every polynomial growth factor on the tube costs at most $K^{\nu/10}$. This also keeps the strict margin in the pointwise bound of the lemma. A Taylor remainder of the analytic equation is controlled by the small first jet $O(K^{-1+.16})$ there, with any fixed number of extra normalized derivatives. The leading divisions have no poles, so we may expand them by the smallness of $\mathrm B$ and keep their remainders to the same accuracy.

It remains to check the feedback estimates after normalized derivatives. The action of $D_s$ on the coefficients costs at most $\Omega$, so that $\Omega/(2K)\lesssim\mathsf S$ in physical spatial derivatives. On a dwell, spatial derivatives on the helical coefficient cost $K_\perp$, and $\Omega/(2K)\lesssim K_\perp/\eta$. The normalized coefficients from $\pa_x\mathrm n_0$ cost at most $K^{-1}(\mathsf a K^{-4/5}+K^{-1.01}K_\perp^2\eta^{-4})$. These bounds, the bounds for the expansion above, and the product rule verify the feedback estimates with all fixed normalized derivatives. A $D_z$ derivative of a primitive also allows removal of the outer integral.
\end{proof}

\subsection{One cycle}\label{s10:ss:cycle}
We now describe the action of one cycle on the profile. We start with the model operator, obtained from \eqref{s10:Lhat} by dropping $\mathcal R$, the cubic term and $\mathcal E$; the term $D_s^2/(4\vartheta K^2)$ is kept only where it matters. The longitudinal frequency $\zeta$ is a parameter, and we work in the variable $Y$. We separate the common factor $e^{-\I sK_\parallel^2\zeta^2}$, which solves $D_s+K_\parallel^2\zeta^2$. We write $Q:=K_\parallel^2\zeta^2$. After this factor is separated, $D_s$ acts on the remaining function as $D_s-Q$, so the second order term becomes
\[
  \frac{D_s^2}{4\vartheta K^2}+\frac{-2QD_s+Q^2}{4\vartheta K^2}.
\]
We count the second fraction as part of $\mathcal R$. The profiles decay rapidly for $|\zeta|\ge\eta^{-1/4}$, so we may take $Q\le K_\parallel^2\eta^{-1/2}$; and $D_s=O(\Omega)$ on the states we use (Section~\ref{s10:sss:picard}). Hence the fraction is $O(K_\parallel^2\eta^{-1/2}\Omega/K^2)=O(K^{-2/5})$, within the bound recorded for $\mathcal R$ in Table~\ref{s10:tab:F}.

\subsubsection{Combs}\label{s10:sss:combs}
Let $\mathsf u=K_\perp Y$ be the transverse variable in units of the spacing of the wells. A \emph{profile} is a quadruple $a=(a_\mathrm l)_{\mathrm l\in\mathbb Z/4}$ of Schwartz functions $a_\mathrm l(\ell,\mathsf y,z)$ on $\mathbb R^3$. The \emph{comb} with profile $a$ is
\begin{equation}\label{s10:comb}
  (\mathcal Ca)(Y,z):=\sum_{l\in\mathbb Z}a_{l\bmod4}\Big(\eta^{1/2}l,\ \frac{K_\perp Y-l}{\eta_d},\ z\Big).
\end{equation}
It has one tooth of width $\eta_d/K_\perp$ at each point $Y=l/K_\perp$. The variable $\mathsf y$ describes the shape of a tooth, $\ell$ the slow variation of the amplitude from tooth to tooth, over about $\eta^{-1/2}$ teeth, and $z$ the position along the beam. Four profiles are needed because the amplitudes will alternate with period four in $l$. Since the teeth are disjoint up to rapidly decreasing tails, summable to arbitrary powers for uniformly Schwartz profiles,
\[
  \|\mathcal Ca\|^2_{L^2(dY\,dz)}=\frac{\eta_d}{K_\perp\eta^{1/2}}\sum_\mathrm l\frac14\|a_\mathrm l\|^2_{L^2}+O_n(K^{-n})\quad\text{for every fixed }n .
\]
Functions of this form are characterized by a family of norms. For $j\ge0$ let $N_j(f)$ be $\mathsf m^{-1}$ times the sum of the norms in $L^2(dY\,dz)$ of $\mathfrak wf$ over all words $\mathfrak w$ of length at most $j$ in the six letters
\begin{equation}\label{s10:letters}
  z,\qquad D_z,\qquad\eta^{1/2}\mathsf u,\qquad\eta D_{\mathsf u},\qquad\eta^{-1}\big(e^{2\pi\I \mathsf u}-1\big),\qquad\eta^{-1/2}(T_4-1),
\end{equation}
where $T_4f(\mathsf u)=f(\mathsf u+4)$. The fifth letter is bounded on functions concentrated within $O(\eta)$ of the integers, the sixth on functions whose amplitudes vary slowly along each class modulo four.

\begin{lemma}[Combs]\label{s10:lem:combs}
For every $j$ there is $j'$ such that $N_j(\mathcal Ca)\le C_j|a|_{j'}$, where $|\cdot|_{j'}$ is a Schwartz seminorm. Conversely there is a linear map $\mathcal C^\natural$ from functions with finite norms $N_j$ to profiles, with $|\mathcal C^\natural f|_j\le C_jN_{j'}(f)$, such that $\mathcal C\mathcal C^\natural f-f$ is negligible in all these norms, for $f$ in bounded sets.
\end{lemma}
\begin{proof}
\emph{The direct bound.} On the tooth number $l$ we use the variable $\mathsf y=(\mathsf u-l)/\eta_d$ of the tooth. In this variable the letters become simple operations on the profile:
\begin{itemize}
\item $\eta D_{\mathsf u}=(\eta/\eta_d)D_{\mathsf y}$ and $\eta^{1/2}\mathsf u=\ell+\eta^{1/2}\eta_d\mathsf y$;
\item $\eta^{-1}(e^{2\pi\I \mathsf u}-1)=\eta^{-1}(e^{2\pi\I\eta_d\mathsf y}-1)$, a smooth function bounded by $C|\mathsf y|$ with bounded derivatives;
\item after the shift $l\to l+4$, $\eta^{-1/2}(T_4-1)$ is the difference quotient of step $4\eta^{1/2}$ in $\ell$.
\end{itemize}
So each letter is a bounded operation on Schwartz profiles, and the first statement follows.

\emph{The converse: sampling.} We take a smooth function $\rho_1$ supported in $(-1/2,1/2)$ and equal to one near zero, and we sample $f$ on the teeth:
\[
 b_l(\mathsf y,z)=\rho_1(\eta_d\mathsf y)f((l+\eta_d\mathsf y)/K_\perp,z).
\]
On the window $|\mathsf u-l|<1/2$ the ratio of $\mathsf y$ to the fifth letter extends smoothly, with uniformly bounded derivatives in $\mathsf u$. A derivative that falls on the window costs $O(\eta_d)$, and the sixth letter gives the differences in $l$. Hence $\eta^{1/2}\sum_l\|b_l\|_2^2\lesssim N_0(f)^2$. The analogous bounds hold with the weights $\eta^{1/2}l$, $\mathsf y$, $z$, with derivatives and with normalized differences of step four, at a finite loss of indices.

\emph{The converse: interpolation.} On each residue class modulo four we interpolate the samples by the sum of the functions $\rho((\ell-\eta^{1/2}l)/(4\eta^{1/2}))b_l$. The kernel $\rho$ has a Fourier transform $\widehat\rho$ which is smooth with compact support in $(-2\pi,2\pi)$, equal to one near zero, and whose $2\pi$-periodization is one. We obtain such a $\widehat\rho$ by dividing a positive bump on $[-\pi,\pi]$ by its periodization. By Fourier series this kernel is cardinal and reproduces polynomials. Differentiating the interpolant $j$ times amounts to interpolating the $j$-th normalized difference with the Fourier kernel $(\I\xi/(e^{\I\xi}-1))^j\widehat\rho(\xi)$, which is still smooth. All these kernels are Schwartz functions. So discrete Cauchy--Schwarz and integration give the same $L^2$ bounds as for the samples, also with weights, by expanding $\ell$ around each node. Sobolev embedding then gives the asserted seminorms.

\emph{The converse: synthesis.} The comb of the interpolated profile recovers $(\sum_l\rho_1(\mathsf u-l))f$. The remainder lives off the windows, where $|e^{2\pi\I\mathsf u}-1|$ is bounded below. So applying $n$ fifth letters shows that the remainder is $O(\eta^n)$. The norm formula before the lemma follows in the same way, or from the rapid convergence of Riemann sums of Schwartz functions.
\end{proof}

\subsubsection{Two columns and the Pauli matrices}\label{s10:sss:pauli}
We fix three real smooth periodic functions:
\begin{align*}
  &\chi_3(\mathsf u):\ \text{period }2,\quad\chi_3(\mathsf u+1)=-\chi_3(\mathsf u),\quad\chi_3=1\ \text{for }|\mathsf u|\le\tfrac14;\\
  &\chi_1(d):\ \text{period }2\pi,\quad\chi_1(d+\pi)=-\chi_1(d),\quad\chi_1=1\ \text{for }-\tfrac18\le d\le\tfrac\pi2+\tfrac18;\\
  &\chi_s(d):\ \text{period }\pi,\quad\chi_s=1\ \text{for }|d|\le\tfrac18,\quad\chi_s=-1\ \text{for }|d-\tfrac\pi2|\le\tfrac18 .
\end{align*}
We use them as the multiplication operator $\chi_3(\mathsf u)$ and the Fourier multipliers $\chi_1(D_{\mathsf u})$, $\chi_s(D_{\mathsf u})$. The function $\chi_1$ has only odd Fourier modes, so $\chi_1(D_{\mathsf u})=\sum_{n\ \mathrm{odd}}\hat\chi_{1,n}T_n$ is a rapidly convergent sum of translations by odd integers; $\chi_s(D_{\mathsf u})$ is a sum of translations by even integers. Hence
\[
  \chi_3(\mathsf u)\,\chi_1(D_{\mathsf u})=-\chi_1(D_{\mathsf u})\,\chi_3(\mathsf u)\qquad\text{exactly},
\]
because $\chi_3(\mathsf u+n)=-\chi_3(\mathsf u)$ for odd $n$.

Consider a comb which has teeth only at the even integers $l=2n$, with profile $a_0$ for even $n$ and $a_2$ for odd $n$. We check how the three operators act on it.

On such a comb $\chi_3(\mathsf u)=1$, up to a negligible error, since $\chi_3=1$ near the even integers. Its amplitudes have period four in $l$ up to a slow variation, so its Fourier transform in $\mathsf u$ is concentrated within $O(\eta^{1/2})$ of $\frac\pi2\mathbb Z$. There $\chi_1^2=1$, so $\chi_1(D_{\mathsf u})^2=1$ on the comb, up to a negligible error. Since $\chi_1(D_{\mathsf u})$ is a sum of odd translations, it maps the comb to a comb with teeth at the odd integers, on which $\chi_3(\mathsf u)=-1$.

Finally the part of the comb with $a_0=a_2$ has its Fourier transform near $\pi\mathbb Z$ and the part with $a_0=-a_2$ near $\frac\pi2+\pi\mathbb Z$, so
\[
  \chi_s(D_{\mathsf u})=1-2P_{\mathrm{as}},\qquad P_{\mathrm{as}}(a_0,a_2)=\tfrac12(a_0-a_2,\,a_2-a_0),
\]
the reflection which changes the sign of the antisymmetric combination of the two classes of sites.

We therefore parametrize a general comb by two \emph{columns}: $\mathcal Ca=\mathcal C_{\mathrm{ev}}a^{(0)}+\chi_1(D_{\mathsf u})\,\mathcal C_{\mathrm{ev}}a^{(1)}$, where $\mathcal C_{\mathrm{ev}}$ is \eqref{s10:comb} restricted to even $l$ and each $a^{(\mathfrak c)}=(a^{(\mathfrak c)}_0,a^{(\mathfrak c)}_1)$ consists of the profiles of the two classes of sites $l\in4\mathbb Z$ and $l\in4\mathbb Z+2$. By Lemma~\ref{s10:lem:combs} and the remarks above every comb can be written in this form, up to negligible terms. On the pair of columns the three operators act as
\begin{equation}\label{s10:pauli}
  \chi_3(\mathsf u)=\sigma_3=\begin{pmatrix}1&0\\0&-1\end{pmatrix},\qquad\chi_1(D_{\mathsf u})=\sigma_1=\begin{pmatrix}0&1\\1&0\end{pmatrix},\qquad\chi_s(D_{\mathsf u})=1-2P_{\mathrm{as}},
\end{equation}
up to negligible errors. The same holds for functions of these operators. For instance $e^{\I\Lambda\chi_3(\mathsf u)}=e^{\I\Lambda\sigma_3}$ for every polynomially bounded $\Lambda$, because $\chi_3$ is constant near the teeth. We write $\sigma_2=-\I\sigma_3\sigma_1$.

So on the beam a multiplication operator and a Fourier multiplier act as two Pauli matrices, which do not commute. The whole construction rests on this fact.

In the first column we split further, for $j=0,1$:
\[
  a^{(0)}_j(\ell,\mathsf y,z)=p_j(\ell,z)\,e^{-\mathsf y^2/2}+\big(\text{a function orthogonal to }e^{-\mathsf y^2/2}\text{ in the variable }\mathsf y\big).
\]
The pair $p=(p_0,p_1)$ is the \emph{active part} of the profile; the orthogonal functions together with the second column form the \emph{complementary part} $q$. We write $a=(p,q)$.

\subsubsection{Lenses}\label{s10:sss:lens}
On a lens \eqref{s10:lens} the model operator is $D_s+D_Y^2+\mathsf a_*^2\kappa(\tau)Y^2$. In the variables
\[
  \tau=\mathsf a_*(s-s_{\mathrm{in}}),\qquad\mathsf q=\sqrt{\mathsf a_*}\,Y,\qquad\mathsf p=D_{\mathsf q}
\]
it is $\mathsf a_*\big(D_\tau+\mathsf H_\tau\big)$ with $\mathsf H_\tau=\mathsf p^2+\kappa(\tau)\mathsf q^2$. Its propagator $\mathsf U_\tau$ (the solution operator of $\I\pa_\tau \mathrm v=\mathsf H_\tau \mathrm v$) is unitary, preserves the Schwartz space, and conjugates position and momentum linearly:
\begin{equation}\label{s10:metaplectic}
  \mathsf U_\tau^*\begin{pmatrix}\mathsf q\\\mathsf p\end{pmatrix}\mathsf U_\tau=\mathsf M(\tau)\begin{pmatrix}\mathsf q\\\mathsf p\end{pmatrix},\qquad\mathsf M'=\begin{pmatrix}0&2\\-2\kappa&0\end{pmatrix}\mathsf M,\quad\mathsf M(0)=I,\quad\det\mathsf M=1 .
\end{equation}
This follows from $\frac{d}{d\tau}(\mathsf U^*\mathsf q\mathsf U)=\mathsf U^*\I[\mathsf H,\mathsf q]\mathsf U=2\mathsf U^*\mathsf p\mathsf U$ and $\I[\mathsf H,\mathsf p]=-2\kappa\mathsf q$. Two unitary operators which conjugate $(\mathsf q,\mathsf p)$ in the same way differ by a constant phase. For $\kappa\equiv1$, $\mathsf M(\tau)$ is the rotation by the angle $2\tau$, and $\mathsf M(\pi/4)$ maps $(\mathsf q,\mathsf p)$ to $(\mathsf p,-\mathsf q)$: a quarter turn of the phase plane, that is, a Fourier transform.

\begin{lemma}\label{s10:lem:quarter}
There are $\tau_*>0$ and a smooth function $\kappa\ge0$ with compact support in $(0,\tau_*)$ such that $\mathsf M(\tau_*)=\big(\begin{smallmatrix}0&1\\-1&0\end{smallmatrix}\big)$.
\end{lemma}
\begin{proof}
Let $\kappa^{(o)}$ be a smooth function on $[0,1]$, symmetric about $\frac12$, equal to one on $[o,1-o]$ for a small number $o>0$, and to zero near the ends, and consider $\kappa(\tau)=\kappa^{(o)}(\tau/T_1)$ for $T_1$ near $\pi/4$. By the symmetry the two diagonal entries of $\mathsf M(T_1)$ are equal. As $o\to0$ they converge, uniformly for $T_1$ near $\pi/4$, to $\cos2T_1$, which changes sign at $\pi/4$. So for small $o$ there is $T_1$ with vanishing diagonal, and then $\mathsf M(T_1)=\big(\begin{smallmatrix}0&\mathrm k\\-1/\mathrm k&0\end{smallmatrix}\big)$ with some $\mathrm k>0$ close to one. Replacing $\kappa(\tau)$ by $\mathrm k^2\kappa(\mathrm k\tau)$ and $T_1$ by $\tau_*=T_1/\mathrm k$ rescales $\mathsf q$ by $\mathrm k^{-1/2}$ and gives the matrix of the lemma.
\end{proof}

In the variables $(Y,D_Y)$ the lens of strength $\mathsf a_*$ therefore acts as the map
\[
  \mathsf F_{\mathsf a_*}:\ (Y,D_Y)\mapsto\big(D_Y/\mathsf a_*,\ -\mathsf a_*Y\big),
\]
which is independent of $\zeta$. From these maps we build two operations, each a composition of at most $C\log K$ lenses with strengths in $[\mathsf a,4\mathsf a]$ (inverses are third powers, since $\mathsf F^4_{\mathsf a_*}=1$).

\emph{Magnification.} $\mathsf F_{\mathsf a}^{-1}\mathsf F_{2\mathsf a}$ maps $(Y,D_Y)$ to $(2Y,D_Y/2)$. After $j_m=\lceil\log_2(RK_\perp)\rceil$ such steps a comb with spacing $K_\perp^{-1}$ has the spacing $R'=2^{j_m}/K_\perp\in[R,2R]$.

\emph{Fourier rotation.} The map $(\mathsf u,D_{\mathsf u})\mapsto(D_{\mathsf u},-\mathsf u)$ of the normalized variables is $\mathsf F_{K_\perp^2}$. It is obtained as $j$ steps of magnification, the lens $\mathsf F_{\mathsf a_*}$ with $\mathsf a_*=K_\perp^2/4^j\in[\mathsf a,4\mathsf a)$, and $j$ steps of inverse magnification; such a $j\ge0$ exists because $K_\perp^2\ge\mathsf a$.

During all of these operations the size of the state stays under control. For a comb, $\mathsf u$ and $D_{\mathsf u}$ are of size $\eta^{-1/2}$ and $\eta^{-1}$ in the norms $N_j$. At the $j'$-th step of a magnification we have $Y=(2^{j'}/K_\perp)\mathsf u$ and $D_Y=(K_\perp/2^{j'})D_{\mathsf u}$. So the lens variables $(\mathsf q,\mathsf p)$ are combinations of $\mathsf u$ and $D_{\mathsf u}$ with coefficients at most
\[
  \sqrt{\mathsf a}\,\frac{2^{j'}}{K_\perp}+\frac{K_\perp}{\sqrt{\mathsf a}}\lesssim\sqrt{\mathsf a}R .
\]
Inside a lens they are rotated by the bounded matrix $\mathsf M(\tau)$. Therefore, for every word $\mathfrak w$ of length $j$,
\begin{equation}\label{s10:lensbounds}
  \|\mathfrak w(\mathsf q,\mathsf p)\,\mathrm v\|_{L^2}\lesssim_j\mathsf r^j\,\mathsf m,\quad\mathsf r=\sqrt{\mathsf a}R/\eta;\qquad\text{equivalently}\quad|Y|\lesssim R/\eta,\quad|D_Y|\lesssim\mathsf aR/\eta=\mathsf S
\end{equation}
on the state $\mathrm v$ at any moment of an optical piece. The frequency $\mathsf S$ is reached because a lens of strength $\mathsf a$ acts on a beam of width $R/\eta$; by the first count of \eqref{s10:cost2} the strength cannot be smaller.

\emph{The correction of fourth order.} The model operator neglected $D_s^2/(4\vartheta K^2)$. On a lens $D_s\approx-\mathsf a_*\mathsf H_\tau$, so this term is $\mathsf a_*\hbar\,\mathsf H_\tau^2/4$ with
\begin{equation}\label{s10:hbar}
  \hbar:=\frac{\mathsf a_*}{\vartheta K^2},\qquad\hbar\,\mathsf r^4\approx K^{-3\nu+\nu/5},\qquad\hbar\,\mathsf r^2\approx K^{-4/5-2\nu+\nu/10}
\end{equation}
by \eqref{s10:exp2} and \eqref{s10:lensbounds}. Over one lens this term changes the state by $\hbar\mathsf r^4$. This is small, but not small compared with $T_c\approx K^{-2/5}$, and one cycle may change the profile only by $O(T_c)$. The quartic term of \eqref{s10:lens} is there to remove this change. Since $Y^4=\mathsf q^4/\mathsf a_*^2$, its contribution to \eqref{s10:Lhat} is
\[
  -\vartheta K^2\kappa_4\frac{\mathsf a_*^4(Y/\sqrt\vartheta)^4}{K^4}=-\mathsf a_*\hbar\,\kappa_4(\tau)\mathsf q^4,
\]
with the same factor $\hbar$ for all $\zeta$. So on a lens, \eqref{s10:Lhat} without $\mathcal R$ is $\mathsf a_*\big(D_\tau+\mathsf H_\tau+\hbar(D_\tau^2/4-\kappa_4\mathsf q^4)\big)$.

\begin{lemma}\label{s10:lem:quartic}
Put $\mathrm v=\mathsf U_\tau \tilde{\mathrm v}$, $\widetilde{\mathsf H}_\tau=\mathsf U_\tau^*\mathsf H_\tau\mathsf U_\tau$ and $\mathsf J_\tau=\frac14\widetilde{\mathsf H}_\tau^2-\kappa_4(\tau)(\mathsf U_\tau^*\mathsf q\mathsf U_\tau)^4$. Then
\begin{equation}\label{s10:interaction}
  \mathsf U_\tau^*\Big(D_\tau+\mathsf H_\tau+\hbar\big(\tfrac14D_\tau^2-\kappa_4\mathsf q^4\big)\Big)\mathsf U_\tau \tilde{\mathrm v}=D_\tau \tilde{\mathrm v}+\hbar\,\mathsf J_\tau \tilde{\mathrm v}+\frac\hbar4\Big(D_\tau^2-2\widetilde{\mathsf H}_\tau D_\tau-(D_\tau\widetilde{\mathsf H}_\tau)\Big)\tilde{\mathrm v} .
\end{equation}
There is a smooth real function $\kappa_4$ with compact support in $(0,\tau_*)$ such that the average $\overline{\mathsf J}:=\tau_*^{-1}\int_0^{\tau_*}\mathsf J_\tau d\tau$ is a polynomial of degree at most two in $(\mathsf q,\mathsf p)$. Let $\mathsf I_\tau:=\int_0^\tau(\mathsf J_{\tau'}-\overline{\mathsf J})d\tau'$; it vanishes at $\tau=0$ and at $\tau=\tau_*$. The function
\begin{equation}\label{s10:lenscorr}
  \tilde{\mathrm v}(\tau)=\sum_{j=0}^{\mathsf d}\frac{(-\I\hbar\,\mathsf I_\tau)^j}{j!}\,\tilde{\mathrm v}_{\mathrm{in}}
\end{equation}
satisfies $\tilde{\mathrm v}(\tau_*)=\tilde{\mathrm v}_{\mathrm{in}}$, and the right side of \eqref{s10:interaction} is bounded, on inputs obeying \eqref{s10:lensbounds}, by $C\big(\hbar\mathsf r^2+(\hbar\mathsf r^4)^{\mathsf d+1}\big)\mathsf m$, with the same bound after any word in the normalized letters.
\end{lemma}
\begin{proof}
\emph{The identity \eqref{s10:interaction}.} Since $D_\tau\mathsf U_\tau=-\mathsf H_\tau\mathsf U_\tau$, we have $\mathsf U^*D_\tau\mathsf U=D_\tau-\widetilde{\mathsf H}$. Hence $\mathsf U^*(D_\tau+\mathsf H)\mathsf U=D_\tau$ and
\[
  \mathsf U^*D_\tau^2\mathsf U=(D_\tau-\widetilde{\mathsf H})^2=D_\tau^2-2\widetilde{\mathsf H}D_\tau-(D_\tau\widetilde{\mathsf H})+\widetilde{\mathsf H}^2 .
\]
Multiplying by $\hbar/4$ and adding $-\hbar\kappa_4(\mathsf U^*\mathsf q\mathsf U)^4$ gives \eqref{s10:interaction}.

\emph{The choice of $\kappa_4$.} By \eqref{s10:metaplectic}, $\mathsf U_\tau^*\mathsf q\mathsf U_\tau=\mathsf M_{11}(\tau)\mathsf q+\mathsf M_{12}(\tau)\mathsf p$. The direction of the vector $(\mathsf M_{11},\mathsf M_{12})$ turns strictly monotonically: by \eqref{s10:metaplectic} its derivative is $2(\mathsf M_{21},\mathsf M_{22})$, and $\mathsf M_{11}\mathsf M_{22}-\mathsf M_{12}\mathsf M_{21}=1$. In two commuting variables, the fourth powers of linear forms in five different directions span the five-dimensional space of homogeneous quartic polynomials. Reordering the non-commuting factors $\mathsf q,\mathsf p$ changes a quartic only by a polynomial of degree at most two. Hence the map $\kappa_4\mapsto\int\kappa_4(\tau)(\mathsf U_\tau^*\mathsf q\mathsf U_\tau)^4d\tau$ is onto the quartics modulo degree two. So we can choose $\kappa_4$ such that the quartic part of $\int_0^{\tau_*}\mathsf J_\tau d\tau$ vanishes, and then $\overline{\mathsf J}$ has degree at most two.

\emph{The bound for \eqref{s10:lenscorr}.} Differentiating \eqref{s10:lenscorr}, we get
\[
  D_\tau \tilde{\mathrm v}=-\hbar(\mathsf J_\tau-\overline{\mathsf J})\sum_{j<\mathsf d}\frac{(-\I\hbar\mathsf I_\tau)^j}{j!}\,\tilde{\mathrm v}_{\mathrm{in}}
\]
plus commutator terms $[\mathsf I_\tau,\mathsf J_\tau]$, which have degree six and carry the factor $\hbar^2$. So $D_\tau \tilde{\mathrm v}+\hbar\mathsf J_\tau \tilde{\mathrm v}$ consists of three kinds of terms:
\begin{itemize}
\item $\hbar\overline{\mathsf J}\tilde{\mathrm v}$, of size $\hbar\mathsf r^2$ since $\overline{\mathsf J}$ is quadratic;
\item the commutator terms, of size $\hbar^2\mathsf r^6=(\hbar\mathsf r^4)(\hbar\mathsf r^2)$;
\item the term $j=\mathsf d$, of size $(\hbar\mathsf r^4)^{\mathsf d+1}$.
\end{itemize}
In the last bracket of \eqref{s10:interaction} we have $D_\tau \tilde{\mathrm v}=O(\hbar\mathsf r^4)$, $D_\tau^2\tilde{\mathrm v}=O(\hbar\mathsf r^4)$ and $\widetilde{\mathsf H}=O(\mathsf r^2)$. So the terms that differentiate $\tilde{\mathrm v}$ contribute $O(\hbar^2\mathsf r^6)$, and the term $(D_\tau\widetilde{\mathsf H})$, a quadratic polynomial, contributes $O(\hbar\mathsf r^2)$.
\end{proof}

So on a lens we use the state $\mathsf U_\tau \tilde{\mathrm v}(\tau)$ with $\tilde{\mathrm v}$ from \eqref{s10:lenscorr}: at the end of the lens it is exactly the metaplectic image of the incoming state, and in between it solves the equation up to a remainder which, integrated over the lens, is $\hbar\mathsf r^2+(\hbar\mathsf r^4)^{\mathsf d+1}\ll T_c\eta^{1/4}$ by \eqref{s10:hbar} and the choice of $\mathsf d$. The remainder is not discarded; it is one of the terms of the iteration of Section~\ref{s10:sss:picard}.

\subsubsection{Plates}\label{s10:sss:plate}
Suppose the beam has been magnified, so that $Y=R'\mathsf u$, and consider a plate \eqref{s10:plate} with $\chi_*=\chi_3$. In the variable $\mathsf u$ of the comb its profile is $\chi_3(\mathsf u/\sqrt\vartheta)$. Since $|\vartheta^{-1/2}-1|\lesssim K_\parallel\eta^{-1/4}/K$ and the comb is negligible for $|\mathsf u|\ge\eta^{-2}$, the teeth remain on the plateaux of $\chi_3$. So the plate acts on the columns through $\sigma_3$, with $\sigma_3^2=1$. We look for the state in the form
\[
  \mathrm v(\tau)=e^{\I\Theta(\tau)\,\omega\,\sigma_3}\mathrm v_{\mathrm{in}},\qquad\tau=\mathsf a(s-s_{\mathrm{in}})\in[0,1],
\]
with a real number $\omega$, possibly depending on $\zeta$. Then $D_s\mathrm v=\mathsf a\Theta'\omega\,\sigma_3\mathrm v$ and $D_s^2\mathrm v=(\mathsf a\Theta'\omega)^2\mathrm v-\I\mathsf a^2\Theta''\omega\,\sigma_3\mathrm v$, while by \eqref{s10:plate}
\[
  -\vartheta K^2\mathrm h=-\vartheta\,\mathsf a\Lambda\Theta'\sigma_3-\frac{\vartheta\,\mathsf a^2\Lambda^2\Theta'^2}{4K^2} .
\]
Hence
\begin{equation}\label{s10:platecancel}
  \Big(D_s-\vartheta K^2\mathrm h+\frac{D_s^2}{4\vartheta K^2}\Big)\mathrm v=\Big(\mathsf a\Theta'(\omega-\vartheta\Lambda)\sigma_3+\frac{\mathsf a^2\Theta'^2}{4\vartheta K^2}\big(\omega^2-\vartheta^2\Lambda^2\big)-\frac{\I\mathsf a^2\Theta''\omega}{4\vartheta K^2}\sigma_3\Big)\mathrm v .
\end{equation}
The square in \eqref{s10:plate} was chosen so that for $\omega=\vartheta\Lambda$ the first two terms vanish together. The plate thus multiplies the two columns by $e^{\pm\I\vartheta\Lambda}$, and
\[
  \vartheta\Lambda=\Lambda+\frac{\Lambda K_\parallel}{K}\zeta+O\Big(\Lambda\frac{K_\parallel^2\zeta^2}{K^2}\Big).
\]
Given a real number $\mathrm k$, let $\Lambda$ be the multiple of $2\pi$ nearest to $\mathrm k\,\eta K/K_\parallel$. Then $e^{\I\Lambda\sigma_3}=1$ and $\vartheta\Lambda=\Lambda+\mathrm k\,\varsigma+O(K_\parallel\langle\zeta\rangle^2/K)$ with
\[
  \varsigma:=\eta\,\zeta .
\]
We take $\omega=\Lambda+\mathrm k\varsigma$ exactly. Since $\Theta(1)=1$ and $e^{\I\Lambda\sigma_3}=1$, at the end of the plate the state is $e^{\I\mathrm k\varsigma\sigma_3}\mathrm v_{\mathrm{in}}$. This is a rotation by an angle exactly linear in $\zeta$. With this $\omega$ the first two terms of \eqref{s10:platecancel} no longer cancel exactly, and the remainder is, per unit of $s$,
\[
  \mathsf a\frac{K_\parallel}{K}\langle\zeta\rangle^2+\frac{\mathsf a^2|\Lambda|}{K^2}\lesssim K^{-2/5},
\]
To this we add the neglected kinetic term $D_Y^2=O((R\eta)^{-2})=O(K^{-2/5}\eta^{-2})$. All three terms are small compared with $\mathsf a\,T_c\,\eta^{1/4}$. This is what we need, because the piece has length $\mathsf a^{-1}$. For a rotation by a fixed angle $\mathrm k$ we take $\Lambda=\omega=\mathrm k$.

Now suppose that the plate is preceded by a Fourier rotation and followed by its inverse. Then the profile $\chi_*=\chi_1$ acts as $\chi_1(D_{\mathsf u}/\sqrt\vartheta)$. The Fourier transform of the comb stays on the plateaux of $\chi_1$, for the same reason as above, so this operator acts as $\sigma_1$ by \eqref{s10:pauli}. In the same way the profile $\chi_*=\chi_s$ acts as $1-2P_{\mathrm{as}}$. Altogether, each of the following \emph{gates} is realized by a sequence of $O(\log K)$ lenses and one plate, in a time $O(\mathsf a^{-1}\log K)$:
\begin{equation}\label{s10:gates}
  e^{\I\mathrm k\,\varsigma\,\sigma_3},\qquad e^{\I\mathrm k\,\varsigma\,\sigma_1},\qquad e^{\I\mathrm k\,\sigma_3},\qquad e^{\I\mathrm k\,\sigma_1},\qquad e^{\I\mathrm k\,\chi_s(D_{\mathsf u})}\qquad(\mathrm k\in\mathbb R).
\end{equation}
Rotations about $\sigma_2$ are products of gates as well: since $e^{\I\omega\sigma_3}\sigma_1e^{-\I\omega\sigma_3}=\sigma_1\cos2\omega-\sigma_2\sin2\omega$,
\[
  e^{\I\mathrm k\varsigma\sigma_2}=e^{-\I\pi\sigma_3/4}\,e^{\I\mathrm k\varsigma\sigma_1}\,e^{\I\pi\sigma_3/4}.
\]

\subsubsection{The product formula}\label{s10:sss:product}
The gates \eqref{s10:gates} rotate the two columns by angles which are constant or linear in $\zeta$. The dispersion along the track during one cycle is the phase $e^{-\I T_cK_\parallel^2\zeta^2}=e^{-\I\varsigma^2}$, quadratic in $\zeta$. The point is that a quadratic angle arises from linear ones through a commutator: for small $\varsigma$,
\begin{align*}
  e^{\I\varsigma\sigma_1}\,e^{-\I\varsigma\sigma_2/2}\,e^{-\I\varsigma\sigma_1}\,e^{\I\varsigma\sigma_2/2}&=\exp\big(\varsigma^2[\I\sigma_1,-\tfrac{\I}2\sigma_2]+O(\varsigma^3)\big)\\
  &=\exp\big(\I\varsigma^2\sigma_3+O(\varsigma^3)\big),
\end{align*}
since $[\sigma_1,\sigma_2]=2\I\sigma_3$. On the first column, where $\sigma_3=1$, this is the inverse of the dispersion, up to the error $O(\varsigma^3)$. The error can be pushed to any order.

\begin{lemma}[Product formula]\label{s10:lem:product}
For every integer $\mathsf d\ge2$ there is a finite product $\mathsf P(\varsigma)$ of gates $e^{\I\mathrm k_j\varsigma\sigma_1}$, $e^{\I\mathrm k_j\varsigma\sigma_3}$ and $e^{\pm\I\pi\sigma_3/4}$, with real constants $\mathrm k_j$ depending only on $\mathsf d$, such that
\begin{equation}\label{s10:product}
  \mathsf P(\varsigma)=e^{\I\varsigma^2\sigma_3}+O(|\varsigma|^{\mathsf d+1})\qquad\text{for all real }\varsigma,
\end{equation}
and the $j$-th derivative of the remainder is $O_j(|\varsigma|^{\max(\mathsf d+1-j,0)})$ for $|\varsigma|\le1$.
\end{lemma}
\begin{proof}
We write $[[a,b]]:=aba^{-1}b^{-1}$ for the group commutator. The inverse of a gate is a gate, so group commutators of products of gates are products of gates; by the remark after \eqref{s10:gates} the rotations $e^{\I\mathrm k\varsigma\sigma_2}$ may be used as well. All products below are real-analytic functions of $\varsigma$ with values in $SU(2)$, equal to the identity at $\varsigma=0$; so they have analytic logarithms in the Lie algebra $\mathfrak{su}(2)$, spanned by $\I\sigma_1,\I\sigma_2,\I\sigma_3$, for small $\varsigma$. We use the Baker--Campbell--Hausdorff formula in the form
\begin{equation}\label{s10:BCH}
  [[e^{\Xi_1},e^{\Xi_2}]]=\exp\Big([\Xi_1,\Xi_2]+\tfrac12[\Xi_1+\Xi_2,[\Xi_1,\Xi_2]]+O_4\Big),
\end{equation}
where $O_4$ denotes brackets of total degree at least four in $\Xi_1,\Xi_2$.

\emph{Order two.} Let $\mathsf P_2(\varsigma)=[[e^{\I\varsigma\sigma_1},e^{-\I\varsigma\sigma_2/2}]]$. With $\Xi_1=\I\varsigma\sigma_1$, $\Xi_2=-\frac{\I}2\varsigma\sigma_2$ we have $[\Xi_1,\Xi_2]=\I\varsigma^2\sigma_3$, $[\Xi_1,[\Xi_1,\Xi_2]]=-\varsigma^3[\sigma_1,\sigma_3]=2\I\varsigma^3\sigma_2$ and $[\Xi_2,[\Xi_1,\Xi_2]]=\frac12\varsigma^3[\sigma_2,\sigma_3]=\I\varsigma^3\sigma_1$. By \eqref{s10:BCH},
\[
  \mathsf P_2(\varsigma)=\exp\Big(\I\varsigma^2\sigma_3+\I\varsigma^3\big(\sigma_2+\tfrac12\sigma_1\big)+O(\varsigma^4)\Big).
\]

\emph{Raising the order.} Suppose that $\mathsf Q(\varsigma)$ is a finite product of gates with $\mathsf Q(\varsigma)=e^{\I\varsigma^2\sigma_3}+\varsigma^n\mathsf E(\varsigma)$ for some $n\ge3$ and a real-analytic matrix function $\mathsf E$. This holds for $\mathsf Q=\mathsf P_2$ and $n=3$. For real numbers $a,b$ put
\[
  \mathsf Q'(\varsigma):=\mathsf Q(b\varsigma)^{-1}\,\mathsf Q(a\varsigma)\,\mathsf Q(a\varsigma).
\]
This is again a product of gates: $\mathsf Q(a\varsigma)$ is $\mathsf Q$ with every constant $\mathrm k_j$ multiplied by $a$, and the inverse of a gate is a gate. Since $e^{\I a^2\varsigma^2\sigma_3}=1+O(\varsigma^2)$ and $n\ge3$, we have
\[
\begin{aligned}
  \mathsf Q(a\varsigma)^2&=e^{2\I a^2\varsigma^2\sigma_3}+2a^n\varsigma^n\mathsf E(0)+O(\varsigma^{n+1}),\\
  \mathsf Q(b\varsigma)^{-1}&=e^{-\I b^2\varsigma^2\sigma_3}-b^n\varsigma^n\mathsf E(0)+O(\varsigma^{n+1}),
\end{aligned}
\]
and therefore, since rotations about $\sigma_3$ commute,
\[
  \mathsf Q'(\varsigma)=e^{\I(2a^2-b^2)\varsigma^2\sigma_3}+(2a^n-b^n)\varsigma^n\mathsf E(0)+O(\varsigma^{n+1}).
\]
Choose $b=2^{1/n}a$ and $a^2=1/(2-2^{2/n})$, which is positive because $n\ge3$. Then $2a^2-b^2=1$ and $2a^n=b^n$, so $\mathsf Q'(\varsigma)=e^{\I\varsigma^2\sigma_3}+\varsigma^{n+1}\mathsf E'(\varsigma)$, with $\mathsf E'$ real-analytic because every term is analytic and the difference vanishes to order $n+1$ at $\varsigma=0$.

\emph{All orders.} Starting from $\mathsf P_2$ and applying this step $\mathsf d-2$ times we obtain a product of gates $\mathsf P:=\mathsf P_{\mathsf d}$ with $\mathsf P(\varsigma)=e^{\I\varsigma^2\sigma_3}+\varsigma^{\mathsf d+1}\mathsf E(\varsigma)$ and $\mathsf E$ real-analytic. Taylor expansion of the analytic function $\varsigma^{\mathsf d+1}\mathsf E$ gives \eqref{s10:product} and the derivative bounds for $|\varsigma|\le1$. For $|\varsigma|\ge1$ the bound holds because both sides are unitary.
\end{proof}

The number of gates in $\mathsf P$ grows quickly with $\mathsf d$, and $\mathsf d$ is of size $80/\nu$. This is of no consequence: the number is fixed before $K$ is chosen, and each gate costs the time $O(\mathsf a^{-1}\log K)$, which gives \eqref{s10:To}. We apply \eqref{s10:product} with $\varsigma=\eta\zeta$. The profiles decay rapidly for $|\zeta|\ge\eta^{-1/4}$. On the remaining interval $|\varsigma|\le\eta^{3/4}$, and $\pa_\zeta^j=\eta^j\pa_\varsigma^j$, so the defect in \eqref{s10:product} is
\begin{equation}\label{s10:defect}
  O\big(\eta^{\frac34(\mathsf d+1)}\big)=O\big(K^{-\frac{3\nu}{80}(\mathsf d+1)}\big)=O(K^{-3})
\end{equation}
by the choice of $\mathsf d$ in Table~\ref{s10:tab}. We do not need, and do not claim, that the dispersion is cancelled exactly. The defect is far smaller than $T_c\eta^{1/4}$, and it will be part of the map of one cycle, which is then inverted to any accuracy in Section~\ref{s10:ss:accuracy}.

On the second column $\sigma_3=-1$, and $\mathsf P$ gives the phase $e^{-\I\varsigma^2}$, which doubles the dispersion instead of cancelling it. The second column is used only inside the optical part; in the dwell it carries no part of the beam, only errors.

\subsubsection{The dwell}\label{s10:sss:dwell}
On a dwell piece, where $\chi_d=1$, the model operator is $D_s+D_Y^2+\vartheta\mathsf V_d(Y/\sqrt\vartheta)+K_\parallel^2\zeta^2$. For $\vartheta=1$ and near the integer $l$ we have, by \eqref{s10:dwell}, in the variable $\mathsf y=(K_\perp Y-l)/\eta_d$ of the tooth,
\[
  D_Y^2+\mathsf V_d(Y)=\frac{K_\perp^2}{\eta_d^2}\big(D_{\mathsf y}^2+\mathsf y^2\big)=E\,(\mathsf H+1),\qquad E:=\frac{K_\perp^2}{\eta_d^2},\qquad\mathsf H:=D_{\mathsf y}^2+\mathsf y^2-1 ,
\]
a harmonic oscillator in each well, with the ground state $e^{-\mathsf y^2/2}$ and the spectrum $\{2k:k\ge0\}$ of $\mathsf H$. The wells are harmonic only for $|\mathsf y|\le1/(4\eta_d)$, but the profiles are Schwartz functions of $\mathsf y$, so the difference is negligible. Thus a dwell of duration $t_d$ acts on the profiles, in both columns (the translations in $\chi_1(D_{\mathsf u})$ carry wells to wells), as
\[
  a\mapsto e^{-\I t_dK_\parallel^2\zeta^2}\,e^{-\I t_dE(\mathsf H+1)}a .
\]
For $\vartheta\ne1$ the wells in the variable $Y$ are displaced: $\vartheta\mathsf V_d(Y/\sqrt\vartheta)=K_\perp^2\eta_d^{-4}(K_\perp Y-\sqrt\vartheta\,l)^2$ near $l$, and the difference
\begin{equation}\label{s10:displaced}
  \frac{K_\perp^2}{\eta_d^{4}}\Big(-2(\sqrt\vartheta-1)\,l\,(K_\perp Y-l)+(\sqrt\vartheta-1)^2l^2\Big)=O\Big(\frac{K_\parallel}{K}\,\frac{K_\perp^2}{\eta^{4}}\Big)\le K^{-0.2}
\end{equation}
(on the occupied teeth, $|l|\lesssim\eta^{-1/2}$, $|K_\perp Y-l|\lesssim\eta$, $|\zeta|\le\eta^{-1/4}$) is a term of the iteration.

\emph{The cubic term.} During the dwell the beam is $f=\mathcal C(a)$ with $a^{(0)}_j=p_j(\ell,z)e^{-\mathsf y^2/2}$ up to a phase, and the teeth are disjoint, so $|f|^2f$ is computed tooth by tooth: it is the comb with profile $|p_j|^2p_j\,e^{-3\mathsf y^2/2}$. Its component along the ground state is
\[
  \frac{\int e^{-2\mathsf y^2}d\mathsf y}{\int e^{-\mathsf y^2}d\mathsf y}\,|p_j|^2p_j=\frac{1}{\sqrt2}|p_j|^2p_j ,
\]
so the term $-\frac12|f|^2f$ of \eqref{s10:envelope} contributes $\pa_sp_j=\I c|p_j|^2p_j$ with $c=\frac{1}{2\sqrt2}$. The rest of $|f|^2f$ lies in the excited states of the wells and goes to the complementary part.

\emph{Non-resonance.} After a dwell of total duration $T_d$ the $k$-th excited state of a well has acquired the phase $e^{-2\I kET_d}$ relative to the ground state. If this were equal to one for some $k$, the part of the cubic term in that state would accumulate from cycle to cycle. We choose $\eta_d$ such that
\begin{equation}\label{s10:tuning}
  E\,T_d=\frac{K_\perp^2T_d}{\eta_d^2}=\pi\big(\mathrm j+\sqrt2\big)\qquad\text{for an integer }\mathrm j .
\end{equation}
Since $K_\perp^2T_d/\eta^2\approx K_\perp^2/K_\parallel^2$ is large, this holds for some $\eta_d$ with $\eta_d/\eta=1+O(K_\parallel^2/K_\perp^2)$. Then the phase is $e^{-2\pi\I k\sqrt2}$, and for a fixed small $c_*>0$
\begin{equation}\label{s10:nonres}
  \big|e^{-2\pi\I k\sqrt2}\mp1\big|\ge\frac{c_*}{k}\qquad(k\ge1),\qquad\text{because}\quad\big|2\sqrt2\,k-\mathrm i\big|=\frac{|8k^2-\mathrm i^2|}{2\sqrt2\,k+\mathrm i}\ge\frac{1}{6k}
\end{equation}
for the integer $\mathrm i$ nearest to $2\sqrt2k$, even or odd. The loss of one power of $k$ is a loss of one power of the oscillator $\mathsf H$, hence of finitely many derivatives and weights of the profile.

\subsubsection{The schedule and the linear map of a cycle}\label{s10:sss:schedule}
We now put the pieces together. A cycle consists of the following pieces, in this order:
\begin{enumerate}
\item a dwell of duration $T_d/2$;
\item the gates of the product $\mathsf P(\varsigma)$ of Lemma~\ref{s10:lem:product};
\item the gate $e^{\I\pi\sigma_3/2}=\I\sigma_3$;
\item the gate $e^{\I\Gamma T_c\chi_s(D_{\mathsf u})/2}$;
\item a dwell of duration $T_d/2$.
\end{enumerate}
Each gate is a sequence of lenses and one plate as in Sections~\ref{s10:sss:lens} and \ref{s10:sss:plate}. All pieces are separated by collars.

For a profile $a$ and $0\le s'\le T_c$ (time since the beginning of the cycle) we define the \emph{reference state}
\begin{equation}\label{s10:reference}
  \widehat f_{\mathrm{ref}}(s')=S_\vartheta\,\mathcal U_{s'}a,\qquad\mathcal U_{s'}a:=e^{-\I s'K_\parallel^2\zeta^2}\;\mathsf W_{s'}\,\mathcal C\,\mathsf G_{s'}\,e^{-\I t_d(s')E(\mathsf H+1)}a ,
\end{equation}
where the three factors are as follows.
\begin{itemize}
\item $t_d(s')$ is the dwell time elapsed.
\item $\mathsf G_{s'}$ is the product of the gates completed so far, times the partial rotation $e^{\I\Theta(\tau)\omega\sigma}$ of the current plate. It acts on the two columns and, through $\chi_s$, on the two classes of sites.
\item $\mathsf W_{s'}$ is the composition of the lens maps $\mathsf U_\tau$ of the current gate, with the correction \eqref{s10:lenscorr} on the current lens. At the end of each gate $\mathsf W$ is a constant phase, independent of $\zeta$.
\end{itemize}
By the constructions above, $\widehat f_{\mathrm{ref}}$ solves the model equation on each piece up to the remainders recorded in Lemma~\ref{s10:lem:quartic}, \eqref{s10:platecancel} and \eqref{s10:displaced}. At the end of the cycle, by \eqref{s10:product}, \eqref{s10:pauli} and \eqref{s10:defect},
\begin{equation}\label{s10:refmap}
  \mathcal U_{T_c}=e^{\I\alpha_0}\,\mathcal C\;(-1)^{\mathfrak c}\,e^{-2\I\mathfrak c\,\varsigma^2}\,e^{-\I\Gamma T_cP_{\mathrm{as}}}\,e^{-\I T_dE\mathsf H}+O(K^{-3}),
\end{equation}
where $\mathfrak c\in\{0,1\}$ is the index of the column and $\alpha_0$ is a real constant. Indeed, on the column $\mathfrak c$ we have $\sigma_3=(-1)^{\mathfrak c}$, and the three factors combine as follows:
\[
  \begin{gathered}
  e^{-\I\varsigma^2}e^{\I\varsigma^2\sigma_3}=e^{-2\I\mathfrak c\varsigma^2},\qquad\I\sigma_3=\I(-1)^{\mathfrak c},\\
  e^{\I\Gamma T_c\chi_s/2}=e^{\I\Gamma T_c/2}e^{-\I\Gamma T_cP_{\mathrm{as}}}.
  \end{gathered}
\]
Here $e^{-\I\varsigma^2}=e^{-\I T_c K_\parallel^2\zeta^2}$ is the dispersion of the cycle, and the last identity follows from $\chi_s=1-2P_{\mathrm{as}}$.

Formula \eqref{s10:refmap} shows the purpose of each element. On the active part (first column, ground state) the linear map of a cycle is $e^{-\I\Gamma T_cP_{\mathrm{as}}}$. So there is no dispersion along the track, and there is a slow exchange between the two classes of sites:
\[
  p_j\mapsto p_j-\frac{\I\Gamma T_c}{2}(p_j-p_{1-j})+O(\Gamma^2T_c^2).
\]
On the complementary part the map is $(-1)^{\mathfrak c}e^{-\I T_dE\mathsf H}$ up to terms $O(\varsigma^2+\Gamma T_c)$. Its eigenvalues are $e^{-2\pi\I k\sqrt2}$ for $k\ge1$ in the first column and $-e^{-2\pi\I k\sqrt2}$ for $k\ge0$ in the second. By \eqref{s10:nonres} they differ from $1$ by at least $c_* /(1+k)$. The sign $(-1)^{\mathfrak c}$, produced by the gate $\I\sigma_3$, is needed for the ground state $k=0$ of the second column.

The full equation \eqref{s10:envelope} modifies this picture by the cubic term in the dwell, computed in Section~\ref{s10:sss:dwell}, and by small terms. The precise statement, proved in Section~\ref{s10:sss:picard}, is the following.

\begin{proposition}[The map of one cycle]\label{s10:prop:cycle}
Let $n'\ge1$. For every cycle, beginning at the elapsed time $s_c$, there is a smooth map $a=(p,q)\mapsto a'=(p',q')$ on profiles with $a=\widetilde O(1)$, and for every such $a$ a function $f$ on the cycle, continuous in $s$ up to negligible jumps at the ends of the pieces, such that:
\begin{enumerate}
\item[(i)] $\widehat f=S_\vartheta\mathcal Ca$ at the beginning of the cycle and $\widehat f=e^{\I\alpha_0}S_\vartheta\mathcal Ca'$ at its end, up to negligible errors;
\item[(ii)] on each piece, \eqref{s10:envelope} holds with a residual which is $\widetilde O(K^{-n'})$ after any word in the normalized letters, and $f=\widetilde O(1)$ in $L^2_{y,z}/\mathsf m$ after these words;
\item[(iii)] with $\mathcal G_j(p):=\I c|p_j|^2p_j-\frac{\I\Gamma}2(p_j-p_{1-j})$ and $\mathcal J:=(-1)^{\mathfrak c}e^{-\I T_dE\mathsf H}$,
\begin{equation}\label{s10:cyclemap}
  p'=p+T_c\big(\mathcal G(p)+\mathcal P(s_c;p,q)\big),\qquad q'=\mathcal Jq+\mathcal Q(s_c;p,q),
\end{equation}
where $\mathcal P(s_c;p,0)=\widetilde O(\eta^{1/4})$, $\mathcal Q(s_c;p,q)=\widetilde O(\eta^{1/4})$, $\mathcal P(s_c;p,q)=\widetilde O(1)$, and the same bounds hold for the derivatives of these three maps (taking only $p$-derivatives in the restricted map $\mathcal P(s_c;p,0)$) of any fixed order with respect to $(p,q)$ in directions $\widetilde O(1)$ and with respect to $s_c$.
\end{enumerate}
\end{proposition}

The factor $e^{\I\alpha_0}$ is harmless: every term of \eqref{s10:envelope} has one more factor $f$ than $\bar f$, so the equation is invariant under multiplication of $f$ by a constant phase, and the phases of the successive cycles are simply accumulated.

\subsection{The two-well system}\label{s10:ss:dimer}
If $\mathcal P$, $\mathcal Q$ and $q$ are dropped, \eqref{s10:cyclemap} is one step of length $T_c$ of the Euler scheme for the system
\begin{equation}\label{s10:dimer}
  \pa_sp_j=\I c\,|p_j|^2p_j-\frac{\I\Gamma}{2}\big(p_j-p_{1-j}\big),\qquad j=0,1,\qquad c=\frac1{2\sqrt2},
\end{equation}
for the amplitudes $p_0,p_1$ of the beam at the two classes of wells; the variables $(\ell,z)$ of the profiles are parameters. Each well has the focusing self-interaction $\I c|p|^2p$, and the two classes are coupled at the rate $\Gamma$. The system conserves $|p_0|^2+|p_1|^2$.

\emph{The symmetric state and its instability.} The pair $p_0=p_1=a\,e^{\I\Gamma s}$ is a solution if $ca^2=\Gamma$, which is the choice of $a$ in \eqref{s10:Gamma}. For $p_j=(a+(-1)^j\upsilon)e^{\I\Gamma s}$ the linearized equation is $\pa_s\upsilon=\I ca^2(2\upsilon+\bar \upsilon)-\I\Gamma \upsilon-\I\Gamma \upsilon=\I\Gamma\bar \upsilon$, that is
\[
  \pa_s\Re \upsilon=\Gamma\Im \upsilon,\qquad\pa_s\Im \upsilon=\Gamma\Re \upsilon ,
\]
with the growing solution $\upsilon=(1+\I)e^{\Gamma s}$ and the decaying one $(1-\I)e^{-\Gamma s}$. An antisymmetric perturbation of the right phase grows by the factor $e^{\Gamma/2}=K^{\theta}$ during the time $1/2$. The mechanism is the usual one: the well with the larger amplitude rotates faster, and the coupling converts the phase difference into a further transfer of mass.

\emph{The solutions which leave the symmetric state.} We do not use the linearization, but the following exact solutions.

\begin{lemma}\label{s10:lem:sep}
For $s_+\in\mathbb R$ and $\iota\in\{0,+,-\}$ let $\varkappa(s)=\iota\,e^{\Gamma(s-s_+)}$ (with $\iota=\pm1$ for the signs) and
\begin{equation}\label{s10:sep}
  p_j=a\,e^{\I\Gamma s}\big(\mathrm m_\varkappa+(-1)^j\mathrm d_\varkappa\big),\qquad\mathrm m_\varkappa=\frac{1+\I\varkappa^2}{1+\varkappa^2},\qquad\mathrm d_\varkappa=\frac{(1+\I)\varkappa}{1+\varkappa^2}.
\end{equation}
Then $(p_0,p_1)$ solves \eqref{s10:dimer}, and
\begin{equation}\label{s10:Zdef}
  |p_j|^2=a^2\big(1+(-1)^j\mathrm Z\big),\qquad\mathrm Z:=\frac{2\varkappa}{1+\varkappa^2}.
\end{equation}
\end{lemma}
\begin{proof}
$|\mathrm m|^2+|\mathrm d|^2=\big((1+\varkappa^4)+2\varkappa^2\big)/(1+\varkappa^2)^2=1$ and $2\Re(\mathrm m\bar{\mathrm d})=2\varkappa(1+\varkappa^2)/(1+\varkappa^2)^2=\mathrm Z$, which gives \eqref{s10:Zdef}. Inserting \eqref{s10:sep} into \eqref{s10:dimer}, using $ca^2=\Gamma$ and dividing by $a\Gamma e^{\I\Gamma s}$, we get for the derivative with respect to $\Gamma s$
\[
  \mathrm m'\pm\mathrm d'+\I(\mathrm m\pm\mathrm d)=\I(1\pm\mathrm Z)(\mathrm m\pm\mathrm d)\mp\I\mathrm d,
\]
that is, $\mathrm m'=\I\mathrm Z\mathrm d$ and $\mathrm d'=\I\mathrm Z\mathrm m-\I\mathrm d$.
Since $\varkappa'=\varkappa$, we have $\mathrm m'=\varkappa\,\pa_\varkappa\mathrm m=2(\I-1)\varkappa^2/(1+\varkappa^2)^2=\I\mathrm Z\mathrm d$ and $\mathrm d'=(1+\I)\varkappa(1-\varkappa^2)/(1+\varkappa^2)^2$, while $\I\mathrm Z\mathrm m-\I\mathrm d=\big(2\I\varkappa-2\varkappa^3-(\I-1)\varkappa(1+\varkappa^2)\big)/(1+\varkappa^2)^2$ is the same expression.
\end{proof}

For $\iota=0$ this is the symmetric state. For $\iota=\pm$ the solution is close to it for $s\ll s_+$, with $\mathrm d_\varkappa\approx\pm(1+\I)e^{\Gamma(s-s_+)}$ in the growing direction, and at $s=s_+$ we have $\mathrm Z=\pm1$: all the mass is in the wells of class $0$ for $\iota=+$, and in those of class $1$ for $\iota=-$. The three solutions are three \emph{nonlinear} states of the beam; their mutual distance grows from $K^{-\theta}$ to order one over the time $1/2$ if $s_+=1/2$, since $e^{-\Gamma/2}=K^{-\theta}$.

\emph{Profiles.} The beam has finite extent, so the amplitudes must depend on $(\ell,z)$. Let $\chi,\tilde\chi$ be smooth functions of $(\ell,z)$ with compact support and values in $[0,1]$, $\tilde\chi=1$ on the unit ball and $\chi=1$ near the support of $\tilde\chi$. We put $s_+:=\frac12$,
\begin{equation}\label{s10:profiles}
  \mathrm p^\iota_j(s;\ell,z):=a\,\chi\,e^{\I\Gamma\chi^2s}\big(\mathrm m_\varkappa+(-1)^j\mathrm d_\varkappa\big),\qquad\varkappa:=\iota\,\tilde\chi(\ell,z)\,\mathrm e_\Gamma(s),\qquad\mathrm e_\Gamma(s):=e^{\Gamma(s-\frac12)} .
\end{equation}
At each point $(\ell,z)$ this is an exact solution of \eqref{s10:dimer}: where $\chi=1$ it is \eqref{s10:sep} with a shifted $s_+$, and where $\chi<1$ we have $\varkappa=0$ and $p_j=a\chi e^{\I\Gamma\chi^2s}$ solves $\pa_sp=\I c|p|^2p$. Moreover $\mathrm p^\iota=\widetilde O(1)$ and $\mathrm p^\iota-\mathrm p^0=\widetilde O(\mathrm e_\Gamma)$, where from now on $\widetilde O(\mathrm e_\Gamma)$ stands for bounds by $C(\log K)^C\mathrm e_\Gamma(s)$ in every Schwartz seminorm in $(\ell,z)$ and after any number of derivatives in $s$ (each of which costs at most $\Gamma\lesssim\log K$).

\emph{Right inverses.} To correct errors we must solve the linearized equations along these three solutions. Let $\mathbb D_\iota:=\pa_s-\mathcal G'(\mathrm p^\iota)$, a real-linear operator on pairs $\upsilon=(\upsilon_0,\upsilon_1)$ of functions of $(s,\ell,z)$, $s\in I_\Gamma:=[-\Gamma^{-1},\frac12+\Gamma^{-1}]$.

\begin{lemma}\label{s10:lem:rightinv}
\emph{(i)} $\mathbb D_0$ has a right inverse which maps $\widetilde O(1)$ to $\widetilde O(1)$.
\emph{(ii)} For $\iota=\pm$, $\mathbb D_\iota$ has a right inverse which maps $\widetilde O(\mathrm e_\Gamma)$ to $\widetilde O(\mathrm e_\Gamma)$.
\emph{(iii)} Consequently, for every triple of sources with $\mathrm f^\iota=\widetilde O(1)$ and $\mathrm f^\iota-\mathrm f^0=\widetilde O(\mathrm e_\Gamma)$ there are solutions of $\mathbb D_\iota \upsilon^\iota=\mathrm f^\iota$ with $\upsilon^\iota=\widetilde O(1)$ and $\upsilon^\iota-\upsilon^0=\widetilde O(\mathrm e_\Gamma)$.
\end{lemma}
\begin{proof}
(i) Write $\upsilon_j=\tilde \upsilon_je^{\I\Gamma\chi^2s}$. Since $c|\mathrm p^0|^2=\Gamma\chi^2$, the equation $\mathbb D_0\upsilon=\mathrm f$ becomes $\pa_s\tilde \upsilon_j=\I\Gamma\chi^2(\tilde \upsilon_j+\bar{\tilde \upsilon}_j)-\frac{\I\Gamma}2(\tilde \upsilon_j-\tilde \upsilon_{1-j})+\tilde{\mathrm f}_j$. For the symmetric part $\frac12(\tilde \upsilon_0+\tilde \upsilon_1)$ and the antisymmetric part $\frac12(\tilde \upsilon_0-\tilde \upsilon_1)$, written as vectors (real part, imaginary part), the coefficient matrices are constant in $s$:
\[
  \Gamma\begin{pmatrix}0&0\\2\chi^2&0\end{pmatrix}\qquad\text{and}\qquad\Gamma\mathsf N,\quad\mathsf N=\begin{pmatrix}0&1\\2\chi^2-1&0\end{pmatrix}.
\]
\emph{The symmetric part.} The first matrix is nilpotent, so its propagator is $O(1+\Gamma|s-s'|)=\widetilde O(1)$. We take the solution which vanishes at the left end of $I_\Gamma$.

\emph{The antisymmetric part.} For the second matrix, $\mathsf N^2=(2\chi^2-1)I$. We treat two overlapping ranges of $\chi$ separately.
\begin{itemize}
\item Where $2\chi^2-1\le2\Gamma^{-2}$, the propagator over a time $\Delta s$ is
\[
  \cosh\big(\Gamma\Delta s\sqrt{2\chi^2-1}\big)+\mathsf N\,\frac{\sinh(\Gamma\Delta s\sqrt{2\chi^2-1})}{\sqrt{2\chi^2-1}} .
\]
Since $|\Delta s|\le1$, it is $O(1+\Gamma)$, and we again integrate from the left.
\item Where $2\chi^2-1\ge\Gamma^{-2}$, we split the source by the projections $\frac12(I\pm\mathsf N/\sqrt{2\chi^2-1})$ onto the eigenvectors with eigenvalues $\pm\Gamma\sqrt{2\chi^2-1}$. These projections have norm $O(\Gamma)$. We integrate the decaying component forward from the left end and the growing component backward from the right end. Then both kernels are bounded by one.
\end{itemize}
Where both ranges apply we may use either construction.

\emph{Smooth dependence on $(\ell,z)$.} It remains to choose the solution linearly and smoothly in $(\ell,z)$. The equation depends on $(\ell,z)$ only through the value $\psi=\chi(\ell,z)\in[0,1]$. For a constant $\psi\in[0,1]$, let $\mathbb D^\psi$ be $\mathbb D_0$ with $\chi$ replaced by $\psi$, and let $R_\psi$ be the right inverse of $\mathbb D^\psi$ just constructed, on bounded continuous functions of $s\in I_\Gamma$. The operator $R_\psi$ is linear, and $\|R_\psi\|\le C\Gamma$, because the projections have norm $O(\Gamma)$, the kernels are bounded and $|I_\Gamma|\le1$. However $R_\psi$ need not depend smoothly on $\psi$, so we smooth it.

The coefficients of $\mathbb D^\psi$ depend on $\psi$ through $\Gamma \psi^2$ and the phase $e^{2\I\Gamma \psi^2s}$. Hence $\mathbb D^\psi-\mathbb D^{\psi'}$ is a multiplication operator of norm at most $C\Gamma^2|\psi-\psi'|$. We fix an integer $L\ge2C^2\Gamma^3$ and the points $\psi_k=k/L$, $0\le k\le L$. For $|\psi-\psi_k|\le1/L$ the operator $A=(\mathbb D^\psi-\mathbb D^{\psi_k})R_{\psi_k}$ has norm at most
\[
  C\Gamma^2\cdot\frac1L\cdot C\Gamma\le\frac12 ,
\]
and $\mathbb D^xR_{\psi_k}=1+A$. Hence
\[
  R^{(k)}_\psi:=R_{\psi_k}(1+A)^{-1}
\]
is a right inverse of $\mathbb D^\psi$ of norm at most $2C\Gamma$. It is real-analytic in $\psi$, with $m$-th derivative bounded by $C_m\Gamma^{4m+1}$. Let $\phi_k$ be a smooth partition of unity on $[0,1]$ with $\phi_k$ supported in $|\psi-\psi_k|\le1/L$ and $|\phi_k^{(m)}|\lesssim_mL^m$. We put $R_\psi:=\sum_k\phi_k(\psi)R^{(k)}_\psi$. All terms are right inverses of the same operator $\mathbb D^\psi$ and the weights add up to one, so $\mathbb D^xR_\psi=1$. Finally we take $\upsilon(\ell,z,\cdot):=R_{\chi(\ell,z)}\mathrm f(\ell,z,\cdot)$. It is linear in $\mathrm f$ and smooth in $(\ell,z)$, and by the chain rule each derivative in $(\ell,z)$ costs a power of $\Gamma$.

(ii) We take the solution vanishing at the left end. The part of $\mathcal G'(\mathrm p)$ which is complex-linear, $\upsilon_j\mapsto2\I c|\mathrm p_j|^2\upsilon_j-\frac{\I\Gamma}2(\upsilon_j-\upsilon_{1-j})$, is skew-adjoint, and the conjugate-linear part $\upsilon_j\mapsto\I c\,\mathrm p_j^2\bar \upsilon_j$ has norm $c\max_j|\mathrm p_j|^2\le\Gamma(1+|\mathrm Z|)$ by \eqref{s10:Zdef}. Hence
\[
  \pa_s|\upsilon|\le\Gamma(1+|\mathrm Z|)|\upsilon|+|\mathrm f|,\qquad\int_{I_\Gamma}\Gamma|\mathrm Z|\,ds\le\int_0^\infty\frac{2\,d|\varkappa|}{1+|\varkappa|^2}=\pi ,
\]
so the propagator from $s'$ to $s\ge s'$ is bounded by $e^{\pi}e^{\Gamma(s-s')}=e^\pi\,\mathrm e_\Gamma(s)/\mathrm e_\Gamma(s')$, and a source bounded by $\mathrm e_\Gamma(s')$ gives a solution bounded by $e^\pi|I_\Gamma|\,\mathrm e_\Gamma(s)$. Derivatives in $(\ell,z)$ are estimated by differentiating the equation.

(iii) We solve $\mathbb D_0\upsilon^0=\mathrm f^0$ by (i). Then we solve $\mathbb D_\iota(\upsilon^\iota-\upsilon^0)=\mathrm f^\iota-\mathrm f^0+(\mathcal G'(\mathrm p^\iota)-\mathcal G'(\mathrm p^0))\upsilon^0$ by (ii); the right side is $\widetilde O(\mathrm e_\Gamma)$ because $\mathrm p^\iota-\mathrm p^0$ is.
\end{proof}

Two points of this lemma deserve a comment. In (i) the growing mode is integrated from the right. This is a choice of the solution, and it is legitimate because the symmetric train is not required to have a prescribed initial state: it is one bounded solution near the symmetric state. In (iii) the two signed solutions are constructed as the symmetric one plus a difference whose equation has no source of size one, only sources proportional to the difference itself. Therefore the amplification $K^\theta$ acts on the prescribed initial asymmetry, of size $K^{-\theta}$, and never on the errors of size $\eta^{1/4}$ of the map of a cycle.

\subsection{Arbitrary accuracy}\label{s10:ss:accuracy}
So far the beam is described to leading order. The stability estimate of Corollary~\ref{s4:cor:stab} loses a power of $K$ whose exponent is determined by $a_0$, so the residual must be smaller than an arbitrary fixed power of $K$, and no approximation which is small only by a fixed power may be left uncorrected. We proceed in four steps: an iteration inside one cycle, which proves Proposition~\ref{s10:prop:cycle}; an iteration across the cycles, which uses the right inverses of Lemma~\ref{s10:lem:rightinv}; the smoothing of the joins; and the treatment of the zero harmonic $f_0$.

\subsubsection{Nonlinear terms on optical pieces}\label{s10:sss:nonlin}
On the optical pieces the beam is compressed across the track, down to the width $\mathsf S^{-1}$, and is large: for a comb $\mathrm g$ with $N_2(\mathrm g)\lesssim1$ and an uncorrected lens map $\mathsf W$, the bound \eqref{s10:lensbounds} and the Sobolev inequality in one dimension give only
\begin{equation}\label{s10:sup}
  \|\mathsf W\mathrm g\|_{L^\infty_Y}\lesssim\|\mathsf W\mathrm g\|_{L^2}^{1/2}\|D_Y\mathsf W\mathrm g\|_{L^2}^{1/2}\lesssim\mathsf m\sqrt{\mathsf S}\le K^{0.16} .
\end{equation}
The cubic term is therefore not small pointwise. It is small after integration over the piece, by the Strichartz estimate.

\begin{lemma}[Products on an optical piece]\label{s10:lem:nonlin}
Let $I$ be the time interval of a lens or a plate, $|I|\lesssim\mathsf a^{-1}$, and let $\mathsf W_s$, $s\in I$, denote here only the metaplectic part of \eqref{s10:reference}, omitting the polynomial correction \eqref{s10:lenscorr}. Let $\mathrm g_1,\dots,\mathrm g_{2k+1}$, $k\ge1$, be functions of $(s,Y,z)$ with $\sup_IN_j(\mathrm g_i)+\int_IN_j(\pa_s\mathrm g_i)ds\le1$ for all $j$ up to some order. Then
\begin{equation}\label{s10:nonlin}
  \int_IN_j\Big(\mathsf W_s^*\Big[\prod_{i\le k+1}\mathsf W_s\mathrm g_i\prod_{i>k+1}\overline{\mathsf W_s\mathrm g_i}\Big]\Big)ds\lesssim(\log K)^C\,\mathsf a^{-1/2}\,\mathsf m^2\,(\mathsf m^2\mathsf S)^{k-1}.
\end{equation}
The same holds for normalized transverse and longitudinal position or derivative letters on the factors or the product, and for nested primitives in $z$ of sub-products with at least one factor outside all primitives. For normalized $s$ derivatives require the same variation bounds on the differentiated inputs after removing the scalar phases as below.
\end{lemma}
By \eqref{s10:exp3}, the right side is $T_cK^{-0.086}(K^{0.32})^{k-1}$: with the coefficient sizes \eqref{s10:coefsize} every nonlinear term on an optical piece is, after integration, smaller than $T_c\eta^{1/4}$ by a power of $K$, even after summation over the $O(\log K)$ pieces of a cycle.
\begin{proof}
There are three points.

\emph{Covariance.} Let $\mathcal X=\mathrm k_1Y+\mathrm k_2D_Y$ with real $\mathrm k_1,\mathrm k_2$. For any functions $\mathrm v_i$,
\[
  \mathcal X\Big[\prod_{i\le k+1}\mathrm v_i\prod_{i>k+1}\bar{\mathrm v}_i\Big]=\sum_{i\le k+1}\big[\ldots(\mathcal X\mathrm v_i)\ldots\big]-\sum_{i>k+1}\big[\ldots\overline{(\mathcal X\mathrm v_i)}\ldots\big] :
\]
for $D_Y$ this is the Leibniz rule with $D_Y\bar{\mathrm v}=-\overline{D_Y\mathrm v}$, and for $Y$ it holds because there is one more unconjugated factor than conjugated ones. Since $\mathsf W_s^*\mathcal X\mathsf W_s$ is again a real combination of $Y$ and $D_Y$, by \eqref{s10:metaplectic}, each letter $\eta^{1/2}\mathsf u$, $\eta D_{\mathsf u}$ applied to the left side of \eqref{s10:nonlin} becomes a sum of the same expressions with a letter applied to one of the $\mathrm g_i$. The same is true for the two difference letters of \eqref{s10:letters}: $e^{2\pi\I\mathsf u}$ and $T_4$ are a modulation and a translation, $\mathsf W_s$ conjugates them to products of a modulation, a translation and a constant of modulus one, and a common modulation or translation of all factors acts on the product as on a single factor, again because of the one net unconjugated factor; the differences telescope. The letters in $z$ are distributed by the ordinary Leibniz rule. Hence it suffices to bound the $L^2$ norm of the product, with words applied to the factors.

\emph{Strichartz on a lens.} Let $I$ be a lens. For $\mathrm g$ independent of $s$, $\|\mathsf W_s\mathrm g\|_{L^4_s(I;L^\infty_Y)}\lesssim\|\mathrm g\|_{L^2_Y}$. This estimate is false on a plate, where $\mathsf W_s$ is a fixed unitary map up to phases and a fixed state may be as concentrated as we like; plates are treated after the H\"older step without it. On the lens, in the variables $(\tau,\mathsf q)$, let $\mathrm w(\tau)$ solve $\mathrm w''+4\kappa\mathrm w=0$, $\mathrm w=1$, $\mathrm w'=0$ at the initial time, and let $\mathrm t(\tau)$ be a primitive of $\mathrm w^{-2}$. Then the solution of $\I\pa_\tau\mathrm v=(D_{\mathsf q}^2+\kappa\mathsf q^2)\mathrm v$ with initial value $\mathrm v_0$ is
\[
  \mathrm v(\tau,\mathsf q)=\mathrm w^{-1/2}\,e^{\I\mathrm w'\mathsf q^2/(4\mathrm w)}\,\big(e^{-\I\mathrm tD^2}\mathrm v_0\big)(\mathsf q/\mathrm w),
\]
as one checks by differentiation (the coefficient of $\mathsf q^2$ uses $(\mathrm w'/4\mathrm w)'=-\kappa-4(\mathrm w'/4\mathrm w)^2$). On a time interval on which $\frac12\le\mathrm w\le2$ this gives
\[
  \int\|\mathrm v\|^4_{L^\infty}d\tau=\int\mathrm w^{-2}\big\|e^{-\I\mathrm tD^2}\mathrm v_0\big\|^4_{L^\infty}d\tau=\int\big\|e^{-\I\mathrm tD^2}\mathrm v_0\big\|_{L^\infty}^4d\mathrm t\lesssim\|\mathrm v_0\|^4_{L^2}
\]
by the Strichartz estimate $L^2\to L^4_{\mathrm t}L^\infty$ of the free Schr\"odinger equation on the line; boundedly many such intervals cover the lens, and the estimate is invariant under the rescaling to $(s,Y)$. The free bound follows by duality from the kernel bound $C|\mathrm t|^{-1/2}$ and fractional integration $L^{4/3}\to L^4$. Treat \eqref{s10:lenscorr} on the input by expanding into fixed words with bounded scalar coefficients. For $\mathrm g$ depending on $s$ write $\mathrm g(s)=\mathrm g(s_0)+\int\pa_s\mathrm g$ and use Minkowski's inequality.

\emph{H\"older.} On a lens, one factor is estimated in $L^\infty_sL^2_Y$, by $\mathsf m$ (unitarity); two factors in $L^4_sL^\infty_Y$, by $\mathsf m$ each; the remaining $2k-2$ in $L^\infty$, by $\mathsf m\sqrt{\mathsf S}$ each, see \eqref{s10:sup}; and the Cauchy--Schwarz inequality in $s$ gives $|I|^{1/2}=\mathsf a^{-1/2}$. With the normalization $\mathsf m^{-1}$ of $N_j$ this is \eqref{s10:nonlin}. On a plate no integrability in time is needed. There the state is magnified, $D_Y=O((R\eta)^{-1})$, so \eqref{s10:sup} improves to $\|\mathsf W_s\mathrm g\|_{L^\infty_Y}\lesssim(R\eta)^{-1/2}\mathsf mN_2(\mathrm g)$ at every $s\in I$. The plate phase $e^{\I\Theta\omega\sigma}$ does not change this bound, since it is a sum of two unimodular factors $e^{\pm\I\Theta\omega}$ times the projections onto the columns. We estimate one factor in $L^2_Y$ and the other $2k$ factors in $L^\infty_Y$ at each $s$, and integrate over $|I|\lesssim\mathsf a^{-1}$. With the normalization $\mathsf m^{-1}$ this gives the bound $\mathsf a^{-1}(\mathsf m^2/(R\eta))^k$ on a plate. Its ratio to the right side of \eqref{s10:nonlin} is $\mathsf a^{-1/2}(R\eta)^{-k}\mathsf S^{1-k}$, which is at most one, because $R\eta\ge1$, $R\eta\mathsf S\ge1$ and $\mathsf a^{-1/2}=(R/(\eta\mathsf S))^{1/2}\le R\eta$ by $R\mathsf S\eta^3\ge1$. The variable $z$ is handled by the Sobolev inequality in $z$; primitives $\mathcal A$ of rapidly decaying functions are bounded, and decay for $z\to+\infty$. The dilation $S_\vartheta$ in \eqref{s10:reference} is treated by its Taylor expansion in $\log\vartheta=O(K_\parallel\eta^{-1/4}/K)$: its generator $\frac12(YD_Y+D_YY)$ is of size $(R/\eta)\mathsf S$, and $(K_\parallel/K)\eta^{-1/4}(R/\eta)\mathsf S\le K^{-3\nu/2}$, so each term of the expansion gains $K^{-3\nu/2}$. The remainder after $n$ terms is estimated crudely, with a loss $K^{C_j}$ which does not depend on $n$; this is the first place where a power of $K$ is lost, and it is compensated by taking $n$ large. Indeed conjugate the generator through the metaplectic map first. It becomes a quadratic word in the input letters with coefficients bounded by $(R/\eta)\mathsf S$. Pull scalar coefficients outside the multilinear estimate before using variation of the input words. For the integral Taylor remainder bound the two difference letters by $2/\eta,2/\sqrt\eta$, and conjugate position and momentum through the intermediate dilations by their linear matrices, whose entries and inverses cost fixed powers of $K$. Only the fixed output letters pay these powers. The degree $n$ term still gains $K^{-3\nu n/2}$ against higher input orders. This applies to both signs of the dilation. For nested primitives move $z$ derivatives inside the integral by translation or remove the integral by its endpoint. Polynomial growth from inner primitives at negative $z$ is absorbed by extra weights on the exterior factor. Transverse covariance applies before integrating since all factors have the same transverse evaluation point.
\end{proof}

\subsubsection{Iteration inside a cycle}\label{s10:sss:picard}
\begin{proof}[Proof of Proposition~\ref{s10:prop:cycle}]
We look for the solution in the form $\widehat f(s')=S_\vartheta\,\mathcal U_{s'}b(s')$ with the reference operator \eqref{s10:reference} and a profile $b(s')$ which varies slowly, $b(0)=a$. Inserting this into \eqref{s10:envelope}, using \eqref{s10:Lhat}, and pulling back the residual by $\vartheta^{-1}S_\vartheta^{-1}$ followed by the reverse \emph{uncorrected} reference (use $\mathcal C^\natural$ at the comb step), the equation takes the form
\begin{equation}\label{s10:beq}
  D_sb+\mathfrak F(b)=0 ,
\end{equation}
where $\mathfrak F$ consists of all terms which the reference state does not solve. We measure functions of $s'\in[0,T_c]$ with values in profiles by
\[
  \|\mathrm g\|_{\mathcal I}:=\sum_{i\le j}\int_0^{T_c}\big|(\Omega^{-1}\pa_s)^i\mathrm g\big|_j\,ds',\qquad\|b\|_{\mathcal V}:=\sup_{s'}|b|_j+\|\pa_sb\|_{\mathcal I},
\]
for Schwartz seminorms $|\cdot|_j$ of any fixed order $j$ (which we do not write), the derivatives being taken on the open pieces. The claim is that for $b,\tilde b=\widetilde O(1)$ in $\mathcal V$,
\begin{equation}\label{s10:Fbound}
  \|\mathfrak F(b)\|_{\mathcal I}\lesssim_{\log}T_c+\eta^{1/4}\|\pa_sb\|_{\mathcal I},\qquad\|\mathfrak F(b)-\mathfrak F(\tilde b)\|_{\mathcal I}\lesssim_{\log}T_c\|b-\tilde b\|_{\mathcal V}+\eta^{1/4}\|\pa_s(b-\tilde b)\|_{\mathcal I},
\end{equation}
with a loss of finitely many orders $j$, and that every contribution to $\mathfrak F$ except the cubic term on the dwell carries an additional factor $\eta^{1/4}$. Table~\ref{s10:tab:F} lists the contributions.

\begin{table}[ht]
\caption{The terms of $\mathfrak F(b)$, integrated over one cycle; the target is $T_c\eta^{1/4}$.}\label{s10:tab:F}
\begin{tabular}{lll}
\toprule
term & integrated size & source\\
\midrule
$\mathcal R$ of \eqref{s10:Lhat} & $T_cK^{-2/5}+K^{-2}K_\perp^2\eta^{-4}$ & after \eqref{s10:Lhat}\\
lenses & $(\log K)\big(\hbar\mathsf r^2+(\hbar\mathsf r^4)^{\mathsf d+1}\big)$ & Lemma~\ref{s10:lem:quartic}\\
plates & $\mathsf a^{-1}K^{-2/5}\eta^{-2}$ & \eqref{s10:platecancel}\\
$D_s^2/(4\vartheta K^2)$, dwell & $T_c(E+K_\parallel^2)^2K^{-2}$ & $D_s=O(E+K_\parallel^2)$\\
displaced wells & $T_cK^{-0.2}$ & \eqref{s10:displaced}\\
transitions of $\chi_d$ & $K^{-0.99}K_\perp^2\eta^{-4}$ & wells of reduced depth\\
dilation $S_\vartheta$, dwell & $T_c(K_\parallel/K)\eta^{-2}$ & Taylor expansion\\
linear terms of $\mathcal E$ & $T_c\eta^{1/4}$ & \eqref{s10:coefsize}\\
degree $2k+1$, optical & $T_cK^{-0.086}\log K$ & Lemma~\ref{s10:lem:nonlin}, \eqref{s10:coefsize}\\
$\mathcal E$, degree $2k+1$, dwell & $T_c\eta^{1/4}$ & \eqref{s10:coefsize}\\
cubic term on the dwell & $T_c$ & Section~\ref{s10:sss:dwell}\\
derivatives on $b$ & $\big(\hbar\mathsf r^4+\Omega K^{-2}+K_\parallel/K\big)\|\pa_sb\|_{\mathcal I}$ & $D_s^2$, \eqref{s10:lenscorr}\\
\bottomrule
\end{tabular}
\end{table}

Each row except the last three is $T_c\eta^{1/4}$ or smaller: for the sixth row, $K^{-0.99}K_\perp^2\eta^{-4}\le K^{-0.41}\eta^{-4}$ because $2\alpha_\perp<0.58$; for the second, $(\hbar\mathsf r^4)^{\mathsf d+1}\le K^{-2\nu(\mathsf d+1)}\le K^{-160}$. The bounds are bounds in $\mathcal I$, with the derivatives $\Omega^{-1}\pa_s$: by \eqref{s10:exp2} the generators of all reference operators are $O(\Omega)$ on the states under consideration ($\mathsf a\mathsf r^2$ on lenses, $\mathsf a|\Lambda|\le\Omega$ on plates, $E+K_\parallel^2$ on the dwell), so each such derivative of a coefficient or of a reference operator is a bounded operation. On the dwell the products are products of profiles tooth by tooth, bounded on Schwartz functions; on the optical pieces Lemma~\ref{s10:lem:nonlin} applies, after removing scalar phases.

More precisely, the coefficient of $D_sb$ after the reverse operation is the identity modulo negligible errors, the longitudinal multiplier error in $\mathcal R$, and the additional polynomial from \eqref{s10:lenscorr}, of size $O(\hbar\mathsf r^4)$ on the word norms. Keep the latter two in $\mathfrak F$. No inverse of a polynomial in unbounded operators is needed. On plates the undilated periodic factors are either multiplication by a smooth function of period two in $\mathsf u$, or sums of integer translations with rapidly decaying coefficients. Translations commute with difference letters and shifting the position weight costs at most $\eta^{1/2}|l|$ for translation by $l$. For multiplication, $T_4$ commutes and ordinary differentiation costs bounded derivatives. Dwell coefficients act tooth by tooth by evaluation at $\eta_d\mathsf y$ modulo one. Apply the dilation and its inverse on either side by the preceding Taylor argument. On dwells their departure from identity costs $O((K_\parallel/K)\eta^{-1/4}/(\eta\sqrt\eta))$. On each optical interval the correction, normalized generators, positions and derivatives are sums of fixed words with bounded scalar coefficients. After scalar phase removal the input words have bounded variation up to logarithms. Indeed a normalized derivative $(\Omega^{-1}\pa_s)^j b$ for $j\ge1$ has variation bounded by $\|\pa_s b\|_{\mathcal I}$ with extra indices and its supremum obeys the same estimate by averaging on an interval of length $\Omega^{-1}$. Every piece has at least this length. For differentiated outputs differentiate the adjoint before applying the estimate, using its quadratic generator in normalized letters. Thus resynthesis recovers the physical residual up to negligible tails by Lemma~\ref{s10:lem:combs}.

Now iterate: $b_0\equiv a$ and
\[
  b_{n+1}(s')=a-\I\int_0^{s'}\mathfrak F(b_n)\,ds'' .
\]
The primitive maps $\mathcal I$ to $\mathcal V$ with norm at most two, so by \eqref{s10:Fbound} and induction $\|b_{n+1}-b_n\|_{\mathcal V}\lesssim_{\log}T_c\eta^{n/4}$: indeed $\|b_1-b_0\|_{\mathcal V}\lesssim T_c$, and $\|\pa_s(b_{n+1}-b_n)\|_{\mathcal I}\lesssim(T_c+\eta^{1/4})\|b_n-b_{n-1}\|_{\mathcal V}$. Each step loses finitely many orders of the seminorms; no convergence is claimed, and none is needed. After $n$ steps the residual of \eqref{s10:beq} is $\widetilde O(T_c\eta^{n/4})$ in $\mathcal I$, hence $\widetilde O(\Omega T_c\eta^{n/4})$ pointwise in $s'$; this is the second place where a power of $K$ is lost. Hence $n=n(n')$ steps give (ii). We define $a'$ by $\mathcal U_{T_c}b_n(T_c)=e^{\I\alpha_0}\mathcal Ca'$, with the \emph{actual} operator $\mathcal U_{T_c}$, including the defect $O(K^{-3})$ of \eqref{s10:refmap}. This gives (i).

For (iii): by \eqref{s10:refmap}, on the complementary part $q'=\mathcal Jq+\widetilde O(\varsigma^2+\Gamma T_c+T_c+K^{-3})$, and $\varsigma^2=\eta^2\zeta^2\le\eta^{3/2}$ on the profiles; this is the bound for $\mathcal Q$. On the active part the linear map is $1-\I\Gamma T_cP_{\mathrm{as}}+O(\Gamma^2T_c^2)$, and $b_n(T_c)-a=-\I\int_0^{T_c}\mathfrak F(a)+\widetilde O(T_c\eta^{1/4})$. If $q=0$, all terms of $\mathfrak F(a)$ except the dwell cubic contribute $\widetilde O(T_c\eta^{1/4})$. During the dwell the state is $p_j(\ell,z)e^{-\mathsf y^2/2}$ in the first column up to $\widetilde O(\eta^2+\Gamma T_c)$, so by the computation of Section~\ref{s10:sss:dwell} the dwell cubic contributes $\I cT_d|p_j|^2p_j$ to the ground state; and $T_d=T_c(1+O(K^{-\nu/2}))$ by \eqref{s10:To}. This is $p'=p+T_c(\mathcal G(p)+\widetilde O(\eta^{1/4}))$. For $q\ne0$ the same argument gives $\mathcal P=\widetilde O(1)$. The derivatives with respect to $(p,q)$ and $s_c$ satisfy the same bounds, because $\mathfrak F$ is a finite sum of multilinear expressions, and its coefficients are identical on corresponding pieces of every cycle. Taking $d_P$ at the same relative point cancels the accumulated clock offset, the two half dwells use the adjacent boundary, and the helical phases have canceled. The truncated local maps can thus be taken independent of $s_c$.
\end{proof}

\subsubsection{Iteration across the cycles}\label{s10:sss:newton}
The train consists of $\mathrm N$ cycles, where $\mathrm N$ is the integer nearest to $1/(2T_c)$. The cycle number $\mathrm i$ begins at the elapsed time $s=\mathrm iT_c$. We need three sequences of profiles $a^\iota(\mathrm iT_c)$, each mapped to the next by \eqref{s10:cyclemap}. Composing $\mathrm N\approx K^{2/5}$ maps, each known up to an error, would accumulate the errors and the losses of derivatives. Instead we construct the profiles as smooth functions of the continuous variable $s$ which satisfy the relation between $s$ and $s+T_c$ for all $s$ at once.

\begin{proposition}\label{s10:prop:family}
For every $n'$ there are three smooth families of profiles $a^\iota(s)=(p^\iota(s),q^\iota(s))$, $s\in[-\frac1{2\Gamma},\frac12+\frac1{2\Gamma}]$, such that
\begin{equation}\label{s10:family}
\begin{aligned}
  &p^\iota-\mathrm p^\iota=\widetilde O(\eta^{1/4}),&&q^\iota=\widetilde O(\eta^{1/4}),\\
  &(p^\iota-\mathrm p^\iota)-(p^0-\mathrm p^0)=\widetilde O(\mathrm e_\Gamma\eta^{1/4}),&&q^\iota-q^0=\widetilde O(\mathrm e_\Gamma\eta^{1/4}),
\end{aligned}
\end{equation}
and $a^\iota(s+T_c)$ differs from the image of $a^\iota(s)$ under the map \eqref{s10:cyclemap} with $s_c=s$ by $\widetilde O(K^{-n'})$.
\end{proposition}
\begin{proof}
We call a triple $\mathcal O(\mathrm k)$ if its members are $\widetilde O(\mathrm k)$ and their differences from the member $\iota=0$ are $\widetilde O(\mathrm k\,\mathrm e_\Gamma)$. Products of such triples are of the same kind, and by the mean value theorem $\mathcal P,\mathcal Q$ map $\mathcal O(1)$ triples to triples with the bounds of Proposition~\ref{s10:prop:cycle}(iii) in this sense. For a triple $(p,q)$ define the two defects
\[
  \mathfrak d_1:=\frac{p(s+T_c)-p(s)}{T_c}-\mathcal G(p)-\mathcal P(s;p,q),\qquad\mathfrak d_2:=q(s+T_c)-\mathcal Jq-\mathcal Q(s;p,q).
\]
For the starting triple $(p,q)=(\mathrm p^\iota,0)$ of \eqref{s10:profiles}, Taylor's formula and $\pa_s\mathrm p=\mathcal G(\mathrm p)$ give $\mathfrak d_1=\mathcal O(T_c\Gamma^2+\eta^{1/4})$, $\mathfrak d_2=\mathcal O(\eta^{1/4})$. Suppose that $\mathfrak d_1,\mathfrak d_2=\mathcal O(\eta^{n/4})$ for some $n\ge1$, with $p-\mathrm p,q=\mathcal O(\eta^{1/4})$.

First replace $q$ by $q+\tilde q$ with $\tilde q:=-(1-\mathcal J)^{-1}\mathfrak d_2$. The operator $1-\mathcal J$ is invertible on the complementary profiles, with the loss of one power of $\mathsf H$, by \eqref{s10:nonres} and the remark after \eqref{s10:refmap}; so $\tilde q=\mathcal O(\eta^{n/4})$. The new second defect is $\mathfrak d_2+\tilde q(s+T_c)-\mathcal J\tilde q-(\mathcal Q(q+\tilde q)-\mathcal Q(q))=(\tilde q(s+T_c)-\tilde q(s))+\mathcal O(\eta^{(n+1)/4})=\mathcal O(\eta^{(n+1)/4})$, since $\tilde q$ is smooth in $s$ with derivatives costing $\Gamma$ and the derivative of $\mathcal Q$ is $\widetilde O(\eta^{1/4})$. The first defect becomes $\tilde{\mathfrak d}_1=\mathfrak d_1-\mathcal P(p,q+\tilde q)+\mathcal P(p,q)=\mathcal O(\eta^{n/4})$.

Then replace $p$ by $p+\upsilon$, where $\mathbb D_\iota \upsilon^\iota=-\tilde{\mathfrak d}^\iota_1$ is solved by Lemma~\ref{s10:lem:rightinv}(iii); $\upsilon=\mathcal O(\eta^{n/4})$. The first defect changes by
\begin{align*}
  &\frac{\upsilon(s+T_c)-\upsilon(s)}{T_c}-\big(\mathcal G(p+\upsilon)-\mathcal G(p)\big)-\big(\mathcal P(p+\upsilon,q+\tilde q)-\mathcal P(p,q+\tilde q)\big)\\
  &\qquad=\pa_s\upsilon-\mathcal G'(\mathrm p)\upsilon+\mathcal O(\eta^{(n+1)/4}) :
\end{align*}
the difference quotient differs from $\pa_s\upsilon$ by $O(T_c\sup_{[s,s+T_c]}|\pa_s^2\upsilon|)$; $\mathcal G'(p)-\mathcal G'(\mathrm p)=\mathcal O(\eta^{1/4})$ and $\mathcal G$ is cubic; and the derivative of $\mathcal P$ in $p$ at $q=0$ is $\widetilde O(\eta^{1/4})$, while $q+\tilde q=\mathcal O(\eta^{1/4})$. So the new first defect is $\mathcal O(\eta^{(n+1)/4})$, and the second changes by the derivative of $\mathcal Q$ applied to $\upsilon$, again $\mathcal O(\eta^{(n+1)/4})$. Each step shortens the interval of definition by $T_c$ on the right, which is harmless since $nT_c\ll\Gamma^{-1}$. After $n$ steps with $n\nu/80>n'+1$ the defects are $\widetilde O(K^{-n'-1})$. Use the right inverses on the current shortened interval, moving the right endpoint of the backward integral with it. All bounds are uniform for these intervals.
\end{proof}

The triples keep the factor $\mathrm e_\Gamma$ on their differences throughout. At $s=0$ this factor is $K^{-\theta}$: the three trains enter with profiles which differ by $\widetilde O(K^{-\theta})$, the leading part of the difference being that of the explicit solutions \eqref{s10:profiles}. At $s=\frac12$ the difference is of order one.

\emph{Why no error accumulates.} The construction never composes the maps of the cycles. The families $a^\iota(s)$ are defined for all $s$, with bounds independent of the number of cycles, and each cycle is then solved once, by Proposition~\ref{s10:prop:cycle}, with the initial profile $a^\iota(\mathrm iT_c)$. The value at the end of the cycle differs from $a^\iota((\mathrm i+1)T_c)$ by $\widetilde O(K^{-n'})$. This is a jump of the profile at the boundary between two cycles, which is removed in the next step; it is not propagated. Likewise every error met so far is of one of three kinds: negligible (tails of Gaussians and of Schwartz functions against a positive power of $K$); small by a power of $K$ and removed by a finite iteration (harmonics, lens correction, the two iterations above); or part of the definition of the map of a cycle (the defect \eqref{s10:defect}, the mismatch $\vartheta\Lambda-\omega$ of the plates).

\subsubsection{Joins}\label{s10:sss:joins}
The function $f^\iota$ obtained by solving the successive cycles has jumps: negligible ones between the pieces of a cycle, and jumps $\widetilde O(K^{-n'})$ between two cycles. A jump between two cycles has three parts: the error of Proposition~\ref{s10:prop:cycle}(i) at the end of the first cycle, the same error at the beginning of the second, and the comb image $S_\vartheta\mathcal C$ of the difference between the output $a'$ of the first cycle and $a^\iota((\mathrm i+1)T_c)$. The last difference is $\widetilde O(K^{-n'})$ by Proposition~\ref{s10:prop:family}, and the comb map is bounded in all the norms $N_j$ by Lemma~\ref{s10:lem:combs}. None of the three parts is carried into the next cycle. Its derivatives in $s$ may jump as well, and \eqref{s10:envelope} contains $D_s^2$. Every join lies in a collar, where the guide vanishes and \eqref{s10:envelope} is the equation of the first harmonic of \eqref{s4:graph} on the plane,
\[
  D_sf=-\Big(D_y^2+K_\parallel^2D_z^2+\frac{K_\parallel}KD_zD_s+\frac{D_s^2}{4K^2}\Big)f+(\text{terms of degree}\ge3),
\]
valid on both sides up to $\widetilde O(K^{-n'})$. Let $[\,\cdot\,]$ denote the jump at a join. Applying $(\Omega^{-1}\pa_s)^j$, dividing by $\Omega$ and taking the jump we get, with $\mathsf S^2/\Omega\le K^{-\nu}$, $K_\parallel^2/\Omega+K_\parallel/K+\Omega/K^2\lesssim K^{-4/5}$ and the bound \eqref{s10:sup} for the nonlinear terms,
\[
  \big\|\big[(\Omega^{-1}\pa_s)^{j+1}f\big]\big\|\lesssim_{\log}K^{-\nu}\max_{i\le j+2}\big\|\big[(\Omega^{-1}\pa_s)^if\big]\big\|'+K^{-n'} ,
\]
where the norm on the right is of higher order in the normalized transverse letters. Starting from $\|[f]\|\lesssim K^{-n'}$ and using this inequality finitely many times (the derivatives themselves are $\widetilde O(1)$ on each side), all jumps $[(\Omega^{-1}\pa_s)^jf]$ are $\widetilde O(K^{-n'})$. We remove them by a correction on one side of the join. If the other piece is a dwell, the correction is placed on the optical piece, because it is estimated in the optical letters. The correction is the function $-\sum_j\rho_2(\ell_j\Omega(s-s_b))\,[(\Omega^{-1}\pa_s)^jf]\,(\Omega(s-s_b))^j/j!$, with a cutoff $\rho_2$ and a sequence $\ell_j\to\infty$ growing so fast that the series converges with all derivatives (Borel's construction). The correction is $\widetilde O(K^{-n'+1})$ in all norms and is supported in the collar, where no other harmonic and no coefficient of the guide is present.

At the two ends of the train the envelope is continued into a further half collar of length $cK^{0.01}$ in $x$ (duration $K^{-0.99}$ in $s$). Let $s_b$ be an end and write the flat equation above as $D_sf=\mathcal F(f)$. Starting from the constant $q_0=f(s_b)$, put
\[
  q_{i+1}(s)=f(s_b)+\I\int_{s_b}^s\mathcal F(q_i)\,ds',
\]
where the $D_s$ inside $\mathcal F$ acts on the previous iterate. Each $q_i$ is a polynomial in $s-s_b$ whose coefficients are profiles of the flat collar. Over the duration $K^{-0.99}$ each step gains $K^{-0.99}(K_\perp^2\eta^{-2}+K_\parallel^2)\le K^{-0.3}$, so for $d$ large depending on $n'$ the polynomial $q_d$ solves the flat equation up to $\widetilde O(K^{-n'})$. Its value at $s_b$ is $f(s_b)$, but its higher jets need not be those of $f$. Both $q_d$ and $f$ solve the same flat equation up to $\widetilde O(K^{-n'})$ near $s_b$, so the jump recursion above, applied to $f$ and $q_d$, shows that all normalized jets of $q_d-f$ at $s_b$ are $\widetilde O(K^{-n'})$. We then join $f$ and $q_d$ at $s_b$ by the same Borel correction, placed on the side of $q_d$. The continued envelope is smooth across the ends of the train.

We now fix the norms and cutoffs used in these steps. In the jump recursion take $L^2_{y,z}/\mathsf m$ with the normalized transverse letters at scales $(\mathsf S^{-1},\eta/R)$ at all joins, also using the dwell scales $(\eta/K_\perp,\eta^{1/2}K_\perp)$ at the cycle boundaries and train ends. The weight can always be put on the differing factor and the commutators of the paired letters are bounded. For the Borel sum choose $\rho_2=1$ near zero. Use a fixed cutoff for the value jump. At jet order $j\ge1$ make every seminorm of order at most $j/2$ of the summand at most $2^{-j}K^{-n'+1}$ by increasing $\ell_j$, since $l$ normalized derivatives cost $O_{j,l}(\ell_j^{l-j})$. For each fixed output order the finitely many low $j$ can use fixed $\ell_j$ for all sufficiently large $K$ by the jump bound up to logarithms. Supports can be made disjoint for different joins. The jump bounds of a fixed order hold only for $K$ beyond a threshold depending on that order. So for each output order $m$ we take the splice above, whose bounds hold through order $m$ for $K\ge K_m$, with $K_m$ increasing in $m$. For a dyadic $K$ with $K_m\le K<K_{m+1}$ we use the splice of order $m$. The constants in the bounds of a fixed order $j\le m$ do not depend on $m$: a summand of jet order $i\ge2j$ has seminorms of order $j$ at most $2^{-i}K^{-n'+1}$, and the finitely many summands of lower jet order are fixed by the jump bounds. This single family satisfies the bounds of every fixed order for all large $K$. Increase the starting accuracy to pay for converting normalized letters to the required physical derivatives.

\subsubsection{The zero harmonic}\label{s10:sss:wake}
By Lemma~\ref{s10:lem:reduction} the zero harmonic $\beta_{\mathrm{loc}}:=K^{-2}e^{\I\mu x}f_0$ is a sum of primitives $\mathcal A$ along the track; it is defined near the beam, and behind the beam it grows polynomially in $|z|$. It is the response of the guide to the passage of the beam: a low-frequency field, of derivative scale at most $\mathsf S$, which stays behind, since its group velocity is at most $2\mathsf S\ll2K$. The local formula cannot be used globally. We replace it by the solution of the equation which it approximately solves, with zero initial value.

Let $\beta_{\mathrm{high}}$ be the sum of the harmonics $n\ne0$ in \eqref{s10:ansatz}, and let $\mathfrak f$ be the zero harmonic of $\mathcal N_G(\beta_{\mathrm{loc}}+\beta_{\mathrm{high}})-\mathcal N_G(\beta_{\mathrm{loc}})$, computed by the same finite expansion. Every term of $\mathfrak f$ contains a factor $f$ or $\bar f$ outside all primitives, so $\mathfrak f$ decays rapidly in $z$ in both directions and vanishes in the collars. Its largest terms are the quadratic ones, with the coefficient $K^{-2}\cdot K^{-0.42}$, so that $\|D^j\mathfrak f\|_{L^2}\lesssim_j\mathrm F\,\mathsf S^j$ with $\mathrm F:=K^{-2.1}$. By construction $\pa_t\beta_{\mathrm{loc}}=\mathcal N_G(\beta_{\mathrm{loc}})+\mathfrak f$ up to $O(K^{-n'})$ on $\{z\ge-K^\epsilon\}$. Indeed normalized derivatives of the source cost at most $P=\mathsf S$, including $\Omega/K\lesssim P$ for the longitudinal profile. Placing one exterior factor in $L^2$ gains $\mathsf m K_\parallel^{-1/2}$ and every further factor costs at most $K^{.16}$, up to logarithms. A quadratic term therefore costs at most $K^{-2-.42+.16}\mathsf m K_\parallel^{-1/2}$, and a term of degree at least four or through a secondary harmonic costs at most $K^{-2-.52}\mathsf m K_\parallel^{-1/2}$. A direct cubic cannot have charge zero.

\begin{lemma}[Retarded response]\label{s10:lem:wake}
For every $n'$ and $m$ there is a smooth $\beta_{\mathrm{ret}}$ on $[t_0,t_e]$ with $\beta_{\mathrm{ret}}(t_0)=0$ such that, for all large $K$, the residual bound and the agreement bound below hold for $j\le m$ and the size bound holds for every $j$:
\[
  \big\|D^j\big(\pa_t\beta_{\mathrm{ret}}-\mathcal N_G(\beta_{\mathrm{ret}})-\mathfrak f\big)\big\|_{L^2}\lesssim_jK^{-n'}\mathsf S^j,\qquad\|D^j\beta_{\mathrm{ret}}\|_{L^2}\lesssim_j\mathrm F\,\mathsf S^j,
\]
and $\|D^j(\beta_{\mathrm{ret}}-\beta_{\mathrm{loc}})\|_{L^2(\{|z|\le K^{\epsilon/10}\})}\lesssim_jK^{-n'}\mathsf S^j$.
The constants and the threshold for $K$ do not depend on the entrance time $t_0\in[0,K^{-1.04}]$, because the field for $t_0$ is the time translate of the field for $t_0=0$. The threshold does not depend on $j$ either: the size bound of order $j$ holds for $K\ge K_j$ by the energy estimates of the proof, and for the finitely many dyadic $K<K_j$ the field is smooth with finite norms, so a larger constant covers them. By the equation, the time derivatives of $\beta_{\mathrm{ret}}$ are bounded in every $H^j$ as well. Outside the region described in Proposition~\ref{s10:prop:ends}(vi), $\beta_{\mathrm{ret}}$ and its derivatives are smaller than every power of $K$; this is proved after that proposition.
\end{lemma}
\begin{proof}
In vertical coordinates the linearization of \eqref{s4:graph} at the guide has the divergence form $\mathrm L\mathrm u=J_0\pa_i(g^{ij}\mathsf H_G\pa_j\mathrm u)-(\pa_i\mathrm a^{ij})\pa_j\mathrm u$ with $\mathsf H_G=S(DG)$ symmetric, positive, of determinant one, and $\mathrm a^{ij}$ antisymmetric; it follows from $\mathcal N(u)=J_0\pa_i\big(\pa\sqrt{\det g}/\pa(\pa_iu)\big)$. Since $\mathsf H_GJ_0\mathsf H_G=J_0$, the energy $\int\mathrm W^2\mathrm u^\top\mathsf H_G\mathrm u$ with a weight $\mathrm W=\mathrm W(z)$, nondecreasing in $z$, satisfies
\[
  \frac{d}{dt}\int\mathrm W^2\mathrm u^\top\mathsf H_G\mathrm u+\frac1CKK_\parallel\int\mathrm W\mathrm W'|\mathrm u|^2\lesssim\|\mathrm W\mathrm u\|^2_{L^2}+\|\mathrm W(\pa_t-\mathrm L)\mathrm u\|^2_{L^2}+\frac{K_\parallel}{K}\int\mathrm W\mathrm W'|D\mathrm u|^2 :
\]
Indeed the Hessian of the area density in the slope columns has blocks $g^{ij}\mathsf H_G+\mathrm a^{ij}J_0$, with the second summand $\sqrt{\det g}(b^i(b^j)^\top-b^j(b^i)^\top)$, $b^i=g^{ij}\pa_j G$. The principal gradient pairing cancels. $(\pa_i\mathsf H_G)J_0\mathsf H_G$ is symmetric by differentiation, so integrate this term once more. The unweighted coefficients arising have bounded derivatives through spatial order two or time order one by Lemma~\ref{s10:lem:guide}, also with any fixed extra $P^{-1}\pa_X$ derivatives. Terms from the spatial weight are bounded by $C K_\parallel\mathrm W\mathrm W'(|\mathrm u|^2+|\mathrm u||D\mathrm u|)$, absorbed by the moving term and Young's inequality.

Write $L_0=KK_\parallel$, $r(x)=\log(1+e^x)$ and take
$\mathrm W=((1+r(z))/(1+r(z)/L_0))^p(1+r(-z))^{-q}$ for integers $p,q\ge0$.
The weight and, if nonzero, $(\mathrm W\mathrm W')^{1/2}$ have derivatives bounded by constant multiples of themselves. Apply the estimate to $w_j=P^{-2j}\mathrm L^j\mathrm u$, $0\le j\le l$, and denote by $\Phi_l$ the sum of the supremum energies and integrated positive terms. The sum of weighted $L^2$ norms of $w_j$ is equivalent to the sum for $(D/P)^j\mathrm u$ through order $2l$. Indeed $P^{-2}\mathrm L$ differs from $P^{-2}J_0\Delta$ by $O(K^{-4/5})$ in normalized coefficients with derivatives. Apply the Fourier estimate to the weighted function and absorb terms differentiating the weight by interpolation with order zero. The commutator with time has order $2j$ and bounded normalized coefficients. With $B=(\pa_t-\mathrm L)\mathrm u$, zero initial data, Gronwall and the equivalence for both weights give
\[
 \Phi_l\lesssim_l\sum_{j\le 2l}\|\mathrm W(D/P)^jB\|_{L^\infty_tL^2}^2+(P/K)^2\Phi_{l+1}.
\]
The last term is absent for the unweighted estimate. Hence at higher orders a crude bound is $C_l L_0^{2p+1}$ times the squared unweighted source bounds at those orders. Iterate finitely many times to remove this loss.

These are a priori estimates; it remains to show that the solution exists. At fixed $K$ we construct the solution of $\pa_t\mathrm u=\mathrm L\mathrm u+B$, $\mathrm u(t_0)=0$, by the implicit Euler scheme, for a source $B$ smooth in $(t,X)$ with $\sup_t\|B\|_{H^r}$ and $\sup_t\|\pa_tB\|_{H^r}$ finite for every $r$. Write $\mathrm L=J_0\Delta+\mathrm L'$. The second order part of $\mathrm L'$ has coefficients $O(K^{-4/5})$, as noted above, and all coefficients of $\mathrm L'$ are bounded with their derivatives by constants depending on $K$. The symbol of $1-hJ_0\Delta$ is $1+h|\xi|^2J_0$, a normal matrix with eigenvalues $1\pm\I h|\xi|^2$. Their moduli are at least one and at least $h|\xi|^2$. Hence $R_h:=(1-hJ_0\Delta)^{-1}$ and $hD^2R_h$ have norm at most one on every $H^r$, and $\|h\mathrm L'R_h\|_{H^r\to H^r}\le\frac12$ for $h\le h_r$, where $h_r>0$ depends on $K$ and $r$. Therefore
\[
  (1-h\mathrm L_t)^{-1}=R_h\sum_{i\ge0}(h\mathrm L'_tR_h)^i
\]
on $H^r$, and these inverses agree for different $r$. Let $h=(t_e-t_0)/M$, $t_m=t_0+mh$, $U_0=0$ and
\[
  U_m-U_{m-1}=h\big(\mathrm L_{t_m}U_m+B(t_m)\big).
\]
The energy estimate above with $\mathrm W=1$ has a discrete form. Let $E(\mathrm v)=\int\mathrm v^\top\mathsf H_G(t_m)\mathrm v$. By convexity $E(U_m)-E(U_{m-1})\le2\int U_m^\top\mathsf H_G(U_m-U_{m-1})$, and the right side equals $2h\int U_m^\top\mathsf H_G(\mathrm L_{t_m}U_m+B(t_m))\le Ch(E(U_m)+E(B(t_m)))$ by the same integration by parts as in the continuous case. The operator $\mathrm L^j_{t_m}$ commutes with the step at the frozen time $t_m$, so the same bound holds for $E_\ell(\mathrm v)=\sum_{j\le\ell}E(\mathrm L^j_{t_m}\mathrm v)$. By the elliptic estimate $\|\mathrm v\|_{H^{r+2}}\lesssim\|\mathrm L_t\mathrm v\|_{H^r}+\|\mathrm v\|_{L^2}$, $E_\ell$ is equivalent to $\|\mathrm v\|_{H^{2\ell}}^2$, and moving the time in $E_\ell$ from $t_{m-1}$ to $t_m$ costs a factor $1+Ch$, since the coefficients are Lipschitz in $t$. The discrete Gronwall inequality gives $\max_m\|U_m\|_{H^{2\ell}}\le C_\ell\sup_t\|B(t)\|_{H^{2\ell}}$, with $C_\ell$ independent of $h$.

Let $\mathrm u_h$ be the piecewise linear interpolant of the $U_m$ in $t$. On $(t_{m-1},t_m)$ we have $\pa_t\mathrm u_h=\mathrm L_{t_m}U_m+B(t_m)$ and $U_m-\mathrm u_h(t)=(t_m-t)(\mathrm L_{t_m}U_m+B(t_m))$, so
\[
  \pa_t\mathrm u_h-\mathrm L_t\mathrm u_h-B(t)=\mathrm L_{t_m}\big(U_m-\mathrm u_h(t)\big)+(\mathrm L_{t_m}-\mathrm L_t)\mathrm u_h(t)+B(t_m)-B(t)=O(h)
\]
in every $H^r$, by the bounds above. The energy estimate with $\mathrm W=1$ applies to the Lipschitz function $\mathrm u_h-\mathrm u_{h'}$, which vanishes at $t_0$, and gives $\sup_t\|\mathrm u_h-\mathrm u_{h'}\|_{L^2}\lesssim h+h'$. By interpolation with the uniform bounds in $H^{r+1}$, the family is Cauchy in $C([t_0,t_e];H^r)$ for every $r$. Its limit $\mathrm u$ vanishes at $t_0$ and solves the equation, as one sees by passing to the limit in the integrated form of the last display. Differentiating the equation in $t$ expresses $\pa_t^k\mathrm u$ through spatial derivatives of $\mathrm u$ and time derivatives of the coefficients and of $B$, so $\mathrm u$ is smooth in $(t,X)$. At fixed $K$ the weights $\mathrm W$ are bounded by $L_0^p$, so the weighted estimates above apply to $\mathrm u$. The solution is unique by the energy estimate.

Put $M=I+DG\,DG^\top$, $\mathrm u=M^{1/2}\beta$, and $r_G=\pa_tG-\mathcal N(G)$. Differentiating \eqref{s10:vertres} at zero identifies the linear equation for $\mathrm u$ up to $O(|Dr_G||\beta|+|r_G|(|\beta|+|D\beta|))$, from the displaced argument and the row multiplier. The latter multiplier at zero is $M^{1/2}$. Use the vertical linear solve with source $M^{1/2}\mathfrak f$ plus
\[
 M^{1/2}\big(\mathcal N_G(\beta)-\mathcal N_G(0)-\mathcal N_G'(0)\beta\big)
\]
evaluated at the preceding iterate, starting at zero. In the iteration we may replace this remainder by its Taylor polynomial of a fixed degree in $(\mathrm u,D\mathrm u,D^2\mathrm u)$; for a large degree the Taylor tail is smaller than any fixed power of $K$ in the norms below, and it goes into the residual. The omitted guide residual is as accurate as needed. The nonlinear remainder has terms of sizes $(|\mathrm u|+|D\mathrm u|)^2$ and $(|\mathrm u|+(|\mathrm u|+|D\mathrm u|)^2)|D^2\mathrm u|$ with bounded normalized coefficients by Lemma~\ref{s10:lem:normal}(ii). On the ball of size $O(\mathrm F)$ in normalized derivative $L^2$ norms, the corresponding suprema are $O(P\mathrm F)$ by scaled Sobolev. Put the weight on the differing factor and allow two more derivatives. The resulting Lipschitz factor $O(P^3\mathrm F+P^6\mathrm F^2)$ is $O(K^{-.3})$. Finite iteration gives the global estimate.

For the local comparison choose $J>2n'+10$ and demand accuracy $K^{-3J}$ for the local reduction and the guide before choosing $\epsilon$ sufficiently small. Cut off $M^{1/2}\beta_{\mathrm{loc}}$ behind $z=-K^\epsilon/2$, making it zero for $z\le-K^\epsilon$. Also cut off smoothly ahead for $z\ge K^\epsilon/2$, making the field zero at $z\ge K^\epsilon$, at negligible cost by rapid decay. With $0<\epsilon<.01$ this field vanishes initially by entrance clearance. It belongs to the same ball by the $K^{-.85}$ gain, with the tube length and polynomial growth absorbed by shrinking $\epsilon$. Its residual is $O(K^3)$ in unweighted normalized norms and $O(K^{-J})$ for $p=0,q=\lceil3J/\epsilon\rceil$, by the local equation on the front and the weight on the cutoff region. Apply the preceding recursion to the difference from the $i$-th iterate, iterating the factor $(P/K)^2$ far enough to absorb the polynomial unweighted bound. Induction gives $O(K^{-J}+K^{-.3i}\mathrm F)$ in the weighted norms. Choose $i>4J$ and remove the weight on $|z|\le K^{\epsilon/10}$ at cost at most $O(K^{.31J})$. All orders used here are finite. The local formulas obey the normalized estimates with arbitrarily many extra fixed spatial derivatives, since differentiating a coefficient or a polynomial does not increase its growth degree.
\end{proof}

The normal height of the train is $\beta^\iota:=\beta_{\mathrm{ret}}+\beta_{\mathrm{high}}$. In $\pa_t\beta-\mathcal N_G(\beta)$ the zero harmonic is $\pa_t\beta_{\mathrm{ret}}-\mathcal N_G(\beta_{\mathrm{ret}})-\mathfrak f$ up to the replacement of $\beta_{\mathrm{loc}}$ by $\beta_{\mathrm{ret}}$ inside the nonlinear terms, which matters only on the support of $\beta_{\mathrm{high}}$, that is, for $|z|\le K^{\epsilon/10}$ up to negligible terms, where the two agree to $O(K^{-n'})$ by Lemma~\ref{s10:lem:wake}; the other harmonics were solved in Lemma~\ref{s10:lem:reduction} and Section~\ref{s10:sss:picard}. Hence, choosing $n'$ large depending on $n_*$ and $m\ge8$ in Lemma~\ref{s10:lem:wake},
\begin{equation}\label{s10:normalres}
  \big\|\pa_t\beta^\iota-\mathcal N_G(\beta^\iota)\big\|_{L^\infty_tH^6}\le K^{-n_*-10}.
\end{equation}

\subsection{The curvature integral and the size of the train}\label{s10:ss:size}
\emph{The vertical graph.} The surface $F_G+\beta^{\iota,a}\mathbf n_a$ is a graph over the plane, because all slopes are small; let $V^\iota$ be its height, $V^\iota_{\mathrm{low}}$ the height of $F_G+\beta_{\mathrm{ret}}^a\mathbf n_a$ minus $G$, and $V^\iota_{\mathrm{beam}}:=V^\iota-G-V^\iota_{\mathrm{low}}$. The horizontal displacement $X_\beta-X$ is the horizontal part of $\beta^a\mathbf n_a$, of size $|DG||\beta|$, and the derivatives of order $l$ of the inverse of $X\mapsto X_\beta$ are $O(K^{l-1})$. By \eqref{s10:vertres} and \eqref{s10:normalres}, the residual of $V^\iota$ in \eqref{s4:graph} is at most $K^{-n_*}$ in $L^\infty_tH^4$: each derivative costs at most a factor $K$, and the frame and $DV$ are bounded with their derivatives in this scale. This is (b) of Proposition~\ref{s10:prop:train}.

\emph{Sizes.} At a fixed time the beam occupies the set $|z|\lesssim K^{o(1)}$, and $dx=dz/(K_\parallel\mathrm n_0)$. The comb has the norm $\widetilde O(\mathsf m)$ in $L^2_y$, uniformly in $s$ and $z$, on dwell and optical pieces alike (the metaplectic factors are unitary and the finite corrections satisfy the word estimates). Hence, for $j\ge0$,
\[
  \|D^j\beta_{\mathrm{high}}\|_{L^2}\lesssim_{\log}K^{j-2}\,\mathsf m\,K_\parallel^{-1/2},\qquad\|D^j\beta_{\mathrm{high}}\|_{L^\infty}\lesssim_{\log}K^{j-2}\,\mathsf m\sqrt{\mathsf S}\le K^{j-2+0.16},
\]
the harmonics $n\ne1$ being smaller by $K^{-0.85}$. In particular
\[
  \|D^2V_{\mathrm{beam}}\|^2_{H^{\varrho_1}}\lesssim_{\log}K^{2\varrho_1}\frac{\mathsf m^2}{K_\parallel}=\frac{K^{2\varrho_1}\eta^{1/2}}{K_\perp K_\parallel}\le K^{-2\nu}
\]
by \eqref{s10:exprange}, the third count of \eqref{s10:cost3}; this is the place where $\varrho<\rc$ is used. For the low response, Lemma~\ref{s10:lem:wake} gives $\|D^2V_{\mathrm{low}}\|_{H^{\varrho_1}}\lesssim\mathrm F\mathsf S^{2+\varrho_1}\le K^{-0.5}$ and $\|D^2V_{\mathrm{low}}\|_{L^\infty}\lesssim\mathrm F\mathsf S^3\le K^{-0.3}$. Together with Lemma~\ref{s10:lem:guide}(iv) this proves (c): each of the contributions is at most $C(\log K)^CK^{-\nu/4}$, hence at most $K^{-\nu/8}=K^{-c_1}$ for large $K$. The same estimates give the bounds $\|D^jV\|_{L^2}\lesssim K^j$ for $j\ge1$ and $\|V\|_{L^2}\lesssim K^2$ (the guide
contributes $K^2$ by Lemma~\ref{s10:lem:guide}(iv) with $j=0$, the beam and the low response less than one). The three parts are also $C^1$ in $t$ with values in every $H^m$: the guide by its construction, the low response by Lemma~\ref{s10:lem:wake}, and the beam because it is a finite sum of wave packets with Schwartz profiles that are smooth in $s$. In particular the guide gradient has $L^2$ norm $O(K)$ by interpolation between the stated height and Hessian bounds.

The bounds on $V$ follow from those on the normal height through the change of variables $X\mapsto X_\beta$. To track composition, write the normal displacement as $(a_h,b_v)$ in horizontal and vertical blocks over $X$. In variables scaled by $K$ the map $X\mapsto X+a_h$ has derivative close to the identity with bounded normalized derivatives. Differentiating the inverse identity gives the same estimates for its inverse. We multiply the high displacement by a parameter $\mathsf t\in[0,1]$. The derivative of the height at the displaced point is then $b_{v,\mathrm{high}}-DV_{\mathsf t} a_{h,\mathrm{high}}$. Put the high factor in $L^2$, all others in normalized supremum norms, change variables and integrate in $\mathsf t$. Thus the high bounds transfer through each integer order and interpolation gives the fractional one. The same argument at scale $\mathsf S$ applies to the low displacement. For the Hessian in supremum the inverse identity subtracts $DV\,D^2a_h$ from $D^2G+D^2b_v$ and contracts both slots by the inverse Jacobian. Since the horizontal block of the frame is $O(K^{-.4})$ and the slope is small, the high Hessian error here is $O(K^{-.4+.16})$.

\emph{The curvature integral.} By the above,
\begin{equation}\label{s10:D2V}
  \|D^2V^\iota(t)\|_{L^\infty}\le\sup\big\{|f^\iota(s,y,z)|:\ z=K_\parallel(\varphi(x(s))-2K(t-t_0))\big\}+O(K^{-0.2}) :
\end{equation}
two derivatives of the carrier give $-e^{\I\varpi}f$, a derivative falling on $f$ instead of the carrier costs $\mathsf S/K\le K^{-2/5}$ against $|f|\le K^{0.16}$, the frame is $I+O(|DG|)$, and the guide, the low response and the other harmonics contribute $K^{-0.42}+K^{-0.3}+K^{-0.69}$. The supremum is over the time slice, on which $s$ and $z$ are related.

On the dwell pieces $f^\iota$ is a comb whose teeth are disjoint Gaussians with amplitudes $p^\iota_j$, up to $\widetilde O(\eta^{1/4})$: the complementary part, the corrections of Section~\ref{s10:sss:picard} and the dispersion $e^{-\I s'K_\parallel^2D_z^2}$ within one cycle, with $s'K_\parallel^2\le\eta^2$, change it by this amount. By \eqref{s10:family}, \eqref{s10:profiles} and \eqref{s10:Zdef},
\[
  \sup|f^\iota|^2\le\max_ja^2\chi^2(1+(-1)^j\mathrm Z)+o(1)\le2a^2+o(1)
\]
on dwell pieces. Use this upper bound on the whole physical interval of duration $\mathrm NT_c+O(K^{-4/5})$ when estimating the dwell part of the slice supremum. So the dwell pieces contribute at most $a^2(1+o(1))=\Gamma/c\,(1+o(1))=4\sqrt2\,\theta\log K\,(1+o(1))$.

On the optical pieces $|f|$ may be as large as $K^{0.16}$, but only for a short time.

\begin{lemma}\label{s10:lem:slice}
Let $I$ be an interval of length $|I|\ge(KK_\parallel)^{-1}$, $\varphi_t$ a differentiable function of $s$, independent of the integration variable $t$, with $\frac12\le\varphi_t'\le2$ on $I$, and $\mathrm v(s,y,z)$ a continuous function, continuously differentiable in $s$, with
\[
  \big\|\langle z\rangle^2\mathrm v\big\|_{L^4_s(I;L^\infty_{y,z})}+(KK_\parallel)^{-1}\big\|\langle z\rangle^2\pa_s\mathrm v\big\|_{L^4_s(I;L^\infty_{y,z})}\le\mathsf m .
\]
Then $\displaystyle\int_{\mathbb R}\sup_{s\in I,\,y}\big|\mathrm v\big(s,y,2KK_\parallel(\varphi_t(s)-t)\big)\big|^2dt\le C|I|^{1/2}\mathsf m^2$ with an absolute constant $C$. The norms $L^\infty_{y,z}$ are suprema; the continuity of $\mathrm v$ makes them equal to essential suprema. Without it the lemma fails: the indicator of $\{y=0\}$ has vanishing norms on the left and an infinite integral on the right.
\end{lemma}
\begin{proof}
Since $|I|\ge(KK_\parallel)^{-1}$, we can divide $I$ into intervals $I'$ of length between $(KK_\parallel)^{-1}$ and $2(KK_\parallel)^{-1}$. Let
\[
  \mathrm k(s):=\sup_{y,z}\langle z\rangle^2\big(|\mathrm v|+(KK_\parallel)^{-1}|\pa_s\mathrm v|\big).
\]
Fix $(y,z)$. For $s,s'\in I'$ the fundamental theorem of calculus gives $|\mathrm v(s)|\le|\mathrm v(s')|+\int_{I'}|\pa_s\mathrm v|$. Averaging over $s'\in I'$ and using $|I'|^{-1}\le KK_\parallel$,
\[
  \sup_{s\in I'}\langle z\rangle^2|\mathrm v|\le KK_\parallel\int_{I'}\langle z\rangle^2|\mathrm v|+\int_{I'}\langle z\rangle^2|\pa_s\mathrm v|\le KK_\parallel\int_{I'}\mathrm k ,
\]
and on the slice $\langle z\rangle^{-2}\lesssim\langle KK_\parallel\,\mathrm{dist}(t,\varphi_t(I'))\rangle^{-2}$. Therefore
\[
  \int\sup_{s\in I',y}|\mathrm v|^2dt\lesssim\Big(KK_\parallel\int_{I'}\mathrm k\Big)^2\int\big\langle KK_\parallel\,\mathrm{dist}(t,\varphi_t(I'))\big\rangle^{-4}dt\lesssim KK_\parallel\Big(\int_{I'}\mathrm k\Big)^2\le\int_{I'}\mathrm k^2 .
\]
Summing over $I'$ and using H\"older's inequality, $\int_I\mathrm k^2\le|I|^{1/2}\|\mathrm k\|^2_{L^4(I)}\le|I|^{1/2}\mathsf m^2$.
\end{proof}

We apply the lemma on a lens. A lens is an interval of length $|I|\asymp\mathsf a^{-1}\ge(KK_\parallel)^{-1}$, so the bound of the lemma is $\lesssim\mathsf a^{-1/2}\mathsf m^2$. The profile is smooth, and we take $\varphi_t(s)=t_0+\varphi(x(s))/(2K)$, so that $z=2KK_\parallel(\varphi_t(s)-t)$. The hypothesis of the lemma holds for the beam on a lens, for three reasons. The bound in $L^4_sL^\infty$ is the Strichartz estimate in the proof of Lemma~\ref{s10:lem:nonlin}. The weights in $z$ are harmless for Schwartz profiles. And $\pa_s$ costs the generator, $D_Y^2+\mathsf a_*^2\kappa Y^2=O(\mathsf S^2)$, with $\mathsf S^2\le KK_\parallel$ by \eqref{s10:exp1}.

On a plate the two columns carry the phases $e^{\pm\I\Theta\omega}$, whose derivative $\mathsf a\Lambda$ exceeds $KK_\parallel$. So we estimate the two columns separately, and we discard the scalar factors $e^{\pm\I\Theta\Lambda}$ before applying the lemma. The bound in $L^4_sL^\infty$ on a plate comes from the pointwise plate bound $\|\mathsf W_s\mathrm g\|_{L^\infty}\lesssim(R\eta)^{-1/2}\mathsf mN_2(\mathrm g)$ in the proof of Lemma~\ref{s10:lem:nonlin}, since
\[
  |I|^{1/4}(R\eta)^{-1/2}\lesssim\mathsf a^{-1/4}(R\eta)^{-1/2}\le1 .
\]
The translations that correspond to the remaining phases linear in $\zeta$, and their normalized derivatives, have bounded variation on Schwartz inputs.

In both cases the variable inputs $b$ and $(KK_\parallel)^{-1}\pa_s b$ have logarithmic variation and supremum; for the second we use $\|\pa_s b\|_{\mathcal I}=\widetilde O(T_c)$ and $\Omega T_c/(KK_\parallel)=o(1)$. We expand the dilation as above. Then we freeze these inputs, writing each as its initial value plus the integral of its derivative, and apply Minkowski's inequality. Each optical piece thus contributes $\widetilde O(\mathsf a^{-1/2}\mathsf m^2)$ to $\int\sup|f|^2dt$. There are $O(T_c^{-1}\log K)$ optical pieces, so by \eqref{s10:exp3} they contribute $\widetilde O(K^{-0.086})$ in total. The join corrections are $O(K^{-n'+1})$. With \eqref{s10:D2V},
\[
  \int_{t_0}^{t_e}\|D^2V^\iota\|^2_{L^\infty}dt\le\big(4\sqrt2\,\theta+o(1)\big)\log K\le a_0\log K ,
\]
which is \eqref{s10:curv}. The accuracy $n_*$ enters only through the numbers of steps of the iterations, whose corrections are $o(1)$ in the supremum as $K\to\infty$ for fixed $n_*$. So $a_0$ does not depend on $n_*$, while $K_0$ does.


\subsection{Summary: what Section~\ref{s11} uses}\label{s10:ss:summary}
\begin{proof}[End of the proof of Proposition~\ref{s10:prop:train}]
(b), (c) and (d) were proved in Section~\ref{s10:ss:size}. For (a), the train ends at the elapsed time $s=\mathrm NT_c$, where $|\mathrm NT_c-\frac12|\le T_c/2$. The duration and the end point are
\[
  t_e-t_0=\int_0^{\mathrm NT_c}\mathrm n_0^2ds,\qquad x_e=2K\int_0^{\mathrm NT_c}\mathrm n_0ds,
\]
with $\mathrm n_0-1=O(K^{-4/5}\eta^{1/2})$. Hence
\[
  \begin{gathered}
  \Big|t_e-t_0-\frac12\Big|\le\frac{T_c}2+O(K^{-4/5})\le K^{-2/5+3\nu},\\
  |x_e-2K(t_e-t_0)|=2K\Big|\int_0^{\mathrm NT_c}\mathrm n_0(1-\mathrm n_0)\,ds\Big|\lesssim K^{1/5}\eta^{1/2},
  \end{gathered}
\]
since $T_c=K^{-2/5+2\nu-\nu/10}$; this is (a). (e) holds by construction and by Lemma~\ref{s10:lem:wake}. The localization of the beam follows from the decay of the profiles in $z$, from \eqref{s10:phix} and from the aperture $|y|\le R\eta^{-2}$. (f) is the content of \eqref{s10:family} and \eqref{s10:profiles}. On the dwell pieces the amplitudes of the teeth at $K_\perp X_2\in4\mathbb Z$ and $4\mathbb Z+2$ are $p^\iota_0$ and $p^\iota_1$, and
\[
  |\mathrm p^\pm_j|^2=a^2\chi^2\big(1+(-1)^j\mathrm Z\big),
\]
with $\mathrm Z=\pm2K^{-\theta}\tilde\chi(1+O(K^{-2\theta}))$ at $s=0$ and $\mathrm Z=\pm 2\tilde\chi(1+\tilde\chi^2)^{-1}+O(\Gamma T_c)$ at $s=\mathrm NT_c$.
\end{proof}

For the coupling of two levels one needs the states at the two ends of the train in a precise form. We collect it here.

\begin{proposition}[Entrance and exit]\label{s10:prop:ends}
The trains of Proposition~\ref{s10:prop:train} have the following additional properties, for every fixed $n$ with the internal orders chosen sufficiently large and $K\ge K_0(n)$.
\begin{enumerate}
\item[(i)] \emph{The guide.} The pattern of the guide is supported in $K^{0.009}\le X_1\le x_e-K^{0.009}$, the dwell pieces in $|X_2|\le2\eta^{-2}/K_\perp$ and the optical pieces in $|X_2|\le2R\eta^{-2}$. The first and the last piece are dwell pieces of length at least $K^{0.56}$. The constants $d_P$ of Lemma~\ref{s10:lem:guide} and $t_e-t_0-x_e/(2K)$ are $O(K^{-4/5})$.
\item[(ii)] \emph{The low response.} $V^\iota_{\mathrm{low}}(t_0)=0$. The source $\mathfrak f$ of $V^\iota_{\mathrm{low}}$ is supported, up to negligible terms, in
\[
  K^{0.009}\le X_1\le x_e-K^{0.009}-\tfrac12K(t_e-t),\qquad|X_2|\le K^{0.21},
\]
and in $|X_2|\le K^{-0.20}$ as long as $t-t_0\le K^{-0.46}$.
\item[(iii)] \emph{The beam in the collars.} On $\{|X_1|\le c_0K^{0.01}\}$ and on $\{|X_1-x_e|\le c_0K^{0.01}\}$ the pattern of the guide vanishes, the chart is the identity, and to the requested accuracy
\[
  V^\iota_{\mathrm{beam}}=K^{-2}e^{\I K\varphi(X_1)-\I K^2(t-t_0)}f^\iota(s,X_2,z)
\]
with $z$ as in \eqref{s10:sz}, $\varphi(X_1)-X_1$ constant on each collar. There $f^\iota$ solves the equation of the first harmonic of \eqref{s4:graph} on the plane up to $O(K^{-n})$, it satisfies $\|\mathfrak wf^\iota\|_{L^2_{y,z}}\lesssim_{\log}\mathsf m$ for every word $\mathfrak w$ in the letters $z$, $D_z$, $\Omega^{-1}D_s$, $(\eta/K_\perp)D_y$, $\eta^{1/2}K_\perp y$, and at the centres of the collars
\begin{equation}\label{s10:ends}
  \widehat{f^\iota}\big|_{s=0}=S_\vartheta\,\mathcal C\,a^\iota(0),\qquad\widehat{f^\iota}\big|_{s=\mathrm NT_c}=e^{\I\alpha_1}S_\vartheta\,\mathcal C\,a^\iota(\mathrm NT_c),
\end{equation}
up to $O(K^{-n})$, with a real constant $\alpha_1$ common to the three trains and the profiles $a^\iota=(p^\iota,q^\iota)$ of Proposition~\ref{s10:prop:family}.
\item[(iv)] \emph{The time slices at the ends.} At $t=t_0$ and at $t=t_e$ the beam is negligible outside the respective collar, and in the collar $V^\iota=G+V^\iota_{\mathrm{low}}+V^\iota_{\mathrm{beam}}$ with the formula of (iii) up to $O(K^{-n})$ in $L^2$; moreover the beam is negligible outside the disk of radius $K^{-0.105}$ about $(2K(t-t_0),0)$ for $t-t_0\le K^{-0.46}$.
\item[(v)] \emph{The three states.} With $\mathrm p^\iota$ from \eqref{s10:profiles}: $p^\iota-\mathrm p^\iota$ and $q^\iota$ are $\widetilde O(\eta^{1/4})$; $a^\pm(0)-a^0(0)=\widetilde O(K^{-\theta})$ with the leading part $\pm(1+\I)aK^{-\theta}\chi\tilde\chi\,((-1)^j)_{j=0,1}\,e^{-\mathsf y^2/2}$ in the first column, up to $\widetilde O(K^{-2\theta}+K^{-\theta}\eta^{1/4})$; and at $s=\mathrm NT_c$ the active parts are $\mathrm p^\pm_j=a\chi e^{\I\Gamma\chi^2s}\big(\mathrm m_{\pm\tilde\chi}+(-1)^j\mathrm d_{\pm\tilde\chi}\big)$ up to $\widetilde O(\eta^{1/4})$; where $\tilde\chi=1$, this is $a\,e^{\I\Gamma s}(1+\I)\,(1,0)$ for the sign $+$ and $a\,e^{\I\Gamma s}(1+\I)\,(0,1)$ for the sign $-$.
\item[(vi)] \emph{Localization at all times.} Extend the response by zero before entrance. Up to negligible terms, for $t_0-\tfrac12\le t\le t_e$: the guide $G(t)$ and the
low part $G(t)+V^\iota_{\mathrm{low}}(t)$ are supported within the distance $K^{0.6+\nu}$ of the segment from $(0,0)$ to
$(x_e,0)$; in $\{X_1\ge c_0K^{0.009}-K^{0.34}|t-t_0|\}$ if $t-t_0\le K^{-0.99}$; in $\{|X_2|\le K^{-c_0}K^{0.9}(t-t_0)\}$ if
$t-t_0\ge K^{-0.992}$, on $\{|X_1|\le K^{0.55}\}$ for $t-t_0\le K^{-0.46}$ and everywhere for $t-t_0\ge K^{-0.46}$; in
$\{|X_2|\le K^{0.40}\}$ on $\{|X_1-x_e|\le K^{0.75}\}$; and in $\{X_1\le x_e-c_0K^{0.009}\}$ at $t=t_e$. The beam is negligible outside the disk of radius $K^{-0.105}$ about $(2K(t-t_0),0)$ for $0\le t-t_0\le K^{-0.46}$, and outside the disk of radius $K^{0.22}$ about the same point for $K^{-0.46}\le t-t_0\le t_e-t_0$. Here $c_0=\nu/100$ is the constant of the collars.
\end{enumerate}
\end{proposition}
\begin{proof}
\emph{(i)} The pattern begins and ends with a collar. Each cycle begins and ends with a dwell piece of duration $T_d/2$, whose length along the track is $KT_d\ge K^{0.56}$. The transverse supports are the apertures in \eqref{s10:lens}--\eqref{s10:dwell}, and $X=(x,y)+o(1)$. The clock offsets are given by \eqref{s10:phix}.

\emph{(ii)} We have $\beta_{\mathrm{ret}}(t_0)=0$ by Lemma~\ref{s10:lem:wake}. Every term of $\mathfrak f$ contains a coefficient of the guide and a factor $f$ outside the primitives. So it is supported in the pattern, in $|z|\le K^\epsilon$, and in the aperture of the piece. Since $\varphi'=1+o(1)$, this gives the stated set. The upper bound for $X_1$ follows by averaging two bounds: the stronger collar bound $x_e-c_0K^{.01}$, and the moving bound $x_e-(2-o(1))K(t_e-t)+O(K^\epsilon/K_\parallel)$. For $t-t_0\le K^{-0.46}$ the beam is in the first dwell piece. This piece lasts longer, namely $T_d/2\approx K^{-2/5+2\nu-\nu/10}$, and its aperture is $2\eta^{-2}/K_\perp\le K^{-0.20}$.

\emph{(iii)} In a collar all coefficients of the guide vanish in the local expansion. So $f_n=0$ for $n\ne1$ and $\beta_{\mathrm{loc}}=0$, and the equation is that of the plane, in which a first harmonic generates no other. The values \eqref{s10:ends} are those of Proposition~\ref{s10:prop:cycle}(i) for the first and the last cycle, with the profiles of Proposition~\ref{s10:prop:family}. The join corrections of Section~\ref{s10:sss:joins} change them by $O(K^{-n'+1})$, and $\alpha_1=\mathrm N\alpha_0$. The bounds for the words are those of the iteration in the half collars.

\emph{(iv)} On the slice $t=t_0$ the points outside the collar have $|z|\ge c_0 K_\parallel K^{0.01}$, where the profiles are negligible. In the collar the actual guide differs from zero by a negligible amount, by Lemma~\ref{s10:lem:guide}(iii). There $\beta_{\mathrm{ret}}=\beta_{\mathrm{loc}}+O(K^{-n})=O(K^{-n})$ by Lemma~\ref{s10:lem:wake}, and the normal frame is the vertical one up to the same accuracy.

\emph{(v)} This is \eqref{s10:family} with $\mathrm e_\Gamma(0)=K^{-\theta}$, together with \eqref{s10:sep} at $\varkappa=\pm\tilde\chi$; for $\varkappa=\pm1$ we have $\mathrm m=\frac{1+\I}2$ and $\mathrm d=\pm\frac{1+\I}{2}$. The same argument at $t_e$ uses the moving-front estimate below. Throughout a collar, the change from normal to vertical coordinates alters the pure beam only within the requested accuracy, by these estimates in the moving tube and by rapid decay off it.

\emph{(vi)} The estimate for the guide follows from Lemma~\ref{s10:lem:guide}(iii) and the bound $|\tau_P|\lesssim |t-t_0|+|X_1|/K+K^{-4/5}$, or $|\tau_P|\lesssim|t-t_e|+|X_1-x_e|/K+K^{-4/5}$ at the other end. Near the entrance there is no optical piece. So for $|X_1|\le K^{.55}$ and $0\le t-t_0\le K^{-.46}$ the width is $O(K^{-.13})$. For the beam, $\varphi(x)-x=O(K^{-4/5}x)=O(K^{-.26})$ for $|x|\le 3K^{.54}$, and the profiles are negligible for $|z|\ge K^\nu$.

The low response needs its own argument, because it is produced by linear retarded solves. For each such solve in Lemma~\ref{s10:lem:wake}, the localization argument of Lemma~\ref{s4:lem:local} applies, with the frequency $N$ of that lemma equal to $\mathsf S$. Indeed the same integration by parts, with a stationary weight $\omega$ satisfying $|\pa_X^j\omega|\lesssim_j\lambda^j\omega$, gives for $\Phi^2=\int\omega^2 w^\top\mathsf H_Gw$
\[
 |(\Phi^2)'|\lesssim(1+\lambda^2)\Phi^2+\Phi\big(\lambda\|\omega Dw\|_2+\|\omega(\pa_t-\mathrm L)w\|_2\big).
\]
Consider a time interval of length $h$ and an enlargement $r\ge K^\delta(\mathsf S^{-1}+h\mathsf S)$, with a fixed $\delta>0$. The weight with $\lambda=C'\log K/r$, where the constant $C'$ is fixed by the desired power, gives $h\lambda^2=o(1)$ and $h\lambda\mathsf S\lesssim_\delta K^{-\delta/2}$. Interpolation with the unweighted high orders and Young's inequality then give arbitrary powers. Each nonlinear source is local and vanishes at zero, so fixed fractions of the enlargement suffice at successive steps. The vertical displacement $O(\mathrm F\mathsf S)$ is smaller still. This gives the global width with $r=K^{.60+\nu/2}$. At the time $t$ it also gives the bound with $r=K^{-.15}+K^{.61}(t-t_0)$. With the two different source apertures, this yields the entrance and the transverse bounds.

We now keep the right edge $x_e-bK^{.009}-\tfrac12 K(t_e-t)$. We start with $b=1$ in (ii) and decrease $b$ by a small fixed amount in each iteration, keeping $b>1/2$. At each output time we split the source by dyadic lags $h/2\le t-t'\le2h$, down to $K^{-1}$, and a last shorter interval. On each part we use the preceding linear estimate over a time at most $2h$, with enlargement a sufficiently small fixed multiple of $K^{.009}+Kh$; for the last interval we use only the first term. This enlargement dominates $K^{.004}(\mathsf S^{-1}+2h\mathsf S)$, and it fits in the gap given by the decrement of $b$ and by the lag. The $O(\log K)$ pieces cost no power of $K$. Finally, before $t_e-K^{-.23}$ this edge lies behind $x_e-\tfrac12K^{.77}$. Over the remaining interval we start each linear estimate there with its already localized data. We enlarge the union of that half-plane and $|X_2|\le K^{.21}$ by $K^{.39}$ per step, since $.60-.23=.37$. This proves the claimed width $K^{.40}$ near $x_e$.
\end{proof}

All constructions use fixed finite orders. We choose them backwards from the requested residual $K^{-n_*}$. First we reserve the polynomial losses of the vertical conversion and the required spatial derivatives; this fixes the order of the residual of the normal height. Then we choose the local comparison order $J$ in Lemma~\ref{s10:lem:wake}, the harmonic truncations, the tube exponent and the finite retarded iteration. Next we choose the accuracies of the joins, of the iteration across the cycles and of the cycle map, each large enough for the orders chosen before it. Then we choose the truncation order of Lemma~\ref{s10:lem:reduction}. Last we take the accuracy $n$ of the guide and the number of its controlled derivatives high enough for all these finite operations.

The construction then runs forward: the guide, part (a) of Lemma~\ref{s10:lem:reduction}, the cycle map, the iteration across the cycles, the joins, part (b) of Lemma~\ref{s10:lem:reduction} at the joined profile, the zero harmonic and the vertical conversion. No derivative index is iterated a number of times depending on $K$. Two orders depend on $K$: the number of controlled derivatives of the guide, chosen at the end of the proof of Lemma~\ref{s10:lem:guide}, and the order of the splice at the joins (Section~\ref{s10:sss:joins}). Both serve only to give the bounds of all orders with one threshold.
\section{Crossings and the cascade; proof of Theorems \ref{thm:B} and \ref{thm:C}}\label{s11}

Throughout this section $0<\delta\le\varrho<\rc$ is fixed. All surfaces are graphs of heights $v,u:\mathbb{R}^2\to\mathbb{R}^2\cong\mathbb{C}$ over a fixed plane with coordinates $X=(X_1,X_2)$. They solve the graph equation \eqref{s4:graph}, and their size is measured in $\|v\|_{\mathcal{H}}=\|v\|_{L^\infty}+\|D^2v\|_{H^\varrho}$. Section~\ref{s10} constructed, at one large frequency, a beam that travels in a guide and amplifies a prescribed asymmetry of relative size $K^{-\theta}$ to an asymmetry of order one. Here we put infinitely many such trains together, so that the outcome of each train decides the outcome of the next lower one. We then control the true solutions through the whole cascade.

The symbols local to this section are the following. The exponents $\nu,\mu,\beta,\vartheta$ and the constant $c_*$ are collected in Table~\ref{s11:tab}; the table also defines $\vartheta_1:=\beta/8$, which fixes the time $s_i$ below. For the level $i$: $\check K_i$ (its frequency on its own clock), $\ell_i$ (its clock), $t_i$, $t_i^\pm$, $t_i^{\mathrm{ex}}$, $s_i$ (times), $\mathbf{x}_i$, $\mathbf{x}^{\mathrm{ex}}_i$ (points of the plane), $\mathbf{e}_i$ (direction), $\mathcal{D}_i$ (length of the track), $\mathcal{R}_i$ (a radius). The fields are denoted by $G_i$ (low part), $\mathsf{T}_i$ (train), $\mathsf{X}_i$ (crossing), $\mathsf{D}^{\mathrm{in}}_i$, $\mathsf{Z}_i$, $\mathsf{R}_i$ (free packets), $\mathsf{H}_i$, $\mathsf{S}_i$ (histories), $v_i$ (approximate solutions), $u_i$, $\tilde u_i$ (true solutions and their comparison functions). At a crossing we use $\Lambda$ (ratio of the two frequencies), $\mathsf{q}$, $\mathbf{n}$ (side of the rectangle of frequencies), $\zeta=(\zeta_1,\zeta_2)$ (coordinates), $\mathsf{r}_\parallel,\mathsf{r}_\perp,\mathsf{r}_{\mathsf{A}},\mathsf{r}_*$ (widths), $M_\times$ (a frequency), $\varkappa$ (a control profile), $\tau_0,\tau_1$ (durations). Further $n_\dagger$, $n_{**}$, $m_0$, $m_{\max}$ are integers fixed in Subsection~\ref{s11:ss:order}.

\subsection{The plan}\label{s11:ss:plan}
\subsubsection*{What has to be done}
By Theorem~\ref{s2:thm:apriori} the high frequencies of all solutions near a datum are uniformly small. Two limits from one datum can therefore differ only at a fixed frequency, while the data of the two sequences differ by less and less. We need three things.

First, an instability of true solutions at each of infinitely many frequencies $K_0\ll K_1\ll\dots$; this is the train of Section~\ref{s10}. Second, a mechanism by which the outcome at the frequency $K_i$ produces the initial asymmetry at the frequency $K_{i-1}$; this is the crossing of Subsection~\ref{s11:ss:crossing}, a resonant interaction of four wave packets. Third, control of the true solutions through $n$ levels with errors whose sum is smaller than the final difference at the fixed frequency $K_0$, uniformly in $n$; this is done in Subsections~\ref{s11:ss:hist}--\ref{s11:ss:compare} with the stability estimates of Section~\ref{s4}.

These estimates lose a power of the frequency whose exponent is proportional to the coefficient of $\log K$ in $\int\|D^2v\|_{L^\infty}^2dt$. This has three consequences. The train amplifies by a power of $K$ only. The coupling at a crossing must not be smaller than a power of $K$. And the frequencies may grow as slowly as $K_{i+1}\approx K_i^{\gamma}$ with $\gamma>1$ close to one.

\subsubsection*{Levels and clocks}
If $u$ solves \eqref{s4:graph}, then so does
\begin{equation}\label{s11:scaling}
  u^{(\ell)}(t,X):=\ell^{1/2}\,u\big(t/\ell,\,X/\ell^{1/2}\big),\qquad\ell>0,
\end{equation}
and so do its translates and rotations in the plane. A train of Section~\ref{s10} at the frequency $K$ lasts for a time about $1/2$ and travels a distance about $K$. We use infinitely many trains during the time interval $[0,1]$, the highest first, so the train of the level $i$ is run on a short clock $\ell_i$. For $0<\ell\le1$ the transformation \eqref{s11:scaling} multiplies frequencies by $\ell^{-1/2}$ and
\begin{equation}\label{s11:scalenorms}
\begin{aligned}
  &\|u^{(\ell)}\|_{L^\infty}=\ell^{1/2}\|u\|_{L^\infty},\qquad\|D^2u^{(\ell)}\|_{H^{\varrho}}\le\ell^{-\varrho/2}\|D^2u\|_{H^\varrho},\\
  &\int\|D^2u^{(\ell)}\|^2_{L^\infty}dt=\int\|D^2u\|^2_{L^\infty}dt .
\end{aligned}
\end{equation}
The curvature integral is invariant, and the data norm grows by $\ell^{-\varrho/2}$, which is harmless if $\ell$ is a small negative power of the frequency. We fix a dyadic number $\check K_0$, large, and put
\begin{equation}\label{s11:levels}
  \check K_{i+1}:=\text{the smallest dyadic number}\ge\check K_i^{\gamma},\qquad\ell_i:=\check K_i^{-2\vartheta},\qquad K_i:=\check K_i\,\ell_i^{-1/2}=\check K_i^{1+\vartheta}.
\end{equation}
The level $i$ consists of fields obtained by \eqref{s11:scaling} with $\ell=\ell_i$, a translation and a rotation from fields constructed at the frequency $\check K_i$ on the unit clock. Its physical frequency is $K_i$, and $K_{i+1}\ge K_i^\gamma$. We say \emph{in the units of the level $i$} when we refer to the variables before this transformation: the time $(t-t_i)/\ell_i$ and the position $(X-\mathbf{x}_i)/\ell_i^{1/2}$ in the axes $\mathbf{e}_i,\mathbf{e}_i^\perp$ defined below. When only one level is discussed we write $K$ for $\check K_i$ and
\[
  K_\perp=K^{\alpha_\perp},\qquad K_\parallel=K^{\alpha_\parallel}
\]
for the inverse widths of its beam across and along the track, as in Section~\ref{s10}.

\begin{table}[ht]
\caption{Parameters of Section~\ref{s11}. The exponents are chosen in the order of the rows.}\label{s11:tab}
\begin{tabular}{lll}
\toprule
symbol & choice & role\\
\midrule
$\varrho_1$ & $\max(\varrho,0.24)<\varrho_1<\rc$ & auxiliary regularity\\
$\mu$ & $0<\mu<\min\big(10^{-6},10^{-4}(\tfrac{1}{3+2\varrho_1}+\tfrac15-2\varrho_1)\big)$ & slack at a crossing\\
$\nu$ & $0<\nu<\mu/10$ & margin of Section~\ref{s10}\\
$\alpha_\perp,\alpha_\parallel$ & $\alpha_\perp=\tfrac{1}{3+2\varrho_1}-\nu$,\quad$\alpha_\parallel=\tfrac15-\nu$ & widths of the beam\\
$\beta$ & $0<\beta<\nu/100$ & $\Lambda=\check K_{i+1}\ell_i^{1/2}/(\check K_i\ell_{i+1}^{1/2})\approx\check K_i^{\beta}$\\
$\vartheta$ & $0<\vartheta<\beta/100$, and \eqref{s11:exclusion} & clock: $\ell_i=\check K_i^{-2\vartheta}$\\
$\vartheta_1$ & $\vartheta_1=\beta/8$ & $s_i=t_i+\ell_i\check K_i^{-\vartheta_1}$\\
$\gamma$ & $\gamma=1+\beta/(1+\vartheta)$ & growth of the levels\\
$\theta$ & $\theta=1+2\alpha_\perp-\alpha_\parallel+\beta-30\mu$ & exponent of the coupling\\
$\tau_0$ & $\tau_0=K^{-1.04}$ & half-length of a crossing\\
$\tau_1$ & $\tau_1=c_*K_\parallel^{-2}$, $c_*>0$ small & time of flight\\
\bottomrule
\end{tabular}
\end{table}

The numbers in Table~\ref{s11:tab} satisfy $0.286<\alpha_\perp<0.290$, $0.1999<\alpha_\parallel<0.2$,
\begin{equation}\label{s11:margin}
  \alpha_\perp+\alpha_\parallel>2\varrho_1+1000\mu,\qquad1.36<\theta<1.39 .
\end{equation}
The first inequality holds because $\tfrac{1}{3+2\varrho_1}+\tfrac15-2\varrho_1>0$ is equivalent to $5\varrho_1^2+7\varrho_1-2<0$, that is, to $\varrho_1<\rc$; this is the only place where the threshold enters this section. In addition $\vartheta$ avoids a countable set:
\begin{equation}\label{s11:exclusion}
  \big(\tfrac{9}{10}-\vartheta\big)\gamma^{m}\ne1-\vartheta\qquad\text{for all integers }m\ge0 .
\end{equation}
This excludes a coincidence of two lengths in Lemma~\ref{s11:lem:sep}.

\subsubsection*{Times and positions}
The level $i$ is organized around a \emph{vertex} $\mathbf{x}_i\in\mathbb{R}^2$ and a time $t_i$. At the time $t_i$ the beam of the level $i$, on its way to its guide, is at $\mathbf{x}_i$. There it is crossed by the released beam of the level $i+1$. The crossing takes place during the \emph{window}
\[
  [t_i^-,t_i^+],\qquad t_i^\pm:=t_i\pm\ell_i\tau_{0},\qquad\tau_0=\check K_i^{-1.04}.
\]
Let $\mathbf{e}_0$ be a unit vector and let $\mathbf{e}_{i+1}$ be the rotation of $\mathbf{e}_i$ by the angle $-\check K_i^{-1/10}$; the beam of the level $i$ moves in the direction $\mathbf{e}_i$ with the velocity $2K_i\mathbf{e}_i$. The small tilt between consecutive directions separates the fields of different levels in space. At the time $t_i^+$ the beam of the level $i$ enters its guide. This is the beginning of the train of Proposition~\ref{s10:prop:train}, run in the units of the level $i$ from the time $\tau_0$ on; at that time the beam is at the distance $2K\tau_0$ from the vertex. The train ends at the \emph{exit time} $t_i^{\mathrm{ex}}$, with the beam centred at the \emph{exit point} $\mathbf{x}_i^{\mathrm{ex}}$; by Proposition~\ref{s10:prop:train}
\begin{equation}\label{s11:exit}
  t_i^{\mathrm{ex}}-t_i^+=\ell_i\big(\tfrac12+O(\check K_i^{-1/3})\big),\qquad\mathbf{x}_i^{\mathrm{ex}}=\mathbf{x}_i+2K_i(t_i^{\mathrm{ex}}-t_i)\mathbf{e}_i+O(\check K_i^{1/5}).
\end{equation}
After the exit the beam flies freely for the time $\ell_i\tau_1$, $\tau_1=c_*\check K_i^{-2\alpha_\parallel}$, and then meets the window of the next lower level. So for $i\ge1$ we impose
\begin{equation}\label{s11:link}
  t_i^{\mathrm{ex}}+\ell_i\tau_1=t_{i-1}^-,\qquad\mathbf{x}_i^{\mathrm{ex}}+2K_i\big(t_{i-1}-t_i^{\mathrm{ex}}\big)\mathbf{e}_i+\pi\,\ell_i^{1/2}\,\tau_1\check K_i^{\alpha_\perp}\,\mathbf{e}_i^\perp=\mathbf{x}_{i-1} .
\end{equation}
The last term on the left is a transverse shift, of length $O(1)$: the part of the released beam that carries the sign is diffracted sideways by this amount (Lemma~\ref{s11:lem:flight}), and it is this part that has to pass through the vertex. At the bottom we observe at the exit: $t_*:=t_0^{\mathrm{ex}}$ and $\mathbf{x}_0^{\mathrm{ex}}=0$; we also write $t_{-1}:=t_*$, $\mathbf{x}_{-1}:=0$, $s_{-1}:=t_*$.

By \eqref{s11:exit} and \eqref{s11:link} the gaps $\Delta_i:=t_{i-1}-t_i$ are determined by the level $i$ and the window below it, and $\Delta_i=(\tfrac12+o(1))\ell_i$. We define $t_i:=\sum_{m>i}\Delta_m$. The series converges since $\ell_m$ decreases faster than geometrically. Thus
\begin{equation}\label{s11:times}
  t_i\downarrow0,\qquad t_i\lesssim\ell_{i+1},\qquad t_*=t_{-1}<1\quad\text{for }\check K_0\text{ large}.
\end{equation}
The vertices are then determined from the bottom by \eqref{s11:exit} and \eqref{s11:link}:
\begin{equation}\label{s11:vertices}
  \mathbf{x}_{i-1}=\mathbf{x}_i+\mathcal{D}_i\mathbf{e}_i+O(\check K_i^{0.21}),\qquad\mathcal{D}_i:=2K_i\Delta_i\approx\check K_i^{1-\vartheta}.
\end{equation}
Since $\mathcal{D}_i$ grows faster than geometrically and the directions $\mathbf{e}_m$ differ from $\mathbf{e}_0$ by $o(1)$, $|\mathbf{x}_i|=(1+o(1))\mathcal{D}_i$. All times and vertices are defined by this infinite list; they do not depend on the number $n$ of levels that will be used. Finally let
\begin{equation}\label{s11:si}
  s_i:=t_i+\ell_i\check K_i^{-\vartheta_1},\qquad\text{so that}\qquad t_i^+<s_i<t_i^{\mathrm{ex}},\quad s_i<t_{i-1}^-,\quad s_i\downarrow0 .
\end{equation}
The time $s_i$ is shortly after the crossing at which the level $i$ has received its sign; the true solution $u_i$ of Subsection~\ref{s11:ss:compare} is started at $s_i$.

\subsubsection*{The fields of one level}
We describe the fields in the order in which they act; the precise definitions follow in the next subsections. Fix a sign $\pm$; it is the same at all levels.

The \emph{low part} $G_i$ of the level $i$ is the guide of Section~\ref{s10} together with the wake that the beam leaves in it. It has derivative bounds at scale $\check K_i^{0.6}$ in the units of its level and lies along the segment from $\mathbf{x}_i$ to $\mathbf{x}^{\mathrm{ex}}_i$. Before the beam enters, $G_i$ is the guide alone, an approximate solution that does not depend on the sign. After the exit time, $G_i$ is continued as an exact solution; it is not seen again by any beam.

The \emph{train} $\mathsf{T}_i$ is the approximate solution of Proposition~\ref{s10:prop:train} with the sign $\pm$, in the units of the level $i$, on $[t_i^+,t_i^{\mathrm{ex}}]$: the low part plus the beam, a wave packet of frequency $K_i\mathbf{e}_i$. On $[t_i^{\mathrm{ex}},t_{i-1}^-]$ we let $\mathsf{T}_i$ denote $G_i$ plus the freely flying beam (Subsection~\ref{s11:ss:flight}).

The \emph{crossing} $\mathsf{X}_j$, $j=i-1$, lives in the window $[t_j^-,t_j^+]$ near $\mathbf{x}_j$. It is an approximate solution made of four wave packets: $\mathsf{A}$, the flying beam of the level $i$; $\mathsf{D}$, the beam of the level $j$; and two auxiliary packets $\mathsf{B}_*$, $\mathsf{C}$. At the time $t_j^-$ only $\mathsf{A}$ depends on the sign. At the time $t_j^+$ the packet $\mathsf{D}$ is the beam with which the train $\mathsf{T}_j$ of the same sign begins (Proposition~\ref{s11:prop:crossing}).

The \emph{incoming packets} $\mathsf{D}^{\mathrm{in}}_j$ and $\mathsf{Z}_j$ (the sum of the incoming $\mathsf{B}_*$ and $\mathsf{C}$) are the free continuations of the corresponding packets of $\mathsf{X}_j(t_j^-)$ backwards to the time $0$. They do not depend on the sign. The \emph{radiation} $\mathsf{R}_i$ is the free continuation of the three packets $\mathsf{A},\mathsf{B}_*,\mathsf{C}$ of $\mathsf{X}_j(t_j^+)$ forwards to the time $t_*$; it leaves and is not seen again.

In words, the picture at a time shortly before $t_j$ is this. The guides of all levels lie one after the other along a slightly bent line that ends at the origin, the guide of the level $m$ occupying the stretch from $\mathbf{x}_m$ to $\mathbf{x}_{m-1}$. The beam of the level $j+1$ has left its guide just behind $\mathbf{x}_j$ and approaches $\mathbf{x}_j$. The beam of the level $j$ approaches $\mathbf{x}_j$ from behind at a much smaller speed. The guide of the level $j$ begins just ahead of $\mathbf{x}_j$. The two auxiliary packets approach $\mathbf{x}_j$ from the side, at angles close to $45^\circ$ and $90^\circ$ with the line. All levels below $j$ wait: their guides are in place, their beams and auxiliary packets are far away and on their way.

\subsubsection*{The train of one level}
We list what is used from Section~\ref{s10}. Let $K$ be a large dyadic number and $n_\flat$ an integer. In coordinates with the vertex at the origin and $\mathbf{e}=(1,0)$, Propositions~\ref{s10:prop:train} and \ref{s10:prop:ends}, with
$t_0=\tau_0$, give, for each sign, a smooth height $v^\pm$ on $[t_{\mathrm{in}},t_{\mathrm{out}}]$, $t_{\mathrm{in}}=\tau_0$, with the following properties, for $K\ge K(n_\flat)$. Here $v^\pm=V^\pm$, $t_{\mathrm{in}}=t_0$, $t_{\mathrm{out}}=t_e$, and the coordinate
$X_1$ of Section~\ref{s10} is shifted by $2K\tau_0=2K^{-0.04}$, so that $x_{\mathrm{out}}=x_e+2K\tau_0$ and the entrance collar is
centred at $x_{\mathrm{end}}=2K\tau_0$.
\begin{enumerate}
\item[(T1)] \emph{Residual and sizes.} $\|\pa_tv^\pm-\mathcal{N}(v^\pm)\|_{L^\infty_tH^4}\le K^{-n_\flat}$. With $c_1=\nu/8$ as in Section~\ref{s10}, $\|v^\pm\|_{L^\infty}+\|Dv^\pm\|_{L^\infty}+\|D^2v^\pm\|_{H^{\varrho_1}}\le K^{-c_1}$, and $\|v^\pm\|_{H^m}\le C_mK^{m+2}$ for every $m$. The curvature integral satisfies \eqref{s10:curv}: $\int\|D^2v^\pm\|^2_{L^\infty}dt\le a_0\log K$, with $a_0$ independent of $n_\flat$. Moreover $v^\pm\in C^1([t_{\mathrm{in}},t_{\mathrm{out}}];H^m)$ for every $m$.
\item[(T2)] \emph{Low part and beam.} $v^\pm=G^\pm+b^\pm$. The low part is $G^\pm=G^{\mathrm{gd}}+(\text{wake})^\pm$, where the guide $G^{\mathrm{gd}}$ does not depend on the sign, is defined for $t_{\mathrm{in}}-1\le t\le t_{\mathrm{in}}+K^{\nu/10}$,
an interval which contains $[-\tfrac12,2K^{2\vartheta}]$ because $2\vartheta<\nu/10$, and satisfies there $\|\pa_tG^{\mathrm{gd}}-\mathcal{N}(G^{\mathrm{gd}})\|_{L^1_tH^4}\le K^{-n_\flat}$, and the wake vanishes for $t\le t_{\mathrm{in}}$. Moreover
\begin{equation}\label{s11:lowsize}
  \|G\|_{L^\infty}+\|DG\|_{L^\infty}+\|D^2G\|_{H^{\varrho_1}}\le K^{-c_1},\quad\ \|D^2G\|_{L^\infty}\le K^{-1/5},\quad\ \|G\|_{H^m}\le C_mK^{2+0.6m}
\end{equation}
for $G\in\{G^{\mathrm{gd}},G^\pm\}$, and $\|D^m(G^\pm-G^{\mathrm{gd}})\|_{L^2}\le C_mK^{-2.1+0.6m}$.
\item[(T3)] \emph{Position of the beam} (Proposition~\ref{s10:prop:ends}(vi)). Up to negligible tails, $b^\pm(t)$ is supported in the disk of radius $K^{0.22}$ about the point $(2Kt,0)$, and of radius $K^{-0.105}$ as long as $t\le K^{-0.46}$. At the time $t_{\mathrm{out}}=t_{\mathrm{in}}+\tfrac12+O(K^{-1/3})$ it is centred at $(x_{\mathrm{out}},0)$ with $|x_{\mathrm{out}}-2Kt_{\mathrm{out}}|\lesssim K^{1/5}$.
\item[(T4)] \emph{Position of the low part} (Proposition~\ref{s10:prop:ends}(vi)). Up to negligible tails, for $-\tfrac12\le t\le t_{\mathrm{out}}$, $G^\pm(t)$ and $G^{\mathrm{gd}}(t)$ are supported within the distance $K^{0.6+\nu}$ of the segment from $(0,0)$ to $(x_{\mathrm{out}},0)$, and:
\begin{enumerate}
\item[(a)] in $\{X_1\ge c_0K^{0.009}-K^{0.34}|t|\}$ for $-\tfrac12\le t\le K^{-0.99}$, where $c_0=\nu/100$ is the collar constant of Section~\ref{s10};
\item[(b)] in the strip $|X_2|\le K^{-c_0}K^{0.9}t$ for $K^{-0.992}\le t\le t_{\mathrm{out}}$, on $\{|X_1|\le CK^{0.55}\}$ if $t\le K^{-0.46}$ and on the whole plane if $t\ge K^{-0.46}$;
\item[(c)] on $\{|X_1-x_{\mathrm{out}}|\le K^{0.75}\}$, in the strip $|X_2|\le K^{0.40}$;
\item[(d)] at $t=t_{\mathrm{out}}$, in $\{X_1\le x_{\mathrm{out}}-c_0K^{0.009}\}$.
\end{enumerate}
\item[(T5)] \emph{The beam at the two ends.} On the moving tube the guide is negligible at each end. To the requested accuracy, on the collars $|X_1|\le cK^{0.01}$ and $|X_1-x_{\mathrm{out}}|\le cK^{0.01}$ the beam is, in the variables $s=(X_1-x_{\mathrm{end}})/(2K)$ and $z=K_\parallel(X_1-x_{\mathrm{end}}-2K(t-t_{\mathrm{end}}))$,
\begin{equation}\label{s11:collar}
  b^\pm=e^{\I\theta_0}K^{-2}e^{\I K(X_1-x_{\mathrm{end}})-\I K^2(t-t_{\mathrm{end}})}f^\pm(s,X_2,z),
\end{equation}
with a real constant $\theta_0$, and $f^\pm$ has the properties stated in Lemma~\ref{s11:lem:slices} below. At the time $t_{\mathrm{end}}$ of each end the beam is negligible outside the collar (Proposition~\ref{s10:prop:ends}(iv)).
\end{enumerate}
In (T3), (T4) and below, the exponents $0.009,\dots,0.75$ are those of the construction of Section~\ref{s10}; only their order matters here.

\subsubsection*{The two estimates of Section~\ref{s4}}
A true solution is compared with an approximate one by the following two statements, in which $K$ is a large number and all heights have slopes at most $1/2$.
In Section~\ref{s4} the residual $F$ is called $\mathcal E$, and $P$, $S$, $R$, $E$, $\kappa_0$,
$a$ of (L) are $N$, $\tau$, $R_*$, $\Omega$, $\theta'$, $a_0$ there.
\begin{enumerate}
\item[(S)] \emph{Stability} (Corollary~\ref{s4:cor:stab}). Let $I$ be an interval of length at most one. Let $u$ be a smooth solution of \eqref{s4:graph} on $I$, and let $v$ be a smooth height with $\pa_tv=\mathcal{N}(v)+F$. Assume that $u$ and $v$ have slopes at most $1/2$ and bounded derivatives of every order $\ge2$, that $u-v\in C^1(I;H^m)$ for every $m$, and that
\[
  \sup_I\|u-v\|_{H^m}\le C_mK^{m+4}\quad(m\le40),\qquad\int_I\|D^2v\|^2_{L^\infty}dt\le a\log K .
\]
If at one end of $I$ we have $\|u-v\|_{L^2}+\|F\|_{L^1_tH^4}\le K^{-N}$ with $N\ge C_1(1+a)+20$, and $K$ is large depending on $C_{40}$, then
\[
  \sup_{I}\|u-v\|_{L^2}\le K^{-N+C_1(1+a)},\qquad\sup_I\|D^2(u-v)\|_{L^\infty}\le K^{-4} .
\]
Here $C_1$ is an absolute constant.
\item[(L)] \emph{Localized comparison} (Lemma~\ref{s4:lem:local}). Let $\kappa_0>0$ and $a,c\ge0$, and let $N'$ be the accuracy wanted for the derivatives of order at most $6$. Put
\[
  N:=2(N'+c+8)+C(1+a),\qquad m_1:=\max\big(16,\lceil2(N+c)/\kappa_0\rceil\big),
\]
with the constant $C$ of the Gronwall step of Lemma~\ref{s4:lem:local}, and let $K$ be large depending on $\kappa_0,a,c,N'$. Let $1\le P\le K$, let $I$ be an interval of length $S$, and let $R\ge K^{\kappa_0}(P^{-1}+SP)$. Let $u,v$ be as in (S), now with residuals $\pa_tu=\mathcal{N}(u)+F_u$, $\pa_tv=\mathcal{N}(v)+F_v$ such that $D(F_u+F_v)$ is bounded and $F_u-F_v\in C(I;L^2)$, and assume
\begin{gather*}
  \int_I\big(\|D^2u\|^2_{L^\infty}+\|D^2v\|^2_{L^\infty}+\|DF_u\|_{L^\infty}+\|DF_v\|_{L^\infty}\big)dt\le a\log K,\\
  \sup_I\|D^m(u-v)\|_{L^2}\le C_mK^{c}P^m\qquad(m\le m_1).
\end{gather*}
Let $E\subset\mathbb{R}^2$ be closed. If at one end of $I$ the difference $u-v$, and on $I$ the difference $F_u-F_v$, are at most $K^{-N}$ in $L^2$, respectively in $L^1_tL^2$, outside $E$ and at most $K^{c}$ globally, then all derivatives of order at most $6$ of $u-v$ are at most $CK^{-N'}$ in $L^\infty_t(L^2\cap L^\infty)$ at distance at least $R$ from $E$.
\end{enumerate}
The statement (L) says that a difference of two solutions propagates at most with the speed $P$ of the highest frequency present in it, up to the factor $K^{\kappa_0}$. Both statements follow from the midpoint mass \eqref{s4:midpoint}; (L) uses it with a weight. Only finitely many orders enter, and they are fixed in Subsection~\ref{s11:ss:order} before $K$. All heights to which we apply (S) and (L) satisfy the hypotheses on the class. The exact solutions have data with $D^2v\in H^m$ for every $m$, so they differ from their data by a function in $C^1(I;H^m)$, by Lemma~\ref{s4:lem:heights}(iii),(v). The trains are in $C^1(I;H^m)$ by \textup{(T1)}. The other approximate fields are finite sums of wave packets with Schwartz profiles.

\subsubsection*{Order of the constants}\label{s11:ss:order}
The constants are fixed in the following order, and none depends on a later one.
\begin{enumerate}
\item The exponents of Table~\ref{s11:tab}, hence $\theta$ and $\gamma$; the constant $a_0$ of \eqref{s10:curv}, which depends on $\theta$ only; the integer $m_0$ of \eqref{s11:m0}.
\item The constant $b_0$ of the curvature integral of true solutions and then the accuracy $n_*$, by \eqref{s11:b0} and \eqref{s11:nstar}.
\item The accuracy $n_{**}\ge n_*$ required of the common histories, by \eqref{s11:nss}, and a number $n_\dagger> 4(n_{**}+2C_1+250)$. A quantity attached to the level $i$ is called \emph{negligible} if it is at most $K_{i}^{-n_\dagger}$; for a function this is meant in $L^2\cap L^\infty$ with its derivatives of order at most $6$. Tails of Gaussians and of Schwartz functions at a distance $K^{c}$ times their scale are negligible for every choice of $n_\dagger$.
\item The orders of the tails and the range of derivatives. Let $M=m_0+4$ and $B(N)=\lceil 2\gamma^M(N+250)\rceil$. Whenever a product, a cutoff or a change of units must be accurate to $K_i^{-N}$, we require its inputs to have tails of order $B(N)$. This suffices because $K_l\ge C_M^{-1}K_i^{\gamma^{-M}}$ for $l\ge i-M$, the rounding to dyadic numbers changing the logarithms only by bounded amounts. The other factors of a mixed error, differentiated up to order four, cost at most $K_i^{200}$, as explained after \eqref{s11:replace}. For each use of (L) with output order $N'$ we require the input order $N$ of (L) plus two and the derivative range $m_1$ of (L).

 These demands are met by working backwards. We start from the final products and the jumps, pass through \eqref{s11:ufar} and \eqref{s11:Hlocal}, and then through the estimates of the released low parts and (H4). The bound (H4) is always proved afresh, by comparing with zero from a compactly supported value at the final time, with zero residual. Hence the demands never pass through an unbounded chain of histories. The integer $m_{\max}$ is chosen larger than all these finite Sobolev orders, than $1000$ and than the orders used in (S). Finally the accuracies $n_\flat$ of the single fields and of their traces are chosen to meet the resulting demands; where a lemma needs a larger internal order, we use it. In this way a negligible tail always has the higher accuracy that a later estimate asks of it.
\item The size $\varepsilon_1$ of the heights in $\mathcal{H}$, and with it the size $\varepsilon$ of the data in $Y$, so small that Theorem~\ref{s2:thm:apriori} holds for $\delta+\sigma\le m_{\max}$; and finally the bottom frequency $\check K_0$.
\end{enumerate}
Only finitely many Sobolev orders are used, and they are fixed before the size of the data. This is necessary because the smallness threshold of Theorem~\ref{s2:thm:apriori} depends on the range of $\sigma$. Constants denoted by $C$, $c$ depend on the choices of items 1--4 and never on $\check K_0$, on the level $i$ or on the number $n$ of levels. The symbol $o(1)$ refers to $\check K_0\to\infty$, uniformly in $i$ and $n$.

\subsection{Release of a train and the flight to the next level}\label{s11:ss:flight}
At the end of a train the two outcomes differ by order one, but the difference sits on the single wells with alternating signs, at the transverse scale $1/K_\perp$. The lower beam, at the crossing, can only react to an amplitude that is essentially constant across its own width. In this subsection we show that free flight for the time $\tau_1$ makes this conversion. By diffraction, the alternating part of the released beam is focused into one smooth lobe at the transverse distance $\pi\tau_1K_\perp$ from the axis, and we compute its amplitude. We first describe the beam on a time slice.

\begin{definition}\label{s11:def:comb}
Let $\delta_*:=\eta=K^{-\nu/20}$, with $\eta$ from Table~\ref{s10:tab}, so that $\eta^{1/2}=K^{-\nu/40}$. A \emph{comb} at the scales $(K_\parallel,K_\perp)$ is a function of the longitudinal and transverse variables $(x_\parallel,x_\perp)$ of the form
\begin{equation}\label{s11:comb}
  \mathrm{c}(x_\parallel,x_\perp)=\sum_{l\in\mathbb{Z}}p_{l\bmod4}\Big(\eta^{1/2} l,\ \frac{K_\perp x_\perp-l}{\delta_*},\ K_\parallel x_\parallel\Big)
\end{equation}
with four Schwartz functions $p_0,\dots,p_3$ on $\mathbb{R}^3$. It has \emph{size} $A$ if every Schwartz seminorm of the $p_r$ is at most $C(\log K)^{C}A$, with $C$ depending on the seminorm; a comb of size one is a \emph{unit comb}.
\end{definition}
The $l$-th tooth of a comb sits at $x_\perp=l/K_\perp$ and has the width $\delta_*/K_\perp$; about $\eta^{-1/2}$ teeth are occupied. The beam of Section~\ref{s10} lives on the even teeth $l=2n$, and the two classes of wells are $n$ even and $n$ odd; the odd teeth carry only errors. Since the teeth are disjoint up to negligible tails, a product of combs agrees up to negligible errors with a comb of at most the product size, and the $L^2$ norm of a unit comb is bounded by $(\log K)^{C}(\delta_*/(\eta^{1/2} K_\perp K_\parallel))^{1/2}$.

\begin{lemma}[The beam on the time slices of the two ends]\label{s11:lem:slices}
Let $v^\pm=G^\pm+b^\pm$ be the trains of \textup{(T1)--(T5)} and let $f^\pm$ be the envelopes in \eqref{s11:collar} on one of the two collars. Assume, as provided by Proposition~\ref{s10:prop:ends}(iii)--(v):
\begin{enumerate}
\item[(a)] for every $j\le J_1$ (a finite order larger than the Taylor order $J$ below) the functions $(K^{-6/5}D_s)^jf^\pm$ are bounded by $C(\log K)^{C}$, uniformly in $s$, in the norms
\[
  \|g\|_{\mathcal{Y}}:=\Big(\frac{\eta^{1/2} K_\perp}{\delta_*}\Big)^{1/2}\big\|\langle z\rangle^{a_1}D_z^{a_2}((\delta_*/K_\perp)D_{X_2})^{a_3}g\big\|_{L^2(dX_2dz)},\qquad a_1,a_2,a_3\le J_1;
\]
\item[(b)] $f^\pm$ satisfies the envelope equation \eqref{s11:env} below up to an error $K^{-n_\flat}$ in these norms also after $(K^{-6/5}D_s)^j$, $j\le J_1$;
\item[(c)] at the centre of the collar, $f^\pm(0,X_2,z)=\mathrm{c}^\pm_{\flat}(z/K_\parallel,X_2)$ up to $K^{-n_\flat}$ in $\mathcal{Y}$, with unit combs $\mathrm{c}^\pm_\flat$ such that, at the entrance, $\tfrac12(\mathrm{c}^+_\flat-\mathrm{c}^-_\flat)$ is $K^{-\theta}$ times a unit comb, and at the exit
\begin{equation}\label{s11:altern}
  \tfrac12(\mathrm{c}^+_\flat-\mathrm{c}^-_\flat)=a_\Gamma\sum_{n\in\mathbb{Z}}(-1)^n\,\mathrm b_\times(2\eta^{1/2} n,K_\parallel x_\parallel)\,\mathrm{G}\Big(\frac{K_\perp x_\perp-2n}{\delta_*}\Big)+\big(\text{a comb of size }K^{-c}\big).
\end{equation}
Here $a_\Gamma=(\Gamma/c)^{1/2}\approx(\log K)^{1/2}$ is the amplitude $a$ of \eqref{s10:Gamma}, $\mathrm{G}(y)=e^{-y^2/2}$, and $\mathrm b_\times=(1+\I)\sigma_0/(1+\sigma_0^2)$ where $\sigma_0=\tilde\chi$ is the profile of \eqref{s10:profiles}, a fixed smooth compactly
supported function with values in $[0,1]$ on $\mathbb{R}^2$, equal to one near the origin. Absorb the common phase into $\theta_0$, including $e^{\I\Gamma\mathrm NT_c}$ at exit since $\chi=1$ on the support of $\tilde\chi$. The tuned width $\eta_d$ is absorbed into the profile by rescaling with ratio $1+O(K_\parallel^2/K_\perp^2)$, changing the Gaussian by a power-small Schwartz error. The dilation at the centre preserves the comb class to arbitrary prescribed accuracy by Taylor expansion in $\log\vartheta$ on $|\zeta|\le\eta^{-1/4}$ as in Section~\ref{s10}. Its generator costs $O(1/(\eta^{1/2}\delta_*))$ on tooth profiles. Higher frequencies are handled by moments. This common linear operation preserves the entrance difference factor. These arguments give (c) from \eqref{s10:ends}.
\end{enumerate}
Then, for $J,J_1$ and $n_\flat$ large depending on $n'$, on the time slice $t=t_{\mathrm{end}}$ of that end
\begin{equation}\label{s11:slice}
  \Big\|b^\pm(t_{\mathrm{end}})-e^{\I\theta_0}K^{-2}e^{\I K(X_1-x_{\mathrm{end}})}\,\mathrm{c}^\pm(X_1-x_{\mathrm{end}},X_2)\Big\|_{L^2}\le K^{-n'},
\end{equation}
where $\mathrm{c}^\pm$ are unit combs with the same two properties as $\mathrm{c}^\pm_\flat$ in \textup{(c)}, with a smaller $c>0$.
\end{lemma}
The factor $(-1)^n$ in \eqref{s11:altern} is the sign of the antisymmetric state of the two classes of wells; $\mathrm b_\times$ is the function $\mathrm d_\varkappa$ of \eqref{s10:sep} at the end of the train,
where $\varkappa=\pm\tilde\chi$ (Proposition~\ref{s10:prop:ends}(v)).

\begin{proof}
The point is that Section~\ref{s10} describes the beam as a function of the position $s$ along the track, whereas a time slice cuts the beam obliquely: on $t=t_{\mathrm{end}}$ we have $z=K_\parallel(X_1-x_{\mathrm{end}})$ and $s=z/(2KK_\parallel)$. Since the beam has the length $1/K_\parallel$, only the small values $|s|\le K^{\nu/10}/(KK_\parallel)$ matter, and we expand in $s$ about the centre of the collar.

\emph{The envelope equation.} On the collar the guide vanishes and the height \eqref{s11:collar} solves \eqref{s4:graph} over a plane up to the wake, which is negligible there by (T4)(a),(d). On the height \eqref{s11:collar} the operators $D_t$ and $D_{X_1}$ act on $f$ as $-K^2-2KK_\parallel D_z$ and $K+K_\parallel D_z+(2K)^{-1}D_s$. Inserting this in $D_t+D_{X_1}^2+D_{X_2}^2$, the terms $K^2$ and $2KK_\parallel D_z$ cancel, and
\begin{equation}\label{s11:env}
  \Big(1+\frac{K_\parallel}{K}D_z\Big)D_sf+\big(D_{X_2}^2+K_\parallel^2D_z^2\big)f+\frac{1}{4K^2}D_s^2f=\mathcal{P}(f) ,
\end{equation}
where $\mathcal{P}(f)$ collects the nonlinear terms of \eqref{s4:graph}. Since the equation over a plane commutes with rotations of the target, $\mathcal{P}(f)$ contains only terms with one more unconjugated than conjugated factor; a term of degree $d\ge3$ has the coefficient $O(K^{3-d})$ and its factors carry the normalized derivatives $1$, $(K_\parallel/K)D_z$, $K^{-2}D_s$, $K^{-1}D_{X_2}$.

\emph{The $s$-derivatives in terms of the trace.} Put $g_j:=(K^{-6/5}D_s)^jf$. We apply the operator $K^{-6/5}(K^{-6/5}D_s)^{j-1}$ to \eqref{s11:env} and solve for the first term:
\begin{equation}\label{s11:jets}
  g_j=-\frac{K_\parallel}{K}D_zg_j-K^{-6/5}\big(D_{X_2}^2+K_\parallel^2D_z^2\big)g_{j-1}-\frac{K^{6/5}}{4K^2}g_{j+1}+K^{-6/5}\mathcal{P}_{j-1}(g),\qquad j\ge1 .
\end{equation}
We regard the right side as a map of the array $(g_j)_{j\ge1}$, with $g_0$ given. On arrays bounded in $\mathcal{Y}$ this map gains the factor $K^{-1.9\nu}$, term by term. The second term gains
\[
  K^{2\cdot3/5-6/5-2\nu+\nu/10},
\]
because its transverse derivative scale is at most $K^{3/5-\nu+\nu/20}$ (Section~\ref{s10}). The first and the third term have the coefficients $K_\parallel/K$ and $K^{-4/5}$, which are much smaller. In the nonlinear term each additional factor costs its supremum. By Sobolev's inequality in the two variables at the scales of $\mathcal{Y}$, this is at most $K^{0.16}$, against the gain $K^{-6/5}$. Here we first truncate the analytic series in the slope to the needed accuracy, since the slope is $O(K^{-1+.16})$. We also use $K_\perp/\delta_*\le\mathsf S$, so the assumed bounds give the transverse gain directly.

We now substitute. Starting from $g_j=0$ and substituting a fixed number of times, we obtain expressions $g_j^*$ in $g_0$ alone. Each substitution loses a finite number of indices. By (a) and (b), the $g_j^*$ differ from the true $g_j$ by any requested fixed inverse power of $K$.

If $g_0$ is a unit comb, we may evaluate the substitutions on the profiles. Then $D_{X_2}$ costs only $K_\perp/\delta_*$, and products are taken tooth by tooth. So the $g_j^*$ are combs of size $K^{-1.5\nu j}$, up to negligible terms. The substitutions are multilinear. Hence, if two inputs $g_0$ differ by $K^{-\theta}$ times a unit comb, the outputs differ by $K^{-\theta-1.5\nu j}$ times a unit comb.

For the true jets, uniformly on the collar, we argue by induction on the number of substitutions, starting with the actual bounded array. After $l$ substitutions the bound for the index $j$ is a power of $\log K$ times $K^{-1.5\nu\min(l,j)}$, plus the accumulated residual errors. For the linear terms this follows from $\min(l,j-1)+1\ge\min(l+1,j)$. In a nonlinear product the input indices add up to at least $j-1$. So the same inequality holds for the sum of the capped indices, now with the gain $K^{-6/5+.16(d-1)+3-d}$. This proves the bound for the Taylor remainder as well.

\emph{Taylor expansion.} We use (c) for $g_0$ at $s=0$ and define the comb on the time slice by
\[
  \mathrm{c}^\pm\big(z/K_\parallel,X_2\big):=\sum_{j<J}\frac{1}{j!}\Big(\frac{\I K^{6/5}z}{2KK_\parallel}\Big)^jg_j^{*,\pm}(X_2,z) .
\]
Since $K^{6/5}/(KK_\parallel)=K^{\nu}$ and $g_j^*$ has the size $K^{-1.5\nu j}$, each term gains $K^{-\nu/2}$ over the preceding one, the factor $z^j$ being absorbed by the decay of the profiles. Hence $\mathrm{c}^\pm=\mathrm{c}_\flat^\pm+(\text{a comb of size }K^{-\nu/2})$, and the two properties in (c) are inherited, by the remark on differences.

It remains to fix the orders and to bound the remainder. We choose $J$ with $.4\nu J>n'+5$. Then we choose the number of substitutions so that each jet is accurate to $K^{-n'-2\nu J-5}$. Finally we choose $J_1$ to allow for all losses of derivatives, for high moments in $z$ and for one more $z$-derivative, which is needed to take traces, and $n_\flat$ larger than all these orders. On $|z|\le K^{\nu/10}$ the integral Taylor remainder gains $K^{1.1\nu J-1.5\nu J}$, by the uniform bound of the jets. To see this, we take at each $z$ the supremum over $s$ of the weighted $L^2_{X_2}$ norm. By Sobolev's inequality in $z$ it is bounded uniformly in $s$, and we integrate in $z$ using two spare weights. The same argument with more weights controls the region $|z|>K^{\nu/10}$. The errors of the finitely many jets lose at most $K^{1.1\nu J}$ in the inner region. Finally, at the time $t_{\mathrm{end}}$ the beam is negligible outside the collar by Proposition~\ref{s10:prop:ends}(iv), and so is the comb $\mathrm c^\pm$, whose teeth decay rapidly in $K_\parallel x_\parallel$; hence \eqref{s11:slice} holds on the whole plane.
\end{proof}

We turn to the flight. Consider the crossing of the levels $i=j+1$ and $j$ in the units of the lower level $j$, with $K=\check K_j$, the vertex at the origin and the time $0$ at $t_j$. In these units the released beam of the level $i$ has the frequency $\xi_{\mathsf{A}}=\Lambda K\mathbf{e}_i$, $\Lambda=K_i/K_j$, and by \eqref{s11:scaling} and Lemma~\ref{s11:lem:slices} it is at its exit time $-\tau_0-\tau_1'$ equal to
\begin{equation}\label{s11:upperexit}
  m_*\,e^{\I\theta_0}\,|\xi_{\mathsf{A}}|^{-2}\,e^{\I\xi_{\mathsf{A}}\cdot X}\,\mathrm{c}^\pm(x_\parallel,x_\perp),\qquad m_*=(\ell_j/\ell_i)^{1/2},\qquad\tau_1'=c_*K_{\parallel,\mathrm{u}}^{-2},
\end{equation}
up to $K^{-n'}$ in $L^2$, where $(x_\parallel,x_\perp)$ are the coordinates of $X-X_{\mathsf{A}}(-\tau_0-\tau_1')$ in the axes $\mathbf{e}_i,\mathbf{e}_i^\perp$,
\begin{equation}\label{s11:Acentre}
  X_{\mathsf{A}}(t):=2t\,\xi_{\mathsf{A}}-\pi\tau_1'K_{\perp,\mathrm{u}}\,\mathbf{e}_i^\perp,
\end{equation}
and $\mathrm{c}^\pm$ are combs at the scales
\begin{gather*}
  K_{\parallel,\mathrm{u}}=m_*\check K_i^{\alpha_\parallel},\qquad K_{\perp,\mathrm{u}}=m_*\check K_i^{\alpha_\perp},\\
  \text{with}\qquad K_\parallel\le K_{\parallel,\mathrm{u}}\le K_\parallel K^{2\beta},\qquad K_\perp\le K_{\perp,\mathrm{u}}\le K_\perp K^{2\beta}.
\end{gather*}
The position \eqref{s11:Acentre} is the condition \eqref{s11:link}, and $1\le m_*\lesssim K^{\vartheta\beta}$. The two-sided bounds hold because $\check K_i^{\alpha}m_*\asymp K^{\alpha+(\gamma-1)(\alpha+\vartheta)}$ and $(\gamma-1)(\alpha+\vartheta)\le\beta$. Let $\mathbf{n}$ be the unit vector in the direction of $\xi_{\mathsf{A}}-K\mathbf{e}_j$, and let $\zeta=(\zeta_1,\zeta_2)$ be the coordinates of $X-2t\xi_{\mathsf{A}}$ in the axes $\mathbf{n},\mathbf{n}^\perp$. Since the angle between $\mathbf{e}_i$ and $\mathbf{e}_j$ is $K^{-1/10}$ and $\Lambda\to\infty$, we have $|\mathbf{n}-\mathbf{e}_i|\lesssim K^{-1/10}$. Throughout the flight of the upper beam, $\delta_*=\check K_i^{-\nu/20}$, $\eta^{1/2}=\check K_i^{-\nu/40}$ and $a_\Gamma$ are taken at the upper level. The common phase $\theta_0$ in \eqref{s11:upperexit} includes the time phase of the carrier at the initial time.

The crossing takes place at the scales of the following lengths:
\begin{equation}\label{s11:widths}
  \mathsf{r}_\parallel:=\frac{K^\mu}{K_\parallel},\qquad\mathsf{r}_\perp:=\frac{K^\mu}{K_\perp},\qquad\mathsf{r}_{\mathsf{A}}:=\frac{K^{\mu}K_\perp}{K_\parallel^2},\qquad\mathsf{r}_*:=\frac{K^{-10\mu}}{K_\perp},\qquad M_\times:=K^\mu K_\perp ,
\end{equation}
which satisfy $\mathsf{r}_*\ll M_\times^{-1}<\mathsf{r}_\perp\ll\mathsf{r}_\parallel\ll\mathsf{r}_{\mathsf{A}}\ll K\tau_0=K^{-0.04}$. We measure functions $a(\zeta)$ in the seminorms
\begin{equation}\label{s11:semi}
  \|a\|_{(m)}:=\sup_{m_1+m_2\le m}\big\|(\mathsf{r}_*\pa_{\zeta_1})^{m_1}(M_\times^{-1}\pa_{\zeta_2})^{m_2}a\big\|_{L^\infty} .
\end{equation}

\begin{lemma}[Flight]\label{s11:lem:flight}
For every $n_\flat$ there are approximate solutions $\mathsf{A}^\pm$ of \eqref{s4:graph} on $[-\tau_0-\tau_1',-\tau_0]$, with residual at most $K^{-n_\flat}$ in $L^\infty_tH^4$, equal to \eqref{s11:upperexit} at the initial time, such that
\[
  \mathsf{A}^\pm(-\tau_0)=(\Lambda K)^{-2}e^{\I(\xi_{\mathsf{A}}\cdot X-|\xi_{\mathsf{A}}|^2t)}\,\mathrm{a}_\pm(\zeta)+(\text{negligible}),
\]
where $\mathrm{a}_\pm$ are supported in $\{|\zeta_1|\le\mathsf{r}_\parallel,\ |\zeta_2|\le\mathsf{r}_{\mathsf{A}}\}$ and, with $\mathrm{a}_{\mathrm{o}}:=\tfrac12(\mathrm{a}_+-\mathrm{a}_-)$, for every $m$
\begin{equation}\label{s11:Abounds}
  \|\mathrm{a}_\pm\|_{(m)}+\|M_\times^{-1}\pa_{\zeta_1}\mathrm{a}_\pm\|_{(m)}\lesssim\frac{K_\parallel}{K_\perp}K^{\mu},\qquad\Big\|\frac{1}{\mathrm{a}_{\mathrm{o}}(0,\cdot)}\Big\|_{(m)}\lesssim\frac{K_\perp}{K_\parallel}K^{\mu}\quad\text{on }|\zeta_2|\le K^\mu\mathsf{r}_\perp .
\end{equation}
Moreover $\|D^2\mathsf{A}^\pm\|_{L^2_tL^\infty}+\|\mathsf{A}^\pm\|_{L^\infty_tH^{2+\varrho}}\lesssim K^{-c}$ and $\|\mathsf{A}^\pm\|_{L^\infty_tH^{m}}\lesssim(\Lambda K)^{m}$.
\end{lemma}
The first bound in \eqref{s11:Abounds} says that the released beam has spread to the amplitude $K_\parallel/K_\perp$, and the second that its sign-dependent part has at least this amplitude on the whole segment across which the lower beam will pass.

\begin{proof}
\emph{The linear flow.} We write the height as $m_*e^{\I\theta_0}|\xi_{\mathsf{A}}|^{-2}e^{\I(\xi_{\mathsf{A}}\cdot X-|\xi_{\mathsf{A}}|^2t)}$ times an envelope in the variables $z'=K_{\parallel,\mathrm{u}}x_\parallel$, $\eta=K_{\perp,\mathrm{u}}x_\perp$ moving with the centre \eqref{s11:Acentre}. The free flow acts on the envelope, after the time $\tau_1'$, as $e^{\I c_*\pa_{z'}^2}e^{\I\sigma\pa_\eta^2}$ with
\[
  \sigma:=\tau_1'K_{\perp,\mathrm{u}}^2=c_*\check K_i^{2(\alpha_\perp-\alpha_\parallel)}\ge c_*K^{0.17}.
\]
The first factor preserves Schwartz functions of $z'$ uniformly for $c_*\le1$. The second has the kernel $(4\pi\I\sigma)^{-1/2}e^{\I(\eta-\eta')^2/(4\sigma)}$. A unit comb has $L^1(d\eta')$ norm at most $(\log K)^C\delta_*/\eta^{1/2}$ at each fixed $z'$, so the envelope at the time $-\tau_0$ is bounded, with its derivatives at the scales $K_{\parallel,\mathrm{u}}$ and $K_{\perp,\mathrm{u}}/\delta_*\ll M_\times$, by
\[
  (\log K)^C\mathrm{D}_*,\qquad\mathrm{D}_*:=m_*\frac{\delta_*}{\eta^{1/2}\,\sigma^{1/2}}=\frac{m_*\delta_*}{\eta^{1/2}\,c_*^{1/2}}\,\check K_i^{\alpha_\parallel-\alpha_\perp},\qquad K^{-\mu/4}\frac{K_\parallel}{K_\perp}\le\mathrm{D}_*\le K^{\mu/4}\frac{K_\parallel}{K_\perp} .
\]
This is the first bound of \eqref{s11:Abounds}.

\emph{The lobe.} We evaluate the flow of the alternating part \eqref{s11:altern} at the points of the segment $\{\zeta_1=0,\ |\zeta_2|\le K^\mu\mathsf{r}_\perp\}$. Since $|\mathbf{n}-\mathbf{e}_i|\lesssim K^{-1/10}$, on this segment $|x_\parallel|\lesssim K^{-1/10+\mu}\mathsf{r}_\perp$, so $z'=o(1)$, and by \eqref{s11:Acentre} $x_\perp=\pi\tau_1'K_{\perp,\mathrm{u}}+O(K^\mu\mathsf{r}_\perp)$, that is,
\[
  \eta=\pi\sigma+O(K^{2\mu+2\beta}) .
\]
In the integral over the $n$-th tooth put $\eta'=2n+\delta_*y$. Then
\[
  \frac{(\eta-\eta')^2}{4\sigma}=\frac{\eta^2}{4\sigma}-\pi n-\frac{\pi\delta_*y}{2}-\frac{(\eta-\pi\sigma)\eta'}{2\sigma}+\frac{\eta'^2}{4\sigma},
\]
and on the occupied teeth $|\eta'|\le K^{\nu/20}\eta^{-1/2}$, $|y|\le K^{\nu/100}$, so the last three terms are $o(1)$. Hence
\[
  e^{\I(\eta-\eta')^2/(4\sigma)}=e^{\I\eta^2/(4\sigma)}\,(-1)^n\,\big(1+o(1)\big):
\]
at the transverse position $\pi\sigma$ the phase of the free kernel alternates from tooth to tooth exactly as the pattern does, and all teeth add up. With $\mathrm b_{\times,c_*}:=e^{\I c_*\pa_{z'}^2}\mathrm b_\times$ we obtain for the flow of the sum in \eqref{s11:altern}
\begin{multline*}
  \frac{e^{\I\eta^2/(4\sigma)}}{(4\pi\I\sigma)^{1/2}}\,\delta_*\!\int\!\mathrm{G}\,dy\,\sum_n\mathrm b_{\times,c_*}(2\eta^{1/2} n,z')\,(1+o(1))\\
  =\frac{e^{\I\eta^2/(4\sigma)}}{(4\pi\I)^{1/2}}\,\frac{\delta_*}{\eta^{1/2}\,\sigma^{1/2}}\Big(\frac{\sqrt{2\pi}}{2}\int\mathrm b_{\times,c_*}(\ell,0)\,d\ell+o(1)\Big),
\end{multline*}
the sum over $n$ being a Riemann sum with the step $2\eta^{1/2}$ and $z'=o(1)$. Now $\int\mathrm b_\times(\ell,0)d\ell\ne0$, because its real part is $\int\sigma_0/(1+\sigma_0^2)>0$; by continuity the same holds for $\mathrm b_{\times,c_*}$ if $c_*$ is small. This fixes $c_*$. The second term of \eqref{s11:altern} contributes at most $K^{-c}\mathrm{D}_*$ by the bound of the first step. Therefore $|\mathrm{a}_{\mathrm{o}}|\ge c\,a_\Gamma\mathrm{D}_*$ on the segment, and since the derivatives of $\mathrm{a}_{\mathrm{o}}$ at the scale $M_\times$ are bounded by $(\log K)^C\mathrm{D}_*$, the second bound of \eqref{s11:Abounds} follows.

\emph{Nonlinear terms and supports.} The height is a single packet, and the nonlinearity of \eqref{s4:graph} maps a packet with the carrier $\xi_{\mathsf{A}}$ to packets with the same carrier by charge one. We solve by a finite Duhamel iteration for the envelope, in the norms $\|\langle\xi\rangle^m\hat a\|_{L^1}$ and $\|\langle\xi\rangle^m\hat a\|_{L^2}$ with $\xi$ measured at the scales $K_{\parallel,\mathrm{u}}$, $K_{\perp,\mathrm{u}}/\delta_*$. In the first norm the envelope has size at most $K^{\mu/4}$. Indeed each tooth costs a bounded scaled Fourier norm times a rapidly decreasing function of $\eta^{1/2} l$, and $m_*\eta^{-1/2}(\log K)^C\ll K^{\mu/4}$. A term of degree $d\ge3$ has the coefficient $O(|\xi_{\mathsf{A}}|^{3-d})$ after normalization, and the time of flight is $c_*K_{\parallel,\mathrm{u}}^{-2}$. So each step of the iteration gains $K_\parallel^{-2}K^{\mu/2}$. A fixed number of steps gives the residual $K^{-n_\flat}$, and the correction to the free envelope is smaller than $\mathrm{D}_*$ by a power of $K$, with its derivatives; so \eqref{s11:Abounds} is not affected.

We turn to the supports. The free kernel at the frequency scale $L$ moves mass by at most $K^{\mu/8}(L^{-1}+L\tau_1')$, up to negligible tails, and products do not enlarge supports. So throughout the flight the envelope in the moving axes is negligible outside
\[
  |x_\parallel|\le\frac{K^{\mu/4}}{K_\parallel},\qquad|x_\perp|\le K^{\mu/4}\Big(\frac{1}{\eta^{1/2} K_\perp}+\frac{K_{\perp,\mathrm{u}}}{\delta_*}\tau_1'\Big)\le K^{\mu/2}\frac{K_\perp}{K_\parallel^2},
\]
which, with the shift in \eqref{s11:Acentre} and the tilt of the axes, lies inside $\{|\zeta_1|\le\mathsf{r}_\parallel/2,\ |\zeta_2|\le\mathsf{r}_{\mathsf{A}}/2\}$; here we use $K^{-1/10}\mathsf{r}_{\mathsf{A}}\ll\mathsf{r}_\parallel$. We cut off there. The cutoff varies at the scales $\mathsf{r}_\parallel,\mathsf{r}_{\mathsf{A}}\gg M_\times^{-1}$ and is harmless. The bound for $M_\times^{-1}\pa_{\zeta_1}\mathrm{a}_\pm$ holds because the envelope varies along the track at the scale $K_{\parallel,\mathrm{u}}\ll M_\times$.

The assertion on the free kernel is proved as follows. We discard frequencies larger than $K^{\mu/32}$ times either scale, using higher Fourier weights, and rescale the kernel to these cutoffs. Outside the stated enlargement in one coordinate, the derivative of the phase in that variable dominates the quadratic part of the phase and a fixed power of $K$. Repeated integration by parts then gives tails that are integrable to any order, also after differentiation. Each of the finitely many propagation steps may use a fixed fraction of the enlargement.

Finally, the sizes. The $L^2$ norm of the envelope is $K^{\mu/4}(K_\perp K_\parallel)^{-1/2}$. So the norm of the height in $H^{2+\varrho}$ is at most
\[
  (\Lambda K)^{\varrho}K^{\mu/4}(K_\perp K_\parallel)^{-1/2}\le K^{-c}
\]
by \eqref{s11:margin}, and $\|D^2\mathsf{A}^\pm\|_{L^2_tL^\infty}\lesssim K^{\mu/4}(\tau_1')^{1/2}\le K^{-c}$.
\end{proof}

\subsection{The crossing}\label{s11:ss:crossing}
The flying beam of the level $j+1$ now meets the beam of the level $j$ at the vertex $\mathbf{x}_j$, and the crossing turns the lobe into the initial asymmetry of the level $j$. We keep the units of the lower level $j$, with $K=\check K_j$, the vertex at the origin and the time $0$ at $t_j$, and the notation \eqref{s11:widths}, \eqref{s11:semi}.

The released beam $\mathsf{A}$ of the level $j+1$, of frequency $\xi_{\mathsf{A}}=\Lambda K\mathbf{e}_{j+1}$, overtakes the beam $\mathsf{D}$ of the level $j$, of frequency $\xi_{\mathsf{D}}=K\mathbf{e}_j$. A cubic interaction of $\mathsf{A}$ with $\mathsf{D}$ alone only changes the phase of $\mathsf{D}$ by a multiple of $|\mathsf{A}|^2$, which does not see the sign of $\mathsf{A}$ in a useful way. To make $\mathsf{D}$ depend \emph{linearly} on $\mathsf{A}$ we add two auxiliary packets $\mathsf{B}_*$, $\mathsf{C}$ whose frequencies complete a rectangle. Let
\[
  \xi_{\mathsf{A}}-\xi_{\mathsf{D}}=\mathsf{q}\,\mathbf{n},\qquad|\mathbf{n}|=1,\ \mathsf{q}>0;\qquad\xi_{\mathsf{C}}:=\xi_{\mathsf{D}}+\mathsf{q}\,\mathbf{n}^\perp,\qquad\xi_{\mathsf{B}}:=\xi_{\mathsf{A}}+\mathsf{q}\,\mathbf{n}^\perp .
\]
Then $\mathsf{q}=(1+o(1))\Lambda K$, and
\begin{equation}\label{s11:rect}
  \xi_{\mathsf{A}}-\xi_{\mathsf{B}}+\xi_{\mathsf{C}}=\xi_{\mathsf{D}},\qquad|\xi_{\mathsf{A}}|^2-|\xi_{\mathsf{B}}|^2+|\xi_{\mathsf{C}}|^2=|\xi_{\mathsf{D}}|^2 ;
\end{equation}
the second identity holds because $|\xi_{\mathsf{D}}+\mathsf{q}\mathbf{n}|^2-|\xi_{\mathsf{D}}+\mathsf{q}\mathbf{n}+\mathsf{q}\mathbf{n}^\perp|^2+|\xi_{\mathsf{D}}+\mathsf{q}\mathbf{n}^\perp|^2-|\xi_{\mathsf{D}}|^2=-2\mathsf{q}^2\,\mathbf{n}\cdot\mathbf{n}^\perp=0$. So the product $\mathsf{A}\bar{\mathsf{B}}_*\mathsf{C}$ oscillates in space and in time exactly as $\mathsf{D}$ does.

A packet $\mathsf{P}\in\{\mathsf{A},\mathsf{B}_*,\mathsf{C},\mathsf{D}\}$ \emph{with the envelope} $a_{\mathsf{P}}$ is the height
\[
  K^{-2}\,e^{\I(\xi_{\mathsf{P}}\cdot X-|\xi_{\mathsf{P}}|^2t)}\,a_{\mathsf{P}}(\zeta^{\mathsf{P}}),
\]
where $\zeta^{\mathsf{P}}=(\zeta^{\mathsf{P}}_1,\zeta^{\mathsf{P}}_2)$ are the coordinates of $X-2t\xi_{\mathsf{P}}$ in the axes $\mathbf{n},\mathbf{n}^\perp$.
The variables $\zeta^{\mathsf{P}}$ are constant along the rays of the packet, so a free packet has a constant envelope up to dispersion.

\begin{proposition}[Crossing]\label{s11:prop:crossing}
Let $\mathrm{a}_\pm$ be smooth functions supported in $\{|\zeta_1|\le\mathsf{r}_\parallel,|\zeta_2|\le\mathsf{r}_{\mathsf{A}}\}$ which satisfy \eqref{s11:Abounds}, and let $\mathrm{d}_0,\mathrm{d}_1$ be smooth functions supported in $\{|\zeta_1|\le\mathsf{r}_\parallel,|\zeta_2|\le\mathsf{r}_\perp\}$ with $\|\mathrm{d}_0\|_{(m)}+\|\mathrm{d}_1\|_{(m)}\lesssim K^\mu$ for every $m$. Then for every $n_\flat$ there are, for $K\ge K(n_\flat)$, two smooth heights $\mathsf{X}^+,\mathsf{X}^-$ on $[-\tau_0,\tau_0]\times\mathbb{R}^2$ with
\begin{equation}\label{s11:Xres}
  \|\pa_t\mathsf{X}^\pm-\mathcal{N}(\mathsf{X}^\pm)\|_{L^\infty_tH^4}\le K^{-n_\flat}
\end{equation}
and the following properties.
\begin{enumerate}
\item[(i)] At the time $-\tau_0$, $\mathsf{X}^\pm$ is the sum of four packets. The envelope of $\mathsf{A}$ is $\Lambda^{-2}\mathrm{a}_\pm$. The envelopes of $\mathsf{B}_*$, $\mathsf{C}$ and $\mathsf{D}$ are the same for the two signs.
\item[(ii)] At the time $\tau_0$, $\mathsf{X}^\pm$ is the sum of four packets, and the envelope of $\mathsf{D}$ is $\mathrm{d}_0\pm K^{-\theta}\mathrm{d}_1+\mathrm{e}_\pm$, where $\|\mathrm{e}_\pm\|_{(m)}\le K^{-n_\flat}$ for each fixed $m$ and $K$ sufficiently large depending on $m$, and $\mathrm{e}_\pm$ is supported in $\{|\zeta_1|\lesssim\mathsf{r}_\parallel,|\zeta_2|\lesssim\mathsf{r}_\perp\}$.
\item[(iii)] At all times $\mathsf{X}^\pm$ is the sum of the four packets and of a remainder. The envelopes satisfy
\begin{center}
\begin{tabular}{lll}
\toprule
packet & support of the envelope & size in the seminorms \eqref{s11:semi}\\
\midrule
$\mathsf{A}$ & $|\zeta_1^{\mathsf{A}}|\lesssim\mathsf{r}_\parallel$,\quad$|\zeta_2^{\mathsf{A}}|\lesssim\mathsf{r}_{\mathsf{A}}$ & $\Lambda^{-2}(K_\parallel/K_\perp)K^{\mu}$\\
$\mathsf{B}_*$ & $|\zeta_1^{\mathsf{B}}|\lesssim\mathsf{r}_\perp$,\quad$|\zeta_2^{\mathsf{B}}|\lesssim\mathsf{r}_\parallel$ & $K^{24\mu}$\\
$\mathsf{C}$ & $|\zeta_1^{\mathsf{C}}|\lesssim\mathsf{r}_\parallel$,\quad$|\zeta_1^{\mathsf{C}}+\zeta_2^{\mathsf{C}}|\lesssim\mathsf{r}_\perp$ & $K^{24\mu}$\\
$\mathsf{D}$ & $|\zeta_1^{\mathsf{D}}|\lesssim\mathsf{r}_\parallel$,\quad$|\zeta_2^{\mathsf{D}}|\lesssim\mathsf{r}_\perp$ & $K^{\mu}$\\
\bottomrule
\end{tabular}
\end{center}
and the remainder is supported where at least two of these four regions meet; it vanishes at $t=\pm\tau_0$.
\item[(iv)] $\|\mathsf{X}^\pm\|_{L^\infty_tH^{2+\varrho+m}}\lesssim K^{-c}(\Lambda K)^m$ for $m\ge0$ and $\|D^2\mathsf{X}^\pm\|_{L^2_tL^\infty}\lesssim K^{-c}$, with some $c>0$.
\end{enumerate}
\end{proposition}

In the application, $\mathrm{a}_\pm$ are given by Lemma~\ref{s11:lem:flight}, and $\mathrm{d}_0\pm K^{-\theta}\mathrm{d}_1$ are the envelopes with which the two trains of the level $j$ begin. The proposition produces the auxiliary packets and the incoming beam $\mathsf{D}$, the same for both signs. With them, the sign of the upper train decides in which of its two states the lower train begins.

We make the choice of $\mathrm d_0,\mathrm d_1$ explicit. We take the entrance combs in \eqref{s11:slice}, with the common phase chosen to match the carrier at $t=\tau_0$. We form their half-sum and $K^\theta$ times their half-difference; both are unit combs. We rotate them from the axis $\mathbf e_j$ to the axis $\mathbf n$ and cut them off smoothly in the required rectangle. The lost tails are negligible since the transverse width is $O((\eta^{1/2} K_\perp)^{-1})$ up to Schwartz decay and $K^{-1/10}K_\parallel^{-1}\ll K_\perp^{-1}$. Derivatives cost at most $O(K_\perp/\delta_*)\ll M_\times$, so these are admissible $\mathrm d_0,\mathrm d_1$.

Before the proof we compute the leading term; this explains the shape of the auxiliary packets and the value of $\theta$. The cubic part of $\mathcal{N}$ is
\begin{equation}\label{s11:cubic}
  \mathcal{N}_3(v)=-\frac{\I}{2}\sum_{j}\pa_j\Big(\overline{\pa_jv}\,\sum_h(\pa_hv)^2\Big) .
\end{equation}
Indeed, in complex notation $J_0=\I$, $g^{jh}=\delta_{jh}-\Re(\pa_jv\,\overline{\pa_hv})+O(|Dv|^4)$ and $S(Dv)w=w-\tfrac12\sum_h(\pa_hv)^2\,\bar w+O(|Dv|^4|w|)$, so the cubic part of $J_0S(Dv)g^{jh}\pa_{jh}v$ is
\[
  -\frac{\I}{2}\sum_h(\pa_hv)^2\,\overline{\Delta v}-\I\sum_{j,h}\overline{\pa_jv}\,\pa_hv\,\pa_{jh}v,
\]
which is \eqref{s11:cubic}. Insert the sum of the four packets and keep, in the term proportional to $\mathsf{A}\bar{\mathsf{B}}_*\mathsf{C}$, the derivatives that fall on the phases. The inner sum gives $2(\I\xi_{\mathsf{A}})\cdot(\I\xi_{\mathsf{C}})$, the conjugated factor $-\I\xi_{\mathsf{B}}$ and the outer derivative $\I\xi_{\mathsf{D}}$ by \eqref{s11:rect}, so this term is
\[
  \I\,(\xi_{\mathsf{A}}\cdot\xi_{\mathsf{C}})(\xi_{\mathsf{B}}\cdot\xi_{\mathsf{D}})\,K^{-6}\,e^{\I(\xi_{\mathsf{D}}\cdot X-|\xi_{\mathsf{D}}|^2t)}\,a_{\mathsf{A}}\,\overline{a_{\mathsf{B}}}\,a_{\mathsf{C}} .
\]
It is a source for the packet $\mathsf{D}$. Since $\mathbf{e}_{j+1}-\mathbf{e}_j=o(1)$ and $\Lambda\to\infty$, the vector $\mathbf{n}$ is $o(1)$ close to $\mathbf{e}_j$, and
\begin{equation}\label{s11:rho}
  \mathsf{c}_\times:=\frac{(\xi_{\mathsf{A}}\cdot\xi_{\mathsf{C}})(\xi_{\mathsf{B}}\cdot\xi_{\mathsf{D}})}{\Lambda^2K^4}=1+o(1) .
\end{equation} In fact the two dot products are identical since $\mathbf n\cdot\mathbf n^\perp=0$. Both are $\xi_{\mathsf A}\cdot\xi_{\mathsf D}+\mathsf q\mathbf n^\perp\cdot\xi_{\mathsf D}=\Lambda K^2(1+O(K^{-1/10}))$.
In the frame of $\mathsf{D}$, that is, in the variables $\zeta=\zeta^{\mathsf{D}}$, the other three packets move with the velocities $2\mathsf{q}\mathbf{n}$, $2\mathsf{q}(\mathbf{n}+\mathbf{n}^\perp)$, $2\mathsf{q}\mathbf{n}^\perp$, so that
\begin{equation}\label{s11:intercepts}
  \zeta^{\mathsf{A}}=(\zeta_1-2\mathsf{q}t,\ \zeta_2),\qquad\zeta^{\mathsf{B}}=(\zeta_1-2\mathsf{q}t,\ \zeta_2-2\mathsf{q}t),\qquad\zeta^{\mathsf{C}}=(\zeta_1,\ \zeta_2-2\mathsf{q}t) .
\end{equation}
With $a_{\mathsf{A}}=\Lambda^{-2}\mathrm{a}_\pm$ the half-difference $d_{\mathrm{o}}$ of the two envelopes of $\mathsf{D}$ therefore satisfies, to leading order,
\begin{equation}\label{s11:lead0}
  \pa_td_{\mathrm{o}}(t,\zeta)=\I\mathsf{c}_\times\,\mathrm{a}_{\mathrm{o}}(\zeta_1-2\mathsf{q}t,\zeta_2)\,\overline{a_{\mathsf{B}}}(\zeta_1-2\mathsf{q}t,\zeta_2-2\mathsf{q}t)\,a_{\mathsf{C}}(\zeta_1,\zeta_2-2\mathsf{q}t) .
\end{equation}
We want the integral in time of the right side to be a prescribed function of $\zeta$. Let $\mathsf{B}_*$ be a thin wall across the relative velocity: its envelope is concentrated on $|\zeta_1^{\mathsf{B}}|\lesssim\mathsf{r}_*$. Then only the times with $2\mathsf{q}t=\zeta_1+O(\mathsf{r}_*)$ contribute, and at these times $\zeta^{\mathsf{C}}=(\zeta_1,\zeta_2-\zeta_1)$ up to $O(\mathsf{r}_*)$. So if the envelope of $\mathsf{C}$ is $\varkappa(\zeta^{\mathsf{C}}_1,\zeta^{\mathsf{C}}_1+\zeta^{\mathsf{C}}_2)$, the point $\zeta$ of the lower beam sees the value $\varkappa(\zeta)$, multiplied by $\mathrm{a}_{\mathrm{o}}(0,\zeta_2)$ and by the mass of the wall. The map from the \emph{control} $\varkappa$ to the outcome is then a multiplication operator to leading order, and it is inverted by a division; this is why we needed the lower bound in \eqref{s11:Abounds}.

\begin{proof}[Proof of Proposition~\ref{s11:prop:crossing}]
\emph{Step 1: the auxiliary packets.} Fix a real function $\varphi_0\in C_c^\infty(\mathbb{R})$ with $\int\varphi_0=1$ and a real cutoff $\varphi_1\in C_c^\infty(\mathbb{R})$ equal to one on $[-4,4]$. Given a control $\varkappa$, supported in $\{|\zeta_1|\le\mathsf{r}_\parallel,|\zeta_2|\lesssim\mathsf{r}_\perp\}$ with $\|\varkappa\|_{(m)}\lesssim K^{3\mu}$, the envelopes of $\mathsf{B}_*$ and $\mathsf{C}$ at the time $-\tau_0$ are
\begin{equation}\label{s11:BC}
  a_{\mathsf{B}}=K^{20\mu}\,\varphi_0\big(\zeta^{\mathsf{B}}_1/\mathsf{r}_*\big)\,\varphi_1\big(\zeta^{\mathsf{B}}_2/\mathsf{r}_\parallel\big),\qquad a_{\mathsf{C}}=K^{20\mu}\,\varkappa\big(\zeta^{\mathsf{C}}_1,\ \zeta^{\mathsf{C}}_1+\zeta^{\mathsf{C}}_2\big).
\end{equation}
They have the supports of the table in (iii) and the size $K^{23\mu}$ in the seminorms \eqref{s11:semi}: a derivative in $\zeta_1$ of $a_{\mathsf{C}}$ falls also on the second argument of $\varkappa$, where it costs $M_\times$, and $\mathsf{r}_*M_\times=K^{-9\mu}$.

\emph{Step 2: the system for the envelopes.} For integers $j,k$ let
\[
  \xi_{jk}:=\xi_{\mathsf{D}}+j\mathsf{q}\mathbf{n}+k\mathsf{q}\mathbf{n}^\perp,\qquad\omega_{jk}:=|\xi_{\mathsf{D}}|^2+j\big(|\xi_{\mathsf{A}}|^2-|\xi_{\mathsf{D}}|^2\big)+k\big(|\xi_{\mathsf{C}}|^2-|\xi_{\mathsf{D}}|^2\big),
\]
so that the labels $(0,0),(1,0),(0,1),(1,1)$ are $\mathsf{D},\mathsf{A},\mathsf{C},\mathsf{B}_*$, by \eqref{s11:rect}. We look for
\[
  \mathsf{X}=K^{-2}\sum_{j,k}e^{\I(\xi_{jk}\cdot X-\omega_{jk}t)}a_{jk}(t,X) .
\]
The equation \eqref{s4:graph} commutes with the rotations $v\mapsto e^{\I\alpha}v$ of the target. Hence every monomial of the Taylor expansion of $\mathcal{N}$ has one more unconjugated than conjugated factor. A product of terms with the labels $(j_1,k_1),\dots$ therefore has the label $\sum\pm(j_m,k_m)$, with the sign minus for the conjugated factors, and the family of labels is closed under the nonlinearity. We write $\mathcal{N}(v)=\I\Delta v+\mathcal{N}_{\ge3}(v)$. Let $\mathcal{N}_{jk}(a)$ be $K^2e^{-\I(\xi_{jk}\cdot X-\omega_{jk}t)}$ times the part of $\mathcal{N}_{\ge3}(\mathsf{X})$ with the label $(j,k)$. Then the equation becomes
\begin{equation}\label{s11:labels}
  \big(\pa_t+2\xi_{jk}\cdot\nabla\big)a_{jk}-\I\Delta a_{jk}+\I\,\mathsf{q}^2\big(j(j-1)+k(k-1)\big)a_{jk}=\mathcal{N}_{jk}(a) .
\end{equation}
The coefficient of the last term on the left is $\I(|\xi_{jk}|^2-\omega_{jk})$, and
\[
  |\xi_{jk}|^2-\omega_{jk}=(j^2+k^2)\mathsf{q}^2-(j+k)\mathsf{q}^2=\mathsf{q}^2\big(j(j-1)+k(k-1)\big),
\]
since $|\xi_{\mathsf{A}}|^2-|\xi_{\mathsf{D}}|^2=2\mathsf{q}\,\mathbf{n}\cdot\xi_{\mathsf{D}}+\mathsf{q}^2$ and similarly for $\mathsf{C}$. This number vanishes exactly at the four corners and is at least $2\mathsf{q}^2$ at all other labels. So the four packets are resonant and are transported along their rays, while every other label is forced, and \eqref{s11:labels} is solved for it by division.

We solve \eqref{s11:labels} approximately by iteration, with $\mathcal{N}$ replaced by its Taylor polynomial of a high odd degree. The iterate $a^{(0)}$ consists of the four envelopes transported along their rays without change: $\Lambda^{-2}\mathrm{a}_\pm$, \eqref{s11:BC}, and $\mathrm{d}_0$ for $\mathsf{D}$. Given $a^{(p)}$, at the corners $\mathsf{P}=\mathsf{A},\mathsf{B}_*,\mathsf{C}$ we let $a^{(p+1)}_{\mathsf{P}}$ solve
\[
  \big(\pa_t+2\xi_{\mathsf{P}}\cdot\nabla\big)a^{(p+1)}_{\mathsf{P}}=\I\Delta a^{(p)}_{\mathsf{P}}+\mathcal{N}_{\mathsf{P}}(a^{(p)})
\]
with the prescribed value at $t=-\tau_0$. For $\mathsf{D}$ we treat the two signs together. Let $d_{\mathrm{e}}$ and $d_{\mathrm{o}}$ be the half-sum and the half-difference of the two envelopes. Both solve the same transport equation with the half-sum and the half-difference of the right sides; we prescribe
\begin{equation}\label{s11:Dbc}
  d^{(p+1)}_{\mathrm{e}}(\tau_0)=\mathrm{d}_0,\qquad d^{(p+1)}_{\mathrm{o}}(-\tau_0)=0 .
\end{equation}
Thus the common part of $\mathsf{D}$ is integrated backwards from its target, and the sign-dependent part forwards from zero: the incoming beam is the same for both signs by construction. At a label which is not a corner we put
\[
  a^{(p+1)}_{jk}:=\frac{-\I}{\mathsf{q}^2(j(j-1)+k(k-1))}\Big(\mathcal{N}_{jk}(a^{(p)})-\big(\pa_t+2\xi_{jk}\cdot\nabla-\I\Delta\big)a^{(p)}_{jk}\Big) .
\]

\emph{Step 3: estimates.} We measure envelopes in the seminorms \eqref{s11:semi}, extended by the time derivative $(\mathsf{r}_*/(\Lambda K))\pa_t$. All bounds below hold for every order; each step of the iteration uses finitely many more derivatives than the preceding one. Let all envelopes be bounded by $K^{24\mu}$. A monomial of degree $d\ge3$ in $\mathcal{N}_{jk}$ contains $d+1$ derivatives. Each of them costs at most $C\Lambda K$, because the envelopes vary at scales at least $\mathsf{r}_*\gg(\Lambda K)^{-1}$, and the normalization contributes $K^{2-2d}$. So
\begin{equation}\label{s11:Nbound}
  \|\mathcal{N}_{jk}(a)\|_{(m)}\lesssim\sum_{d\ge3}K^{3-d}\Lambda^{d+1}K^{24\mu d}\lesssim\Lambda^4K^{72\mu},
\end{equation}
and a difference of two arguments is estimated in the same way. Each step of the iteration gains a power of $K$, for three reasons. The integration along a ray lasts at most $2\tau_0$, so the nonlinear term gains $\tau_0\Lambda^4K^{48\mu}\le K^{-1}$ relative to its argument. The dispersion gains
\begin{equation}\label{s11:lingain}
  \tau_0\,\mathsf{r}_*^{-2}=K^{-1.04+2\alpha_\perp+20\mu}\le K^{-0.45} .
\end{equation}
At the other labels the division gains $\mathsf{q}^{-2}\Lambda K\mathsf{r}_*^{-1}\approx(\Lambda K\mathsf{r}_*)^{-1}\le K^{-0.7}$ on the linear part and $\mathsf{q}^{-2}\Lambda^4K^{48\mu}$ on the nonlinear part. Consequently the increments $a^{(p+1)}-a^{(p)}$ decrease by the factor $K^{-0.45}$ at each step, and the bound $K^{24\mu}$ is preserved. After a fixed number of steps, \eqref{s11:labels} holds up to $K^{-n_\flat-20}$ at every label. The Taylor remainder is bounded by a high power of the slope, which is $O(\Lambda K^{-1+24\mu})$. The supports are bounded (Step 4), so these bounds in the supremum norm imply \eqref{s11:Xres}. The loss $(\Lambda K)^{6}$ from four derivatives and from the area of the support is covered by taking more steps.

The time derivatives are treated in the same way. A normalized time derivative of a transport integral falls on the translated integrand, where it costs one extra normalized spatial derivative, and on the endpoints. Each endpoint term gains $\mathsf r_*/(\Lambda K)\ll\tau_0$ in place of the duration. Repeating the argument proves the same estimates including time derivatives.

\emph{Step 4: supports.} We claim that at every step the four envelopes are supported in the regions of the table, with constants that grow with the step. In the frame of $\mathsf{D}$ and with \eqref{s11:intercepts}, consider the three \emph{thin coordinates}
\[
  \zeta_1-2\mathsf{q}t\ \ (\text{of }\mathsf{B}_*),\qquad\zeta_1+\zeta_2-2\mathsf{q}t\ \ (\text{of }\mathsf{C}),\qquad\zeta_2\ \ (\text{of }\mathsf{D}).
\]
Each is constant along the rays of its packet, and the second is the sum of the other two.

We now substitute, in the expression of an iterate, the formulas for the labels which are not corners, until only corner envelopes appear. A term with the output label $\mathsf{P}$ is then a product of corner envelopes whose labels, added with signs of total sum one, give $\mathsf{P}$. If only two corners different from $\mathsf{P}$ occurred, the result would lie on the line through these two corners, which does not contain $\mathsf{P}$. So such a term either contains a factor with the label $\mathsf{P}$, and is supported in the region of $\mathsf{P}$, or it contains all three other corners.

In the second case two of the thin coordinates are $O(\mathsf{r}_\perp)$ on the support; for $\mathsf{A}$ we use $|\zeta_1-2\mathsf{q}t|\lesssim\mathsf{r}_\perp$ from $\mathsf{B}_*$. Hence the third thin coordinate is $O(\mathsf{r}_\perp)$ as well. The long coordinate $\zeta_1$ of $\mathsf{C}$ and $\mathsf{D}$ is $O(\mathsf{r}_\parallel)$, because one of these two packets is present. For $\mathsf{B}_*$ the long coordinate is
\[
  \zeta^{\mathsf{B}}_2=(\zeta_1+\zeta_2-2\mathsf{q}t)-\zeta_1=O(\mathsf{r}_\parallel),
\]
and for $\mathsf{A}$ it is $\zeta_2^{\mathsf{A}}=\zeta_2=O(\mathsf{r}_\perp)\ll\mathsf{r}_{\mathsf{A}}$. The term $\I\Delta a_{\mathsf{P}}$ does not enlarge supports. This proves the claim.

Two further facts complete (i) and (iii). The coordinate $\zeta_1$ is constant along the rays of both $\mathsf{C}$ and $\mathsf{D}$, so for these two packets the bound $|\zeta_1|\le\mathsf{r}_\parallel$ is preserved without any enlargement. A label which is not a corner needs two different corners at the same point, which gives the statement on the remainder in (iii). At the times $\pm\tau_0$ the centres of the four packets are at mutual distances at least $2\mathsf{q}\tau_0\ge\Lambda K^{-0.04}$, much more than the largest width $\mathsf{r}_{\mathsf{A}}\le K^{-0.09+\mu}$. So no two regions meet there, and the remainder vanishes. Hence (i) holds; the half-difference of the incoming $\mathsf{D}$ vanishes by \eqref{s11:Dbc}.

By Step 3 the corrections to the transported envelopes are at most $K^{24\mu}\cdot K^{-0.45}$, which is less than the smallest size in the table, $\Lambda^{-2}(K_\parallel/K_\perp)K^{\mu}\ge K^{-0.1}$. This gives the sizes in (iii).

\emph{Step 5: the map from the control to the outcome.} Let $\mathfrak{F}_\times(\varkappa):=K^{\theta}d_{\mathrm{o}}(\tau_0)$ for the last iterate. We show that
\begin{equation}\label{s11:signedmap}
  \mathfrak{F}_\times(\varkappa)=\mathfrak{L}_\times\,\varkappa+\mathfrak{E}_\times(\varkappa),\qquad\mathfrak{L}_\times(\zeta):=\I\mathsf{c}_\times\,\frac{K^{\theta+40\mu}\,\mathsf{r}_*}{2\mathsf{q}}\,\mathrm{a}_{\mathrm{o}}(0,\zeta_2),
\end{equation}
where for controls $\varkappa,\varkappa'$ as in Step 1
\begin{equation}\label{s11:Ebound}
  \|\mathfrak{E}_\times(0)\|_{(m)}\lesssim K^{-6\mu},\qquad\|\mathfrak{E}_\times(\varkappa)-\mathfrak{E}_\times(\varkappa')\|_{(m)}\lesssim K^{-6\mu}\|\varkappa-\varkappa'\|_{(m+C)} .
\end{equation}
The half-difference $d_{\mathrm{o}}$ is produced only by terms that contain the envelope of $\mathsf{A}$ or a quantity already depending on the sign, since the data of $\mathsf{B}_*$, $\mathsf{C}$ and the target $\mathrm{d}_0$ are common. We split the right side of its transport equation into the cubic term evaluated on the transported envelopes $a^{(0)}$, with all derivatives on the phases, and the rest.

\emph{The rest.} Compared with the size $\tau_0\Lambda^4K^{72\mu}$ of the integrated cubic term \eqref{s11:Nbound}, every other term is smaller by one of three factors.
\begin{enumerate}
\item[(a)] The factor $\tau_0\mathsf r_*^{-2}$, if an envelope $a^{(0)}$ is replaced by a correction (Step 3), or if the term is the dispersion $\I\Delta d_{\mathrm{o}}$ of a part of $d_{\mathrm{o}}$ that was itself produced by the nonlinearity.
\item[(b)] The factor $\Lambda^2K^{48\mu-2}$, for terms of degree at least five.
\item[(c)] The factor $(K\mathsf{r}_*)^{-1}$, if a derivative falls on an envelope.
\end{enumerate}
The largest of these factors is the first, by \eqref{s11:lingain}. Multiplied by $K^\theta$, the rest is at most
\[
  K^{\theta}\cdot\tau_0\Lambda^4K^{72\mu}\cdot\tau_0\mathsf{r}_*^{-2}=K^{-1.08+4\alpha_\perp-\alpha_\parallel+5\beta+62\mu}\le K^{-0.11},
\]
because $4\alpha_\perp-\alpha_\parallel<1.16-0.19$. The same bound holds for differences, with the factor $\|\varkappa-\varkappa'\|$, since only $a^{(0)}_{\mathsf{C}}$ depends on the control at the initial step, and it depends on it linearly. In more detail, the transported odd part of $\mathsf D$ starts at zero, so every term of the odd part contains at least one nonlinear interaction. After the direct cubic term is extracted, all remaining terms carry one of the factors (a)--(c). For a difference of two controls we change one transported input at a time in each of these finitely many expressions. The fixed number of derivatives lost in this way is absorbed by the seminorm of order $m+C$ in \eqref{s11:Ebound}.

\emph{The cubic term on the transported envelopes.} The labels of the four corners are the vertices of a unit square, so the label $(0,0)$ is obtained as $\mathsf{P}_1-\mathsf{P}_2+\mathsf{P}_3$ only in the ways $\mathsf{D}-\mathsf{P}+\mathsf{P}$ and $\mathsf{A}-\mathsf{B}_*+\mathsf{C}$, up to the order of the two unconjugated factors. Among these, the terms which depend on the sign are $|a_{\mathsf{A}}|^2a_{\mathsf{D}}$ and $a_{\mathsf{A}}\overline{a_{\mathsf{B}}}a_{\mathsf{C}}$. The first is the phase shift mentioned at the beginning. It does not depend on $\varkappa$, and its contribution to $\mathfrak{F}_\times$ is at most
\[
  K^{\theta}\cdot\Lambda^4\Big(\Lambda^{-2}\frac{K_\parallel}{K_\perp}K^{\mu}\Big)^2K^{\mu}\cdot\frac{\mathsf{r}_\parallel}{\mathsf{q}}\lesssim K^{\theta-1-\beta+\alpha_\parallel-2\alpha_\perp+4\mu}=K^{-26\mu}:
\]
the three factors are the coefficient, the size of $|a_{\mathsf{A}}|^2a_{\mathsf{D}}$, and the time $\mathsf{r}_\parallel/\mathsf{q}$ during which $\mathsf{A}$, of length $\mathsf{r}_\parallel$ in the direction $\mathbf{n}$, covers a given point of $\mathsf{D}$. This term belongs to $\mathfrak{E}_\times(0)$. The second term is \eqref{s11:lead0} with \eqref{s11:BC}. Integrating in time and substituting $y=\zeta_1-2\mathsf{q}t$, $dt=-dy/(2\mathsf{q})$ and reversing limits, we get for its contribution to $\mathfrak{F}_\times$
\begin{equation}\label{s11:lead}
  \I\mathsf{c}_\times\,\frac{K^{\theta+40\mu}}{2\mathsf{q}}\int\mathrm{a}_{\mathrm{o}}(y,\zeta_2)\,\varphi_0\big(y/\mathsf{r}_*\big)\,\varkappa\big(\zeta_1,\zeta_2+y\big)\,dy .
\end{equation}
Here we used that $\zeta^{\mathsf{C}}_1+\zeta^{\mathsf{C}}_2=\zeta_1+\zeta_2-2\mathsf{q}t=\zeta_2+y$, that the factor $\varphi_1$ equals one on the support of the integrand, since there $|\zeta_2^{\mathsf{B}}|=|\zeta_2+y-\zeta_1|\le2\mathsf{r}_\parallel$, and that the whole support of $\varphi_0(y/\mathsf{r}_*)$ is swept during the window. Replacing $y$ by $0$ in $\mathrm{a}_{\mathrm{o}}$ and in $\varkappa$ gives $\mathfrak{L}_\times\varkappa$, because $\int\varphi_0(y/\mathsf{r}_*)dy=\mathsf{r}_*$. We bound the error of this replacement by the mean value theorem. On $|y|\lesssim\mathsf{r}_*$, a derivative of $\mathrm{a}_{\mathrm{o}}$ in its first variable costs $M_\times$, by \eqref{s11:Abounds}, and so does a derivative of $\varkappa$ in its second variable, by \eqref{s11:semi}. So the error is smaller than the main term by the factor $\mathsf{r}_*M_\times=K^{-9\mu}$. This proves \eqref{s11:signedmap} and \eqref{s11:Ebound}.

\emph{Step 6: the size of $\mathfrak{L}_\times$ and the inversion.} By the definition of $\theta$ in Table~\ref{s11:tab},
\begin{equation}\label{s11:thetacount}
  \frac{K^{\theta+40\mu}\,\mathsf{r}_*}{\mathsf{q}}\cdot\frac{K_\parallel}{K_\perp}\approx K^{\theta+40\mu}\cdot K^{-10\mu-\alpha_\perp}\cdot K^{-1-\beta}\cdot K^{\alpha_\parallel-\alpha_\perp}=1 ,
\end{equation}
up to a bounded factor from the rounding in \eqref{s11:levels}. With \eqref{s11:Abounds} and \eqref{s11:rho} this shows that $\mathfrak{L}_\times$ and $1/\mathfrak{L}_\times$ are bounded by $K^{\mu}$ in the seminorms \eqref{s11:semi} on $\{|\zeta_2|\le K^\mu\mathsf{r}_\perp\}$, which contains every fixed enlargement of the support of $\mathrm{d}_1$. We now choose the control by the iteration
\[
  \varkappa_0:=0,\qquad\varkappa_{p+1}:=\mathfrak{L}_\times^{-1}\big(\mathrm{d}_1-\mathfrak{E}_\times(\varkappa_p)\big) .
\]
By Step 4 the function $\mathrm{d}_1-\mathfrak{E}_\times(\varkappa_p)$ is supported in $\{|\zeta_1|\le\mathsf{r}_\parallel,|\zeta_2|\lesssim\mathsf{r}_\perp\}$, so the division is defined, and $\|\varkappa_1\|_{(m)}\lesssim K^{2\mu}$. By \eqref{s11:Ebound} the increments decrease by the factor $K^{-5\mu}$, so all $\varkappa_p$ are admissible controls, and after a fixed number of steps $\mathfrak{F}_\times(\varkappa_p)=\mathrm{d}_1$ up to $K^{-n_\flat}$. Together with \eqref{s11:Dbc} this is (ii).

Three remarks make the iteration precise. At each step we extend the quotient by zero outside the enlarged support, which lies strictly inside the region where $\mathfrak L_\times$ is inverted, in the transverse variable. The support constants may grow with the number of steps, which is fixed. To reach the output order $m$ after $p$ steps we use the input order $m+pC$ in \eqref{s11:Ebound}; all inputs satisfy the required estimates at these orders, with the support and norm constants fixed before $K$ is chosen.

\emph{Step 7: the norms in \textup{(iv)}.} By the table, the envelopes of $\mathsf{B}_*,\mathsf{C},\mathsf{D}$ have the $L^2$ norm at most $K^{24\mu}(\mathsf{r}_\parallel\mathsf{r}_\perp)^{1/2}$, and that of $\mathsf{A}$ at most $\Lambda^{-2}(K_\parallel/K_\perp)K^\mu(\mathsf{r}_\parallel\mathsf{r}_{\mathsf{A}})^{1/2}$; both are bounded by $K^{26\mu}(K_\perp K_\parallel)^{-1/2}$. The remainder is supported in regions of area $O(\mathsf{r}_\parallel\mathsf{r}_\perp)$. A derivative costs at most $C\Lambda K$. Hence
\[
  \|\mathsf{X}^\pm\|_{H^{2+\varrho+m}}\lesssim(\Lambda K)^{2+\varrho+m}K^{-2}\cdot K^{26\mu}(K_\perp K_\parallel)^{-1/2}=(\Lambda K)^m\,K^{\varrho+(2+\varrho)\beta+26\mu-(\alpha_\perp+\alpha_\parallel)/2},
\]
and the exponent is negative by \eqref{s11:margin}. The second derivatives are bounded by $\Lambda^2K^{24\mu}$ for the time $2\tau_0$, so $\|D^2\mathsf{X}^\pm\|_{L^2_tL^\infty}\lesssim\Lambda^2K^{24\mu}\tau_0^{1/2}$.
\end{proof}

\begin{remark}\label{s11:rem:theta}
The count \eqref{s11:thetacount} shows where the exponent $\theta=1+2\alpha_\perp-\alpha_\parallel+\beta-30\mu$ comes from. The factor $K^{-1-\beta}=\mathsf{q}^{-1}$ is the time, per unit of length, during which a packet moving with the relative velocity $2\mathsf{q}$ acts on $\mathsf{D}$. One factor $K^{-\alpha_\perp}$ is the thickness of the wall $\mathsf{B}_*$: it must be thinner than the scale $1/K_\perp$ at which $\mathsf{D}$ and $\mathrm{a}_{\mathrm{o}}$ vary across the track, so that the map \eqref{s11:lead} is close to a multiplication. The factor $K^{\alpha_\parallel-\alpha_\perp}$ is the amplitude $\mathrm{D}_*$ to which the alternating part of the released beam has spread in Lemma~\ref{s11:lem:flight}. The factor $K^{30\mu}$ is the amplitude that the auxiliary packets can afford: by \textup{(iv)} their norm is still a negative power of $K$. No other choice enters, and the instability exponent of the trains in Section~\ref{s10} was set equal to this $\theta$. The competing terms are the phase shift $|\mathsf{A}|^2\mathsf{D}$, smaller by $K^{-26\mu}$, and the corrections of higher order, smaller by $K^{-0.11}$; both are removed by the choice of the control.
\end{remark}

\subsection{Separation of the fields}\label{s11:ss:sep}
The crossing was constructed for four packets alone, and the train for a beam in its own guide alone. In the cascade all levels are present at all times. In this subsection we show that every other encounter is avoided. Apart from the four packets in a window and a beam in its own guide, no two fields are ever at the same place. Then the sum of all fields is an approximate solution, and its residual is the sum of the residuals of the pieces, up to negligible terms.

Three mechanisms are used. Packets that pass through the same vertex have velocities that differ by about $K_{j+1}$, so they separate linearly in time. Fields of levels that are not consecutive are separated by the small tilts between the directions $\mathbf{e}_i$. A beam and the ends of a guide are separated because the guide ends cleanly, by \textup{(T4)}.

We first continue the packets of a crossing outside its window, and the low part after the release.

\begin{lemma}[Free packets]\label{s11:lem:free}
In the units of the level $j$, with $K=\check K_j$, let $\mathsf{X}^\pm$ be the crossing of Proposition~\ref{s11:prop:crossing}. For every $n_\flat$ there are approximate solutions of \eqref{s4:graph}: $\mathsf{D}^{\mathrm{in}}$ and $\mathsf{Z}$ on $[-t_j/\ell_j,-\tau_0]$, equal at $-\tau_0$ to the packet $\mathsf{D}$ and to the sum of the packets $\mathsf{B}_*,\mathsf{C}$ of $\mathsf{X}^\pm(-\tau_0)$; and $\mathsf{R}^\pm$ on $[\tau_0,(t_*-t_j)/\ell_j]$, equal at $\tau_0$ to the sum of the packets $\mathsf{A},\mathsf{B}_*,\mathsf{C}$ of $\mathsf{X}^\pm(\tau_0)$. Each of them, and each single packet in them, has a residual at most $K^{-n_\flat}$ in $L^1_tH^4$, and satisfies
\begin{equation}\label{s11:freesize}
  \|w\|_{L^\infty_tH^{2+\varrho}}+\|D^2w\|_{L^2_tL^\infty}\lesssim K^{-c},\qquad\|w\|_{L^\infty_tH^m}\lesssim(\Lambda K)^{m}\quad(\text{and }\lesssim K^m\text{ for }\mathsf{D}^{\mathrm{in}}),
\end{equation}
After scaling \eqref{s11:scaling} the first bound remains power small, and in the second one replace $\Lambda K,K$ by $K_{j+1},K_j$ respectively. For every fixed $\iota_0>0$, each packet $\mathsf{P}$ is negligible outside the disk about the point $2t\xi_{\mathsf{P}}$ of the radius
\begin{equation}\label{s11:freeradius}
  K^{\iota_0}\big(\mathsf{r}_{\mathsf{P}}+\mathsf{r}_*^{-1}|t|\big),\qquad\mathsf{r}_{\mathsf{P}}=\mathsf{r}_{\mathsf{A}}\text{ for }\mathsf{A},\quad\mathsf{r}_{\mathsf{P}}=\mathsf{r}_\parallel\text{ for }\mathsf{B}_*,\mathsf{C},\mathsf{D} .
\end{equation}
\end{lemma}
\begin{proof}
The durations are at most $K^{2\vartheta}$, by \eqref{s11:times} and \eqref{s11:levels}. By the table of Proposition~\ref{s11:prop:crossing} each envelope has, with all its derivatives at the scale $\mathsf{r}_*^{-1}=K^{\alpha_\perp+10\mu}$, the $L^2$ norm at most
\[
  \omega_\times:=K^{26\mu-(\alpha_\perp+\alpha_\parallel)/2},
\]
and it is supported in the disk \eqref{s11:freeradius} at $t=\pm\tau_0$. We solve for each packet separately by a Duhamel iteration with the free flow. The nonlinearity maps a single packet to terms with the same carrier, by the invariance under rotations of the target, so no other carrier is created. The free flow of a function with frequencies at most $N$ has a kernel bounded by $C\min(N^2,|t|^{-1})$. Hence, by the usual $TT^*$ argument, it maps $L^2$ to $L^2_tL^\infty$ on an interval of length $K^{2\vartheta}$ with the norm $C(1+\log(1+K^{2\vartheta}N^2))^{1/2}$. We sum over dyadic $N\ge\mathsf{r}_*^{-1}$, using two more derivatives. In a term of degree $d\ge3$, whose coefficient is $O(\Lambda^{d+1}K^{3-d})$ as in \eqref{s11:Nbound}, we put one factor in $L^\infty_tL^2$, two factors in $L^2_tL^\infty$ and the others in $L^\infty_{t,x}$, where they are bounded by $\mathsf{r}_*^{-1}\omega_\times$. Each step of the iteration therefore gains
\[
  (\log K)\,\Lambda^4\omega_\times^2\,\big(\Lambda\mathsf{r}_*^{-1}\omega_\times/K\big)^{d-3}\le K^{4\beta+53\mu-(\alpha_\perp+\alpha_\parallel)}\le K^{-0.4} ,
\]
and a fixed number of steps gives the residual $K^{-n_\flat}$. The same count gives $\|D^2w\|_{L^2_tL^\infty}\lesssim(\log K)^{1/2}\Lambda^2\omega_\times$. In physical units it gives
\[
  \|w\|_{H^{2+\varrho}}\lesssim K^{(1+\vartheta)\varrho+(2+\varrho)\beta}\omega_\times,
\]
a negative power of $K$ by \eqref{s11:margin}. Each further physical derivative costs $K_{j+1}$, or $K_j$ for the carrier $\xi_{\mathsf{D}}$.

For the supports, we restrict the free kernel to frequencies at most $K^{\iota_0/4}\mathsf{r}_*^{-1}$. By integration by parts in the frequency, it then moves mass over a time $|t|$ by at most $K^{\iota_0/2}(\mathsf{r}_*+\mathsf{r}_*^{-1}|t|)$, up to negligible tails. Products do not enlarge supports, and there are finitely many steps. This gives \eqref{s11:freeradius}. Finally, the centres of two different packets are at the distance at least $c\Lambda K|t|$ from one another. For $\iota_0$ small and $|t|\ge\tau_0$ the radii \eqref{s11:freeradius} are smaller than this by a power of $K$, because $\mathsf{r}_{\mathsf{A}}\le K^{-0.09+\mu}\ll K\tau_0$ and $\mathsf{r}_*^{-1}\ll K$. So the mixed terms of the sums $\mathsf{Z}$ and $\mathsf{R}^\pm$ are negligible.
\end{proof}

At the level $j$ we denote by $\mathsf{D}^{\mathrm{in}}_j$, $\mathsf{Z}_j$ and $\mathsf{R}^\pm_{j+1}$ the fields of Lemma~\ref{s11:lem:free} in physical units, on $[0,t_j^-]$ and on $[t_j^+,t_*]$ respectively; the radiation carries the index of the level whose beam it contains. In physical units the frequencies of the four packets of the vertex $j$ are
\begin{equation}\label{s11:physfreq}
\begin{gathered}
  K_j\mathbf{e}_j,\qquad K_{j+1}\mathbf{e}_{j+1},\qquad\xi_{\mathsf{C},j}=K_j\mathbf{e}_j+\mathbf{q}_j^\perp,\qquad\xi_{\mathsf{B},j}=K_{j+1}\mathbf{e}_{j+1}+\mathbf{q}_j^\perp,\\
  \text{where}\qquad\mathbf{q}_j:=K_{j+1}\mathbf{e}_{j+1}-K_j\mathbf{e}_j .
\end{gathered}
\end{equation}

\begin{lemma}[The low part after the release]\label{s11:lem:low}
In the units of one level, let $G^\pm$ be the low part of \textup{(T2)}, continued for $t\ge t_{\mathrm{out}}$ as the exact solution of \eqref{s4:graph} with the datum $G^\pm(t_{\mathrm{out}})$. For $K$ large this solution exists for $t_{\mathrm{out}}\le t\le K^{2\vartheta}$, it satisfies \eqref{s11:lowsize} there with $\|G\|_{H^m}\le C_mK^{2+0.6m}$ for $m\le m_{\max}$, and up to negligible tails it is supported within the distance $CK^{0.6+\nu}$ of the segment from $(0,0)$ to $(x_{\mathrm{out}},0)$, in the half-plane
\begin{equation}\label{s11:lowfront}
  X_1\le x_{\mathrm{out}}-cK^{0.008}+K^{0.62}(t-t_{\mathrm{out}}),
\end{equation}
and in the strip $|X_2|\le K^{-c_0}K^{0.9}t$ of \textup{(T4)(b)}.
\end{lemma}
\begin{proof}
After the scaling \eqref{s11:scaling} with $\ell=K^{-2\vartheta}$ the datum is small in $\mathcal{H}$, by \eqref{s11:lowsize} and \eqref{s11:scalenorms}, and the time interval has length at most one. By Lemma~\ref{s4:lem:heights} the exact solution exists with small slope and its norms in $H^m$, $3\le m\le m_{\max}$, are bounded by those of the datum; undoing the scaling gives $\|G\|_{H^m}\le C_mK^{2+0.6m}$, with room. Here we use the sharper initial bound $C_mK^{1+.60m}$, which follows from the area $O(K^{1.3})$ of the support of the optical pieces, the Fourier bounds of the dwell pieces, and (T2) for the wake. Undoing \eqref{s11:scaling} costs the factor $K^{-(m-2)\vartheta}$ on homogeneous derivatives of order $m$, and at most $K^{2\vartheta}$ on the $L^2$ norm of the height. This leaves the stated room.

To recover the smallness of the second derivatives we compare $G^\pm$ with the guide $G^{\mathrm{gd}}$, which by \textup{(T2)} is an approximate solution on the whole interval with $\int\|D^2G^{\mathrm{gd}}\|^2_{L^\infty}dt\le K^{2\vartheta-2/5}$. Assume $\|D^2(G^\pm-G^{\mathrm{gd}})\|_{L^\infty}\le K^{-1/5}$ on an interval starting at $t_{\mathrm{out}}$. Then the midpoint mass of Lemma~\ref{s4:lem:weighted} with $\varpi=1$, $\ell=\infty$ and the residual of $G^{\mathrm{gd}}$, changes by a bounded factor and
\[
  \sup_t\|G^\pm-G^{\mathrm{gd}}\|_{L^2}\lesssim\|(G^\pm-G^{\mathrm{gd}})(t_{\mathrm{out}})\|_{L^2}+K^{-n_\flat}\lesssim K^{-2.1}
\]
by the last bound in \textup{(T2)}. Interpolation with the bound in $H^m$ gives $\|G^\pm-G^{\mathrm{gd}}\|_{H^{s}}\lesssim K^{-2.1+0.6s+4.1s/m}$, which for $s=3.01$ and $m$ large is at most $K^{-0.28}$. By Sobolev's inequality this improves the assumption, so it holds on the whole interval, and \eqref{s11:lowsize} follows from the bounds of the guide.

For the supports we apply the localized comparison \textup{(L)} to the exact solutions $G^\pm$ and $0$ with $P=K^{0.6}$, on the interval from $t_{\mathrm{out}}$ to $t$. The datum is supported, up to negligible tails, in the set $E$ described by \textup{(T4)} at $t=t_{\mathrm{out}}$. So \textup{(L)} shows that the solution is negligible outside the neighbourhood of $E$ of the radius $K^{0.006}+K^{0.62}(t-t_{\mathrm{out}})$. For the global statement the radius is $K^{0.6+\nu}$, since $K^{2\vartheta}K^{0.6}\le K^{0.6+\nu/2}$. With \textup{(T4)(d)} this is \eqref{s11:lowfront}. The strip of \textup{(T4)(b)} has the width at least $K^{0.9-c}t_{\mathrm{out}}\ge K^{0.63}$ after the release, which is more than the global bound; here we take the constant $c$ of \textup{(T4)(b)} small.
\end{proof}

In physical units we write $G_i$ for the low part of the level $i$: on $[0,t_i^+]$ it is the guide alone, on $[t_i^+,t_i^{\mathrm{ex}}]$ the low part $G^\pm$ of the train, and on $[t_i^{\mathrm{ex}},t_*]$ the exact solution of Lemma~\ref{s11:lem:low}. The time interval of the guide before the vertex is admissible in \textup{(T2)} because $t_i/\ell_i=o(1)$, and the one after the release because $(t_*-t_i)/\ell_i\le\check K_i^{2\vartheta}$. The fields of the level $i$ and the time intervals on which they are used are collected in Table~\ref{s11:tab:fields}.

\begin{table}[ht]
\caption{The fields of the level $i$. Here $\mathsf{X}_i$ contains the beam of the level $i$ as its packet $\mathsf{D}$ and the beam of the level $i+1$ as its packet $\mathsf{A}$.}\label{s11:tab:fields}
\small
\begin{tabular}{lll}
\toprule
time interval & beam of the level $i$ & other fields of the level $i$\\
\midrule
$[0,t_i^-]$ & free packet $\mathsf{D}^{\mathrm{in}}_i$, approaching $\mathbf{x}_i$ & $G_i$ (guide), $\mathsf{Z}_i$ approaching $\mathbf{x}_i$\\
$[t_i^-,t_i^+]$ & packet $\mathsf{D}$ of $\mathsf{X}_i$, near $\mathbf{x}_i$ & $G_i$ (guide), packets $\mathsf{B}_*,\mathsf{C}$ of $\mathsf{X}_i$\\
$[t_i^+,t_i^{\mathrm{ex}}]$ & in the train $\mathsf{T}_i$, from $\mathbf{x}_i$ to $\mathbf{x}_i^{\mathrm{ex}}$ & $G_i$ (guide, wake); $\mathsf{B}_*,\mathsf{C}$ in $\mathsf{R}_{i+1}$\\
$[t_i^{\mathrm{ex}},t_{i-1}^-]$ & free flight from $\mathbf{x}_i^{\mathrm{ex}}$ to $\mathbf{x}_{i-1}$ & $G_i$ (exact)\\
$[t_{i-1}^-,t_{i-1}^+]$ & packet $\mathsf{A}$ of $\mathsf{X}_{i-1}$, near $\mathbf{x}_{i-1}$ & $G_i$ (exact)\\
$[t_{i-1}^+,t_*]$ & packet $\mathsf{A}$ in $\mathsf{R}_i$, leaving & $G_i$ (exact)\\
\bottomrule
\end{tabular}
\end{table}

To show that the fields do not meet, we attach to each field a set outside of which it is negligible. We call this set the \emph{region} of the field at the time $t$. It is:
\begin{itemize}
\item for a beam during its train, the disk of \textup{(T3)};
\item for the flying beam, the set of Lemma~\ref{s11:lem:flight};
\item for a free packet, the disk \eqref{s11:freeradius} with a small fixed $\iota_0$;
\item for a window, the disk of radius $C\Lambda K\tau_0$ about the vertex, in the units of its level, which contains the four packets by Proposition~\ref{s11:prop:crossing};
\item for a low part, the set given by \textup{(T4)} and Lemma~\ref{s11:lem:low}.
\end{itemize} In physical units the regions of the packets of the vertex $j$ have radii at most $\check K_j^{0.30}$ at all times. The beam of the level $i$ in its train has the radius $\check K_i^{0.22}$, and the low part $G_i$ lies within $C\check K_i^{0.6+\nu-\vartheta}$ of the segment $[\mathbf{x}_i,\mathbf{x}_i^{\mathrm{ex}}]$.

\begin{lemma}[Separation]\label{s11:lem:sep}
For $\check K_0$ large the following holds at every time $t\in[0,t_*]$.
\begin{enumerate}
\item[(a)] The regions of two different low parts are disjoint.
\item[(b)] During the window of the vertex $j$, its region meets no low part and no packet other than its own four.
\item[(c)] Outside the windows, the regions of two different packets are disjoint. Here a packet is a beam in its train or in flight, or one of the free packets of $\mathsf{D}^{\mathrm{in}}_j$, $\mathsf{Z}_j$, $\mathsf{R}_j$.
\item[(d)] The region of a packet meets the region of a low part only if the packet is the beam of a level $i$ during its train and the low part is $G_i$.
\item[(e)] For $j\ge0$ let $\mathbf{m}_j:=(\mathbf{e}_{j+1}+\mathbf{e}_{j+1}^\perp)/\sqrt2$ and $\mathcal{R}_{j+1}:=\check K_j^{1+\vartheta+\beta/2}$. For $s_j\le t\le t_*$ the radiation $\mathsf{R}_{j+1}$ is negligible in the half-plane $\{\mathbf{m}_j\cdot X<2\mathcal{R}_{j+1}\}$, while $G_{j+1}$ and $G_{j+2}$ are negligible in $\{\mathbf{m}_j\cdot X>\mathcal{R}_{j+1}/2\}$, and $G_{j+2}$ is negligible in the disk $\{|X|\le\mathcal{D}_{j+1}/2\}$.
\end{enumerate}
The disjointness assertions concern the specified localized regions, allowing fixed enlargements within the strict power margins in the proof.
\end{lemma}

\begin{proof}
\emph{Step 1: packets through one vertex.} Through the vertex $\mathbf{x}_j$ pass the beams of the levels $j$ and $j+1$ and the two auxiliary packets of this vertex. In the units of the level $j$ the four frequencies \eqref{s11:physfreq} are $\xi_{\mathsf{D}},\xi_{\mathsf{A}},\xi_{\mathsf{C}},\xi_{\mathsf{B}}$, and any two of them differ by at least $\mathsf{q}/2\ge\Lambda K/4$: the differences are $\mathsf{q}\mathbf{n}$, $\mathsf{q}\mathbf{n}^\perp$ and $\mathsf{q}(\mathbf{n}\pm\mathbf{n}^\perp)$. So at the time $t$, $|t|\ge\tau_0$, the centres of the four packets are at mutual distances at least $\Lambda K|t|/2$. The radii are smaller than $K|t|$ by a power of $K$. For the free packets this follows from \eqref{s11:freeradius}, as in the proof of Lemma~\ref{s11:lem:free}. For the beam of the level $j$ in the first part of its train it follows from \textup{(T3)}, since $K^{-0.105}\ll K\tau_0$ and $K^{0.22}\ll K\cdot K^{-0.46}$. For the flying beam of the level $j+1$ it follows from Lemma~\ref{s11:lem:flight}, whose time of flight $\tau_1'\ge K^{-0.41}$ covers the whole range $|t|\le K^{-0.46}$ before the window. This proves (c) for these packets when $\tau_0\le|t|\le K^{-0.46}$. For the other times the distance is at least $\Lambda K^{0.54}$, which exceeds the global radius $K^{0.30}$ of the free packets, the radius $K^{0.22}$ of the beam and the deviation $O(K^{0.21})$ of its centre from the ray, by \eqref{s11:vertices}.

\emph{Step 2: packets and the guide of the lower level at a vertex.} All four frequencies have a component along $\mathbf{e}_j$ which is at least $cK$; for $\xi_{\mathsf{C}}$ this component is $K+\mathsf{q}\,\mathbf{n}^\perp\cdot\mathbf{e}_j$ and $|\mathbf{n}^\perp\cdot\mathbf{e}_j|\lesssim K^{-1/10}$. Before the window the four packets are therefore in $\{X_1\le-cK|t|+o(K|t|)\}$, while by \textup{(T4)(a)} the guide is in $\{X_1\ge cK^{0.009}-K^{0.34}|t|\}$. During the window the four packets are within $C\Lambda K\tau_0=o(1)$ of the vertex, and the guide begins at the distance $cK^{0.009}$. This is (b) for the low part of the level $j$. It is also the reason why the guide must begin cleanly: a low field in the window would produce sign-dependent terms outside the four labels of Proposition~\ref{s11:prop:crossing}.

After the window, as long as $2\Lambda Kt\le c_0K^{0.009}/2$, the three packets of the radiation have not reached the guide. For later times, $t\ge K^{-0.992}$, their centres are at the distance at least $K^{-1/10}\Lambda Kt$ from the axis of the guide, since the directions of $\xi_{\mathsf{A}},\xi_{\mathsf{B}},\xi_{\mathsf{C}}$ make angles at least $K^{-1/10}$ with $\mathbf{e}_j$. By \textup{(T4)(b)} and Lemma~\ref{s11:lem:low}, the guide lies in a strip about its axis which is narrower by a power of $K$, and the radii of the packets are $o(K^{.9}t)$ there. Indeed $\mathsf r_{\mathsf A}=K^{\mu+\alpha_\perp-2\alpha_\parallel}\ll K^{-.092}$ and $\mathsf r_*^{-1}\ll K^{.9}$. For $t\le K^{-.46}$ these regions satisfy $|X_1|\le CK^{.55}$, so the local strip bound suffices. The beam of the level $j$ meets its own guide; this is the train.

\emph{Step 3: packets and the low part of the upper level at a vertex.} In physical units the low part $G_{j+1}$ ends, by \eqref{s11:link}, at the distance
\begin{equation}\label{s11:endgap}
  2K_{j+1}\big(t_j-t_{j+1}^{\mathrm{ex}}\big)\approx\check K_{j+1}^{0.6+2\nu-\vartheta}
\end{equation}
behind $\mathbf{x}_j$, measured along $\mathbf{e}_{j+1}$, and it is thin near its end, by \textup{(T4)(c)}. We consider the fields in turn. Long before the window the beam of the level $j+1$ is in its train, behind $\mathbf{x}_j$ by at least \eqref{s11:endgap}. The guide of the level $j$ lies ahead of $\mathbf{x}_j$, up to $O(K^{.34}|t|)$ in its own units, by \textup{(T4)(a)}. This error is absorbed by the longitudinal separation of order $\Lambda K |t|$, so these two fields do not meet. The rays of the two auxiliary packets through $\mathbf{x}_j$ make angles close to $45^\circ$ and $90^\circ$ with this axis, so they pass at a distance comparable to \eqref{s11:endgap} from the end of $G_{j+1}$, and much farther from the rest of it. The released beam of the level $j+1$ has left its low part behind. Indeed, by \eqref{s11:lowfront} the front of the low part moves with the speed $\check K_{j+1}^{0.62}$ in the units of the level $j+1$, while the beam moves with the speed $2\check K_{j+1}$. The initial gap $c\check K_{j+1}^{0.008}$ exceeds the radius $o(1)$ of the flying beam. After the crossing this beam and the beam of the level $j$ are ahead of $\mathbf{x}_j$.

It remains to consider the incoming beam $\mathsf{D}^{\mathrm{in}}_j$, which before the time $t_j$ runs along the ray $\mathbf{x}_j-2K_j(t_j-t)\mathbf{e}_j$, at the angle $\check K_j^{-1/10}$ with the axis of $G_{j+1}$. At the distance $\mathrm{L}$ from $\mathbf{x}_j$ its distance from this axis is $c\,\mathrm{L}\check K_j^{-1/10}$. An intersection would require $\mathrm{L}$ to be at least \eqref{s11:endgap}. If $\mathrm{L}\ge\check K_{j+1}^{0.74}$, the transverse distance exceeds the global width $C\check K_{j+1}^{0.6+\nu}$ of $G_{j+1}$ and the radius $\check K_{j+1}^{0.31}$ of the packet. If $\mathrm{L}$ is smaller, the point is within $\check K_{j+1}^{0.75}$ of the end of $G_{j+1}$. There the width of $G_{j+1}$ is at most $\check K_{j+1}^{0.40}$ up to the time of the release, by \textup{(T4)(c)}. From the release to $t_j$, a time $O(\ell_{j+1}\check K_{j+1}^{-0.38})$, the width grows to at most $\check K_{j+1}^{0.415}$. This follows from \textup{(L)}, applied as in Lemma~\ref{s11:lem:low} with the enlargement $K^{\kappa_0}\cdot K^{0.6}\cdot K^{-0.38}$. Since $\check K_{j+1}^{0.415}\ll\mathrm{L}\check K_j^{-1/10}$, the two fields do not meet. This proves (b) and (d) for the fields of the levels $j$ and $j+1$ and the packets of the vertex $j$.

\emph{Step 4: fields that do not pass through a common vertex.} Consider two rays through the vertices $\mathbf{x}_i$ and $\mathbf{x}_j$, $i>j$, with frequencies $\xi$ and $\xi'$ from the lists \eqref{s11:physfreq} of these vertices. By \eqref{s11:vertices}, up to errors $O(\check K_i^{0.21})$, the difference of the two points at the time $t$ is
\[
  \mathbf{x}_i+2(t-t_i)\xi-\mathbf{x}_j-2(t-t_j)\xi'=2(t-t_i)(\xi-\xi')-2\sum_{l=j+1}^{i}\Delta_l\big(K_l\mathbf{e}_l-\xi'\big) ,
\]
because $\mathbf{x}_j-\mathbf{x}_i=\sum2\Delta_lK_l\mathbf{e}_l$ and $t_j-t_i=\sum\Delta_l$. The first term is parallel to $\xi-\xi'$. Hence at all times the distance of the two points is at least the length of the projection of the sum perpendicular to $\xi-\xi'$, a quantity that does not depend on $t$. We evaluate it in the three possible cases, using that $\mathcal{D}_l=2K_l\Delta_l$ grows faster than geometrically and that the angle between $\mathbf{e}_l$ and $\mathbf{e}_{l'}$, $l<l'$, is $(1+o(1))\check K_l^{-1/10}$.
\begin{enumerate}
\item[(1)] \emph{Two beams}, $\xi=K_i\mathbf{e}_i$, $\xi'=K_j\mathbf{e}_j$, $i\ge j+2$. The term $l=i$ is parallel to $\xi-\xi'$ and drops out. For $j<l<i$ the projection of $2\Delta_l(K_l\mathbf{e}_l-K_j\mathbf{e}_j)$ is $(1+o(1))\mathcal{D}_l\check K_l^{-1/10}$, and all these projections have the same sign, since the directions turn monotonically. The distance is at least $c\,\mathcal{D}_{i-1}\check K_{i-1}^{-1/10}$. In fact the determinant divided by $K_i$ is $K_l\sin(\theta_l-\theta_i)-K_j\sin(\theta_j-\theta_i)+(K_j K_l/K_i)\sin(\theta_j-\theta_l)$, where $\theta_l$ is the direction angle of $\mathbf e_l$. The first summand dominates as $K_l\check K_l^{-1/10}$ increases faster than geometrically.
\item[(2)] \emph{An auxiliary packet of the vertex $i$}, and a packet of a vertex $j<i$ other than the beam of the level $i$. Since $|\xi'|=o(|\xi|)$, the direction of $\xi-\xi'$ is within $o(1)$ of $\mathbf{e}_0+\mathbf{e}_0^\perp$ for $\xi=\xi_{\mathsf{B},i}$ and of $\mathbf{e}_0^\perp$ for $\xi=\xi_{\mathsf{C},i}$. The term $l=i$ of the sum is $2\Delta_i(K_i\mathbf{e}_i-\xi')$, and the terms $l<i$ are $O(\mathcal{D}_{i-1})$. If $j\le i-2$, then $|\xi'|=o(K_i)$ and the term $l=i$ has a projection of length at least $\mathcal{D}_i/2$. If $j=i-1$, the vector $K_i\mathbf{e}_i-\xi'$ is, up to $o(K_i)$, one of $K_i\mathbf{e}_i$, $-K_i\mathbf{e}_i^\perp$ (for $\xi'=\xi_{\mathsf{B},i-1}$), $K_i(\mathbf{e}_i-\mathbf{e}_i^\perp)$ (for $\xi'=\xi_{\mathsf{C},i-1}$), and its projection has a length at least $K_i/2$ except when $\xi=\xi_{\mathsf{C},i}$ and $\xi'=\xi_{\mathsf{B},i-1}$. So the distance is at least $c\,\mathcal{D}_i$, except in this last case. There $\xi-\xi'=\mathbf{q}_i^\perp-\mathbf{q}_{i-1}^\perp$ and $K_i\mathbf{e}_i-\xi'=-\mathbf{q}_{i-1}^\perp$, the determinant of $\mathbf{q}_i$ and $\mathbf{q}_{i-1}$ is at least $cK_{i+1}K_i\check K_i^{-1/10}$ as in (1), and the distance is at least $c\,\mathcal{D}_i\check K_i^{-1/10}$.
\item[(3)] \emph{The beam of the level $i$ and an auxiliary packet of a vertex $j\le i-2$.} The $l=i$ term drops out. Up to an overall sign and a factor $1+o(1)$, the signed projection is
\[
 \frac{2}{K_i}\sum_{l=j+1}^{i-1}\Delta_l
 \left(K_i K_l\sin(\theta_l-\theta_i)-\det(K_i\mathbf e_i,\xi')-\det(\xi',K_l\mathbf e_l)\right).
\]
The first terms give $(1+o(1))\mathcal D_{i-1}\check K_{i-1}^{-1/10}$ by the growth ratios. The other two give $-(1+o(1))\mathcal D_{j+1}$ since $\det(\mathbf e_i,\xi')=(1+o(1))K_{j+1}$, $K_l/K_i=o(1)$ and $\sum_{l=j+1}^{i-1}\Delta_l=(1+o(1))\Delta_{j+1}$. With $m=i-j-2$ the logarithm of the ratio of these lengths is
\[
  \Big(\big(\tfrac{9}{10}-\vartheta\big)\gamma^{m}-(1-\vartheta)\Big)\log\check K_{j+1}+O(\gamma^m),
\]
and by \eqref{s11:exclusion} the bracket, divided by $\gamma^m$, is bounded away from zero uniformly in $m$. So the distance is at least half of the larger one, hence at least $c\,\mathcal{D}_{i-1}\check K_{i-1}^{-1/10}$.
\end{enumerate}
In all cases the distance is at least $c\,\mathcal{D}_{i-1}\check K_{i-1}^{-1/10}\approx\check K_{i-1}^{0.9-\vartheta}$, which exceeds the errors $O(\check K_i^{0.21})$ and the radii, at most $\check K_{i+1}^{0.30}\asymp\check K_{i-1}^{0.30\gamma^2}$. Two packets that pass through a common vertex were treated in Step 1. This proves (c), and (b) for packets.

\emph{Low parts.} To compare a low part with a ray that does not pass through its ends, we project perpendicular to the ray. For an auxiliary packet every intervening segment of the bent line projects with the same sign and with a fixed positive fraction of its length. For the beam of a level $i$ and the low part of a level $j\le i-2$, the segment $i-1$ contributes at least $c\mathcal D_{i-1}\check K_{i-1}^{-1/10}$. For $j\ge i+2$ we use instead the segment $j-1$, which makes an angle at least $\check K_{j-2}^{-1/10}$ with the ray. The intervening projections have one sign, since the directions turn monotonically, and continuing along the compared segment only increases the gap. At the largest intervening index $m$ all errors and widths are $O(\check K_{m+1}^{.61})\ll\mathcal D_m\check K_m^{-1/10}$. For two low parts we project onto $\mathbf e_0$. At each junction the end gap \eqref{s11:endgap} exceeds the global widths of both adjacent low parts by a fixed power of the frequency, and all other segments increase the gap in this projection. This proves (a) and (d).

\emph{Step 5: the half-plane.} The three frequencies of $\mathsf{R}_{j+1}$ are $K_{j+1}\mathbf{e}_{j+1}$, $\xi_{\mathsf{B},j}$, $\xi_{\mathsf{C},j}$, and by \eqref{s11:physfreq} their components along $\mathbf{m}_j$ are $(1+o(1))K_{j+1}$ times $1/\sqrt2$, $\sqrt2$, $1/\sqrt2$. At the time $s_j$ the three packets have therefore moved from $\mathbf{x}_j$ by at least
\[
  K_{j+1}\,\ell_j\,\check K_j^{-\vartheta_1}\ge\check K_j^{1+\beta-\vartheta-\vartheta_1}\ge\check K_j^{\vartheta}\,\mathcal{R}_{j+1}
\]
in the direction $\mathbf{m}_j$, because $3\vartheta+\vartheta_1<\beta/2$, and they keep moving in this direction. Since $|\mathbf{x}_j|\lesssim\check K_j^{1-\vartheta}$ and the radii are at most $\check K_j^{0.30}$, this gives the first statement of (e). The low parts $G_{j+1}$ and $G_{j+2}$ lie along segments which end behind $\mathbf{x}_j$, respectively behind $\mathbf{x}_{j+1}$, and point in directions within $o(1)$ of $\mathbf{e}_{j+1}$; so $\mathbf{m}_j\cdot X\le\mathbf{m}_j\cdot\mathbf{x}_j+C\check K_{j+2}^{0.6+\nu}\le C\check K_j^{1-\vartheta}+C\check K_j^{(0.6+\nu)\gamma^2}$ on them, which is less than $\mathcal{R}_{j+1}/2$. Finally $G_{j+2}$ lies behind $\mathbf{x}_{j+1}$, and $|\mathbf{x}_{j+1}|=(1+o(1))\mathcal{D}_{j+1}$ with $-\mathbf{x}_{j+1}$ in a direction within $o(1)$ of $\mathbf{e}_0$, so its distance from the origin is at least $\mathcal{D}_{j+1}/2$.
\end{proof}

We use Lemma~\ref{s11:lem:sep} in the following form. Let $w_1$ and $w_2$ be sums of fields of the levels between $i-m_0-4$ and $i+2$ whose regions are disjoint at the times of an interval $I$, in the sense of the lemma. Then
\begin{equation}\label{s11:mixed}
  \big\|\mathcal{N}(w_1+w_2)-\mathcal{N}(w_1)-\mathcal{N}(w_2)\big\|_{L^1(I;H^4)}\ \text{is negligible at the level }i .
\end{equation}
Indeed, $\mathcal{N}(w)$ is a smooth function of $Dw$ times $D^2w$, and by the mean value formula the difference is a sum of products. Each product contains a derivative of order at most $6$ of $w_1$ and one of $w_2$. On the region of $w_1$ the factor $w_2$ is negligible in $L^2$, off it $w_1$ is, and the other factors are bounded by powers of $K_{i+2}$. The restriction on the levels is needed for the following reason. A quantity that is negligible at the level $l$ is only a fixed power of $K_l$, and it must still be small against polynomial factors at the level $i$. The input tails of order $B(n_\dagger)$ fixed in item~4 of Subsection~\ref{s11:ss:order} suffice, because $K_l\ge C_M^{-1}K_i^{\gamma^{-M}}$ for the levels $l\ge i-M$ involved.

\subsection{The common histories and the consecutive approximations}\label{s11:ss:hist}
By the separation lemma, fields with disjoint regions can be added at a negligible cost. We now assemble them. The final data will be the values at a time $s_n\to0$ of solutions with $n$ levels, and they must converge as $n\to\infty$. At the time $s_n$ all levels below $n$ are still waiting, and what is present of them does not depend on the sign. We collect this common part in \emph{exact} solutions $\mathsf{H}_i$, defined backwards in time level by level. Exactness has two advantages: no residual accumulates over the infinitely many levels, and the values of $\mathsf{H}_i$ at early times are controlled by the estimates for true solutions.

\subsubsection*{The histories}
Let $I_i:=[0,t_i^-]$, so that $I_i\subset I_{i-1}$, and let $\chi_0\in C_c^\infty(\mathbb{R}^2)$ be equal to one on $\{|X|\le4\}$ and to zero outside $\{|X|\le8\}$. Put $\mathsf{H}_{-1}:=0$, $\mathsf{Z}_{-1}:=0$ and, inductively for $i\ge0$,
\begin{equation}\label{s11:Si}
  \mathsf{S}_i:=\mathsf{H}_{i-1}+G_i+\mathsf{D}^{\mathrm{in}}_i+\mathsf{Z}_{i-1}\quad\text{on }I_i,\qquad\mathsf{H}_i(t_i^-):=\chi_0\big(X/\mathcal{D}_i\big)\,\mathsf{S}_i(t_i^-),
\end{equation}
and let $\mathsf{H}_i$ be the exact solution of \eqref{s4:graph} on $I_i$ with this value at the time $t_i^-$. In words: $\mathsf{H}_i$ contains the guides of the levels $0,\dots,i$, their incoming beams, and the auxiliary packets of the vertices below $i$. The auxiliary packets $\mathsf{Z}_i$ of the vertex $i$ are not included. They take part in the crossing $\mathsf X_i$ near $\mathbf x_i$, and on $I_{i+1}$ they are still at a distance of the order $\mathcal{D}_{i+1}$ from the origin (Step 1 of the proof below, at the level $i+1$); so they enter at the next step. Nothing in \eqref{s11:Si} depends on the sign or on the number of levels.

Let $m_0$ be an integer with
\begin{equation}\label{s11:m0}
  (1-\vartheta)\,\gamma^{-m_0}<\tfrac12\big(\tfrac{9}{10}-\vartheta\big),\qquad\text{so that}\qquad\mathcal{D}_{j-m_0}\le\check K_j^{-c}\,\mathcal{D}_j\check K_j^{-1/10}\quad(j\ge m_0),
\end{equation}
and let $n_{**}$ be an integer with
\begin{equation}\label{s11:nss}
\begin{gathered}
  n_{**}\ge2\gamma^{m_0+4}(n_*+212)+16,\qquad\text{so that}\\
  K_i^{200}K_m^{8-n_{**}/2}\le K_i^{-n_*-10}\quad\text{for }i-m_0-4\le m\le i .
\end{gathered}
\end{equation}
The second statement holds because $K_m\ge C_{m_0+4}^{-1}K_i^{\gamma^{-(m_0+4)}}$ for these $m$. Let $\varepsilon_1>0$ be so small that Lemma~\ref{s4:lem:heights} applies, for the orders $m\le m_{\max}$, to all heights of size $2\varepsilon_1$ in $\mathcal{H}$.

\begin{proposition}[Common histories]\label{s11:prop:hist}
For $\check K_0$ large the solutions $\mathsf{H}_i$ exist for all $i\ge0$, have slopes at most $1/8$, and
\begin{enumerate}
\item[(H1)] $\sup_{I_i}\|\mathsf{H}_i-\mathsf{S}_i\|_{L^2}\le K_i^{-n_{**}}$;
\item[(H2)] $\int_{I_i}\|D^2\mathsf{H}_i\|^2_{L^\infty}dt\le1$ and $\sup_{I_i}\|\mathsf{H}_i\|_{\mathcal{H}}\le\varepsilon_1$;
\item[(H3)] $\sup_{I_i}\|\mathsf{H}_i\|_{H^m}\le C_mK_i^{m+4}$ for $m\le m_{\max}$;
\item[(H4)] $\mathsf{H}_i$ is negligible outside $\{|X|\le16\mathcal{D}_i\}$ on $I_i$;
\item[(H5)] $\sup_{I_i}\|\mathsf{H}_i-\mathsf{H}_{i-1}\|_{\mathcal{H}}+\|D^2(\mathsf{H}_i-\mathsf{H}_{i-1})\|_{L^2(I_i;L^\infty)}\le K_{i-1}^{-c}$ for $i\ge1$, with some $c>0$.
\end{enumerate}
In particular $\mathsf{H}_i(0)$ converges in $\mathcal{H}$ as $i\to\infty$ to a height $v_\infty$ with $\|v_\infty\|_{\mathcal{H}}\le\varepsilon_1$, and
\begin{equation}\label{s11:Hlimit}
  \lim_{n\to\infty}\big\|\mathsf{H}_{n-1}(s_n)-v_\infty\big\|_{\mathcal{H}}=0 .
\end{equation}
\end{proposition}

\begin{proof}
We argue by induction on $i$; for $i=0$ the same steps apply with $\mathsf{H}_{-1}=0$. The targets of the induction are \textup{(H1)}, \textup{(H3)}, \textup{(H4)}, and \textup{(H2)} with the bounds $1/2$ and $\varepsilon_1/2$ plus the sum of the right sides of \textup{(H5)} up to the level $i$.

\emph{Step 1: where the new fields are.} We claim that on $I_i$ the three fields $G_i$, $\mathsf{D}_i^{\mathrm{in}}$, $\mathsf{Z}_{i-1}$ are supported in $\{|X|\le3\mathcal{D}_i\}$, up to negligible tails. The guide $G_i$ lies along the segment from $\mathbf{x}_i$ to $\mathbf{x}_i^{\mathrm{ex}}$, and $|\mathbf{x}_i|=(1+o(1))\mathcal{D}_i$. The incoming beam $\mathsf{D}_i^{\mathrm{in}}$ is, on $I_i$, within the distance $2K_it_i+O(\check K_i^{0.30})$ of $\mathbf{x}_i$, the second term bounding the radius of the packet, and by \eqref{s11:times}
\begin{equation}\label{s11:prehist}
  \frac{K_it_i}{\mathcal{D}_i}\lesssim\frac{\ell_{i+1}}{\ell_i}\asymp\check K_i^{-2\vartheta(\gamma-1)} .
\end{equation}
The two packets of $\mathsf{Z}_{i-1}$ are centred at $\mathbf{x}_{i-1}-2(t_{i-1}-t)\xi$ with $\xi=\xi_{\mathsf{B},i-1}$ and $\xi_{\mathsf{C},i-1}$, of lengths $(\sqrt2+o(1))K_i$ and $(1+o(1))K_i$ by \eqref{s11:physfreq}. On $I_i$ we have $t_{i-1}-t=(1+o(1))\Delta_i$, and $|\mathbf{x}_{i-1}|=o(\mathcal{D}_i)$. So their distances from the origin are $(\sqrt2+o(1))\mathcal{D}_i$ and $(1+o(1))\mathcal{D}_i$. With \textup{(H4)} for $\mathsf{H}_{i-1}$ this shows that the cutoff in \eqref{s11:Si} changes $\mathsf{S}_i(t_i^-)$ by a negligible amount.

\emph{Step 2: the residual of $\mathsf{S}_i$.} We claim that
\begin{equation}\label{s11:Sres}
  \|\pa_t\mathsf{S}_i-\mathcal{N}(\mathsf{S}_i)\|_{L^1(I_i;H^4)}\le K_i^{-n_{**}-2C_1-1} .
\end{equation}
The solution $\mathsf{H}_{i-1}$ is exact, and the three new fields have residuals as small as we wish, by \textup{(T2)} and Lemma~\ref{s11:lem:free}. Their mutual mixed terms are negligible by Lemma~\ref{s11:lem:sep} and \eqref{s11:mixed}. It remains to bound the mixed terms of $\mathsf{H}_{i-1}$ with the new fields. Here \textup{(H1)} at the level $i-1$ is not enough, since it gives a power of $K_{i-1}$ which does not improve with $n_{**}$ fast enough at the level $i$. We use the localized comparison instead. Let $m=i-1\ge0$ and $\mathsf{b}_m:=G_m+\mathsf{D}_m^{\mathrm{in}}$. By \eqref{s11:Si},
\[
  \mathsf{H}_m(t_m^-)-\mathsf{b}_m(t_m^-)=\chi_0\big(X/\mathcal{D}_m\big)\big(\mathsf{H}_{m-1}+\mathsf{Z}_{m-1}\big)(t_m^-)+(\text{negligible}),
\]
and by \textup{(H4)} and Step 1 at the level $m$ the right side is supported in the union $E_m$ of the disks of radius $\mathcal{D}_m/20$ about the origin and about the two centres of $\mathsf{Z}_{m-1}$ at the time $t_m^-$. We apply \textup{(L)} backwards from $t_m^-$ on $I_m$ to the exact solution $\mathsf{H}_m$ and the approximate solution $\mathsf{b}_m$, with $P=K_m$, $S=t_m^-$ and $R=\mathcal{D}_m/20$. The condition $R\ge K_m^{\kappa_0}(P^{-1}+SP)$ holds by \eqref{s11:prehist}. The curvature integrals are bounded by \textup{(H2)}, \eqref{s11:lowsize} and \eqref{s11:freesize}, and the bounds in $H^m$ hold by \textup{(H3)}. Only the residual of $\mathsf{b}_m$ enters, and it is as small as we wish. Hence
\begin{equation}\label{s11:Hlocal}
  \mathsf{H}_m-\mathsf{b}_m\ \text{is negligible on }I_m\text{ outside the }\mathcal{D}_m/20\text{-neighbourhood }E_m'\text{ of }E_m .
\end{equation}
The new fields of the level $i=m+1$ do not meet $E_m'$ on $I_i$. Indeed, $\mathsf{D}_i^{\mathrm{in}}$ and $\mathsf{Z}_{i-1}=\mathsf{Z}_m$ are at distances comparable to $\mathcal{D}_i\gg\mathcal{D}_m$ from the origin by Step 1. The guide $G_i$ lies behind $\mathbf{x}_m$, on the line through $\mathbf{x}_m$ in the direction $\mathbf{e}_i$, up to its width. Since $-\mathbf{x}_m=(1+o(1))\mathcal{D}_m\mathbf{e}_0$, its distance from the origin is at least $\mathcal{D}_m/2$. The two centres of $\mathsf{Z}_{m-1}$ lie at the distances $(\sqrt2+o(1))\mathcal{D}_m$ and $(1+o(1))\mathcal{D}_m$ from the origin, in directions transverse to $\mathbf{e}_0$, so they are at a distance at least $\mathcal{D}_m/2$ from this line.

Therefore, in the mixed terms of $\mathsf{H}_m$ with the new fields, we may replace $\mathsf{H}_m$ by $\mathsf{b}_m$ at a negligible cost, and the mixed terms of $\mathsf{b}_m=G_m+\mathsf{D}^{\mathrm{in}}_m$ with $G_i$, $\mathsf{D}^{\mathrm{in}}_i$, $\mathsf{Z}_m$ are negligible by Lemma~\ref{s11:lem:sep}. Negligible at the level $m$ means at most $K_m^{-n_\dagger}\le K_i^{-n_\dagger/2}$, which is smaller than the right side of \eqref{s11:Sres} multiplied by $K_i^{-200}$, by the choice of $n_\dagger$. This proves \eqref{s11:Sres}.

\emph{Step 3: existence and high norms.} By Step 1 the datum of $\mathsf{H}_i$ is $\mathsf{H}_{i-1}(t_i^-)$ plus the three new fields plus a negligible term. In physical units the new fields are bounded in $\mathcal{H}$ by $K_{i-1}^{-c}$. For the guide this follows from \eqref{s11:lowsize} and \eqref{s11:scalenorms}: the loss $\ell_i^{-\varrho/2}=\check K_i^{\vartheta\varrho}$ is covered by $\check K_i^{-c_1}$, because $c_1=\nu/8$ (Section~\ref{s10}) while Table~\ref{s11:tab} gives $\vartheta\varrho<\tfrac12\cdot\beta/100<\nu\cdot10^{-4}$. For the packets it follows from \eqref{s11:freesize}. So the datum is at most $\varepsilon_1$ in $\mathcal{H}$ by the induction hypothesis, and Lemma~\ref{s4:lem:heights} gives the exact solution backwards in time on $I_i$, with small slope and
\[
  \sup_{I_i}\|\mathsf{H}_i\|_{H^m}\le C_m\big(1+\|\mathsf{H}_{i-1}(t_i^-)\|_{H^m}+K_i^{m+4}\big)\le C_m\big(1+C_m'K_{i-1}^{m+4}+K_i^{m+4}\big)
\]
for $3\le m\le m_{\max}$.
Here $C_m$ does not depend on $i$; this is where the linear dependence of the a priori bound on the higher norms is used. Since $C_m(K_{i-1}/K_i)^{m+4}\le1/2$ for $\check K_0$ large, \textup{(H3)} follows with $C'_m=4C_m$. For $m<3$ we interpolate with the $L^2$ norm, which is bounded by its value at $t_i^-$ plus $t_i^-\sup\|\pa_t\mathsf{H}_i\|_{L^2}$, the velocity being bounded in $L^2$ by Lemma~\ref{s4:lem:heights}.

\emph{Step 4: comparison.} By the induction hypothesis, \eqref{s11:lowsize} and \eqref{s11:freesize}, $\int_{I_i}\|D^2\mathsf{S}_i\|^2_{L^\infty}dt\le2$. We apply the stability estimate \textup{(S)} backwards from $t_i^-$ to $\mathsf{H}_i$ and $\mathsf{S}_i$, with $a=2/\log K_i$; the difference at $t_i^-$ is negligible by Step 1 and the residual is bounded by \eqref{s11:Sres}. This gives \textup{(H1)} and $\|D^2(\mathsf{H}_i-\mathsf{S}_i)\|_{L^\infty}\le K_i^{-4}$ on $I_i$. Interpolating \textup{(H1)} with \textup{(H3)} we get $\|\mathsf{H}_i-\mathsf{S}_i\|_{H^{4}}\le K_i^{-5}$. Since $\mathsf{H}_i-\mathsf{H}_{i-1}=(\mathsf{H}_i-\mathsf{S}_i)+G_i+\mathsf{D}_i^{\mathrm{in}}+\mathsf{Z}_{i-1}$ on $I_i$, \textup{(H5)} follows from this and the bounds of the new fields. Because the intervals are nested,
\[
  \|D^2\mathsf{H}_i\|_{L^2(I_i;L^\infty)}\le\sum_{l\le i}\|D^2(\mathsf{H}_l-\mathsf{H}_{l-1})\|_{L^2(I_l;L^\infty)}\le\sum_{l\ge1}K_{l-1}^{-c}+\|D^2\mathsf{H}_0\|_{L^2(I_0;L^\infty)},
\]
and similarly for the norm in $\mathcal{H}$. Both sums are $o(1)$ as $\check K_0\to\infty$, which gives \textup{(H2)} with room and closes the induction.

\emph{Step 5: tails.} The datum of $\mathsf{H}_i$ at $t_i^-$ is supported in $\{|X|\le8\mathcal{D}_i\}$. We apply \textup{(L)} to the exact solutions $\mathsf{H}_i$ and $0$ with $P=K_i$, $S=t_i^-$, $R=8\mathcal{D}_i$, which is admissible by \eqref{s11:prehist}, and obtain \textup{(H4)}.

\emph{Step 6: the limit.} By \textup{(H5)} the sequence $\mathsf{H}_i(0)$ is a Cauchy sequence in $\mathcal{H}$; let $v_\infty$ be its limit. For $n>i$ we have $s_n\in I_{n-1}\subset I_i$, so
\[
  \|\mathsf{H}_{n-1}(s_n)-v_\infty\|_{\mathcal{H}}\le\sum_{l>i}K_{l-1}^{-c}+\|\mathsf{H}_i(s_n)-\mathsf{H}_i(0)\|_{\mathcal{H}}+\|\mathsf{H}_i(0)-v_\infty\|_{\mathcal{H}} .
\]
For fixed $i$ the middle term tends to zero as $n\to\infty$, because $\mathsf{H}_i$ is a smooth solution with $\pa_t\mathsf{H}_i\in L^\infty_tL^2$ and with bounded norms in $H^{m}$, hence continuous in time with values in $H^{4}\subset\mathcal{H}$. Letting first $n$ and then $i$ tend to infinity gives \eqref{s11:Hlimit}.
\end{proof}

By \textup{(H1)} and \textup{(H3)}, interpolating between $L^2$ and $H^{12}$, we have for every $m\ge0$
\begin{equation}\label{s11:replace}
  \sup_{I_m}\big\|\mathsf{H}_m-\big(\mathsf{H}_{m-1}+G_m+\mathsf{D}^{\mathrm{in}}_m+\mathsf{Z}_{m-1}\big)\big\|_{H^6}\lesssim K_m^{8-n_{**}/2} .
\end{equation}
We call the passage from $\mathsf{H}_m$ to the sum in \eqref{s11:replace} a \emph{replacement}. In a mixed term of $\mathsf{H}_m$ with fields of the levels up to $i$, a replacement costs the bound \eqref{s11:replace} times a polynomial factor, at most $K_i^{200}$, in $L^1_tH^4$: the difference of the two velocities is estimated by the mean value formula, with at most six derivatives on each factor. By \eqref{s11:nss} this is at most $K_i^{-n_*-10}$ if $m\ge i-m_0-4$. We justify the factor $K_i^{200}$. After the mean value formula and four derivatives, at most six differentiated factors occur, and one of them is the difference of the replacement. We put this one in $L^2$ and the others in $L^\infty$, through $H^8$. By the bounds in physical units, each of them costs at most $C K_{i+2}^{12}$, also for the nearby higher levels. Since $K_{i+2}\lesssim K_i^{\gamma^2}$, the product is at most $K_i^{200}$.

\subsubsection*{The approximate solutions}
Fix the number $n\ge1$ of levels and a sign. With the convention $G_{n+1}:=0$, let for $0\le i\le n$
\begin{equation}\label{s11:Ei}
  \mathsf{E}_i:=\mathsf{T}_i+\mathsf{H}_{i-1}+\mathsf{Z}_{i-1}+G_{i+1}\qquad\text{on }[t_i^+,t_{i-1}^-]\quad(\text{on }[t_0^+,t_*]\text{ for }i=0).
\end{equation}
The field $\mathsf{E}_i$ contains everything that is present while the train of the level $i$ runs: the train with its sign, the common history of the lower levels, the auxiliary packets that approach the next vertex, and the low part left behind by the level $i+1$. The radiation $\mathsf{R}_{i+1}$ of the preceding crossing and the low parts of the levels above $i+1$ are not included; they have been given up, as we shall see. For $1\le i\le n$ and $j=i-1$ we define the approximate solution $v_i$ on $[s_i,s_j]$ by
\begin{equation}\label{s11:vi}
  v_i:=\begin{cases}
  \mathsf{E}_i&\text{on }[s_i,t_j^-],\\[2pt]
  \mathsf{X}_j+G_i+G_j+\mathsf{H}_{j-1}+\mathsf{Z}_{j-1}+G_{i+1}&\text{on }[t_j^-,t_j^+],\\[2pt]
  \mathsf{E}_j+\mathsf{R}_i+G_{i+1}&\text{on }[t_j^+,s_j],
  \end{cases}
\end{equation}
and $v_0:=\mathsf{E}_0$ on $[s_0,t_*]$. Here $\mathsf{X}_j$ is the crossing of Proposition~\ref{s11:prop:crossing}, in physical units. Its datum for $\mathsf{A}$ is the flying beam of $\mathsf{T}_i$ at the time $t_j^-$ (Lemma~\ref{s11:lem:flight}). Its targets $\mathrm{d}_0\pm K^{-\theta}\mathrm{d}_1$ are the envelopes of the beams of the two trains $\mathsf{T}_j^\pm$ at their entrance (Lemma~\ref{s11:lem:slices}), multiplied by a cutoff equal to one on $\{|\zeta_1|\le\mathsf{r}_\parallel/2,|\zeta_2|\le\mathsf{r}_\perp/2\}$; outside this set the envelopes are negligible. Unit combs at the scales $(K_\parallel,K_\perp)$ are bounded by $(\log K)^C$ in the seminorms \eqref{s11:semi}, since their teeth vary at the scale $K_\perp/\delta_*\ll M_\times$, so the hypotheses of Proposition~\ref{s11:prop:crossing} hold. The data of the crossings are thus prescribed by the trains of the two levels alone, independently of all other crossings. We write $v_i^0:=v_i(s_i)=\mathsf{E}_i(s_i)$.

\begin{proposition}[Consecutive approximations]\label{s11:prop:approx}
For $\check K_0$ large, uniformly in $n$, in the sign and in $0\le i\le n$:
\begin{enumerate}
\item[(V1)] The height $v_i$ is smooth on each of the four intervals into which $[s_i,s_{i-1}]$ is divided by the times $t_i^{\mathrm{ex}}<t_{i-1}^-<t_{i-1}^+$, with $\|\pa_tv_i-\mathcal{N}(v_i)\|_{L^1_tH^4}\le K_i^{-n_*}$ on each of them, and its jumps at these three times are at most $K_i^{-n_*}$ in $L^2$. For $i=0$ we have $s_{-1}=t_*=t_0^{\mathrm{ex}}$, so there is a single interval $[s_0,t_*]$ and no jump.
\item[(V2)] The slopes of $v_i$ are at most $1/4$, $\|v_i\|_{H^m}\le C_mK_i^{m+4}$ for $m\le m_{\max}$, and
\[
  \int_{s_i}^{s_{i-1}}\|D^2v_i\|^2_{L^\infty}dt\le(2a_0+2)\log K_i,\qquad\int_{s_{i-1}}^{t_*}\|D^2(\mathsf{R}_i+G_{i+1})\|^2_{L^\infty}dt\le1 .
\]
\item[(V3)] $v_i(s_{i-1})=v^0_{i-1}+\mathsf{R}_i(s_{i-1})+G_{i+1}(s_{i-1})$ for $i\ge1$.
\item[(V4)] $\|v_i^0\|_{\mathcal{H}}\le2\varepsilon_1$, and $\|v^0_{n,\pm}-\mathsf{H}_{n-1}(s_n)\|_{\mathcal{H}}\lesssim K_{n-1}^{-c}$.
\item[(V5)] There is a function $\Phi_*\in C_c^\infty(\mathbb{R}^2;\mathbb{C})$ with $\|\Phi_*\|_{L^2}=1$, independent of $n$, such that
\[
  \Big|\Re\int\big(v_{0,+}-v_{0,-}\big)(t_*,X)\,\overline{\Phi_*(X)}\,dX\Big|\ge K_0^{-4},
\]
and $\mathsf{R}_i(t_*)$, $i\ge1$, and $G_i(t_*)$, $i\ge1$, are negligible on the support of $\Phi_*$.
\end{enumerate}
\end{proposition}

\begin{proof}
\emph{The joins.} The identity \textup{(V3)} is the third line of \eqref{s11:vi} at $t=s_j$. At the time $t_i^{\mathrm{ex}}$ the train $\mathsf{T}_i$ changes from the approximate solution of Section~\ref{s10} to $G_i$, continued exactly, plus the flying beam of Lemma~\ref{s11:lem:flight}, which starts from the comb \eqref{s11:upperexit}; by Lemma~\ref{s11:lem:slices} the jump is at most $K^{-n'}$ in $L^2$.

At $t_j^-$ the first line is, by \eqref{s11:Ei}, $\mathsf{T}_i+\mathsf{H}_j+\mathsf{Z}_j+G_{i+1}$. By \eqref{s11:Si} and Step 1 of the preceding proof, $\mathsf{H}_j(t_j^-)=\mathsf{H}_{j-1}+G_j+\mathsf{D}_j^{\mathrm{in}}+\mathsf{Z}_{j-1}$ up to a negligible term, and $\mathsf{T}_i(t_j^-)$ is $G_i$ plus the flying beam. The flying beam, $\mathsf{D}_j^{\mathrm{in}}$ and $\mathsf{Z}_j$ are, at the time $t_j^-$, the four packets of $\mathsf{X}_j(t_j^-)$ by Proposition~\ref{s11:prop:crossing}(i) and Lemma~\ref{s11:lem:free}. So the first two lines agree at $t_j^-$ up to the errors of Lemmas~\ref{s11:lem:slices} and \ref{s11:lem:flight}.

At $t_j^+$ the four packets of $\mathsf{X}_j$ are the beam with which $\mathsf{T}_j$ begins, by Proposition~\ref{s11:prop:crossing}(ii) and Lemma~\ref{s11:lem:slices}, together with the three packets of $\mathsf{R}_i(t_j^+)$. Since $\mathsf{T}_j(t_j^+)$ is this beam plus $G_j$, the second and third lines agree at $t_j^+$ up to the same kind of errors. All these errors are at most $K_i^{-n_*}$ in $L^2$ by the choice of the internal accuracies.

\emph{The residuals.} Each single field has a residual as small as we wish, by \textup{(T1)}, \textup{(T2)}, Lemmas~\ref{s11:lem:flight}, \ref{s11:lem:free} and Proposition~\ref{s11:prop:crossing}, or is exact. We have to bound the mixed terms. Those between fields other than the histories are negligible by Lemma~\ref{s11:lem:sep} and \eqref{s11:mixed}. For the mixed terms with a history we use replacements until the remaining history is far from the other fields.

\emph{First line.} The train $\mathsf{T}_i$ runs behind $\mathbf{x}_j$, and $|\mathbf{x}_j|=(1+o(1))\mathcal{D}_j$ with $-\mathbf{x}_j$ in a direction within $o(1)$ of $\mathbf{e}_i$; so $\mathsf{T}_i$ and $G_{i+1}$ stay outside the disk of radius $\mathcal{D}_j/3$ about the origin. The rays of $\mathsf{Z}_j$ pass through $\mathbf{x}_j$ at angles close to $45^\circ$ and $90^\circ$ with $\mathbf{e}_0$, so they stay at a distance at least $\mathcal{D}_j/2$ from the origin. We make one replacement of $\mathsf{H}_j$. The remaining history $\mathsf{H}_{j-1}$ is negligible outside $\{|X|\le16\mathcal{D}_{j-1}\}$ by \textup{(H4)}, and $16\mathcal{D}_{j-1}\ll\mathcal{D}_j/3$. The fields $G_j,\mathsf{D}_j^{\mathrm{in}},\mathsf{Z}_{j-1}$ exposed by the replacement are separated from $\mathsf{T}_i$, $\mathsf{Z}_j$, $G_{i+1}$ by Lemma~\ref{s11:lem:sep}. For $i=0$ there is no history.

\emph{Second line.} The crossing is near $\mathbf{x}_j$, and the low parts $G_i,G_{i+1}$ are behind $\mathbf{x}_j$. The rays of $\mathsf{Z}_{j-1}$ are transverse and at the distance at least $\mathcal{D}_{j-1}/2$ from the origin. Only $G_j$ needs care: it reaches up to $\mathbf{x}_j^{\mathrm{ex}}$, at the distance $(1+o(1))\mathcal{D}_{j-1}$ from the origin, which is inside the region of $\mathsf{H}_{j-1}$. One replacement of $\mathsf{H}_{j-1}$ leaves $\mathsf{H}_{j-2}$, negligible outside $\{|X|\le16\mathcal{D}_{j-2}\}$, a disk that none of the other fields meets; the exposed fields are separated from the others by Lemma~\ref{s11:lem:sep}.

\emph{Third line.} The mixed terms within $\mathsf{E}_j$ are those of the first line at the level $j$. The low part $G_{i+1}$ is farther behind than $G_i$. The new point is the radiation $\mathsf{R}_i$. Its two auxiliary packets leave $\mathbf{x}_j$ in transverse directions and stay at a distance at least $\mathcal{D}_j/2$ from the origin. Its third packet, the beam of the level $i$, continues from $\mathbf{x}_j$ in the direction $\mathbf{e}_i$ and passes the origin during $[t_j^+,s_j]$. It does so at the distance at least $c\,\mathcal{D}_j\check K_j^{-1/10}$. Indeed, by \eqref{s11:vertices},
\[
  -\mathbf{x}_j=\sum_{m\le j}\mathcal{D}_m\mathbf{e}_m+O(\check K_j^{0.21}).
\]
The components of the vectors $\mathbf{e}_m$, $m\le j$, perpendicular to $\mathbf{e}_i$ all have the same sign, and that of $\mathbf{e}_j$ is $(1+o(1))\check K_j^{-1/10}$. This distance is smaller than the radius $16\mathcal{D}_{j-1}$ of the region of $\mathsf{H}_{j-1}$, so one replacement is not enough. We therefore make $m_0$ successive replacements, which is possible because $[t_j^+,s_j]\subset I_m$ for all $m<j$. We arrive at $\mathsf{H}_{j-m_0}$, or at zero if $j<m_0$. By \eqref{s11:m0} and \textup{(H4)} this history does not meet the ray, and the exposed fields $G_m,\mathsf{D}_m^{\mathrm{in}},\mathsf{Z}_{m-1}$, $j-m_0<m<j$, do not meet it by Lemma~\ref{s11:lem:sep}(c),(d).

In all three lines the levels of the fields in a mixed term differ by at most $m_0+4$, as required in \eqref{s11:mixed} and \eqref{s11:nss}, and the total cost of the replacements is at most $CK_i^{-n_*-10}$. This proves \textup{(V1)}.

\emph{Sizes.} Each $v_i$ is a sum of at most eight fields. Two of them are trains, and they live on different pieces: $\mathsf{T}_i$ on $[s_i,t_i^{\mathrm{ex}}]$ and $\mathsf{T}_j$, $j=i-1$, on $[t_j^+,s_j]$. Each satisfies \eqref{s10:curv} in its own units, and by \eqref{s11:scalenorms} the curvature integral is the same in physical units. Since $\log\check K_j<\log\check K_i\le\log K_i$, each of the two trains contributes at most $a_0\log K_i$; we pay this full amount on both pieces. For all other fields, $\|D^2w\|_{L^2_tL^\infty}$ is at most one for the histories, by \textup{(H2)}, and $o(1)$ for the others, by \eqref{s11:lowsize}, \eqref{s11:freesize}, Proposition~\ref{s11:prop:crossing}(iv) and Lemmas~\ref{s11:lem:flight}, \ref{s11:lem:low}. Hence $\|D^2v_i\|_{L^2_tL^\infty}$ is at most $(a_0\log K_i)^{1/2}+2$ on each of the two train pieces and at most $2$ on each of the two other pieces. Squaring and adding over the four pieces,
\[
  \begin{aligned}
  \int_{s_i}^{s_{i-1}}\|D^2v_i\|^2_{L^\infty}dt&\le2\big((a_0\log K_i)^{1/2}+2\big)^2+8\\
  &=2a_0\log K_i+8(a_0\log K_i)^{1/2}+16\le(2a_0+2)\log K_i
  \end{aligned}
\]
for $\check K_0$ large. This is the first bound in \textup{(V2)}, and the second is contained in what was said. The slopes are $\varepsilon_1+o(1)$. In $H^m$ the trains are bounded by $C_m K_i^{m+2}$, the histories by \textup{(H3)}, and the packets of the vertex $j=i-1$ by $C_mK_i^m$. In physical units $G_{i+1}$ is bounded by $C_m\check K_{i+1}^{2}(\check K_{i+1}^{0.6+\vartheta})^m$, which is less than $K_i^{m+4}$ because $(0.6+\vartheta)\gamma<1$ and $2\gamma<4$. In $\mathcal{H}$ every field other than a history is bounded by $K_{i-1}^{-c}$, after the scaling \eqref{s11:scalenorms}, by \textup{(T1)}, \eqref{s11:lowsize} and \eqref{s11:freesize}. Together with \textup{(H2)} this gives \textup{(V4)}. For $i=n$ the fields other than the history are $\mathsf{T}_n^\pm(s_n)$ and $\mathsf{Z}_{n-1}(s_n)$.

\emph{The observation.} At the time $t_*=t_0^{\mathrm{ex}}$ the beam of the level $0$ is at its exit point, the origin. We work in the units of the level $0$, with $K=\check K_0$ and the coordinates $(x_\parallel,x_\perp)$ in the axes $\mathbf{e}_0,\mathbf{e}_0^\perp$. At this time only the train $\mathsf{T}_0$ depends on the sign, through its beam $b^\pm$ and the wake in its low part $G_0^\pm$. So
\[
  v_{0,+}(t_*)-v_{0,-}(t_*)=f+w,\qquad f:=b^+(t_*)-b^-(t_*),\quad w:=G_0^+(t_*)-G_0^-(t_*).
\]
We first bound $f$ from below in $L^2$. By Lemma~\ref{s11:lem:slices} at the exit and \eqref{s11:altern}, up to $K^{-n'}$ in $L^2$,
\[
  f=2e^{\I\theta_0}K^{-2}e^{\I Kx_\parallel}\Big(a_\Gamma\sum_{n\in\mathbb{Z}}(-1)^n\,\mathrm b_\times(2\eta^{1/2} n,K_\parallel x_\parallel)\,\mathrm{G}\Big(\frac{K_\perp x_\perp-2n}{\delta_*}\Big)+\mathrm r\Big),
\]
where $\mathrm r$ is a comb of size $K^{-c}$. The teeth of the sum are disjoint up to negligible tails, so the square of its $L^2$ norm is the sum of the squares of the norms of the teeth. The substitutions $y=K_\parallel x_\parallel$ and $y'=(K_\perp x_\perp-2n)/\delta_*$ give the tooth $n$ the squared norm $a_\Gamma^2\sqrt\pi\,\delta_*(K_\perp K_\parallel)^{-1}\int|\mathrm b_\times(2\eta^{1/2} n,y)|^2dy$. The sum over $n$ is a Riemann sum with the step $2\eta^{1/2}$, hence
\[
  \Big\|\sum_{n\in\mathbb{Z}}(-1)^n\,\mathrm b_\times(2\eta^{1/2} n,K_\parallel x_\parallel)\,\mathrm{G}\Big(\frac{K_\perp x_\perp-2n}{\delta_*}\Big)\Big\|_{L^2}^2=\frac{\sqrt\pi\,\delta_*}{2\eta^{1/2} K_\perp K_\parallel}\Big(\int_{\mathbb{R}^2}|\mathrm b_\times|^2+o(1)\Big).
\]
The integral is a fixed positive number, since $|\mathrm b_\times|=\sqrt2\,\sigma_0/(1+\sigma_0^2)$ and $\sigma_0=1$ near the origin. The comb $\mathrm r$ has the $L^2$ norm at most $K^{-c}(\log K)^C(\delta_*/(\eta^{1/2} K_\perp K_\parallel))^{1/2}$, by the remark after Definition~\ref{s11:def:comb}, and $a_\Gamma\approx(\log K)^{1/2}\ge1$. Therefore
\[
  \|f\|_{L^2}\ge4c\,K^{-2}\Big(\frac{\delta_*}{\eta^{1/2} K_\perp K_\parallel}\Big)^{1/2}
\]
with a constant $c>0$. Moreover $f$ is negligible outside the unit disk $B_1$ about the origin. Indeed $\sigma_0$ has compact support, so only the teeth $|n|\le C/\eta^{1/2}$ occur, at $|x_\perp|\le C/(\eta^{1/2} K_\perp)\ll1$; and every tooth, of the sum and of $\mathrm r$, decays rapidly in $K_\parallel x_\parallel$.

We now choose $\Phi_*$ from $f$ itself. Let $\psi\in C_c^\infty(\mathbb{R}^2)$ with $0\le\psi\le1$, $\psi=1$ on $B_1$, supported in the disk $B_2$ of radius $2$, and let
\[
  \Phi_*:=\psi f/\|\psi f\|_{L^2}.
\]
This function is smooth, supported in $B_2$ and of norm one. It does not depend on $n$, because the trains of the level $0$ do not. Since $0\le\psi\le1$,
\[
  \Re\int f\,\overline{\Phi_*}\,dx=\frac{\int\psi|f|^2dx}{\|\psi f\|_{L^2}}\ge\|\psi f\|_{L^2}\ge\|f\|_{L^2(B_1)}\ge3c\,K^{-2}\Big(\frac{\delta_*}{\eta^{1/2} K_\perp K_\parallel}\Big)^{1/2}.
\]
Any other function contributes at most its $L^2$ norm on $B_2$, by the Cauchy--Schwarz inequality. So an error which is small in $L^2$ on $B_2$ is harmless, and no pointwise information on the comb is needed. The wake $w$ is negligible on $B_2$ by \textup{(T4)(d)}, which places $G_0^\pm(t_*)$ in $\{x_\parallel\le-cK^{0.009}\}$. Hence the pairing of $v_{0,+}(t_*)-v_{0,-}(t_*)$ with $\Phi_*$ is at least $2c\,K^{-2}(\delta_*/(\eta^{1/2} K_\perp K_\parallel))^{1/2}$.

In physical units the heights and the variables are multiplied by $\ell_0^{1/2}$, and the normalized test function becomes $\ell_0^{-1/2}\Phi_*(X/\ell_0^{1/2})$, supported in the disk of radius $2\ell_0^{1/2}$. So the pairing is multiplied by $\ell_0=\check K_0^{-2\vartheta}$. With $\delta_*/\eta^{1/2}=\check K_0^{-\nu/40}$ and $K_\perp K_\parallel=\check K_0^{\alpha_\perp+\alpha_\parallel}$, the pairing is at least
\[
  2c\,\check K_0^{-2\vartheta-2-(\alpha_\perp+\alpha_\parallel)/2-\nu/80}\ge K_0^{-4},
\]
because $\alpha_\perp+\alpha_\parallel<1$ and $K_0=\check K_0^{1+\vartheta}$. The fields $G_i$, $i\ge1$, lie behind $\mathbf{x}_0$, at a distance of the order $\mathcal{D}_0$ from the origin, and the radiation $\mathsf{R}_i(t_*)$ is far from the origin by Lemma~\ref{s11:lem:sep}(e). This proves \textup{(V5)}.
\end{proof}

\subsection{Comparison of the true solutions}\label{s11:ss:compare}
So far all objects were approximate solutions, or exact solutions that do not depend on the sign. We now introduce the true solutions and show that they follow the approximate ones through all $n$ levels. The difficulty is that the stability estimate \textup{(S)} loses the factor $K^{C_1(1+a)}$, where $a\log K$ bounds the curvature integral. A solution that has passed through the levels $n,n-1,\dots,0$ has accumulated the curvature of all of them. The loss must be paid at each level in terms of the frequency of that level. Therefore, after the crossing, we compare the true solution $u_i$ started at the level $i$ with the \emph{true} solution $u_{i-1}$ started at the level $i-1$, plus the fields that leave. The curvature integral of $u_{i-1}$ is $b_0\log K_{i-1}\le(b_0/\gamma)\log K_i$, and since $\gamma>1$ this leaves room for the train of the level $i$.

For $0\le i\le n$ and each sign let $u_i$ be the exact solution of \eqref{s4:graph} on $[s_i,t_*]$ with $u_i(s_i)=v_i^0$. By \textup{(V2)}, \textup{(V4)} and Lemma~\ref{s4:lem:heights} it exists, has slope at most $1/8$, and
\begin{equation}\label{s11:uhigh}
  \sup_{[s_i,t_*]}\|u_i\|_{H^m}\le C_mK_i^{m+4},\qquad m\le m_{\max}.
\end{equation}
Fix $\iota>0$ with $(1+\iota)^2<\gamma$ and constants $b_0$, $a_1$, $n_*$ with
\begin{equation}\label{s11:b0}
  a_1:=\frac{(1+\iota)\,b_0}{\gamma}+1,\qquad b_0\ge 2a_0+4+(1+\iota)\,a_1 ,
\end{equation}
\begin{equation}\label{s11:nstar}
  n_*\ge C_1(8+2a_0+a_1)+30 .
\end{equation}
The condition on $b_0$ reads $b_0\big(1-(1+\iota)^2/\gamma\big)\ge 2a_0+5+\iota$ and can be satisfied because $(1+\iota)^2<\gamma$.

\begin{proposition}[Comparison]\label{s11:prop:compare}
For $\check K_0$ large, uniformly in $n$, in the sign and in $0\le i\le n$:
\begin{enumerate}
\item[(U1)] $\displaystyle\int_{s_i}^{t_*}\|D^2u_i\|^2_{L^\infty}dt\le b_0\log K_i$;
\item[(U2)] $\displaystyle\sup_{[s_i,s_{i-1}]}\|u_i-v_i\|_{L^2}\le K_i^{-n_*+C_1(6+2a_0)}$;
\item[(U3)] for $i\ge1$: $\displaystyle\sup_{[s_{i-1},t_*]}\big\|u_i-u_{i-1}-\mathsf{R}_i-G_{i+1}\big\|_{L^2}\le K_i^{-20}$.
\end{enumerate}
\end{proposition}

\begin{proof}
We argue by induction on $i$, starting at the bottom.

\emph{Step 1: the first comparison.} On $[s_i,s_{i-1}]$ we apply \textup{(S)} to $u_i$ and $v_i$ successively on the four intervals of \textup{(V1)}, adding the jump at each of the three interior times to the error. The hypotheses on the norms are \eqref{s11:uhigh} and \textup{(V2)}; the losses multiply, and the sum of the numbers $1+a$ over the four intervals is at most $4+(2a_0+2)$. Take $C_1$ at least two larger than the constant needed in (S) and use that smaller constant at each individual application. Then the factor from adding the finitely many jumps and residuals is absorbed, since their count is at most seven. This gives \textup{(U2)} and $\|D^2(u_i-v_i)\|_{L^\infty}\le K_i^{-4}$, hence, with \textup{(V2)},
\begin{equation}\label{s11:first}
  \int_{s_i}^{s_{i-1}}\|D^2u_i\|^2_{L^\infty}dt\le(2a_0+3)\log K_i .
\end{equation}
For $i=0$ this is \textup{(U1)}, because $s_{-1}=t_*$ and $b_0\ge 2a_0+3$. Let now $i\ge1$, $j=i-1$, and assume \textup{(U1)} for $j$.

\emph{Step 2: $u_j$ far from the origin.} We claim that
\begin{equation}\label{s11:ufar}
  u_j-G_i\ \text{is negligible on }\{|X|\ge\mathcal{R}_i/2\}\text{ for }s_j\le t\le t_*,\qquad\mathcal{R}_i=\check K_j^{1+\vartheta+\beta/2} .
\end{equation}
At the time $s_j$ we have $u_j-G_i=v_j^0-G_i=\mathsf{T}_j+\mathsf{H}_{j-1}+\mathsf{Z}_{j-1}$ by \eqref{s11:Ei}. The train $\mathsf{T}_j$ is near $\mathbf{x}_j$, the history is negligible outside $\{|X|\le16\mathcal{D}_{j-1}\}$, and the centres of $\mathsf{Z}_{j-1}$ are at distances at most $2\mathcal{D}_j$ from the origin, as in Step 1 of the proof of Proposition~\ref{s11:prop:hist}. Since $\mathcal{D}_j\approx\check K_j^{1-\vartheta}\ll\mathcal{R}_i$, the difference is negligible outside $\{|X|\le\mathcal{R}_i/4\}$ at the time $s_j$. Both $u_j$ and $G_i$ are exact solutions on $[s_j,t_*]$. We apply \textup{(L)} with $K=K_i$, $P=K_j$, $S\le1$ and $R=\mathcal{R}_i/4$. Use the stronger tail accuracy for (H4) fixed above, supplied directly by compact terminal support. The condition on $R$ holds since $\mathcal{R}_i\ge K_jK_i^{\beta/4}$. The curvature integral of $u_j$ is at most $b_0\log K_j\le b_0\log K_i$ by the induction hypothesis, and that of $G_i$ is $o(1)$. The derivatives of $u_j$ are bounded by \eqref{s11:uhigh} at the level $j$; those of $G_i$ by $C_m\check K_i^{2}(\check K_i^{0.6+\vartheta})^m$ in physical units, where $\check K_i^{0.6+\vartheta}\le K_j$ and $\check K_i^2$ is a fixed power of $K_i$. This proves \eqref{s11:ufar}. It is here that the true solution of the lower level is controlled far away without any knowledge of its interior.

\emph{Step 3: the comparison function.} On $[s_j,t_*]$ let
\[
  \tilde u_i:=u_j+\mathsf{R}_i+G_{i+1} .
\]
The first and the third term are exact solutions and $\mathsf{R}_i$ has a residual as small as we wish. We show that the mixed terms are negligible. By Lemma~\ref{s11:lem:sep}(e), applied with $j$ in place of the index there, $\mathsf{R}_i$ is negligible in $\{\mathbf{m}_j\cdot X<2\mathcal{R}_i\}$, while $G_i$ and $G_{i+1}$ are negligible in $\{\mathbf{m}_j\cdot X>\mathcal{R}_i/2\}$. In the latter half-plane we have $|X|>\mathcal{R}_i/2$, so there $u_j$ equals $G_i$ up to a negligible term by \eqref{s11:ufar}, and is negligible itself. Hence at every point either $\mathsf{R}_i$ or $u_j+G_{i+1}$ is negligible. Next, $G_{i+1}$ is negligible in the disk $\{|X|\le\mathcal{D}_i/2\}$, which contains $\{|X|\le\mathcal{R}_i\}$ since $(1-\vartheta)\gamma>1+\vartheta+\beta/2$; outside $\{|X|\le\mathcal{R}_i/2\}$ we replace $u_j$ by $G_i$ at a negligible cost, and the mixed terms of $G_i$ and $G_{i+1}$ are negligible by Lemma~\ref{s11:lem:sep}(a). Arguing as for \eqref{s11:mixed} we conclude that
\[
  \|\pa_t\tilde u_i-\mathcal{N}(\tilde u_i)\|_{L^1([s_j,t_*];H^4)}\le K_i^{-n_*} .
\]
The slope of $\tilde u_i$ is at most $1/4$, its norms in $H^m$ are bounded by $C_mK_i^{m+4}$, and by the induction hypothesis, \textup{(V2)} and the inequality $(x+y)^2\le(1+\iota)x^2+(1+\iota^{-1})y^2$,
\begin{equation}\label{s11:second}
  \int_{s_j}^{t_*}\|D^2\tilde u_i\|^2_{L^\infty}dt\le(1+\iota)\,b_0\log K_j+(1+\iota^{-1})\le\Big(\frac{(1+\iota)\,b_0}{\gamma}+1\Big)\log K_i=a_1\log K_i ,
\end{equation}
because $\log K_j\le\gamma^{-1}\log K_i$. This is the point of the whole induction: the curvature of the lower levels enters with the factor $1/\gamma<1$.

\emph{Step 4: the second comparison.} At the time $s_j$ we have $u_j(s_j)=v_j^0$, so by \textup{(V3)} $\tilde u_i(s_j)=v_i(s_j)$, and by \textup{(U2)}
\[
  \|u_i(s_j)-\tilde u_i(s_j)\|_{L^2}\le K_i^{-n_*+C_1(6+2a_0)} .
\]
We apply \textup{(S)} on $[s_j,t_*]$ with $a=a_1$. By \eqref{s11:nstar} the result is
\[
  \sup_{[s_j,t_*]}\|u_i-\tilde u_i\|_{L^2}\le K_i^{-n_*+C_1(6+2a_0)+C_1(1+a_1)}\le K_i^{-20},\qquad\sup_{[s_j,t_*]}\|D^2(u_i-\tilde u_i)\|_{L^\infty}\le K_i^{-4} .
\]
The first bound is \textup{(U3)}. The second and \eqref{s11:second} give $\int_{s_j}^{t_*}\|D^2u_i\|^2_{L^\infty}dt\le((1+\iota)a_1+1)\log K_i$, and with \eqref{s11:first} and \eqref{s11:b0} we obtain \textup{(U1)} for $i$:
\[
  \int_{s_i}^{t_*}\|D^2u_i\|^2_{L^\infty}dt\le\big(2a_0+3+(1+\iota)a_1+1\big)\log K_i\le b_0\log K_i .\qedhere
\]
\end{proof}

Note that the solution of the level $i$ is never compared with an approximate solution of a lower level, and that an error of the size $K_0^{-n_*}$ is never interpolated against a norm of the size $K_n^{m}$: each comparison uses the frequency of its own level only.

\begin{corollary}[Separation at the time $t_*$]\label{s11:cor:gap}
For $\check K_0$ large and every $n\ge1$,
\[
  \Big|\Re\int\big(u_{n,+}-u_{n,-}\big)(t_*,X)\,\overline{\Phi_*(X)}\,dX\Big|\ge\tfrac12K_0^{-4} .
\]
\end{corollary}
\begin{proof}
Adding \textup{(U3)} for $i=1,\dots,n$ and \textup{(U2)} for $i=0$ at the time $t_*$, we get for each sign
\[
  \Big\|u_n(t_*)-v_0(t_*)-\sum_{i=1}^n\big(\mathsf{R}_i+G_{i+1}\big)(t_*)\Big\|_{L^2}\le\sum_{i=0}^nK_i^{-20} .
\]
By \textup{(V5)} the fields $\mathsf{R}_i(t_*)$ and $G_{i+1}(t_*)$ are negligible on the support of $\Phi_*$, and the difference of the two functions $v_{0,\pm}(t_*)$ has a pairing of modulus at least $K_0^{-4}$. Since the frequencies $K_i$ grow faster than geometrically,
\[
  2\sum_{i\ge0}\big(K_i^{-20}+K_i^{-n_\dagger}\big)<\tfrac12K_0^{-4}
\]
for $\check K_0$ large. This sum does not depend on $n$.
\end{proof}

\subsection{The limit; proof of Theorem \ref{thm:B}}\label{s11:ss:limit}
The two true solutions now differ at the time $t_*$ by a fixed amount, uniformly in $n$, and it remains to let $n\to\infty$. We prove Theorem~\ref{thm:B} in the following form. For every $\varepsilon>0$ there are an admissible datum $\mathbf{d}_\infty$ with $\|\mathbf{d}_\infty\|_Y\le\varepsilon$ and two sequences of smooth admissible data converging to $\mathbf{d}_\infty$ in $Y$. Their solutions converge in $C([0,1];Y)$ to two different limits, and at a time $t_*\in(0,1)$ the two limits are different surfaces. In particular $\mathcal{L}(\mathbf{d}_\infty)$ has more than one element, and property \textup{(A2)} of Definition~\ref{s2:def:limits} fails at the regularity $\varrho$.

\begin{proof}[Proof of Theorem~\ref{thm:B}]
Fix the constants in the order of Subsection~\ref{s11:ss:order}, with $\varepsilon_1$ so small that heights of size $2\varepsilon_1$ in $\mathcal{H}$ give data of size at most $\varepsilon$ in $Y$ (Lemma~\ref{s4:lem:heights}), and then $\check K_0$ so large that Propositions~\ref{s11:prop:hist}, \ref{s11:prop:approx}, \ref{s11:prop:compare} and Corollary~\ref{s11:cor:gap} hold. From now on $\check K_0$ is fixed and only the number $n$ of levels varies.

\emph{The data.} For $n\ge1$ and each sign the height $v^0_{n,\pm}$ is smooth, with all Sobolev norms finite, and by \textup{(V4)} and \eqref{s11:Hlimit}
\begin{equation}\label{s11:dataconv}
  \|v^0_{n,\pm}-v_\infty\|_{\mathcal{H}}\le CK_{n-1}^{-c}+\|\mathsf{H}_{n-1}(s_n)-v_\infty\|_{\mathcal{H}}\longrightarrow0\qquad(n\to\infty).
\end{equation}
The two sequences of heights have the same limit: the two trains of the top level, which carry the sign, are small in $\mathcal{H}$ by a power of $K_n$, by the cost counts \eqref{s10:cost}. Let $\mathbf{d}_{n,\pm}$ and $\mathbf{d}_\infty$ be the admissible data associated with the graphs of $v^0_{n,\pm}$ and of $v_\infty$ by Lemma~\ref{s4:lem:heights}, that is, after the change to harmonic coordinates and to the Coulomb frame. The data $\mathbf{d}_{n,\pm}$ are smooth, $\|\mathbf{d}_\infty\|_Y\le\varepsilon$, and since the map from heights to data is continuous from the ball of radius $2\varepsilon_1$ of $\mathcal{H}$ to $Y$, both sequences $\mathbf{d}_{n,+}$ and $\mathbf{d}_{n,-}$ converge to $\mathbf{d}_\infty$ in $Y$.

\emph{The solutions.} By Theorem~\ref{s2:thm:apriori} and Lemma~\ref{s4:lem:heights}, the solution on $[0,1]$ with the datum $\mathbf{d}_{n,\pm}$ is a family of surfaces which are graphs of heights $\check u_{n,\pm}(t)$ of small slope, solving \eqref{s4:graph} with $\check u_{n,\pm}(0)=v^0_{n,\pm}$, and $\|\pa_t\check u_{n,\pm}\|_{L^\infty_tL^2}\le C$ uniformly in $n$. Smooth solutions of \eqref{s4:graph} with the same datum coincide, by \eqref{s4:midpoint}. Hence
\[
  \check u_{n,\pm}(t)=u_{n,\pm}(t+s_n)\qquad\text{for }0\le t\le t_*-s_n .
\]
The solutions of the theorem are thus the solutions compared in Subsection~\ref{s11:ss:compare}, with the time shifted by $s_n$; no forcing and no restart occurs in them. By Corollary~\ref{s11:cor:gap} and the bound of the velocity,
\begin{equation}\label{s11:gaplimit}
  \Big|\Re\int\big(\check u_{n,+}-\check u_{n,-}\big)(t_*)\,\overline{\Phi_*}\,dX\Big|\ge\tfrac12K_0^{-4}-2Cs_n\ge\tfrac14K_0^{-4}
\end{equation}
for $n$ large, because $s_n\to0$.

\emph{The realizations.} We compare the solutions as surfaces, through the normalized realizations of Subsection~\ref{s4:ss:limits}. For each $n$ and sign let $F_{n,\pm}$ be the realization of Lemma~\ref{s4:lem:heights}(iii): for every $t$ the surface $F_{n,\pm}(t,\cdot)$ is the graph of $\check u_{n,\pm}(t)$ over the plane $\mathbb{R}^2\times\{0\}$. At $t=0$ it is the graph map composed with the inverse of the harmonic coordinates $\Xi_0$ of Lemma~\ref{s4:lem:correct}, and $\Xi_0(0)=0$, $\varphi_0(0)=0$. So $F_{n,\pm}(0,0)=z_{n,\pm}:=(0,v^0_{n,\pm}(0))$, and the frame matrix $M_{n,\pm}$ of $F_{n,\pm}$ at $(t,x)=(0,0)$ is made of the derivative of the graph map times $D\Xi_0^{-1}(0)$ and of the orthonormalized normals of the graph at the origin. By \eqref{s11:dataconv} and Lemma~\ref{s4:lem:heights}(i),(ii), $z_{n,\pm}\to z_\infty:=(0,v_\infty(0))$, the graph maps and their normal frames converge locally uniformly together with their first derivatives, and the data converge in $Y$. Lemma~\ref{s4:lem:correct}(iii) then gives $D\Xi_0^{-1}(0)\to D\Xi_{0,\infty}^{-1}(0)$, so $M_{n,\pm}\to M_\infty$, the frame matrix computed in the same way from $v_\infty$. The normalized realization is $R_{n,\pm}(F_{n,\pm}-z_{n,\pm})$, where $R_{n,\pm}$ is the rotation with $R_{n,\pm}M_{n,\pm}=P_{n,\pm}$, the positive square root of the Gram matrix of $M_{n,\pm}$.

\emph{One subsequence and one plane.} By Proposition~\ref{s4:prop:found}(a) and the compactness of the rotation group, there is a subsequence of $n$ along which the solutions of the sign $+$ converge in $C([0,1];Y)$ to an element $\mathbf{s}_+\in\mathcal{L}(\mathbf{d}_\infty)$ and $R_{n,+}\to R_+$. A further subsequence gives the same for the sign $-$, with a limit $\mathbf{s}_-$ and a rotation $R_-$. We use this one subsequence for both signs; no diagonal argument is needed. By Proposition~\ref{s4:prop:found}(b) the normalized realizations converge locally uniformly, together with $\pa_xF$, to realizations $F_\pm$ of $\mathbf{s}_\pm$, and the initial value of $F_\pm$ is the normalized realization of $\mathbf{d}_\infty$ for both signs. Let $P_\infty$ be its frame matrix at the origin. Passing to the limit in $R_{n,\pm}M_{n,\pm}=P_{n,\pm}$ gives $R_\pm M_\infty=P_\infty$. Thus $R_+$ and $R_-$ are both the orthogonal factor in the polar decomposition $M_\infty=R^{-1}P_\infty$, which is unique, and $R_+=R_-=:R_\infty$. Consequently, for both signs,
\[
  F_{n,\pm}=R_{n,\pm}^{-1}\big(R_{n,\pm}(F_{n,\pm}-z_{n,\pm})\big)+z_{n,\pm}\longrightarrow F_{\infty,\pm}:=R_\infty^{-1}F_\pm+z_\infty
\]
locally uniformly, together with $\pa_xF$, by one and the same rigid motion.

\emph{The two limits at the time $t_*$.} Write $F_{n,\pm}(t_*,x)=(\Xi_{n,\pm}(x),\check u_{n,\pm}(t_*,\Xi_{n,\pm}(x)))$. We first show that the horizontal parts $\Xi_{n,\pm}$ are bi-Lipschitz, uniformly in $n$. Let $w\in\mathbb{R}^2$ and write $\Xi=\Xi_{n,\pm}$, $\check u=\check u_{n,\pm}(t_*)$. On the one hand $|\pa_xF\,w|^2=w\cdot(I_2+h)w$, where the metric $I_2+h$ has $\|h\|_{L^\infty}\le1/2$ because $h$ is small in $Y$. On the other hand $\pa_xF\,w=(D\Xi\,w,D\check u\,D\Xi\,w)$ and the slope is at most $1/8$, so
\[
  |D\Xi\,w|^2\le|\pa_xF\,w|^2\le\big(1+\tfrac1{64}\big)|D\Xi\,w|^2 .
\]
Together, $\tfrac14|w|^2\le|D\Xi\,w|^2\le\tfrac32|w|^2$. Since $\Xi$ is a diffeomorphism of the plane (Lemma~\ref{s4:lem:heights}(iii)), it follows that $\Xi$ and $\Xi^{-1}$ are Lipschitz with the constant $2$. A locally uniform limit of such homeomorphisms of the plane is a bi-Lipschitz homeomorphism, and the inverses converge locally uniformly. Hence $F_{\infty,\pm}(t_*,\cdot)$ is the graph over $\mathbb{R}^2\times\{0\}$ of a function $\check u_{\infty,\pm}(t_*)$, and $\check u_{n,\pm}(t_*)\to\check u_{\infty,\pm}(t_*)$ locally uniformly. Since $\Phi_*$ has compact support, \eqref{s11:gaplimit} passes to the limit:
\[
  \Big|\Re\int\big(\check u_{\infty,+}-\check u_{\infty,-}\big)(t_*)\,\overline{\Phi_*}\,dX\Big|\ge\tfrac14K_0^{-4} .
\]
So at the time $t_*$ the two limiting surfaces are graphs over one plane of two different functions. They are different subsets of $\mathbb{R}^4$, and no change of coordinates and no rotation of the frame identifies them.

\emph{The two limits are different.} Suppose that $\mathbf{s}_+=\mathbf{s}_-$. By Proposition~\ref{s4:prop:found}(b), the normalized realizations of every sequence of smooth solutions converging to $\mathbf{s}_+$ converge to one and the same realization with the initial value of $\mathbf d_\infty$. Applied to the solutions of the sign $-$, this gives $F_-=F_+$, hence $F_{\infty,-}=F_{\infty,+}$, against the preceding paragraph. Therefore $\mathbf{s}_+\ne\mathbf{s}_-$.
\end{proof}

\begin{remark}
The datum $\mathbf{d}_\infty$ cannot be smooth, since Proposition~\ref{s4:prop:found} gives a unique limit at a smooth datum. At the initial time the two sequences differ only at the top level, whose size tends to zero in $\mathcal H$. At $t_*$ the fixed test at the bottom level separates them.
\end{remark}

\subsection{Proof of Theorem \ref{thm:C}}\label{s11:ss:continuum}
We prove Theorem~\ref{thm:C} in the following form. Let $\mathbf{d}_\infty$, $t_*$ and $\Phi_*$ be as in the preceding proof. There is a nondegenerate closed interval $[p_1,p_2]$ such that for every $p\in[p_1,p_2]$ there is an element of $\mathcal{L}(\mathbf{d}_\infty)$ whose surface at the time $t_*$ is the graph of a height $\check u$ with
\[
  \Re\int\check u(t_*,X)\,\overline{\Phi_*(X)}\,dX=p .
\]
In particular $\mathcal{L}(\mathbf{d}_\infty)$ has the cardinality of the continuum, and its elements for different $p$ are different surfaces at the time $t_*$.

\begin{proof}[Proof of Theorem~\ref{thm:C}]
The idea is to join the two initial heights of the preceding proof by a segment and to use the intermediate value theorem for each $n$. The constraints are not an obstacle, because we interpolate the heights and not the data.

Let $n$ run through the subsequence of the preceding proof. For $\varsigma\in[0,1]$ let
\[
  v_n^\varsigma:=(1-\varsigma)\,v^0_{n,-}+\varsigma\,v^0_{n,+} .
\]
These heights are smooth, they lie in the ball of radius $2\varepsilon_1$ of $\mathcal{H}$, which is convex, and by \eqref{s11:dataconv} they converge to $v_\infty$ in $\mathcal{H}$ uniformly in $\varsigma$. Let $\mathbf{d}_n^\varsigma$ be the associated smooth admissible data and $\check u_n^\varsigma$ the heights of the solutions, as in the preceding proof, and let
\[
  p_n(\varsigma):=\Re\int\check u_n^\varsigma(t_*,X)\,\overline{\Phi_*(X)}\,dX .
\]

\emph{Continuity in $\varsigma$ for fixed $n$.} For fixed $n$ the heights $v_n^\varsigma$ are bounded in $H^{6}$ uniformly in $\varsigma$, so by Lemma~\ref{s4:lem:heights} the solutions $\check u_n^\varsigma$ are bounded in $L^\infty_tH^{6}$, and their second derivatives are bounded, by a constant depending on $n$. For two parameters $\varsigma,\varsigma'$ the midpoint mass \eqref{s4:midpoint} of the two solutions grows at most by a factor depending on $n$, so
\[
  \|\check u_n^\varsigma(t_*)-\check u_n^{\varsigma'}(t_*)\|_{L^2}\le C_n\|v_n^\varsigma-v_n^{\varsigma'}\|_{L^2}=C_n|\varsigma-\varsigma'|\,\|v^0_{n,+}-v^0_{n,-}\|_{L^2} .
\]
Hence $p_n$ is continuous on $[0,1]$. No bound uniform in $n$ is needed here.

\emph{Intermediate values.} By the preceding proof, $p_n(0)\to p_-$ and $p_n(1)\to p_+$ along the subsequence, where $p_\pm$ are the pairings of the two limiting heights with $\Phi_*$. Moreover $|p_+-p_-|\ge\tfrac14K_0^{-4}$. Exchanging the signs if necessary we may assume $p_-<p_+$. Fix $p_-<p_1<p_2<p_+$. For $n$ large, $p_n(0)<p_1<p_2<p_n(1)$, and for every $p\in[p_1,p_2]$ there is $\varsigma_n=\varsigma_n(p)$ with $p_n(\varsigma_n)=p$.

\emph{The limit.} Fix $p\in[p_1,p_2]$. The data $\mathbf{d}_n^{\varsigma_n}$ are smooth and converge to $\mathbf{d}_\infty$ in $Y$, by the uniform convergence of the heights and the continuity of the map from heights to data. By Proposition~\ref{s4:prop:found}(a) a further subsequence of the solutions converges in $C([0,1];Y)$ to an element of $\mathcal{L}(\mathbf{d}_\infty)$. As in the preceding proof, the heights at the time $t_*$ converge locally uniformly to the height $\check u(t_*)$ of the limiting surface. Its pairing with $\Phi_*$ is $\lim p_n(\varsigma_n)=p$. Two values of $p$ give two different heights over the same plane, hence two different surfaces and, by the uniqueness of the
realization in Proposition~\ref{s4:prop:found}(b), two different elements of $\mathcal{L}(\mathbf{d}_\infty)$.
\end{proof}

\begin{remark}
The subsequence in the last step depends on $p$, and the argument gives no continuous choice of a limit as a function of $p$. It shows that the set of limits at the single datum $\mathbf{d}_\infty$ contains, at the time $t_*$, surfaces realizing every value of one continuous functional in an interval. By Proposition~\ref{s4:prop:found}(a) the set $\mathcal{L}(\mathbf{d}_\infty)$ is compact and connected, which is consistent with this picture: the two limits of Theorem~\ref{thm:B} cannot be isolated.
\end{remark}

\appendix
\section{Corrections to the proof of the a priori bound of \texorpdfstring{\cite{ZZ26}}{Zhang and Zhou}}\label{sA}

Theorem~\ref{s2:thm:apriori} uses the a priori estimates of \cite{ZZ26} for smooth geometric flows with small gauge data over a bounded range of regularities. While using it we found that the proof given in \cite{ZZ26} needs the corrections listed here. None of them changes the gauge, the equations, the structure lemmas or the strategy. They concern the norm $\mathscr{N}$ in which the sources are measured, some error terms of the interaction Morawetz estimate, two low-frequency points, the existence of the gauge, and the dependence of the smallness on the regularity. We state each correction and the idea of its proof. Equation labels and numbers refer to \cite{ZZ26}.

\subsection{The norm \texorpdfstring{$\mathscr{N}$}{N}}
In \cite[Section 3.4]{ZZ26} the norm $|F|_{\mathscr{N}}$ is defined as a supremum of $|\int F\,\mathscr{V}\,dxdt|$ over test functions $\mathscr{V}$ which do not depend on time: constants, primitives $\int^{x_\alpha}u$ of functions $u\in L^1(\mathbb{R})$, and $a_\alpha*v$ with $v\in L^1(\mathbb{R}^2)$, $a(x)=|x|$. It is then applied with tests that depend on time: in the div-curl lemmas the test is the primitive of the density of the partner wave at the time $t-s$, in the interaction Morawetz estimate it is $a_\alpha$ convolved with the mass or momentum density at time $t$, and in the energy estimates it is the indicator of $[0,t]$. This matters, because with time-independent tests the general statements are false. For instance, a wave packet whose centre visits the points of a fine grid in rapid succession has sources that are small against every fixed test, because each test sees it only for a short time, while its bilinear norms are not small.

The correction is to take the supremum over the three families
\begin{itemize}
\item $\mathscr{V}=\chi(t)$ with $|\chi|\le1$;
\item $\mathscr{V}(t,x)=\int_{-\infty}^{x_\alpha}u(t,x_\alpha')dx_\alpha'$ with $\sup_t\|u(t)\|_{L^1_{x_\alpha}}\le1$;
\item $\mathscr{V}$ with $\sup_t\|\mathscr{V}(t)\|_{L^\infty_x}\le1$ and $\sup_{t,j}2^j\|\dot P_j\mathscr{V}(t)\|_{L^2_x}\le1$,
\end{itemize}
The tests need only be measurable in time. When we say below that a function belongs to one of these families, we allow an absolute constant in its bounds. The third family contains $a_\alpha*v(t)$ for $\sup_t\|v(t)\|_{L^1}\le1$, and more generally $\kappa*v(t)$ for bounded kernels with $|\hat\kappa(\xi)|\le|\xi|^{-2}$. All bounds for $\mathscr{N}$-norms in \cite{ZZ26} remain true: each of them is obtained either from a bound in $L^1_{t,x}$, or from \cite[Lemma 3.2]{ZZ26}, whose proof is an argument at fixed time followed by the Cauchy--Schwarz inequality in time, and goes through for the three families. No proof in \cite{ZZ26} integrates by parts in time against the test.
We use the norm $\mathscr{N}$ in particular through the following transfer of half a derivative:
\[
 \big||D|^{1/2}f\cdot b\big|_{\mathscr N}\lesssim
 \|f\|_{L^2_tH^{\delta'}}\|b\|_{L^2_tH^{1/2+\delta'}} ,
 \qquad 0<\delta'\ll\delta .
\]
To prove it, we decompose $f=\sum_jf_j$ and $b=\sum_ib_i$ into Littlewood--Paley blocks at frequencies $2^j$ and $2^i$, and we estimate each product $|D|^{1/2}f_j\cdot b_i$ at a fixed time.

\emph{Case $i\ge j-4$.} We bound the test in $L^\infty$. After we charge half a derivative to $b$, the remaining factor is $2^{(j-i)/2}$, which is summable.

\emph{Case $i<j-4$.} The product then has frequency $2^j$ up to a constant factor, so only the part of the test at frequency $2^{j+O(1)}$ contributes. For a test of the third family we bound this part by $2^{-j}$ in $L^2$, and we bound $b_i$ by $2^i$ times its $L^2$ norm in $L^\infty$. This gives the factor $2^{(i-j)/2}$. For a primitive we bound the test by $2^{-j}$ in $L^1_{x_\alpha}$ and use the one-dimensional Bernstein inequality on both inputs. After we charge half a derivative to $b_i$, the remaining factor is one. It is summable over nonnegative $i,j$ because of the two losses $\delta'$ in the norms.

\emph{Negative indices.} Blocks with negative $i$ are summed with the factor $2^{i/2}$. Blocks with negative $j$ are summed directly with the factor $2^{j/2}$, against the bounded test and $b_{\le j}$.

Finally, the Cauchy--Schwarz inequality in time completes the estimate.

\subsection{The interaction Morawetz estimate}
Three points in the proof of \cite[Proposition 9.5]{ZZ26} need correction.

\emph{The momentum law.} In the derivation of the momentum balance law the term $B\phi_k$ of the equation is dropped at one place. With it, the two contributions $\pm\tfrac12\pa_\gamma(B|\phi_k|^2)$ cancel, and the law has no flux of the form $-\tfrac12\pa_\gamma(B_{\le k}|\phi_k|^2)$; the only effect of $B$ is the term $-(\pa_\gamma B)|\phi_k|^2$ in the source. Consequently the error terms $\mathrm{Err}_3$, $\mathrm{Err}_4$ are absent, and the kernel estimate used for them, which is not true as stated (it would need $|\nabla|^{-1}:L^1\to L^2$ in two dimensions), is not needed.
In the momentum source, $\partial_\gamma g^{\alpha\beta}$ multiplies $\Re(\partial_\alpha\bar\phi_k\partial_\beta\phi_k)$. We keep the transport flux, with the plus sign, on the left side of the law.

The div-curl lemmas also need two adjustments. In them a high wave at frequency $2^k$ interacts with a low wave at frequency $2^j$, at least $50$ blocks lower. In both bilinear lemmas the norm of the high wave at the endpoints in time is $L^\infty_tL^2_x$. In the first lemma the parabolic factor is $2^{-\delta j}c_j$, once the parabolic bounds have been improved. Both facts follow from the endpoint terms, which are products of the low mass and the high momentum. These terms are bounded by $O(2^k)$ times the product of the two squared mass norms.

For each delay we integrate over the actual common time interval of the two waves. On this interval, differentiating the low density costs a factor $O(2^j)$; this holds under the supremum over spatial translations, because a derivative of a block is a convolution. The inverse of the conic derivative for the high wave gains the factor $2^{-k}$. The separation $50$ between $j$ and $k$ can be enlarged everywhere to absorb the product of the kernel constants and $2^{j-k}$.

Two terms remain. The second derivative of the high density in the integrated flux is handled by moving one derivative to the low density. The transport coefficient divided by $2^k$ is small by Bernstein's inequality. No $L^1$ bound for Riesz transforms is used.

\emph{The transport term.} The error term
\[
  \mathrm{Err}_1=\iint a_{\alpha\gamma}(x-y)\big(U^\alpha(x)-U^\alpha(y)\big)\,|\phi_k(x)|^2\,\Im(\bar\phi_k\pa^\gamma\phi_k)(y)\,dxdy,\qquad U=U_{\le k},
\]
is written in \cite{ZZ26} with $\pa_xU$ at the point $y+s(x-y)$ and then bounded by a supremum over translations of an $\mathscr{N}$-norm. The point $y+s(x-y)$ is not a translate of $x$ or of $y$, so this step is not justified. A correct argument is as follows. Decompose $U=\sum_{m\le k}P_mU$ and split the kernel $a_{\alpha\gamma}$ at the distance $2^{-m}$. The far part is $2^m$ times a bounded kernel whose Fourier transform is $O(|\xi|^{-2})$; convolved with the mass or the momentum density it is a multiple of a test of the third family, and the factor $2^mP_mU$ is an average of translates of $\pa_xP_mU$. In the near part $P_mU(x)-P_mU(y)$ is expanded by Taylor's formula around $x$, which converges because $P_mU$ is band-limited and $|x-y|\le2^{1-m}$; each term is again a product of a derivative of $P_mU$ at $x$ with the densities, tested with a kernel of the third family. In this way
\[
  \begin{aligned}\Big|\int_0^1\mathrm{Err}_1dt\Big|&\lesssim2^k\|\phi_k\|^2_{L^\infty L^2}\Big(\|\phi_k\|^2_{L^\infty L^2}\\ &\qquad+\sum_{m=1}^k\sup_y\Big(\big|(\pa_xP_mU)^y\,|\phi_k|^2\big|_{\mathscr{N}}+2^{-k}\big|(\pa_xP_mU)^y\,p\big|_{\mathscr{N}}\Big)\Big),\end{aligned}
\]
where $p^\gamma=\Im(\bar\phi_k\pa^\gamma\phi_k)$ and the $\mathscr{N}$-norms on the right are the ones bounded in \cite[Proposition 9.6 and Lemma 9.7]{ZZ26}. One cannot instead take absolute values and use the two-point bound of Lemma~\ref{s3:lem:endpoint}: three parts of $\pa_xU$ (from $W$, from the divergence-free part of $A$, and one part of $\pa_xh$) are bounded in \cite{ZZ26} only through \cite[Lemma 3.2]{ZZ26}, and an absolute bound for them needs the $L^4$ bound of Section~\ref{s9}, which is available only for $\varrho\ge\rc$.
We now check that the kernels belong to the third family. By scaling we may take $m=0$. The far kernel has integrable second derivatives, so its Fourier transform is $O(|\xi|^{-2})$.

For the Taylor term of degree $n\ge1$, the near kernel is a smooth cutoff times $z^\alpha D^2|z|$ with $|\alpha|=n$. We split it into dyadic shells $|z|\sim R$ with $R\le2$. By scaling and integration by parts, the Fourier transform of the piece on one shell is bounded by $C^nR^2(1+R|\xi|)^{-3}$. Summing over the shells gives $O(C^n|\xi|^{-2})$.

The remaining $n-1$ derivatives fall on the band-limited coefficient $P_mU$. They cost $C^n2^{m(n-1)}$ in kernel mass. This factor is cancelled by the scale $2^{-m(n-1)}$ of the near kernel, and the result is summable in $n$ because of the factorial in Taylor's formula. The lowest block of $U$ needs only $\|U_0\|_\infty+\|DU_0\|_\infty$.

\emph{Boundary terms and $\mathrm{Err}_5$.} The boundary terms $I(1)-I(0)$ of the Morawetz potential are of size $2^k\|\phi_k\|^4_{L^\infty L^2}$ and carry no factor $\varepsilon$; therefore the bound (BA2) must be closed before (BA6). To state the bound for the remaining errors we write $K=2^k$, $M=|\phi_k|^2$ for the mass density and $b=g^{-1}-I$, and we set
\[
  m_0=\|M\|_{L^\infty_tL^1_x},\qquad X=\||D|^{1/2}M\|_{L^2_{t,x}} .
\]
Let $C$ be the bootstrap constant. The bound needed for the integrated errors $\mathrm{Err}_5,\mathrm{Err}_6$ is
\[
  O\big(C\varepsilon(X^2+K^{1/2}m_0 X)\big).
\]
Indeed multiplication by $b$ costs $O(C\varepsilon)$ on $\dot H^{\pm1/2}$ by the homogeneous version of \eqref{s4:M1} and duality. Write $S$ for convolution with a component of $D^2|x|$, of order $-1$. In the density term, replacing $DM$ by $g^{-1}DM$ in the quadratic pairing through $S$ then costs $O(C\varepsilon X^2)$. In moving the derivative in the other pairing $\langle SM,bD(g^{-1}DM)\rangle$, the term hitting $SM$ obeys the same bound by the order zero of $DS$. This leaves
\[
 \int (Db)g^{-1}(SM)DM\,dx\,dt.
\]
Put $G=(Db)g^{-1}$ and $d_j=2^j\|P_j G\|_{L^2_{t,x}}$, $j\ge0$. By (BA1)--(BA3) and the $H^{1+\delta}$ product estimate \eqref{s4:M1}, $\sum d_j\lesssim_\delta C\varepsilon$. In homogeneous blocks $i,l\le k+O(1)$ the norms of $S\dot P_i M$ in $L^\infty_t(L^2_x,L^\infty_x)$ are bounded respectively by $O(m_0)(1,2^i)$, and those of $D\dot P_l M$ in $L^2_t(L^2_x,L^\infty_x)$ by $O(X)(2^{l/2},2^{3l/2})$. For $i<j-5$ put the first in $L^\infty_x$ and sum $2^{i-j}2^{l/2}$. For $i\ge j-5$, $l<i-5$ we have $i=j+O(1)$ and put the second in $L^\infty_x$, summing $2^{3l/2-j}$. Otherwise $|i-l|=O(1)$ and we put $P_jG$ in $L^2_tL^\infty_x$ at cost $O(d_j)$ and sum $2^{l/2}$. Each case gives the asserted $K^{1/2}m_0 X\sum d_j$. Thus the metric errors are absorbed up to a multiple of the boundary bound.

\subsection{The form of the bilinear bounds}
The bootstrap assumption (BA6) should read, for $|k-k'|\le50$ and $0\le\sigma\le\bar\sigma$,
\[
  \big\||D|^{1/2}(\lambda_k\bar\lambda_{k'}^{y_0})\big\|_{L^2_{t,x}}\le C^2\,2^{(\frac12-2\delta-2\sigma)k}\langle2^k|y_0|\rangle\,c_k(\sigma)c_{k'}(\sigma) .
\]
This is what is proved and what is used when both factors carry the higher regularity. The form printed in \cite{ZZ26}, with $2^{(\frac12-2\delta-\sigma)k}c_{k'}c_k(\sigma)$, follows from it at $\sigma/2$ since $c_k(\sigma/2)\le c_k(0)^{1/2}c_k(\sigma)^{1/2}$, but does not imply it.

In the dyadic bounds for the coefficient terms in the proof of \cite[Lemma 9.7]{ZZ26} (the bounds for $\pa_xA_j$ and $2^k\pa_xh_j$ against $\lambda_k\bar\lambda_k$ at a single frequency $j$), the right-hand side carries a factor $\varepsilon$ which the range $k-50\le j\le k$ does not supply. The factor should be removed from the dyadic bounds; the summed bounds keep it, because $\sum_j2^{-\delta j/2}c_j\lesssim\varepsilon$, and nothing else changes.
In the rest of this subsection we write
\[
  d_j(\sigma)=2^{-(\delta+\sigma)j}c_j(\sigma),\qquad d_j=d_j(0),\qquad J=2^j ,
\]
so that $d_j(\sigma)$ is the right-hand side of \eqref{s2:BA2} for the block of frequency $J$. Indices $i,j,k$ always denote frequencies $2^i,2^j,2^k$.

The list of waves must be enlarged. As in \cite[Section 9]{ZZ26}, it includes the finitely many products of metric coefficients with components of $\lambda$ that occur in the contractions, in particular $\psi$. Their initial bound follows from the low--high product estimate. When the metric factor has the high frequency, we also use $\sum_{i\le j}2^id_i\lesssim C_\delta\varepsilon 2^j$.

Differentiating such a product gives the terms $Dg\,D\lambda$ and $(D^2g,(Dg)^2,\pa_tg)\lambda$, with bounded metric factors. We replace $\pa_tg$ by \eqref{s2:eqg}. When the output frequency is lower than the inputs, we write $Dg\,D\lambda$ by the product rule. In the real double-divergence computation we put each undifferentiated metric factor on one full tensor $g^{ab}\lambda_{\mu\nu}$. We average the two choices of slot before the symmetric exchange of indices. The Codazzi equation for this tensor then has only errors of the form $Dg^{-1}\lambda$. This keeps the differentiated indices free in both integrations by parts.

The delayed mixed norm of $W_j$ in \cite[Section 7]{ZZ26} also needs a change. There a wave at frequency $2^k$ is tested against $W_j$, whose inputs have frequency $2^i$. When $i>k+50$ one cannot change the transverse direction, as \cite{ZZ26} does. Instead we use (BA6) for every $i\ge k-50$. Bernstein's inequality in $x_\gamma$, after the projection to frequency $J$, cancels the factor $J^{-1/2}$ from (BA6). Thus these inputs cost at most
\[
 C^3 d_k(\sigma)\sum_{i\ge\max(j-O(1),k-50)}2^{-i/2}d_i^2
 \lesssim C^3\varepsilon d_j K^{-1/2}d_k(\sigma),
\]
This holds also at a fixed delay in either direction. At the lowest output block, if it is kept, we put the inner pair in $L^\infty_tL^1_x$ and use Bernstein's inequality at unit frequency; this gives $2^{-i}$ in place of $2^{-i/2}$. When $i<k-50$, we apply (BA5) to the lower of the two inputs together with the wave, and Bernstein's inequality to its partner.

The trilinear bound in $L^1_tL^2_x$, with factors $\lambda_k$ and $P_k((D\mathscr A,\mathscr A^2)\lambda)$, must include all frequencies $2^i$ of the inner wave. When $|i-k|\le50$, we bound the two waves in $L^2_tL^4_x$ by (BA6) and the coefficient in $L^2_{t,x}$; Bernstein's inequality then costs $K^{1/2}$. When $|i-k|>50$, we use (BA5), put both groups in $L^2_{t,x}$, and pay $K$ by Bernstein's inequality.

The four-wave trilinear bound is treated in the same way. When all inputs have frequency $\lesssim K$, we keep the allowed factor $K$ and use two pairs in $L^2_tL^4_x$. If two factors have equal signs, we conjugate one of them inside the $L^4_x$ norm before integrating the kernels. For a pair of waves more than $50$ blocks apart, the bound follows from (BA5) and Bernstein's inequality.

The delayed coefficient estimates of \cite{ZZ26} are proved by a recursion over products $F_N$ of $N$ coefficients. We normalize $F_N$ by $(C_*C\varepsilon)^N$. Here $C_*$ is an absolute constant, large enough to bound multiplication in $L^\infty\cap\dot H^1$, including the $N$ choices of the differentiated factor.

In each Duhamel estimate on an annulus of frequency $J$ we keep the time kernel $J^2e^{-cJ^2s'}\,ds'$. This includes the time derivative that is integrated by parts in the metric equation. The time kernel has bounded integral, and the remaining kernels have uniformly bounded mass after rescaling. At the inhomogeneous block zero the time interval has length at most one. A delayed low coefficient inside the heat integral has delay $s+s'$. Hence adding one more factor $h$ in the recursion stays within the allowed delays and costs $O(C_*C\varepsilon)$. In the symmetric sums the near range may be enlarged by a fixed number of blocks, so that it covers pairs on both sides of the cut.

Two further terms are needed. First, consider the localized calculation of $W$ below output block four. There the missing differentiated term has multiplier $O(J/K)$ on near inputs. After the heat factor $K/J$, Bernstein's inequality at low frequency bounds its contribution by $O(C^2d_k^2)$ in $L^\infty_{t,x}$, before multiplication by the wave densities.

Second, the curl-free connection contains the term $P_j(\mathscr A_{\sim j}\lambda_{\ll j}\bar\lambda_{\ll j})$. We bound its contribution to $DA_{\rm cf}$ in $L^1_tL^\infty_x$ by three facts: the heat equation gains $J^{-1}$; $\|\mathscr A_{\sim j}\|_{L^2_tL^\infty_x}\lesssim Cd_j$; and the preceding pair bounds give $\|\lambda_{\ll j}\bar\lambda_{\ll j}\|_{L^2_tL^4_x}\lesssim C^2J^{1/2}\varepsilon^2$. Bernstein's inequality at the output costs $J^{1/2}$. Together these give the bound $O(C^3\varepsilon^2d_j)$.

For the heat contribution $J^{-1}P_j[\lambda_{\sim k}(\mathscr A\lambda_i)_{\sim k}]$, $j\ll k$, if $|i-k|$ is large then the coefficient has frequency $\max(2^i,K)$ up to a fixed factor. Use $L^2_{t,x}$ on each of the separated pair and the coefficient, and $J^2$ for the output from $L^1_x$ to $L^\infty_x$. The resulting $J/\max(2^i,K)$ is bounded, leaving a summable $d_i$. For $i$ near $k$ pair the coefficient with an exterior conic wave by (BA4), using (BA3) and one-dimensional Bernstein for coefficient frequencies just above $K$. In $(K/J)P_j(\mathscr A^2)$ the same (BA4) pairing applies below $K$. For larger inputs of size $I\gtrsim K$ both have comparable frequency, so two $L^2_{t,x}$ bounds and output Bernstein give $KJ/I^2$. When (BA5) pairs an inner wave far above $K$ with an exterior wave, assign the higher weight to the inner wave and use $d_i(\sigma)\le 2^{-(\delta+\sigma-\delta')(i-k)}d_k(\sigma)$ for $i\ge k$.

\subsection{Two points at low frequencies}
The divergence-free part of $A$ at the lowest frequency block is not given by the Ricci equation with a gain; it is bounded from the heat equation by Duhamel's formula and Bernstein's inequality.
For instance the low quadratic forcing after the derivative and Leray projection is bounded by $C^2\sum_i d_i d_i(\sigma)\lesssim C^2\varepsilon c_0(\sigma)$ in $L^\infty_tL^2_x$ by the bounded, compactly supported output symbol and the envelope weights. For $j\ge1$ all Leray projections used on the output have smooth annular cutoffs. In the coefficient recursion at $j=0$ use $DA_{\le0}$ directly by Bernstein, avoiding a Leray projection on $L^1$.

The bound $\|\pa_x^2P_jh_0\|_{L^1}\lesssim\varepsilon2^{-\delta j}c_j$ for the initial metric, used for the free heat evolution of the data, is derived in \cite{ZZ26} by inverting an operator containing Riesz transforms on $L^1$; this is legitimate on annuli $j\ge1$ but not at the lowest block (and a curvature term of the elliptic equation is omitted, harmlessly). At the lowest block one uses that harmonic coordinates on a surface are isothermal: $\sqrt{\det g_0}\,g_0^{-1}$ is divergence-free with determinant one and tends to the identity, hence it is the identity, so $g_0=e^{2\rho_0}I_2$. With the unit frame $E_a=e^{-\rho_0}\pa_aF_0$ one finds that $\Delta\rho_0$ is, up to sign, the Jacobian $\pa_1E_1\cdot\pa_2E_2-\pa_2E_1\cdot\pa_1E_2$ of functions with gradients in $L^2$, which belongs to the Hardy space by \cite{CLMS}; hence $\pa_x^2\rho_0\in L^1$ with norm $O(\varepsilon^2)$. The same structure is used in Section~\ref{s7}.
Indeed for $n=\sqrt{\det g_0}\,g_0^{-1}-I$, the Fourier transform at nonzero frequency is a scalar multiple of the projection perpendicular to that frequency. Thus $\|Dn\|_2=\|D\operatorname{tr}n\|_2=\|D\det n\|_2\le2\|n\|_\infty\|Dn\|_2$, forcing $n=0$. Differentiating the conformal factor twice gives $\|D^2h_0\|_1\lesssim\varepsilon^2$. Use $\tilde c_j=c_j+\varepsilon 2^{-\delta'j}$ in the delayed coefficient estimates only, so that this bound suffices at zero and $\sum_j 2^{-\delta j/2}\tilde c_j\lesssim_\delta\varepsilon$. The free heat term in the metric uses the high wave momentum source that is itself being estimated. To close this step let $M_*$ be the supremum over conic blocks of the source norm divided by $K d_k(\sigma)^2$. For nonzero smooth data it is finite by smoothness and $c_k(\sigma)\gtrsim_{\mathbf d}2^{-\delta'k}$, and zero data have the flat solution. The calculated heat contribution at $j$ is bounded after normalization by a constant times $\varepsilon 2^{-\delta j}\tilde c_j(C^2+M_*)$, since the integrated heat law uses the $L^1$ norm of the initial second derivative. The additional quadratic initial term in that law costs at most $O((J/K)^2 C^2d_k^2)$. Summation and absorption of $O(\varepsilon^2)M_*$ (also $O(C^2\varepsilon^2)M_*$ for the quadratic term) first give the conic estimate, then the polarized one.

\subsection{Existence of the gauge}
In \cite[Section 10.1]{ZZ26} the modified heat coordinates and gauge are obtained from a smooth solution in other coordinates by solving parabolic equations for the new coordinates $y=x+q(t,x)$ and for the angle $\theta(t,x)$ of the rotation of the frame. Two corrections are needed. First, the transformation rule of the temporal connection is $\widetilde B\circ y=B-\pa_t\theta-(\widetilde A_\gamma\circ y)\pa_ty^\gamma$ (the last term, which comes from $\pa_t|_y=\pa_t|_x+\pa_tx^\alpha\pa_{x_\alpha}$, is missing in \cite{ZZ26}). Second, the system is neither linear nor decoupled, because $W$ and $\mathcal{F}$ in the new gauge are nonlocal expressions in $\widetilde\lambda=e^{\I\theta}(\pa x/\pa y)^2\lambda$, which depends on $q$ and $\theta$. It reads
\[
  \pa_tq^\gamma-\Delta_gq^\gamma=\Delta_gx^\gamma-\widetilde W^\gamma[\widetilde\lambda]\circ y,\qquad
  \pa_t\theta-\Delta_g\theta=B-\nabla^\alpha A_\alpha-\widetilde{\mathcal{F}}[\widetilde\lambda]\circ y-(\widetilde A_\gamma\circ y)\,\pa_ty^\gamma ,
\]
with the Laplace--Beltrami operator of the given smooth metric, in coordinates transported with zero tangential velocity. We solve this system by a contraction argument, which we now describe.

\emph{Setting.} We start with $q=\theta=0$ and a temporally parallel frame. We substitute the first equation for $\pa_ty$ on the right side of the second. We fix $n\ge4$. We work in $C_tH^{n+1}\cap L^2_tH^{n+2}$ for $q$ and in $C_tH^n\cap L^2_tH^{n+1}$ for $\theta$, on a small ball on which $\|Dq\|_\infty<1/2$.

\emph{The nonlinear terms.} At fixed time, the transformed curvature is bounded in $H^n$ as a function of $(q,\theta)\in H^{n+1}\times H^n$. It is also locally Lipschitz in $H^{n-1}$. For products this follows from the algebra property of $H^n$, and for compositions from the chain rule with bounded Jacobians. Differentiating the identity for the inverse map along a segment of maps costs at most one derivative of the function being composed.

The two gauge corrections are handled in the same way. The bilinear operator in \eqref{s4:Wform} maps $(H^a)^2$ to $H^{a+1}$ for $a>1$; this follows from Bernstein's inequality and the sum of $2^{(a+1)(l-j)}$ over $l\le j+4$. The quadratic expression in Riesz transforms maps $(H^a)^2$ to $H^a$. Raising the index after composition uses only the $H^n$ regularity of $Dq$. Hence the pulled-back corrections $\widetilde W$ and $\widetilde{\mathcal F}$ are locally Lipschitz in $H^n$ and $H^{n-1}$ respectively. The term $(A-D\theta)(I+Dq)^{-1}\pa_ty$ satisfies the second of these bounds, because $D^2q\in H^{n-1}$.

\emph{Contraction.} The linear parabolic estimate gains one derivative in $C_tH^a$ and two derivatives in $L^2_tH^{a+1}$, for forcing in $L^2_tH^{a-1}$. We prove it by differentiating, integrating by parts and using uniform ellipticity. Therefore the contraction constant is $O(T^{1/2})$ for fixed bounds of the transported solution. At each higher order the forcing is bounded linearly in the next norm, by the product rule and the composition formulas. Iterating the same energy estimate with Gronwall's inequality then propagates smoothness on the same time interval.

For the transported solution we use \cite[Theorems 1.2 and 1.3, Lemma 7.2]{HuT25}. In dimension two we may take the integer intrinsic order $7>2/2+5$, or any fixed larger order. We check the hypotheses of these results at every restart.

The geometric hypotheses follow from the metric bounds. The bounds for $g$ and $g^{-1}$ imply completeness and a uniform lower bound for the volume of a unit ball. The Gauss equation and Sobolev embedding give bounded Ricci curvature. For $a\ge3$, we bound the intrinsic norms of the second fundamental form through order $a$ by the coordinate $H^a$ norms of $(Dg,\lambda,A)$ and the metric bounds; this follows by expanding the covariant derivatives.

The initial immersion at each restart is in fact embedded. To see this, let $P$ be the average of $DF$ on a ball of radius $R$. The Poincar\'e inequality gives
\[
 |P^\top P-I|\lesssim\|g-I\|_\infty+\|D^2F\|_2^2.
\]
We subtract the affine function with slope $P$ and the same average as $F$. By two Poincar\'e inequalities and the scaled $H^2$ embedding, the supremum of the remainder is at most $CR\|D^2F\|_2$. We take $R=|x-y|$ for two points $x,y$ of the ball. By smallness, this gives a global lower Lipschitz bound for $F$. These estimates use only the base order.

The existence time in \cite{HuT25} depends on the chosen finite intrinsic bound and on the geometric bounds. Higher intrinsic orders persist, by the covariant energy estimate of \cite[Lemma 7.2]{HuT25}. We must also convert these intrinsic bounds into coordinate bounds.

In transported coordinates the metric and the connection satisfy $\pa_tg=O(|\lambda|^2)$ and $\pa_t A=O(|\lambda||\nabla^A\lambda|)$, with metric contractions. Differentiating these identities, we control $(Dg,A)$ through order $a-1$ by the intrinsic order $a$ and the initial coordinate norms. Indeed $\pa_t\Gamma$ is a metric contraction of $\nabla\pa_tg$, so it is also quadratic in $\lambda$ and $\nabla^A\lambda$. We express ordinary derivatives of these tensors by covariant derivatives plus terms with $\Gamma$ and $A$. At order $b\le a-1$ this involves derivatives of the connection only through order $b-1$. We put the top curvature derivative in $L^2$ and the lower factors in $L^\infty$ by Sobolev embedding. The induction starts from the uniform pointwise bound for the connection, which we obtain by integrating in time.

The coordinate derivatives of $\lambda$ are recovered by the same conversion. This gives the bounds on the transported coefficients that the contraction argument needs. Uniqueness of smooth geometric solutions follows from the uniqueness theorem of \cite{HuT25} in this class and the uniqueness of the change of gauge.

It remains to continue the solution up to time one. We use the a priori estimates on the existing interval, with the highest exponent enlarged once so that it covers intrinsic order at least $n+4$ and $7$. At any time of this interval we restart both constructions, in the current gauged coordinates and with the current frame. The restart times have a common positive lower bound, which depends only on these finitely many norms of the data. By uniqueness the solutions agree where they overlap. This extends the solution through time one, even if a maximal interval were open at its right endpoint.

\subsection{The smallness threshold and the regularity}
The constants of the estimates of \cite{ZZ26} at the level $\sigma$ grow with $\sigma$. They grow at least like $2^{2\sigma}$, because comparing the envelope at two neighbouring frequencies costs $2^{\sigma|k-k'|}$. These constants enter the closing of the bootstrap with $C=\varepsilon^{-1/8}$. Therefore the bounds at level $\sigma$ are proved for $\varepsilon\le\varepsilon_0(\delta,\bar\sigma)$ on each bounded range $0\le\sigma\le\bar\sigma$, with linear dependence on $c_k(\sigma)$. This is the statement of Theorem~\ref{s2:thm:apriori}. For a fixed small $\varepsilon$ the solution is smooth. However, the quantitative bound at level $\sigma$ with a threshold independent of $\sigma$, as stated in \cite[Theorem 1.1]{ZZ26}, would need an additional argument.

\subsection{Initial data and two smaller points}
In the construction of the initial gauge \cite[Section 4]{ZZ26} it is used that the tangent planes of the surface in harmonic coordinates have small oscillation in $L^\infty$, in order to build a normal frame with $\pa\nu\in L^2$ and to bound $\|A_0\|_{L^2}$. This does not follow from the bounds proved there, since $\dot H^1\not\subset L^\infty$ in two dimensions. It holds if the initial immersion is assumed to have tangent planes of small oscillation, for instance for graphs with small slope, which is the case in all our constructions. In general an additional argument is needed. In this paper the smallness of the gauge data $(h_0,\lambda_0,A_0)$ in $Y$ is a hypothesis (Definition~\ref{s2:def:data}), so this point does not enter. For the same reason we use the bound of Theorem~\ref{s2:thm:apriori} in terms of the gauge data, and not the form of \cite[Theorem 1.1]{ZZ26} in terms of the original immersion, which for $\sigma>0$ would need tame estimates for the change of coordinates.

There are two smaller points. First, an algebraic identity used to bring the cubic terms of the equation of $\lambda$ to the schematic form $\lambda\cdot(\lambda\wedge\bar\lambda)$ omits the term $\I\lambda_{\alpha\delta}\Im(\lambda^\delta_\mu\bar\lambda^\mu_\beta)$, which has the same schematic form. Second, the list of types of terms in \cite[Lemma 9.7]{ZZ26} omits a few types which occur in the equation and are covered by estimates proved elsewhere in \cite{ZZ26}. We rederived the equation \eqref{s2:eqlam} from the structure equations; all its coefficients are correct.

\subsection*{Funding} Y. Zhou was partially supported by NSFC
(No.\,12571231). 
J. Shao  was partially supported by NSFC
(No.\,12501315), Hunan Provincial Natural Science Foundation of China (No.\,2025JJ60042) and Key Laboratory of Computing and Stochastic Mathematics (Ministry of Education), Hunan Normal University. Z. Zhang received no specific funding for this work.

\subsection*{Declaration on the use of artificial intelligence}
The authors used two AI systems, Claude (Anthropic) and Codex (OpenAI), throughout this research. The authors formulated the research question and proposed the overall strategy and the main ideas, drawing on their earlier works \cite{lai_global_2025,SZZ26,ZhZ26} discussed in Section~\ref{s1:flow}. In particular, these ideas build on the modified heat gauge, the hidden derivative structure of the curvature terms, and the div--curl method for deriving bilinear estimates from balance laws.

 The results were obtained through detailed discussions between the authors and the AI systems. The authors proposed the ideas and the directions of the work. The AI systems developed them into complete arguments, carried out the calculations, arrived at the threshold $\rc$ and the final proofs, and wrote the Lean formalization of Theorems~\ref{thm:A} and \ref{thm:B} described in Section~\ref{s1:lean}. The AI systems also helped to draft and edit the text. The authors directed and reviewed the work throughout.

The formal proofs of Theorems~\ref{thm:A} and \ref{thm:B} were checked by the Lean kernel, given as hypotheses the two results from the literature named in Section~\ref{s1:lean}. Theorem~\ref{thm:C} is not formalized. No AI system is an author of this paper. The authors take full responsibility for its content.
\vspace{0.3cm}\\

\end{document}